\documentclass[12pt,a4paper,reqno]{amsart}
\usepackage[margin=3.5cm]{geometry}
\usepackage{amsmath,amssymb,amsthm,mathtools,mathrsfs,tikz-cd,enumitem,booktabs,array,longtable,microtype,placeins}
\DeclareFontFamilySubstitution{TS1}{cmr}{lmr}
\usetikzlibrary{decorations.pathmorphing,arrows.meta,calc,intersections}
\usepackage[hidelinks,bookmarksnumbered]{hyperref}
\definecolor{qiBlue}{HTML}{4E6087}
\definecolor{qiInk}{HTML}{343A48}
\definecolor{qiTeal}{HTML}{286F72}
\definecolor{qiAmber}{HTML}{A95724}

\makeatletter
\newcommand{\introheading}{\@startsection{subsection}{2}{\z@}%
  {.6\linespacing plus .3\linespacing}{.2\linespacing}%
  {\normalfont\bfseries}*}
\makeatother

\setlist[enumerate]{leftmargin=*,itemsep=3pt,topsep=5pt}
\allowdisplaybreaks[2]
\numberwithin{equation}{section}
\newtheorem{theorem}{Theorem}[section]
\newtheorem{proposition}[theorem]{Proposition}
\newtheorem{lemma}[theorem]{Lemma}
\newtheorem{corollary}[theorem]{Corollary}
\newtheorem{introthm}{Theorem}

\theoremstyle{definition}
\newtheorem{definition}[theorem]{Definition}
\newtheorem{hypothesis}[theorem]{Hypothesis}
\newtheorem{conjecture}[theorem]{Conjecture}
\theoremstyle{remark}
\newtheorem{remark}[theorem]{Remark}
\newcommand{\OO}{\mathcal O}

\newcommand{\CC}{\mathbb C}\newcommand{\PP}{\mathbb P}\newcommand{\QQ}{\mathbb Q}
\newcommand{\vir}{\mathrm{vir}}

\newcommand{\rel}{\mathrm{rel}}\newcommand{\Pic}{\operatorname{Pic}}
\newcommand{\Ext}{\operatorname{Ext}}\newcommand{\Hom}{\operatorname{Hom}}
\newcommand{\End}{\operatorname{End}}
\newcommand{\Spec}{\operatorname{Spec}}\newcommand{\ch}{\operatorname{ch}}\newcommand{\rk}{\operatorname{rk}}

\newcommand{\tr}{\operatorname{tr}}
\newcommand{\id}{\operatorname{id}}\newcommand{\coker}{\operatorname{coker}}
\newcommand{\length}{\operatorname{length}}
\newcommand{\Crit}{\operatorname{Crit}}\newcommand{\ev}{\operatorname{ev}}
\newcommand{\ZZ}{\mathbb Z}\newcommand{\fm}{\mathfrak m}\newcommand{\NN}{\mathcal N}

\newcommand{\Hilb}{\operatorname{Hilb}}
\newcommand{\Res}{\operatorname{Res}}\newcommand{\gl}{\mathfrak{gl}}\newcommand{\GL}{\mathrm{GL}}
\hypersetup{pdftitle={Surface sheaves on Calabi--Yau threefolds III. Behrend weights on singular sections and the period identity},pdfauthor={Artan Sheshmani}}
\title[Surface sheaves on Calabi--Yau threefolds III]{Surface sheaves on Calabi--Yau threefolds III.\\ Behrend weights on singular sections and the period identity}
\author{Artan Sheshmani}
\address{Artan Sheshmani}
\address{Beijing Institute of Mathematical Sciences and Applications, A6, Room 205 No. 544, Hefangkou Village, Huaibei Town, Huairou District, Beijing 101408, China}
\address{Massachusetts Institute of Technology (MIT), IAiFi Institute, 182 Memorial Drive, Cambridge, MA 02139, USA}
\address{National Research University, Higher School of Economics, Russian Federation, Laboratory of Mirror Symmetry, NRU HSE, 6 Usacheva Street, Moscow, Russia, 119048}
\email{artan@mit.edu}
\date{7 December 2026}
\subjclass[2020]{14N35, 14C30, 14B07, 14J17, 14C05, 11F27}
\keywords{Donaldson--Thomas invariants, Behrend function, Hodge loci, punctual Hilbert schemes, surface singularities, S-duality}
\begin{document}
\begin{abstract}
Gaiotto, Strominger and Yin predicted that the generating series $h^{\mathrm{DT}}_1$ of Donaldson--Thomas invariants of sheaves supported on hyperplane sections of the quintic threefold is an explicit vector-valued modular form $Z^{\mathrm{GSY}}$. By Parts~I and~II of this series, $h^{\mathrm{DT}}_1$ is modular if and only if it equals $Z^{\mathrm{GSY}}$. We prove that the period series of the hyperplane sections is $\eta^{55}Z^{\mathrm{GSY}}$, so the prediction is equivalent to the period identity $\eta^{55}h^{\mathrm{DT}}_1=\NN_X$, and we reduce this identity to a Behrend-weighted McKay correspondence at the singular points of the sections. For a very general quintic we prove the correspondence at every section. At points of type $A_n$ a Calabi--Yau torus identifies the Behrend function with that of an explicit critical locus. At points of type $D_4$, where no such torus exists, the moduli space near a sheaf is, up to a smooth factor, the critical locus of an explicit potential on matrix lines on the semi-universal $D_4$ surface. This proves the period identity and the prediction $h^{\mathrm{DT}}_1=Z^{\mathrm{GSY}}$. The constructions in the Parts I, II, III are applicable to all Calabi Yau threefolds, however in order to match precise numerical results with conjecture of physicists, especially in current article, we implement our result for Quintic Calabi-Yau threefold.
\end{abstract}\maketitle\tableofcontents
\section{Introduction}
This is the third in a series of 3 articles where we aim to prove a modularity statement for partition function of torsion sheaves with pure 2 dimensional support in an ambient, smooth projective Calabi Yau threefold.  The constructions in the following three articles, Parts I, II, III are applicable to all Calabi Yau threefolds, however in order to match precise numerical results with conjecture of physicists, in what follows we implement our result for Quintic Calabi-Yau threefold. In 2006 Gaiotto, Strominger and Yin proposed an exact formula for the BPS states of an M5-brane wrapped on a hyperplane section of the quintic threefold \cite{GSY}. In mathematical language the prediction concerns the Donaldson--Thomas invariants $\Omega_X(0,H,\beta,n)$ of pure two-dimensional sheaves on the quintic $X$ supported in its hyperplane class $H$. Grouped by the residue of the curve class modulo five, their generating series $h^{\mathrm{DT}}_1=(h^{\mathrm{DT}}_{1,\mu})_{\mu\in\ZZ/5}$ should be a vector-valued modular form of weight $-3/2$, the modified elliptic genus of the M5-brane. A form of negative weight is determined by its polar part, so finitely many enumerative numbers should determine all the others.

\subsection*{The problem and the three parts}
The goal of this series of papers is to prove the prediction, that is, to show
\[
 h^{\mathrm{DT}}_1=Z^{\mathrm{GSY}},
\]
where $Z^{\mathrm{GSY}}$ is the vector of Gaiotto, Strominger and Yin \cite[(3.10)]{GSY}. The work is divided into three parts.

\emph{Part~I} \cite{PartI} builds a degeneration theory for these invariants. The quintic degenerates to a quartic threefold and a blown-up projective space glued along a quartic K3 surface. Sheaves are glued along their derived restrictions in the stack of perfect complexes on the K3 surface, and the specialization of the virtual class is a sum over the places where an expansion can be cut. In the first two charges this gives the coefficients $5$ and $-800$.

\emph{Part~II} \cite{PartII} computes nine coefficients of $h^{\mathrm{DT}}_1$, including its entire polar part, and all agree with $Z^{\mathrm{GSY}}$. For every curve class and every point class it proves the transformation under $\tau\mapsto\tau+1$ and charge conjugation, and shows that only finitely many terms are polar. It follows that $h^{\mathrm{DT}}_1$ is a modular form of the predicted type if and only if $h^{\mathrm{DT}}_1=Z^{\mathrm{GSY}}$. What is left is the transformation under $\tau\mapsto-1/\tau$. Part~II reduces it to the \emph{period identity}
\begin{equation}\label{eq:intro-period}
 \eta^{55}\,h^{\mathrm{DT}}_1=\NN_X ,
\end{equation}
where $\NN_X\in M_{26}(\rho_5)$ is a period series of the hyperplane sections (Part~II, Theorem~D). On a K3 pencil the analogue of \eqref{eq:intro-period} is Noether--Lefschetz modularity. Part~II proves it in three of the four residues and reduces the fourth to a series of point ideals (Part~II, Theorem~E and Corollary~7.6).

\emph{Part~III}, the present paper, studies the period identity. We prove the compact smooth-sector comparison, the Artinian Cartier-support statement, simultaneous versality for the hyperplane family of a general quintic, and the nodal Hodge-locus statements for conic pencils. We prove the even and odd nodal series in all orders. We compute the second neutral coefficient of the period series and show that the period series is $\eta^{55}Z^{\mathrm{GSY}}$, so that the period identity is equivalent to the prediction. We show that near every sheaf with trivial hull the sheaf moduli are the incidence scheme of points and sections, in every length and in all orders, and that the same holds over the Hodge locus for invertible hulls whose Hodge locus is smooth and versal. For hulls that are non-free at points of type $A_n$ we identify the moduli space near the hull with the Hodge locus of its class on a partial Weyl cover. We determine the period side of the local series at the higher ADE points under a structural hypothesis on Hodge loci, and at points of types $A$ and $D_4$ without it. At type $A$ points we prove the local correspondence in all orders, for every hull at type $A$ supports and for arbitrary Hodge loci (Theorem~\ref{r27:all-A-hulls}). At points of type $D_4$ we prove the integral correspondence in every length (Theorem~\ref{introthm:N}). This proves the period identity, and hence the prediction (Corollary~\ref{r33:cor-period}).

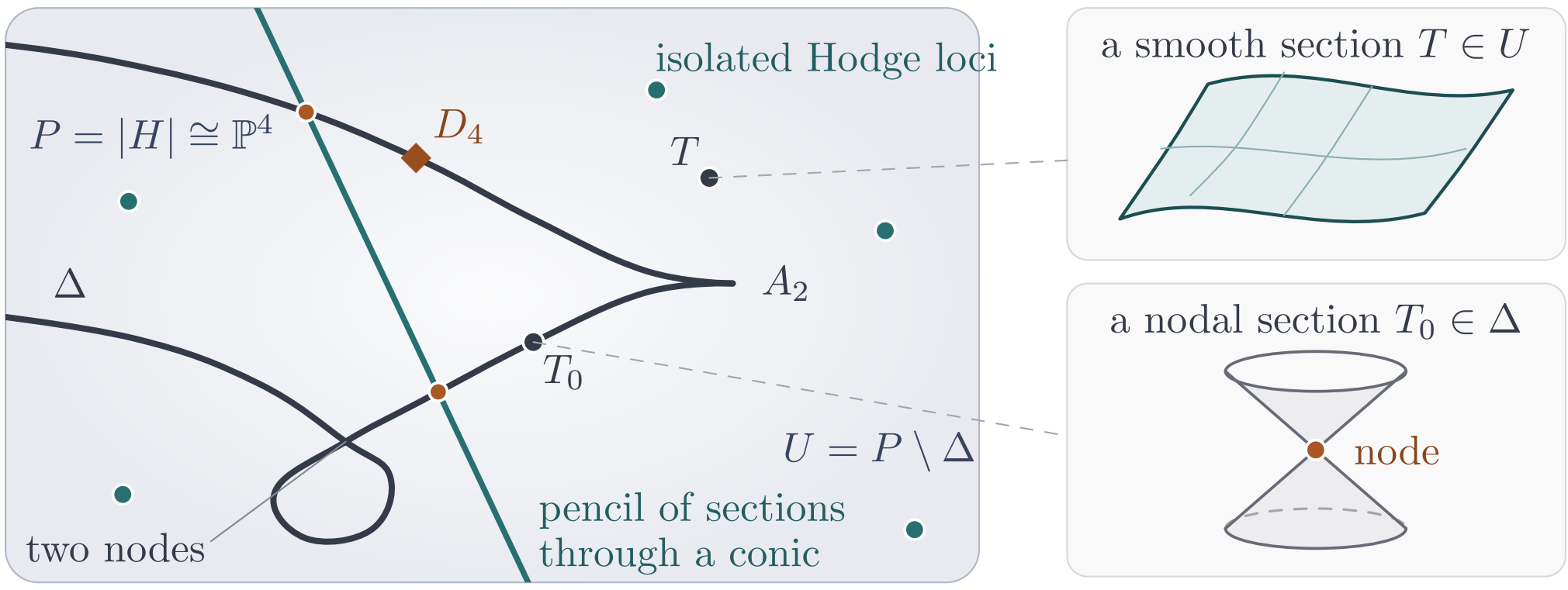
\begin{figure}[!htb]
\centering
\begin{tikzpicture}[x=1cm,y=1cm,font=\footnotesize,>=Stealth,line cap=round,line join=round,
  delta/.style={draw=qiInk,line width=1.5pt},
  hodge/.style={draw=qiTeal,line width=1.4pt}]
 \shade[inner color=qiBlue!3,outer color=qiBlue!13,rounded corners=8pt] (0,0) rectangle (8.3,4.9);
 \draw[qiBlue!45,rounded corners=8pt] (0,0) rectangle (8.3,4.9);
 \begin{scope}
  \clip[rounded corners=8pt] (0,0) rectangle (8.3,4.9);
  \draw[delta,name path global=dlow] plot[smooth,tension=.7] coordinates {(6.2,2.55) (5.45,2.47) (4.5,2.05) (3.55,1.55) (2.9,1.2) (2.3,0.78) (2.55,0.38) (3.12,0.45) (3.28,0.9) (2.9,1.2) (2.15,1.7) (1.1,2.08) (-0.3,2.3)};
  \draw[delta,name path global=dup] plot[smooth,tension=.7] coordinates {(6.2,2.55) (5.45,2.66) (4.5,3.1) (3.5,3.62) (2.3,4.1) (0.9,4.45) (-0.3,4.62)};
  \draw[hodge,name path global=pencil] (4.55,-0.2) -- (2.05,5.1);
 \end{scope}
 \path[name intersections={of=pencil and dlow,name=pl}];
 \path[name intersections={of=pencil and dup,name=pu}];
 \filldraw[fill=qiAmber,draw=white,line width=.7pt] (pl-1) circle (2.2pt) (pu-1) circle (2.2pt);
 \node[text=qiTeal!85!black,anchor=west,align=left] at (4.4,0.42) {pencil of sections\\[-1pt]through a conic};
 \foreach \p in {(1.05,3.25),(5.55,4.2),(7.5,3.0),(7.75,0.45),(1.0,0.75)}
  \filldraw[fill=qiTeal,draw=white,line width=.7pt] \p circle (2.4pt);
 \node[text=qiTeal!85!black] at (7.0,4.45) {isolated Hodge loci};
 \node[text=qiInk,anchor=west] at (6.3,2.55) {$A_2$};
 \draw[qiInk!60,thin] (2.9,1.2) -- (1.75,0.35);
 \node[text=qiInk,anchor=east] at (1.85,0.3) {two nodes};
 \fill[qiAmber!90!black] (3.5,3.62) +(0,0.13) -- +(0.13,0) -- +(0,-0.13) -- +(-0.13,0) -- cycle;
 \node[text=qiAmber!80!black,anchor=south west,inner sep=1pt] at (3.6,3.7) {$D_4$};
 \node[text=qiInk] at (0.55,2.55) {$\Delta$};
 \node[text=qiBlue!70!black] at (7.45,1.12) {$U=P\setminus\Delta$};
 \node[text=qiBlue!70!black] at (1.25,3.8) {$P=|H|\cong\PP^4$};
 \filldraw[fill=qiInk,draw=white,line width=.7pt] (4.5,2.05) circle (2.5pt);
 \node[text=qiInk,anchor=north west,inner sep=1.5pt] at (4.52,2.0) {$T_0$};
 \filldraw[fill=qiInk,draw=white,line width=.7pt] (6.0,3.45) circle (2.5pt);
 \node[text=qiInk,anchor=south east,inner sep=1.5pt] at (5.98,3.5) {$T$};
 \begin{scope}[shift={(9.05,2.75)}]
  \fill[qiInk!3,rounded corners=5pt] (0,0) rectangle (4.25,2.15);
  \draw[qiInk!20,rounded corners=5pt] (0,0) rectangle (4.25,2.15);
  \filldraw[fill=qiTeal!12,draw=qiTeal!70!black,line width=.8pt] (0.45,0.35) .. controls (1.3,0.65) and (2.1,0.15) .. (3.05,0.4) .. controls (3.4,0.85) .. (3.8,1.45) .. controls (2.9,1.25) and (2.1,1.75) .. (1.2,1.5) .. controls (0.9,1.0) .. cycle;
  \draw[qiTeal!55,thin] (1.05,0.55) .. controls (1.45,0.95) .. (1.85,1.6);
  \draw[qiTeal!55,thin] (1.85,0.38) .. controls (2.2,0.85) .. (2.6,1.48);
  \draw[qiTeal!55,thin] (0.8,0.95) .. controls (1.7,1.05) and (2.5,0.7) .. (3.4,0.95);
  \node[text=qiInk,anchor=north] at (2.12,2.12) {a smooth section $T\in U$};
 \end{scope}
 \begin{scope}[shift={(9.05,0.05)}]
  \fill[qiInk!3,rounded corners=5pt] (0,0) rectangle (4.25,2.5);
  \draw[qiInk!20,rounded corners=5pt] (0,0) rectangle (4.25,2.5);
  \coordinate (ap) at (2.12,1.08);
  \fill[qiInk!9] (1.35,1.75) -- (ap) -- (2.89,1.75) arc[start angle=0,end angle=-180,x radius=.77,y radius=.17] -- cycle;
  \fill[qiInk!9] (1.35,0.41) -- (ap) -- (2.89,0.41) arc[start angle=0,end angle=-180,x radius=.77,y radius=.17] -- cycle;
  \draw[qiInk!75,line width=.7pt] (2.12,1.75) ellipse[x radius=.77,y radius=.17];
  \draw[qiInk!75,line width=.7pt] (1.35,0.41) arc[start angle=180,end angle=360,x radius=.77,y radius=.17];
  \draw[qiInk!45,line width=.6pt,dashed] (1.35,0.41) arc[start angle=180,end angle=0,x radius=.77,y radius=.17];
  \draw[qiInk!75,line width=.7pt] (1.35,1.75) -- (2.89,0.41) (2.89,1.75) -- (1.35,0.41);
  \filldraw[fill=qiAmber,draw=white,line width=.7pt] (ap) circle (2.4pt);
  \node[text=qiAmber!80!black,anchor=west] at (2.3,1.08) {node};
  \node[text=qiInk,anchor=north] at (2.12,2.47) {a nodal section $T_0\in\Delta$};
 \end{scope}
 \draw[qiInk!45,thin,dashed] (6.0,3.45) -- (9.05,3.6);
 \draw[qiInk!45,thin,dashed] (4.5,2.05) -- (9.05,1.25);
\end{tikzpicture}
\caption{The linear system $P=|H|\cong\PP^4$ of hyperplane sections of the quintic, schematically. A point of $P$ is a hyperplane section $T=X\cap\Lambda$. The smooth sections form the open set $U$, and the singular sections form the discriminant hypersurface $\Delta$, stratified by the types of the singular points: sections with two nodes where two sheets of $\Delta$ cross, $A_2$ sections along the cuspidal edge, and finitely many sections with a point of type $D_4$. The Hodge locus of a class is the locus of sections on which the class stays of type $(1,1)$. It has expected dimension zero, like the isolated sections containing a twisted cubic, but it can be larger, like the pencil of sections containing a conic, which meets $\Delta$ at nodal sections. Theorem~\ref{introthm:A} compares the two sides on the Hodge loci contained in $U$; the difference of the two sides is an Euler integral over $\Delta$ (Theorem~\ref{introthm:L}).}
\label{fig:linear-system}
\end{figure}

By a \emph{section} we always mean a hyperplane section $T=X\cap\Lambda$ of the quintic, that is, a member of the linear system $P=|H|=|\OO_X(1)|\cong\PP^4$ of hyperplane sections. The \emph{smooth} and \emph{singular} sections are the members of $P$ that are smooth, respectively singular, surfaces, and the singular sections form the discriminant hypersurface $\Delta\subset P$. The \emph{Hodge locus} of a class $v$, transported along the family of sections, is the locus of sections on which $v$ remains of type $(1,1)$; over $\Delta$ the Hodge structure is that of the minimal resolution. When we mean sections of a vector bundle or of a local system, such as the Hodge sections $\sigma_v$, we say so. Figure~\ref{fig:linear-system} illustrates these notions.

Roughly speaking, both sides of \eqref{eq:intro-period} count the same objects. On a smooth section $T$ a rank-one sheaf is a line bundle twisted by an ideal of points. The points are counted by the Hilbert schemes of $T$, whose Euler numbers have generating function $q^{55/24}\eta^{-55}$ because $e(T)=55$; multiplying by $\eta^{55}$ removes them. The line bundles of a class $v$ exist exactly where $v$ becomes a Hodge class, and the period series counts these Hodge loci with intersection multiplicities. The identity says that the sheaf side and the period side weight each Hodge locus in the same way, and that the singular sections, where the support acquires vanishing cycles, contribute the same on both sides.

\subsection*{How the three parts fit together}
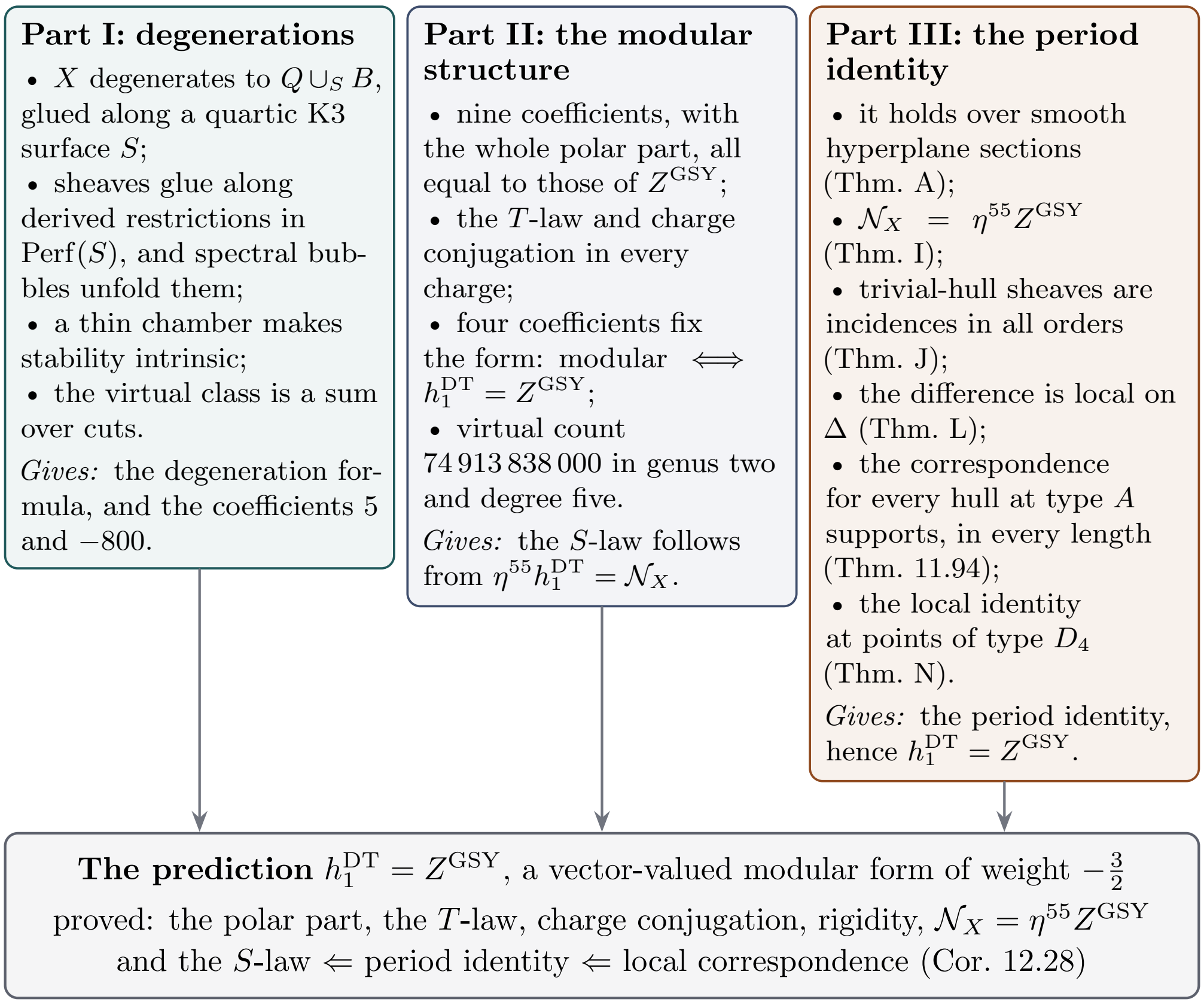
\begin{figure}[!htb]
\centering
\begin{tikzpicture}[font=\scriptsize,>=Stealth,line cap=round,line join=round,
  col/.style={rounded corners=4pt,inner sep=5pt,align=left,line width=.7pt,text width=3.95cm,anchor=north},
  pone/.style={col,draw=qiTeal!80!black,fill=qiTeal!7},
  ptwo/.style={col,draw=qiBlue!80!black,fill=qiBlue!7},
  pthree/.style={col,draw=qiAmber!85!black,fill=qiAmber!8},
  goal/.style={rounded corners=4pt,inner sep=6pt,align=center,line width=.8pt,draw=qiInk!80,fill=qiInk!5,minimum width=13.2cm,font=\footnotesize},
  arr/.style={->,line width=.8pt,qiInk!70}]
 \node[pone] (a) at (-4.45,0) {{\footnotesize\textbf{Part~I: degenerations}}\par\smallskip
  \textbullet\ $X$ degenerates to $Q\cup_SB$, glued along a quartic K3 surface $S$;\par
  \textbullet\ sheaves glue along derived restrictions in $\operatorname{Perf}(S)$, and spectral bubbles unfold them;\par
  \textbullet\ a thin chamber makes stability intrinsic;\par
  \textbullet\ the virtual class is a sum over cuts.\par\smallskip
  \emph{Gives:} the degeneration formula, and the coefficients $5$ and $-800$.};
 \node[ptwo] (b) at (0,0) {{\footnotesize\textbf{Part~II: the modular structure}}\par\smallskip
  \textbullet\ nine coefficients, with the whole polar part, all equal to those of $Z^{\mathrm{GSY}}$;\par
  \textbullet\ the $T$-law and charge conjugation in every charge;\par
  \textbullet\ four coefficients fix the form: modular $\iff h^{\mathrm{DT}}_1=Z^{\mathrm{GSY}}$;\par
  \textbullet\ virtual count $74\,913\,838\,000$ in genus two and degree five.\par\smallskip
  \emph{Gives:} the $S$-law follows from $\eta^{55}h^{\mathrm{DT}}_1=\NN_X$.};
 \node[pthree] (c) at (4.45,0) {{\footnotesize\textbf{Part~III: the period identity}}\par\smallskip
  \textbullet\ it holds over smooth hyperplane sections (Thm.~\ref{introthm:A});\par
  \textbullet\ $\NN_X=\eta^{55}Z^{\mathrm{GSY}}$ (Thm.~\ref{introthm:I});\par
  \textbullet\ trivial-hull sheaves are incidences in all orders (Thm.~\ref{introthm:J});\par
  \textbullet\ the difference is local on $\Delta$ (Thm.~\ref{introthm:L});\par
  \textbullet\ the correspondence for every hull at type $A$ supports, in every length (Thm.~\ref{r27:all-A-hulls});\par
  \textbullet\ the local identity at points of type $D_4$ (Thm.~\ref{introthm:N}).\par\smallskip
  \emph{Gives:} the period identity, hence $h^{\mathrm{DT}}_1=Z^{\mathrm{GSY}}$.};
 \path let \p1=(a.south),\p2=(b.south),\p3=(c.south) in coordinate (low) at (0,{min(\y1,\y2,\y3)});
 \node[goal,anchor=north] (g) at ($(low)+(0,-.55)$) {\textbf{The prediction} $h^{\mathrm{DT}}_1=Z^{\mathrm{GSY}}$, a vector-valued modular form of weight $-\frac32$\\[3pt]
  proved: the polar part, the $T$-law, charge conjugation, rigidity, $\NN_X=\eta^{55}Z^{\mathrm{GSY}}$\\[1pt]
  and the $S$-law $\Leftarrow$ period identity $\Leftarrow$ local correspondence (Cor.~\ref{r33:cor-period})};
 \draw[arr] (a.south)--(a.south |- g.north);
 \draw[arr] (b.south)--(b.south |- g.north);
 \draw[arr] (c.south)--(c.south |- g.north);
\end{tikzpicture}
\caption{The three parts at a glance. Part~I builds the degeneration machine, Part~II feeds it the quintic and proves the modular structure except the transformation $\tau\mapsto-1/\tau$, and Part~III proves the identity that remains. Its local form is proved for every hull at type $A$ supports and at the finitely many hyperplane sections with a point of type $D_4$ of a very general quintic (Theorems~\ref{thm:bw-status} and~\ref{introthm:N}), which proves the period identity (Corollary~\ref{r33:cor-period}).}
\label{fig:program}
\end{figure}

The prediction concerns a vector-valued modular form of negative weight, and the work is organized by the structure of such a form. A modular form of weight $-\frac32$ for the Weil representation $\rho_5$ is determined by its polar part, the finitely many terms with negative exponent. So it suffices to compute the polar part of $h^{\mathrm{DT}}_1$ and to prove that $h^{\mathrm{DT}}_1$ transforms like a modular form. Part~I builds the degeneration machine that computes the coefficients. Part~II applies it to the quintic and proves the whole modular structure except the transformation under $\tau\mapsto-1/\tau$. Part~III studies the one identity to which that transformation is reduced. Figure~\ref{fig:program} summarizes the three parts.

\emph{The modular structure in every charge.} For every curve class and every point class, Part~II proves the following.
\begin{enumerate}
\item \emph{The $T$-law.} Every exponent of $h^{\mathrm{DT}}_{1,\mu}$ lies in $-\frac{55}{24}+\frac{3\mu^2}5+\ZZ$ and is at least $-\frac{55}{24}$, so only finitely many terms are polar.
\item \emph{Charge conjugation.} $h^{\mathrm{DT}}_{1,\mu}=h^{\mathrm{DT}}_{1,-\mu}$.
\item \emph{Rigidity.} The polar part, computed with the degeneration formula of Part~I, is that of $Z^{\mathrm{GSY}}$. Hence $h^{\mathrm{DT}}_1$ is a modular form of the predicted type if and only if $h^{\mathrm{DT}}_1=Z^{\mathrm{GSY}}$.
\item \emph{Periods.} The Hodge loci of the hyperplane sections define a modular form $\NN_X$ of weight $26$, and the period identity \eqref{eq:intro-period} implies the transformation under $\tau\mapsto-1/\tau$. The weights match, $26-\frac{55}2=-\frac32$, as $\frac{21}2-12=-\frac32$ on the K3 pencil.
\end{enumerate}
The present paper proves $\NN_X=\eta^{55}Z^{\mathrm{GSY}}$ (Theorem~\ref{introthm:I}), so the period identity is equivalent to the prediction.

\emph{Why it works.} The quintic and the K3 pencil of Part~II degenerate to families that share the pair $(Q,S)$. Gluing, spectral bubbles and the thin chamber make the quintic side computable, and Noether--Lefschetz theory computes the pencil side, where the analogue of the period identity holds in three of the four residues. For the period identity itself, both sides count objects over the hyperplane sections: on the sheaf side the sheaves of rank one on the sections, on the period side the Hodge classes. They agree on smooth sections, because Hodge loci are critical loci of chain integrals (Theorem~\ref{introthm:A}). Their difference is an Euler integral over the discriminant (Theorem~\ref{introthm:L}(1)). At a singular section it splits over the reflexive hulls of the sheaves and, for the hulls $\OO_T(l)$, over the singular points, into one local McKay correspondence for each type of simple surface singularity. A torus computes both sides of the local correspondence at points of type $A$, and they agree in all orders (Theorem~\ref{introthm:M}); at nodes this is the Fermat-cubic computation of Theorems~\ref{introthm:C} and~\ref{introthm:D}. At points of type $D_4$ no torus preserves the potential; there the punctual ideals are modeled by modules of matrix lines on the semi-universal $D_4$ surface, and the two sides agree in every length (Theorem~\ref{introthm:N}).

\emph{The chain of reductions.} In summary,
\begin{align*}
 h^{\mathrm{DT}}_1=Z^{\mathrm{GSY}}\ &\iff\ \eta^{55}h^{\mathrm{DT}}_1=\NN_X\ \iff\ \int_\Delta\bigl(f^{\mathrm{sh}}-f^{\mathrm{per}}\bigr)\,de=0\\
 &\Longleftarrow\ \text{Conjecture~\ref{conj:bwmc} at every singular section}.
\end{align*}
The first equivalence is Part~II with Theorem~\ref{introthm:I}, and the second is Theorem~\ref{introthm:L}(1). It suffices to treat a very general quintic, because $h^{\mathrm{DT}}_1$ is deformation invariant. For a very general quintic the conjecture holds in leading order at every section, and in all orders at the general sections of every stratum of the discriminant other than the finitely many sections with a point of type $D_4$ (Theorems~\ref{introthm:L} and~\ref{introthm:M}). The two local ingredients are:
\begin{enumerate}
\item[(i)] the local identity $\theta^{\mathrm{sh}}_{D_4}=\theta^{\mathrm{Lag}}_{D_4}$ at points of type $D_4$; this is proved in Theorem~\ref{introthm:N};
\item[(ii)] the comparison for every hull at type $A$ supports, including sections with additional Hodge classes and singular Hodge loci; this is proved in Theorem~\ref{r27:all-A-hulls}.
\end{enumerate}
For a very general quintic the hyperplane sections with a point of type $D_4$ are finite in number and carry only twists of the trivial hull, so (i) and (ii) prove the conjecture at every section, and the chain gives $h^{\mathrm{DT}}_1=Z^{\mathrm{GSY}}$ (Corollary~\ref{r33:cor-period}). Section~\ref{sec:open} summarizes the proof and records questions beyond it.

\emph{Where the results of this paper enter.} Theorem~\ref{introthm:A} gives the comparison over smooth sections (Section~\ref{sec:smooth}), and Theorems~\ref{introthm:B} and~\ref{introthm:J} reduce the sheaf side at singular sections to punctual Hilbert schemes (Section~\ref{sec:points}). Theorems~\ref{introthm:C}, \ref{introthm:D} and~\ref{introthm:F} compute the local series at nodes, and Section~\ref{sec:pencil} applies them to the K3 pencil of Part~II. Theorems~\ref{introthm:E}, \ref{introthm:G} and~\ref{introthm:H} describe the period side near the discriminant (Section~\ref{sec:squares}), and Theorem~\ref{introthm:I} determines the period series (Section~\ref{sec:q2}). Theorem~\ref{introthm:K} computes the period side at the higher ADE points (Section~\ref{sec:periodADE}). Theorems~\ref{introthm:L} and~\ref{introthm:M} reduce the period identity to the local correspondence and prove it at the points of type $A$ (Section~\ref{sec:bwmc}), and Theorem~\ref{introthm:N} proves it at the points of type $D_4$ (Section~\ref{sec:D4}).

\subsection*{Calabi--Yau threefolds and the quintic}
The invariants $\Omega_X(0,H,\beta,n)$ and the expected modularity of their generating series make sense for every smooth projective Calabi--Yau threefold $X$ with an ample class $H$ \cite{GSY,GY,AFKPmock}. Many results of this paper are local, or use only that $X$ is a Calabi--Yau threefold: the Behrend weights at $A_{N-1}$ points and the nodal series (Sections~\ref{sec:local} and~\ref{sec:node}), the comparison of the sheaf moduli with incidence schemes (Theorem~\ref{thm:allorders} is proved for divisors in an arbitrary smooth threefold), and the characteristic-cycle form of the period identity. The global inputs are that every member of $|H|$ is integral and normal with simple singularities, that the hyperplane family is simultaneously versal, and the numerical data of $X$; for instance the factor $\eta^{55}$ comes from $e(T)=H^3+c_2(X)\cdot H=55$. We prove these properties for a general quintic. We work with the quintic throughout because it is the case in which Gaiotto, Strominger and Yin computed the predicted modular form: the period series is $\eta^{55}Z^{\mathrm{GSY}}$ (Theorem~\ref{thm:periodseries}), so every result can be compared with the physical prediction.

\subsection*{Why the period identity is hard}
Three phenomena separate the two sides.
\begin{enumerate}
\item \emph{Excess Hodge loci.} The Hodge locus of a class has expected dimension zero in the four-dimensional space of sections, but it can be positive-dimensional or nonreduced. The sheaf side weights it by a Behrend function, and the period side by an excess intersection number.
\item \emph{Points at singular points.} On a singular section the points of a modification can sit at a singular point, and there the Behrend weight is not determined by topology. Already at a node the topological count gives the wrong answer: for the K3 pencil of Part~II it differs from the Noether--Lefschetz prediction by $324q^8+7776q^9+\cdots$ (Theorem~\ref{thm:pencil}). If the hull itself is not locally free at the singular point, as happens when its class meets a vanishing cycle oddly, the modifications are governed by the Quot scheme of a non-free module.
\item \emph{Vanishing lattices.} On the period side a singular section contributes through the classes of its vanishing lattice. Their Hodge loci are strata of the discriminant, and their contributions are excess integrals over these strata.
\end{enumerate}

\subsection*{The remedies in brief}
Roughly speaking, each phenomenon becomes local. Torus actions reduce the local sheaf weights to explicit residual topology, while the comparison with the period side requires the additional deformation statements described below.

\emph{Hodge loci are critical loci.} On a smooth section of the linear system of hyperplane sections of quintic, the normal vector fields are the holomorphic two-forms, because the quintic has trivial canonical bundle. For a class $v$ the chain integral $\Phi_v(T)=\int_{\Gamma_T}\Omega$ of the holomorphic three-form $\Omega$ of $X$, over a three-chain bounded by representatives of $v$, has derivative the pairing of $v$ with the two-forms. So its critical locus is the Hodge locus of $v$, with its natural scheme structure, and this scheme is also the deformation space of the line bundles of class $v$. The two sides then weight a component $C$ of the Hodge locus by the Behrend function of the same scheme, and they agree when $C$ is compact (Theorem~\ref{introthm:A}).

\emph{Points see the singularity only locally.} A modification along a subscheme of finite projective dimension does not change the Behrend weight. For a trivial hull, when the points impose independent conditions on hyperplanes, the sheaf moduli are governed by the Hilbert scheme of the threefold (Theorem~\ref{introthm:B}). The local series to be compared at each singular point $p$ of a section $T$ is the punctual Hilbert scheme of $T$ at $p$, inside $\Hilb^k(\CC^3)$, weighted by the Behrend function of $\Hilb^k(\CC^3)$. For every trivial hull the sheaf moduli are the incidence scheme of points and sections, in every length (Theorem~\ref{introthm:J}). The reason is that the obstruction to reconstructing an ideal is annihilated by the Jacobian ideal in all orders, because the module obstruction of the points is orthogonal to the volume-preserving symmetries of the threefold.

\emph{A torus computes the local weights.} At an $A_{N-1}$ point $xy=z^N$ the punctual Hilbert scheme has isolated fixed points under a two-dimensional torus. A Calabi--Yau subtorus and flows of potential-preserving vector fields reduce the Behrend function at a fixed point to the Euler characteristic of the Milnor fiber of a weighted-homogeneous polynomial (Theorem~\ref{introthm:C}). At a node this polynomial is a cubic. At every fixed point it is a Fermat cubic $\sum_iL_i^3$ on $\sum_iL_i=0$, with one linear form for each addable cell of the opposite color of the Young diagram generated by the fixed point (Theorem~\ref{thm:fermat}). With $2m+2$ forms, the triangle, the Segre cubic threefold and the cubic fivefold with thirty-five nodes are the cases $m=1,2,3$. They first occur at the triangular cores of lengths $4$, $9$ and $16$ in the even sector and of lengths $2$, $6$ and $12$ in the odd sector.

\emph{A coset of the vanishing class has one critical manifold.} Near a section whose only singularity is a node, with vanishing class $\delta$, the sections $\sigma_{v+j\delta}$ of a coset differ by multiples of $\sigma_\delta$, which vanishes to first order along the preimage of the discriminant in the period cover. If $v\cdot\delta=1$, the deck involution of the cover exchanges $v+j\delta$ and $v+(1-j)\delta$, and the average $\sigma_{v+\delta/2}$ is the differential of a chain integral on $P$. Under the smoothness and transversality hypotheses of Theorem~\ref{introthm:G}, its critical manifold carries the Hodge loci of all classes $v+j\delta$ with $j\ne0,1$, each with multiplicity two, because the cover is branched along the discriminant; in the even sector the multiplicity is one. So the period side determines the predicted theta factors of the local series at a node, and the torus method computes finite ranges of the series for non-free hulls as well (Theorems~\ref{introthm:F} and~\ref{introthm:G}).

\emph{A class and its multiples have the same Hodge locus.} Hence the period series is a sum of contributions of primitive vectors, each repeated along its square multiples (Theorem~\ref{introthm:E}). On the sheaf side this is visible for the line bundles $\OO_T(lD)$ on a smooth section. At a node it predicts that all multiples $\pm l\delta$ of the vanishing class carry the same weight, and the Behrend-weighted local series has exactly this form in all orders (Theorem~\ref{introthm:D}).

\subsection*{Main results}
Throughout, $X$ is a general quintic threefold, $P=|H|\cong\PP^4$ is the linear system of its hyperplane sections, $U\subset P$ is the open set of smooth sections and $\Delta=P\setminus U$ is the discriminant.

\begin{introthm}[Smooth hyperplane sections]\label{introthm:A}
For a flat section $v$ of the local system with fiber $H^2(T,\ZZ)$ over a simply connected open subset of $U$, the Hodge locus of $v$ is the critical locus of the chain integral $\Phi_v$, with its Hodge-theoretic scheme structure. Let $C$ be a connected component of a Hodge locus of norm $2m>0$ whose closure lies in $U$. Then the sheaves $i_*(L\otimes I_Z)$ with $T\in C$, $c_1(L)$ the corresponding class and $Z\subset T$ arbitrary contribute
\[
 \chi(C,\nu_C)\,q^me_\mu
\]
to $\eta^{55}h^{\mathrm{DT}}_1$, and $C$ contributes the same term to $\NN_X$ (Theorem~\ref{thm:smooth-sections}).
\end{introthm}

Theorem~\ref{introthm:A} contains the twisted-cubic comparison of Part~II as the case of an isolated nondegenerate critical point. Consequently $\eta^{55}h^{\mathrm{DT}}_1-\NN_X$ is supported on the discriminant and on the Hodge components that reach it.

\begin{introthm}[Point modifications]\label{introthm:B}
Let $T\in P$ and let $G$ be a torsion-free sheaf of rank one on $T$.
\begin{enumerate}
\item If $Z\subset T$ is zero-dimensional, $G$ is locally free along $Z$ and $\OO_Z$ has finite projective dimension over $\OO_T$, then $\nu(i_*(I_ZG))=\nu(i_*G)$ (Theorem~\ref{thm:perfect}).
\item If $Z$ imposes independent conditions on $H^0(X,\OO_X(H))$, which forces $n=\length Z\le4$, then near $i_*I_{Z/T}$ the moduli space is a $\PP^{4-n}$-bundle over $\Hilb^n(X)$, and
\[
 \nu(i_*I_{Z/T})=(-1)^{4-n}\,\nu_{\Hilb^n(X)}(Z)
\]
(Theorem~\ref{thm:trivialhull}).
\end{enumerate}
\end{introthm}

\begin{introthm}[Behrend weights at $A_{N-1}$ points]\label{introthm:C}
Let $p$ be a fixed point of the punctual Hilbert scheme of $S_0=\{xy=z^N\}$ at the origin, under the two-dimensional torus preserving $S_0$. Its nonpositive invariant tangent directions admit explicit potential-preserving lifts in every length (Proposition~\ref{hyp:H}). Consequently
\[
 \nu_{\Hilb^k(\CC^3)}(p)=(-1)^{\dim T_p\Hilb^k(\CC^3)}\bigl(1-\chi(g_p^{-1}(1))\bigr),
\]
where $g_p$ is the residual of the potential $\tr X[Y,Z]$ on the remaining invariant tangent directions, a weighted-homogeneous polynomial with positive weights. For $N=2$ it is the cubic $\tr\,\delta X[\delta Y,\delta Z]$ on one weight space (Theorem~\ref{thm:local-formula}).
\end{introthm}

\begin{introthm}[The node]\label{introthm:D}
Let $D_k=(-1)^k\chi\bigl(\Hilb^k_0(\{xy=z^2\}),\nu_{\Hilb^k(\CC^3)}\bigr)$.
\begin{enumerate}
\item Let $S$ be a torus-fixed point of length $k$, and let $\kappa$ be the number of even cells minus the number of odd cells of the Young diagram generated by $S$. Then $(-1)^k\nu=\frac32\binom{2\kappa}{\kappa}-\frac12\,4^{\kappa}$, and
\[
 \sum_{k\ge0}D_kq^k=\prod_{m\ge1}(1-q^m)^{-2}\Bigl(1-\sum_{j\ge1}q^{j^2}\Bigr)
\]
(Corollary~\ref{cor:allnu} and Theorem~\ref{conj:node}). The weight is $1$ for $\kappa\le2$. The Segre cubic threefold ($\kappa=3$) gives $-2$, first at length nine. The cubic fivefold with thirty-five nodes ($\kappa=4$) gives $-23$, first at length sixteen (Theorem~\ref{thm:node} and Proposition~\ref{prop:node-sixteen}).
\item The vertical moduli with trivial hull of the K3 pencil of Part~II are relative Hilbert schemes (Hypothesis~\ref{hyp:I}, proved in Corollary~\ref{cor:hypI}), and its residue-zero identity, Part~II, (7.10), holds in all orders (Theorem~\ref{thm:pencil}).
\end{enumerate}
\end{introthm}

The topological series is $\prod(1-q^m)^{-2}\sum_{j\in\ZZ}\zeta^jq^{j^2}$ with $\zeta=e^{2\pi i/3}$ \cite{GNS}. Both series come from one refined identity: the sum of $(2+\zeta+\zeta^{-1})^{\kappa}q^{k}$ over all fixed points is $\prod(1-q^m)^{-2}\sum_{j\in\ZZ}\zeta^jq^{j^2}$ for every $\zeta$ (Proposition~\ref{prop:refined-node}). At $\zeta=e^{2\pi i/3}$ the base $2+\zeta+\zeta^{-1}$ equals $1$, while the Behrend weight is a binomial expression in $\kappa$. The topological series minus the Behrend-weighted series is $3\prod(1-q^m)^{-2}\sum_{j\ge1}q^{9j^2}$ in all orders. So the Behrend weights replace $\zeta^{3j}+\zeta^{-3j}=2$ by the value $-1$ that $\zeta^j+\zeta^{-j}$ takes for every other $j$.

\begin{introthm}[Square multiples]\label{introthm:E}
For every vector $v$ of the lattice and every $l\ge1$, the Hodge cycles of $v$ and $lv$ coincide as schemes. Consequently
\[
 \NN_X=n_0+\sum_{v\ \mathrm{primitive}}c(v)\sum_{l\ge1}q^{l^2m(v)}e_{l\mu(v)},
\]
where $c(v)$ is the contribution of the Hodge cycle of $v$ (Theorem~\ref{thm:squares}).
\end{introthm}

If \eqref{eq:intro-period} holds, the sheaf series has the same structure. On smooth sections this is visible: the hulls $\OO_T(lD)$, $l\ge1$, contribute the same number $\chi(C,\nu_C)$ at the exponents $l^2m$, as in the twisted-cubic sector $317\,206\,375\sum_{l\ge1}q^{17l^2/5}e_{2l}$ of Part~II. At a singular point the local series cannot be attributed to individual lattice vectors, and Theorem~\ref{introthm:E} only suggests what the Behrend weights must do.

The torus method of Theorem~\ref{introthm:C} also computes the local series at $A_2$ and $A_3$ points through $q^{13}$ and $q^{11}$ (Section~\ref{sec:higherA}), and Theorem~\ref{introthm:M} below determines them in all orders. For $A_2$ the Behrend-weighted series first exceeds the topological one at $q^{12}$, by $4$: two fixed points of length $12$ have the Igusa quartic as residual and Behrend value $3$ (Proposition~\ref{prop:igusa}). At $q^{13}$ the excess is $20$, and part of it occurs at an exponent whose lattice vectors are all primitive. So for $N\ge3$ the Behrend weights do not merely reweight the imprimitive terms of the theta series (Proposition~\ref{prop:A2A3}).

\begin{introthm}[Non-free hulls at a node]\label{introthm:F}
At a node, the hull of a sheaf whose class meets the vanishing class oddly is the odd module $\CC[[u,v]]^{\mathrm{odd}}$. Let $D^{\mathrm{odd}}_k$ be the Behrend-weighted count of its submodules of colength $k$, with the Behrend function of the one-leg Quot scheme of the threefold (Section~\ref{sec:odd}). Their nonpositive invariant directions admit exact potential-preserving lifts in every length (Proposition~\ref{hyp:Hodd}). At a fixed point whose Young diagram has $2\kappa'+1$ even addable cells, $(-1)^k\nu=\frac32\binom{2\kappa'+2}{\kappa'+1}-2^{2\kappa'+1}$, and
\[
 \sum_{k\ge0}D^{\mathrm{odd}}_kq^k=\prod_{m\ge1}(1-q^m)^{-2}\Bigl(1-2\sum_{n\ge1}q^{n(n+1)}\Bigr)
\]
(Corollary~\ref{cor:allnu} and Theorem~\ref{conj:oddnode}). The first corrections to the topological series come from fixed points of Segre type and, at $q^{12}$, from a point whose residual is a cubic in seven variables with $b_3=8$ and $\nu=-23$ (Theorem~\ref{thm:odd} and Proposition~\ref{prop:T2}).
\end{introthm}

The topological series of the odd module is $\prod(1-q^m)^{-2}\sum_{m\in\frac12+\ZZ}\zeta^mq^{m^2-1/4}=\prod(1-q^m)^{-2}(1-2q^2+q^6+q^{12}-2q^{20}+\cdots)$ in all orders, with $\zeta^m=e^{2\pi im/3}$ (Proposition~\ref{prop:refined-node}). In this theta expression, for $|m|\ge\frac32$ the weight $2\cos(2\pi m/3)$ of a pair $\pm m$ is $-2$ when $|m|\in\frac32+3\ZZ$ and $1$ otherwise. Theorem~\ref{introthm:F} replaces all these pair weights by $-2$, so the two series first differ at $q^6$.

\begin{introthm}[Cosets of the vanishing class]\label{introthm:G}
Let $T_0\in\Delta$ be a hyperplane section whose only singular point is a node, with vanishing class $\delta$, let $\tilde y_0\in\widetilde P$ lie over it, and let $v$ be a class with $v\cdot\delta=1$ that is Hodge at $\tilde y_0$. Assume that near $\tilde y_0$ the Hodge locus of $v$ is a submanifold of dimension $r\ge1$, transverse to the preimage of $\Delta$, along which $\sigma_v$ has constant excess rank (Hypothesis~\ref{hyp:S}). Let $\Delta_v\subset\Delta^\circ$ be the image of its intersection with the preimage of $\Delta$.
\begin{enumerate}
\item The class $v+\delta/2$ is invariant under the local monodromy, and $\Delta_v$ is a nondegenerate critical manifold of its chain integral.
\item For $j\ne0,1$ the Hodge locus of $v+j\delta$ near $\tilde y_0$ is a local complete intersection with reduced scheme the preimage of $\Delta_v$ and multiplicity two, and its excess bundle is the pullback of $\Omega_{\Delta_v}$. If $\Delta_v$ is compact, the pair $\{v+j\delta,v+(1-j)\delta\}$ contributes $2(-1)^{r-1}e(\Delta_v)$ to $\NN_X$ there.
\item If instead $v\cdot\delta=0$, then under the analogous Hypothesis~\ref{hyp:Sprime} the Hodge locus of $v+j\delta$, $j\ne0$, is the preimage of $\Delta_v$ with its reduced structure and the same excess bundle, and the pair $\{v\pm j\delta\}$ contributes $(-1)^{r-1}e(\Delta_v)$.
\end{enumerate}
\end{introthm}

On the sheaf side, under a local hypothesis of the kind of Theorem~\ref{introthm:B}(2) (Hypothesis~\ref{hyp:Iprime}), which we prove in the even case under Hypothesis~\ref{hyp:Sprime} (Corollary~\ref{cor:Iprime-even}) and in the odd case under Hypothesis~\ref{hyp:S} (Theorem~\ref{oddtrace:comparison}), the sheaves with hull of class $v$ on the sections of $\Delta_v$ contribute $(-1)^re(\Delta_v)$ times the coefficients of $\theta^{\mathrm{odd}}-1$, respectively $\theta^{\mathrm{even}}-1$. Here $\theta^{\mathrm{odd}}$ and $\theta^{\mathrm{even}}$ are the products of the two local series at a node with $\prod(1-q^m)^2$. So the period identity holds in these charges if and only if
\[
 \theta^{\mathrm{odd}}=1-2\sum_{n\ge1}q^{n(n+1)},\qquad \theta^{\mathrm{even}}=1-\sum_{j\ge1}q^{j^2},
\]
and by Theorems~\ref{introthm:F} and~\ref{introthm:D} both identities hold in all orders. So the comparison holds in all these charges (Theorem~\ref{thm:nodecomparison}). The topological weights would fail at $q^6$ and $q^9$.

The factor two in Theorem~\ref{introthm:G}(2) is the ramification of the period cover along the discriminant (Remark~\ref{rem:two}). For $v=0$, part~(3) is Proposition~\ref{prop:rootcycle}. There the excess bundle $E$ is the Nash cotangent bundle of $\Delta$, so the identity $\int_Xc_3(E)=-1075=-\int_PM(T)\,de$ reads as a Gauss--Bonnet formula for the discriminant, with Milnor numbers as local weights (Remark~\ref{rem:nash}). On the K3 pencil the analogue of part~(3) gives the term $108\,\Theta_+(q)$ of \eqref{eq:pencilreduction}, one $\Theta_+$ for each nodal fiber.

Conics give the cleanest instance. For each of the $609\,250$ conics $D\subset X$, its pencil has six sections with a node on the conic and $308$ with a node off it (Propositions~\ref{prop:conics} and~\ref{prop:general-conic-pencils}). Corollary~\ref{cor:conic-S-general} proves Hypotheses~\ref{hyp:S} and~\ref{hyp:Sprime} in this case, with $r=1$. The period correction is
\[
 308\sum_{j\ge1}q^{j^2}+12\sum_{n\ge1}q^{n(n+1)}
\]
above the exponent $\frac{12}5$ of the conic charge. Theorem~\ref{introthm:D} and Corollary~\ref{cor:Iprime-even} identify the even part $308\sum q^{j^2}$ with the sheaf correction in all orders; under Hypothesis~\ref{hyp:Iprime} for the odd hulls, which Theorem~\ref{thm:bw-odd-reduction} reduces to a condition on supports, Theorem~\ref{introthm:F} does the same for the odd part. The topological weights would replace $12q^6+308q^9+12q^{12}$ by $-6q^6-616q^9-6q^{12}$.

\begin{introthm}[Versality and conic Hodge loci]\label{introthm:H}
For a general quintic, every hyperplane section has only $A_1,A_2,A_3,A_4,D_4$ singularities, of total Milnor number at most four, and its hyperplane deformation map surjects onto the direct sum of the local $T^1$ spaces (Proposition~\ref{prop:simultaneous-versality}). Consequently
\[
 [q\,e_0]\NN_X=-1075=[q\,e_0](\eta^{55}h^{\mathrm{DT}}_1).
\]
In every conic pencil, the Hodge locus of the strict-transform class at an odd nodal section is one reduced smooth branch of the inverse image of the pencil, transverse to the ramification divisor. At an even nodal section the descended Hodge locus is the reduced pencil. Both Hodge sections have rank three (Proposition~\ref{prop:conic-Hodge} and Corollary~\ref{cor:conic-S-general}).
\end{introthm}

\begin{introthm}[The second neutral coefficient and the period series]\label{introthm:I}
Let $S_2\subset P$ be the closure of the locus of hyperplane sections with two nodes, $M(T)$ the total Milnor number and $s(T)$ the number of singular points of $T$.
\begin{enumerate}
\item The local Euler obstruction of $S_2$ is $\operatorname{Eu}_{S_2}(T)=\frac12(M(T)^2-3M(T))+s(T)$ at every section, and
\[
 [q^2e_0]\NN_X=\int_{S_2}\operatorname{Eu}_{S_2}\,de=109\,650=[q^2e_0]\bigl(\eta^{55}h^{\mathrm{DT}}_1\bigr)
\]
(Theorem~\ref{thm:q2e0}).
\item $\NN_X=\eta^{55}Z^{\mathrm{GSY}}$ (Theorem~\ref{thm:periodseries}). Consequently $h^{\mathrm{DT}}_1=Z^{\mathrm{GSY}}$ if and only if the period identity \eqref{eq:intro-period} holds.
\end{enumerate}
\end{introthm}

The norm-four Hodge classes of the zero coset lie in vanishing lattices (Proposition~\ref{prop:smallnorm}). At points of type $A_3$, $A_4$ and $D_4$, two orthogonal roots vanish at the same point. There Solomon's theorem identifies the leading terms of the Hodge section with the directional derivatives of the basic invariants. These derivatives cut out the sheets of the two-node surface as a reduced complete intersection, so the excess bundle is the Nash cotangent bundle of $S_2$. The local Euler obstructions come from complex links. A double point computation on $\operatorname{Bl}_\Delta(X\times X)$ gives the same number, $\frac12(35\cdot6150+5\cdot1500-3450)$, independently of Part~II. The period series is then fixed by the uniqueness theorem of Part~II, Theorem~15.3. The required data are three neutral coefficients, the conic coefficient $-1\,218\,500$, and five vanishing coefficients; three of the latter come from a Riemann--Roch--Clifford argument. As a check, the coefficient at $q^{17/5}e_2$, not used in the proof, is the sum of the contributions of the twisted cubics, the conic cosets and the pairs of lines.

The support and incidence calculations separate two parts of the remaining sheaf comparison. Every Artinian deformation of a rank-one torsion-free sheaf on a normal hyperplane section has a unique flat Cartier annihilator support (Lemma~\ref{lem:artinian-support}). For the incidence scheme $I_k=\{(Z,T):Z\subset T\in|H|,\ \length Z=k\}$, simultaneous versality gives
\[
 \nu_{I_k}(Z,T)=(-1)^{4-k}\nu_{\Hilb^k(X)}(Z)
\]
in every length (Corollary~\ref{cor:quintic-incidence-all-lengths}). This is the desired weight on incidence. Identifying it with the weight on the full sheaf moduli is a further assertion, because a local nodal module can deform without a flat free hull (Proposition~\ref{prop:nodal-no-flat-hull}). Nevertheless the two germs coincide.

\begin{introthm}[Incidence comparison]\label{introthm:J}
For every hyperplane section $T$ of a general quintic and every finite $Z\subset T$, of any length $k$, the morphism $I_k\to M$, $(Z,T)\mapsto i_*I_{Z/T}$, is an isomorphism of germs at $(Z,T)$. Consequently
\[
 \nu_M(i_*I_{Z/T})=(-1)^{4-k}\,\nu_{\Hilb^k(X)}(Z),
\]
and Hypothesis~\ref{hyp:Iprime} holds for the trivial hulls (Corollary~\ref{cor:incidence-iso}). On the K3 pencil the same argument proves Hypothesis~\ref{hyp:I} for every $N$ (Corollary~\ref{cor:hypI}).
\end{introthm}

At first order the proof combines Serre duality with simultaneous versality. The obstruction to extending the pair $\OO_X(-H)\to I_{Z/X}$ along a first-order deformation of the sheaf pairs to zero with every class of $\Ext^1_X(\OO_X(-H),i_*I_{Z/T})$, because each such class comes from a hyperplane or from the Jacobian ideal of $T$ (Theorem~\ref{thm:tangent}). In higher order the obstruction to reconstructing the ideal is the obstruction to lifting the inclusion into the structure sheaf of the deformed section. Through a mapping cone it becomes the obstruction to deforming the module $\OO_Z$ on the threefold, which is the gradient of the potential $\tr X[Y,Z]$ at a lifted point. So it is orthogonal to every divergence-free vector field, because such a field lifts to a potential-preserving derivation of the free algebra. At a simple singularity these fields generate the Jacobian ideal, and Serre duality and versality then remove the obstruction (Proposition~\ref{prop:jacobian-all-orders} and Theorem~\ref{thm:allorders}).

The same mechanism handles an invertible hull $L$ whose Hodge locus $P_c$ is smooth and versal for the singular points of $T$. The obstruction to extending $L$ along a deformation of the sheaf is the sum of the local hull obstructions. So it lies in the conormal space of the equisingular stratum, while the Hessian of the chain integral of $c$ takes values in the annihilator of $T_TP_c$. Versality makes these two spaces meet only in zero, and the sheaf moduli are the relative incidence scheme over $P_c$ (Theorem~\ref{thm:invertible-hulls} and Figure~\ref{fig:moving-hull}). In particular Hypothesis~\ref{hyp:Iprime} holds in the even sector wherever Hypothesis~\ref{hyp:Sprime} does (Corollary~\ref{cor:Iprime-even}).

At the higher ADE points the period side of the local series can be computed in all orders. For a type $Y\in\{A_1,A_2,A_3,A_4,D_4\}$ and a stratum $S_{Y'}$ of its versal base, let $\operatorname{Eu}_{\overline S_{Y'}}(0)$ be the local Euler obstruction of its closure, and let $\widetilde M_{Y'}(q)$ be the theta series of the root lattice of $Y'$, weighted by the $j$-multiplicities of the leading-term ideals of the Hodge sections and divided by the order of the Weyl group.

\begin{introthm}[The period side at ADE points]\label{introthm:K}
Assume that the distinguished varieties of the Hodge loci of vanishing classes are the stratum closures, with these $j$-multiplicities and with the Nash cotangent bundles as excess bundles (Hypothesis~\ref{hyp:D}). This holds for multiples of roots and of norm-four vectors and over the open strata (Proposition~\ref{prop:Dproved}). Then the vanishing-lattice classes contribute $\int_P\prod_{p\in\operatorname{Sing}T}\theta^{\mathrm{per}}_{Y_p}\,de(T)$ to the zero coset of $\NN_X$, where
\[
 \theta^{\mathrm{per}}_Y=\sum_{Y'}(-1)^{\rk Y'}\operatorname{Eu}_{\overline S_{Y'}}(0)\,\widetilde M_{Y'}(q)
\]
(Theorem~\ref{thm:periodlocal}). For example $\theta^{\mathrm{per}}_{A_1}=1-\sum_{j\ge1}q^{j^2}$ and $\theta^{\mathrm{per}}_{A_2}=\frac13(2+\vartheta_{A_2})-4\sum_{j\ge1}q^{j^2}$, with $\vartheta_{A_2}$ the theta series of the $A_2$ root lattice. These series agree with every computed coefficient of the Behrend-weighted local series: at $A_1$ in all orders, at $A_2$ through $q^{13}$, including the Igusa corrections, and at $A_3$ through $q^{11}$. They agree with the topological series of Gyenge--N\'emethi--Szendr\H oi and Nakajima through $q^8,q^{11},q^{12},q^{14},q^{12}$ for $A_1,\dots,A_4,D_4$, and they predict the first deviations of the Behrend-weighted series (Proposition~\ref{prop:compare}).
\end{introthm}

At points of type $A_{N-1}$ Hypothesis~\ref{hyp:D} is not needed. In suitable coordinates the Lagrangians of the vanishing classes at a section are products of weighted homogeneous standard Lagrangians, one for each singular point (Theorem~\ref{thm:bw-normalform}). So their local indices depend only on the types of the singular points and are multiplicative (Corollary~\ref{cor:bw-multiplicative}). For type $A_{N-1}$ the standard Lagrangians have generating families, and their local indices are M\"obius sums over set partitions (Theorem~\ref{thm:bw-AN-indices}). In particular the period side of the local series at a point of type $A_{N-1}$ is, in all orders,
\[
 \theta^{\mathrm{Lag}}_{A_{N-1}}=\frac1{N+1}[t^N]\exp\Bigl((N+1)\sum_{k\ge1}(-1)^{k-1}\vartheta_{A_{k-1}}(q)\frac{t^k}k\Bigr),
\]
with $\vartheta_{A_{k-1}}$ the theta series of the root lattice $A_{k-1}$; it agrees with $\theta^{\mathrm{per}}_{A_{N-1}}$ in the range of Proposition~\ref{prop:compare}.

Under Hypothesis~\ref{hyp:D}, and by Theorem~\ref{introthm:J}, the zero-coset comparison of trivial-hull sheaves with vanishing-lattice classes reduces to the identities $\theta^{\mathrm{sh}}_Y=\theta^{\mathrm{per}}_Y$, where $\theta^{\mathrm{sh}}_Y$ is the Behrend-weighted local series at a point of type $Y$ multiplied by $\prod_m(1-q^m)^{\mu(Y)+1}$ (Theorem~\ref{thm:assembly}). Through $q^4$ both sides equal the topological series (Corollary~\ref{cor:assembly}). For lines, Hypotheses~\ref{hyp:S} and~\ref{hyp:Sprime} hold at every nodal section (Proposition~\ref{prop:lines-nodal}).

The comparison can be organized so that none of these hypotheses enters the logic. Both sides of \eqref{eq:intro-period} are Euler integrals over $P$ of constructible functions. On the sheaf side this is the pushforward $f^{\mathrm{sh}}$ of the Behrend function along the support map. On the period side it is the function $f^{\mathrm{per}}$ whose characteristic cycle is the conic limit of the Lagrangian cycles traced out in $T^*P$ by the Hodge sections.

\begin{introthm}[Structural reduction]\label{introthm:L}
\begin{enumerate}
\item $\NN_X=\int_Pf^{\mathrm{per}}\,de$ and $\eta^{55}h^{\mathrm{DT}}_1=\int_Pf^{\mathrm{sh}}\,de$, and the two functions agree off $\Delta$. Hence the difference $\eta^{55}h^{\mathrm{DT}}_1-\NN_X$ is the Euler integral of $f^{\mathrm{sh}}-f^{\mathrm{per}}$ over $\Delta$ (Theorems~\ref{thm:bw-period} and~\ref{thm:bw-reduction}).
\item For every hyperplane section $T\in P$, every invertible sheaf $L$ on $T$ and every finite $Z\subset T$ avoiding the singular points, the moduli space near $i_*(L\otimes I_Z)$ is $\Crit\Phi_c\times_B\Hilb^n(\mathcal T_B/B)$, where $c=c_1(\rho^*L)$ and $\Phi_c$ is a single-valued chain integral on a ball $B$ around $T$ (Theorem~\ref{thm:bw-cartier}).
\item The period identity, and hence the prediction, follows from a pointwise identity at each singular hyperplane section $T\in\Delta$ and each reflexive hull $R$. It says that the Behrend-weighted count of the punctual submodules of $R$ at the singular points, multiplied by $\prod_m(1-q^m)^{\mu_T+s_T}$, equals the sum over the complete submodules $\rho_*N_\lambda$ of the local indices of the Lagrangians of their exceptional classes (Conjecture~\ref{conj:bwmc} and Proposition~\ref{prop:bw-equivalent}). Theorem~\ref{r27:all-A-hulls} proves this identity for every hull in every length when the singular points of $T$ have type $A$, including arbitrary Hodge loci. For a very general quintic, the remaining sections form the finite set $\Delta_{D_4}$ and carry only the hulls $\OO_T(l)$ (Corollary~\ref{cor:generic-strata}). Hence the integral identity $\theta^{\mathrm{sh}}_{D_4}=\theta^{\mathrm{Lag}}_{D_4}$ suffices for the prediction (Theorem~\ref{thm:bw-status}). Theorem~\ref{thm:r26-D4-period} determines its period side in every charge, and Theorem~\ref{introthm:N} proves it.
\end{enumerate}
\end{introthm}

The complete submodules are indexed by the Weyl orbits of exceptional classes through the Lipman correspondence between complete ideals and antinef cycles, with colength $\frac12(|\lambda|^2-|\omega_0|^2)$ (Lemma~\ref{lem:bw-lipman}). In the unweighted setting the analogous identity is the formula of Gyenge, N\'emethi and Szendr\H oi and of Nakajima. For type $A$ supports, the smooth MCM model and the shifted-color character identity below prove the weighted comparison directly. The remaining integral comparison is the local $D_4$ identity (Section~\ref{sec:bw-wall}), which Section~\ref{sec:D4} proves.

At points of type $A_{N-1}$ the torus of Theorem~\ref{introthm:C} proves the local identities. For $v$ in the root lattice $Q_N=\{v\in\ZZ^N:\sum_iv_i=0\}$ put
\[
 w_N(v)=\frac1{(N+1)!}\sum_{\mathcal Q}\mu(\hat0,\mathcal Q)\,(N+1)^{|\mathcal Q|},
\]
the sum over the set partitions $\mathcal Q$ of $\{1,\dots,N\}$ on whose blocks the entries of $v$ add up to zero, with $\mu$ the M\"obius function of the partition lattice. This is the local index of the Lagrangian of $v$, divided among the vectors of its Weyl orbit (Theorem~\ref{thm:bw-AN-indices}).

\begin{introthm}[Points of type $A$]\label{introthm:M}
Let $N\ge2$, $S_0=\{xy=z^N\}$ and $D^{(N)}_k=(-1)^k\chi\bigl(\Hilb^k_0(S_0),\nu_{\Hilb^k(\CC^3)}\bigr)$.
\begin{enumerate}
\item At every torus-fixed point $p_S$ of $\Hilb^k_0(S_0)$, $(-1)^k\nu_{\Hilb^k(\CC^3)}(p_S)$ is the sum of $w_N$ over the weights of a tensor product of exterior powers of $\CC^N$ attached to $S$. It is also $(-1)^{N+1}$ times the Behrend function of the critical locus of an explicit polynomial $\widehat G_S$, the generating function of the vanishing Lagrangians (Theorem~\ref{thm:bw-AN-sheaf}).
\item Consequently, in all orders,
\[
 \sum_{k\ge0}D^{(N)}_kq^k=\prod_{m\ge1}(1-q^m)^{-N}\sum_{v\in Q_N}w_N(v)\,q^{|v|^2/2},
\]
and $\theta^{\mathrm{sh}}_{A_{N-1}}=\theta^{\mathrm{Lag}}_{A_{N-1}}$ (Corollary~\ref{cor:bw-AN-series}).
\item At every hyperplane section whose singular points have type $A$, Conjecture~\ref{conj:bwmc} holds in all orders for every invertible hull whose Hodge locus is smooth and versal (Theorem~\ref{thm:bw-Ahulls}). For a very general quintic, $\operatorname{CC}(f^{\mathrm{sh}}-f^{\mathrm{per}})$ has no component along the closures of the strata of the discriminant other than the finitely many sections with a point of type $D_4$ (Corollary~\ref{cor:bw-Astrata}).
\end{enumerate}
\end{introthm}

The formula in (2) is the Behrend-weighted counterpart of the formula of Gyenge, N\'emethi and Szendr\H oi and of Nakajima, in which the vector $v$ carries the weight $\zeta^{\operatorname{ht}(v)}$, $\zeta=e^{2\pi i/(N+1)}$, in place of $w_N(v)$. For $N=2$ it is Theorem~\ref{introthm:D}(1). The proof of (1) has three steps. The Calabi--Yau subtorus $\CC^*_0$ preserves the potential $\tr X[Y,Z]$, so it localizes the Behrend function to its fixed locus. The fixed ideals are graded, and near $p_S$ they are chains of divisors on a curve $s=\varphi(z)$ in the quotient plane $\CC^3/\!\!/\CC^*_0=\operatorname{Spec}\CC[xy,z]$, whose successive quotients divide $\varphi$. Finally, $\varphi$ determines, up to a smooth factor, a monic polynomial of degree $N$, and the conditions on these chains are the critical equations of $\widehat G_S$, by a trace identity for the divisors of a polynomial (Proposition~\ref{prop:bw-fixedlocus}). So the residuals of Theorem~\ref{introthm:C} never have to be computed.

At points of type $D_4$ the local identity is proved by a different route. Let $\mathsf Q_8\subset\mathrm{SL}_2$ be the quaternion group, the binary dihedral group of order $8$. Besides the ring itself, the indecomposable maximal Cohen--Macaulay modules over $\widehat\OO_{S,0}$, $S=\CC^2/\mathsf Q_8$, are $M_1,M_3,M_4$ of rank one and $M_2$ of rank two. For an ideal $G$ of finite colength let $m_i(G)$ be the multiplicity of $M_i$ in its minimal MCM approximation, and put $V_G=\bigotimes_iV_i^{\otimes m_i(G)}$, where $V_1$ is the vector and $V_3,V_4$ the half-spin representations of $\mathfrak{so}_8$, and $V_2=V(\omega_2)\oplus V(0)$ is the $29$-dimensional Kirillov--Reshetikhin module.

\begin{introthm}[Points of type $D_4$]\label{introthm:N}
Let $S=\{z^2=x^3+y^3\}$ and $D_n=(-1)^n\int_{\Hilb^n_0(S)}\nu_{\Hilb^n(\CC^3)}\,de$.
\begin{enumerate}
\item At every point $G\in\Hilb^n_0(S)$, $(-1)^n\nu_{\Hilb^n(\CC^3)}(G)=\langle w_{D_4},\ch V_G\rangle$, where $w_{D_4}$ is the local index per vector of Theorem~\ref{thm:r26-D4-period} (Theorem~\ref{r33:D4-main}).
\item Consequently, in all orders,
\[
 \sum_{n\ge0}D_nq^n=\prod_{m\ge1}(1-q^m)^{-5}\sum_{v\in\Lambda_{D_4}}w_{D_4}(v)\,q^{|v|^2/2},
\]
so $\theta^{\mathrm{sh}}_{D_4}=\theta^{\mathrm{Lag}}_{D_4}$, and the period identity \eqref{eq:intro-period} and the prediction $h^{\mathrm{DT}}_1=Z^{\mathrm{GSY}}$ hold (Corollary~\ref{r33:cor-period}).
\end{enumerate}
\end{introthm}

The proof has three steps. The MCM type of a punctual ideal is the framing of Nakajima's transversal slice to its stratum, so Nakajima's character identity reduces (2) to (1). The local models are modules of matrix lines $y=Ax+B$, $z=\Gamma x+\Delta$ on the semi-universal $D_4$ surface, with $A$ diagonal with entries $0,1,-1$; they form the relative critical locus of an explicit potential $\mathcal W$ in the path algebra of a quiver with three vertices. Pairing the punctured determinant with the global two-forms by residues along the three branches of the $D_4$ curve, the gluing obstruction of the moduli space becomes the base derivative of $\tr\mathcal W$, so the moduli space near the sheaf is $\Crit\tr\mathcal W$ up to a smooth factor. Torus localization over the summands, and a recursion that splits each rank-two block into two lines, then evaluate the Behrend function. For example, at the ideal of the elements of weight at least $7$ for the weights $(2,2,3)$, of length $13$, the normalized value $(-1)^{13}\nu$ is $8$.

\begin{figure}[!htb]
\centering
\begin{tikzpicture}[font=\footnotesize,>=Stealth,line cap=round,line join=round,
  box/.style={rounded corners=4pt,inner sep=5pt,align=center,line width=.7pt,execute at begin node={\hyphenpenalty=10000\exhyphenpenalty=10000\centering}},
  done/.style={box,draw=qiTeal!80!black,fill=qiTeal!8},
  goal/.style={box,draw=qiInk!80,fill=qiInk!5},
  conj/.style={box,draw=qiBlue!85!black,fill=qiBlue!9},
  open/.style={box,draw=qiAmber!85!black,fill=qiAmber!8,dashed},
  arr/.style={->,line width=.8pt,qiInk!75}]
 \node[done,text width=6.3cm,minimum height=1.45cm] (p2) at (-3.45,0) {\textbf{Part II}: $h^{\mathrm{DT}}_1$ is modular\\ if and only if $h^{\mathrm{DT}}_1=Z^{\mathrm{GSY}}$;\\ $\tau\mapsto-1/\tau$ reduces to the period identity};
 \node[done,text width=6.3cm,minimum height=1.45cm] (ps) at (3.45,0) {\textbf{Period series}: $\NN_X=\eta^{55}Z^{\mathrm{GSY}}$\\ (Theorem~\ref{introthm:I})};
 \node[goal,text width=9.6cm] (pi) at (0,-1.75) {\textbf{Period identity} $\eta^{55}h^{\mathrm{DT}}_1=\NN_X$, equivalent to the prediction};
 \node[done,text width=9.6cm] (ei) at (0,-3.05) {\textbf{Euler integrals over $P$}: the difference is $\int_\Delta(f^{\mathrm{sh}}-f^{\mathrm{per}})\,de$\\ (Theorem~\ref{introthm:L})};
 \node[conj,text width=9.6cm] (bw) at (0,-4.5) {\textbf{Behrend-weighted McKay correspondence}\\ at every singular hyperplane section (Conjecture~\ref{conj:bwmc})};
 \node[done,text width=6.3cm,anchor=north] (pr) at (-3.45,-5.6) {\textbf{Proved}\\[3pt]
  \begin{minipage}{6.2cm}\raggedright
  \textbullet\ constant terms, for every hull at every section of a very general quintic (Corollary~\ref{cor:bw-leading-all})\\[3pt]
  \textbullet\ all nodal hulls, including singular Hodge loci and coupled multiple nodes (Theorem~\ref{r27:all-nodal-hulls})\\[3pt]
  \textbullet\ for a very general quintic: no component of $\operatorname{CC}(f^{\mathrm{sh}}-f^{\mathrm{per}})$ along the strata other than $\Delta_{D_4}$ (Corollaries~\ref{cor:generic-strata} and~\ref{cor:bw-Astrata})\\[3pt]
  \textbullet\ the $D_4$ period formula and the local comparison modulo seven in every degree (Theorem~\ref{thm:r26-D4-period}, Corollary~\ref{cor:r26-D4-local-modseven})\\[3pt]
  \textbullet\ vanishing-lattice local indices multiply over the singular points (Theorem~\ref{thm:bw-normalform})\\[3pt]
  \textbullet\ points of type $A$: every hull and every length, including non-free hulls and arbitrary Hodge germs (Theorem~\ref{r27:all-A-hulls})
  \end{minipage}};
 \node[done,text width=6.3cm,anchor=north] (op) at (3.45,-5.6) {\textbf{Proved at points of type $D_4$}\\[3pt]
  \begin{minipage}{6.2cm}\raggedright
  The integral identity
  \[
    \theta^{\mathrm{sh}}_{D_4}=\theta^{\mathrm{Lag}}_{D_4}
  \]
  in every length (Theorem~\ref{introthm:N}, Section~\ref{sec:D4}). For a very general quintic this is the last local input of the period identity (Corollary~\ref{r33:cor-period}).
  \end{minipage}};
 \draw[arr] (p2.south)--(p2.south |- pi.north);
 \draw[arr] (ps.south)--(ps.south |- pi.north);
 \draw[arr] (ei.north)--(pi.south);
 \draw[arr] (bw.north)--(ei.south);
 \draw[arr] (pr.north)--(pr.north |- bw.south);
 \draw[arr] (op.north)--(op.north |- bw.south);
\end{tikzpicture}
\caption{The logic of the proof. Arrows lead from ingredients to the statements they serve: the two boxes at the top make the period identity equivalent to the prediction, and the chain below reduces the period identity to Conjecture~\ref{conj:bwmc}. Teal boxes are proved. The blue box is Conjecture~\ref{conj:bwmc}; for a very general quintic the two boxes below it prove it at every section, which proves the period identity (Theorem~\ref{thm:bw-status} and Corollary~\ref{r33:cor-period}).}
\label{fig:roadmap}
\end{figure}
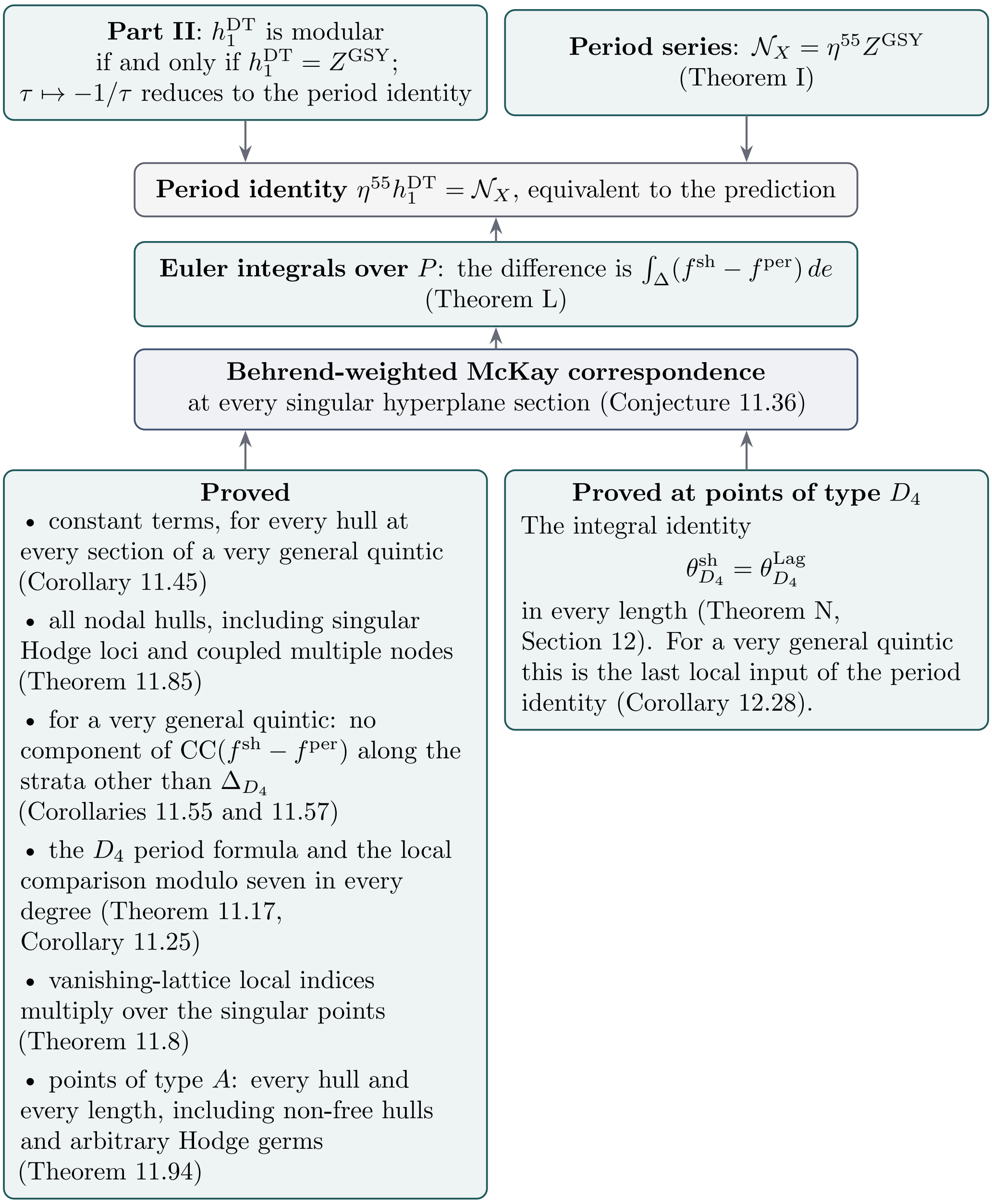

The local nodal series are known in all orders, in both sectors, and the period side is known in every charge (Theorem~\ref{introthm:I}). Theorem~\ref{r27:all-A-hulls} proves the local Behrend--McKay correspondence for every hull at every section whose singularities have type $A$, including arbitrary Hodge loci. For a very general quintic the remaining sections, those with a point of type $D_4$, carry only the hulls $\OO_T(l)$ (Corollary~\ref{cor:generic-strata}). Consequently the period identity \eqref{eq:intro-period}, and hence the prediction, follows from the single integral local identity $\theta^{\mathrm{sh}}_{D_4}=\theta^{\mathrm{Lag}}_{D_4}$ (Theorem~\ref{thm:bw-status}). Its period side is given in every charge by Theorem~\ref{thm:r26-D4-period}, and Theorem~\ref{introthm:N} proves it. Figure~\ref{fig:roadmap} summarizes the proof.

\subsection*{Context}
The nodal contribution in Theorem~\ref{introthm:D} was conjectured by Bouchard, Creutzig, Diaconescu, Doran, Quigley and Sheshmani from heterotic/type IIA duality, by identifying charges related by the reflection in the vanishing class \cite[\S4.2]{BCDDQS}. In the earlier work of Gholampour and Sheshmani on K3 fibrations the same nodal term appears as $216\,\tilde\chi(M_0,M)$, left unevaluated \cite[Example~3.26]{GS}. The Euler characteristics of Hilbert schemes of points on surfaces with simple singularities were determined by Toda in type $A$ and by Gyenge, N\'emethi and Szendr\H{o}i, and in general by Nakajima \cite{Toda,GNS,Nakajima}. Jelisiejew, Kool and Schmiermann proved that the Behrend function of $\Hilb^n(\CC^3)$ is not constant \cite{JKS}. Jiang gave a proof through local monodromy and found ideals of lengths $9$ and $12$ at which it is not $\pm1$, among them $\fm^3+(xy-z^2)$ with value $2$ \cite{Jiang}. Theorem~\ref{introthm:C} gives an independent route to this value. Behrend's theorem identifies Donaldson--Thomas invariants with Behrend-weighted Euler characteristics \cite{Behrend27}, and Behrend and Fantechi computed the Behrend function at the torus-fixed points of $\Hilb^n(\CC^3)$ \cite{BF08}. The scheme-theoretic description of Hodge loci goes back to Bloch's semiregularity \cite{Bloch}. The period series uses Garc\'ia's theta classes on period domains \cite{GarciaQuinticPeriod}, and Theorem~\ref{introthm:E} is the analogue for these classes of the fact that a lattice vector and its multiples define the same Noether--Lefschetz divisor \cite{MPNL}. The local model for non-free hulls is the Donaldson--Thomas moduli space of ideal sheaves of curves in $\CC^3$ with one leg, as in the topological vertex \cite{MNOP}.

\introheading{Organization}
Section~\ref{sec:setting} recalls the series, the period series and the K3 pencil from Part~II. Section~\ref{sec:smooth} proves Theorem~\ref{introthm:A}. Section~\ref{sec:points} treats point modifications and proves Theorems~\ref{introthm:B} and~\ref{introthm:J}; Sections~\ref{sec:allorders} and~\ref{sec:invertiblehulls} compare the sheaf moduli with incidence schemes in all orders, for trivial and for invertible hulls. Section~\ref{sec:local} proves the local formula of Theorem~\ref{introthm:C}, and Section~\ref{sec:node} applies it at a node, to locally free and to non-free hulls. It classifies the residual at every nodal fixed point and proves both nodal series in all orders (Section~\ref{sec:allresiduals}). Its last two subsections record the computations at $A_2$ and $A_3$ points and organize the fixed points at $A_{N-1}$ points by colored diagrams. Section~\ref{sec:pencil} deduces the statements on the K3 pencil. Section~\ref{sec:squares} proves Theorem~\ref{introthm:E}, studies the period side along the nodal stratum, proves simultaneous versality, Theorem~\ref{introthm:G} and the comparison at a node, and treats conics and lines. Section~\ref{sec:q2} proves Theorem~\ref{introthm:I}. Section~\ref{sec:periodADE} computes the period side at the higher ADE points and proves Theorem~\ref{introthm:K}. Section~\ref{sec:bwmc} proves Theorems~\ref{introthm:L} and~\ref{introthm:M}, gives the normal form of the vanishing Lagrangians and the local indices at $A_{N-1}$ points, treats the hulls that are non-free at points of type $A_n$, determines the generic class groups on all strata of the discriminant, and treats the hulls along the tangency loci. Section~\ref{sec:D4} proves Theorem~\ref{introthm:N}, the correspondence at points of type $D_4$, and with it the period identity. Section~\ref{sec:open} summarizes the proof and records questions beyond it. Appendix~\ref{app:code} describes the computations and their certificates.

\subsection*{Acknowledgements}
The author thanks Amin Gholampour, and his coauthors Vincent Bouchard, Thomas Creutzig, Duiliu-Emanuel Diaconescu, Charles Doran and Callum Quigley, with whom the nodal contribution of Section~\ref{sec:pencil} was first formulated. The author acknowledges support by grants from Beijing Institute of Mathematical Sciences and Applications (BIMSA), the Beijing NSF BJNSF-IS24005, and the China National Science Foundation (NSFC) NSFC-RFIS program W2432008. He would also like to thank China's National Program of Overseas High Level Talent for generous support. Finally, he would like to thank the NSF AI Institute for Artificial Intelligence and Fundamental Interactions at Massachusetts Institute of Technology (MIT) which is funded by the US NSF grant under Cooperative Agreement PHY-2019786.
\section{The series, the period series and the K3 pencil}\label{sec:setting}
Roughly speaking, this section recalls from Part~II what is to be compared. On one side is the generating series of Donaldson--Thomas invariants of rank-one sheaves on hyperplane sections, multiplied by $\eta^{55}$ to remove the points on smooth sections. On the other side is a weight-$26$ series built from the Hodge loci of the hyperplane family. We also recall the K3 pencil, on which the same comparison is the Noether--Lefschetz description of the fiber counts.

\subsection{Sheaves in the hyperplane class}
Let $X\subset\PP^4$ be a general quintic threefold with hyperplane class $H$, let $P=|H|\cong\PP^4$ be the linear system of hyperplane sections, whose members $T=X\cap\Lambda$ we call \emph{sections}, and let $\pi:\mathcal T\to P$ be the universal hyperplane section. For a general quintic every section $T\in P$ is normal with at worst ADE singularities, of types $A_1,\dots,A_4$ and $D_4$ (Part~II, proof of Proposition~14.2). Let $U\subset P$ be the open set of smooth sections and $\Delta=P\setminus U$ the discriminant.

A pure sheaf of character $v=(0,H,\beta,n)$ is $F=i_*G$ for a section $i:T\hookrightarrow X$ and a torsion-free sheaf $G$ of rank one on $T$ (Part~I, Proposition~2.9). It is stable, its moduli space $M_X(v)$ is projective with a symmetric obstruction theory, and
\[
 \Omega_X(v)=\deg[M_X(v)]^{\vir}=\chi\bigl(M_X(v),\nu_{M_X(v)}\bigr)
\]
by Behrend's theorem \cite[Theorem~4.18]{Behrend27}. The Behrend function $\nu_M$ depends only on the scheme $M$. For $q_1=-H\cdot\beta$ and $q_0=n+25/12$ put $\mu=q_1-5/2\bmod5$ and $x=q_1^2/10-q_0$. Then
\[
 h^{\mathrm{DT}}_{1,\mu}(\tau)=\sum_x\Omega_{1,\mu}(-x)\,q^x,\qquad q=e^{2\pi i\tau},
\]
as in Part~II, (1.1), where $\Omega_{1,\mu}(-x)$ is the invariant of any character in the twist orbit labeled by $(\mu,x)$.

Writing $G\subset G^{**}=:R$, the hull $R$ is a reflexive sheaf of rank one, a line bundle on the smooth locus of $T$, and $R/G$ is a quotient of finite length. On a smooth section $G=L\otimes I_Z$ with $L$ a line bundle and $Z$ zero-dimensional. The Euler numbers of the Hilbert schemes of a smooth section are
\[
 \sum_{n\ge0}e(T^{[n]})q^n=\prod_{j\ge1}(1-q^j)^{-55}
\]
by G\"ottsche's formula \cite{GottscheBetti}, since $e(T)=55$. This is why the sheaf series is multiplied by $\eta^{55}$.

\subsection{The period series}
For $T\in U$ the primitive cohomology $h^\perp\subset H^2(T,\ZZ)$ with the sign-reversed intersection form is a lattice $L$ of signature $(44,8)$. For $c\in H^2(T,\ZZ)$ write $a=h\cdot c$, $v=c-\tfrac a5h$, $m=-\tfrac12v^2$ and $\mu=-a\bmod5$. The Hodge condition on $c$ is the vanishing of its pairing with $H^{2,0}(T)$, a space of dimension $p_g(T)=4$.

Part~II, Proposition~14.2, constructs from the hyperplane family a period series
\[
 \NN_X(\tau)=\frac1d\int_{\widetilde P}\bar\phi^*\Theta_L^{(8)}(\tau)\ \in M_{26}(\rho_5).
\]
Here $\widetilde P\to P$ is a finite cover of degree $d$, branched along $\Delta$, on which the local monodromies are trivial, resolved to have normal crossing boundary. The extended period map is $\bar\phi:\widetilde P\to\Gamma\backslash\mathcal D$, and $\Theta_L^{(8)}$ is the degree-eight part of Garc\'ia's theta class \cite{GarciaQuinticPeriod}. For $m>0$ the coefficient of $q^me_\mu$ is the normalized intersection of the compact period cycle with the Hodge cycle of the vectors of norm $2m$ in the coset $\mu$. The constant term is the normalized degree of the top Chern class of the dual Hodge bundle.

At a section with ADE singularities, $\bar\phi$ records the Hodge structure of the minimal resolution. The vanishing lattice $R_T=\bigoplus_pR_p$, the direct sum of the root lattices of the singular points, then consists of Hodge classes.

\subsection{The period identity}
Part~II, Proposition~7.2 and Theorem~D, shows that
\begin{equation}\label{eq:period}
 \eta^{55}h^{\mathrm{DT}}_1=\NN_X
\end{equation}
implies the transformation law of $h^{\mathrm{DT}}_1$ under $\tau\mapsto-1/\tau$, and hence $h^{\mathrm{DT}}_1=Z^{\mathrm{GSY}}$. The following parts of \eqref{eq:period} are known.
\begin{enumerate}
\item The constant terms agree (Part~II, Proposition~14.1).
\item The sheaves whose hull is $\OO_T(k(C-h))$, for a twisted cubic $C\subset T$ and $k\ge1$, with arbitrary point modifications, contribute $317\,206\,375\sum_{k\ge1}q^{17k^2/5}e_{2k}$ to both sides (Part~II, Proposition~14.3).
\item The first neutral coefficients of the sheaf side are Euler integrals over the discriminant,
\begin{gather*}
 [q](\eta^{55}h^{\mathrm{DT}}_{1,0})=-\int_PM(T)\,de=-1075,\\
 [q^2](\eta^{55}h^{\mathrm{DT}}_{1,0})=\int_P\Bigl(\tfrac{M(T)^2-3M(T)}2+s(T)\Bigr)de=109\,650,
\end{gather*}
where $M(T)$ is the total Milnor number and $s(T)$ the number of singular points (Part~II, Proposition~14.4).
\item The first two neutral coefficients of the two sides agree (Corollary~\ref{cor:neutral-root-coefficient} and Theorem~\ref{thm:q2e0}).
\item The period series is $\NN_X=\eta^{55}Z^{\mathrm{GSY}}$ (Theorem~\ref{thm:periodseries}). So \eqref{eq:period} is equivalent to $h^{\mathrm{DT}}_1=Z^{\mathrm{GSY}}$.
\end{enumerate}

\subsection{The K3 pencil}\label{sec:pencilrecall}
Let $Q$ be a quartic threefold containing the quartic K3 surface $S$ of Part~I, and let $Y=\operatorname{Bl}_{C^*}Q\to\PP^1$ be the fibration of a very general pencil of hyperplane sections. Its fibers are quartic K3 surfaces; exactly $108$ of them are nodal, each with a single node. Part~II, Theorem~E, shows that the generating series $K^{\rm raw}_a$ of Donaldson--Thomas invariants of fiber sheaves in fiber degree $d\equiv a\pmod4$ equals $\widehat\Phi_a/\Delta$ for $a=1,2,3$. Here $\widehat\Phi\in M_{21/2}(\rho_4)$ is the Noether--Lefschetz form. In residue zero, Part~II, Corollary~7.6, gives
\begin{equation}\label{eq:pencilreduction}
 (K^{\rm per}-K^{\rm raw})_0=\frac{-1+108\,\Theta_+(q)}{\Delta(q)}-\mathcal I(q),\qquad
 \Theta_+(q)=\sum_{j\ge1}q^{j^2},
\end{equation}
where $\mathcal I(q)=\sum_{N\ge0}q^{N-1}\deg[M^{\rm id}_N]^{\vir}$ and $M^{\rm id}_N$ is the open and closed part of the vertical moduli whose sheaves have trivial hull on their fiber. Part~II computes $\deg[M^{\rm id}_N]^{\vir}$ for $N\le3$ and finds agreement. The right side of \eqref{eq:pencilreduction} vanishes exactly when $K^{\rm raw}_0$ is the Noether--Lefschetz series.
\section{Smooth hyperplane sections}\label{sec:smooth}
Roughly speaking, over the open set $U\subset P=|H|$ of smooth hyperplane sections the comparison is a statement about one scheme seen in two ways. The line bundles of a class $v$ deform exactly over the Hodge locus of $v$. On the quintic this locus is the critical locus of a function, the integral of the holomorphic three-form over a chain bounded by $v$, because the normal vector fields of a section are its holomorphic two-forms. The sheaf side weights a component of this critical locus by its Behrend function. The period side weights it by the localized top Chern class of the cotangent bundle with respect to the differential of the function, which by Behrend's theorem is the same number when the component is compact.

\subsection{Chain integrals}
Let $\Omega$ be a nowhere vanishing holomorphic three-form on $X$. For $T\in U$ we have $p_g(T)=4$, $q(T)=0$ and $K_T=\OO_T(1)$. Adjunction gives an isomorphism
\begin{equation}\label{eq:H20}
 T_TP=H^0(N_{T/X})\xrightarrow{\ \sim\ }H^0(K_T)=H^{2,0}(T),\qquad w\longmapsto\omega_w=\iota_w\Omega|_T .
\end{equation}
Here $H^0(X,\OO_X(1))\to H^0(T,\OO_T(1))$ is onto with kernel spanned by the equation of $T$, since $H^1(\OO_X)=0$.

\begin{figure}[!htb]
\centering
\begin{tikzpicture}[x=1cm,y=1cm,font=\footnotesize,>=Stealth,line cap=round,line join=round]
 \path[fill=qiBlue!5,draw=qiBlue!40] (0,0.2) .. controls (1.5,-0.15) and (5.6,-0.1) .. (7.25,0.35) .. controls (7.85,1.6) and (7.8,3.0) .. (7.05,3.95) .. controls (5.0,4.35) and (2.0,4.35) .. (0.3,3.95) .. controls (-0.35,2.8) and (-0.35,1.2) .. cycle;
 \node[text=qiBlue!75!black] at (6.75,0.6) {$X$};
 \fill[qiTeal!16] (2.65,1.278) -- (3.05,2.9) arc[start angle=180,end angle=360,x radius=.75,y radius=.25] -- (4.15,1.278) arc[start angle=0,end angle=-180,x radius=.75,y radius=.25] -- cycle;
 \draw[qiInk,line width=1.3pt] (0.2,1.1) -- (7.4,1.5);
 \draw[qiInk,line width=1.3pt] (0.2,2.7) -- (7.4,3.1);
 \node[text=qiInk,anchor=east] at (0.15,1.1) {$T_0$};
 \node[text=qiInk,anchor=east] at (0.15,2.7) {$T$};
 \foreach \x in {0.9,1.7,5.5,6.3}
  \draw[->,qiAmber!90!black,line width=.8pt] (\x,{1.1+0.0556*(\x-0.2)+0.07}) -- (\x,{2.7+0.0556*(\x-0.2)-0.09});
 \node[text=qiAmber!85!black,anchor=west] at (1.72,1.95) {$w$};
 \draw[qiTeal!80!black,line width=.6pt] (2.65,1.278) -- (3.05,2.9) (4.15,1.278) -- (4.55,2.9);
 \draw[qiTeal!80!black,line width=1.1pt] (3.4,1.278) ellipse[x radius=.75,y radius=.25];
 \draw[qiTeal!80!black,line width=1.1pt] (3.8,2.9) ellipse[x radius=.75,y radius=.25];
 \node[text=qiTeal!80!black] at (3.4,0.8) {$\gamma_{T_0}$};
 \node[text=qiTeal!80!black] at (3.8,3.42) {$\gamma_T$};
 \node[text=qiTeal!80!black] at (3.6,2.08) {$\Gamma_T$};
 \node[draw=qiInk!25,fill=qiInk!3,rounded corners=5pt,inner sep=7pt,align=left,font=\small,anchor=west] at (8.0,2.05) {%
   $\displaystyle\Phi_v(T)=\int_{\Gamma_T}\Omega$\\[9pt]
   $\displaystyle d\Phi_v(w)=\int_{\gamma_T}\iota_w\Omega$\\[9pt]
   $\Crit\Phi_v=$ Hodge locus of $v$};
\end{tikzpicture}
\caption{The chain integral $\Phi_v$ of Lemma~\ref{lem:dPhi}, schematically. A normal vector field $w$ moves the section $T_0$ to nearby sections $T$, and transporting a two-cycle $\gamma_{T_0}$ that represents $v$ sweeps out a three-chain $\Gamma_T$ in $X$. The derivative of $\Phi_v$ along $w$ is the integral over $\gamma_T$ of the two-form $\iota_w\Omega|_T$. By \eqref{eq:H20} these two-forms are all of $H^{2,0}(T)$, so $T$ is a critical point of $\Phi_v$ exactly when $v$ is of type $(1,1)$ on $T$.}
\label{fig:chain-integral}
\end{figure}
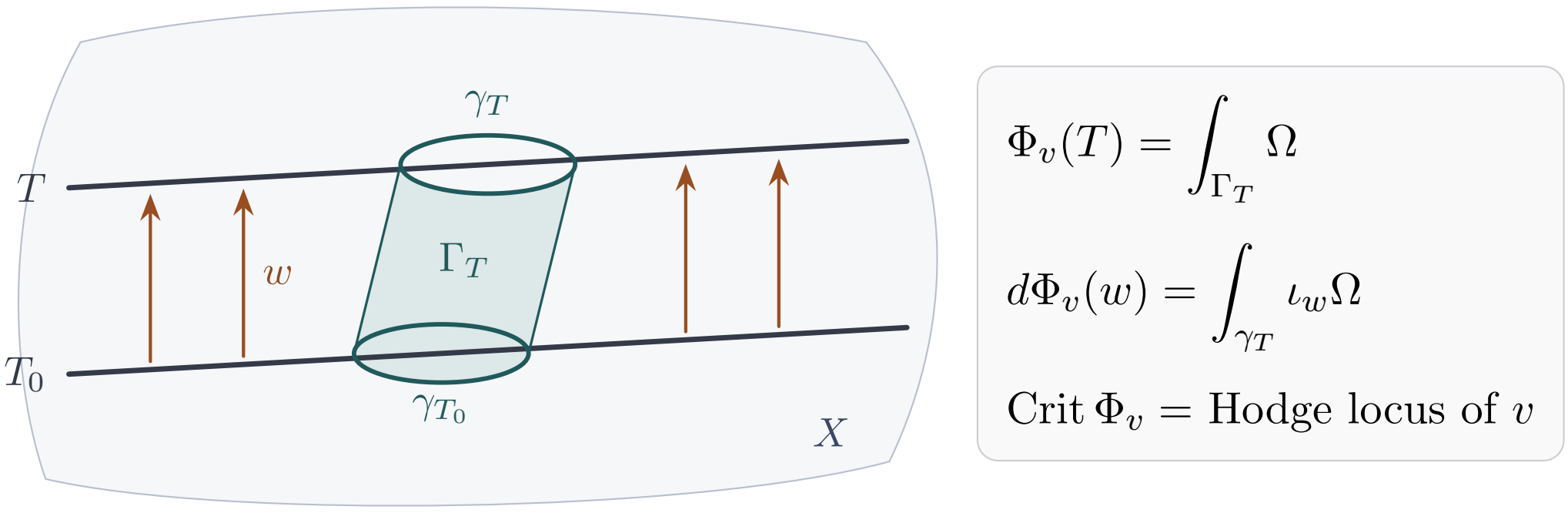

Let $\mathcal V\to U$ be the local system with fiber $H^2(T,\ZZ)$. Let $v$ be a flat section of $\mathcal V$ over a simply connected open set $B\subset U$. Choose a two-cycle $\gamma_{T_0}$ on $T_0\in B$ representing $v$ and transport it to cycles $\gamma_T$, $T\in B$. Then $\gamma_T-\gamma_{T_0}$ bounds a three-chain $\Gamma_T$ swept out in $X$, and we put
\[
 \Phi_v(T)=\int_{\Gamma_T}\Omega .
\]
A different choice changes $\Phi_v$ by a period of $\Omega$ over $H_3(X,\ZZ)$, so $d\Phi_v$ is well defined (Figure~\ref{fig:chain-integral}).

\begin{lemma}\label{lem:dPhi}
\begin{enumerate}
\item $d\Phi_v(w)=\int_{\gamma_T}\omega_w$ for $w\in T_TP$.
\item $\Crit\Phi_v$ is the Hodge locus of $v$ in $B$, with its scheme structure as the zero scheme of the section $\sigma_v=\langle v,-\rangle$ of $(H^{2,0})^\vee\cong\Omega_B$.
\item At a critical point the Hessian of $\Phi_v$ is the symmetric form $(w,w')\mapsto\langle v,\nabla_w\omega_{w'}\rangle$. It is the composite of the obstruction map $o_v:T_TP\to H^2(\OO_T)$, $w\mapsto\mathrm{KS}(w)\lrcorner v$, with $H^2(\OO_T)\cong H^{2,0}(T)^\vee\cong T_T^\vee P$.
\end{enumerate}
\end{lemma}
\begin{proof}
(1) Differentiating under the integral sign, the variation of $\Gamma_T$ in the direction $w$ adds the tube swept by $\gamma_T$, and the integral of $\Omega$ over it is $\int_{\gamma_T}\iota_w\Omega$.

(2) By \eqref{eq:H20} the forms $\omega_w$ span $H^{2,0}(T)$. So $d\Phi_v$ vanishes at $T$ exactly when $v$ pairs to zero with $H^{2,0}(T)$, that is, when $v$ is of type $(1,1)$. Under \eqref{eq:H20} the one-form $d\Phi_v$ is the section $\sigma_v$, so the two zero schemes agree.

(3) Differentiating (1) once more gives $\langle v,\nabla_w\omega_{w'}\rangle$. Its symmetry is the symmetry of the infinitesimal variation of Hodge structure, a consequence of Griffiths transversality. The $(0,2)$-part of $\nabla_w\omega_{w'}$ is the cup product of the Kodaira--Spencer class of $w$ with $\omega_{w'}$, and pairing with $v$ gives $o_v$.
\end{proof}

\begin{remark}
On the K3 pencil the same construction works with a different identification: $K_{Y_b}$ is trivial and the normal bundle of a fiber is trivial, so a holomorphic two-form on a fiber is paired with the one normal direction. The Noether--Lefschetz loci of the pencil are then the zero loci of one function, as in \cite[\S5]{MPNL}.
\end{remark}

\subsection{Support in Artinian families}
The scheme-theoretic support in the following argument is the annihilator
support.  It is not, in general, the zeroth Fitting support.  For example, if
$B=\mathbb C[[x,y,z]]$ and
$M=(x,y)\subset B/(z)$, then $\operatorname{pd}_B M=2$ and
$\operatorname{Fitt}_0^B(M)=z(x,y,z)$, whereas
$\operatorname{Ann}_B(M)=(z)$.

\begin{lemma}[Scalar endomorphisms]\label{lem:scalar-endomorphisms}
Let $T$ be an integral normal scheme and let $G$ be a coherent torsion-free
sheaf of rank one on $T$.  Then multiplication induces an isomorphism
$\mathcal O_T\xrightarrow{\sim}\mathcal Hom_T(G,G)$.
\end{lemma}
\begin{proof}
Both $G$ and its endomorphisms embed into their generic fibers.  After choosing
a generic trivialization of $G$, an endomorphism is multiplication by a rational
function.  At every point of codimension one, $G$ is free of rank one over a
discrete valuation ring, so that function is regular there.  Normality extends
it over the points of codimension at least two.  Conversely every regular
function acts on $G$.
\end{proof}

\begin{lemma}[Artinian Cartier support]\label{lem:artinian-support}
Let $X$ be a smooth scheme over $\mathbb C$, let $i:T\hookrightarrow X$ be
an integral normal effective Cartier divisor, and let $G$ be torsion-free of
rank one on $T$.  Set $F=i_*G$.  Let $A$ be an Artinian local
$\mathbb C$-algebra with residue field $\mathbb C$, and let $F_A$ be an
$A$-flat coherent sheaf on $X_A=X\times\operatorname{Spec}A$, equipped with
an identification $F_A\otimes_A\mathbb C\simeq F$.
Then
\[
 \mathcal I_A=\operatorname{Ann}_{\mathcal O_{X_A}}(F_A)
\]
is the invertible ideal of an effective Cartier divisor $T_A\subset X_A$,
flat over $A$ and deforming $T$.  In particular $F_A=i_{A*}G_A$ for a unique
$A$-flat sheaf $G_A$ on $T_A$.

The construction is compatible with homomorphisms of Artinian local base
algebras.  More generally, the same assertion holds whenever the closed-fiber
module satisfies
\[
 \operatorname{Ann}_{\mathcal O_X}(F)=\mathcal I_T,
 \qquad
 \mathcal End_X(F)=i_*\mathcal O_T;
\]
normality is used only to supply the latter equality.
\end{lemma}
\begin{proof}
It is enough to work locally and induct on the length of $A$.  Write the
closed-fiber local algebra as $B$, let $f\in B$ be a nonzerodivisor defining
$T$, and write $M=F_x$.  Thus
\[
 \operatorname{Ann}_B(M)=(f),\qquad
 \operatorname{End}_B(M)=B/(f).
\]
Take a small extension $A\twoheadrightarrow\bar A$ with kernel $J$, where
$\mathfrak m_AJ=0$, and suppose that the assertion is known over $\bar A$.
Let $M_A$ denote the local deformation and choose an arbitrary lift
$\widetilde f\in B_A$ of a generator $f_{\bar A}$ of its annihilator over
$\bar A$.  Flatness identifies
\[
 JM_A=J\otimes_{\mathbb C}M.
\]
Multiplication by $\widetilde f$ takes $M_A$ into $JM_A$.  It kills
$\mathfrak m_A M_A$, because
$\widetilde f(\mathfrak m_A M_A)\subset\mathfrak m_AJM_A=0$.
It consequently induces a $B$-linear map
\[
 M\longrightarrow J\otimes_{\mathbb C}M.
\]
By the scalar-endomorphism hypothesis this is multiplication by an element of
$J\otimes_{\mathbb C}B/(f)$.  Lift that element to $a\in JB_A$ and put
$f_A=\widetilde f-a$.  Then $f_A M_A=0$.

The element $f_A$ is a nonzerodivisor: use the finite
$\mathfrak m_A$-adic filtration of $B_A$, on whose associated graded its
multiplication is multiplication by the nonzerodivisor $f$.  The quotient
$B_A/(f_A)$ is flat over $A$.  Indeed, the resolution
$[B_A\xrightarrow{f_A}B_A]$ consists of $A$-flat modules and remains exact
on the left after tensoring with the residue field; the flatness criterion
over an Artinian local base applies.

We check that this principal ideal is the whole annihilator.  If
$bM_A=0$, induction gives $b\bmod J=c_{\bar A}f_{\bar A}$.  Lift
$c_{\bar A}$ and subtract $cf_A$ from $b$.  The result belongs to $JB_A$.
Its action is zero precisely when its image in $J\otimes B$ belongs to
$J\otimes(f)$.  Since $\mathfrak m_AJ=0$, this is precisely $f_AJB_A$.
Thus $b\in(f_A)$.

These locally constructed ideals agree on overlaps, since each is the
annihilator.  They therefore define $T_A$.  After any Artinian base change,
the base-changed Cartier equation still annihilates the base-changed sheaf
and has flat quotient.  The uniqueness just proved identifies it with the
new annihilator.  The final assertion follows because the proof used only
the two displayed closed-fiber identities.
\end{proof}

\begin{corollary}[Hyperplane support]\label{cor:hyperplane-support}
Suppose $X$ is a smooth quintic threefold and $T\in|H|$.  Under the
hypotheses of Lemma~\ref{lem:artinian-support}, the divisor $T_A$ is a
unique Artinian deformation of $T$ inside $|H|$.
\end{corollary}
\begin{proof}
The invertible ideal of $T_A$ reduces to $\mathcal O_X(-H)$.
Since $H^1(X,\mathcal O_X)=0$, an invertible sheaf on $X_A$ has at most one
deformation of a given invertible sheaf on $X$, up to isomorphism.  This
follows successively from
$1+J\mathcal O_X\simeq J\mathcal O_X$ for small extensions.
Hence the ideal is isomorphic to $\mathcal O_{X_A}(-H)$.
Its inclusion is a section of $\mathcal O_{X_A}(H)$, reducing to a
nonzero section and determined up to a unit of $A$.  It is therefore a
point of $|H|(A)$.
\end{proof}

\subsection{The moduli near a sheaf on a smooth section}
\begin{proposition}\label{prop:local-moduli}
Let $T\in U$, let $L$ be a line bundle on $T$ with $c_1(L)=v$ and let $Z\subset T$ be zero-dimensional of length $n$. Near $F=i_*(L\otimes I_Z)$ the moduli space of stable sheaves on $X$ with the character of $F$ is isomorphic to
\[
 \Crit\Phi_v\times_U\Hilb^n(\mathcal T/U).
\]
The second factor is smooth over $U$ of relative dimension $2n$. Hence $\nu_{M}(F)=\nu_{\Crit\Phi_v}(T)$.
\end{proposition}
\begin{proof}
Lemma~\ref{lem:artinian-support} and Corollary~\ref{cor:hyperplane-support} recover the unique annihilator support $T_A\in|H|(A)$ of every Artinian flat deformation $F_A$. Proposition~\ref{prop:smooth-hull}, proved below by relative Hilbert--Burch reconstruction, gives a unique triple $(T_A,L_A,Z_A)$ with $F_A=i_{A*}(L_A\otimes I_{Z_A})$ and $Z_A$ finite flat. This uses a resolution of length one on the surface, not on the threefold.

Since $H^1(\OO_T)=0$, the line bundle $L_A$ is determined by $L$ when it exists. The scheme-theoretic line-bundle/Hodge-locus correspondence \cite{Bloch} says that $L$ extends precisely when $v$ stays of type $(1,1)$. By Lemma~\ref{lem:dPhi} this is the condition that the deformation lies in $\Crit\Phi_v$. Conversely every such triple gives a flat deformation of $F$. This identifies the formal deformation functors, and Artin approximation gives the local analytic model. The relative Hilbert scheme of points of a smooth surface family is smooth of relative dimension $2n$, so its Behrend function is pulled back without a sign change.
\end{proof}

For the twisted cubics of Part~II, Proposition~14.3, the map $o_v$ is an isomorphism, so the Hessian of $\Phi_v$ is nondegenerate. Then $\Crit\Phi_v$ is a reduced point and $\nu=1$.

\subsection{The comparison}
\begin{theorem}\label{thm:smooth-sections}
Let $C$ be a connected component of the Hodge locus of norm $2m>0$ in residue $\mu$, and suppose that the closure of $C$ in $P$ is contained in $U$. Let $v$ be the corresponding class. Then:
\begin{enumerate}
\item the sheaves $i_*(L\otimes I_Z)$ with $T\in C$, $c_1(L)=v$ and $Z\subset T$ arbitrary form an open and closed part of the moduli spaces, and they contribute $\chi(C,\nu_C)\,q^me_\mu$ to $\eta^{55}h^{\mathrm{DT}}_1$;
\item the contribution of $C$ to $\NN_X$ is $\chi(C,\nu_C)\,q^me_\mu$.
\end{enumerate}
\end{theorem}
\begin{proof}
(1) A nearby sheaf has its support near $C$ and its hull class near $v$; since the class is discrete it equals $v$, so the locus is open. It is closed because $C$ is compact and limits stay over $C$. By Proposition~\ref{prop:local-moduli} it is $C\times_U\Hilb^n(\mathcal T/U)$, proper over $C$, with Behrend function pulled back from $C$. Since every fiber has Euler number $e(T^{[n]})$,
\[
 \sum_n\chi\bigl(C\times_U\Hilb^n(\mathcal T/U),\nu\bigr)q^n
   =\chi(C,\nu_C)\prod_{j\ge1}(1-q^j)^{-55},
\]
and the class $v$ fixes the exponent $m$ and the residue $\mu$.

(2) In the period domain the Hodge cycle of $v$ is the zero locus of the section $\langle v,-\rangle$ of the dual $F^{2\vee}$ of the Hodge bundle. It is a submanifold of codimension $h^{2,0}=4$ with normal bundle $F^{2\vee}$. The $q^m$-coefficient of the theta class represents the cycle of all vectors of norm $2m$ (Part~II, Proposition~14.2, after \cite{GarciaQuinticPeriod}). Its pullback to the compact $\widetilde P$ is a refined intersection, localized on the preimage of the Hodge cycle. Over $C$ the cover is \'etale, and the contribution of $C$ is the localized top Chern class $c_4(\bar\phi^*F^{2\vee},\bar\phi^*\sigma_v)$. By \eqref{eq:H20} and Lemma~\ref{lem:dPhi} this is $c_4(\Omega_U,d\Phi_v)$, localized on $C=\Crit\Phi_v$. It is the virtual class of the symmetric obstruction theory $[T_U\to\Omega_U]|_C$ of the zero scheme of $d\Phi_v$ \cite[Proposition~5.6]{BF97}. Its degree is $\chi(C,\nu_C)$ by \cite[Theorem~4.18]{Behrend27}, because $C$ is compact.
\end{proof}

\begin{corollary}\label{cor:boundary}
The difference $\eta^{55}h^{\mathrm{DT}}_1-\NN_X$ is a sum of contributions of the singular sections and of the Hodge components whose closure meets the discriminant.
\end{corollary}
\begin{proof}
The constant terms agree by Part~II, Proposition~14.1. Every other term of either side is a contribution of a sheaf on a section, respectively of a component of a Hodge locus. On smooth sections with compact Hodge components the contributions agree by Theorem~\ref{thm:smooth-sections}.
\end{proof}

\begin{remark}\label{rem:whysmooth}
On $U$ the identification \eqref{eq:H20} makes the period-side obstruction bundle $F^{2\vee}$ equal to $\Omega_U$, and this is why the two sides agree there. Over the discriminant $\bar\phi^*F^2$ extends as the Hodge bundle of the minimal resolution, while the deformations of a sheaf are governed by $T_P$. Part~II already observes the difference at $q^1$: the relevant bundle on the marked discriminant is $E=g^*\mathcal H^\vee/\OO_X(-5H)$ rather than $\Omega_X$. Section~\ref{sec:rootcycle} identifies $E$ as the excess bundle of the root cycle over the locus of sections with one node. On that locus $E$ is the pullback of the cotangent bundle of $\Delta^\circ$ (Remark~\ref{rem:nash}).
\end{remark}
\section{Point modifications}\label{sec:points}
Roughly speaking, a sheaf on a section is a rank-one hull modified at finitely many points, and this section asks when the modification can be ignored. On a smooth surface every modification can be ignored: the points move freely and the Behrend weight does not see them. At a singular point of the support this is still true for modifications of finite projective dimension, because their deformations are unobstructed, and false in general. For the remaining modifications with trivial hull we compare the moduli space with the Hilbert scheme of points of the threefold, first in small lengths and then, in Section~\ref{sec:allorders}, in every length and in all orders. This turns the singular-section terms into the local series of Section~\ref{sec:local}.

Every $T\in P$ is an integral normal Cartier divisor in $X$. Integrality follows from $\Pic(X)=\ZZ H$ and primitivity of $H$; normality follows because its singular locus is a finite fiber of the Gauss morphism (Part~I, Proposition~2.9). In particular $T$ is Gorenstein, $\omega_T=\OO_T(1)$, and $\OO_{T,x}$ has depth two at every closed point $x$. A torsion-free sheaf of rank one $G$ on $T$ gives a stable sheaf $i_*G$ on $X$. We write $M$ for the moduli space of stable sheaves on $X$ with the Chern character in question, and $\nu=\nu_M$.

\subsection{Perfect modifications}
A zero-dimensional subscheme $Z\subset T$ is \emph{perfect} if $\OO_Z$ has finite projective dimension over $\OO_T$. Since $\OO_Z$ has depth zero, the Auslander--Buchsbaum formula gives $\operatorname{pd}\OO_Z=2$, so $I_Z$ has a free resolution of length one at each point. At a smooth point of $T$ every $Z$ is perfect.

\begin{lemma}[Relative Hilbert--Burch reconstruction]
\label{lem:HB}
Let $R$ be a Noetherian two-dimensional Gorenstein local $\mathbb C$-algebra with residue field $\mathbb C$, let
$I\subset R$ have finite colength $n$, and assume that $R/I$ has finite
projective dimension.  Let $R_A$ be an $A$-flat deformation of $R$, for an
Artinian local $\mathbb C$-algebra $A$.
\begin{enumerate}
\item Every $A$-flat deformation $M_A$ of the $R$-module $I$ is isomorphic
to an ideal $I_A\subset R_A$ with $R_A/I_A$ finite flat of rank $n$ over
$A$.  The image ideal is unique, and
\[
 \operatorname{Hom}_{R_A}(I_A,R_A)=R_A,
 \qquad I_A^{**}=R_A.
\]
Here uniqueness means uniqueness of the image among embeddings that lift
the given inclusion, or equivalently among embeddings with finite flat
quotient of the prescribed colength.
\item The embedded ideal $I_A$ lifts across every small extension of
Artinian algebras and every flat lift of $R_A$.
\item The relative Hilbert functor is formally smooth at $I$.  In a fixed
surface its tangent dimension is $2n$.
\end{enumerate}
\end{lemma}
\begin{proof}
If $n=0$, the closed-fiber module is $R$, and lifting its generator shows that $M_A\simeq R_A$; all assertions are immediate. Assume $n>0$.
Auslander--Buchsbaum gives $\operatorname{pd}_R(R/I)=2$ and
$\operatorname{pd}_R I=1$.  Choose a minimal resolution
\[
 0\longrightarrow R^{a-1}\xrightarrow{\varphi}R^a
   \longrightarrow I\longrightarrow0.
\]
Hilbert--Burch identifies $I$, with its inclusion in $R$, with the ideal
of maximal minors of $\varphi$; a possible common nonzerodivisor factor
is a unit because the quotient has finite length.

Lift the generators to $M_A$.  The kernel of the resulting surjection
$R_A^a\to M_A$ is flat over $A$, because both the source and the target
are flat.  Its closed fiber is $R^{a-1}$, so lifting a basis, applying
Nakayama, and using flatness once more identifies the kernel with
$R_A^{a-1}$.  Thus $M_A$ is the cokernel of a lift $\varphi_A$.
Let $\psi_A$ be the row of signed maximal minors.  Laplace expansion gives
the complex
\[
 0\longrightarrow R_A^{a-1}\xrightarrow{\varphi_A}R_A^a
   \xrightarrow{\psi_A}R_A.
\]
Its reduction is a resolution of $R/I$.  The fiberwise exactness criterion
for a bounded complex of flat modules over an Artinian base shows that
it is exact in the first two positions and that its last cokernel is flat
over $A$.  One can see the criterion directly by induction on a small
extension: the kernel complex is $J\otimes_{\mathbb C}$ the closed-fiber
complex, so its positive homology vanishes, while the last homology fits
into the exact sequence required by the local flatness criterion.
Consequently $M_A\simeq I_A=\operatorname{im}\psi_A$ and $R_A/I_A$ is
finite flat of the prescribed rank.

Choose a system of parameters of $R$, and lift it to $R_A$.  It remains a
regular sequence, by flatness and the fiberwise regular-sequence criterion.
Sufficient powers of its two members annihilate $R_A/I_A$.
It follows that
\[
 \operatorname{Ext}^{j}_{R_A}(R_A/I_A,R_A)=0\quad(j=0,1).
\]
Dualizing $0\to I_A\to R_A\to R_A/I_A\to0$ proves the Hom assertion and
the double-dual assertion.  Any other embedding is multiplication of this
one by an element of $R_A$.  If it lifts the given inclusion this element
reduces to a unit, and hence is a unit.  An embedding with finite-colength
image likewise cannot have a nonunit height-one factor; its reduction
is an automorphism of $I$, so again the factor is a unit.  This proves
uniqueness.

For (2), lift the entries of $\varphi_A$ arbitrarily to the prescribed
flat lift of the surface ring and repeat the minors construction.
The uniqueness in (1) identifies the resulting ideal with $I_A$ after
reduction.

For (3), (2) proves formal smoothness.  Put $Q=R/I$.  Its tangent space
is $\operatorname{Hom}_R(I,Q)=\operatorname{Ext}^1_R(Q,Q)$.
The finite free resolution of $Q$ has alternating rank zero, hence
\[
 \dim\operatorname{Ext}^1_R(Q,Q)
 =\dim\operatorname{Hom}_R(Q,Q)+\dim\operatorname{Ext}^2_R(Q,Q).
\]
The first summand is $n$.  Since the resolution ends in degree two,
\[
 \operatorname{Ext}^2_R(Q,Q)
 \simeq\operatorname{Ext}^2_R(Q,R)\otimes_RQ
 =\operatorname{Ext}^2_R(Q,R).
\]
The last equality uses the natural $Q$-module structure.  Local duality
on the Gorenstein surface gives length $n$ for this module.  The tangent
dimension is therefore $2n$.  This calculation does not need a smoothing
of the points away from the singularity.
\end{proof}

\begin{proposition}[Smooth-support hull reconstruction]
\label{prop:smooth-hull}
Let $T$ be a smooth surface Cartier divisor in a smooth threefold $X$.
Let $L$ be invertible on $T$, let $Z\subset T$ be finite of length $n$,
and put $F=i_*(L\otimes I_Z)$.  Every Artinian flat deformation $F_A$
is uniquely described by
\[
 (T_A,L_A,Z_A),\qquad
 F_A=i_{A*}(L_A\otimes I_{Z_A}),
\]
where $T_A$ is its Cartier support, $L_A$ is an invertible deformation of
$L$, and $Z_A\subset T_A$ is finite flat of length $n$.
Moreover, intrinsically on $T_A$,
\[
 L_A=G_A^{**}=\det_{T_A}(G_A),\qquad
 0\to G_A\to L_A\to L_A|_{Z_A}\to0
\]
has an $A$-flat quotient.  These assertions are compatible with Artinian
base change.
\end{proposition}
\begin{proof}
The Cartier support is supplied by Lemma~\ref{lem:artinian-support}.
It is smooth over $A$, since it is flat with smooth closed fiber.
Every finite subscheme of the smooth surface $T$ is perfect.
Near each point of $Z$, trivialize $L$ and apply
Lemma~\ref{lem:HB} to the deformation $G_A$.
Away from $Z$, an $A$-flat deformation of a locally free rank-one module
is locally free of rank one, by the same kernel-and-Nakayama argument.

Let $j:T_A\setminus\operatorname{Supp}Z\hookrightarrow T_A$.
Locally near $Z$, the lemma identifies $G_A$ with $I_A$ and
$j_*j^*I_A$ with $R_A$: the latter equality is Hartogs extension, using
depth two and the fact that $I_A$ is the unit ideal off the finite set.
It follows that $L_A=j_*j^*G_A$ is an invertible sheaf and that the
natural map $G_A\to L_A$ is injective with finite flat quotient.
Twisting the quotient by $L_A^{-1}$ gives $\mathcal O_{Z_A}$.
The local double-dual calculation identifies $L_A$ with $G_A^{**}$.
The module $G_A$ has a local free resolution of length at most one on
$T_A$.  Its determinant agrees with $G_A$ off $Z$, and hence with $L_A$
everywhere by depth-two extension.  Uniqueness of the local image ideals
gives uniqueness and compatibility with base change.
\end{proof}

\begin{theorem}[Perfect modifications]\label{thm:perfect}
Let $T\in P$, let $G$ be torsion-free of rank one on $T$ and let $Z\subset T$ be a perfect zero-dimensional subscheme along which $G$ is locally free. Put $F=i_*(I_ZG)$ and $F'=i_*G$. Then
\[
 (M,F)\cong(M,F')\times(\CC^{2n},0),\qquad n=\length Z,
\]
as analytic germs, and $\nu(F)=\nu(F')$. Here $M$ denotes the moduli space of the appropriate Chern character in each occurrence.
\end{theorem}
\begin{proof}
Let $F_A$ be a flat deformation of $F$ over $A$. Lemma~\ref{lem:artinian-support} recovers its annihilator support as a flat Cartier divisor $T_A$ deforming $T$, and $F_A$ is an $\OO_{T_A}$-module. Near $Z$ we have $G\cong\OO_T$, so $F_A$ is locally a flat deformation of $I_Z$, and by Lemma~\ref{lem:HB}(1) it is an ideal $J_A$ with flat quotient. Let $j$ be the inclusion of the complement of $\operatorname{Supp}Z$ and put $F'_A=j_*j^*F_A$. Near $Z$ this is $j_*j^*J_A=R_A$, by depth two, and elsewhere it is $F_A$. So $F'_A$ is a flat deformation of $G$, locally free along $Z$, and $F'_A/F_A$ is a flat deformation $\OO_{Z_A}$ of $\OO_Z$. Conversely a pair $(F'_A,Z_A)$ of this kind gives $F_A=\ker(F'_A\to F'_A\otimes\OO_{Z_A})$, flat over $A$. The two constructions are inverse to each other, by the uniqueness in Lemma~\ref{lem:HB}(1).

Thus the deformation functor of $F$ is the functor of pairs $(F'_A,Z_A)$, and the forgetful map to the deformations of $F'$ is smooth of relative dimension $2n$ by Lemma~\ref{lem:HB}(2),(3). Both functors are pro-represented by the complete local rings of $M$, because $F$ and $F'$ are simple. Hence $\widehat\OO_{M,F}\cong\widehat\OO_{M,F'}[[t_1,\dots,t_{2n}]]$. By Artin's approximation theorem \cite{Artin} the analytic germs are isomorphic. The Behrend function is determined by the analytic germ and is multiplied by $(-1)^{2n}$ under a product with a smooth germ of dimension $2n$.
\end{proof}

\begin{remark}
Theorem~\ref{thm:perfect} is the reason the factor $\eta^{-55}$ is harmless on smooth sections: there every modification is perfect, and Proposition~\ref{prop:local-moduli} is the global form of the theorem. At a singular point of $T$ a perfect modification may still be supported at the singular point. For a non-perfect $Z$, both the existence of a flat relative hull and the lifting of its point quotient require separate arguments. Proposition~\ref{prop:nodal-no-flat-hull} gives an explicit infinitesimal failure of hull reconstruction. The Behrend weight of $i_*(I_ZG)$ is therefore a new local invariant.
\end{remark}

\subsection{Trivial hulls}
When the hull is $\OO_T$ the modification is an ideal $I_{Z/T}$, and the moduli space can be compared with the Hilbert scheme of points of $X$.

\begin{theorem}[Trivial hulls]\label{thm:trivialhull}
Let $Z\subset T\in|H|$ be zero-dimensional of length $n$ and suppose that the restriction $H^0(X,\OO_X(H))\to H^0(\OO_Z(H))$ is surjective. The equation of $T$ lies in its kernel, so $n\le4$. Let $I_n\subset\Hilb^n(X)\times P$ be the incidence variety of pairs $Z\subset T$. Then:
\begin{enumerate}
\item near $Z$ the projection $I_n\to\Hilb^n(X)$ is a $\PP^{4-n}$-bundle;
\item for every $T\in P$ containing $Z$, the morphism $I_n\to M$, $(Z,T)\mapsto i_*I_{Z/T}$, is a local isomorphism at $(Z,T)$;
\item consequently $\nu(i_*I_{Z/T})=(-1)^{4-n}\,\nu_{\Hilb^n(X)}(Z)$.
\end{enumerate}
\end{theorem}
\begin{proof}
(1) The sections of $\OO_X(H)$ vanishing on a nearby $Z'$ form a vector space of dimension $5-n$, by semicontinuity, and $I_n$ is its projectivization near $Z$.

(2) The family $I_{\mathcal Z/\mathcal T}=\ker(\OO_{\mathcal T}\to\OO_{\mathcal Z})$ is flat over $I_n$, as the kernel of a surjection of flat sheaves, and its fibers are stable. So the morphism exists. It is injective on points: $T$ is the annihilator support, and since $\Ext^1_T(\OO_Z,\OO_T)=0$ by depth two, $\Hom_T(I_{Z/T},\OO_T)=\OO_T$ and $Z$ is recovered from $I_{Z/T}\subset\OO_T$.

We show that it induces a bijection of deformation functors. Let $F_A$ deform $F=i_*I_{Z/T}$ over $A$, with annihilator support $T_A$, supplied by Lemma~\ref{lem:artinian-support}. We claim that the inclusion $\iota:F\to\OO_T$ lifts to $\iota_A:F_A\to\OO_{T_A}$, uniquely up to a unit of $A$. For a small extension $0\to\CC\to A\to\bar A\to0$, apply $\Hom_{T_A}(F_A,-)$ to $0\to\OO_T\to\OO_{T_A}\to\OO_{T_{\bar A}}\to0$. Since $F_A$ and $\OO_{T_A}$ are flat over $A$, $F_A\otimes^{\mathbf L}_{\OO_{T_A}}\OO_T=F$, and the obstruction to lifting lies in $\Ext^1_T(F,\OO_T)$. By Serre duality on $T$, with $\omega_T=\OO_T(1)$,
\[
 \Ext^1_T(I_{Z/T},\OO_T)\cong H^1(T,I_{Z/T}(1))^\vee=\operatorname{coker}\bigl(H^0(\OO_T(1))\to H^0(\OO_Z(1))\bigr)^\vee .
\]
Here we used $H^1(\OO_T(1))=H^1(\omega_T)\cong H^1(\OO_T)^\vee=0$. Since $H^0(\OO_X(1))\to H^0(\OO_T(1))$ is onto, the hypothesis gives $\Ext^1_T(F,\OO_T)=0$. Hence the restriction map
\[
 \Hom_{T_A}(F_A,\OO_{T_A})\longrightarrow\Hom_{T_{\bar A}}(F_{\bar A},\OO_{T_{\bar A}})
\]
is onto with kernel $\Hom_T(F,\OO_T)=\CC$. By induction $\Hom_{T_A}(F_A,\OO_{T_A})$ is free of rank one over $A$, generated by a lift $\iota_A$ of $\iota$. Since $\iota_A\otimes_A\CC=\iota$ is injective and both sides are flat, $\iota_A$ is injective with $A$-flat cokernel $\OO_{Z_A}$. This defines $Z_A\subset T_A$ deforming $(Z,T)$, and $F_A\cong I_{Z_A/T_A}$. Conversely $I_{Z_A/T_A}$ has annihilator support $T_A$, by Lemma~\ref{lem:artinian-support} and uniqueness of the flat Cartier support. So the two constructions are mutually inverse. As both functors are pro-represented, $I_n\to M$ is étale at $(Z,T)$, and being injective on points it is a local isomorphism.

(3) The Behrend function is local, and a smooth morphism of relative dimension $d$ multiplies it by $(-1)^d$ \cite{Behrend27}.
\end{proof}

The hypothesis of Theorem~\ref{thm:trivialhull} says that $Z$ imposes independent conditions on hyperplanes. It holds for every $Z$ of length at most two. For $n=3$ it excludes the subschemes contained in a line, and for $n=4$ those contained in a plane. In this range Theorem~\ref{thm:trivialhull} identifies the trivial-hull contributions at a singular point $p$ of $T$ with the Behrend function of $\Hilb^n(X)$ at punctual subschemes of $T$, which is the input of Section~\ref{sec:local}. For the remaining subschemes, and for all larger $n$, the obstruction space $\Ext^1_T(I_{Z/T},\OO_T)$ is nonzero, and the comparison needs the finer argument of Section~\ref{sec:allorders} (Corollary~\ref{cor:incidence-iso}).

\begin{remark}[K3 fibers]\label{rem:K3fibers}
On a fiber $S$ of a K3 pencil, $\omega_S=\OO_S$, and the same computation gives $\Ext^1_S(I_{Z/S},\OO_S)\cong H^1(I_{Z/S})^\vee\cong\CC^{n-1}$. So the argument of Theorem~\ref{thm:trivialhull} breaks down already for $n=2$. Part~II proves the corresponding comparison for $n\le3$ directly, by computing tangent spaces (Part~II, Propositions~7.7 and~7.8). Corollary~\ref{cor:hypI} proves it for all $n$ (Hypothesis~\ref{hyp:I}).
\end{remark}
\subsection{A nodal obstruction to flat hull reconstruction}

\begin{proposition}[A flat nodal module with no flat free hull]
\label{prop:nodal-no-flat-hull}
Let
\[
 R=\mathbb C[[x,y,z]]/(xy-z^2),\qquad
 \mathfrak m=(x,y,z),\qquad A=\mathbb C[\epsilon]/(\epsilon^2).
\]
There is an $A$-flat deformation $E$ of the $R$-module $\mathfrak m$,
on the fixed surface $R_A$, for which the inclusion
$\mathfrak m\hookrightarrow R$ does not lift to any map
$E\to R_A$.  In particular it has no presentation as an ideal in $R_A$
with a flat length-one quotient, and no flat invertible hull extending
the given hull.
\end{proposition}
\begin{proof}
Let $\pi:R^3\to\mathfrak m$ send the basis vectors to $x,y,z$, and put
$K=\ker\pi$.  For $k=(a,b,c)\in K$ the relation
$ax+by+cz=0$ implies $b\in(x,z)$, by reducing modulo $(x,z)$.
Consequently
\[
 \lambda(k)=-\frac{z}{x}b
\]
is a well-defined element of $(z,y)\subset\mathfrak m$.
Indeed, writing $b=xB+zC$ gives $\lambda(k)=-zB-yC$; independence of
the expression follows either in the fraction field of $R$, or from
$xy=z^2$.  Thus $\lambda:K\to\mathfrak m$ is $R$-linear.

Form the pushout extension
\[
 E=(\mathfrak m\oplus R^3)\big/
       \{(\lambda(k),-k):k\in K\}.
\]
It fits into an exact sequence
\[
 0\longrightarrow\mathfrak m\xrightarrow{j}E
   \xrightarrow{p}\mathfrak m\longrightarrow0,
 \qquad p([a,v])=\pi(v).
\]
Define the $A$-action by $\epsilon e=j(p(e))$.
Then $\epsilon^2=0$, and
$\ker\epsilon=\operatorname{im}\epsilon=j(\mathfrak m)$.
This is the flatness criterion over the dual numbers (or choose a
$\mathbb C$-basis of the quotient and lift it to obtain an $A$-basis).
Thus $E$ is $A$-flat and $E/\epsilon E=\mathfrak m$.

The four standard relations of $\mathfrak m$ are
\[
 r_1=(-y,x,0),\quad r_2=(-z,0,x),\quad
 r_3=(0,-z,y),\quad r_4=(y,0,-z).
\]
Their values under $\lambda$ are $(-z,0,y,0)$.
If $e_x,e_y,e_z$ are the lifted generators of $E$, its relations include
\[
\begin{aligned}
 -y e_x+x e_y+\epsilon e_z&=0,& -z e_x+x e_z&=0,\\
 -(z+\epsilon)e_y+y e_z&=0,& y e_x-z e_z&=0.
\end{aligned}
\]
Suppose a lift of the inclusion existed.  It would have
\[
 e_x\mapsto x+\epsilon a,\quad
 e_y\mapsto y+\epsilon b,\quad
 e_z\mapsto z+\epsilon c.
\]
The first relation would give $-ya+xb+z=0$ in $R$.  This is impossible,
because $z\notin(x,y)$ in
$R/(x,y)=\mathbb C[[z]]/(z^2)$.

Equivalently the composite $K\xrightarrow\lambda\mathfrak m\to R$
represents a nonzero element of
$\operatorname{Ext}^1_R(\mathfrak m,R)$: a boundary is the restriction
of a map $R^3\to R$, whose value on $r_1$ belongs to $(x,y)$, whereas
$\lambda(r_1)=-z$ does not.  This is exactly the obstruction to lifting
the inclusion through the self-extension.  Any other closed-fiber
embedding of $\mathfrak m$ with length-one quotient differs by a unit,
since $\operatorname{Hom}_R(\mathfrak m,R)=R$.  Multiplication by a unit
does not kill the nonzero obstruction.  Thus allowing an unframed ideal
presentation does not evade the example.
\end{proof}

This is a local counterexample to unrestricted hull reconstruction, not
a counterexample to the moduli comparison.  In particular it does not
contradict Theorem~\ref{thm:trivialhull}: global deformation obstructions
prevent this local module deformation from occurring in the projective
sheaf moduli.  It shows that the all-length identification with a
relative Hilbert scheme cannot be deduced from Cartier support and rank
one alone.  The required comparison of deformation theories is
Theorem~\ref{thm:allorders}.  The obstruction above spans
$\Ext^1_R(\fm,R)\cong\CC$ and is annihilated by the Jacobian ideal
$J_f=\fm$, as every hull obstruction is in every order
(Proposition~\ref{prop:jacobian-all-orders}); in the projective moduli the
surjectivity hypothesis of that theorem removes it.

\subsection{A Jacobian bound for fixed-support first-order deformations}

\begin{lemma}[Jacobian annihilation of the image]
\label{lem:Jacobian-image}
Let $S=\mathbb C[[x,y,z]]$, let $R=S/(f)$ be a two-dimensional normal
hypersurface domain, let $I\subset R$ have finite colength, and put $Q=R/I$.
Let $J_f=(f_x,f_y,f_z)R$.  The image of the natural map
\[
 \operatorname{Ext}^1_R(I,I)\longrightarrow
 \operatorname{Ext}^1_R(I,R)
       =\operatorname{Ext}^2_R(Q,R)
\]
is annihilated by $J_f$.  Under local duality it is consequently contained
in
\[
 \operatorname{Hom}_{\mathbb C}(Q/J_fQ,\mathbb C)
 \subset\operatorname{Hom}_{\mathbb C}(Q,\mathbb C),
\]
with the usual choice of a local trivialization of the dualizing module.
\end{lemma}
\begin{proof}
Choose $0\to K\xrightarrow{\iota}R^a\to I\to0$.
The depth lemma shows that $K$ is maximal Cohen--Macaulay.
Regarded as an $S$-module, it therefore has a free resolution
\[
 0\to S^b\xrightarrow\Phi S^b\to K\to0.
\]
The ranks agree because $K$ is torsion over $S$.
Multiplication by $f$ on the last free module factors through $\Phi$;
write $\Phi\Psi=f\operatorname{id}$.  Injectivity of $\Phi$ also gives
$\Psi\Phi=f\operatorname{id}$.
Differentiating the first identity yields
\[
 (\partial_i\Phi)\Psi+\Phi(\partial_i\Psi)
       =f_i\operatorname{id}.
\]
After reduction modulo $f$, $\Psi$ descends to a map $K\to R^b$,
and $\partial_i\Phi$ followed by the quotient gives a map $R^b\to K$.
Their composite is $f_i\operatorname{id}_K$.  Thus multiplication by
each generator of $J_f$ on $K$ factors through a free module.

Represent a class in $\operatorname{Ext}^1_R(I,I)$ by a map
$\lambda:K\to I$; this is possible because $R^a$ is free.
Its image $\alpha$ in $\operatorname{Ext}^1_R(I,R)$ is represented by
$K\xrightarrow\lambda I\hookrightarrow R$.
Factor $f_i\operatorname{id}_K$ as
$K\xrightarrow{u}R^b\xrightarrow{v}K$.
The map $\lambda v:R^b\to I$ has entries $h_j\in I$, so
\[
 f_i\alpha=\sum_j h_j[u_j]
       \quad\text{in }\operatorname{Ext}^1_R(I,R).
\]
But this Ext module is $\operatorname{Ext}^2_R(Q,R)$ and is annihilated
by $I$: the $R$-action on Ext can equally be computed on the first
argument $Q$.  Hence every summand vanishes.
Finally, $R$ is Gorenstein of dimension two, so local duality identifies
$\operatorname{Ext}^2_R(Q,R)$ with the dual of $Q$.
The submodule annihilated by $J_f$ is precisely the dual of $Q/J_fQ$.
\end{proof}

\begin{proposition}[Global fixed-support tangent consequence]
\label{prop:global-Jacobian-tangent}
Let $T$ be an integral normal projective Gorenstein surface with isolated
hypersurface singularities, and suppose $H^1(T,\mathcal O_T)=0$.
Let $Z\subset T$ be finite and write $I=I_{Z/T}$.
Let $\mathcal J_T$ denote the Jacobian ideal, equal to the unit ideal
on the smooth locus.  Assume that
\[
 H^0(T,\omega_T)\longrightarrow
 H^0\bigl(T,(\mathcal O_Z/\mathcal J_T\mathcal O_Z)\otimes\omega_T\bigr)
 \quad\text{is surjective}.
\]
Then
\[
 \operatorname{Ext}^1_T(I,I)\longrightarrow
 \operatorname{Ext}^1_T(I,\mathcal O_T)
\]
is zero.  In particular every first-order deformation of $I$ as a sheaf
on the fixed surface $T$ admits a lift of
$I\hookrightarrow\mathcal O_T$, and this lift has flat finite cokernel.

For every hyperplane section of a general quintic, the displayed hypothesis holds by Proposition~\ref{prop:simultaneous-versality} and adjunction $N_{T/X}\simeq\omega_T$. Thus the fixed-support first-order conclusion holds for every length of $Z$.
\end{proposition}
\begin{proof}
The exact sequence of Ext groups for
$0\to I\to\mathcal O_T\to\mathcal O_Z\to0$, together with
$H^1(\mathcal O_T)=0$ and depth two, gives an injection
\[
 \operatorname{Ext}^1_T(I,\mathcal O_T)
 \hookrightarrow\operatorname{Ext}^2_T(\mathcal O_Z,\mathcal O_T).
\]
Its image is the kernel of the map to $H^2(T,\mathcal O_T)$.
Serre duality identifies these last two spaces with
$H^0(\mathcal O_Z\otimes\omega_T)^*$ and $H^0(\omega_T)^*$,
respectively, and the map is dual to restriction.

Let $\alpha$ be the image of a global self-extension of $I$.
At every singular point Lemma~\ref{lem:Jacobian-image} shows that its
localization is annihilated by the Jacobian ideal; at a smooth point
the same image is zero (or apply perfect Hilbert--Burch reconstruction).
Thus the functional corresponding to $\alpha$ factors through
$H^0((\mathcal O_Z/\mathcal J_T\mathcal O_Z)\otimes\omega_T)$.
It also annihilates the image of $H^0(\omega_T)$, by the preceding exact
sequence.  Surjectivity forces that functional, and hence $\alpha$, to
vanish.

A first-order deformation is a self-extension of $I$, and its pushout
along $I\hookrightarrow\mathcal O_T$ is the obstruction to lifting that
inclusion.  It vanishes by the first assertion.  Fiberwise injectivity
and flatness then make the cokernel flat.  Finally the quotient
$\mathcal O_Z/\mathcal J_T\mathcal O_Z$ is a quotient of the local
Tjurina algebras; adjunction identifies their normal deformation
parameters with restrictions of sections of $\omega_T$.
\end{proof}

\begin{remark}[From first order to all orders]
The preceding proposition concerns first-order deformations on a fixed
surface.  Theorem~\ref{thm:tangent} below removes this restriction at
first order, for moving surfaces and in every length.  Equal tangent
spaces alone do not identify completed local rings, and
Corollaries~\ref{cor:tangent-smooth} and~\ref{cor:tangent-k4} identify
the germs only where $\Hilb^k(X)$ is smooth and in lengths at most four.
Section~\ref{sec:allorders} proves the all-orders form of
Lemma~\ref{lem:Jacobian-image} (Proposition~\ref{prop:jacobian-all-orders}).
Combined with the argument of the preceding proof, it identifies the germs
in every length (Theorem~\ref{thm:allorders} and
Corollary~\ref{cor:incidence-iso}).
\end{remark}

\subsection{Incidence weights in a versal surface family}

\begin{lemma}[Straightening a section by flows]\label{lem:flow-straightening}
Let $(Y,y)$ be a complex analytic germ, possibly singular or nonreduced,
let $E$ be a vector bundle of rank $k$ on it, and let $s$ be a section
with $s(y)=0$. Suppose that $Y$ admits $k$ local holomorphic vector
fields, with local flows, whose derivatives of $s$ at $y$ form a basis
of $E_y$. If $Z=Z(s)$, then
\[
 (Y,y)\simeq (Z,y)\times(\CC^k,0),\qquad
 \nu_Z(y)=(-1)^k\nu_Y(y).
\]
\end{lemma}
\begin{proof}
Trivialize $E$ near $y$ and compose the $k$ flows, with parameters
$t_1,\ldots,t_k$. The derivative in these parameters of the resulting
$k$ component functions of $s$ is invertible at $(0,y)$. The analytic
implicit-function theorem, with the analytic germ $Y$ as parameter
space, therefore gives a unique small tuple of flow parameters which
moves a point to $Z$. Using the inverse flows gives inverse analytic
maps between $Y$ and $Z\times\CC^k$. This argument is valid for a
nonreduced parameter germ: apply the parameter-dependent
implicit-function theorem in a local analytic presentation, and pass
to its quotient structure sheaf. The Behrend identity is the product
formula for a smooth factor of dimension $k$.
\end{proof}

\begin{proposition}[Weights of a versal incidence]\label{prop:versal-incidence}
Let $B$ be a smooth analytic base of dimension $b$ for a family of
Cartier surfaces $T_t$ in a smooth threefold $Y$. Let $Z\subset T_0$
have length $k$. Assume that the infinitesimal deformations supplied
by $B$ map onto the direct sum of the local Tjurina algebras of the
singular points of $T_0$ in the support of $Z$. At smooth points no
condition is needed. For the relative incidence scheme
\[
 \mathscr I=\{(W,t)\in\Hilb^k(Y)\times B:W\subset T_t\}
\]
there is a germ isomorphism
\begin{equation}\label{eq:versal-incidence-product}
 (\mathscr I,(Z,0))\times(\CC^k,0)
 \simeq (\Hilb^k(Y),Z)\times(B,0).
\end{equation}
In particular,
\begin{equation}\label{eq:versal-incidence-weight}
 \nu_{\mathscr I}(Z,0)=(-1)^{b-k}\nu_{\Hilb^k(Y)}(Z).
\end{equation}
\end{proposition}
\begin{proof}
Work in disjoint coordinate neighborhoods of the support of $Z$.
The incidence is the zero scheme of the tautological section
$f_t|_W$ of the rank-$k$ bundle with fiber $H^0(W,\OO_W)$, after
locally trivializing the equation of $T_t$. At a point with local
equation $f$, flows of ambient vector fields change this section by
the image of the Jacobian ideal $(\partial_1f,\partial_2f,\partial_3f)$
in $\OO_Z$. Base vector fields supply the residues of the parameter
derivatives of $f_t$. Since $f$ vanishes on $Z$, the stated
Tjurina-surjectivity condition says exactly that these images together
span $H^0(Z,\OO_Z)$. At a smooth point a partial derivative is a unit,
so ambient vector fields alone suffice. Choose $k$ such vector fields
and apply Lemma~\ref{lem:flow-straightening} to
$\Hilb^k(Y)\times B$. The local flows on the Hilbert scheme are
induced by local biholomorphisms of $Y$; disjoint supports allow them
to be chosen independently. Finally
$\nu_{\Hilb^k(Y)\times B}=(-1)^b\nu_{\Hilb^k(Y)}$.
\end{proof}

\begin{corollary}\label{cor:quintic-incidence-all-lengths}
For a quintic satisfying Proposition~\ref{prop:simultaneous-versality},
the incidence $I_k=\{(Z,T):Z\subset T\in|H|,\ \length Z=k\}$ satisfies
\[
 \nu_{I_k}(Z,T)=(-1)^{4-k}\nu_{\Hilb^k(X)}(Z)
\]
for every $k$ and every $(Z,T)\in I_k$.
\end{corollary}
\begin{proof}
Use $B=|H|$ in Proposition~\ref{prop:versal-incidence} and the
simultaneous Kodaira--Spencer surjectivity of
Proposition~\ref{prop:simultaneous-versality}.
\end{proof}

\begin{remark}\label{rem:incidence-versus-sheaves}
The corollary computes the intrinsic Behrend function of the incidence
scheme in every length. Transferring it to the sheaf moduli requires
that the morphism $(Z,T)\mapsto i_*I_{Z/T}$ identify the analytic
germs, or a separate comparison of their Behrend functions.
Theorem~\ref{thm:trivialhull} supplies this identification under its
independent-conditions hypothesis. An arbitrary infinitesimal sheaf
deformation need not retain a flat hull and quotient at a singular
surface. Thus the corollary alone does not remove
Hypothesis~\ref{hyp:Iprime}; it separates that moduli comparison from
the incidence-weight calculation. Theorem~\ref{thm:tangent} below shows
that the morphism is a closed immersion with the same tangent spaces, and
Corollary~\ref{cor:incidence-iso} that it identifies the germs in every
length.
\end{remark}

\subsection{The tangent space of the sheaf moduli}\label{sec:tangentcomparison}
The next theorem removes the fixed-support restriction of Proposition~\ref{prop:global-Jacobian-tangent}. Fix $T\in P$ with equation $s\in H^0(\OO_X(H))$, a finite subscheme $Z\subset T$ of length $k$, and put $F=i_*I_{Z/T}$. Let $e\in\Ext^1_X(F,\OO_X(-H))$ be the class of
\begin{equation}\label{eq:pairseq}
 0\to\OO_X(-H)\xrightarrow{\ s\ }I_{Z/X}\to F\to0 .
\end{equation}
Let $G_Z\subset H^0(\OO_Z(H))$ be the image of $H^0(\OO_X(H))$, and let $\operatorname{Im}_f\subset\Hom_X(\OO_X(-H),\OO_Z)=H^0(\OO_Z(H))$ be the set of composites $\zeta\circ s$ with $\zeta\in\Hom_X(I_{Z/X},\OO_Z)$.

\begin{theorem}[Tangent comparison]\label{thm:tangent}
Let $X$ be a quintic satisfying Proposition~\ref{prop:simultaneous-versality}. For every $T\in P$ and every finite $Z\subset T$, of any length, the morphism $I_k\to M$, $(Z',T')\mapsto i_*I_{Z'/T'}$, induces a surjection $\widehat\OO_{M,F}\to\widehat\OO_{I_k,(Z,T)}$ which is bijective on Zariski cotangent spaces. In particular $T_{(Z,T)}I_k\cong\Ext^1_X(F,F)$.
\end{theorem}
\begin{proof}
\emph{Step 1: the morphism is a monomorphism of deformation functors.} Let $(Z_A,T_A)$ and $(Z'_A,T'_A)$ be deformations over an Artinian $A$ with $I_{Z_A/T_A}\cong I_{Z'_A/T'_A}$ as deformations of $F$. Lemma~\ref{lem:artinian-support} gives $T_A=T'_A$. Locally $\OO_{T_A}$ is a flat deformation of a two-dimensional Cohen--Macaulay ring and $\OO_{Z_A}$ has finite length, so $\mathcal Hom(I_{Z_A/T_A},\OO_{T_A})=\OO_{T_A}$; since $H^0(\OO_T)=\CC$ and $H^1(\OO_T)=0$, induction gives $H^0(\OO_{T_A})=A$. So the isomorphism, composed with the inclusion of $I_{Z'_A/T'_A}$, is a unit of $A$ times the inclusion of $I_{Z_A/T_A}$, and the two ideals coincide.

\emph{Step 2: pairs.} By Serre duality on $X$ and on $T$,
\[
 \Ext^1_X(F,\OO_X(-H))\cong H^2(T,I_{Z/T}\otimes\omega_T)^\vee\cong\Hom_T(I_{Z/T},\OO_T)=\CC ,
\]
spanned by $e$. If $e$ lifts along a first-order deformation $F_\varepsilon$, the lifted extension $0\to\OO_{X_\varepsilon}(-H)\to J_\varepsilon\to F_\varepsilon\to0$ has $J_\varepsilon$ flat, deforming $I_{Z/X}$. As $\Ext^1_X(I_{Z/X},\OO_X)=0$, the inclusion lifts and $J_\varepsilon=I_{Z_\varepsilon/X_\varepsilon}$. The lifted section $s_\varepsilon$ defines $T_\varepsilon\supset Z_\varepsilon$, and $F_\varepsilon\cong I_{Z_\varepsilon/T_\varepsilon}$. The obstruction to lifting $e$ is $\pm e\circ\xi\in\Ext^2_X(F,\OO_X(-H))$, where $\xi\in\Ext^1_X(F,F)$ is the class of $F_\varepsilon$.

\emph{Step 3: $G_Z+\operatorname{Im}_f=H^0(\OO_Z(H))$.} The subspace $\operatorname{Im}_f$ is an $\OO_X$-submodule. For a local vector field $\partial$ the map $h\mapsto\partial(h)|_Z$ is $\OO_X$-linear on $I_{Z/X}$, so $\operatorname{Im}_f\supset J_{f_p}\OO_{Z,p}$ at every point $p$, where $f_p$ is a local equation of $T$; at a smooth point of $T$ this is $\OO_{Z,p}$. At the singular points, $\OO_{Z,p}/J_{f_p}\OO_{Z,p}$ is a quotient of the Tjurina algebra $T^1_p$, since $f_p\in I_{Z,p}$, and Proposition~\ref{prop:simultaneous-versality} makes $H^0(\OO_X(H))\to\bigoplus_pT^1_p$ onto.

\emph{Step 4: $e\circ\xi=0$ for every $\xi$.} By Serre duality on $X$ it suffices to show that $\operatorname{tr}(\eta\circ e\circ\xi)=0$ for every $\eta\in\Ext^1_X(\OO_X(-H),F)$. We show that already $\eta\circ e=0$ in $\Ext^2_X(F,F)$. Let $\beta\in\Ext^1_X(\OO_Z,F)$ be the class of $0\to F\to i_*\OO_T\to\OO_Z\to0$. Since $H^1(\OO_T(1))=H^1(\omega_T)=0$, every $\eta$ is $\beta\circ q$ with $q\in H^0(\OO_Z(H))$, and $\eta=0$ if $q\in G_Z$. If $q=\zeta\circ s\in\operatorname{Im}_f$, the pushout of \eqref{eq:pairseq} along $q$ splits, so $q\circ e=0$ and $\eta\circ e=\beta\circ q\circ e=0$. Step~3 and linearity in $q$ give the claim.

By Steps~2 and~4 every first-order deformation of $F$ comes from $I_k$, and by Step~1 the map on first-order deformations is injective. A monomorphism of pro-representable functors that is bijective on tangent spaces induces a surjection of complete local rings that is bijective on cotangent spaces.
\end{proof}

\begin{corollary}\label{cor:tangent-smooth}
If $\Hilb^k(X)$ is smooth at $Z$, then $I_k\to M$ is a local isomorphism at $(Z,T)$, and
\[
 \nu_M(i_*I_{Z/T})=(-1)^{4-k}\nu_{\Hilb^k(X)}(Z)=1 .
\]
This holds whenever $Z$ has embedding dimension at most two at every point.
\end{corollary}
\begin{proof}
By Proposition~\ref{prop:versal-incidence}, $I_k\times\CC^k\cong\Hilb^k(X)\times P$ near $(Z,T)$, so $I_k$ is smooth there, and a closed immersion of a smooth germ into a germ with the same tangent space is an isomorphism. If $Z\subset\{z=0\}$ locally, a homomorphism $I_{Z/X}\to\OO_Z$ is one of the planar ideal, of dimension $2k$, together with an arbitrary image of $z$; the Koszul relations impose nothing. So $\dim T_Z\Hilb^k(X)=3k$, and planar subschemes are smoothable.
\end{proof}

\begin{corollary}\label{cor:tangent-k4}
For every $T\in P$ and every $Z\subset T$ of length at most four, $I_k\to M$ is a local isomorphism at $(Z,T)$, so Hypothesis~\ref{hyp:Iprime} holds for trivial hulls in these lengths.
\end{corollary}
\begin{proof}
Subschemes of length at most three are locally planar. A subscheme of length four of embedding dimension three at a point $x$ is $\Spec\OO_X/\fm_x^2$. It lies in $T$ only if $T$ is singular at $x$, and then $T=T_xX$ is the only hyperplane containing it, so Theorem~\ref{thm:trivialhull} applies. Otherwise use Corollary~\ref{cor:tangent-smooth}.
\end{proof}

\begin{remark}[The pair class in higher order]\label{rem:tangent-remains}
Put $d=h^1(I_{Z/T}(1))=\dim\Ext^2_X(F,\OO_X(-H))$. As in Step~2 of the proof, a deformation of $F$ over an Artinian base comes from $I_k$ if and only if $e$ extends to it, and the obstructions to extending $e$ along small extensions lie in $\Ext^2_X(F,\OO_X(-H))\cong\CC^d$. Theorem~\ref{thm:tangent} says that they vanish at first order, and Corollary~\ref{cor:tangent-smooth} that they vanish identically where $\Hilb^k(X)$ is smooth. In higher order they are governed by the Massey products $\langle\eta,e,\xi\rangle$. We do not compute these directly: Corollary~\ref{cor:incidence-iso} shows that the obstructions vanish in all orders for every $Z$, including the subschemes of length $k\ge5$ that contain a fat point $\Spec\OO_X/\fm_x^2$ at a singular point $x$ of $T$. For a non-free hull $I_{D/T}$ the first-order argument needs the hyperplanes through $D$ to surject onto $Q/J^D_fQ$, where $Q=I_{D/T}/G$ and $J^D_f$ is generated by derivatives of $f$ along vector fields tangent to $D$.
\end{remark}

\subsection{The incidence comparison in all orders}\label{sec:allorders}
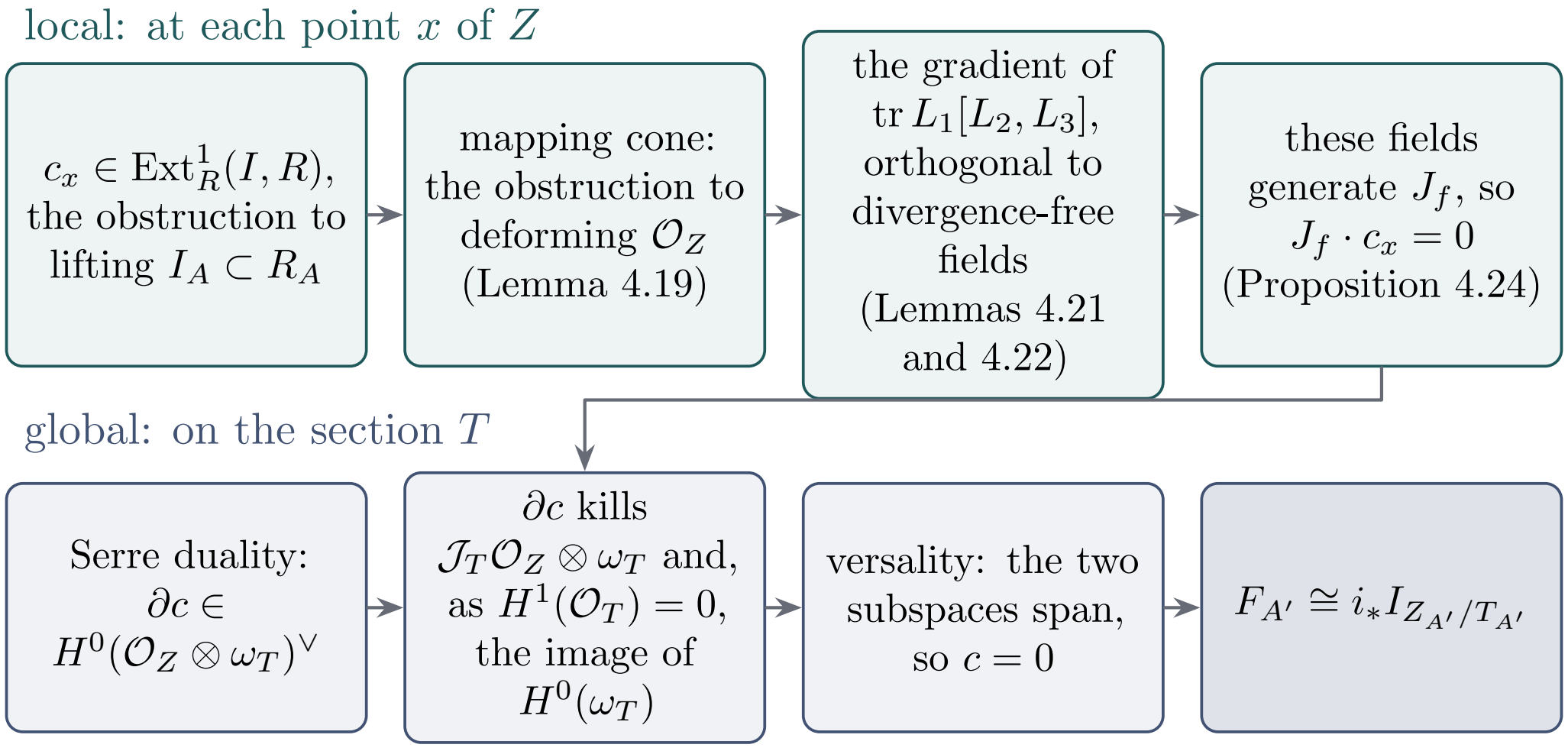
\begin{figure}[!htb]
\centering
\begin{tikzpicture}[font=\footnotesize,>=Stealth,line cap=round,line join=round,
  box/.style={rounded corners=4pt,inner sep=4.5pt,line width=.7pt,text width=2.8cm,minimum height=1.85cm,align=center,
              execute at begin node={\hyphenpenalty=10000\exhyphenpenalty=10000\centering}},
  loc/.style={box,draw=qiTeal!80!black,fill=qiTeal!8,minimum height=2.62cm},
  glo/.style={box,draw=qiBlue!85!black,fill=qiBlue!8,minimum height=2.15cm},
  arr/.style={->,line width=.8pt,qiInk!75}]
 \node[font=\small,anchor=south west,text=qiTeal!80!black] at (-1.55,1.3) {local: at each point $x$ of $Z$};
 \node[loc] (l1) at (0,0) {$c_x\in\Ext^1_R(I,R)$,\\ the obstruction to lifting $I_A\subset R_A$};
 \node[loc] (l2) at (3.45,0) {mapping cone: the obstruction to deforming $\OO_Z$ (Lemma~\ref{lem:cone-obstruction})};
 \node[loc] (l3) at (6.9,0) {the gradient of $\tr L_1[L_2,L_3]$, orthogonal to divergence-free fields (Lemmas~\ref{lem:div-free} and~\ref{lem:gradient-formula})};
 \node[loc] (l4) at (10.35,0) {these fields generate $J_f$, so $J_f\cdot c_x=0$ (Proposition~\ref{prop:jacobian-all-orders})};
 \node[font=\small,anchor=south west,text=qiBlue!85!black] at (-1.55,-2.2) {global: on the section $T$};
 \node[glo] (g1) at (0,-3.4) {Serre duality:\\ $\partial c\in H^0(\OO_Z\otimes\omega_T)^\vee$};
 \node[glo] (g2) at (3.45,-3.4) {$\partial c$ kills $\mathcal J_T\OO_Z\otimes\omega_T$ and, as $H^1(\OO_T)=0$, the image of $H^0(\omega_T)$};
 \node[glo] (g3) at (6.9,-3.4) {versality: the two subspaces span, so $c=0$};
 \node[glo,fill=qiBlue!18] (g4) at (10.35,-3.4) {$F_{A'}\cong i_*I_{Z_{A'}/T_{A'}}$};
 \foreach \a/\b in {l1/l2,l2/l3,l3/l4,g1/g2,g2/g3,g3/g4}{\draw[arr] (\a.east)--(\b.west);}
 \draw[arr] (l4.south)--++(0,-.28)-|(g2.north);
\end{tikzpicture}
\caption{The proof of Theorem~\ref{thm:allorders} for one small extension $A'\to A$. Top: the hull obstruction at each point of $Z$ is annihilated by the Jacobian ideal, in all orders and for moving sections, because the module obstruction of the points is orthogonal to the volume-preserving symmetries of the threefold. Bottom: Serre duality turns the global hull obstruction into a functional on $H^0(\OO_Z\otimes\omega_T)$, and the surjectivity hypothesis of the theorem, which for the quintic comes from simultaneous versality, forces it to vanish.}
\label{fig:allorders}
\end{figure}

Theorem~\ref{thm:tangent} compares the two deformation functors at first order. We now compare them in all orders. For a sheaf with trivial hull, the only obstruction to reconstructing an ideal is the obstruction to lifting the inclusion into the structure sheaf of the deformed section. We call it the \emph{hull obstruction}. At first order and on a fixed section, Lemma~\ref{lem:Jacobian-image} shows that it is annihilated by the Jacobian ideal, and Proposition~\ref{prop:global-Jacobian-tangent} then removes it by Serre duality. The point of this subsection is that the Jacobian annihilation persists in all orders and for moving sections. The proof compares the hull obstruction with the obstruction to deforming the finite module $\OO_Z$ on the threefold. The latter is the gradient of the potential $\tr X[Y,Z]$ at a lifted point, so it is orthogonal to every volume-preserving vector field, and at a simple singularity these vector fields generate the Jacobian ideal. Figure~\ref{fig:allorders} shows the structure of the proof.

Throughout, $Y$ is a smooth complex threefold, $p\in Y$, and $\widehat\OO_p\cong\CC[[x_1,x_2,x_3]]$ is its completed local ring. Unadorned $\Ext$ groups are taken over $\widehat\OO_p$, and all modules are finitely generated. We fix a small extension $0\to\CC\varepsilon\to A'\to A\to0$ of Artinian local $\CC$-algebras, $\fm_{A'}\varepsilon=0$; every small extension is a composite of such extensions. We write $\widehat\OO_{p,A}=\widehat\OO_p\otimes A$.

\emph{Obstruction classes.} Let $V_A$ be an $A$-flat $\widehat\OO_{p,A}$-module with closed fiber $V$. Choose a resolution $P_A\to V_A$ by free $\widehat\OO_{p,A}$-modules, lift the free modules to $A'$, and lift the differential to a map $\tilde d$ of degree $-1$. Then $\tilde d^2=\varepsilon o$ for a map $o$ of degree $-2$ on the closed fiber $P$, which commutes with $d$. Its class $\operatorname{ob}(V_A)\in\Ext^2(V,V)$ does not depend on the choices, and it vanishes if and only if $V_A$ lifts to an $A'$-flat $\widehat\OO_{p,A'}$-module. Indeed, a comparison map between two choices lifts, and the lift changes $o$ by a null-homotopic map. If $o=dk+kd$, then $\tilde d-\varepsilon k$ squares to zero, and its homology in degree zero is a flat lift by the fiberwise criterion used in the proof of Lemma~\ref{lem:HB}. Conversely, a resolution of a flat lift reduces to a resolution of $V_A$.

Similarly, let $F_{A'}$ and $G_{A'}$ be $A'$-flat lifts of $A$-flat modules $F_A$ and $G_A$. The obstruction to lifting a homomorphism $\iota_A:F_A\to G_A$ to a homomorphism $F_{A'}\to G_{A'}$ is the class in $\Ext^1(F,G)$ of $h=\varepsilon^{-1}(d\tilde\varphi-\tilde\varphi d)$, where $\tilde\varphi$ lifts the components of a chain map over $\iota_A$ between free resolutions. It is the image of $\iota_A$ under the connecting homomorphism $\Hom(F_{A'},G_A)\to\Ext^1(F_{A'},\varepsilon G)=\Ext^1(F,G)$. All these classes are compatible with restriction of scalars along $\widehat\OO_p\to\widehat\OO_p/(f)$ and with the completion of global $\Ext$ groups.

\begin{lemma}[Obstructions of cokernels]\label{lem:cone-obstruction}
Let $0\to F_A\xrightarrow{\iota_A}G_A\xrightarrow{q_A}V_A\to0$ be an exact sequence of $A$-flat $\widehat\OO_{p,A}$-modules, and let $F_{A'}$ and $G_{A'}$ be $A'$-flat lifts of $F_A$ and $G_A$. Let $c\in\Ext^1(F,G)$ be the obstruction to lifting $\iota_A$, let $q:G\to V$ be the quotient map of closed fibers, and let $\partial\in\Ext^1(V,F)$ be the class of the closed fiber of the sequence. Then
\[
 \operatorname{ob}(V_A)=\pm\,q\circ c\circ\partial\quad\text{in }\Ext^2(V,V).
\]
\end{lemma}
\begin{proof}
Choose free resolutions $P_F\to F_{A'}$ and $P_G\to G_{A'}$. By flatness their reductions resolve $F_A$ and $G_A$. Let $\varphi_A$ be a chain map over $\iota_A$, let $\tilde\varphi$ lift its components, and put $h=\varepsilon^{-1}(d_G\tilde\varphi-\tilde\varphi d_F)$, a chain map of degree $-1$ that represents $c$. Since $\iota_A$ is injective, the mapping cone of $\varphi_A$ resolves $V_A$. Its differential $\left(\begin{smallmatrix}d_G&\varphi_A\\0&-d_F\end{smallmatrix}\right)$ lifts to $\left(\begin{smallmatrix}d_G&\tilde\varphi\\0&-d_F\end{smallmatrix}\right)$, whose square is $\left(\begin{smallmatrix}0&\varepsilon h\\0&0\end{smallmatrix}\right)$. So $\operatorname{ob}(V_A)$ is represented by the composite of the projection of the cone onto $P_F[1]$, of $h$, and of the inclusion of $P_G$ into the cone. These three maps represent $\partial$, $c$ and $q$.
\end{proof}

\emph{The Koszul model.} Let $V$ be an $\widehat\OO_p$-module of finite length, and let $L_1,L_2,L_3\in\End V$ be the actions of $x_1,x_2,x_3$. Let $C^\bullet(V)$ be the complex
\[
 \End V\xrightarrow{\ d^0\ }(\End V)^3\xrightarrow{\ d^1\ }(\End V)^3\xrightarrow{\ d^2\ }\End V,
\]
\[
 d^0h=\bigl([L_i,h]\bigr)_i,\qquad (d^1a)_i=[L_j,a_k]-[L_k,a_j],\qquad d^2b=\textstyle\sum_i[L_i,b_i],
\]
where $(i,j,k)$ runs over the cyclic permutations of $(1,2,3)$. For $a\in C^1$ and $b\in C^2$ put $\langle b,a\rangle=\sum_i\tr(a_ib_i)$, and write $Z^1$ for the cocycles of degree one. Thus $C^1$ is the tangent space to the triples of matrices at $L$, $d^1$ is the Hessian at $L$ of the function $\tr L_1[L_2,L_3]$ with respect to $\langle\,,\rangle$, and the gradient of this function is $([L_j,L_k])_i$. For $a\in Z^1$ and $g\in\widehat\OO_p$ put
\[
 D_ag=\frac{d}{dt}\Big|_{t=0}\,g(L+ta)\in\End V .
\]
Since $[L_j+ta_j,L_k+ta_k]=O(t^2)$, this does not depend on the order of the factors in the monomials of $g$, and only finitely many monomials contribute, because $L$ is nilpotent.

\begin{lemma}[Koszul model]\label{lem:koszul-model}
\begin{enumerate}
\item $H^n(C^\bullet(V))\cong\Ext^n(V,V)$.
\item $\langle d^1a',a\rangle=\langle d^1a,a'\rangle$ for $a,a'\in C^1$. Hence $\langle\beta,a\rangle$ is defined for $\beta\in\Ext^2(V,V)$ and $a\in Z^1$.
\item Let $V_A$ be an $A$-flat deformation of $V$, let $L_{i,A}$ be the matrices of $x_i$ in an $A$-basis of $V_A$, and let $\tilde L_i$ lift them to $A'$. Then $[\tilde L_j,\tilde L_k]\in\varepsilon\End V$, and $\operatorname{ob}(V_A)$ is the class of $o=-\varepsilon^{-1}\bigl([\tilde L_j,\tilde L_k]\bigr)_i$, minus the gradient of $\tr\tilde L_1[\tilde L_2,\tilde L_3]$ divided by $\varepsilon$.
\end{enumerate}
\end{lemma}
\begin{proof}
(1) Let $K(V)=\widehat\OO_p\otimes\Lambda^\bullet\CC^3\otimes V$, with
\[
 d(s\otimes e_I\otimes v)=\sum_t(-1)^{t-1}\bigl(sx_{i_t}\otimes e_{I\setminus i_t}\otimes v-s\otimes e_{I\setminus i_t}\otimes L_{i_t}v\bigr)
\]
for $I=\{i_1<\dots<i_n\}$. It is the Koszul complex of the commuting endomorphisms $x_i\otimes1-1\otimes L_i$ of $\widehat\OO_p\otimes V$. They form a regular sequence, as one sees by eliminating one variable at a time, so $K(V)$ resolves $V$. Identifying $\Hom(K_1(V),V)$ and $\Hom(K_2(V),V)$ with $(\End V)^3$ through $e_i$ and $e_j\wedge e_k$ gives $\Hom(K(V),V)=C^\bullet(V)$. (2) follows from $\tr(u[v,w])=\tr([u,v]w)$. (3) The same formula with the $\tilde L_i$ lifts the differential of the Koszul resolution $K(V_A)$, and $\tilde d^2(1\otimes e_j\wedge e_k\otimes v)=-1\otimes[\tilde L_j,\tilde L_k]v$.
\end{proof}

\begin{lemma}[Volume-preserving symmetries]\label{lem:div-free}
Let $\xi=\sum_i\xi_i\partial_{x_i}$ be a polynomial vector field with $\operatorname{div}\xi=\sum_i\partial_{x_i}\xi_i=0$, and let $\xi_V=(\xi_i(L))_i\in C^1$ be the derivative of $V$ along the flow of $\xi$. Then $\xi_V\in Z^1$, and
\[
 \langle\operatorname{ob}(V_A),\xi_V\rangle=0
\]
for every $A$-flat deformation $V_A$ of $V$.
\end{lemma}
\begin{proof}
The matrices $\xi_i(L)$ commute with the $L_j$, so $\xi_V\in Z^1$. Let $\mathcal A=\CC\langle\mathsf X_1,\mathsf X_2,\mathsf X_3\rangle$ and $\mathsf W=\mathsf X_1\mathsf X_2\mathsf X_3-\mathsf X_1\mathsf X_3\mathsf X_2$, and let $\partial_i:\mathcal A\to\mathcal A$ be the cyclic derivatives. Thus $\partial_i\mathsf W=[\mathsf X_j,\mathsf X_k]$, and $D(w)\equiv\sum_iD(\mathsf X_i)\,\partial_iw$ modulo $[\mathcal A,\mathcal A]$ for every derivation $D$ of $\mathcal A$ and every $w\in\mathcal A$.

We first lift $\xi$ to a derivation $D$ with $D(\mathsf W)\in[\mathcal A,\mathcal A]$, as in Lemma~\ref{lem:flows}. The $2$-form $\iota_\xi(dx_1\wedge dx_2\wedge dx_3)$ is closed and polynomial, so it equals $d\alpha$ for a polynomial $1$-form $\alpha=\sum_km_k\,dx_k$, and $\xi$ is the sum of the fields corresponding to the three terms of $\alpha$. For $\alpha=m\,dx_3$ the field is $(\partial_{x_2}m,-\partial_{x_1}m,0)$. Let $M\in\mathcal A$ be a lift of $m$, and put $D(\mathsf X_1)=\partial_2M$, $D(\mathsf X_2)=-\partial_1M$ and $D(\mathsf X_3)=0$. Since $u[\mathsf X_2,\mathsf X_3]\equiv[u,\mathsf X_2]\mathsf X_3$ and $u[\mathsf X_3,\mathsf X_1]\equiv[\mathsf X_1,u]\mathsf X_3$ modulo $[\mathcal A,\mathcal A]$,
\[
 D(\mathsf W)\equiv-\bigl([\mathsf X_1,\partial_1M]+[\mathsf X_2,\partial_2M]\bigr)\mathsf X_3=[\mathsf X_3,\partial_3M]\,\mathsf X_3\equiv0 .
\]
The equality holds because, for each word of $M$, $\sum_i\mathsf X_i\,\partial_iM$ and $\sum_i(\partial_iM)\,\mathsf X_i$ both give the sum of its cyclic rotations. The cyclic permutation of the variables preserves $\mathsf W$ modulo $[\mathcal A,\mathcal A]$ and gives the other two cases. The abelianization of $\partial_iM$ is $\partial_{x_i}m$, so $D$ abelianizes to $\xi$.

The trace of an element of $[\mathcal A,\mathcal A]$ vanishes on matrices. Evaluating at the lifts $\tilde L$ of Lemma~\ref{lem:koszul-model}(3) therefore gives
\[
 0=\tr D(\mathsf W)(\tilde L)=\sum_i\tr\bigl(D(\mathsf X_i)(\tilde L)\,[\tilde L_j,\tilde L_k]\bigr)=-\varepsilon\,\bigl\langle o,\bigl(D(\mathsf X_i)(\tilde L)\bigr)_i\bigr\rangle .
\]
Since $\fm_{A'}\varepsilon=0$, the matrices $D(\mathsf X_i)(\tilde L)$ may be replaced by their values at the closed point, which are the $\xi_i(L)$ because the $L_i$ commute.
\end{proof}

\begin{lemma}[Gradient formula]\label{lem:gradient-formula}
Let $V=\widehat\OO_p/I$ with $I$ primary to the maximal ideal, let $1_V$ be the class of $1$, let $0\ne f\in I$, let $R=\widehat\OO_p/(f)$ and let $q:R\to V$ be the quotient map.
\begin{enumerate}
\item Let $\kappa:\Ext^2(V,R)\to V^\vee$ be the composite of the connecting map $\Ext^2(V,R)\to\Ext^3(V,\widehat\OO_p)$ of $0\to\widehat\OO_p\xrightarrow{f}\widehat\OO_p\to R\to0$ with the identification of the top cohomology of $\Hom(K(V),\widehat\OO_p)=\Lambda^\bullet(\CC^3)^\vee\otimes V^\vee\otimes\widehat\OO_p$ with $V^\vee\otimes\widehat\OO_p/\sum_i(x_i-L_i^\vee)=V^\vee$. Then $\kappa$ is an isomorphism of $\widehat\OO_p$-modules, where $(s\cdot e)(v)=e(sv)$ on $V^\vee$.
\item For $\eta\in\Ext^2(V,R)$ and $a\in Z^1$,
\[
 \langle q_*\eta,a\rangle=\pm\,\kappa(\eta)\bigl(D_af\cdot1_V\bigr).
\]
\end{enumerate}
\end{lemma}
\begin{proof}
(1) Since $V$ has finite length and $\widehat\OO_p$ is regular of dimension three, $\Ext^n(V,\widehat\OO_p)=0$ for $n<3$. Moreover $f$ acts as zero on $\Ext^3(V,\widehat\OO_p)$, because $fV=0$. So the connecting map is an isomorphism. The last differential of $\Hom(K(V),\widehat\OO_p)$ is $\beta\mapsto\sum_i(x_i-L_i^\vee)\beta_i$, where $\beta_i$ is the component on $e_j\wedge e_k$. So the top cohomology is as stated, and $s\otimes e\mapsto s(L^\vee)e$ identifies it with $V^\vee$. All maps are natural in $V$, hence $\widehat\OO_p$-linear.

(2) Write $f(x)-f(y)=\sum_i(x_i-y_i)\,\Delta_if(x,y)$, where for a monomial $w=x_{i_1}\cdots x_{i_n}$, with its variables in a fixed order,
\[
 \Delta_iw=\sum_{t:\,i_t=i}w_{<t}(y)\,w_{>t}(x),\qquad w_{<t}=x_{i_1}\cdots x_{i_{t-1}},\quad w_{>t}=x_{i_{t+1}}\cdots x_{i_n}.
\]
Let $e\in V^\vee$. The cochain $\beta$ with $\beta_i=\Delta_if(x,L^\vee)\,e\in V^\vee\otimes\widehat\OO_p$ satisfies $d\beta=(f(x)-f(L^\vee))e=f\cdot(e\otimes1)$, because $f(L^\vee)=f(L)^\vee=0$. So $\beta$ modulo $f$ is a cocycle of $\Hom(K(V),R)$ representing $\kappa^{-1}(e)$. Composing with $q$ gives the cocycle $b\in C^2$ with
\[
 b_i=\sum_wc_w\sum_{t:\,i_t=i}w_{>t}(L)\,P_e\,w_{<t}(L),\qquad P_e(v)=e(v)\,1_V,
\]
where $f=\sum_wc_ww$; the sums are finite because $L$ is nilpotent. For $a\in Z^1$,
\[
 \langle b,a\rangle=\sum_wc_w\sum_t\tr\bigl(w_{<t}(L)\,a_{i_t}\,w_{>t}(L)\,P_e\bigr)=\tr\bigl((D_af)\,P_e\bigr)=e\bigl(D_af\cdot1_V\bigr).\qedhere
\]
\end{proof}

\begin{lemma}[Volume-preserving fields and the Jacobian ideal]\label{lem:div-jacobian}
Suppose that $f=uf_0$ with $u\in\widehat\OO_p^\times$ and $f_0\in\CC[x_1,x_2,x_3]$ quasi-homogeneous for positive weights. Let $I\subset\widehat\OO_p$ be primary to the maximal ideal with $f\in I$, and $V=\widehat\OO_p/I$. Then the classes in $V$ of the functions $\xi(f)$, for $\xi$ a polynomial vector field with $\operatorname{div}\xi=0$, span $J_fV$, where $J_f=(\partial_{x_1}f,\partial_{x_2}f,\partial_{x_3}f)$.
\end{lemma}
\begin{proof}
Let $E=\sum_iw_ix_i\partial_{x_i}$ be the Euler field of the weights. Then $E(f_0)=r f_0$ for some $r>0$, and $\operatorname{div}(hE)=E(h)+(\sum_iw_i)h$ for every function $h$. Let $\eta$ be a polynomial vector field. The operator $h\mapsto E(h)+(\sum_iw_i)h$ multiplies every monomial by a positive number, so there is a polynomial $h$ with $\operatorname{div}(\eta+hE)=0$. Since $f_0=u^{-1}f\in I$,
\[
 (\eta+hE)(f)\equiv u\,(\eta+hE)(f_0)=u\,\eta(f_0)+r\,uhf_0\equiv u\,\eta(f_0)\pmod I,
\]
and likewise $\partial_{x_i}f\equiv u\,\partial_{x_i}f_0$. As $\eta$ ranges over polynomial fields, the classes of $u\,\eta(f_0)$ span $u\,J_{f_0}V=J_fV$, because polynomials map onto $V$. Conversely $\xi(f)\in J_f$ for every $\xi$.
\end{proof}

At a smooth point of a surface a local equation is a coordinate, and at a simple singularity it is, in suitable coordinates, a unit times a quasi-homogeneous normal form \cite{Slodowy}. So the hypothesis of Lemma~\ref{lem:div-jacobian} holds at every point of a surface whose singularities are simple.

\begin{proposition}[Jacobian annihilation in all orders]\label{prop:jacobian-all-orders}
Let $T\subset Y$ be a Cartier divisor, and let $p\in T$ be a point at which a local equation $f$ of $T$ satisfies the hypothesis of Lemma~\ref{lem:div-jacobian}, for example a smooth point or a simple singularity. Put $R=\widehat\OO_{T,p}=\widehat\OO_p/(f)$. Let $T_{A'}\subset Y_{A'}$ be a deformation of $T$, and let $R_{A'}$ and $R_A$ be the completed local rings at $p$ of $T_{A'}$ and of its reduction $T_A$. Let $Z_A\subset T_A$ be an $A$-flat deformation of a finite subscheme $Z\subset T$ supported at $p$, with ideal $I_A\subset R_A$, and let $F_{A'}$ be an $A'$-flat $R_{A'}$-module with $F_{A'}\otimes_{A'}A\cong I_A$. Let $c\in\Ext^1_R(I,R)$ be the obstruction to lifting the inclusion $I_A\subset R_A$ to an $R_{A'}$-linear map $F_{A'}\to R_{A'}$. Then
\[
 J_f\cdot c=0 .
\]
\end{proposition}
\begin{proof}
Choose coordinates as in Lemma~\ref{lem:div-jacobian}, and put $V=\OO_Z=R/I$ and $V_A=\OO_{Z_A}$. An $\widehat\OO_{p,A'}$-linear map between $R_{A'}$-modules is $R_{A'}$-linear, so the obstruction to lifting $I_A\subset R_A$ over $\widehat\OO_{p,A'}$ is the image $\operatorname{res}(c)\in\Ext^1(I,R)$ of $c$ under restriction of scalars. Lemma~\ref{lem:cone-obstruction}, applied over $\widehat\OO_p$ to $0\to I_A\to R_A\to V_A\to0$ with the lifts $F_{A'}$ and $R_{A'}$, gives
\[
 \operatorname{ob}(V_A)=\pm\,q_*\eta,\qquad \eta=\partial^*\operatorname{res}(c)=\operatorname{res}(\partial_R^*c)\in\Ext^2(V,R),
\]
where $\partial_R^*:\Ext^1_R(I,R)\to\Ext^2_R(V,R)$ is the connecting map. Let $\xi$ be a polynomial vector field with $\operatorname{div}\xi=0$. By the chain rule for commuting matrices $D_{\xi_V}f=\xi(f)(L)$, so Lemmas~\ref{lem:div-free} and~\ref{lem:gradient-formula} give
\[
 0=\langle\operatorname{ob}(V_A),\xi_V\rangle=\pm\,\kappa(\eta)\bigl(\xi(f)\cdot1_V\bigr).
\]
By Lemma~\ref{lem:div-jacobian}, $\kappa(\eta)$ annihilates $J_fV$, that is, $J_f\cdot\kappa(\eta)=0$. Hence $J_f\cdot\eta=0$ by Lemma~\ref{lem:gradient-formula}(1).

It remains to go back from $\eta$ to $c$. The map $\partial_R^*$ is an isomorphism, because $\Ext^n_R(R,R)=0$ for $n>0$. The map $\operatorname{res}:\Ext^2_R(V,R)\to\Ext^2(V,R)$ is injective: the homology of $V\otimes^{\mathbf L}_{\widehat\OO_p}R$ is $V$ in degrees $0$ and $1$, and the triangle $V[1]\to V\otimes^{\mathbf L}_{\widehat\OO_p}R\to V$ of $R$-complexes gives, by adjunction, an exact sequence
\[
 \Hom_R(V,R)\longrightarrow\Ext^2_R(V,R)\xrightarrow{\ \operatorname{res}\ }\Ext^2(V,R),
\]
in which $\Hom_R(V,R)=0$. Both maps are $\widehat\OO_p$-linear, so $J_f\cdot c=0$.
\end{proof}

\begin{remark}\label{rem:jacobian-first-order}
At first order, $A=\CC$, and $V_A=V$ lifts trivially, whether or not the section moves. Then the proof gives $\kappa(\eta)(D_af\cdot1_V)=0$ for every $a\in Z^1$. Here $D_af\cdot1_V$ is the value on $f$ of the tangent vector of the Hilbert scheme defined by $a$, and these values span a space containing $J_fV$; this recovers Lemma~\ref{lem:Jacobian-image}. In higher order $\operatorname{ob}(V_A)$ need not vanish, and the volume-preserving symmetries take the place of the whole tangent space. The local statement is sharp: the obstruction of Proposition~\ref{prop:nodal-no-flat-hull} is nonzero and spans $\Ext^1_R(\fm,R)\cong\CC$, which is annihilated by $J_f=\fm$. Only the global argument below removes it.
\end{remark}

\begin{theorem}[Incidence in all orders]\label{thm:allorders}
Let $T\subset Y$ be an integral normal projective Cartier divisor with $H^1(\OO_T)=0$, and let $Z\subset T$ be finite. Suppose that every singular point of $T$ on $Z$ is a simple singularity, and that
\[
 H^0(T,\omega_T)\longrightarrow H^0\bigl((\OO_Z/\mathcal J_T\OO_Z)\otimes\omega_T\bigr)
\]
is surjective, where $\mathcal J_T$ is the Jacobian ideal. Let $F=i_*I_{Z/T}$. Then for every Artinian local $\CC$-algebra $A$ and every $A$-flat deformation $F_A$ of $F$ on $Y_A$, there is a unique $A$-flat $Z_A\subset T_A$ deforming $Z$ with $F_A\cong i_{A*}I_{Z_A/T_A}$, compatibly with the identification at the closed point; here $T_A$ is the annihilator support of $F_A$. The construction commutes with base change.
\end{theorem}
\begin{proof}
We induct on the length of $A$. Let $0\to\CC\varepsilon\to A'\to A\to0$ be a small extension and $F_{A'}$ a deformation over $A'$ whose reduction is $F_A=i_*I_{Z_A/T_A}$. By Lemma~\ref{lem:artinian-support}, $F_{A'}$ is an $\OO_{T_{A'}}$-module for a deformation $T_{A'}$ of $T_A$. As in the proof of Theorem~\ref{thm:trivialhull}, the obstruction to lifting the inclusion $\iota_A:I_{Z_A/T_A}\to\OO_{T_A}$ to a map $F_{A'}\to\OO_{T_{A'}}$ is a class $c\in\Ext^1_T(I_{Z/T},\OO_T)$.

Since $H^1(\OO_T)=0$, the connecting map $\partial:\Ext^1_T(I_{Z/T},\OO_T)\to\Ext^2_T(\OO_Z,\OO_T)$ is injective, with image the kernel of the map to $\Ext^2_T(\OO_T,\OO_T)=H^2(\OO_T)$. By Serre duality $\Ext^2_T(\OO_Z,\OO_T)\cong H^0(\OO_Z\otimes\omega_T)^\vee$, naturally in $\OO_Z$ and hence $\OO_T$-linearly, and the map to $H^2(\OO_T)\cong H^0(\omega_T)^\vee$ is dual to restriction. The completion of $\partial c$ at a point $p$ of $Z$ is $\partial_R^*$ applied to the obstruction of Proposition~\ref{prop:jacobian-all-orders}, whose hypothesis holds at every point of $Z$, because the singular points of $T$ on $Z$ are simple. So $\partial c$ is annihilated by $\mathcal J_T$, and the corresponding functional factors through $H^0((\OO_Z/\mathcal J_T\OO_Z)\otimes\omega_T)$. It also vanishes on the image of $H^0(\omega_T)$. By the surjectivity hypothesis it vanishes, so $c=0$.

The resulting lift $\iota_{A'}:F_{A'}\to\OO_{T_{A'}}$ reduces to the inclusion $\iota$ at the closed point. By the local flatness criterion it is injective with $A'$-flat cokernel, so $F_{A'}\cong I_{Z_{A'}/T_{A'}}$, where $Z_{A'}$ is defined by the cokernel. Uniqueness and compatibility with base change follow as in Step~1 of the proof of Theorem~\ref{thm:tangent}.
\end{proof}

\begin{corollary}[The incidence scheme is the sheaf moduli]\label{cor:incidence-iso}
Let $X$ be a quintic satisfying Proposition~\ref{prop:simultaneous-versality}. For every $T\in P$ and every finite $Z\subset T$ of length $k$, the morphism $I_k\to M$, $(Z',T')\mapsto i_*I_{Z'/T'}$, is an isomorphism of analytic germs at $(Z,T)$, and
\[
 \nu_M(i_*I_{Z/T})=(-1)^{4-k}\,\nu_{\Hilb^k(X)}(Z).
\]
In particular Hypothesis~\ref{hyp:Iprime} holds for the trivial hulls, and the assumption on the sheaf side of Theorem~\ref{thm:assembly} holds.
\end{corollary}
\begin{proof}
Every $T\in P$ is an integral normal Cartier divisor (Section~\ref{sec:points}), and $H^1(\OO_T)=0$ because $H^1(\OO_X)=H^2(\OO_X(-1))=0$. By Proposition~\ref{prop:simultaneous-versality} its singularities are simple, and the surjectivity hypothesis of Theorem~\ref{thm:allorders} holds by versality and adjunction, as noted in Proposition~\ref{prop:global-Jacobian-tangent}. By Corollary~\ref{cor:hyperplane-support} the support $T_A$ lies in $|H|$. So every deformation of $F=i_*I_{Z/T}$ comes from $I_k$, and from a unique deformation of $(Z,T)$ by Step~1 of the proof of Theorem~\ref{thm:tangent}. The deformations of $(Z,T)$ are pro-represented by $\widehat\OO_{I_k,(Z,T)}$, and those of the stable sheaf $F$ by $\widehat\OO_{M,F}$. So $\widehat\OO_{M,F}\cong\widehat\OO_{I_k,(Z,T)}$, and Artin approximation \cite{Artin} gives the isomorphism of germs. The Behrend identity is Corollary~\ref{cor:quintic-incidence-all-lengths}.
\end{proof}

\begin{corollary}[The K3 pencil]\label{cor:hypI}
Hypothesis~\ref{hyp:I} holds for every $N$.
\end{corollary}
\begin{proof}
The threefold $Y$ of Section~\ref{sec:pencilrecall} is smooth, as the blowup of a smooth quartic threefold along a smooth plane quartic curve. Its fibers $S_t$ are integral normal quartic surfaces with $H^1(\OO_{S_t})=0$, $\omega_{S_t}\cong\OO_{S_t}$, and at most one singular point, which is a node. At the node $\mathcal J_{S_t}=\fm$, and at the smooth points $\mathcal J_{S_t}=\OO$. So $H^0((\OO_Z/\mathcal J\OO_Z)\otimes\omega_{S_t})$ is $\CC$ or $0$, and a nowhere vanishing section of $\omega_{S_t}$ maps onto it. Since $H^0(N_{S_t/Y})=H^0(\OO_{S_t})=\CC$ and $H^1(\OO_{S_t})=0$, the Artinian deformations of the divisor $S_t$ are the fibers over Artinian points of $\PP^1$. By Lemma~\ref{lem:artinian-support} and Theorem~\ref{thm:allorders}, every deformation of a sheaf of $M^{\mathrm{id}}_N$ comes from $H_N$, and from a unique deformation, by the argument of Step~1 of the proof of Theorem~\ref{thm:tangent}. So $H_N\to M^{\mathrm{id}}_N$ induces isomorphisms of complete local rings and is étale. It is proper, because $H_N$ is proper, and bijective on points, so it is an isomorphism.
\end{proof}

\begin{remark}[Scope]\label{rem:allorders-scope}
The Calabi--Yau condition enters Corollary~\ref{cor:incidence-iso} only through adjunction, which turns simultaneous versality into the surjectivity hypothesis of Theorem~\ref{thm:allorders}. By the corollary, the obstructions to extending the pair class in Remark~\ref{rem:tangent-remains} vanish in all orders. The theorem concerns trivial hulls. For an invertible hull $L$ its proof applies verbatim to the inclusion $F_A\subset L_A$ once $L_A$ has been lifted over $T_{A'}$, because $\Ext^1_T(L\otimes I_{Z/T},L)=\Ext^1_T(I_{Z/T},\OO_T)$. But $L$ lifts only over the Hodge locus of its class, and we do not show that every deformation of $F$ carries a deformation of $L$; the local module deformation of Proposition~\ref{prop:nodal-no-flat-hull} shows that this is a global question. For a non-free hull $G$, Lemmas~\ref{lem:cone-obstruction}--\ref{lem:div-free} still apply to the inclusion $F_A\subset G_A$, once $G_A$ has been lifted over $T_{A'}$. But the hull itself has obstructed deformations, which live over the Weyl cover (Lemma~\ref{lem:bw-odd-module}). At a node, Proposition~\ref{prop:odd-obstruction} produces the lift as soon as the smoothing parameter has a square root on the support of $F_{A'}$, and Theorem~\ref{thm:bw-odd-reduction} reduces the comparison to this condition on supports.
\end{remark}

\subsection{Invertible hulls in all orders}\label{sec:invertiblehulls}
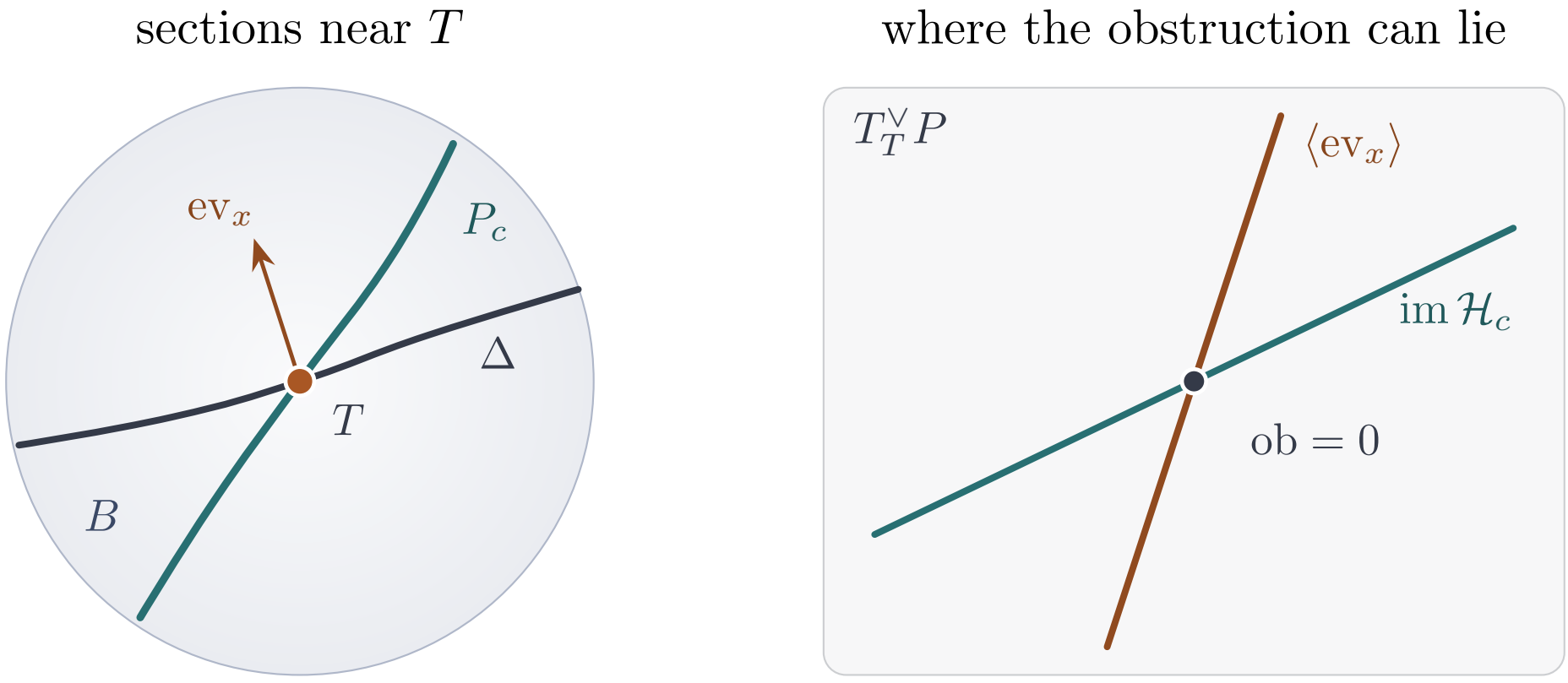
\begin{figure}[!htb]
\centering
\begin{tikzpicture}[x=1cm,y=1cm,font=\small,>=Stealth,line cap=round,line join=round]
 \begin{scope}
  \shade[inner color=qiBlue!3,outer color=qiBlue!12] (0,0) circle (2.3);
  \draw[qiBlue!45,thin] (0,0) circle (2.3);
  \node[text=qiBlue!75!black,font=\footnotesize] at (-1.55,-1.05) {$B$};
  \draw[qiInk,line width=1.5pt] plot[smooth,tension=.8] coordinates {(-2.2,-.5) (-1,-.28) (0,0) (1,.36) (2.18,.72)};
  \node[text=qiInk,font=\footnotesize] at (1.55,.22) {$\Delta$};
  \draw[qiTeal,line width=1.7pt] plot[smooth,tension=.8] coordinates {(-1.25,-1.85) (-.68,-.95) (0,0) (.72,.98) (1.2,1.86)};
  \node[text=qiTeal!80!black,font=\footnotesize] at (1.45,1.25) {$P_c$};
  \draw[->,qiAmber!85!black,line width=.9pt] (0,0)--(-.36,1.12);
  \node[text=qiAmber!80!black,font=\footnotesize] at (-.62,1.32) {$\ev_x$};
  \filldraw[fill=qiAmber,draw=white,line width=.9pt] (0,0) circle (3.2pt);
  \node[text=qiInk,font=\footnotesize] at (.38,-.3) {$T$};
  \node[font=\small] at (0,2.78) {sections near $T$};
 \end{scope}
 \begin{scope}[shift={(7.0,0)}]
  \fill[qiInk!4,rounded corners=5pt] (-2.9,-2.3) rectangle (2.9,2.3);
  \draw[qiInk!25,rounded corners=5pt] (-2.9,-2.3) rectangle (2.9,2.3);
  \node[font=\footnotesize,text=qiInk] at (-2.3,1.95) {$T^\vee_TP$};
  \draw[qiTeal,line width=1.5pt] (-2.5,-1.2)--(2.5,1.2);
  \node[text=qiTeal!80!black,font=\footnotesize] at (2.05,.55) {$\operatorname{im}\mathcal H_c$};
  \draw[qiAmber!85!black,line width=1.5pt] (-.68,-2.08)--(.68,2.08);
  \node[text=qiAmber!80!black,font=\footnotesize] at (1.25,1.85) {$\langle\ev_x\rangle$};
  \filldraw[fill=qiInk,draw=white,line width=.9pt] (0,0) circle (2.7pt);
  \node[font=\footnotesize,text=qiInk] at (.95,-.45) {$\operatorname{ob}=0$};
  \node[font=\small] at (0,2.78) {where the obstruction can lie};
 \end{scope}
\end{tikzpicture}
\caption{The proof of Theorem~\ref{thm:invertible-hulls} at a section $T$ with one node $x$. Left: the Hodge locus $P_c$ of the class of the hull meets the discriminant $\Delta$ transversally at $T$; the conormal line of $\Delta$ at $T$ is spanned by the evaluation $\ev_x$ at the node. Right: in the cotangent space $T^\vee_TP$, the obstruction to extending the hull along a deformation $T'_{A'}+w$ is $\mathcal H_c(w)$, so it lies in $\operatorname{im}\mathcal H_c=\operatorname{ann}(T_TP_c)$. By Lemma~\ref{lem:hull-obstruction} it is also a combination of local hull classes, so it lies in the conormal line $\operatorname{ann}(\ker\kappa_T)=\langle\ev_x\rangle$ of $\Delta$. Transversality makes the two lines meet only at $0$, so the hull deforms with the sheaf.}
\label{fig:moving-hull}
\end{figure}

The argument of Section~\ref{sec:allorders} extends to an invertible hull $L$ once $L$ deforms together with the sheaf. In general this is not automatic. The local module deformation of Proposition~\ref{prop:nodal-no-flat-hull} changes the hull on a punctured neighborhood of the node, and an invertible sheaf extends only over the Hodge locus of its class. We show that the obstruction to extending the hull is the sum of the local hull obstructions, so it lies in the conormal space of the equisingular stratum, while the Hessian of the chain integral of the class takes values in the annihilator of its Hodge locus. When the Hodge locus is smooth and versal for the singular points these two spaces meet only in zero, and every deformation of the sheaf carries a deformation of its hull (Figure~\ref{fig:moving-hull}).

Throughout this subsection $X$ is a quintic satisfying Proposition~\ref{prop:simultaneous-versality} and $T\in P$. We write
\[
 \kappa_T:T_TP\longrightarrow\bigoplus_{p\in\operatorname{Sing}T}T^1_p
\]
for the Kodaira--Spencer map of the hyperplane family, which is onto. Under \eqref{eq:H20} it is the restriction of sections of $\omega_T$ to the Tjurina algebras, twisted by $\omega_T$ (Proposition~\ref{prop:global-Jacobian-tangent}). For an invertible sheaf $L$ on $T$ put $c=c_1(\rho^*L)$, let $\Phi_c$ be the holomorphic chain integral of Theorem~\ref{thm:bw-cartier}(1) on a ball $B$ around $T$, and let $P_c=\Crit\Phi_c$ be its critical scheme. By the proof of Theorem~\ref{thm:bw-cartier}(2), $L$ extends to an invertible sheaf over an Artinian deformation $T_A\in B(A)$ if and only if $T_A\in P_c(A)$, and the extension is then unique.

\begin{lemma}[The obstruction to extending the hull]\label{lem:hull-obstruction}
Let $L$ be an invertible sheaf on $T$, let $Z\subset T$ be finite, and let $0\to\CC\varepsilon\to A'\to A\to0$ be a small extension. Let $T_{A'}\in B(A')$ have reduction $T_A$, let $L_A$ be an invertible deformation of $L$ on $T_A$, let $Z_A\subset T_A$ be an $A$-flat deformation of $Z$, and let $F_{A'}$ be an $A'$-flat deformation of $F_A=i_{A*}(L_A\otimes I_{Z_A/T_A})$ on $X_{A'}$ with annihilator support $T_{A'}$. For $x\in Z$ put $R_x=\widehat\OO_{T,x}$, and let $c_x\in\Ext^1_{R_x}(I_{Z,x},R_x)$ be the obstruction to lifting $F_A\to L_A$ to a map from $F_{A'}$ to an invertible extension of $L_A$ over the completed local ring of $T_{A'}$ at $x$.
\begin{enumerate}
\item The class $c_x$ does not depend on the choice of the local extension, and $\mathcal J_{T,x}\cdot c_x=0$.
\item Let $\operatorname{ob}\in H^2(\OO_T)\cong H^0(\omega_T)^\vee$ be the obstruction to extending $L_A$ to an invertible sheaf on $T_{A'}$. Then, up to a universal sign,
\[
 \operatorname{ob}(\omega)=\sum_{x\in Z}\bigl\langle c_x,\omega|_{Z_x}\bigr\rangle\qquad\text{for }\omega\in H^0(\omega_T),
\]
where $\langle\ ,\ \rangle$ is the local duality pairing $\Ext^1_{R_x}(I_{Z,x},R_x)\cong\Ext^2_{R_x}(\OO_{Z,x},R_x)\cong\Hom_\CC(\OO_{Z,x}\otimes\omega_T,\CC)$. In particular $\operatorname{ob}$ vanishes on $\ker\kappa_T$.
\item If $\operatorname{ob}=0$, then every $c_x$ vanishes, and $F_{A'}\cong i_{A'*}(L_{A'}\otimes I_{Z_{A'}/T_{A'}})$ for the unique extension $L_{A'}$ of $L_A$ and a unique $A'$-flat $Z_{A'}\subset T_{A'}$ deforming $Z_A$.
\end{enumerate}
\end{lemma}
\begin{proof}
(1) Two invertible extensions of $L_A$ over a local ring are isomorphic by an isomorphism that induces the identity on $L_A$ and on $\varepsilon L$, and such an isomorphism does not change the connecting homomorphism that defines $c_x$. After trivializing $L_A$ near $x$ the lifting problem is that of Proposition~\ref{prop:jacobian-all-orders}, whose hypothesis holds at $x$ because the singularities of $T$ are simple.

(2) Let $U_0=T\setminus Z$, and choose one affine open subset $U\subset T$ containing $Z$; the complement of a hyperplane avoiding the finite set $Z$ has this property. Over $U_0$ the sheaf $F_{A'}$ is an invertible extension of $L_A|_{U_0}$, since it is flat and its fibers are invertible. Over $U$ choose an invertible extension $L'_U$ of $L_A|_U$, which exists because $H^2(U,\OO_T)=0$. Isomorphism classes of extensions form a torsor under $H^1(\,\cdot\,,\OO_T)\otimes\CC\varepsilon$, so on $U\setminus Z$ the two extensions differ by a class $\lambda\in H^1(U\setminus Z,\OO_T)$. The Mayer--Vietoris sequence for $T=U_0\cup U$ gives $\operatorname{ob}=\pm\partial\lambda$, where $\partial:H^1(U\setminus Z,\OO_T)\to H^2(T,\OO_T)$ is the connecting map. The obstruction to lifting $F_A|_U\to L_A|_U$ to $F_{A'}|_U\to L'_U$ is a class in $\Ext^1_U(F,L)$. Since $U$ is affine and $F$ is invertible off $Z$, this Ext group is the direct sum of the finite-length local groups at $x\in Z$; completion identifies its components with the $c_x$. By naturality of obstruction classes, its restriction to $U\setminus Z$ is $\lambda$.

It remains to identify these maps. Since $H^1(U,\OO_T)=H^2(U,\OO_T)=0$, excision gives
\[
 H^1(U\setminus Z,\OO_T)\cong H^2_Z(U,\OO_T)
 \cong\bigoplus_{x\in Z}H^2_x(T,\OO_T),
\]
and $\partial$ is the map that forgets supports. Under Serre duality and local duality its $x$-th summand is dual to $H^0(\omega_T)\to\widehat\omega_{T,x}$, and the map $\Ext^1_{R_x}(I_{Z,x},R_x)\cong\Ext^2_{R_x}(\OO_{Z,x},R_x)\to H^2_x(R_x)$ is dual to $\widehat\omega_{T,x}\to\OO_{Z,x}\otimes\omega_T$ \cite{HartshorneRD}. This gives the formula. Since $\mathcal J_{T,x}c_x=0$ and the pairing is $\OO_T$-bilinear, the $x$-th term depends only on the image of $\omega$ in $(\OO_{Z,x}/\mathcal J_{T,x}\OO_{Z,x})\otimes\omega_T$. This is zero at the smooth points of $T$ and a quotient of $T^1_x\otimes\omega_T$ at the singular points, so $\operatorname{ob}$ factors through $\kappa_T$.

(3) If $\operatorname{ob}=0$, the functional $(c_x)_x$ vanishes on the image of $H^0(\omega_T)$ and factors through $\bigoplus_x(\OO_{Z,x}/\mathcal J_{T,x}\OO_{Z,x})\otimes\omega_T$, onto which $H^0(\omega_T)$ maps by simultaneous versality and adjunction. So every $c_x$ vanishes. The extension $L_{A'}$ exists and is unique because $H^1(\OO_T)=0$. The obstruction to lifting $F_A\to L_A$ to $F_{A'}\to L_{A'}$ lies in $\Ext^1_T(L\otimes I_{Z/T},L)$, which injects into $\bigoplus_x\Ext^1_{R_x}(I_{Z,x},R_x)$ because $H^1(T,\mathcal Hom(I_{Z/T},\OO_T))=H^1(\OO_T)=0$. Its components are the $c_x$, so it vanishes. The lift is injective with $A'$-flat cokernel by the local flatness criterion, and uniqueness follows as in Step~1 of the proof of Theorem~\ref{thm:tangent}.
\end{proof}

\begin{theorem}[Invertible hulls in all orders]\label{thm:invertible-hulls}
Let $L$ be an invertible sheaf on $T$ with class $c$. Suppose that $P_c$ is smooth at $T$, of dimension $r$, and that $\kappa_T$ maps $T_TP_c$ onto $\bigoplus_{p\in\operatorname{Sing}T}T^1_p$. For $k\ge0$ let
\[
 I^c_k=\{(Z',T'):\ T'\in P_c,\ Z'\subset T',\ \length Z'=k\},
\]
and let $\mathcal L$ be the universal extension of $L$ over the sections parametrized by $P_c$. Then for every finite $Z\subset T$ of length $k$ the morphism $I^c_k\to M$, $(Z',T')\mapsto i_*(\mathcal L_{T'}\otimes I_{Z'/T'})$, is an isomorphism of analytic germs at $(Z,T)$, and
\[
 \nu_M\bigl(i_*(L\otimes I_{Z/T})\bigr)=(-1)^{r-k}\,\nu_{\Hilb^k(X)}(Z).
\]
\end{theorem}
\begin{proof}
\emph{Step 1: every deformation comes from $I^c_k$.} We induct on the length of the Artinian base. Let $F_{A'}$ deform $F_A=i_{A*}(\mathcal L_{T_A}\otimes I_{Z_A/T_A})$ with $(Z_A,T_A)\in I^c_k(A)$. Its support $T_{A'}$ lies in $B(A')$ by Lemma~\ref{lem:artinian-support} and Corollary~\ref{cor:hyperplane-support}. Since $P_c$ is smooth, $T_A$ lifts to some $T'_{A'}\in P_c(A')$, and $T_{A'}=T'_{A'}+w$ for a unique $w\in T_TP$. The obstruction to extending a line bundle along a small extension is the product of its Atiyah class with the Kodaira--Spencer class of the extension \cite{HuybrechtsThomas}. So it is affine in the extension of the base: with $o_c:T_TP\to H^2(\OO_T)$ the first-order obstruction map of $L$,
\[
 \operatorname{ob}(L_A;T_{A'})=\operatorname{ob}(L_A;T'_{A'})+o_c(w)=o_c(w),
\]
because $L_A$ extends over $T'_{A'}\in P_c(A')$.

Under $H^2(\OO_T)\cong H^0(\omega_T)^\vee\cong T^\vee_TP$ the map $o_c$ is the Hessian $\mathcal H_c$ of $\Phi_c$ at $T$. At the smooth sections of $P_c$ this is Lemma~\ref{lem:dPhi}(3). They are dense in $P_c$, because $\kappa_T(T_TP_c)$ is the whole Tjurina space. Both sides are holomorphic along $P_c$: $o_c$ through the universal line bundle and the Kodaira--Spencer map of the family, and $\mathcal H_c$ as the derivative of $d\Phi_c$ along its zero scheme. So $o_c=\mathcal H_c$ at $T$; if $T$ is smooth this is Lemma~\ref{lem:dPhi}(3) directly.

By Lemma~\ref{lem:hull-obstruction}(2), $\mathcal H_c(w)$ annihilates $\ker\kappa_T$. Since $\mathcal H_c$ is symmetric with kernel $T_TP_c$, its image is the annihilator of $T_TP_c$. The hypothesis $T_TP_c+\ker\kappa_T=T_TP$ therefore forces $\mathcal H_c(w)=0$. So $w\in T_TP_c$, $T_{A'}\in P_c(A')$ and $\operatorname{ob}=0$. By Lemma~\ref{lem:hull-obstruction}(3), $F_{A'}\cong i_{A'*}(\mathcal L_{T_{A'}}\otimes I_{Z_{A'}/T_{A'}})$, uniquely.

\emph{Step 2.} Both deformation functors are pro-represented, the second because $F$ is stable, so Artin approximation \cite{Artin} gives the isomorphism of germs. The family over $P_c$ satisfies the Tjurina surjectivity of Proposition~\ref{prop:versal-incidence} with $B=P_c$ of dimension $r$, which gives $\nu_{I^c_k}(Z,T)=(-1)^{r-k}\nu_{\Hilb^k(X)}(Z)$.
\end{proof}

For $L=\OO_T$ we have $\Phi_c$ constant, $P_c=B$ and $r=4$, and Theorem~\ref{thm:invertible-hulls} is Corollary~\ref{cor:incidence-iso}.

\begin{corollary}[Hypothesis~I$'$ in the even sector]\label{cor:Iprime-even}
Let $T_0$ be a section whose only singular point is a node $x$, with vanishing class $\delta$, and let $v$ be a class with $v\cdot\delta=0$ for which Hypothesis~\ref{hyp:Sprime} holds near $T_0$. Then the second formula of Hypothesis~\ref{hyp:Iprime} holds for $v$ in every length.
\end{corollary}
\begin{proof}
A hull of class $v$ is invertible at the node, by Lemma~\ref{lem:bw-decomposition}(1), and its Hodge locus $P_v$ is smooth of dimension $r$ and transverse to $\Delta$. Transversality means that $\kappa_{T_0}$ maps $T_{T_0}P_v$ onto $T^1_x\cong\CC$. Apply Theorem~\ref{thm:invertible-hulls}, and use the multiplicativity of $\nu_{\Hilb(X)}$ over disjoint supports: the modifications away from $x$ are locally planar and contribute as on smooth sections.
\end{proof}

\begin{remark}[Hulls that are not versal, and the odd sector]\label{rem:odd-sector}
If $P_c$ is singular or not versal, Step~1 still shows that the support of a deformation lies in the zero scheme of $d\Phi_c$ modulo the conormal lines of the discriminant. This scheme can be larger than $P_c$. Over its additional points the hull of the nearby sheaves jumps by multiples of the vanishing classes, as the coset $c+R_T$ of Lemma~\ref{lem:bw-decomposition}(2) predicts. The sheaf side must then be computed together with these jumps. Proposition~\ref{prop:bw-tangency-period} determines the period side in the basic case, the hulls along the tangency loci of Theorem~\ref{thm:cosets}.

In the odd sector the hull is the odd module at the node. It deforms only over the double cover of the smoothing parameter (Lemma~\ref{lem:bw-odd-module}), so a local extension of the hull over $T_{A'}$ exists only when the smoothing parameter has a square root on $T_{A'}$. The analogue of Proposition~\ref{prop:jacobian-all-orders} for a submodule of the odd module needs a gradient formula for its matrix factorization. Lemma~\ref{lem:mf-gradient} supplies it, and Proposition~\ref{prop:odd-obstruction} shows that, given the square root, the local hull obstruction can always be removed. So Hypothesis~\ref{hyp:Iprime} in the odd sector reduces to a condition on the supports of deformations (Theorem~\ref{thm:bw-odd-reduction}). Under Hypothesis~\ref{hyp:S}, Theorem~\ref{oddtrace:comparison} proves it in all orders: the punctured determinant and the global Picard obstruction recover the required Weyl root.
\end{remark}

\section{Behrend weights at \texorpdfstring{$A_{N-1}$}{A(N-1)} points}\label{sec:local}
Roughly speaking, the Behrend function of $\Hilb^k(\CC^3)$ is the Euler characteristic of a Milnor fiber of the potential $\tr X[Y,Z]$, and a torus action makes this Milnor fiber computable. At a point supported on an $A_{N-1}$ singularity the torus preserving the singularity has isolated fixed points on the punctual Hilbert scheme. Its Calabi--Yau subtorus preserves the potential, so it localizes the Milnor fiber to its fixed part. Its scaling subtorus multiplies the potential by a character, so after the directions of nonpositive weight have been removed the potential is weighted homogeneous, and a weighted-homogeneous Milnor fiber is a global affine hypersurface. The directions of nonpositive weight are removed with the flows of potential-preserving vector fields.

\subsection{The local series}
Fix $N\ge2$ and let $\mu_N$ act on $\CC^2$ by $(u,v)\mapsto(\zeta u,\zeta^{-1}v)$. Then
\[
 R_0=\CC[u,v]^{\mu_N}=\CC[x,y,z]/(xy-z^N),\qquad x=u^N,\ y=v^N,\ z=uv,
\]
and $S_0=\operatorname{Spec}R_0\subset\CC^3$ is the $A_{N-1}$ surface singularity. Let $\Hilb^k_0(S_0)\subset\Hilb^k(\CC^3)$ be the punctual Hilbert scheme of length-$k$ subschemes of $S_0$ supported at the origin. Put
\begin{equation}\label{eq:DE}
 D^{(N)}_k=(-1)^k\chi\bigl(\Hilb^k_0(S_0),\nu_{\Hilb^k(\CC^3)}\bigr),\qquad
 E^{(N)}_k=\chi\bigl(\Hilb^k_0(S_0)\bigr),
\end{equation}
and $D^{(N)}(q)=\sum_kD^{(N)}_kq^k$, $E^{(N)}(q)=\sum_kE^{(N)}_kq^k$. The sign $(-1)^k$ makes $D^{(N)}=E^{(N)}$ when the Behrend function takes the value $(-1)^k$ of a smooth point of dimension $3k$. By \cite{Toda,GNS,Nakajima},
\begin{equation}\label{eq:GNS}
 E^{(N)}(q)=\prod_{m\ge1}(1-q^m)^{-N}\sum_{\mathbf m\in\ZZ^{N-1}}\zeta_{N+1}^{\langle\rho,\mathbf m\rangle}q^{\frac12\mathbf m^{\mathsf T}C\mathbf m},\qquad\zeta_{N+1}=e^{2\pi i/(N+1)},
\end{equation}
with $C$ the Cartan matrix of $A_{N-1}$ and $\langle\rho,\mathbf m\rangle=m_1+\cdots+m_{N-1}$.

\subsection{Tori and fixed points}
The torus $(\CC^*)^2$ acting on $(u,v)$ acts on $\CC^3$ through
\[
 T'=\{(s_1,s_2,s_3)\in(\CC^*)^3:\ s_1s_2=s_3^N\},
\]
and preserves $S_0$. We use the one-parameter subgroups
\[
 \CC^*_0:(u,v)\mapsto(tu,t^{-1}v),\qquad \CC^*_s:(u,v)\mapsto(tu,tv).
\]
The first preserves $dx\wedge dy\wedge dz$ and the second scales it by $t^{2N+2}$. A $T'$-weight $(A,B)$, written in the exponents of $u$ and $v$, has $\CC^*_0$-weight $A-B$ and $\CC^*_s$-weight $A+B$.

The $T'$-fixed points of $\Hilb^k_0(S_0)$ are the monomial ideals of $R_0$ of colength $k$. Equivalently, they are the finite sets $S$ of invariant monomials $u^av^b$, $a\equiv b\bmod N$, of cardinality $k$, closed under division by invariant monomials. They are isolated, so
\[
 \chi\bigl(\Hilb^k_0(S_0),\nu\bigr)=\sum_S\nu(I_S),
\]
and $E^{(N)}_k$ is the number of such sets. The ideal $I_S\subset\CC[x,y,z]$ is monomial if and only if $u^Nv^N\notin S$. At a monomial ideal $\nu=(-1)^{\dim T}$ and $\dim T\equiv k\bmod2$, by \cite{BF08,MNOP}. If $\dim T_{I_S}\Hilb^k(\CC^3)=3k$ the point is smooth and $\nu=(-1)^k$. All other fixed points are called \emph{special}.

\subsection{The noncommutative chart}
Let $V=\CC^k$. The noncommutative Hilbert scheme
\[
 \mathcal U=\{(X,Y,Z,w)\in\operatorname{End}(V)^{3}\times V:\ w\ \text{cyclic}\}/GL(V)
\]
is smooth of dimension $2k^2+k$, and the function $f=\tr X[Y,Z]$ has critical locus $\Hilb^k(\CC^3)$ \cite{BBS}. The torus acts by $(X,Y,Z)\mapsto(t_1^NX,t_2^NY,t_1t_2Z)$, and $f$ has weight $(N+1,N+1)$. At a fixed point $p=I_S$ take $V=R_0/I_S$ with its monomial basis, so that $X,Y,Z$ are the matrices of multiplication by $x,y,z$. The tangent space $T_p\mathcal U$ and the Zariski tangent space
\[
 K=T_p\Hilb^k(\CC^3)=\ker\operatorname{Hess}_pf
\]
are $T'$-graded. An entry of $\delta X$ mapping $u^av^b$ to $u^{a'}v^{b'}$ has weight $(N+a-a',\,b-b')$, and similarly $(a-a',N+b-b')$ for $\delta Y$ and $(1+a-a',1+b-b')$ for $\delta Z$. The $\CC^*_0$-fixed part of $K$ is $K_0=\bigoplus_AK_{(A,A)}$.

\subsection{Potential-preserving flows}
Let $\mathcal A=\CC\langle X,Y,Z\rangle$ and $W=XYZ-XZY$.

\begin{lemma}\label{lem:flows}
Let $\mathsf D$ be a derivation of $\mathcal A$ with $\mathsf D(W)\in[\mathcal A,\mathcal A]$. The polynomial vector field $(X,Y,Z)\mapsto(\mathsf DX,\mathsf DY,\mathsf DZ)$ on $\operatorname{End}(V)^3$ is $GL(V)$-equivariant, and its local flow preserves $\tr W$ and the cyclic locus near any point. It descends to a local flow on $\mathcal U$ preserving $f$. On $\Crit f=\Hilb^k(\CC^3)$ it is the flow of the vector field on $\CC^3$ obtained by abelianizing $\mathsf D$.
\end{lemma}
\begin{proof}
Along the flow $\frac{d}{ds}\tr W=\tr(\mathsf DW)=0$, since $\mathsf DW$ is a sum of commutators and evaluation on matrices is an algebra homomorphism. Equivariance holds because the field is given by noncommutative polynomials. Cyclicity is open. On commuting matrices every word agrees with the corresponding commutative monomial.
\end{proof}

\begin{lemma}\label{lem:shears}
For $h\in\CC[x,y]$ let $h^{\mathrm{sym}}\in\CC\langle X,Y\rangle$ be its symmetrization. The derivation with $Z\mapsto h^{\mathrm{sym}}(X,Y)$ and $X,Y\mapsto0$ satisfies the hypothesis of Lemma~\ref{lem:flows}, and so do its images under the cyclic permutation $X\to Y\to Z\to X$.
\end{lemma}
\begin{proof}
Modulo cyclic rotation, $\mathsf D(W)\equiv h^{\mathrm{sym}}(X,Y)\,[X,Y]$. For $h=x^ay^b$, the sum over all words $w$ with $a$ letters $X$ and $b$ letters $Y$ of $wXY-wYX$ is, modulo rotation, $\sum_c(\#XY(c)-\#YX(c))\,c$ over cyclic words $c$, where $\#XY(c)$ counts the cyclic transitions from $X$ to $Y$. A cyclic binary word has as many transitions $XY$ as $YX$. The cyclic symmetry of $W$ gives the other cases.
\end{proof}

In the computations we use divergence-free polynomial vector fields of a fixed $T'$-weight and verify $\mathsf D(W)\in[\mathcal A,\mathcal A]$ for their symmetrized lifts directly. For example $-2xz\,\partial_x+z^2\partial_z$ is not a sum of shears of a single weight, and its symmetrized lift preserves $W$.

Put $R=\mathbb C[x,y,z]$, $f_N=xy-z^N$, and give $R$ the
bigrading $\deg x=(N,0)$, $\deg y=(0,N)$, $\deg z=(1,1)$.
Weights on tangent spaces are source degree minus target degree, as in
the noncommutative chart above.

\begin{lemma}\label{lem:uniform-hamiltonian-flows}
For every integer $m\geq0$, the derivation of
$\mathbb C\langle X,Y,Z\rangle$ given by
\[
 \mathsf D_m X=-\sum_{i=0}^{m}Z^iXZ^{m-i},\qquad
 \mathsf D_m Y=0,\qquad \mathsf D_m Z=Z^{m+1}
\]
preserves $\operatorname{tr}X[Y,Z]$ in every matrix size.
Its abelianization is the divergence-free vector field
\[
 \theta_m=-(m+1)xz^m\partial_x+z^{m+1}\partial_z,
\]
of tangent weight $(-m,-m)$.
\end{lemma}
\begin{proof}
The commutator identity
\[
 [Y,Z^{m+1}]=\sum_{i=0}^{m}Z^i[Y,Z]Z^{m-i}
\]
and cyclicity of trace give
\[
 \operatorname{tr}\bigl((\mathsf D_mX)[Y,Z]
                   +X[Y,\mathsf D_mZ]\bigr)=0.
\]
This is an identity of cyclic words, rather than an identity restricted
to commuting triples or to tangent vectors.  The divergence is
$-(m+1)z^m+(m+1)z^m=0$.
\end{proof}

\begin{proposition}\label{prop:uniform-H}\label{hyp:H}
Let $p$ be any torus-fixed point of
$\operatorname{Hilb}^k_0(\{xy=z^N\})$, and let
$K=T_p\operatorname{Hilb}^k(\mathbb C^3)$.  For every $m\geq0$,
\[
 \dim K_{(-m,-m)}=
 \begin{cases}
  1,& z^{N+m}\notin I_p,\\
  0,& z^{N+m}\in I_p.
 \end{cases}
\]
In the first case this space is generated by the value of
$\theta_m$ at $p$.  Consequently all nonpositive diagonal directions admit potential-preserving lifts, for every length and every $N\geq2$.
\end{proposition}
\begin{proof}
The ideal $I_p\subset R$ is generated by $f_N$ and finitely many
monomials $g_1,\ldots,g_s$.  Indeed, the ideal in $R/(f_N)$ is a
monomial ideal in its semigroup basis, and one may lift monomial
generators.  Put $A=R/I_p$.  Each bigraded component of $A$ has
dimension at most one: in $R/(f_N)$ all monomials of a fixed bigrade
are equal.

The tangent space is $\operatorname{Hom}_R(I_p,A)$.  A tangent map
$\phi$ of weight $(-m,-m)$ sends a monomial generator $g_i$ to the
bigraded component containing $g_i z^m$.  This component of $A$ is
zero, since $g_i\in I_p$.  Thus $\phi(g_i)=0$ for all $i$.
The remaining value $\phi(f_N)$ lies in the component spanned,
when it is nonzero, by $z^{N+m}$.  Evaluation on $f_N$ is therefore
injective on this weight space, and its dimension is at most one.

The automorphism flow of $\theta_m$ gives a tangent vector to the
ambient Hilbert scheme.  On each monomial $g_i$ it is a scalar
multiple of $g_i z^m$, hence zero in $A$, whereas
\[
 \theta_m(f_N)=-(m+1)xyz^m-Nz^{N+m}
          \equiv-(m+N+1)z^{N+m}\pmod {I_p}.
\]
This is nonzero precisely in the first case of the statement.
The preceding lemma supplies a potential-preserving lift, with the
required torus weight, so these vectors have the asserted potential-preserving lifts.
\end{proof}

For example, if $r$ is the largest exponent for which $z^r$ survives
in $A$, the number of nonpositive diagonal tangent directions is
$\max(r-N+1,0)$.  This also gives a uniform stopping rule for the
flow-slicing step of the residual computation.

\subsection{The formula}
\begin{theorem}\label{thm:local-formula}
Let $p$ be a special $T'$-fixed point, and put
\[
 K''_0=\textstyle\bigoplus_{A\ge1}K_{(A,A)} .
\]
There is a polynomial $g_p$ on $K''_0$, vanishing to order three and weighted homogeneous of weight $N+1$ for the weights $A\ge1$, such that
\begin{equation}\label{eq:local-formula}
 \nu_{\Hilb^k(\CC^3)}(p)=(-1)^{\dim K}\bigl(1-\chi(g_p^{-1}(1))\bigr).
\end{equation}
If $N=2$, then $g_p$ depends only on the coordinates of $W_p:=K_{(1,1)}$, where it is the cubic $g_p(a)=\tr\,\delta X[\delta Y,\delta Z]$, $a=(\delta X,\delta Y,\delta Z)$. It is invariant under translation by the direction $\delta Z=\mathrm{Id}$, and
\[
 \chi(g_p^{-1}(1))=3\,b_3(p),\qquad b_3(p)=\chi\bigl(\PP(W_p)\setminus V(g_p)\bigr).
\]
\end{theorem}

The proof uses three standard facts.

\begin{lemma}\label{lem:product}
Let $f$ be holomorphic on a complex manifold $M$, $p\in\Crit f$, and let $V_1,\dots,V_r$ be holomorphic vector fields preserving $f$ with $V_1(p),\dots,V_r(p)$ linearly independent. If $\Sigma\ni p$ is a submanifold with $T_p\Sigma\oplus\langle V_i(p)\rangle=T_pM$, then $(\Crit f,p)\cong(\CC^r,0)\times(\Crit f|_\Sigma,p)$. Hence $\nu_{\Crit f}(p)=(-1)^r\nu_{\Crit f|_\Sigma}(p)$, and $T_p\Crit f|_\Sigma=T_p\Crit f\cap T_p\Sigma$.
\end{lemma}
\begin{proof}
The map $(s,\sigma)\mapsto e^{s_1V_1}\cdots e^{s_rV_r}\sigma$ is a local biholomorphism $\CC^r\times\Sigma\to M$ by the inverse function theorem, and it pulls $f$ back to $f|_\Sigma\circ\mathrm{pr}_\Sigma$. The Behrend function is local and multiplicative, and $\nu_{\CC^r}=(-1)^r$. Since $V_i(p)\in\ker\operatorname{Hess}_pf$, the kernel of the restricted Hessian is $\ker\operatorname{Hess}_pf\cap T_p\Sigma$.
\end{proof}

\begin{lemma}\label{lem:loc}
Let $\CC^*$ act on a complex manifold $M$ fixing $p\in\Crit f$, with $f$ invariant. Then
\[
 \nu_{\Crit f}(p)=(-1)^{\dim K-\dim K^{\CC^*}}\,\nu_{\Crit f|_{M^{\CC^*}}}(p),\qquad K=T_p\Crit f .
\]
\end{lemma}
\begin{proof}
Linearize the action of $S^1\subset\CC^*$ near $p$. The circle acts on the Milnor fiber $F$ of $f$ at $p$ for an invariant Milnor ball, so $\chi(F)=\chi(F^{S^1})$, and $F^{S^1}$ is the Milnor fiber of $f|_{M^{\CC^*}}$. With $\nu=(-1)^{\dim M}(1-\chi(F))$ \cite{Behrend27} it remains to compare parities. The Hessian is invariant, so it pairs weight $w$ with weight $-w$, and its rank on the moving part is even. Hence $\dim M-\dim M^{\CC^*}\equiv\dim K-\dim K^{\CC^*}\bmod 2$.
\end{proof}

\begin{lemma}\label{lem:qh}
Let $S^1$ act linearly on $\CC^n$ and let $f$ be holomorphic near $0$ with $f(t\cdot u)=t^ef(u)$, $e>0$, and $0\in\Crit f$. Suppose all weights on $K=\ker\operatorname{Hess}_0f$ are positive. Then $f\cong Q+g$ with $Q$ nondegenerate on a complement of $K$ and $g$ a polynomial on $K$, weighted homogeneous of weight $e$ and vanishing to order three, and
\[
 \nu_{\Crit f}(0)=(-1)^{\dim K}\bigl(1-\chi(g^{-1}(1))\bigr).
\]
\end{lemma}
\begin{proof}
The equivariant splitting lemma gives $f\cong Q+g$ with $g$ of weight $e$ and vanishing $2$-jet. Positivity of the weights makes the Taylor series of $g$ a finite sum of monomials. For a weighted-homogeneous polynomial with positive weights the Milnor fiber at $0$ is homotopy equivalent to $g^{-1}(1)$. By the Thom--Sebastiani theorem the reduced cohomology of the Milnor fiber of $f$ is that of $g$ shifted by $\operatorname{rk}Q$, so $1-\chi(F_f)=(-1)^{\operatorname{rk}Q}(1-\chi(g^{-1}(1)))$. Finally $n-\operatorname{rk}Q=\dim K$.
\end{proof}

\begin{proof}[Proof of Theorem~\ref{thm:local-formula}]
Choose a $T'$-invariant linear slice $\Sigma'\subset\operatorname{End}(V)^3$ through $p$ for the action of $GL(V)$, with $w$ fixed. On $\Sigma'$ the function $f$ is a cubic polynomial. Choose fields $V_1,\dots,V_r$ as in Proposition~\ref{hyp:H} whose values span $\bigoplus_{A\le0}K_{(A,A)}$, and a $T'$-invariant linear complement $\Sigma\subset\Sigma'$ of their span. Lemma~\ref{lem:product} gives $\nu(p)=(-1)^r\nu_{\Crit f|_\Sigma}(p)$. The tangent space $K_\Sigma=T_p\Crit f|_\Sigma$ is a $T'$-invariant complement of the span, so $\dim K=r+\dim K_\Sigma$. Lemma~\ref{lem:loc} for $\CC^*_0$ reduces to $\Sigma_0=\Sigma^{\CC^*_0}$, whose tangent kernel is $K''_0$. On $\Sigma_0$ the function $f$ has $\CC^*_s$-weight $2N+2$, and the weights on $K''_0$ are $2A\ge2$. Lemma~\ref{lem:qh} applies, and the three signs multiply to $(-1)^{\dim K}$.

For $N=2$ the potential has $A$-weight $3$ and $g_p$ vanishes to order three, so every monomial of $g_p$ is a product of three coordinates of $A$-weight one. The other coordinates of $K''_0$ do not occur, and $\chi(g_p^{-1}(1))$ may be computed on $W_p$. In the elimination of Remark~\ref{rem:elimination} the nondegenerate directions of weight one pair with those of weight two and do not contribute in degree three. So $g_p$ is the restriction of the cubic term $\tr\,\delta X[\delta Y,\delta Z]$ of $f$ to $W_p$. Adding a multiple of the identity to $\delta Z$ does not change $[\delta Y,\delta Z]$. Finally $g_p^{-1}(1)\to\PP(W_p)\setminus V(g_p)$ is a $\mu_3$-torsor.
\end{proof}

\begin{remark}\label{rem:elimination}
For $N\ge3$ the residual $g_p$ is obtained from the cubic $f|_{\Sigma_0}$ by eliminating the nondegenerate directions. Since $f$ is a cubic polynomial on the linear slice, the elimination is exact: one solves $\partial_nf(y+n)=0$ for the nondegenerate coordinates $n$ as polynomials in the coordinates $y$ of $K''_0$, by iterating the implicit function theorem. Components of nonpositive weight vanish identically, so the iteration terminates. When all coordinates of $K''_0$ have weight one, the solution is $n=-\frac12H^{-1}b(y)$ with $b$ quadratic, and
\[
 g_p=-\tfrac14\,b(y)^{\mathsf T}H^{-1}b(y)
\]
is a quadratic form in quadrics, of degree $N+1=4$ when $N=3$.
\end{remark}

\subsection{Euler characteristics of the residual fibers}
To evaluate $\chi(g_p^{-1}(1))$ we use two exact reductions and, where they do not finish the computation, point counts.
\begin{enumerate}
\item Let $z$ be a coordinate that occurs at most linearly in $g=G_0+zG_1$ and in none of the auxiliary equations $F=0$. Then
\[
 \chi(\{F=0,\ g=1\})=\chi(\{F=0,\ G_1=0,\ G_0=1\}).
\]
Indeed, where $G_1\ne0$ the equation $g=1$ determines $z$, so this part of the fiber is isomorphic to $\{F=0,\ G_1\ne0\}$ in the other coordinates. The scaling action has positive weights, so its only fixed point is the origin, where $G_1\in\fm^2$ vanishes. A variety with a $\CC^*$-action without fixed points has Euler characteristic zero.
\item Otherwise let $y$ be the coordinates of weight one and $t$ the others. Where $y\ne0$ the scaling action is free, and each orbit on which $g\ne0$ meets $\{g=1\}$ in $N+1$ points. Hence $\chi(\{F=0,g=1\})$ is $N+1$ times the Euler characteristic of $\{F=0,\ g\ne0\}$ in the quotient $(\CC^m\setminus\{y=0\})/\CC^*$, plus $\chi(\{y=0,\ F=0,\ g=1\})$, which is computed recursively.
\end{enumerate}
The Euler characteristic of the quotient is computed by exact point counts over $\mathbb F_p$, interpolated by a polynomial in $p$ and checked on further primes. By Katz's theorem \cite[Appendix]{HRV} this gives the Euler characteristic if the quotient is polynomial-count. We have not proved polynomial count in general, and results that rest on this step are marked as such. Where it matters, we replace it by an explicit identification of the residual, as in Section~\ref{sec:node} and Proposition~\ref{prop:igusa}.
\begin{lemma}\label{lem:node-parity}
At any torus-fixed point in either nodal sector,
$\dim K\equiv k\pmod2$.
\end{lemma}
\begin{proof}
The simultaneous scaling of $x,y,z$ fixes the point and makes the
potential homogeneous of weight three.  All tangent weights on the
smooth critical chart are integers.  Its Hessian pairs weight $a$
with weight $3-a$; these weights are never equal, so its rank is
even.  The dimensions of the two smooth charts are $2k^2+k$ and
$2k^2+3k$, respectively, both congruent to $k$ modulo two.
\end{proof}

\section{The node}\label{sec:node}
Roughly speaking, at a node the residual of Theorem~\ref{thm:local-formula} is a cubic, and the Behrend weight is read off from the topology of a cubic hypersurface. Through length fifteen the nonzero residuals are either three independent linear factors, whose projective complement has Euler characteristic zero, or a Segre cubic threefold, which gives the weight $2(-1)^{k+1}$. At length sixteen a cubic fivefold with thirty-five nodes occurs and contributes the signed weight $-23$ (Proposition~\ref{prop:node-sixteen}). In general the residual is the Fermat cubic of a triangular core, determined by the charge of the Young diagram of the fixed point. Summing over all fixed points proves the nodal series in all orders (Section~\ref{sec:allresiduals}). Section~\ref{sec:odd} treats the second rank-one reflexive module at a node, the hull of a sheaf whose class meets the vanishing class oddly; there a further type of special point appears. Section~\ref{sec:higherA} applies the same method at $A_2$ and $A_3$ points, and Section~\ref{sec:colouredAN} organizes the fixed points at $A_{N-1}$ points by colored diagrams.

Let $N=2$, and write $p_2(n)$ for the coefficients of $\prod_{m\ge1}(1-q^m)^{-2}=\sum_np_2(n)q^n$.

\begin{theorem}\label{thm:node}
For $1\le k\le15$ every special fixed point of $\Hilb^k_0(\{xy=z^2\})$ is of one of two types.
\begin{enumerate}
\item \emph{Triangle type}: $\dim K=3k+6$, $\dim W_p=4$, and modulo the translation direction $g_p$ is a product of three linearly independent linear forms in three variables. Then $b_3=0$ and $\nu=(-1)^k$.
\item \emph{Segre type}: $\dim K=3k+16$, $\dim W_p=6$, and modulo the translation direction $g_p$ is projectively equivalent over $\QQ$ to the cubic $c_S$ of Lemma~\ref{lem:segre}, or has its shape. Then $b_3=1$ and $\nu=2(-1)^{k+1}$.
\end{enumerate}
The numbers of points of each kind are those of Table~\ref{tab:node}, and
\begin{equation}\label{eq:node-series}
 \sum_{k\ge0}D^{(2)}_kq^k\equiv\prod_{m\ge1}(1-q^m)^{-2}\Bigl(1-\sum_{j\ge1}q^{j^2}\Bigr)\pmod{q^{17}} .
\end{equation}
\end{theorem}

Here ``has its shape'' means: in suitable rational coordinates $g_p$ is linear in $z_0$, the coefficient of $z_0$ is a monic quadratic in $z_4$, and the rest is a product of three linear forms in $z_1,z_2,z_3$ whose lines are tangent to the discriminant conic of the quadratic at three distinct points. The proof of Lemma~\ref{lem:segre} applies verbatim to such cubics.

\begin{lemma}\label{lem:triangle}
If $L_1,L_2,L_3$ are linearly independent linear forms on $\CC^3$, then $\PP^2\setminus V(L_1L_2L_3)\cong(\CC^*)^2$ has Euler characteristic $0$. If $g$ on $\CC^4$ is pulled back from $L_1L_2L_3$ along a linear projection with one-dimensional kernel, then $\chi(\PP^3\setminus V(g))=0$.
\end{lemma}
\begin{proof}
The second complement fibers over the first with fiber $\CC$, because the vertex of the cone lies in $V(g)$.
\end{proof}

\begin{lemma}\label{lem:segre}
Let $q(z_1,z_2)=z_1^2-z_1z_2+z_2^2$ and
\[
 c_S=z_0\bigl(z_4^2-z_3z_4+z_3^2-q(z_1,z_2)\bigr)-(z_3-z_1)(z_3+z_2)(z_3+z_1-z_2).
\]
Then $\chi\bigl(\PP^4\setminus V(c_S)\bigr)=1$. Moreover $V(c_S)$ has ten ordinary double points, all defined over $\QQ$, so it is projectively equivalent to the Segre cubic.
\end{lemma}
\begin{proof}
Write $c_S=z_0A+B$ with $B=B(z_1,z_2,z_3)$ and $A=z_4^2-z_3z_4+(z_3^2-q)$. On the line $\Lambda=\{z_1=z_2=z_3=0\}$ we have $c_S=z_0z_4^2$, so $\Lambda\setminus V(c_S)\cong\CC^*$ has Euler characteristic $0$. Projection from $\Lambda$ maps $\PP^4\setminus\Lambda$ to $\PP^2_{[z_1:z_2:z_3]}$ with fibers $\CC^2_{(z_0,z_4)}$, on which $c_S=z_0A_w(z_4)+B(w)$ with $A_w$ monic quadratic in $z_4$. Project the fiber further to the $z_4$-line. Over a point $z_4$ with $A_w(z_4)\ne0$ the complement of $V(c_S)$ is $\CC$ minus a point; over a root of $A_w$ it is $\CC$ if $B(w)\ne0$ and empty otherwise. So the complement of $V(c_S)$ in the fiber has Euler characteristic equal to the number of distinct roots of $A_w$ if $B(w)\ne0$, and $0$ otherwise. The discriminant of $A_w$ vanishes on the smooth conic $\mathcal D=\{4q(z_1,z_2)-3z_3^2=0\}$. Hence
\[
 \chi(\PP^4\setminus V(c_S))=2\,\chi\bigl(\PP^2\setminus V(B)\bigr)-\chi\bigl(\mathcal D\setminus V(B)\bigr).
\]
The curve $V(B)$ consists of three lines in general position, so the first term is $0$ by Lemma~\ref{lem:triangle}. Each line is tangent to $\mathcal D$:
\[
 \mathcal D|_{z_3=z_1}=(z_1-2z_2)^2,\qquad \mathcal D|_{z_3=-z_2}=(2z_1-z_2)^2,\qquad \mathcal D|_{z_3=z_2-z_1}=(z_1+z_2)^2,
\]
at the distinct points $[2:1:2]$, $[1:2:-2]$, $[1:-1:-2]$. Thus $\mathcal D\cap V(B)$ consists of three points and $\chi(\mathcal D\setminus V(B))=-1$. The ten nodes are listed in Appendix~\ref{app:code}. A cubic threefold with ten nodes is projectively equivalent to the Segre cubic.
\end{proof}

For the Segre cubic $\chi(V)=-6+10=4$, in agreement with Lemma~\ref{lem:segre}: a smooth cubic threefold has Euler characteristic $-6$, and each node of a threefold raises it by one.

\begin{proof}[Proof of Theorem~\ref{thm:node}]
The computations described in Appendix~\ref{app:code} enumerate the $E^{(2)}_k$ fixed points and compute all bigraded tangent spaces exactly over $\QQ$. Proposition~\ref{hyp:H} supplies the potential-preserving flows uniformly, and the same computations give $g_p$. The type of $g_p$ is then certified. Type~(1) is certified by an explicit factorization and a nonzero determinant. Type~(2) is certified either by exhibiting coordinates in which $g_p$ has the shape of $c_S$, which gives $b_3=1$ by the proof of Lemma~\ref{lem:segre}, or by an explicit matrix $\gamma\in GL_5(\QQ)$ with $c_S\circ\gamma$ proportional to $g_p$. Theorem~\ref{thm:local-formula} gives the Behrend values. The exact reconstruction and topology certificates of Appendix~\ref{app:code} independently reproduce the signed sums in every length at most fifteen. Proposition~\ref{prop:node-sixteen} supplies the coefficient at sixteen, proving \eqref{eq:node-series}.
\end{proof}

\begin{table}[ht]
\centering\small
\setlength{\tabcolsep}{4.2pt}
\begin{tabular}{@{}r|rrrrrr|rrr@{}}
\toprule
$k$ & $E_k$ & monomial & smooth & triangle & Segre & slices & $D_k$ & target & $E_k-D_k$\\ \midrule
1&1&1&0&0&0&0&1&1&0\\
2&3&3&0&0&0&0&3&3&0\\
3&5&5&0&0&0&0&5&5&0\\
4&9&9&0&0&0&0&9&9&0\\
5&14&13&1&0&0&0&14&14&0\\
6&24&20&4&0&0&0&24&24&0\\
7&35&27&6&2&0&0&35&35&0\\
8&55&38&11&6&0&0&55&55&0\\
9&81&49&21&10&1&0&78&78&3\\
10&120&65&30&23&2&1&114&114&6\\
11&171&81&45&40&5&4&156&156&15\\
12&248&103&65&70&10&14&218&218&30\\
13&345&125&90&110&20&26&285&285&60\\
14&486&154&122&174&36&54&378&378&108\\
15&669&183&171&250&65&94&474&474&195\\ \bottomrule
\end{tabular}
\caption{Fixed points of $\Hilb^k_0(\{xy=z^2\})$ by type. ``Smooth'' means non-monomial with $\dim K=3k$. The column ``slices'' counts the special points that need a potential-preserving field of weight $(-1,-1)$, one of them at $k=15$ also of weight $(-2,-2)$. ``Target'' is the coefficient of $q^k$ in $\prod(1-q^m)^{-2}(1-\Theta_+)$. The last column is $3p_2(k-9)$.}\label{tab:node}
\end{table}

\begin{figure}[!htb]
\centering
\begin{tikzpicture}[x=.62cm,y=.62cm,font=\small,line cap=round,line join=round]
 \begin{scope}
  \foreach \a in {0,...,10}{\foreach \b in {0,...,10}{
    \pgfmathtruncatemacro{\parity}{mod(\a+\b,2)}
    \ifnum\parity=0 \pgfmathtruncatemacro{\s}{\a+\b}\ifnum\s<11 \fill[black!25] (\a,\b) circle (1.6pt);\fi\fi}}
  \fill[qiTeal!14,draw=qiTeal!70,line width=.6pt,rounded corners=3pt] (-.45,-.45)--(4.55,-.45)--(-.45,4.55)--cycle;
  \foreach \a/\b in {0/0,2/0,1/1,0/2,4/0,3/1,2/2,1/3,0/4}{\fill[qiTeal] (\a,\b) circle (2.6pt);}
  \foreach \a/\b in {6/0,8/0,5/1}{\fill[qiAmber!90!black] (\a,\b) circle (2.6pt);}
  \foreach \a/\b in {0/6,1/5}{\fill[qiBlue] (\a,\b) circle (2.6pt);}
  \draw[->,qiInk] (-.8,0)--(10.8,0) node[right] {$a$};
  \draw[->,qiInk] (0,-.8)--(0,10.8) node[above] {$b$};
  \node[text=qiTeal!80!black,font=\footnotesize] at (3.2,3.3) {core $B_2$};
  \node[text=qiAmber!75!black,font=\footnotesize,anchor=west] at (6.4,1.1) {arm at $u^6$};
  \node[text=qiBlue!80!black,font=\footnotesize,anchor=west] at (1.5,5.9) {arm at $v^6$};
  \node[font=\small] at (5,11.8) {a Segre-type fixed point};
 \end{scope}
 \begin{scope}[shift={(15,4.4)}]
  \draw[qiBlue!80,line width=1.1pt] (0,0) ellipse (2.25 and 1.55);
  \draw[qiAmber!90!black,line width=1pt] (-3.9,-1.55)--(3.9,-1.55);
  \draw[qiAmber!90!black,line width=1pt] (-3.55,-2.35)--(.55,3.75);
  \draw[qiAmber!90!black,line width=1pt] (3.55,-2.35)--(-.55,3.75);
  \fill[qiTeal] (0,-1.55) circle (2.6pt);
  \fill[qiTeal] (-1.69,1.02) circle (2.6pt);
  \fill[qiTeal] (1.69,1.02) circle (2.6pt);
  \node[text=qiBlue!80!black,font=\footnotesize] at (0,.1) {$\mathcal D$};
  \node[text=qiAmber!75!black,font=\footnotesize] at (3.6,-1.2) {$V(B)$};
  \node[font=\small] at (0,4.6) {the configuration in $\PP^2$};
 \end{scope}
\end{tikzpicture}
\caption{Left: the even monomials $u^av^b$, with the torus-fixed point $B_2\cup\{u^6,u^8,u^5v,v^6,uv^5\}$ of length $14$. Every Segre-type point of length $k\le13$ contains the core $B_2=\{a+b\le4\}$ of length $9$, the ideal $\fm^3+(xy-z^2)$. In this example the remaining cells form two arms, attached at $u^6$ and $v^6$. Right: projecting the Segre-type cubic from a line gives a triangle $V(B)$ circumscribed about the conic $\mathcal D$ over which a quadratic equation degenerates. Each line is tangent to $\mathcal D$, which forces $b_3=1$ (Lemma~\ref{lem:segre}).}
\label{fig:intro-node}
\end{figure}
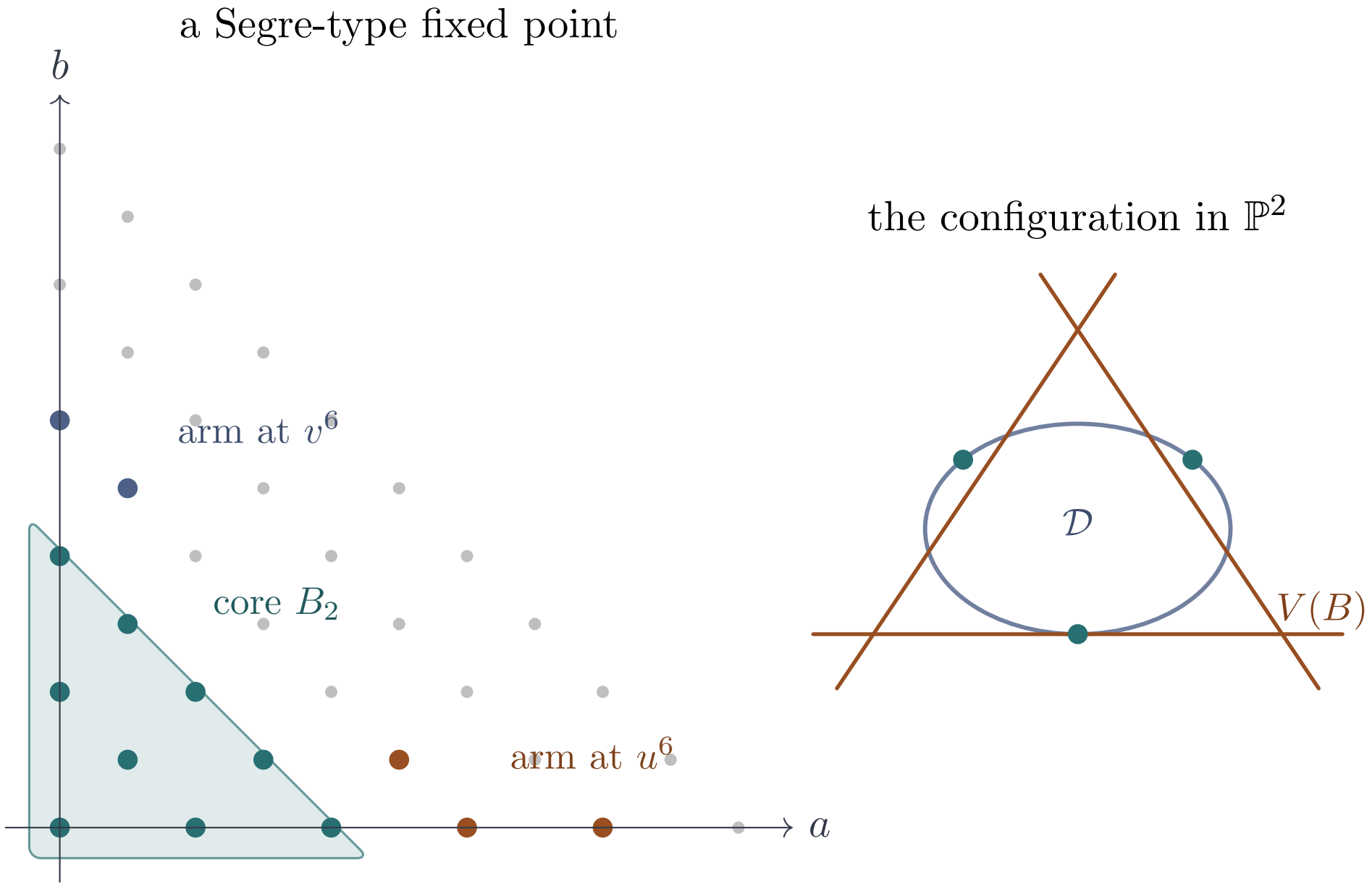

\begin{remark}[Jiang's computation]\label{rem:jiang}
At $k=9$ the unique Segre-type point is $B_2=\fm^3+(xy-z^2)$, with $\dim K=43$. Jiang computed $\nu(B_2)=2$ by a different method, local monodromy and the Denef--Loeser trace formula \cite{Jiang}. Theorem~\ref{thm:local-formula} recovers it with $b_3(B_2)=1$. For $k\le13$ the monomial set of every Segre-type point contains the set $\{u^av^b:a+b\le4\}$ of $B_2$, and for $k\le15$ their number is $p_2(k-9)$ (Figure~\ref{fig:intro-node}).
\end{remark}

\subsection{A new even residual at length sixteen}

\begin{proposition}\label{prop:node-sixteen}
The nodal even series satisfies $D^{(2)}_{16}=590$, in agreement
with Theorem~\ref{conj:node}.  At this length the fixed point
\[
 B_3=\{(a,b):a+b\leq6,\ a+b\text{ even}\},
 \qquad I_{B_3}=(xy-z^2)+(x,y,z)^4,
\]
has tangent dimension $78$, essential residual dimension seven,
and Behrend value $-23$.  In particular it is not of triangle type
or of the Segre cubic threefold type of the preceding finite table.
\end{proposition}
\begin{proof}[Exact finite calculation]
Proposition~\ref{prop:refined-node}, with $t=2+\zeta+\zeta^{-1}$, gives
\[
 \sum_{|S|=16}t^{\kappa(S)}
 =[q^{16}]\prod_{m\ge1}(1-q^m)^{-2}\sum_{j\in\ZZ}\zeta^jq^{j^2}
 =22+270t+525t^2+102t^3+t^4.
\]
Thus there are $920$ fixed points of length sixteen. By Corollary~\ref{cor:allnu}, $(-1)^{16}\nu(p_S)=\omega_{\kappa(S)}$, which is $1$ for $\kappa(S)\le2$, $-2$ for $\kappa(S)=3$ and $-23$ for $\kappa(S)=4$. By Theorem~\ref{thm:fermat}, for $\kappa(S)=2,3,4$ the residual has $2\kappa(S)-1$ essential variables and is, respectively, a product of three independent linear forms, a cubic threefold with ten ordinary nodes, or a cubic fivefold with thirty-five ordinary nodes (Theorem~\ref{thm:all-triangular-core-residuals}). This gives the following table, which the enumeration of types in Appendix~\ref{app:code} also checks:
\[
\begin{array}{c|r|l|r}
\kappa(S)&\text{number}&\text{residual}&(-1)^{16}\nu\\\hline
\le1&292&0&1\\
2&525&\text{three independent linear factors}&1\\
3&102&\text{cubic threefold with ten ordinary nodes}&-2\\
4&1&\text{cubic fivefold with thirty-five ordinary nodes}&-23.
\end{array}
\]
Thus
\[
 D^{(2)}_{16}=920-3\cdot102-24=590
            =920-3p_2(7),\qquad p_2(7)=110.
\]
The point with $\kappa=4$ is $B_3$: after removal of its translation direction, its cubic is the case $m=3$ of Theorem~\ref{thm:all-triangular-core-residuals}, with thirty-five ordinary nodes and $b_3=8$. Its tangent dimension $\dim\Hom(I_{B_3},\CC[x,y,z]/I_{B_3})=78$ is an exact linear-algebra computation (Appendix~\ref{app:code}).
\end{proof}

The new point reorganizes eight of the $110$ expected correction
units: there are $102$ Segre-threefold points and one contribution
of size $24=8\cdot3$.  So a classification using only Segre cubic
threefolds fails at length sixteen.  Theorem~\ref{thm:fermat} gives
the complete classification: the residual type is the charge of the
Young diagram of the fixed point, and charge $\kappa$ first occurs at
length $\kappa^2$.

\begin{theorem}\label{conj:node}
For all $k$,
\[
 \sum_kD^{(2)}_kq^k=\prod_{m\ge1}(1-q^m)^{-2}\Bigl(1-\sum_{j\ge1}q^{j^2}\Bigr).
\]
Equivalently, $E^{(2)}(q)-D^{(2)}(q)=3\prod_{m\ge1}(1-q^m)^{-2}\sum_{j\ge1}q^{9j^2}$.
\end{theorem}

The proof is given in Section~\ref{sec:allresiduals}. The equivalence is the identity $\sum_{j\in\ZZ}\zeta_3^jq^{j^2}=1-\Theta_++3\sum_{j\ge1}q^{9j^2}$, which follows from $\zeta_3^j+\zeta_3^{-j}=-1$ for $3\nmid j$. New residual topology does not follow the theta correction: by Theorem~\ref{thm:fermat} a new type occurs at every square length, for instance the cubic fivefold of Proposition~\ref{prop:node-sixteen} at length sixteen.

\subsection{Non-free hulls}\label{sec:odd}
Let $T$ be a section with a node $x$ and vanishing class $\delta$, and let $R$ be a reflexive sheaf of rank one on $T$ with class $v$. The completed local class group of an $A_1$ point is $\ZZ/2$. It is generated by a line through the node, whose strict transform on the minimal resolution meets the exceptional curve once. So $R$ is locally free at $x$ if and only if $v\cdot\delta$ is even. Otherwise
\[
 \widehat R_x\cong M=\CC[[u,v]]^{\mathrm{odd}}\cong I_{\ell/S_0},\qquad \ell=\{x=z=0\}\subset S_0=\{xy=z^2\},
\]
where the second isomorphism is multiplication by $u$, since $I_{\ell/S_0}=(u^2,uv)$. This is the module $(x,z)$ of Part~I, Section~2. Its submodules of colength $k$ supported at the origin are the ideals $I_{W/S_0}$ of the curves $\ell\subset W\subset S_0$ with $\length(I_\ell/I_W)=k$. They form the punctual Quot scheme $\operatorname{Quot}^k_0(I_{\ell/S_0})$. This is a closed subscheme of the one-leg Quot scheme $\operatorname{Quot}^k(I_\ell)$ of quotients of length $k$ of $I_\ell\subset\OO_{\CC^3}$, the Donaldson--Thomas moduli space of the line with $k$ added points. As in \eqref{eq:DE} put
\[
 D^{\mathrm{odd}}_k=(-1)^k\chi\bigl(\operatorname{Quot}^k_0(I_{\ell/S_0}),\nu_{\operatorname{Quot}^k(I_\ell)}\bigr),\qquad
 E^{\mathrm{odd}}_k=\chi\bigl(\operatorname{Quot}^k_0(I_{\ell/S_0})\bigr),
\]
and $\theta^{\mathrm{odd}}=\prod_{m\ge1}(1-q^m)^2\sum_kD^{\mathrm{odd}}_kq^k$, $\theta^{\mathrm{even}}=\prod_{m\ge1}(1-q^m)^2D^{(2)}(q)$.

The torus $T'$ acts on $M$. Its fixed points on $\operatorname{Quot}^k_0(I_{\ell/S_0})$ are the monomial submodules. They correspond to the order ideals $S$ of size $k$ in the poset of odd lattice points $(a,b)$, $a+b$ odd, ordered componentwise, and the quotient $I_\ell/I_W$ has basis $u^{a+1}v^b$, $(a,b)\in S$. The fixed points are isolated, so $D^{\mathrm{odd}}_k=(-1)^k\sum_S\nu(W_S)$, and $E^{\mathrm{odd}}_k$ is the number of order ideals of size $k$. Their generating series is
\begin{equation}\label{eq:Eodd}
 \sum_kE^{\mathrm{odd}}_kq^k=\prod_{m\ge1}(1-q^m)^{-2}\sum_{m\in\frac12+\ZZ}\zeta_3^mq^{m^2-\frac14},
\end{equation}
where $\zeta_3^m=e^{2\pi im/3}$; this is proved in Section~\ref{sec:allresiduals}. The right-hand series is $\prod(1-q^m)^{-2}(1-2q^2+q^6+q^{12}-2q^{20}+\cdots)$, the analogue of \eqref{eq:GNS} for the odd module.

\subsubsection*{The one-leg chart}
Let $V=\CC^k$. A quotient $I_\ell\to V$ is given by commuting $X,Y,Z\in\operatorname{End}(V)$, the actions of $x,y,z$, together with the images $a,c\in V$ of the generators $x,z$ of $I_\ell$. These satisfy the Koszul relation $Za=Xc$, and $a,c$ generate $V$. On $\operatorname{End}(V)^3\times V^2\times V^\vee$ put
\[
 f_\ell=\tr X[Y,Z]+\lambda(Za-Xc).
\]

\begin{lemma}\label{lem:oneleg}
Where $a$ and $c$ generate $V$, the coordinates of $\lambda$ lie in the Jacobian ideal of $f_\ell$. Hence $\Crit f_\ell/GL(V)=\operatorname{Quot}^k(I_\ell)$ there.
\end{lemma}
\begin{proof}
The critical equations are $Za=Xc$, $\lambda Z=0$, $\lambda X=0$, $[Z,X]=0$, $[Y,Z]=c\lambda$ and $[X,Y]=-a\lambda$. Since $\tr(Y^i[X,Y])=\tr(Y^i[Y,Z])=0$, we get $\lambda(Y^ia)=\lambda(Y^ic)=0$ for $i\ge0$. Write a word in $X,Y,Z$ as $Y^iN$, with $N$ empty or beginning with $X$ or $Z$. Moving $Y^i$ past the first letter of $N$ by the two commutator relations produces terms with a factor $\lambda(Y^{i'}a)$ or $\lambda(Y^{i'}c)$, and one term beginning with $X$ or $Z$, which $\lambda$ kills. So $\lambda$ vanishes on all words applied to $a$ and $c$, and these span $V$. The argument takes place in the Jacobian ring.
\end{proof}

The torus $T'$ acts on the chart, with $\lambda$ of the weights that make $f_\ell$ invariant under $\CC^*_0$ and of $\CC^*_s$-weight $6$, like $f$. As in Section~\ref{sec:local}, a fixed point is \emph{special} if it is not fixed by the three-dimensional torus and its tangent space has dimension larger than $3k$. A vector field $\theta$ on $\CC^3$ that preserves $(x,z)$ lifts to the chart by symmetrization on $X,Y,Z$. On $a$ it lifts to $\alpha(X,Y,Z)a+\beta(X,Y,Z)c$ if $\theta(x)=\alpha x+\beta z$, and similarly on $c$.

\begin{lemma}\label{lem:uniform-framed-flows}
On the one-leg chart
\[
 f_\ell=\operatorname{tr}X[Y,Z]+\lambda(Za-Xc)
\]
the following polynomial vector field preserves $f_\ell$ identically:
\[
\begin{aligned}
 \mathsf D_mX&=-\sum_{i=0}^{m}Z^iXZ^{m-i},&
 \mathsf D_mY&=0,&\mathsf D_mZ&=Z^{m+1},\\
 \mathsf D_ma&=-Z^ma-\sum_{i=0}^{m-1}Z^iXZ^{m-i-1}c,&
 \mathsf D_mc&=Z^mc,&\mathsf D_m\lambda&=0.
\end{aligned}
\]
The second sum is empty when $m=0$.  It is equivariant for $GL(V)$
and restricts on the critical locus to the action of $\theta_m$ on
quotients of $(x,z)$.  Its local flow preserves the generating locus.
\end{lemma}
\begin{proof}
Introduce $(k+1)\times(k+1)$ block matrices
\[
 \widetilde X=\begin{pmatrix}X&a\\0&0\end{pmatrix},\qquad
 \widetilde Z=\begin{pmatrix}Z&c\\0&0\end{pmatrix},\qquad
 \widetilde Y=\begin{pmatrix}Y&0\\\lambda&0\end{pmatrix}.
\]
Direct multiplication gives
\[
 \operatorname{tr}\widetilde X[\widetilde Y,\widetilde Z]
 =\operatorname{tr}X[Y,Z]+\lambda(Za-Xc).
\]
Apply the derivation of Lemma~\ref{lem:uniform-hamiltonian-flows}
to the three block matrices.  It preserves their displayed shapes:
the first and third derivatives use only $\widetilde X,\widetilde Z$,
whose bottom rows vanish, and $\mathsf D_m\widetilde Y=0$.
The top-right blocks give exactly the formulas for $\mathsf D_ma$
and $\mathsf D_mc$.  The trace identity therefore proves exact
preservation of $f_\ell$ on the whole chart.

On the critical locus the matrices commute and $Za=Xc$.
For $m\geq1$ this gives $\mathsf D_ma=-(m+1)Z^ma$, while
$\mathsf D_mc=Z^mc$; for $m=0$ the same formulas hold directly.
These are the actions on the generators $x,z$ of the ideal
$(x,z)$ induced by $\theta_m$.  Equivariance follows from the
polynomial formulas.  Generation by $a,c$ is open, so is preserved
by the local flow near any point in the generating locus.
\end{proof}

\begin{proposition}\label{prop:uniform-Hodd}\label{hyp:Hodd}
Let $p$ be any torus-fixed point of
$\operatorname{Quot}^k_0(I_{\ell/S_0})$, where
$S_0=\{xy=z^2\}$ and $I_\ell=(x,z)\subset R$.
Write $J=I_W\subset I_\ell$ for its kernel and $V=I_\ell/J$.
For every $m\geq0$,
\[
 \dim\bigl(T_p\operatorname{Quot}^k(I_\ell)\bigr)_{(-m,-m)}=
 \begin{cases}
 1,&z^{m+2}\ne0\text{ in }V,\\
 0,&z^{m+2}=0\text{ in }V.
 \end{cases}
\]
When nonzero this space is spanned by the framed vector field of
Lemma~\ref{lem:uniform-framed-flows}.  Thus every nonpositive diagonal direction has an exact potential-preserving lift, in every length.
\end{proposition}
\begin{proof}
The module $V$ has at most one basis monomial in each bigrade,
and $J$ is generated as an $R$-ideal by $xy-z^2$ and monomials
in $(x,z)$.  The tangent space of the Quot scheme is
$\operatorname{Hom}_R(J,V)$.  Exactly as in
Proposition~\ref{prop:uniform-H}, a tangent map of diagonal
weight $(-m,-m)$ vanishes on each monomial generator $g$, because
its only possible image lies in the zero component containing
$gz^m$.  Evaluation at $xy-z^2$ consequently embeds this weight
space in the component spanned by $z^{m+2}$.

The vector field $\theta_m$ preserves $(x,z)$, so it acts on the
Quot scheme.  Its value sends $xy-z^2$ to
$-(m+3)z^{m+2}$ modulo $J$ and sends the other generators to zero.
It realizes the asserted one-dimensional space whenever that
monomial survives.  The preceding lemma proves potential
preservation on the actual chart, not merely on its tangent space.
\end{proof}

\begin{theorem}\label{thm:odd}
At every special fixed point, formula \eqref{eq:local-formula} holds for $\nu_{\operatorname{Quot}^k(I_\ell)}$, with $g_p$ the cubic $\tr\,\delta X[\delta Y,\delta Z]$ on $W_p=K_{(1,1)}$. The potential-preserving flows are supplied in every length by Proposition~\ref{hyp:Hodd}. For $k\le13$, exact factorization and projective Jacobian calculations certify $b_3\in\{0,1,8\}$ and the numbers in Table~\ref{tab:odd}. Proposition~\ref{prop:T2} identifies the value $8$ geometrically. Consequently
\[
 \sum_kD^{\mathrm{odd}}_kq^k\equiv\prod_{m\ge1}(1-q^m)^{-2}\Bigl(1-2\sum_{n\ge1}q^{n(n+1)}\Bigr)\pmod{q^{14}} .
\]
\end{theorem}
\begin{proof}
The proof of Theorem~\ref{thm:local-formula} applies to $f_\ell$. By Lemma~\ref{lem:oneleg} its critical locus is $\operatorname{Quot}^k(I_\ell)$, $\CC^*_0$ preserves it and $\CC^*_s$ multiplies it by $t^6$. The coordinates of $\lambda$ do not enter the cubic, because $d\lambda$ vanishes on $K$. At the points fixed by the three-dimensional torus $\nu=(-1)^{\dim K}$, as in \cite{BF08}, and at the other nonspecial points $\nu=(-1)^k$. The computations of Appendix~\ref{app:code} independently enumerate every odd fixed point through length thirteen and compute its residual by rational row reduction. Zero cubics have $b_3=0$. The three-variable cubics factor into three independent linear forms. For each remaining projective cubic, exact Gr\"obner bases certify that its complete singular locus consists of ten or thirty-five reduced points, and nonzero affine Hessian determinants certify ordinary nodes. Smoothing gives $b_3=1$ or $8$, respectively. Lemma~\ref{lem:node-parity} supplies the sign. Thus the table and series follow without a polynomial-count assumption.
\end{proof}

\begin{table}[ht]
\centering\small
\setlength{\tabcolsep}{4pt}
\begin{tabular}{@{}lrrrrrrrrrrrrrr@{}}
\toprule
$k$ & 0&1&2&3&4&5&6&7&8&9&10&11&12&13\\ \midrule
$E^{\mathrm{odd}}_k$ & 1&2&3&6&10&16&26&40&60&90&131&188&269&378\\
Segre type ($b_3=1$) &0&0&0&0&0&0&1&2&5&10&20&36&58&96\\
type $T_2$ ($b_3=8$) &0&0&0&0&0&0&0&0&0&0&0&0&1&2\\
$D^{\mathrm{odd}}_k$ & 1&2&3&6&10&16&23&34&45&60&71&80&71&42\\
\bottomrule
\end{tabular}
\caption{Fixed points of the odd punctual Quot scheme by type. The other special points have a cubic in three variables with $b_3=0$ and count like smooth points. In each length $D^{\mathrm{odd}}_k=E^{\mathrm{odd}}_k-3\,(\text{Segre})-24\,(T_2)$, which is the coefficient of $q^k$ in $\prod(1-q^m)^{-2}(1-2q^2-2q^6-2q^{12})$.}\label{tab:odd}
\end{table}

The Segre-type points have $\dim K=3k+12$ and a cubic in five variables with $b_3=1$, so $(-1)^k\nu=-2$. The first is the odd triangle $T_1=\{(a,b):a+b\le3\}$ at $k=6$. There the cubic is $z_0A+(z_1-z_3)(z_2-z_3)(z_1-z_2-z_3)$, with $A$ a quadric monic in $z_4$, as for the Segre-type points of Theorem~\ref{thm:node}. At $k=7$ the two Segre-type points are $T_1$ with one more cell at $(0,5)$ or at $(5,0)$. For $6\le k\le11$ their number is $p_2(k-6)$, as in the even case. At $k=12$ all $58$ of them contain $T_1$, but only $58$ of the $p_2(6)=65$ expected ones remain, and a new type takes up the difference.

\begin{proposition}\label{prop:T2-exact-topology}\label{prop:T2}
At the odd triangle $T_2=\{(a,b):a+b\leq5,\ a+b\text{ odd}\}$,
the residual cubic is linearly equivalent to
\[
 \sum_{i=1}^{8}L_i^3=0,\qquad \sum_{i=1}^{8}L_i=0,
\]
in $\mathbb P^7$.  This cubic fivefold has exactly thirty-five
ordinary double points and no other singularities.  Consequently
\[
 b_3(T_2)=8,\qquad \nu(T_2)=-23.
\]
The same value $b_3=8$ holds at the two length-thirteen points
obtained by adjoining the odd cell $(7,0)$ or $(0,7)$; their
Behrend values are $23$.
\end{proposition}
\begin{proof}
The first assertions are the case $m=3$ of Theorem~\ref{thm:all-triangular-core-residuals} below, whose proof lists the eight linear forms; the weight-$(1,1)$ kernel has dimension thirteen and the gauge space dimension six. At the two points of length thirteen the new basis vector $u^8$, respectively $uv^7$, of $I_\ell/I_W$ carries no weight-$(1,1)$ entry of $\delta X$ or $\delta Y$ and no gauge parameter, and its diagonal entry of $\delta Z$ is fixed by one new linear equation. So the weight-$(1,1)$ tangent quotient and the cubic are those of $T_2$. The odd length changes the Behrend sign, giving $23$ at each point.
\end{proof}

\subsection{The residuals of all triangular cores}

For $m\geq1$, let $B_m$ be the even order ideal
\[
 B_m=\{u^av^b:a+b\leq2m,\ a+b\text{ even}\},
 \qquad |B_m|=(m+1)^2,
\]
and let $T_{m-1}$ be the odd order ideal
\[
 T_{m-1}=\{u^av^b:a+b\leq2m-1,\ a+b\text{ odd}\},
 \qquad |T_{m-1}|=m(m+1).
\]
The notation agrees with the length-nine core $B_2$ and the odd
length-twelve core $T_2$ used above.

\begin{theorem}\label{thm:all-triangular-core-residuals}
After removing linear directions on which the cubic is constant,
the residual at either $B_m$ or $T_{m-1}$ is linearly equivalent to
\[
 \sum_{i=1}^{2m+2}L_i^3\quad\text{on}\quad
 \sum_{i=1}^{2m+2}L_i=0.
\]
Its projective hypersurface has precisely
$\frac12\binom{2m+2}{m+1}$ ordinary double points, and
\[
 b_3=\frac{2^{2m+1}+1}{3}
       -\frac12\binom{2m+2}{m+1}.
\]
Consequently the normalized Behrend value of either core is
\[
 (-1)^k\nu=3\binom{2m+1}{m}-2^{2m+1},
\]
where $k$ is its colength.  These values begin
$1,-2,-23,-134,-662,\ldots$ for $m=1,2,3,4,5,\ldots$.
\end{theorem}

\begin{proof}
Both statements follow from the same elementary matrix calculation.
For the even core use the basis
$e_{n,r}=u^rv^{2n-r}$, $0\leq n\leq m$, $0\leq r\leq2n$.
For the odd core, after identifying the odd module with $(x,z)$,
use the same notation with $1\leq n\leq m$, $1\leq r\leq2n$.
In both cases
\[
 Xe_{n,r}=e_{n+1,r+2},\quad Ye_{n,r}=e_{n+1,r},\quad
 Ze_{n,r}=e_{n+1,r+1},
\]
with out-of-range terms zero.  In the odd case
$a=e_{1,2}$ and $c=e_{1,1}$.

A weight-$(1,1)$ variation has coefficients
\[
 \delta Xe_{n,r}=\alpha_{n,r}e_{n,r+1},\qquad
 \delta Ye_{n,r+1}=\beta_{n,r}e_{n,r},\qquad
 \delta Ze_{n,r}=\gamma_{n,r}e_{n,r}.
\]
Infinitesimal gauge transformations have the form
$Ge_{n,r}=\epsilon_{n,r}e_{n-1,r-1}$, and change the diagonal
coefficients by
\[
 \gamma_{n,r}\longmapsto
 \gamma_{n,r}+\epsilon_{n+1,r+1}-\epsilon_{n,r}.
\]
Starting with $n=m$ and descending, one can therefore set all
interior $\gamma_{n,r}$ to zero, uniquely.  The number of gauge
parameters is $m^2$ in the even case and $m(m-1)$ in the odd case.
In the even case, remove the additional translation of $Z$ and
set $\gamma_{0,0}=0$.  This is legitimate after the gauge fixing:
translation changes the resulting $\gamma_{0,0}$ by $m+1$.

Write $a_n,b_n$ for the two remaining endpoint diagonal entries
at level $n$.  Put $a_0=b_0=0$ in the even case.  The linearized
commutators give the following equations for $0\le n<m$ in the even case and $1\le n<m$ in the odd case, whenever the source basis vector exists. Their targets lie at level $n+1$; no such equation is imposed at the top level $n=m$:
\[
\begin{aligned}
 \alpha_{n+1,r}-\alpha_{n,r}
       +\beta_{n,r-1}-\beta_{n+1,r+1}&=0,\\
 \beta_{n+1,r}-\beta_{n,r-1}
       +\gamma_{n,r}-\gamma_{n+1,r}&=0,\\
 \gamma_{n+1,r+2}-\gamma_{n,r}
       +\alpha_{n,r}-\alpha_{n+1,r+1}&=0.
\end{aligned}
\]
All coefficients outside their ranges are zero.  In the odd case
the framing adds $\alpha_{1,1}=b_1$.  Solving these recurrences
leaves exactly one further parameter $C$ besides
$a_1,b_1,\ldots,a_m,b_m$.

Here are explicit solutions, also proving that these parameters
are unrestricted. In the even case, with $a_0=b_0=0$, they are
\[
\begin{aligned}
 \alpha_{n,0}&=C+a_{n-1},\\
 \alpha_{n,r}&=C+a_{n-r-1}-a_{n-r} &&(1\leq r<n),\\
 \alpha_{n,r}&=b_{r-n+1}-b_{r-n} &&(n\leq r<2n),\\
 \beta_{n,r}&=a_{n-r}-a_{n-r-1} &&(0\leq r<n),\\
 \beta_{n,r}&=C+b_{r-n}-b_{r-n+1} &&(n\leq r<2n-1),\\
 \beta_{n,2n-1}&=C+b_{n-1}.
\end{aligned}
\]
In the odd case the level-one values are
$\alpha_{1,1}=b_1$ and $\beta_{1,1}=C+a_1$. For $n\geq2$ they are
\[
\begin{aligned}
 \alpha_{n,1}&=C+a_{n-1},\\
 \alpha_{n,r}&=C+a_{n-r}-a_{n-r+1} &&(2\leq r<n),\\
 \alpha_{n,n}&=b_1-a_1,\\
 \alpha_{n,r}&=b_{r-n+1}-b_{r-n} &&(n<r<2n),\\
 \beta_{n,r}&=a_{n-r+1}-a_{n-r} &&(1\leq r<n),\\
 \beta_{n,n}&=C+a_1-b_1,\\
 \beta_{n,r}&=C+b_{r-n}-b_{r-n+1} &&(n<r<2n-1),\\
 \beta_{n,2n-1}&=C+b_{n-1}.
\end{aligned}
\]
Substitution checks every displayed recurrence. Conversely, at each level $n<m$, the second recurrence determines all next-level $\beta$ entries except the rightmost, and the third determines all next-level $\alpha$ entries except the leftmost. The first recurrence at the endpoint sources determines those remaining entries. The initial level leaves precisely $C$, with $\alpha_{1,1}=b_1$ in the odd case. Induction gives the displayed solutions, so these parameters give the full tangent quotient.

The trace cubic is
\[
 \sum_{n,r}\alpha_{n,r}\beta_{n,r}
                     (\gamma_{n,r+1}-\gamma_{n,r}).
\]
Only endpoint edges survive.  In the even case it becomes
\[
 g_m^{\rm even}=
 \sum_{n=1}^{m}\left[
 -a_n(C+a_{n-1})(a_n-a_{n-1})
 +b_n(C+b_{n-1})(b_n-b_{n-1})\right].
\]
In the odd case it becomes
\[
\begin{aligned}
 g_m^{\rm odd}={}&b_1(C+a_1)(b_1-a_1)\\
 &+\sum_{n=2}^{m}\left[
 -a_n(C+a_{n-1})(a_n-a_{n-1})
 +b_n(C+b_{n-1})(b_n-b_{n-1})\right].
\end{aligned}
\]

For the even case take the following $2m+2$ linear forms:
\[
\begin{gathered}
 C+2a_m,\quad C+2(a_{n-1}-a_n)\ (1\leq n\leq m),\\
 -C-2b_m,\quad -C+2(b_n-b_{n-1})\ (1\leq n\leq m).
\end{gathered}
\]
Their sum is zero.  For the odd case take instead
\[
\begin{gathered}
 C,\quad C+2a_m,\quad C+2(a_n-a_{n+1})\ (1\leq n<m),\\
 -C-2b_m,\quad -C+2(b_{n+1}-b_n)\ (1\leq n<m),\quad
 -C+2(b_1-a_1).
\end{gathered}
\]
Again their sum is zero.  In either case the linear map has rank
$2m+1$, and direct expansion, or induction on $m$, gives
\[
 \sum L_i^3=-24g_m.
\]
For the induction the elementary identity is
\[
 (C+2v)^3+(C+2u-2v)^3-(C+2u)^3
      =C^3+24v(C+u)(v-u);
\]
the $C^3$ terms cancel between the $a$ and $b$ strings.

The singular points of the resulting projective cubic are exactly
the sign vectors with $m+1$ entries $+1$ and $m+1$ entries $-1$,
modulo overall sign.  At a sign vector $\varepsilon$, the Hessian is proportional to $\operatorname{diag}(\varepsilon_i)$. Its restriction to $\{\sum h_i=0\}$ has radical exactly $\CC\varepsilon$, since orthogonality to that hyperplane forces all $\varepsilon_i h_i$ to be equal. Dividing by the radial line therefore gives a nondegenerate projective Hessian. Thus every singularity is an ordinary double point; for $m=1$ these are the three nodes of the triangle.  A smooth cubic of
dimension $2m-1$ has Euler characteristic
\[
 2m+1-\frac{2^{2m+1}+1}{3}.
\]
Adding one for each ordinary node and subtracting from
$\chi(\mathbb P^{2m})=2m+1$ gives the displayed $b_3$.
For $m=1$ the cores are ambient monomial points and have normalized
Behrend value one, agreeing with $b_3=0$.  For $m\geq2$ the uniform
flow theorem and the tangent-parity lemma give
\[
 (-1)^k\nu=1-3b_3
       =\frac32\binom{2m+2}{m+1}-2^{2m+1}
       =3\binom{2m+1}{m}-2^{2m+1}.
\]
\end{proof}

By Theorem~\ref{thm:fermat} below, every nodal residual is, up to
linear equivalence, the residual of one of these cores, and
Section~\ref{sec:allresiduals} sums the contributions of all fixed
points.

\begin{theorem}\label{conj:oddnode}
For all $k$,
\[
 \sum_kD^{\mathrm{odd}}_kq^k=\prod_{m\ge1}(1-q^m)^{-2}\Bigl(1-2\sum_{n\ge1}q^{n(n+1)}\Bigr).
\]
\end{theorem}

The proof is given in Section~\ref{sec:allresiduals}. At $k=12$ the corrections to the topological count are $58\cdot(-3)$ from the Segre-type points and $-24$ from $T_2$. Their sum $-198=-3(p_2(6)+1)$ is what Theorem~\ref{conj:oddnode} requires: $p_2(6)$ propagates the term at $q^6$, and $1$ is the new term at $q^{12}$. At $k=13$ the sum is $96\cdot(-3)+2\cdot(-24)=-3(p_2(7)+p_2(1))$. In the theta expression on the right of \eqref{eq:Eodd}, the pair $\pm m$ with $|m|\ge\frac32$ has weight $2\cos(2\pi m/3)$, which is $-2$ if $|m|\in\frac32+3\ZZ$ and $1$ otherwise. The odd triangle $T_n=\{a+b\le2n+1\}$ has length $(n+1)(n+2)$, the exponent of the pair $|m|=n+\frac32$, and this theta weight needs correcting exactly when $3\nmid n$. The next new exponent of that theta correction after twelve is thirty. The weight of an individual fixed point is not a theta weight: $T_3$, of length twenty, has normalized Behrend value $-134$ by Theorem~\ref{thm:all-triangular-core-residuals}. The series results only after summing over all fixed points (Section~\ref{sec:allresiduals}). Section~\ref{sec:nodecomparison} explains why the period identity predicts weights $-2$ for all $|m|\ge\frac32$.

\subsection{The residual at every fixed point}\label{sec:allresiduals}
Roughly speaking, the residual at a nodal fixed point is determined by a single integer, the charge of the Young diagram that the fixed point generates. It is always the residual of a triangular core, so Theorem~\ref{thm:all-triangular-core-residuals} gives its Behrend value, and the local series follow by summing that value over Young diagrams with $2$-cores. This proves Theorems~\ref{conj:node} and~\ref{conj:oddnode}.

\subsubsection*{Colored diagrams}
A \emph{diagram} is a finite subset $\lambda\subset\mathbb N^2$ closed under the componentwise order; the cell $(a,b)$ stands for $u^av^b$. A cell has \emph{color} $a+b\bmod2$ and \emph{content} $a-b$. Write $n_\epsilon(\lambda)$ for the number of cells of color $\epsilon$, $A_\epsilon(\lambda)$ and $R_\epsilon(\lambda)$ for the numbers of addable and removable cells of color $\epsilon$, and $h_x(\lambda)$ for the number of cells of content $x$. The \emph{charge} of $\lambda$ is $\kappa(\lambda)=n_0(\lambda)-n_1(\lambda)$.

A fixed point $S$ of either nodal sector generates the diagram $\mu(S)$ of all cells lying below a cell of $S$. In the even sector the even cells of $\mu(S)$ are exactly the cells of $S$, and all removable cells of $\mu(S)$ are even; in the odd sector the same holds with odd cells. Every cell of a diagram lies below a removable cell, so $S\mapsto\mu(S)$ is a bijection onto the diagrams whose removable cells are all even, respectively all odd. Put
\[
 \kappa(S)=\kappa(\mu(S))\ \ \text{(even sector)},\qquad \kappa'(S)=-\kappa(\mu(S))\ \ \text{(odd sector)},
\]
let $O(S)$ and $E(S)$ be the sets of odd and of even addable cells of $\mu(S)$, and put
\[
 \omega_\kappa=\tfrac32\tbinom{2\kappa}{\kappa}-\tfrac12\,4^{\kappa}\qquad(\kappa\ge0).
\]
Thus $\omega_0,\dots,\omega_6=1,1,1,-2,-23,-134,-662$. The core $B_m$ has charge $m+1$, the core $T_{m-1}$ has $\kappa'=m$, and by Theorem~\ref{thm:all-triangular-core-residuals} both have normalized Behrend value $\omega_{m+1}$ and $b_3=\frac13(1-\omega_{m+1})$.

\begin{lemma}\label{lem:AR}
For every diagram $\lambda$, $A_0-R_0=1-2\kappa(\lambda)$ and $A_1-R_1=2\kappa(\lambda)$. Hence $|O(S)|=2\kappa(S)$ at an even fixed point and $|E(S)|=2\kappa'(S)+1$ at an odd one.
\end{lemma}
\begin{proof}
Both identities hold for the empty diagram, whose only addable cell is $(0,0)$. Let $x=(a,b)$ be an addable cell of color $\epsilon$. Adding $x$ changes $\kappa$ by $+1$ if $\epsilon=0$ and by $-1$ if $\epsilon=1$, and it lowers $A_\epsilon-R_\epsilon$ by two, since $x$ stops being addable and becomes removable. Only the four neighbors of $x$, all of color $1-\epsilon$, can change status. The cell $x+(1,0)$ becomes addable if and only if $b=0$ or $(a+1,b-1)\in\lambda$, and the cell $x-(0,1)$ stops being removable if and only if $b\ge1$ and $(a+1,b-1)\notin\lambda$. Exactly one of these happens, and likewise for $x+(0,1)$ and $x-(1,0)$. So $A_{1-\epsilon}-R_{1-\epsilon}$ rises by two, and induction on $|\lambda|$ proves the identities. The diagram $\mu(S)$ has no removable cells of the color opposite to $S$, which gives the last statement.
\end{proof}

\begin{figure}[!htb]
\centering
\begin{tikzpicture}[x=.6cm,y=.6cm,font=\small,>=Stealth,line cap=round,line join=round]
 \tikzset{
  ev/.style={fill=qiTeal!62,draw=white,line width=.8pt},
  od/.style={fill=qiTeal!14,draw=white,line width=.8pt},
  ad/.style={fill=qiAmber!10,draw=qiAmber!85!black,dashed,line width=.7pt},
  dom/.style={draw=qiBlue!85!black,line width=1.3pt,rounded corners=2.5pt}}
 \begin{scope}
  \foreach \a/\b in {0/0,2/0,4/0,1/1,0/2,0/4}{\filldraw[fill=qiTeal!62,draw=qiTeal!80!black,line width=.4pt] (\a,\b) rectangle ++(1,1);}
  \foreach \a/\b in {1/0,3/0,0/1,0/3}{\filldraw[fill=qiTeal!14,draw=qiTeal!80!black,line width=.4pt] (\a,\b) rectangle ++(1,1);}
  \foreach \a/\b/\l in {5/0/1,2/1/2,1/2/3,0/5/4}{\draw[ad] (\a+.06,\b+.06) rectangle ++(.88,.88); \node[text=qiAmber!85!black,font=\footnotesize] at (\a+.5,\b+.5) {$L_{\l}$};}
  \draw[dom] (3.08,.08) rectangle (4.92,.92);
  \draw[dom] (.08,3.08) rectangle (.92,4.92);
  \draw[->,qiInk!60] (-.4,0)--(6.6,0) node[right,text=qiInk,font=\footnotesize] {$u$};
  \draw[->,qiInk!60] (0,-.4)--(0,6.6) node[above,text=qiInk,font=\footnotesize] {$v$};
  \node[font=\small,anchor=west] at (2.1,5.3) {$\mu(S)$, $|S|=6$};
  \node[font=\small,anchor=west] at (2.1,4.4) {$\kappa(S)=6-4=2$};
 \end{scope}
 \draw[->,qiInk,line width=.9pt] (7.2,1.3)--(9.9,1.3) node[midway,above,font=\footnotesize] {remove dominoes};
 \begin{scope}[shift={(11.2,0)}]
  \foreach \a/\b in {0/0,2/0,1/1,0/2}{\filldraw[fill=qiTeal!62,draw=qiTeal!80!black,line width=.4pt] (\a,\b) rectangle ++(1,1);}
  \foreach \a/\b in {1/0,0/1}{\filldraw[fill=qiTeal!14,draw=qiTeal!80!black,line width=.4pt] (\a,\b) rectangle ++(1,1);}
  \foreach \a/\b/\l in {3/0/1,2/1/2,1/2/3,0/3/4}{\draw[ad] (\a+.06,\b+.06) rectangle ++(.88,.88); \node[text=qiAmber!85!black,font=\footnotesize] at (\a+.5,\b+.5) {$L_{\l}$};}
  \draw[->,qiInk!60] (-.4,0)--(4.6,0) node[right,text=qiInk,font=\footnotesize] {$u$};
  \draw[->,qiInk!60] (0,-.4)--(0,4.6) node[above,text=qiInk,font=\footnotesize] {$v$};
  \node[font=\small,anchor=west] at (2.0,3.6) {$\delta_3=\mu(B_1)$, $|B_1|=4$};
  \node[font=\small,anchor=west] at (2.0,2.7) {$\kappa(B_1)=4-2=2$};
 \end{scope}
 \begin{scope}[shift={(0,-1.6)}]
  \fill[qiTeal!62] (0,0) rectangle ++(.7,.7); \node[anchor=west,font=\footnotesize] at (.85,.35) {even cell, in $S$};
  \fill[qiTeal!14] (5.0,0) rectangle ++(.7,.7); \node[anchor=west,font=\footnotesize] at (5.85,.35) {odd cell};
  \draw[ad] (8.9,0) rectangle ++(.7,.7); \node[anchor=west,font=\footnotesize] at (9.75,.35) {odd addable cell, one form $L_i$};
 \end{scope}
\end{tikzpicture}
\caption{Left: the diagram $\mu(S)$ generated by the even fixed point $S=\{1,u^2,uv,v^2,u^4,v^4\}$; a cell $(a,b)$ stands for $u^av^b$, and the cells of $S$ are the even cells. All removable cells of $\mu(S)$ are even. Its $2\kappa(S)=4$ odd addable cells (Lemma~\ref{lem:AR}) give the four linear forms of the residual $g_p=-\frac1{24}\sum_iL_i^3$ on $\sum_iL_i=0$ (Theorem~\ref{thm:fermat}). Right: removing the two dominoes, outlined in blue, leaves the $2$-core $\delta_3$, the diagram of the triangular core $B_1$. Dominoes do not change the charge, so the two residuals agree: both are the triangle $(L_1+L_2)(L_1+L_3)(L_2+L_3)=0$.}
\label{fig:young-charge}
\end{figure}
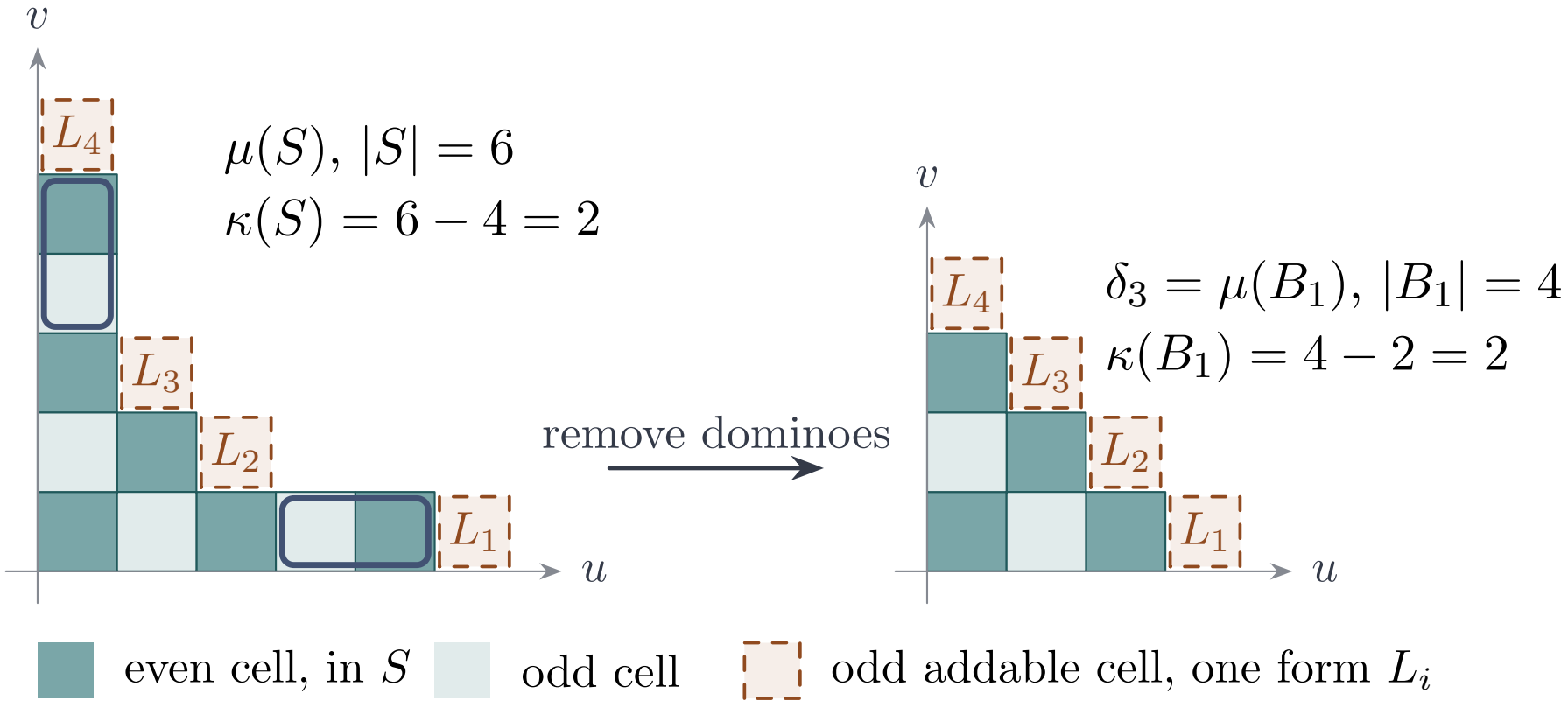

Figure~\ref{fig:young-charge} illustrates Lemma~\ref{lem:AR} and Theorem~\ref{thm:fermat} at a fixed point of length six.

\begin{proposition}\label{prop:refined-node}
Summing over the even, respectively odd, fixed points of all lengths,
\[
 \sum_S(2+\zeta+\zeta^{-1})^{\kappa(S)}q^{|S|}=\prod_{m\ge1}(1-q^m)^{-2}\sum_{n\in\ZZ}\zeta^nq^{n^2},
\]
\[
 \sum_S\zeta^{-\kappa'(S)}(1+\zeta)^{2\kappa'(S)+1}q^{|S|}=\prod_{m\ge1}(1-q^m)^{-2}\sum_{n\in\ZZ}\zeta^nq^{n^2-n}.
\]
\end{proposition}
\begin{proof}
Every diagram $\lambda$ is uniquely of the form $\mu\cup T$, where $\mu$ is the diagram generated by the even cells of $\lambda$ and $T$ is a set of odd addable cells of $\mu$. Indeed, a maximal cell of $\mu$ lies below an even cell of $\lambda$ that belongs to $\mu$, so it is even; a cell of $\lambda\setminus\mu$ is odd and its predecessors lie in $\mu$; conversely, $\mu\cup T$ is a diagram with the same even cells as $\mu$, and no cell of $T$ lies below an even cell. Moreover $n_0(\mu\cup T)=n_0(\mu)$ and $\kappa(\mu\cup T)=\kappa(\mu)-|T|$. By Lemma~\ref{lem:AR},
\[
 \sum_{T\subset O(S)}\zeta^{\kappa(S)-|T|}=\zeta^{\kappa}(1+\zeta^{-1})^{2\kappa}=(2+\zeta+\zeta^{-1})^{\kappa},
\]
so the left side of the first identity is $\sum_\lambda\zeta^{\kappa(\lambda)}q^{n_0(\lambda)}$, summed over all diagrams. By the theory of $2$-cores and $2$-quotients \cite[I.1, Ex.~8]{Macdonald}, $\lambda$ corresponds bijectively to a $2$-core $\delta_t=\{a+b\le t-1\}$, $t\ge0$, and a pair of diagrams $(\lambda^0,\lambda^1)$, with $|\lambda|=|\delta_t|+2|\lambda^0|+2|\lambda^1|$. Each domino contains one cell of each color, so $\kappa(\lambda)=\kappa(\delta_t)$. The charge $n=\kappa(\delta_t)$ equals $\frac{t+1}2$ for odd $t$ and $-\frac t2$ for even $t$, so $t\mapsto n$ is a bijection onto $\ZZ$, and $|\delta_t|=n(2n-1)$. Hence $n_0(\lambda)=\frac12(|\lambda|+\kappa)=n^2+|\lambda^0|+|\lambda^1|$, which gives the first identity. For the second, decompose instead by the odd cells: $\lambda=\mu\cup T$ with $\mu$ odd-cornered and $T$ a set of even addable cells, so that $n_1$ is preserved and $\kappa(\mu\cup T)=\kappa(\mu)+|T|$; then use $n_1(\lambda)=\frac12(|\lambda|-\kappa)=n^2-n+|\lambda^0|+|\lambda^1|$.
\end{proof}

\subsubsection*{Lines of the tangent space}
Let $S$ be an even fixed point. As in the proof of Theorem~\ref{thm:all-triangular-core-residuals}, but indexed by cells, a weight-$(1,1)$ variation has coefficients
\[
 \delta Xe_L=\alpha(L)e_R,\qquad \delta Ye_R=\beta(L)e_L,\qquad \delta Ze_s=\gamma(s)e_s,
\]
one pair $\alpha(L),\beta(L)$ for each \emph{edge}, that is, each pair $(L,R)$ of cells of $S$ with $R=L+(1,-1)$. Put $\alpha(t)=\beta(t)=0$ when $t$ is not the left cell of an edge. A cell is an \emph{axis cell} if $a=0$ or $b=0$. The gauge fixing of that proof uses only the shape of the gauge action, so it applies to every $S$ and makes $\gamma$ vanish off the axes, uniquely. Then $W_p$ is the space of variations with $\gamma=0$ off the axes that satisfy, for every $s\in S$, the equations
\begin{align*}
 (XY)_s\colon&\quad \alpha(s+(0,2))-\alpha(s)+\beta(s+(-1,1))-\beta(s+(1,1))=0,\\
 (YZ)_s\colon&\quad \beta(s+(0,2))-\beta(s+(-1,1))+\gamma(s)-\gamma(s+(0,2))=0,\\
 (ZX)_s\colon&\quad \gamma(s+(2,0))-\gamma(s)+\alpha(s)-\alpha(s+(1,1))=0,
\end{align*}
each imposed when its target $s+(1,1)$, $s+(0,2)$, respectively $s+(2,0)$, lies in $S$; and $g_p=\sum_{(L,R)}\alpha(L)\beta(L)\bigl(\gamma(R)-\gamma(L)\bigr)$. With $e_{n,r}$ the cell $(r,2n-r)$, these are the recurrences and the trace cubic of that proof.

For odd $d$ let $\ell_d$ be the set of edges whose left cell has content $d-1$. Since $S$ is an order ideal, $\ell_d$ is an initial segment $\varepsilon_d,\varepsilon_d+(1,1),\dots$ of the diagonal line through the \emph{bottom edge}
\[
 \varepsilon_d=\bigl((d,1),(d+1,0)\bigr)\quad(d>0),\qquad \varepsilon_d=\bigl((0,1-d),(1,-d)\bigr)\quad(d<0),
\]
and only bottom edges have an axis endpoint. For an edge $\varepsilon=(L,R)$ put
\[
 \mathsf A_\varepsilon=\alpha(L)-\gamma(L),\qquad \mathsf B_\varepsilon=\beta(L)-\gamma(R).
\]
For the last edge $(L,R)$ of a nonempty line put $o_d=L+(1,0)$, an odd cell. The line is \emph{$\alpha$-capped} if $o_d+(1,0)\in S$, \emph{$\beta$-capped} if $o_d+(0,1)\in S$, and \emph{free} otherwise; it is not both, since then the next edge would exist. Let $(2n_u,0)$ and $(0,2n_v)$ be the last axis cells of $S$, and write $b_n=\gamma(2n,0)$ and $a_n=\gamma(0,2n)$, so that $a_0=b_0$. The \emph{$u$-end} is \emph{closed} if $(2n_u+1,1)\in S$ and \emph{open} otherwise; the $v$-end is closed if $(1,2n_v+1)\in S$.

\begin{lemma}\label{lem:lines}
Suppose that $S$ has an edge, and let $w\in W_p$.
\begin{enumerate}
\item $\mathsf A$ and $\mathsf B$ are constant on each line; write $\mathsf A_d$ and $\mathsf B_d$.
\item For $1\le n\le n_u$, $b_n-b_{n-1}$ equals $\mathsf A_{2n-1}$ if $\ell_{2n-1}\ne\emptyset$ and $0$ otherwise. For $1\le n\le n_v$, $a_n-a_{n-1}$ equals $\mathsf B_{1-2n}$ if $\ell_{1-2n}\ne\emptyset$ and $0$ otherwise.
\item $C=\mathsf A_d+\mathsf B_d$ is the same for all nonempty lines.
\item An $\alpha$-capped line has $\mathsf A_d=0$, and a $\beta$-capped line has $\mathsf B_d=0$.
\item A closed $u$-end gives $C=-b_{n_u}$, and a closed $v$-end gives $C=-a_{n_v}$.
\end{enumerate}
Conversely, numbers $a_n,b_n,\mathsf A_d,\mathsf B_d$ satisfying (2)--(5) define an element of $W_p$ by $\alpha(L)=\mathsf A_d+\gamma(L)$ and $\beta(L)=\mathsf B_d+\gamma(R)$.
\end{lemma}
\begin{proof}
We express every equation through $\mathsf A$ and $\mathsf B$. Write $s=(a,b)$.

\emph{$(ZX)_s$ with $b\ge1$.} Here $\varepsilon=(s,s+(1,-1))$ is an edge, because $s+(1,-1)\le s+(2,0)$, and $s+(2,0)$ is off the axes. So the equation reads $\mathsf A_\varepsilon=\alpha(s+(1,1))$. If $s+(1,1)\in S$ this is $\mathsf A_\varepsilon=\mathsf A_{\varepsilon+(1,1)}$, since $\varepsilon+(1,1)$ has no axis endpoint. Otherwise $\varepsilon$ is a last edge with $o+(1,0)=s+(2,0)\in S$, and the equation is (4). The equation $(YZ)_s$ with $a\ge1$ is symmetric, and gives $\mathsf B_\varepsilon=\mathsf B_{\varepsilon+(1,1)}$ or (4). The equations $(ZX)_{(2n-2,0)}$ and $(YZ)_{(0,2n-2)}$ are (2).

\emph{$(XY)_s$ with $a,b\ge1$.} The edges $(s+(-1,1),s)$ and $(s,s+(1,-1))$ lie on adjacent lines $d$ and $d+2$. If the edge after the first is missing, the first is a last edge with $o+(1,0)=s+(1,1)\in S$, so $\mathsf A_d=0$; similarly for the second and $\mathsf B_{d+2}$. In all cases the equation reads $\mathsf A_d+\mathsf B_d=\mathsf A_{d+2}+\mathsf B_{d+2}$.

\emph{$(XY)_s$ on the axes.} At $s=(2n,0)$, $n\ge1$, the same argument gives
\[
 \mathsf A_{2n-1}+\mathsf B_{2n-1}+b_n=\bigl(\mathsf B_{2n+1}+b_{n+1}\bigr)\,[(2n+2,0)\in S].
\]
By (2) this links $\ell_{2n\pm1}$; if $(2n+2,0)\notin S$, then $n=n_u$, the $u$-end is closed and the equation is (5). The case $s=(0,2n)$ is symmetric. At the origin the equation reads $(\mathsf A_{-1}+\mathsf B_{-1}+a_0)[(0,2)\in S]=(\mathsf A_1+\mathsf B_1+b_0)[(2,0)\in S]$, which links $\ell_{\pm1}$ or is (5) for an end at the origin.

If $\ell_{d}\ne\emptyset$ with $|d|\ge3$ then the line next to it towards $d=0$ is nonempty, so the nonempty lines are consecutive, and adjacent nonempty lines are linked by one of these equations. This gives (3). Every equation has now been expressed through (1)--(5), which proves the converse.
\end{proof}

\begin{lemma}\label{lem:balance}
Suppose that $S$ has an edge. The odd addable cells of $\mu(S)$ are the cells $o_d$ of the free lines and the cells $(2n_u+1,0)$ and $(0,2n_v+1)$ of the open ends. Let $n^{\rm f}_\pm$, $n^\alpha_\pm$ and $n^\beta_\pm$ be the numbers of free, $\alpha$-capped and $\beta$-capped lines $\ell_d$ with $\pm d>0$, and let $\epsilon_u,\epsilon_v\in\{0,1\}$ indicate closed ends. Then
\[
 n^{\rm f}_++2n^\beta_++\epsilon_u=h_0(\mu(S))-1=n^{\rm f}_-+2n^\alpha_-+\epsilon_v .
\]
\end{lemma}
\begin{proof}
An odd cell $o$ lies in $\mu(S)$ if and only if $o+(1,0)\in S$ or $o+(0,1)\in S$. If $o=(p,q)$ with $p,q\ge1$ is addable, its predecessors lie in $S$, so $((p-1,q),(p,q-1))$ is an edge; it is the last edge of its line, and that line is free. On the $u$-axis, $(p,0)$ is addable exactly when $p=2n_u+1$ and $(p,1)\notin S$. This proves the first statement.

Put $h_x=h_x(\mu(S))$ and $\delta_x=h_x-h_{x+1}\in\{0,1\}$ for $x\ge0$, so that $\sum_{x\ge0}\delta_x=h_0$. For odd $d>0$ the left cells of $\ell_d$ are $(d+t,1+t)$ and the right cells $(d+1+t,t)$, so $|\ell_d|=\min(h_{d-1}-1,h_{d+1})$. The cell $o_d$ has content $d$ and position $|\ell_d|$ on its diagonal, while $o_d+(1,0)$ and $o_d+(0,1)$ have contents $d+1$ and $d-1$ and positions $|\ell_d|$ and $|\ell_d|+1$. With $h=h_d$ one reads off:
\begin{itemize}
\item if $(\delta_{d-1},\delta_d)=(1,0)$, the line is free when $h\ge1$; when $h=0$, $d=2n_u+1$ and the $u$-end is open;
\item if $(\delta_{d-1},\delta_d)=(1,1)$, the line is $\beta$-capped when $h\ge2$; when $h=1$, $d=2n_u+1$ and the $u$-end is closed;
\item if $(\delta_{d-1},\delta_d)=(0,0)$, the line is $\alpha$-capped when $h\ge2$, and empty, not at the end, when $h\le1$;
\item $(\delta_{d-1},\delta_d)=(0,1)$ does not occur: the last cell of the diagonal $d$ would be an odd removable cell.
\end{itemize}
The pairs $(\delta_{d-1},\delta_d)$, $d=1,3,\dots$, partition the $\delta_x$, and exactly one $d$ is the $u$-end. Hence $n^{\rm f}_++(1-\epsilon_u)+2n^\beta_++2\epsilon_u=h_0$, the first equality. Transposition $(a,b)\mapsto(b,a)$ exchanges $X$ and $Y$, the two kinds of caps and the two ends, and preserves $h_0$, which gives the second.
\end{proof}

\begin{theorem}[Fermat residuals]\label{thm:fermat}
Let $p=p_S$ be a torus-fixed point of length $k$ in either nodal sector, with $W_p$ and $g_p$ as in Theorems~\ref{thm:local-formula} and~\ref{thm:odd}.
\begin{enumerate}
\item \emph{Even sector.} Suppose that $S$ contains $(1,1)$ and at least one of $(2,0)$ and $(0,2)$. For $o=(p',q')\in O(S)$ with $p',q'\ge1$ and $(L,R)=((p'-1,q'),(p',q'-1))$ put
\[
 L_o=\alpha(L)-\beta(L)-\gamma(L)+\gamma(R),
\]
and for the open ends put $L_{(2n_u+1,0)}=-C-2b_{n_u}$ and $L_{(0,2n_v+1)}=C+2a_{n_v}$. Then
\[
 \sum_{o\in O(S)}L_o=0,\qquad g_p=-\frac1{24}\sum_{o\in O(S)}L_o^3,
\]
and $(L_o)_o$ maps $W_p$ onto the hyperplane $\{\sum_oy_o=0\}\subset\CC^{O(S)}$ with one-dimensional kernel, which is the translation direction if $\kappa(S)\ge2$. If $S$ has no edge, then $g_p=0$ and $\kappa(S)\le1$.
\item \emph{Odd sector.} Use the cells $P=S+(1,0)$ of the basis $u^{a+1}v^b$, the axes $\{a=1\}$ and $\{b=0\}$, $a_n=\gamma(1,2n-1)$ and $b_n=\gamma(2n,0)$. Let $(2n_u,0)$ and $(1,2n_v-1)$ be the last axis cells of $P$; the $u$-end is closed if $(2n_u+1,1)\in P$, and the left end if $(2,2n_v)\in P$. Suppose that $(1,0),(0,1)\in S$. Define $L_o$ for the odd cells $o\in E(S)+(1,0)$ as in (1), with $L_{(1,2n_v)}=C+2a_{n_v}$ at an open left end, and put $L_*=C$. Then
\[
 L_*+\sum_oL_o=0,\qquad g_p=-\frac1{24}\Bigl(L_*^3+\sum_oL_o^3\Bigr),
\]
and these forms identify $W_p$ with the hyperplane $\{y_*+\sum_oy_o=0\}$. If $(1,0)\notin S$ or $(0,1)\notin S$, then $g_p=0$ and $\kappa'(S)=0$.
\end{enumerate}
Consequently, if $\kappa(S)\ge2$, respectively $\kappa'(S)\ge1$, then $g_p$ is linearly equivalent, modulo the translation direction in the even sector, to the residual of the core $B_{\kappa(S)-1}$, respectively $T_{\kappa'(S)-1}$. In all cases
\[
 b_3(p)=\tfrac13\bigl(1-\omega_{\kappa(S)}\bigr),\qquad\text{respectively}\qquad b_3(p)=\tfrac13\bigl(1-\omega_{\kappa'(S)+1}\bigr).
\]
\end{theorem}
\begin{proof}
(1) Only bottom edges contribute to $g_p$. On $\varepsilon_{2n-1}$ we have $\alpha=\mathsf A_{2n-1}=b_n-b_{n-1}$, $\beta=\mathsf B_{2n-1}+b_n=C+b_{n-1}$ and $\gamma(R)-\gamma(L)=b_n$, and symmetrically on $\varepsilon_{1-2n}$. Let $t_\pm$ be the number of nonempty lines $\ell_d$ with $\pm d>0$. By Lemma~\ref{lem:lines},
\[
 g_p=\sum_{n=1}^{t_+}(b_n-b_{n-1})(C+b_{n-1})b_n-\sum_{n=1}^{t_-}(a_n-a_{n-1})(C+a_{n-1})a_n .
\]
The identity $24v(C+u)(v-u)=(C+2v)^3+(C+2u-2v)^3-(C+2u)^3-C^3$ of the proof of Theorem~\ref{thm:all-triangular-core-residuals} telescopes both sums. The terms $(C+2a_0)^3=(C+2b_0)^3$ cancel, $b_{t_+}=b_{n_u}$ and $a_{t_-}=a_{n_v}$ by Lemma~\ref{lem:lines}(2), and on every nonempty line $\mathsf A_d-\mathsf B_d$ equals $2(b_n-b_{n-1})-C$, respectively $C-2(a_n-a_{n-1})$. Hence
\[
 -24g_p=-(C+2b_{n_u})^3+(C+2a_{n_v})^3+\sum_{\ell_d\ne\emptyset}(\mathsf A_d-\mathsf B_d)^3+(t_+-t_-)C^3 .
\]
By Lemma~\ref{lem:lines}(4),(5), a free line contributes $L_{o_d}^3$, an $\alpha$-capped line $-C^3$ and a $\beta$-capped line $C^3$, an open end the cube of its form, a closed $u$-end $C^3$ and a closed $v$-end $-C^3$. Since $t_\pm=n^{\rm f}_\pm+n^\alpha_\pm+n^\beta_\pm$, this gives $-24g_p=\sum_oL_o^3+(w_+-w_-)C^3$ with $w_+=n^{\rm f}_++2n^\beta_++\epsilon_u$ and $w_-=n^{\rm f}_-+2n^\alpha_-+\epsilon_v$, and $w_+=w_-$ by Lemma~\ref{lem:balance}. Similarly $\sum_{\ell_d\ne\emptyset}(\mathsf A_d-\mathsf B_d)=2b_{n_u}-2a_{n_v}-(t_+-t_-)C$ gives $\sum_oL_o=-(w_+-w_-)C=0$.

By Lemma~\ref{lem:lines}, a point of $W_p$ is determined by $b_0$, $C$ and the steps $b_n-b_{n-1}$, $a_n-a_{n-1}$ of the free lines, which are arbitrary; a capped line has step $0$ or $C$, and the only further relations are those of the closed ends. These relations are independent unless both ends are closed and no line is free; then Lemma~\ref{lem:balance} gives $n^\beta_+=n^\alpha_-$, the two relations coincide, and $\kappa(S)=0$. By the first part of Lemma~\ref{lem:balance} and Lemma~\ref{lem:AR}, $\dim W_p=2\kappa(S)$ if $\kappa(S)\ge1$ and $\dim W_p=1$ if $\kappa(S)=0$. If all $L_o$ vanish, every free step equals $C/2$, and each end imposes the single equation $2b_0+h_0C=0$ by Lemma~\ref{lem:balance}. So the kernel of $(L_o)_o$ is a line, and its image is the hyperplane. If $\kappa(S)\ge2$, invariance of $g_p$ under the translation $\tau$ gives $\sum_oL_o(\tau)y_o^2=0$ on the hyperplane, which forces $L_o(\tau)=0$ because there are at least four variables. If $S$ has no edge, then $g_p=0$, and either $S$ lies on the axes, so that $\mu(S)$ is a hook with $\kappa\le1$, or $S\subset\{(0,0),(1,1)\}$ and $\kappa=0$.

(2) In the one-leg chart the vectors $a=e_{(2,0)}$ and $c=e_{(1,1)}$ have no weight-$(1,1)$ variation, because the components of degrees $(1,-1)$ and $(0,0)$ vanish, and the coordinates of $\lambda$ vanish on $K$ (proof of Theorem~\ref{thm:odd}). The gauge transformations kill $\gamma$ at the cells $t$ with $t-(1,1)\in P$. So $W_p$ is given by the system above on $P$, with the axes $\{a=1\}$ and $\{b=0\}$ and with the linearized Koszul relation $\gamma(2,0)=\alpha(1,1)$, as in the proof of Theorem~\ref{thm:all-triangular-core-residuals}. The bottom edge $((1,1),(2,0))$ of $\ell_1$ has both endpoints on axes; there $\mathsf A_1=b_1-a_1$, $\alpha=b_1$ and $\beta=C+a_1$, and it contributes $b_1(C+a_1)(b_1-a_1)$. Lemma~\ref{lem:lines} holds with (2) replaced by $b_n-b_{n-1}=\mathsf A_{2n-1}$ and $a_n-a_{n-1}=\mathsf B_{3-2n}$ for $n\ge2$ and $\mathsf A_1=b_1-a_1$; the equations $(XY)$ at $(2,0)$ and at $(1,1)$ link $\ell_1$ to its neighbors. The same telescoping gives
\[
 -24g_p=\sum_oL_o^3+(1+w_+-w_-+s_1)\,C^3,
\]
where $w_\pm$ are formed as before from the lines with $d\ge3$, respectively $d\le-1$, and $s_1$ is $0$, $-1$ or $1$ according as $\ell_1$ is free, $\alpha$-capped or $\beta$-capped. In the coordinates of $S$ the line $\ell_d$ corresponds to the even content $d-1$, and the argument of Lemma~\ref{lem:balance}, applied to the pairs $(\delta_{x-1},\delta_x)$ for $x=2,4,\dots$, gives $w_+=h_1-1$ and $w_-=h_{-1}-1$, with $h_x=h_x(\mu(S))$. Since $\mu(S)$ has only odd removable cells, $h_{\pm1}\in\{h_0,h_0-1\}$, not both equal to $h_0-1$. The line $\ell_1$ is free if $h_1=h_{-1}=h_0$, $\alpha$-capped if $h_{-1}=h_0-1$, and $\beta$-capped if $h_1=h_0-1$. In each case $h_1-h_{-1}+s_1=0$, so the coefficient of $C^3$ is $1=L_*^3/C^3$, and likewise $\sum_oL_o=-C$. The parameters are now $a_1$, $C$ and the free steps, with the special step $b_1-a_1$; two closed ends with no free line would give $|E(S)|=0$, which Lemma~\ref{lem:AR} excludes. So $\dim W_p=|E(S)|$. If all forms vanish, then $C=0$, every step vanishes, and either end forces $a_1=0$; so the forms are an isomorphism onto the hyperplane. If $(1,0)$ or $(0,1)$ is missing, $P$ has no edge, $g_p=0$, and $\mu(S)$ is a row or a column, with $\kappa'=0$.

Finally, $g_p$ factors through a linear surjection onto the hyperplane whose kernel lies in $V(g_p)$, so $\PP(W_p)\setminus V(g_p)$ fibers over the complement of the Fermat cubic with fibers $\CC$ or points. Theorem~\ref{thm:all-triangular-core-residuals} computes the Euler characteristic of that complement, and a zero cubic gives $b_3=0=\frac13(1-\omega_\kappa)$ for $\kappa\le1$.
\end{proof}

For $S=B_m$ and $S=T_{m-1}$ the forms of Theorem~\ref{thm:fermat} are those listed in the proof of Theorem~\ref{thm:all-triangular-core-residuals}. For the point of length fourteen in Figure~\ref{fig:intro-node}, the lines $\ell_1,\ell_5,\ell_{-1},\ell_{-5}$ are free, $\ell_3$ is $\alpha$-capped and $\ell_{-3}$ is $\beta$-capped, and both ends are open; so $|O(S)|=6$, $\kappa=3$ and the residual is the Segre cubic, as in Theorem~\ref{thm:node}.

\begin{corollary}\label{cor:allnu}
At every torus-fixed point of length $k$ in either nodal sector, special or not,
\[
 (-1)^k\nu(p_S)=\omega_{\kappa(S)}\quad\text{(even sector)},\qquad (-1)^k\nu(p_S)=\omega_{\kappa'(S)+1}\quad\text{(odd sector)}.
\]
\end{corollary}
\begin{proof}
At a special point combine Theorems~\ref{thm:local-formula}, \ref{thm:odd} and~\ref{thm:fermat} with Lemma~\ref{lem:node-parity}. At a smooth non-monomial point $\nu=(-1)^k$. There the cubic part $f_3$ of the potential vanishes on the tangent space $K$ of the critical locus: for $v\in K$ an arc $tv+t^2w+O(t^3)$ in the critical locus gives $\mathcal Hw+\nabla f_3(v)=0$, with $\mathcal H$ the Hessian, so $\nabla f_3(v)\in K^\perp$ and $3f_3(v)=\langle\nabla f_3(v),v\rangle=0$. Hence $g_p=0$, and Theorem~\ref{thm:fermat} forces $\kappa(S)\le1$, respectively $\kappa'(S)=0$, where the right side is $1$. At a monomial point $\nu=(-1)^{\dim T}=(-1)^k$. In the even sector this means $(2,2)\notin S$, so $h_0(\mu(S))\le2$, and
\[
 \kappa=h_0-\sum_{j\ge0}(h_{2j+1}-h_{2j+2})-\sum_{j\ge0}(h_{-2j-1}-h_{-2j-2})\le h_0\le2,
\]
where $\omega_\kappa=1$. In the odd sector $I_W\ni xy-z^2$ is monomial exactly when $xy$ and $z^2$ lie in $I_W$, that is, when the basis vector $u^2v^2$, the cell $(1,2)$ of $S$, is absent. Then $h_{-1}\le1$, and the same grouping gives $\kappa'\le h_1+h_{-1}-h_0\le1$, where $\omega_{\kappa'+1}=1$.
\end{proof}

\begin{proof}[Proof of Theorems~\ref{conj:node} and~\ref{conj:oddnode}, and of \eqref{eq:Eodd}]
Expanding $(2+\zeta+\zeta^{-1})^\kappa=\sum_n\binom{2\kappa}{\kappa+n}\zeta^n$, Proposition~\ref{prop:refined-node} gives, for every $n\in\ZZ$,
\[
 \sum_S\tbinom{2\kappa(S)}{\kappa(S)+n}q^{|S|}=\prod_{m\ge1}(1-q^m)^{-2}q^{n^2}
\]
over the even fixed points. Summing over $n$ with all coefficients equal to one, and taking $n=0$ alone, gives
\begin{gather*}
 \sum_S4^{\kappa(S)}q^{|S|}=\prod_{m\ge1}(1-q^m)^{-2}\sum_{n\in\ZZ}q^{n^2},\\
 \sum_S\tbinom{2\kappa(S)}{\kappa(S)}q^{|S|}=\prod_{m\ge1}(1-q^m)^{-2},
\end{gather*}
and the coefficients $\zeta_3^n$ give \eqref{eq:GNS} for $N=2$, since $(2+\zeta_3+\zeta_3^{-1})^\kappa=1$. By Corollary~\ref{cor:allnu},
\begin{align*}
 \sum_kD^{(2)}_kq^k=\sum_S\omega_{\kappa(S)}q^{|S|}
 &=\prod_{m\ge1}(1-q^m)^{-2}\Bigl(\frac32-\frac12\sum_{n\in\ZZ}q^{n^2}\Bigr)\\
 &=\prod_{m\ge1}(1-q^m)^{-2}\Bigl(1-\sum_{j\ge1}q^{j^2}\Bigr).
\end{align*}
In the odd sector, $\zeta^{-\kappa'}(1+\zeta)^{2\kappa'+1}=\sum_n\binom{2\kappa'+1}{\kappa'+n}\zeta^n$, so $\sum_S\binom{2\kappa'(S)+1}{\kappa'(S)+n}q^{|S|}=\prod(1-q^m)^{-2}q^{n^2-n}$. Summing with all coefficients equal to one, and over $n\in\{0,1\}$ using $\binom{2\kappa'+1}{\kappa'}+\binom{2\kappa'+1}{\kappa'+1}=\binom{2\kappa'+2}{\kappa'+1}$, gives
\begin{gather*}
 \sum_S2^{2\kappa'(S)+1}q^{|S|}=2\prod_{m\ge1}(1-q^m)^{-2}\sum_{j\ge0}q^{j(j+1)},\\
 \sum_S\tbinom{2\kappa'(S)+2}{\kappa'(S)+1}q^{|S|}=2\prod_{m\ge1}(1-q^m)^{-2}.
\end{gather*}
The coefficients $\zeta_3^{n-1/2}=e^{2\pi i(n-1/2)/3}$ give \eqref{eq:Eodd} in all orders, because $1+\zeta_3=e^{\pi i/3}$ and hence $\zeta_3^{-\kappa'}(1+\zeta_3)^{2\kappa'+1}=e^{\pi i/3}$. Since $\omega_{\kappa'+1}=\frac32\binom{2\kappa'+2}{\kappa'+1}-2^{2\kappa'+1}$, Corollary~\ref{cor:allnu} gives
\begin{align*}
 \sum_kD^{\mathrm{odd}}_kq^k&=\prod_{m\ge1}(1-q^m)^{-2}\Bigl(3-2\sum_{j\ge0}q^{j(j+1)}\Bigr)\\
 &=\prod_{m\ge1}(1-q^m)^{-2}\Bigl(1-2\sum_{n\ge1}q^{n(n+1)}\Bigr).
\end{align*}
\end{proof}

\begin{remark}\label{rem:types}
Let $N_\kappa(q)$ count the even fixed points of charge $\kappa$. Proposition~\ref{prop:refined-node} inverts to
\[
 N_\kappa(q)=\prod_{m\ge1}(1-q^m)^{-2}\sum_{J\ge0}a_{\kappa,J}\,q^{J^2},
\]
where $\sum_\kappa a_{\kappa,0}Y^\kappa=1$ and $\sum_\kappa a_{\kappa,J}Y^\kappa=2T_J(Y/2-1)$ for $J\ge1$, with $T_J$ the Chebyshev polynomial. So the residual of charge $\kappa$ first occurs at length $\kappa^2$, at the core $B_{\kappa-1}$. For instance the Segre-type points have $N_3=\prod(1-q^m)^{-2}(q^9-8q^{16}+35q^{25}-112q^{36}+\cdots)$, which gives the counts $1,2,5,10,20,36,65$ of Theorem~\ref{thm:node} and $102$ at length sixteen. In the odd sector the residual with invariant $\kappa'$ first occurs at length $\kappa'(\kappa'+1)$, at $T_{\kappa'-1}$. The theta correction of Theorem~\ref{conj:node} is therefore a weighted sum over all charges, and not a contribution of the cores alone. Appendix~\ref{app:code} lists computations that check Theorem~\ref{thm:fermat} and both series independently.
\end{remark}

\subsection{Beyond the node: \texorpdfstring{$A_2$}{A2} and \texorpdfstring{$A_3$}{A3}}\label{sec:higherA}
The procedure of Section~\ref{sec:local} applies for $N=3,4$. The new feature is the Igusa quartic.

\begin{proposition}\label{prop:igusa}
Let $I_4\subset\PP^4=\{x_1+\cdots+x_6=0\}\subset\PP^5$ be the Igusa quartic $(\sum x_i^2)^2-4\sum x_i^4=0$.
\begin{enumerate}
\item $\chi(\PP^4\setminus I_4)=1$.
\item $\Hilb^{12}_0(\{xy=z^3\})$ has exactly two special fixed points with $\dim K=3k+9$, namely
\[
 \{1,uv,v^3,u^3,u^2v^2,uv^4,u^4v,v^6,u^3v^3,u^2v^5,uv^7,v^9\}
\]
and its image under $u\leftrightarrow v$. They satisfy Proposition~\ref{hyp:H}, all six coordinates of $K''_0$ have weight one, and $g_p$ is invariant under one translation direction. Modulo this direction, $g_p(Ax)=c\,I_4(x)$ for explicit $A\in GL_5(\QQ)$ and $c\in\QQ^*$.
\item Consequently $\chi(g_p^{-1}(1))=4$ and $\nu(p)=(-1)^{45}(1-4)=3$ at both points.
\end{enumerate}
\end{proposition}
\begin{proof}
(1) The line $\ell=\{x_1=x_2,\ x_3=x_4,\ x_5=x_6\}$ lies in $I_4$. Write
\[
 x=(a+u_1,\,a-u_1,\,b+u_2,\,b-u_2,\,c+u_3,\,c-u_3),\qquad a+b+c=0,
\]
so that $(a,b)$ are coordinates along $\ell$ and $[u_1:u_2:u_3]$ are the coordinates of the projection $\PP^4\setminus\ell\to\PP^2$, whose fibers are affine planes. Using $a^4+b^4+c^4=\frac12(a^2+b^2+c^2)^2$ for $a+b+c=0$, one finds
\begin{gather*}
 \tfrac14I_4(x)=q_u(a,b)+R(u),\\
 R(u)=(u_1+u_2+u_3)(-u_1+u_2+u_3)(u_1-u_2+u_3)(u_1+u_2-u_3),
\end{gather*}
where $q_u(a,b)=\alpha a^2+\beta ab+\gamma b^2$ with $\alpha=4(u_2^2-2u_1^2-2u_3^2)$, $\beta=4(u_1^2+u_2^2-5u_3^2)$, $\gamma=4(u_1^2-2u_2^2-2u_3^2)$, and
\[
 \beta^2-4\alpha\gamma=-144\,R(u).
\]
Over a point with $R(u)\ne0$ the binary form $q_u$ is nondegenerate, so the fiber meets $I_4$ in a smooth affine conic $\{q_u=-R(u)\}\cong\CC^*$, and the complement in the fiber has Euler characteristic $1$. Over a point with $R(u)=0$ the fiber meets $I_4$ in the cone $\{q_u=0\}$, which is a double line through the origin or the whole plane, and the complement has Euler characteristic $0$. Since $\ell\subset I_4$,
\[
 \chi(\PP^4\setminus I_4)=\chi(\PP^2\setminus V(R))=3-(4\cdot2-6)=1,
\]
because $V(R)$ consists of four lines, no three of them concurrent.

(2) The fixed points, their tangent spaces, Proposition~\ref{hyp:H} and the residuals are computed as in Theorem~\ref{thm:node}. The translation direction is the kernel of the linear map $\xi\mapsto\partial_\xi g_p$. Modulo it, the singular locus of $V(g_p)$ consists of fifteen rational lines meeting by threes in fifteen rational points, as for $I_4$. An incidence-preserving bijection of the two configurations and six points in general position determine $A$, and the identity $g_p(Ax)=c\,I_4(x)$ is then checked coefficient by coefficient. The matrices are listed in Appendix~\ref{app:code}.

(3) The zero locus of $g_p$ in $\PP^5$ is a cone over $V(g_p\bmod\text{translation})\cong I_4$, with vertex in $V(g_p)$. So $\chi(\PP^5\setminus V(g_p))=\chi(\PP^4\setminus I_4)=1$, and $g_p^{-1}(1)\to\PP^5\setminus V(g_p)$ is a $\mu_4$-torsor. Here $\dim K=36+9=45$.
\end{proof}

\begin{proposition}\label{prop:A2A3}
For $N=3$ and $k\le13$, and for $N=4$ and $k\le11$, every special fixed point satisfies Proposition~\ref{hyp:H}. At the two points of Proposition~\ref{prop:igusa} the Behrend value is $3$. At length $13$ the two special points with $\dim K=3k+9$ are obtained from those of length $12$ by adding $v^{12}$, respectively $u^{12}$; their residuals are again the Igusa quartic modulo a translation, and $\nu=-3$. At the two special points of length $13$ with $\dim K=3k+20$, namely
\[
 \{1,uv,v^3,u^3,u^2v^2,uv^4,u^4v,v^6,u^3v^3,u^6,u^2v^5,uv^7,v^9\}
\]
and its image under $u\leftrightarrow v$, all seven coordinates of $K''_0$ have weight one, and the point-count interpolation of Section~\ref{sec:local} gives $\chi(g_p^{-1}(1))=-8$ and $\nu=-9$. At every other special point it gives $\chi(g_p^{-1}(1))=0$. With these values $D^{(N)}_k$ is given by the following table.
\begin{center}\small\upshape
\setlength{\tabcolsep}{3.2pt}
\begin{tabular}{@{}l|rrrrrrrrrrrrr@{}}
\toprule
$k$ & 1&2&3&4&5&6&7&8&9&10&11&12&13\\ \midrule
$D^{(3)}_k$ ($A_2$) & 1&3&6&11&18&31&49&78&119&180&267&398&587\\
$E^{(3)}_k$ & 1&3&6&11&18&31&49&78&119&180&267&394&567\\ \midrule
$D^{(4)}_k=E^{(4)}_k$ ($A_3$) & 1&3&6&12&20&35&56&92&142&221&330&&\\ \bottomrule
\end{tabular}
\end{center}
\end{proposition}

\begin{proof}
The computations of Appendix~\ref{app:code} give the fixed points, tangent spaces, slices and residuals exactly. The special points are of the types listed in Table~\ref{tab:A2A3}. At $k=12$ the $394$ fixed points contribute $(-1)^k\nu(p)=1$ each, except the two points of Proposition~\ref{prop:igusa}, which contribute $3$ each, so $D^{(3)}_{12}=392+6=398$. At $k=13$ the Igusa points contribute $3$ each and the two points of excess $20$ contribute $9$ each, so $D^{(3)}_{13}=563+6+18=587$. The Igusa identifications at $k=13$ are checked as in Proposition~\ref{prop:igusa}.
\end{proof}

\begin{table}[ht]
\centering\small
\begin{tabular}{@{}lll@{}}
\toprule
& special points, (excess; weights on $K''_0$) & $\chi(g^{-1}(1))$\\ \midrule
$A_2$, $k=8$ & $3\times(6;\,1^4,2)$ & $0$\\
$A_2$, $k=9$ & $6\times(6;\,1^4,2)$, $2\times(8;\,1^5)$ & $0$\\
$A_2$, $k=10$ & $18\times(6;\,1^4,2)$, $4\times(8;\,1^5)$, $1\times(16;\,1^6,2)$ & $0$\\
$A_2$, $k=11$ & $27\times(6;\,1^4,2)$, $12\times(8;\,1^5)$, $4\times(16;\,1^6,2)$ & $0$\\
$A_2$, $k=12$ & $57\times(6;\,1^4,2)$, $16\times(8;\,1^5)$, $12\times(16;\,1^6,2)$ & $0$\\
 & $2\times(9;\,1^6)$ & $4$\\
$A_2$, $k=13$ & $81\times(6;\,1^4,2)$, $44\times(8;\,1^5)$, $23\times(16;\,1^6,2)$ & $0$\\
 & $2\times(9;\,1^6)$ & $4$\\
 & $2\times(20;\,1^7)$ & $-8$\\
$A_3$, $k=9$ & $1\times(6;\,1^4,2^2)$, $2\times(6;\,1^4,2,3)$ & $0$\\
$A_3$, $k=10$ & $4\times(6;\,1^4,2^2)$, $4\times(6;\,1^4,2,3)$, $2\times(8;\,1^5,2)$ & $0$\\
$A_3$, $k=11$ & $9\times(6;\,1^4,2^2)$, $10\times(6;\,1^4,2,3)$, $4\times(8;\,1^5,2)$, & \\
 & $2\times(12;\,1^5,2^3)$, $1\times(16;\,1^6,2,3)$ & $0$\\ \bottomrule
\end{tabular}
\caption{Special fixed points for $A_2$ and $A_3$ in the computed range. Lengths not listed have no special points. The values $0$ and $-8$ were first obtained by point-count interpolation, and the value $4$ is proved in Proposition~\ref{prop:igusa}; all of them follow from Theorems~\ref{thm:local-formula} and~\ref{thm:bw-AN-sheaf}.}\label{tab:A2A3}
\end{table}

So for $A_2$ the first correction does not come from the analogue of $B_2$: the point of excess $16$ at $k=10$, with residual of weight $(1^6,2)$, has $\chi=0$. It comes from two points of excess $9$ at the length where the norm-three vectors are doubled. At length $13$ the two Igusa points persist, with one more cell each, and two new points of excess $20$ appear. Writing $D^{(3)}=\prod(1-q^m)^{-3}\theta_D$, the series $\theta_D$ differs from the theta series in \eqref{eq:GNS} by $4q^{12}+8q^{13}+O(q^{14})$. All twelve vectors of norm $13$ are primitive, so no rule that changes only the weights of imprimitive vectors can produce the second term. Section~\ref{sec:colouredAN} explains these values through the colored diagrams of the fixed points: the Igusa points and the points of excess twenty are the first fixed points whose fibers carry the representations $V^{*\otimes6}$ and $V^{\otimes2}\otimes V^{*\otimes5}$ of $SL_3$, and the normalized Behrend values $3$ and $9$ are the pairings of these characters with the local indices of the period side (Remark~\ref{rem:AN-evidence}).

\subsection{Colored diagrams at \texorpdfstring{$A_{N-1}$}{A(N-1)} points}\label{sec:colouredAN}
\begin{figure}[!htb]
\centering
\begin{tikzpicture}[x=1cm,y=1cm,font=\footnotesize,line cap=round,line join=round]
 \tikzset{cz/.style={fill=qiTeal!62,draw=white,line width=.5pt},co/.style={fill=qiTeal!22,draw=white,line width=.5pt},ct/.style={fill=qiAmber!32,draw=white,line width=.5pt},
  wone/.style={circle,fill=qiAmber,draw=white,line width=.8pt,inner sep=0pt,minimum size=8pt},
  wneg/.style={circle,fill=qiInk,draw=white,line width=.8pt,inner sep=0pt,minimum size=6.5pt},
  wpos/.style={circle,fill=white,draw=qiInk,line width=.8pt,inner sep=0pt,minimum size=6pt}}
 \draw[qiInk!28,dashed,line width=.5pt] (-3.724,-2.15)--(3.724,2.15);
 \draw[qiInk!28,dashed,line width=.5pt] (0,-4.3)--(0,4.3);
 \draw[qiInk!28,dashed,line width=.5pt] (3.724,-2.15)--(-3.724,2.15);
 \node[wneg] at (-3.45,-1.992) {};
 \node[wpos] at (-3.45,0) {};
 \node[wneg] at (-3.45,1.992) {};
 \node[wpos] at (-1.725,-2.988) {};
 \node[wneg] at (-1.725,-0.996) {};
 \node[wneg] at (-1.725,0.996) {};
 \node[wpos] at (-1.725,2.988) {};
 \node[wneg] at (0,-3.984) {};
 \node[wneg] at (0,-1.992) {};
 \node[wone] at (0,0) {};
 \node[wneg] at (0,1.992) {};
 \node[wneg] at (0,3.984) {};
 \node[wpos] at (1.725,-2.988) {};
 \node[wneg] at (1.725,-0.996) {};
 \node[wneg] at (1.725,0.996) {};
 \node[wpos] at (1.725,2.988) {};
 \node[wneg] at (3.45,-1.992) {};
 \node[wpos] at (3.45,0) {};
 \node[wneg] at (3.45,1.992) {};
 \filldraw[cz] (2.117,1.161) rectangle ++(0.29,0.29);
 \filldraw[cz] (-0.29,2.617) rectangle ++(0.29,0.29);
 \filldraw[co] (0,2.617) rectangle ++(0.29,0.29);
 \filldraw[cz] (2.247,-1.671) rectangle ++(0.29,0.29);
 \filldraw[ct] (2.247,-1.381) rectangle ++(0.29,0.29);
 \filldraw[cz] (-0.435,-3.202) rectangle ++(0.29,0.29);
 \filldraw[co] (-0.145,-3.202) rectangle ++(0.29,0.29);
 \filldraw[ct] (0.145,-3.202) rectangle ++(0.29,0.29);
 \filldraw[ct] (-0.435,-2.912) rectangle ++(0.29,0.29);
 \filldraw[cz] (-2.812,1.021) rectangle ++(0.29,0.29);
 \filldraw[co] (-2.522,1.021) rectangle ++(0.29,0.29);
 \filldraw[ct] (-2.812,1.311) rectangle ++(0.29,0.29);
 \filldraw[co] (-2.812,1.601) rectangle ++(0.29,0.29);
 \filldraw[cz] (-2.957,-1.891) rectangle ++(0.29,0.29);
 \filldraw[co] (-2.667,-1.891) rectangle ++(0.29,0.29);
 \filldraw[ct] (-2.377,-1.891) rectangle ++(0.29,0.29);
 \filldraw[ct] (-2.957,-1.601) rectangle ++(0.29,0.29);
 \filldraw[co] (-2.957,-1.311) rectangle ++(0.29,0.29);
 \filldraw[cz] (0.485,-0.145) rectangle ++(0.29,0.29);
 \filldraw[co] (0.775,-0.145) rectangle ++(0.29,0.29);
 \filldraw[ct] (1.065,-0.145) rectangle ++(0.29,0.29);
 \filldraw[cz] (-0.575,0.31) rectangle ++(0.29,0.29);
 \filldraw[ct] (-0.575,0.6) rectangle ++(0.29,0.29);
 \filldraw[co] (-0.575,0.89) rectangle ++(0.29,0.29);
 \filldraw[cz] (-0.72,-1.035) rectangle ++(0.29,0.29);
 \filldraw[co] (-0.43,-1.035) rectangle ++(0.29,0.29);
 \filldraw[ct] (-0.72,-0.745) rectangle ++(0.29,0.29);
 \node[wone] at (0,0) {};
 \node[text=qiAmber!85!black,font=\scriptsize] at (.36,-.34) {$\times3$};
 \begin{scope}[shift={(4.75,1.6)}]
  \node[anchor=west,font=\small] at (-.15,.55) {cells};
  \filldraw[cz] (0,0) rectangle ++(.26,.26); \node[anchor=west] at (.38,0.13) {color $0$};
  \filldraw[co] (0,-0.45) rectangle ++(.26,.26); \node[anchor=west] at (.38,-0.32) {color $1$};
  \filldraw[ct] (0,-0.9) rectangle ++(.26,.26); \node[anchor=west] at (.38,-0.77) {color $2$};
  \node[anchor=west,font=\small] at (-.15,-1.45) {local index per vector};
  \node[wone] at (.13,-2) {}; \node[anchor=west] at (.38,-2) {$w_3=1$, the origin};
  \node[wneg] at (.13,-2.5) {}; \node[anchor=west] at (.38,-2.5) {$w_3=-\frac13$, multiples of roots};
  \node[wpos] at (.13,-3) {}; \node[anchor=west] at (.38,-3) {$w_3=\frac13$, all other vectors};
 \end{scope}
\end{tikzpicture}
\caption{The fiber over the fixed point $S=\{1\}$ at an $A_2$ point. The diagrams whose only cell of color $0$ is the cell $(0,0)$ are the nine hooks with arm and leg at most two. Each is drawn next to its core vector in the root lattice $Q_3$, whose roots are the vertices of the inner hexagon; three hooks have core vector $0$. These are the nine weights of $V\otimes V^*=\CC^3\otimes\Lambda^2\CC^3$, the representation $V_S$ of the two partial blocks of $\mu(S)$ (Theorem~\ref{thm:AN-fibres}). The values $\zeta^{\operatorname{ht}(v)}$, $\zeta=i$, add up to $3+(2i-1)+(-2i-1)=1$ (Corollary~\ref{cor:AN-GNS}). The lattice points are marked by the local index per vector $w_3$ (Remark~\ref{rem:AN-weights}), which takes the value $-\frac13$ on the dashed lines of the roots away from the origin. The pairing of Theorem~\ref{conj:AN-pointwise} is $3\cdot1+6\cdot(-\frac13)=1$, the Behrend weight of the smooth point $p_S$.}
\label{fig:AN-hooks}
\end{figure}
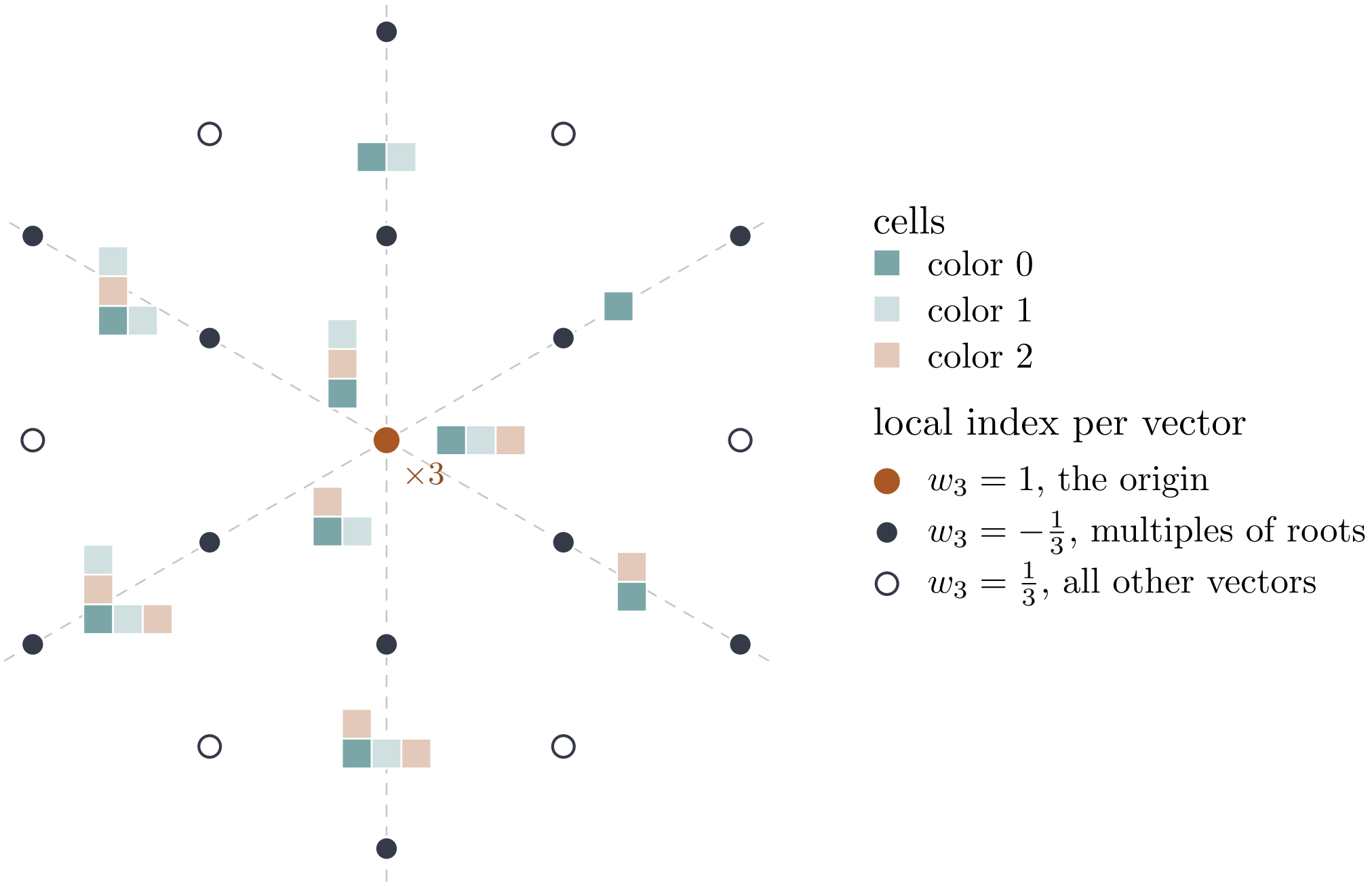

\begin{figure}[!htb]
\centering
\begin{tikzpicture}[x=1cm,y=1cm,font=\footnotesize,line cap=round,line join=round]
 \tikzset{cz/.style={fill=qiTeal!62,draw=white,line width=.5pt},co/.style={fill=qiTeal!22,draw=white,line width=.5pt},ct/.style={fill=qiAmber!32,draw=white,line width=.5pt},
  sl/.style={draw=qiAmber!85!black,dashed,line width=.7pt,rounded corners=1.5pt},
  wone/.style={circle,fill=qiAmber,draw=white,line width=.6pt,inner sep=0pt,minimum size=13pt,text=white,font=\tiny\bfseries},
  wneg/.style={circle,fill=qiInk,draw=white,line width=.6pt,inner sep=0pt,minimum size=12pt,text=white,font=\tiny},
  wpos/.style={circle,fill=white,draw=qiInk,line width=.6pt,inner sep=0pt,minimum size=11.5pt,text=qiInk,font=\tiny}}
 \begin{scope}
  \filldraw[cz] (0,0) rectangle ++(0.34,0.34);
  \filldraw[co] (0.34,0) rectangle ++(0.34,0.34);
  \filldraw[ct] (0.68,0) rectangle ++(0.34,0.34);
  \filldraw[cz] (1.02,0) rectangle ++(0.34,0.34);
  \filldraw[co] (1.36,0) rectangle ++(0.34,0.34);
  \filldraw[ct] (0,0.34) rectangle ++(0.34,0.34);
  \filldraw[cz] (0.34,0.34) rectangle ++(0.34,0.34);
  \filldraw[co] (0.68,0.34) rectangle ++(0.34,0.34);
  \filldraw[ct] (1.02,0.34) rectangle ++(0.34,0.34);
  \filldraw[cz] (1.36,0.34) rectangle ++(0.34,0.34);
  \filldraw[co] (0,0.68) rectangle ++(0.34,0.34);
  \filldraw[ct] (0.34,0.68) rectangle ++(0.34,0.34);
  \filldraw[cz] (0.68,0.68) rectangle ++(0.34,0.34);
  \filldraw[co] (1.02,0.68) rectangle ++(0.34,0.34);
  \filldraw[cz] (0,1.02) rectangle ++(0.34,0.34);
  \filldraw[co] (0.34,1.02) rectangle ++(0.34,0.34);
  \filldraw[ct] (0.68,1.02) rectangle ++(0.34,0.34);
  \filldraw[cz] (1.02,1.02) rectangle ++(0.34,0.34);
  \filldraw[ct] (0,1.36) rectangle ++(0.34,0.34);
  \filldraw[cz] (0.34,1.36) rectangle ++(0.34,0.34);
  \filldraw[co] (0.68,1.36) rectangle ++(0.34,0.34);
  \filldraw[co] (0,1.7) rectangle ++(0.34,0.34);
  \filldraw[ct] (0.34,1.7) rectangle ++(0.34,0.34);
  \filldraw[cz] (0.68,1.7) rectangle ++(0.34,0.34);
  \filldraw[cz] (0,2.04) rectangle ++(0.34,0.34);
  \filldraw[co] (0.34,2.04) rectangle ++(0.34,0.34);
  \filldraw[ct] (0,2.38) rectangle ++(0.34,0.34);
  \filldraw[cz] (0.34,2.38) rectangle ++(0.34,0.34);
  \filldraw[co] (0,2.72) rectangle ++(0.34,0.34);
  \filldraw[cz] (0,3.06) rectangle ++(0.34,0.34);
  \fill[qiAmber!10] (1.7,0) rectangle ++(0.34,0.34); \fill[qiTeal!8] (1.7,0.34) rectangle ++(0.34,0.34);
  \draw[sl] (1.73,0.03) rectangle (2.01,0.65);
  \draw[qiAmber!85!black,dashed,line width=.4pt] (1.73,0.34)--(2.01,0.34);
  \fill[qiAmber!10] (1.36,0.68) rectangle ++(0.34,0.34); \fill[qiTeal!8] (1.36,1.02) rectangle ++(0.34,0.34);
  \draw[sl] (1.39,0.71) rectangle (1.67,1.33);
  \draw[qiAmber!85!black,dashed,line width=.4pt] (1.39,1.02)--(1.67,1.02);
  \fill[qiAmber!10] (1.02,1.36) rectangle ++(0.34,0.34); \fill[qiTeal!8] (1.02,1.7) rectangle ++(0.34,0.34);
  \draw[sl] (1.05,1.39) rectangle (1.33,2.01);
  \draw[qiAmber!85!black,dashed,line width=.4pt] (1.05,1.7)--(1.33,1.7);
  \fill[qiAmber!10] (0.68,2.04) rectangle ++(0.34,0.34); \fill[qiTeal!8] (0.68,2.38) rectangle ++(0.34,0.34);
  \draw[sl] (0.71,2.07) rectangle (0.99,2.69);
  \draw[qiAmber!85!black,dashed,line width=.4pt] (0.71,2.38)--(0.99,2.38);
  \fill[qiAmber!10] (0.34,2.72) rectangle ++(0.34,0.34); \fill[qiTeal!8] (0.34,3.06) rectangle ++(0.34,0.34);
  \draw[sl] (0.37,2.75) rectangle (0.65,3.37);
  \draw[qiAmber!85!black,dashed,line width=.4pt] (0.37,3.06)--(0.65,3.06);
  \fill[qiAmber!10] (0,3.4) rectangle ++(0.34,0.34); \fill[qiTeal!8] (0,3.74) rectangle ++(0.34,0.34);
  \draw[sl] (0.03,3.43) rectangle (0.31,4.05);
  \draw[qiAmber!85!black,dashed,line width=.4pt] (0.03,3.74)--(0.31,3.74);
  \draw[->,qiInk!60] (-.2,0)--(2.278,0) node[right,text=qiInk] {$u$};
  \draw[->,qiInk!60] (0,-.2)--(0,4.284) node[above,text=qiInk] {$v$};
  \node[font=\small,anchor=south] at (1.02,4.556) {(a) $\mu(S)$ with six slots};
 \end{scope}
 \begin{scope}[shift={(4.25,0)}]
  \fill[qiAmber!14,rounded corners=3pt] (-.27,0.75) rectangle (1.27,3.23);
  \draw[qiInk!30,line width=.6pt] (0,-0.15)--(0,3.71);
  \node[text=qiInk] at (0,3.96) {$0$};
  \draw[qiInk!30,line width=.6pt] (0.5,-0.15)--(0.5,3.71);
  \node[text=qiInk] at (0.5,3.96) {$1$};
  \draw[qiInk!30,line width=.6pt] (1,-0.15)--(1,3.71);
  \node[text=qiInk] at (1,3.96) {$2$};
  \node[text=qiInk!70,anchor=east,font=\scriptsize] at (-.32,0.1) {$-6$};
  \fill[qiInk] (0,0.1) circle (.12);
  \fill[qiInk] (0.5,0.1) circle (.12);
  \fill[qiInk] (1,0.1) circle (.12);
  \node[text=qiInk!70,anchor=east,font=\scriptsize] at (-.32,0.52) {$-5$};
  \fill[qiInk] (0,0.52) circle (.12);
  \fill[qiInk] (0.5,0.52) circle (.12);
  \fill[qiInk] (1,0.52) circle (.12);
  \node[text=qiInk!70,anchor=east,font=\scriptsize] at (-.32,0.94) {$-4$};
  \fill[qiInk] (0,0.94) circle (.12);
  \fill[qiInk] (0.5,0.94) circle (.12);
  \filldraw[fill=white,draw=qiInk!70,line width=.6pt] (1,0.94) circle (.11);
  \node[text=qiInk!70,anchor=east,font=\scriptsize] at (-.32,1.36) {$-3$};
  \fill[qiInk] (0,1.36) circle (.12);
  \fill[qiInk] (0.5,1.36) circle (.12);
  \filldraw[fill=white,draw=qiInk!70,line width=.6pt] (1,1.36) circle (.11);
  \node[text=qiInk!70,anchor=east,font=\scriptsize] at (-.32,1.78) {$-2$};
  \fill[qiInk] (0,1.78) circle (.12);
  \fill[qiInk] (0.5,1.78) circle (.12);
  \filldraw[fill=white,draw=qiInk!70,line width=.6pt] (1,1.78) circle (.11);
  \node[text=qiInk!70,anchor=east,font=\scriptsize] at (-.32,2.2) {$-1$};
  \fill[qiInk] (0,2.2) circle (.12);
  \fill[qiInk] (0.5,2.2) circle (.12);
  \filldraw[fill=white,draw=qiInk!70,line width=.6pt] (1,2.2) circle (.11);
  \node[text=qiInk!70,anchor=east,font=\scriptsize] at (-.32,2.62) {$0$};
  \fill[qiInk] (0,2.62) circle (.12);
  \fill[qiInk] (0.5,2.62) circle (.12);
  \filldraw[fill=white,draw=qiInk!70,line width=.6pt] (1,2.62) circle (.11);
  \node[text=qiInk!70,anchor=east,font=\scriptsize] at (-.32,3.04) {$1$};
  \fill[qiInk] (0,3.04) circle (.12);
  \fill[qiInk] (0.5,3.04) circle (.12);
  \filldraw[fill=white,draw=qiInk!70,line width=.6pt] (1,3.04) circle (.11);
  \node[text=qiInk!70,anchor=east,font=\scriptsize] at (-.32,3.46) {$2$};
  \filldraw[fill=white,draw=qiInk!70,line width=.6pt] (0,3.46) circle (.11);
  \filldraw[fill=white,draw=qiInk!70,line width=.6pt] (0.5,3.46) circle (.11);
  \filldraw[fill=white,draw=qiInk!70,line width=.6pt] (1,3.46) circle (.11);
  \node[text=qiInk!70,font=\scriptsize] at (-.55,3.96) {level};
  \node[text=qiInk!70,font=\scriptsize] at (0.5,4.31) {runner};
  \node[font=\small,anchor=south] at (0.5,4.556) {(b) its abacus};
 \end{scope}
 \begin{scope}[shift={(9.35,2.25)}]
  \draw[qiInk!28,dashed,line width=.5pt] (-2.217,-1.28)--(2.217,1.28);
  \draw[qiInk!28,dashed,line width=.5pt] (0,-2.56)--(0,2.56);
  \draw[qiInk!28,dashed,line width=.5pt] (2.217,-1.28)--(-2.217,1.28);
  \node[wpos] at (1.2,2.078) {1};
  \node[wpos] at (1.2,1.386) {6};
  \node[wneg] at (1.2,0.693) {15};
  \node[wpos] at (1.2,0) {20};
  \node[wneg] at (1.2,-0.693) {15};
  \node[wpos] at (1.2,-1.386) {6};
  \node[wpos] at (1.2,-2.078) {1};
  \node[wpos] at (0.6,1.732) {6};
  \node[wpos] at (0.6,1.039) {30};
  \node[wneg] at (0.6,0.346) {60};
  \node[wneg] at (0.6,-0.346) {60};
  \node[wpos] at (0.6,-1.039) {30};
  \node[wpos] at (0.6,-1.732) {6};
  \node[wneg] at (0,1.386) {15};
  \node[wneg] at (0,0.693) {60};
  \node[wone] at (0,0) {90};
  \node[wneg] at (0,-0.693) {60};
  \node[wneg] at (0,-1.386) {15};
  \node[wpos] at (-0.6,1.039) {20};
  \node[wneg] at (-0.6,0.346) {60};
  \node[wneg] at (-0.6,-0.346) {60};
  \node[wpos] at (-0.6,-1.039) {20};
  \node[wneg] at (-1.2,0.693) {15};
  \node[wpos] at (-1.2,0) {30};
  \node[wneg] at (-1.2,-0.693) {15};
  \node[wpos] at (-1.8,0.346) {6};
  \node[wpos] at (-1.8,-0.346) {6};
  \node[wpos] at (-2.4,0) {1};
  \draw[->,qiTeal!80!black,line width=.6pt] (1.95,2.128)--(1.47,2.078); \node[text=qiTeal!80!black,anchor=west] at (1.95,2.128) {$\mu(S)$};
  \node[font=\small,anchor=south] at (0,2.306) {(c) weights of $V^{*\otimes6}$};
 \end{scope}
\end{tikzpicture}
\caption{The first Igusa point $S$ of Proposition~\ref{prop:igusa}, of length twelve, with the conventions of Figure~\ref{fig:AN-hooks}. (a) The diagram $\mu(S)$, whose twelve cells of color $0$ are the cells of $S$, is a $3$-core with core vector $(2,2,-4)$. Each dashed slot can be left empty, filled with its lower cell, of color $2$, or filled with both of its cells; the $3^6=729$ choices are the diagrams of $\Lambda(S)$. (b) The abacus of $\mu(S)$: the position $r+3j$ lies on the runner $r$ at the level $j$, and the beads are black. The six shaded levels are the partial blocks. Each has its beads on the runners $0$ and $1$, and moving its gap to another runner fills the corresponding slot. So $V_S=(\Lambda^2\CC^3)^{\otimes6}=V^{*\otimes6}$. (c) The weights of $V^{*\otimes6}$ with their multiplicities, which are the core vectors of the diagrams of $\Lambda(S)$; the core vector of $\mu(S)$ is a vertex. There are $90$ at the origin, $450$ on the lines of the roots and $189$ elsewhere, so the pairing of Theorem~\ref{conj:AN-pointwise} is $90-\frac{450}3+\frac{189}3=3$, the Behrend value of Proposition~\ref{prop:igusa}.}
\label{fig:AN-igusa}
\end{figure}
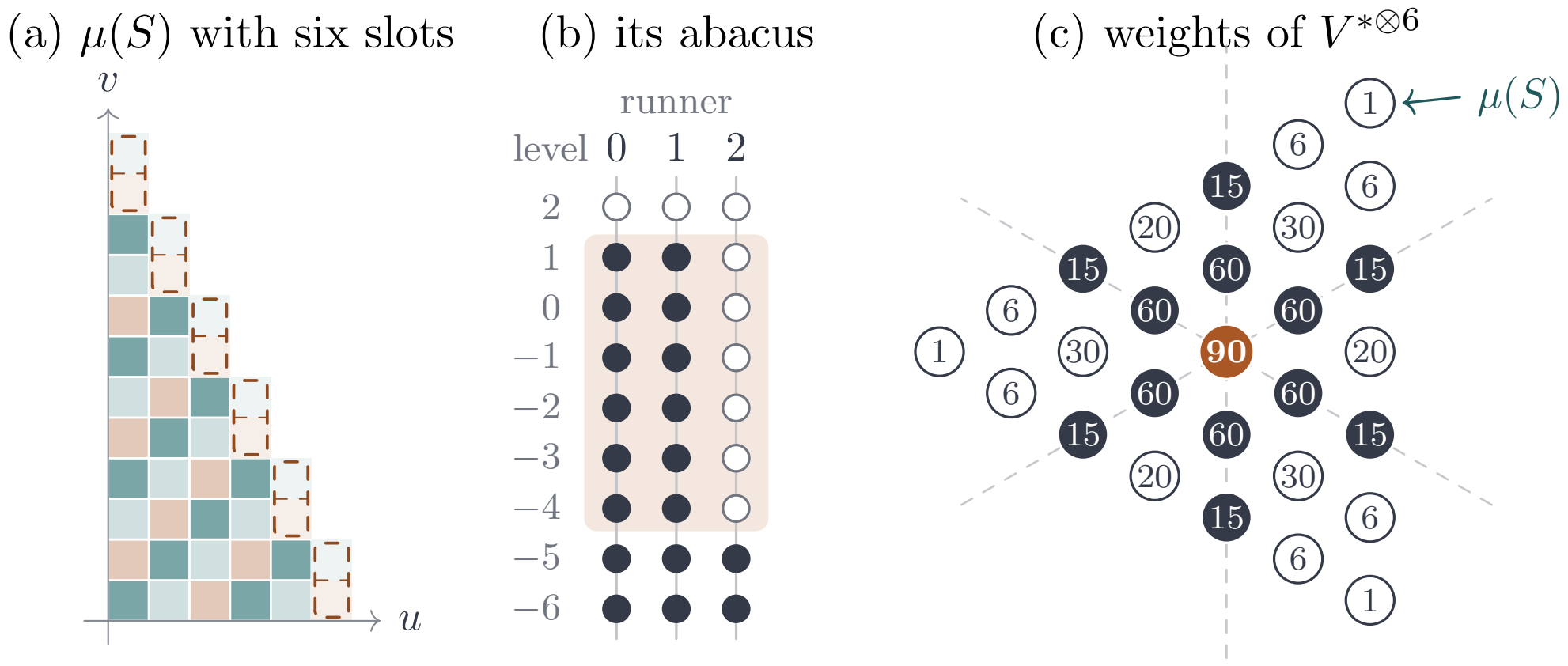

Section~\ref{sec:allresiduals} organized the nodal fixed points by the diagrams they generate. We now do this for every $N$. The diagrams with the same cells of color $0$ form a product of sets of subsets, one for each block of $N$ consecutive positions of the abacus, and their core vectors are the weights of a tensor product of exterior powers of $\CC^N$ (Theorem~\ref{thm:AN-fibres}). At the principal element of order $N+1$ these characters take the value one, which proves \eqref{eq:GNS} one fixed point at a time (Corollary~\ref{cor:AN-GNS}). Paired with the local indices of the period side they give a pointwise form of the correspondence at $A_{N-1}$ points (Theorem~\ref{conj:AN-pointwise}). For $N=2$ this is Corollary~\ref{cor:allnu} (Proposition~\ref{prop:AN-node}); for $N=3$ and $N=4$ it agrees with every normalized Behrend value computed in Section~\ref{sec:higherA} (Remark~\ref{rem:AN-evidence}). Figures~\ref{fig:AN-hooks} and~\ref{fig:AN-igusa} show the construction at $A_2$ points.

\subsubsection*{Diagrams, blocks and cores}
Fix $N\ge2$. As in Section~\ref{sec:allresiduals}, a diagram is a finite subset $\lambda\subset\mathbb N^2$ closed under the componentwise order, and the cell $(a,b)$ stands for $u^av^b$ and has content $a-b$. We give it the \emph{color} $(a-b)\bmod N$; for $N=2$ this is the color of Section~\ref{sec:allresiduals}. Write $n_c(\lambda)$ for the number of cells of color $c$ and $h_x(\lambda)$ for the number of cells of content $x$. By Section~\ref{sec:local}, the torus-fixed points $p_S$ of $\Hilb^k_0(S_0)$ correspond to the sets $S$ of $k$ cells of color $0$ that are closed under division by invariant monomials; we call these sets \emph{fixed points}, and write $\mu(S)$ for the diagram of all cells lying below a cell of $S$.

Let $\lambda_i$ be the number of cells of $\lambda$ in the row $b=i-1$. The Maya diagram $M(\lambda)=\{\lambda_i-i:i\ge1\}\subset\ZZ$ contains every sufficiently negative integer, and $\#(M(\lambda)\cap\ZZ_{\ge0})=\#(\ZZ_{<0}\setminus M(\lambda))$; its elements are the \emph{beads} and the other integers the \emph{gaps}. The last cell of the row $i$ has content $\lambda_i-i$, and the cell after it has content $\lambda_i-i+1$. Hence the removable cells of content $x$ correspond to the beads $x$ for which $x-1$ is a gap, the addable cells of content $x$ to the gaps $x$ for which $x-1$ is a bead, and adding a cell of content $x$ moves a bead from $x-1$ to $x$. The \emph{blocks} are $B_j=\{jN,\dots,jN+N-1\}$, $j\in\ZZ$, and $b_j(\lambda)=|M(\lambda)\cap B_j|$; so $b_j=N$ for $j\ll0$ and $b_j=0$ for $j\gg0$, and $B_j$ is \emph{partial} if $0<b_j<N$. The \emph{runner} $r\in\{0,\dots,N-1\}$ consists of the positions $r+jN$, one in each block, and its \emph{charge} is
\[
 v_r(\lambda)=\sum_{j\in\ZZ}\bigl([\,r+jN\in M(\lambda)\,]-[\,j<0\,]\bigr),\qquad \sum_rv_r(\lambda)=0 .
\]
The \emph{core vector} $v(\lambda)=(v_0,\dots,v_{N-1})$ lies in $Q_N=\{v\in\ZZ^N:\sum_rv_r=0\}$, which with the roots $e_r-e_s$ and $|v|^2=\sum_rv_r^2$ is the root lattice $\Lambda_{A_{N-1}}$. With the simple roots $\alpha_r=e_{r-1}-e_r$, $1\le r\le N-1$, the height of $v=\sum_rc_r\alpha_r$ is $\operatorname{ht}(v)=\sum_rc_r=-\sum_rr\,v_r$, and $\frac12|v|^2$ and $\operatorname{ht}(v)$ are the quadratic form and the linear form of \eqref{eq:GNS}.

Removing an $N$-ribbon, a connected skew diagram of $N$ cells containing no $2\times2$ square, from the rim of $\lambda$ moves a bead from a position $x$ to the gap $x-N$ on the same runner, and the removed cells have the contents $x-N+1,\dots,x$ \cite[Section~2.7]{JamesKerber}. So it does not change $v(\lambda)$, and it removes one cell of each color. The $N$-core of $\lambda$, obtained by removing ribbons as long as possible, is the diagram whose beads on the runner $r$ are the positions $r+jN$ with $j<v_r(\lambda)$, and $\lambda\mapsto(v(\lambda),\text{$N$-quotient})$ is a bijection from diagrams to $Q_N\times\{N\text{-tuples of partitions}\}$ under which the number $\operatorname{wt}(\lambda)$ of removed ribbons is the size of the quotient \cite[Theorem~2.7.30]{JamesKerber}, \cite[Section~I.1, Example~8]{Macdonald}, \cite{GarvanKimStanton}.

\begin{lemma}[Blocks]\label{lem:AN-blocks}
Let $\lambda$ be a diagram.
\begin{enumerate}
\item $h_x(\lambda)$ is the number of beads $\ge x$ if $x\ge0$, and the number of gaps $<x$ if $x\le0$.
\item The cells of color $0$ of $\lambda$ determine the block counts $b_j(\lambda)$, and are determined by them.
\item $n_0(\lambda)=\frac12|v(\lambda)|^2+\operatorname{wt}(\lambda)$.
\end{enumerate}
\end{lemma}
\begin{proof}
(1) For $x\ge0$, the cell of content $x$ in the row $i$ is $(x+i-1,i-1)$, and it lies in $\lambda$ if and only if $\lambda_i-i\ge x$. Conjugation of $\lambda$ changes the signs of the contents and replaces $M(\lambda)$ by the complement of $-1-M(\lambda)$, which gives the case $x\le0$.

(2) The cells of content $x$ form an initial segment of the diagonal $a-b=x$, so the cells of color $0$ are determined by the numbers $h_{jN}$, $j\in\ZZ$, and conversely. By (1), $h_{jN}=\sum_{j'\ge j}b_{j'}$ for $j\ge0$ and $h_{jN}=\sum_{j'<j}(N-b_{j'})$ for $j\le0$, and these numbers determine the $b_j$.

(3) Removing a ribbon lowers $n_0$ by one and preserves $v$, so it suffices to treat a core. If the beads on the runner $r$ are the positions $r+jN$ with $j<v_r$, then by (1) the number of cells of content $jN$ is $\sum_r(v_r-j)_+$ for $j\ge0$ and $\sum_r(j-v_r)_+$ for $j<0$. Summing over $j$ gives $n_0=\sum_r\frac12v_r(v_r+1)=\frac12|v|^2$, since $\sum_rv_r=0$.
\end{proof}

\begin{lemma}[Cornered diagrams]\label{lem:AN-cornered}
For a fixed point $S$, the cells of color $0$ of $\mu(S)$ are the cells of $S$, and every removable cell of $\mu(S)$ has color $0$. The map $S\mapsto\mu(S)$ is a bijection onto the diagrams whose removable cells all have color $0$, which are the diagrams whose beads form an initial segment of every block.
\end{lemma}
\begin{proof}
A cell of color $0$ below a cell $s\in S$ is the quotient of $s$ by an invariant monomial, so it lies in $S$. A removable cell of $\mu(S)$ is maximal in $\mu(S)$, so it lies in $S$. Conversely, if all removable cells of $\lambda$ have color $0$, then $\lambda$ is the set of cells below its removable cells, so $\lambda=\mu(S)$ for the set $S$ of its cells of color $0$, which is closed under division by invariant monomials. By the description of removable cells by beads, all of them have color $0$ if and only if no block contains a gap followed by a bead.
\end{proof}

For a fixed point $S$ let $b_j=b_j(\mu(S))$, let $J(S)$ be the set of partial blocks, $\beta(S)=\sum_{j\in J(S)}b_j$, and let $\Lambda(S)$ be the set of diagrams whose cells of color $0$ are the cells of $S$. Put
\[
 V_S=\bigotimes_{j\in J(S)}\Lambda^{b_j}\CC^N ,
\]
a representation of $GL_N$, and call the multiset $\{b_j:j\in J(S)\}$ the \emph{type} of $S$.

\begin{theorem}[Fibers of the color-zero map]\label{thm:AN-fibres}
Let $S$ be a fixed point.
\begin{enumerate}
\item The map $\lambda\mapsto(M(\lambda)\cap B_j)_{j\in J(S)}$ is a bijection from $\Lambda(S)$ onto $\prod_{j\in J(S)}\{T\subset B_j:|T|=b_j\}$. In particular $|\Lambda(S)|=\dim V_S$, and $\mu(S)$ is the diagram whose subsets are initial segments.
\item $N$ divides $\beta(S)$, and
\[
 \sum_{\lambda\in\Lambda(S)}x^{v(\lambda)}=(x_0x_1\cdots x_{N-1})^{-\beta(S)/N}\prod_{j\in J(S)}e_{b_j}(x_0,\dots,x_{N-1}),
\]
where $x^v=\prod_rx_r^{v_r}$ and $e_b$ is the elementary symmetric polynomial. That is, the core vectors of the diagrams of $\Lambda(S)$ are the weights of $V_S$ as a representation of $SL_N$, counted with multiplicity.
\item Every diagram lies in $\Lambda(S)$ for exactly one fixed point $S$, and $n_0(\lambda)=|S|$ for $\lambda\in\Lambda(S)$. For every function $F$ on $Q_N$,
\[
 \sum_Sq^{|S|}\sum_{\lambda\in\Lambda(S)}F\bigl(v(\lambda)\bigr)=\prod_{m\ge1}(1-q^m)^{-N}\sum_{v\in Q_N}F(v)\,q^{|v|^2/2}.
\]
\end{enumerate}
\end{theorem}
\begin{proof}
(1) By Lemma~\ref{lem:AN-blocks}(2), $\Lambda(S)$ consists of the diagrams with the block counts $b_j$. Given subsets $T_j\subset B_j$ with $|T_j|=b_j$ for all $j$, the set $\bigcup_jT_j$ contains all sufficiently negative integers, and its charge $\sum_{j\ge0}b_j-\sum_{j<0}(N-b_j)$ is that of $M(\mu(S))$, which is zero. So it is the Maya diagram of a unique diagram. Only the partial blocks offer a choice, and the last statement is Lemma~\ref{lem:AN-cornered}.

(2) The position $r+jN$ of the runner $r$ lies in $B_j$. For a block that is not partial, $[r+jN\in M(\lambda)]$ does not depend on $r$. Hence $v_r(\lambda)=c+\#\{j\in J(S):r+jN\in M(\lambda)\}$ with $c\in\ZZ$ independent of $r$ and of $\lambda\in\Lambda(S)$. Summing over $r$ gives $Nc+\beta(S)=0$. So $x^{v(\lambda)}=(x_0\cdots x_{N-1})^{-\beta/N}\prod_{j\in J(S)}\prod_{r:\,r+jN\in M(\lambda)}x_r$, and summing over the independent choices of (1) gives the formula. The monomials of $e_b$ are the weights of $\Lambda^b\CC^N$, and the factor $(x_0\cdots x_{N-1})^{-\beta/N}$ restricts the character of $V_S$ to the maximal torus of $SL_N$.

(3) The cells of color $0$ of a diagram are closed under division by invariant monomials, so they form a fixed point. By Lemma~\ref{lem:AN-blocks}(3), $\sum_Sq^{|S|}\sum_{\lambda\in\Lambda(S)}F(v(\lambda))=\sum_\lambda F(v(\lambda))\,q^{|v(\lambda)|^2/2+\operatorname{wt}(\lambda)}$, and the bijection with cores and quotients gives the right side.
\end{proof}

\begin{corollary}[Pointwise form of \eqref{eq:GNS}]\label{cor:AN-GNS}
Let $\zeta=e^{2\pi i/(N+1)}$. For every fixed point $S$,
\[
 \sum_{\lambda\in\Lambda(S)}\zeta^{\operatorname{ht}(v(\lambda))}=1 .
\]
Consequently $E^{(N)}(q)=\sum_Sq^{|S|}=\prod_{m\ge1}(1-q^m)^{-N}\sum_{v\in Q_N}\zeta^{\operatorname{ht}(v)}q^{|v|^2/2}$, which is \eqref{eq:GNS}.
\end{corollary}
\begin{proof}
Since $\operatorname{ht}(v)=-\sum_rr\,v_r$, we have $\zeta^{\operatorname{ht}(v)}=x^v$ at $x_r=\zeta^{-r}$. These are the roots of $t^{N+1}=1$ other than $\zeta^{-N}=\zeta$, so $\prod_r(t-x_r)=(t^{N+1}-1)/(t-\zeta)=\sum_{i=0}^N\zeta^{N-i}t^i$. Hence $e_b(x)=(-1)^b\zeta^b$, and $x_0\cdots x_{N-1}=(-1)^N\zeta^N$. By Theorem~\ref{thm:AN-fibres}(2), with $\beta/N\in\ZZ$, the sum is $\bigl((-1)^N\zeta^N\bigr)^{-\beta/N}\prod_{j\in J(S)}(-1)^{b_j}\zeta^{b_j}=1$. The second statement is Theorem~\ref{thm:AN-fibres}(3) with $F(v)=\zeta^{\operatorname{ht}(v)}$.
\end{proof}

In other words, the character of $V_S$ takes the value $1$ at the principal element of order $N+1=\mathsf h+1$ of $SL_N$. This is in the spirit of Kostant's theorem on the values of irreducible characters at this element \cite{Kostant}. The topological weight of every fixed point, the number one, is thus the evaluation of a character on its fiber; Gyenge, N\'emethi and Szendr\H oi \cite{GNS} and Nakajima \cite{Nakajima} prove the summed identity, also in type $D$.

\begin{proposition}[The node]\label{prop:AN-node}
Let $N=2$, $\alpha=e_0-e_1$, and let $w_{A_1}(0)=1$ and $w_{A_1}(v)=-\frac12$ for $v\ne0$.
\begin{enumerate}
\item \emph{Even sector.} The partial blocks of $\mu(S)$ correspond to its odd addable cells, so $|J(S)|=2\kappa(S)$ and $V_S=(\CC^2)^{\otimes2\kappa(S)}$. The number of $\lambda\in\Lambda(S)$ with $v(\lambda)=n\alpha$ is $\binom{2\kappa(S)}{\kappa(S)+n}$; with Theorem~\ref{thm:AN-fibres}(3) this is the first identity of Proposition~\ref{prop:refined-node}. Corollary~\ref{cor:allnu} in the even sector says
\[
 (-1)^k\nu(p_S)=\sum_{\lambda\in\Lambda(S)}w_{A_1}\bigl(v(\lambda)\bigr).
\]
\item \emph{Odd sector.} Let $S$ be a fixed point of the odd punctual Quot scheme of Section~\ref{sec:odd}, a set of odd cells closed under division by invariant monomials, and let $\Lambda'(S)$ be the set of diagrams whose odd cells are the cells of $S$. With the blocks $B'_j=\{2j-1,2j\}$ in place of the $B_j$, $\Lambda'(S)$ is obtained by choosing a position in each of the $|E(S)|=2\kappa'(S)+1$ partial blocks of $\mu(S)$. For $\lambda\in\Lambda'(S)$ write $v(\lambda)=n(\lambda)\alpha$ and $t(\lambda)=n(\lambda)-\frac12\in\frac12+\ZZ$. Then
\[
 \sum_{\lambda\in\Lambda'(S)}x^{2t(\lambda)}=(x+x^{-1})^{2\kappa'(S)+1},\qquad n_1(\lambda)=t(\lambda)^2-\tfrac14+\operatorname{wt}(\lambda),
\]
which gives the second identity of Proposition~\ref{prop:refined-node}, and Corollary~\ref{cor:allnu} in the odd sector says $(-1)^k\nu(p_S)=\sum_{\lambda\in\Lambda'(S)}w^{\mathrm{odd}}(t(\lambda))$, with $w^{\mathrm{odd}}(\pm\frac12)=\frac12$ and $w^{\mathrm{odd}}(t)=-1$ for $|t|\ge\frac32$.
\end{enumerate}
\end{proposition}
\begin{proof}
(1) By Lemma~\ref{lem:AN-cornered} a partial block $B_j$ of $\mu(S)$ has its bead at $2j$ and its gap at $2j+1$, and this pair is an addable cell of content $2j+1$. Conversely an odd addable cell of content $2j+1$ has a bead at $2j$ and a gap at $2j+1$. So $|J(S)|=|O(S)|=2\kappa(S)$ by Lemma~\ref{lem:AR}. By Theorem~\ref{thm:AN-fibres}(2) at $x_0=x$, $x_1=x^{-1}$, $\sum_{\lambda\in\Lambda(S)}x^{2n(\lambda)}=(x+x^{-1})^{2\kappa}$, which gives the count. Finally $\sum_\lambda w_{A_1}(v(\lambda))=\binom{2\kappa}{\kappa}-\frac12\bigl(4^\kappa-\binom{2\kappa}\kappa\bigr)=\omega_\kappa$.

(2) Lemmas~\ref{lem:AN-blocks} and~\ref{lem:AN-cornered} and Theorem~\ref{thm:AN-fibres}(1) hold for the odd cells and the blocks $B'_j$, with the same proofs; a partial block $B'_j$ of $\mu(S)$ has its bead at $2j-1$, and it corresponds to the even addable cell of content $2j$. The positions $2j$ and $2j-1$ of $B'_j$ lie on the runner $0$ at the level $j$ and on the runner $1$ at the level $j-1$. So every block $B'_j$ contributes $[j\le0]-[j<0]$ to $n_0-n_1$, and a partial block contributes $+1$ or $-1$ more, according as its bead lies on the runner $0$ or on the runner $1$. If $c$ of the partial blocks have their bead on the runner $0$, then $2n=n_0-n_1=2c-(2\kappa'+1)+1$, so $t=c-\kappa'-\frac12$, which gives the first formula. As in the proof of Lemma~\ref{lem:AN-blocks}(3), a $2$-core with $v=n\alpha$ has $n(n-1)$ odd cells, and $n(n-1)=t^2-\frac14$. Finally the values $t=\pm\frac12$ occur $\binom{2\kappa'+2}{\kappa'+1}$ times, so $\sum_\lambda w^{\mathrm{odd}}(t(\lambda))=\frac32\binom{2\kappa'+2}{\kappa'+1}-2^{2\kappa'+1}=\omega_{\kappa'+1}$.
\end{proof}

The functions $w_{A_1}$ and $w^{\mathrm{odd}}$ are the local indices of the period side, divided among the vectors of their orbits. At a section with a single node the orbit of $0$ has local index $1$ and the orbit $\{\pm j\delta\}$, $j\ge1$, has local index $-1$ (Corollary~\ref{cor:bw-node-period}). For the odd hull at a section of $\Delta_v$, normalized by the sign $(-1)^r$ of the Hodge locus, the orbit $\{\pm\frac12\}$ has local index $1$ and the orbits $\{\pm t\}$, $|t|\ge\frac32$, have local index $-2$ (Proposition~\ref{prop:bw-tangency-period}). So at a node the Behrend weight of every fixed point is the pairing of the character of its fiber with the local indices per vector. This is the statement we propose for all $N$. For a section $T$ whose only singular point has type $A_{N-1}$, $N\le5$, and $v\in\Lambda_{A_{N-1}}=Q_N$, let
\[
 w_N(v)=\frac{f^{\mathrm{loc}}_{Wv}(T)}{|Wv|}
\]
be the local index per vector, so that $\theta^{\mathrm{Lag}}_{A_{N-1}}=\sum_{v\in Q_N}w_N(v)\,q^{|v|^2/2}$ (Remark~\ref{rem:bw-D}).

\begin{theorem}[Pointwise McKay correspondence at $A_{N-1}$ points]\label{conj:AN-pointwise}
Let $2\le N\le5$, and let $T$ be a general section whose only singular point has type $A_{N-1}$. For every torus-fixed point $p_S\in\Hilb^k_0(S_0)$,
\[
 (-1)^k\nu_{\Hilb^k(\CC^3)}(p_S)=\sum_{\lambda\in\Lambda(S)}w_N\bigl(v(\lambda)\bigr)=\bigl\langle w_N,\ch V_S\bigr\rangle,
\]
the sum of $w_N$ over the weights of $V_S$, counted with multiplicity.
\end{theorem}

For $N=2$ this is Proposition~\ref{prop:AN-node}(1). We prove the theorem in Section~\ref{sec:bw-sheafAN}, for every $N\ge2$ (Theorem~\ref{thm:bw-AN-sheaf}). The Calabi--Yau torus $\CC^*_0$ localizes the Behrend function to graded ideals, and up to a smooth factor these form the critical locus of the generating function of the period side. The right side depends only on the type of $S$, and therefore so does the normalized Behrend weight of a fixed point.

\begin{proposition}\label{prop:AN-pointwise-implies}
For $2\le N\le5$, $\theta^{\mathrm{sh}}_{A_{N-1}}=\theta^{\mathrm{Lag}}_{A_{N-1}}$ in all orders.
\end{proposition}
\begin{proof}
By Section~\ref{sec:local}, $D^{(N)}_k=\sum_{|S|=k}(-1)^k\nu(p_S)$, the sum over the torus-fixed points. By Theorem~\ref{conj:AN-pointwise} and Theorem~\ref{thm:AN-fibres}(3) with $F=w_N$,
\[
 D^{(N)}(q)=\sum_Sq^{|S|}\sum_{\lambda\in\Lambda(S)}w_N\bigl(v(\lambda)\bigr)=\prod_{m\ge1}(1-q^m)^{-N}\theta^{\mathrm{Lag}}_{A_{N-1}}(q),
\]
and $\theta^{\mathrm{sh}}_{A_{N-1}}=\prod_m(1-q^m)^ND^{(N)}$.
\end{proof}

By Corollary~\ref{cor:generic-strata}(2) and Theorem~\ref{thm:bw-reduction}(3), the theorem for $N=3$ therefore shows that $\operatorname{CC}(\delta)$ has no component along the closure of $\Delta_{A_2}$, and the theorem for $N=3$ and $N=4$ that it has none along the closure of $\Delta_{A_3}$, since the strata above $\Delta_{A_3}$ are those of types $A_1$, $2A_1$ and $A_2$. For $\Delta_{A_4}$ the stratum $\Delta_{A_1A_2}$ above it is covered by the multiplicativity of the local indices over the singular points (Corollary~\ref{cor:bw-multiplicative}), so the theorem for $N=3,4,5$ shows that $\operatorname{CC}(\delta)$ has no component along the closure of $\Delta_{A_4}$ (Corollary~\ref{cor:bw-Astrata}). The $D_4$ singularity has no torus with isolated fixed points on its punctual Hilbert schemes, and needs a different argument.

\begin{remark}[The values of $w_N$]\label{rem:AN-weights}
For $N=3$, Hypothesis~\ref{hyp:D} holds for every vector at a general $A_2$ section, by Proposition~\ref{prop:Dproved}: the nonzero vectors of $\Lambda_{A_2}$ are the multiples of roots and the $A_2$-generic vectors. As in the proof of Theorem~\ref{thm:periodlocal}, the orbit of $j\alpha$, $j\ge1$, has local index $-\operatorname{Eu}_\Delta(0)=-2$ (Lemma~\ref{lem:EuDelta}), and a generic orbit has local index $j_{A_2}=2$. Hence
\[
 w_3(v)=\begin{cases}1,&v=0,\\ -\frac13,&v\ne0\ \text{a multiple of a root},\\ \frac13,&\text{otherwise},\end{cases}
\]
and $\theta^{\mathrm{Lag}}_{A_2}=\theta^{\mathrm{per}}_{A_2}=\frac13(2+\vartheta_{A_2})-4\sum_{j\ge1}q^{j^2}$. For $N=4,5$ Hypothesis~\ref{hyp:D} would give
\[
 w_N(v)=\sum_{\Phi'\ni v}\frac{(-1)^{\rk\Phi'}\operatorname{Eu}_{\overline S_{\Phi'}}(0)\,j_{\Phi'}(v)}{|W_{\Phi'}|\cdot c_{\Phi'}},
\]
the sum over the parabolic subsystems $\Phi'$ with $v\in\ZZ\Phi'$, where $c_{\Phi'}$ is the number of parabolic subsystems conjugate to $\Phi'$: the branch over $\Phi'$ maps to $\overline S_{\Phi'}$ with degree $|N_W(W_{\Phi'})/W_{\Phi'}|$. Summed over $v$ this is $\theta^{\mathrm{per}}_{A_{N-1}}$. Theorem~\ref{thm:bw-AN-indices} computes $w_N$ for every $N$ without Hypothesis~\ref{hyp:D}:
\[
 w_N(v)=\frac1{(N+1)!}\sum_{\mathcal Q}\mu(\hat0,\mathcal Q)\,(N+1)^{|\mathcal Q|},
\]
the sum over the set partitions $\mathcal Q$ of $\{1,\dots,N\}$ on whose blocks the entries of $v$ add up to zero, with $\mu$ the M\"obius function of the partition lattice. In the range of Table~\ref{tab:theta} it agrees with the formula above (Corollary~\ref{cor:bw-AN-values}).
\end{remark}

\begin{remark}[Evidence]\label{rem:AN-evidence}
For $N=3$, $V=\CC^3$ and $\Lambda^2V=V^*$, so the type of $S$ is a pair $(m_1,m_2)$ with $V_S=V^{\otimes m_1}\otimes V^{*\otimes m_2}$ and $m_1\equiv m_2\bmod3$. The right side of Theorem~\ref{conj:AN-pointwise} depends only on the type, and it is symmetric under $(m_1,m_2)\mapsto(m_2,m_1)$:
\begin{center}\small
\setlength{\tabcolsep}{4.5pt}
\begin{tabular}{@{}l|cccccccc@{}}
\toprule
type & $(0,0)$ & $(1,1)$ & $(0,3)$ & $(2,2)$ & $(1,4)$ & $(3,3)$ & $(0,6)$ & $(2,5)$\\
first length & $0$ & $1$ & $3$ & $4$ & $7$ & $9$ & $12$ & $13$\\
$\dim V_S$ & $1$ & $9$ & $27$ & $81$ & $243$ & $729$ & $729$ & $2187$\\
$\langle w_3,\ch V_S\rangle$ & $1$ & $1$ & $1$ & $1$ & $1$ & $1$ & $3$ & $9$\\ \midrule
type & $(4,4)$ & $(1,7)$ & & & & & & \\
first length & $16$ & $19$ & & & & & & \\
$\dim V_S$ & $6561$ & $6561$ & & & & & & \\
$\langle w_3,\ch V_S\rangle$ & $49$ & $59$ & & & & & & \\ \bottomrule
\end{tabular}
\end{center}
At each of the $1725$ fixed points of length $k\le13$ the right side equals the normalized Behrend value $(-1)^k\nu$ of Proposition~\ref{prop:A2A3}. It is $1$ except at the two Igusa points of length $12$ and their two successors of length $13$, which have types $(0,6)$ and $(6,0)$ and the value $3$ (Proposition~\ref{prop:igusa}), and at the two points of excess twenty of length $13$, which have types $(2,5)$ and $(5,2)$ and the value $9$. Each type of the first line occurs at these lengths, and all fixed points of the same type have the same computed value; for instance $22$ points of length $12$ and $41$ of length $13$ have type $(3,3)$ and value $1$. The value $3$ at the Igusa points is proved there; all these values, first obtained from the point-count interpolation of Section~\ref{sec:local}, now follow from Theorem~\ref{thm:bw-AN-sheaf}. It gives the normalized Behrend value $49$ at the unique fixed point of type $(4,4)$ of length $16$, and $59$ at the two fixed points of types $(1,7)$ and $(7,1)$ of length $19$.

For $N=4$, with the values of $w_4$ of Corollary~\ref{cor:bw-AN-values}, the right side is $1$ at every fixed point of length at most $12$, in agreement with Proposition~\ref{prop:A2A3} at the $919$ fixed points of length at most $11$. At length $13$ it is $1$ at $723$ of the $724$ fixed points, and $-4$ at the point
\[
 S_*=\{1,\ uv,\ u^2v^2,\ u^3v^3,\ u^4v^4,\ u^4,\ v^4,\ u^5v,\ uv^5,\ u^6v^2,\ u^2v^6,\ u^8,\ v^8\}
\]
of type $V\otimes(\Lambda^2V)^{\otimes4}\otimes\Lambda^3V$. So $D^{(A_3)}_{13}=723-4=719$, the value required by Proposition~\ref{prop:compare}, and the whole correction sits at a single fixed point.

At a node the residual of Theorem~\ref{thm:fermat} is a symmetric function of $2\kappa(S)=|J(S)|$ linear forms, one for each partial block. At the Igusa points the residual is the Igusa quartic, a symmetric function of six variables on the hyperplane where their sum vanishes, and the type is $(0,6)$: six partial blocks of the same size, with $V_S=V^{*\otimes6}$. At the points of excess twenty, with seven partial blocks, $K''_0$ has seven coordinates, all of weight one. This suggests that in general the residual at $p_S$ is a function of variables indexed by the partial blocks, symmetric under the permutations of blocks of equal size, whose Milnor fiber computes $\langle w_N,\ch V_S\rangle$. Theorem~\ref{thm:bw-AN-ghat} provides such a function, the generating function $\widehat G_S$ of the period side. It is the residual at nodes and at the Igusa points, and at the points of excess twenty it has the Euler characteristic that the point counts give for the residual (Remark~\ref{rem:bw-residuals}). Theorem~\ref{thm:bw-AN-sheaf} does not compute the residual in general, but it shows that, up to smooth factors, the fixed scheme of $\CC^*_0$ at $p_S$ is the critical locus of $\widehat G_S$ (Proposition~\ref{prop:bw-fixedlocus}).
\end{remark}

\begin{remark}[Hulls of other classes]\label{rem:AN-hulls}
For the reflexive module of color $c$ at an $A_{N-1}$ point, spanned by the monomials $u^av^b$ with $a-b\equiv c\bmod N$, the punctual submodules fixed by the torus correspond to the sets of cells of color $c$ closed under division by invariant monomials. The arguments above apply with the blocks $\{jN+c,\dots,jN+c+N-1\}$. The core vectors, shifted by a fixed vector, are then the weights of the corresponding tensor product of exterior powers, which lie in a nontrivial coset of $Q_N$ in the weight lattice; for $N=2$ and $c=1$ this is Proposition~\ref{prop:AN-node}(2). With the local indices of the classes over a non-free hull (Theorems~\ref{thm:bw-nonfree} and~\ref{thm:bw-An-nonfree}) in place of $w_N$, one obtains the analogue of Theorem~\ref{conj:AN-pointwise} for these hulls; the complete comparison is now proved by the shifted-color identity of Corollary~\ref{r27:shifted-colour-theta}, the module-character formula of Corollary~\ref{r27:An-module-character}, and Theorem~\ref{r27:all-A-hulls}.
\end{remark}

\section{The K3 pencil and nodal fibers}\label{sec:pencil}
Roughly speaking, on the quartic K3 pencil the remaining residue-zero identity of Part~II reduces to one local series, the Behrend-weighted punctual series at a node, because the vertical moduli with trivial hull are relative Hilbert schemes of points (Hypothesis~\ref{hyp:I}, proved in Corollary~\ref{cor:hypI}). These relative Hilbert schemes are smooth over the base away from the $108$ nodes of the pencil, and near a node they are products of a local factor with a smooth germ. With that moduli identification, a twisted form of Behrend's theorem expresses the virtual degrees through Behrend-weighted Euler characteristics, and the local factor contributes $D^{(2)}(q)$.

Let $\pi:Y\to\PP^1$ be the quartic K3 pencil of Part~II, with $108$ nodal fibers, let $H_N=\Hilb^N(Y/\PP^1)$ be the relative Hilbert scheme, and let $M^{\mathrm{id}}_N$ be the trivial-hull part of the vertical moduli (Part~II, Corollary~7.6). The universal ideal defines a morphism $H_N\to M^{\mathrm{id}}_N$, bijective on points.

\begin{hypothesis}[I]\label{hyp:I}
The morphism $H_N\to M^{\mathrm{id}}_N$ is an isomorphism of schemes.
\end{hypothesis}

Part~II proves Hypothesis~\ref{hyp:I} for $N\le3$, where $H_N$ is smooth (Part~II, Propositions~7.7 and~7.8). The argument of Theorem~\ref{thm:trivialhull} does not extend (Remark~\ref{rem:K3fibers}), but that of Theorem~\ref{thm:allorders} does: Corollary~\ref{cor:hypI} proves Hypothesis~\ref{hyp:I} for every $N$.

\subsection{A twisted Behrend formula}
The canonical bundle of $Y$ is $\pi^*\OO(-1)$. For a sheaf $F$ on a fiber, Serre duality gives $\Ext^2_Y(F,F)\cong\Ext^1_Y(F,F\otimes\omega_Y)^\vee$, and $\omega_Y$ restricted to the fiber is trivial but not canonically so. The obstruction theory $E$ of vertical sheaves therefore satisfies $E^\vee[1]\cong E\otimes\mathcal L$ with $\mathcal L=\omega_Y^{-1}=\pi^*\OO(1)$, and the obstruction sheaf is $\Omega_M\otimes\mathcal L$.

\begin{proposition}[Twisted Behrend formula]\label{prop:twisted}
Let $M$ be a proper scheme over $\PP^1$ with a perfect obstruction theory satisfying $E^\vee[1]\cong E\otimes\mathcal L$, $\mathcal L=\pi^*\OO(1)$, which over every affine open subset of $\PP^1$ is the symmetric obstruction theory of a moduli space of compactly supported sheaves on a Calabi--Yau threefold. Then
\[
 \deg[M]^{\vir}=\chi(M,\nu_M)-\chi(M_b,\nu_M|_{M_b})
\]
for a general fiber $M_b$.
\end{proposition}
\begin{proof}
Over an affine open set of $\PP^1$ the line bundle $\mathcal L$ is trivial, the obstruction theory is symmetric, and $M$ is locally the critical locus of a function on a smooth space \cite{BBJ}. Behrend's analysis of the intrinsic normal cone \cite[\S4]{Behrend27} applies there: the coarse intrinsic normal cone is a conic Lagrangian cycle
\[
 \mathfrak c_M=\sum_in_i\,[N^\vee_{S_i}]
\]
in the obstruction cone, where $S_i\subset M$ are closed irreducible subvarieties, $N^\vee_{S_i}$ are their conormal varieties in local smooth ambient spaces, and $\sum_in_i(-1)^{\dim S_i}\operatorname{Eu}_{S_i}=\nu_M$. The subvarieties and multiplicities are intrinsic, so they glue. Globally $\mathfrak c_M$ lies in the obstruction cone twisted by $\mathcal L$, and $[M]^{\vir}=\sum_in_i\,0^![N^\vee_{S_i}\otimes\mathcal L]$.

We compute each term on the Nash blowup $\nu_i:\widehat S_i\to S_i$ with Nash bundle $\widehat T_i$ of rank $s_i=\dim S_i$. The conormal variety is the image of the subbundle $\widehat N^\vee_i=\ker(\Omega_V|_{\widehat S_i}\to\widehat T_i^\vee)$ of a local ambient cotangent bundle, and the excess intersection formula \cite[\S6.3]{Fulton} gives
\[
 0^![N^\vee_{S_i}\otimes\mathcal L]=\nu_{i*}\bigl(c_{s_i}(\widehat T_i^\vee\otimes\mathcal L)\cap[\widehat S_i]\bigr),
\]
which is independent of the local ambient space. Put $\ell=c_1(\mathcal L)$, so that $\ell^2=0$ and $\ell=[M_b]$. Then $c_{s}(\widehat T^\vee\otimes\mathcal L)=c_s(\widehat T^\vee)+c_{s-1}(\widehat T^\vee)\ell$. The degree of $\nu_*c_{s}(\widehat T)$ is $\chi(S,\operatorname{Eu}_S)$, the degree of the Chern--Mather class \cite{MacPherson}. For general $b$ the fiber $S_b$ is transverse to a Whitney stratification of $S$, so $\nu^{-1}(S_b)$ is the Nash blowup of $S_b$ with Nash bundle $\widehat T_b$, $\widehat T|_{\nu^{-1}(S_b)}$ is an extension of the trivial normal line by $\widehat T_b$, and $\operatorname{Eu}_{S_b}=\operatorname{Eu}_S|_{S_b}$. Hence
\[
 \deg0^![N^\vee_S\otimes\mathcal L]=(-1)^s\bigl(\chi(S,\operatorname{Eu}_S)-\chi(S_b,\operatorname{Eu}_S|_{S_b})\bigr).
\]
Summing over $i$ gives the formula. For smooth $M$ of dimension $d$ it reads $\int c_d(\Omega_M\otimes\mathcal L)=(-1)^d(e(M)-e(M_b))$, which is the formula used in Part~II for $N\le3$.
\end{proof}

\subsection{The local factor at a node}
\begin{lemma}[Product lemma]\label{lem:prod}
Let $f=xy-z^2$ on $\CC^3$ and let $H^{\mathrm{loc}}_k\subset\Hilb^k(\CC^3)$ be the relative Hilbert scheme of $f$, that is, the zero scheme of the class of $f$ in the bundle $\OO^{[k]}/\OO$. Near a subscheme $Z$ supported at the origin,
\[
 (\Hilb^k(\CC^3),Z)\cong(H^{\mathrm{loc}}_k,Z)\times(\CC^{k-1},0).
\]
In particular $\nu_{H^{\mathrm{loc}}_k}(Z)=(-1)^{k-1}\nu_{\Hilb^k(\CC^3)}(Z)$.
\end{lemma}
\begin{proof}
The Jacobian ideal of $f$ is $\fm$, and $\fm\to\OO_Z/\CC$ is onto because $Z$ is supported at the origin. Choose vector fields $\xi_1,\dots,\xi_{k-1}$ on $\CC^3$ such that the classes of $\xi_i(f)|_Z$ form a basis of $\OO_Z/\CC$. For $W$ near $Z$ solve $\overline f(e^{-s\cdot\xi}W)=0$ for $s\in\CC^{k-1}$ by the implicit function theorem. The map $W\mapsto(s(W),e^{-s(W)\cdot\xi}W)$ is inverse to $(s,W')\mapsto e^{s\cdot\xi}W'$.
\end{proof}

\subsection{The virtual degrees}
\begin{theorem}\label{thm:pencil}
With $b_N=e(\mathrm{K3}^{[N]})$,
\begin{equation}\label{eq:pencil-degrees}
 \deg[M^{\mathrm{id}}_N]^{\vir}=107\,b_N-108\,\Bigl[\prod_{m\ge1}(1-q^m)^{-22}D^{(2)}(q)\Bigr]_N .
\end{equation}
The residue-zero identity of Part~II, (7.10), is equivalent to Theorem~\ref{conj:node}, and therefore holds in all orders. In particular $\deg[M^{\mathrm{id}}_N]^{\vir}=[q^{N-1}](-1+108\Theta_+)/\Delta$ for every $N$; for $N=4,\dots,16$ these degrees are
\[
\begin{gathered}
 320\,058,\ 2\,596\,536,\ 17\,996\,920,\ 110\,376\,864,\ 613\,085\,193,\ 3\,135\,137\,856,\\
 14\,940\,587\,052,\ 66\,974\,338\,080,\ 284\,497\,720\,806,\ 1\,152\,023\,167\,872,\\
 4\,468\,673\,740\,248,\ 16\,672\,605\,204\,416,\ 60\,039\,204\,446\,385 .
\end{gathered}
\]
With $E^{(2)}$ in place of $D^{(2)}$ the degrees would be smaller by $324\,b_{N-9}$ for $9\le N\le16$.
\end{theorem}
\begin{proof}
By Corollary~\ref{cor:hypI}, $M^{\mathrm{id}}_N=H_N$ as schemes. The vertical moduli of sheaves supported on fibers satisfy the hypotheses of Proposition~\ref{prop:twisted}: over an affine open subset $B\subset\PP^1$ the threefold $\pi^{-1}(B)$ has trivial canonical bundle, and the sheaves have proper support. So $\deg[H_N]^{\vir}=\chi(H_N,\nu)-\chi(H_{N,b},\nu)$. Over a regular value $t$ of $\pi$ the space $H_N$ is smooth over $\PP^1$ of relative dimension $2N$, so $\nu=-1$ along $H_{N,t}$ and $\chi(H_{N,t},\nu)=-b_N$.

Let $t$ be a critical value, with node $n\in S_t$. Decompose a subscheme $Z\subset S_t$ by support as $Z_1\sqcup Z_2$, with $Z_1$ of length $k$ supported at $n$. Near $Z$ the relative Hilbert scheme is the fiber product over the base of the local factor $H^{\mathrm{loc}}_k$ at $n$ and of the relative Hilbert scheme of the smooth part, which is smooth over the base of relative dimension $2(N-k)$. By Lemma~\ref{lem:prod},
\[
 \nu_{H_N}(Z)=\nu_{H^{\mathrm{loc}}_k}(Z_1)=(-1)^{k-1}\nu_{\Hilb^k(\CC^3)}(Z_1).
\]
Torus localization on the punctual Hilbert scheme and multiplicativity of Euler characteristics give
\[
 \chi(H_{N,t},\nu)=-\Bigl[\prod_{m\ge1}(1-q^m)^{-22}D^{(2)}(q)\Bigr]_N,
\]
since $e(S_t\setminus\{n\})=22$. Summing over $\PP^1$ minus $108$ points, adding the $108$ nodal fibers and subtracting a general fiber gives $(106+1)b_N-108[\cdots]_N$.

Since $\sum_Nb_Nq^{N-1}=\Delta^{-1}$, substituting \eqref{eq:pencil-degrees} into Part~II, (7.10), gives
\[
 (K^{\mathrm{per}}-K^{\mathrm{raw}})_0=108\,q^{-1}\prod_{m\ge1}(1-q^m)^{-22}\Bigl(D^{(2)}(q)-\prod_{m\ge1}(1-q^m)^{-2}(1-\Theta_+)\Bigr).
\]
This vanishes by Theorem~\ref{conj:node}. The difference for $E^{(2)}$ is $108\cdot3\,p_2(\cdot-9)$ convolved with $\prod(1-q^m)^{-22}$, that is, $324\,b_{N-9}$.
\end{proof}

For $N\le3$ formula \eqref{eq:pencil-degrees} reproduces the values $84$, $2268$ and $31\,792$ that Part~II computes directly on the smooth spaces $H_1,H_2,H_3$.

\section{Square multiples, the root cycle and cosets of the vanishing class}\label{sec:squares}
Roughly speaking, the period side cannot distinguish a lattice vector from its multiples, and this is a strong constraint on the sheaf side. On smooth sections the constraint is visible and satisfied. At a node it says that all multiples of the vanishing class carry the same weight, which is Theorem~\ref{conj:node}. Simultaneous versality of the hyperplane family then gives the root contribution over the whole discriminant. The last subsections treat a whole coset of the vanishing class at a node. Its classes are governed by one critical manifold. This predicts the theta factors of the local series of Section~\ref{sec:node} in both sectors and gives the comparison at a node, which we make explicit for conics.

\subsection{Square multiples}
Let $\mathcal D$ be the period domain of the lattice $L$ of Section~\ref{sec:setting}, with Hodge bundle $F^2$ of rank $4$. For $0\ne v\in L^\vee$ put $m(v)=-\frac12v^2$ and let $\mu(v)$ be its residue. The Hodge cycle of $v$ is
\[
 \mathcal D_v=\{F\in\mathcal D:\ \langle v,F^2\rangle=0\}=Z(\sigma_v),\qquad \sigma_v=\langle v,-\rangle\in H^0(\mathcal D,F^{2\vee}).
\]
For $m(v)>0$ the section $\sigma_v$ is regular, and $\mathcal D_v$ is a submanifold of codimension $4$ with normal bundle $F^{2\vee}|_{\mathcal D_v}$.

On $\widetilde P$ the pullback $\bar\phi^*\sigma_v$ is defined locally after a choice of lift of the period map, and its localized top Chern class
\[
 c(v)=\frac1d\deg c_4\bigl(\bar\phi^*F^{2\vee},\bar\phi^*\sigma_v\bigr)
\]
depends only on the $\Gamma$-orbit of $v$. The coefficient of $q^me_\mu$ in $\NN_X$, $m>0$, is the refined intersection of the period cycle with the Hodge cycle of norm $2m$ in the coset $\mu$, that is, $\sum_{[v]}c(v)$ over the $\Gamma$-orbits of vectors with $m(v)=m$ and $\mu(v)=\mu$ (Part~II, Proposition~14.2).

\begin{theorem}[Square multiples]\label{thm:squares}
For every $v$ with $m(v)>0$ and every integer $l\ne0$, $\mathcal D_{lv}=\mathcal D_v$ as schemes and $c(lv)=c(v)$. Consequently
\[
 \NN_X=n_0+\sum_{[v]\ \mathrm{primitive}}c(v)\sum_{l\ge1}q^{l^2m(v)}e_{l\mu(v)},
\]
where $n_0$ is the constant term and the sum runs over the $\Gamma$-orbits of primitive vectors.
\end{theorem}
\begin{proof}
We have $\sigma_{lv}=l\sigma_v$. Multiplication by $l$ is an automorphism of the bundle $F^{2\vee}$, so the zero schemes, the normal cones and their embeddings into $F^{2\vee}$ agree up to this automorphism, and the localized top Chern classes agree. Every nonzero vector is uniquely $lv$ with $v$ primitive and $l\ge1$, and $\Gamma$-orbits correspond. Finally $m(lv)=l^2m(v)$ and $\mu(lv)=l\mu(v)$.
\end{proof}

On smooth sections the sheaf side has the same structure. If $C$ is a compact Hodge component for $v$, Theorem~\ref{thm:smooth-sections} applied to $lv$ gives the same scheme $C$, the same Behrend weight and the same point factor. The twisted-cubic sector of Part~II is an instance.

\subsection{The root cycle on the nodal stratum}\label{sec:rootcycle}
Let $\Delta^\circ\subset\Delta$ be the locus of sections with a single singular point, which is a node. Let $g:X\to P$ be the Gauss map, $x\mapsto T_xX\cap X$, so that $g$ maps $X^\circ=g^{-1}(\Delta^\circ)$ isomorphically onto $\Delta^\circ$. Let $\widetilde\Delta^\circ\subset\widetilde P$ be the preimage of $\Delta^\circ$. Near a point of $\widetilde\Delta^\circ$ the vanishing class $\delta$ of the node is a section of the local system, because the cover kills the local monodromy.

Evaluation of relative dualizing forms at the marked node gives a surjection $g^*\mathcal H\to\OO_X(5H)$ (Part~II, \S14.3), where $\mathcal H=\pi_*\omega_{\mathcal T/P}\cong T_P$ is the Hodge bundle. Put
\[
 E=g^*\mathcal H^\vee/\OO_X(-5H),\qquad c(E)=\frac{(1-4H)^5}{1-5H}.
\]

\begin{proposition}[The root cycle]\label{prop:rootcycle}
\begin{enumerate}
\item In a local coordinate $s$ on $\widetilde P$ with $\widetilde\Delta^\circ=\{s=0\}$,
\[
 \sigma_\delta=s\bigl(c\cdot\mathrm{ev}_x+O(s^2)\bigr),
\]
where $\mathrm{ev}_x$ is evaluation at the node $x$ and $c$ is a nowhere vanishing function.
\item Near $\widetilde\Delta^\circ$ the Hodge cycles of $\delta$ and of $-\delta$ are the reduced divisor $\widetilde\Delta^\circ$, and the localized top Chern class of $\bar\phi^*\sigma_{\pm\delta}$ there is $c_3(E)\cap[\widetilde\Delta^\circ]$, with $E$ pulled back from $X$.
\item $\int_Xc_3(E)=-1075=[q\,e_0](\eta^{55}h^{\mathrm{DT}}_1)$.
\end{enumerate}
\end{proposition}
\begin{proof}
(1) Near a section $T_0\in\Delta^\circ$ with node $x_0$ write the sections as $T_y=\{F_y=0\}$ for local functions $F_y$ on $X$ near $x_0$. The function $F_{y_0}$ has a nondegenerate critical point at $x_0$ with value $0$. By the holomorphic Morse lemma with parameters there are coordinates $w=w(y)$ near $x_0$ with $F_y=w_1^2+w_2^2+w_3^2-t(y)$, and $\Delta=\{t=0\}$ near $y_0$ with $dt\ne0$. On the cover $s^2=t$. The vanishing cycle is the sphere $\delta=\{su:\ u\in\mathbb R^3,\ u_1^2+u_2^2+u_3^2=1\}$. Write $\Omega=h\,dw_1dw_2dw_3$ with $h(x_0)\ne0$. A normal field $\xi$ with $\xi(F)=\varphi_\xi$ gives the form $\omega_\xi=\iota_\xi\Omega|_{T_y}=\varphi_\xi h\,dw_1dw_2/(2w_3)$. Substituting $w=su$,
\[
 \int_\delta\omega_\xi=s\int_{S^2}(\varphi_\xi h)(su)\,\frac{du_1\,du_2}{2u_3}=s\bigl(2\pi\,h(x_0)\varphi_\xi(x_0)+O(s^2)\bigr),
\]
because $du_1du_2/u_3$ restricts to the area form of $S^2$ and the odd part of the integrand integrates to zero. Here $\varphi_\xi(x_0)$ is the value at the node of the section of $N_{T/X}=\omega_T$ defined by $\xi$, that is, $\mathrm{ev}_x$ of the corresponding form. The error is uniform in the coordinates along $\Delta$.

(2) By (1), $\sigma_{\pm\delta}=\pm s\tau$ with $\tau$ nowhere zero near $\widetilde\Delta^\circ$, since some section of $\omega_T$ does not vanish at $x$. So the zero scheme is $\{s=0\}$, and $\tau$ embeds its normal bundle into $F^{2\vee}$ as the line spanned by $\mathrm{ev}_x$. The excess intersection formula \cite[\S6.3]{Fulton} gives the localized class $c_3(F^{2\vee}/\langle\mathrm{ev}_x\rangle)\cap[\widetilde\Delta^\circ]$, and $F^{2\vee}/\langle\mathrm{ev}_x\rangle$ is the pullback of $E$.

(3) From $c(\mathcal H^\vee)=(1-a)^5$ with $g^*a=4H$ we get $c(E)=(1-4H)^5/(1-5H)$, whose degree-three part is $-215H^3$. Finally $\int_XH^3=5$, and the second equality is Part~II, Proposition~14.4.
\end{proof}

Each sheet of $\widetilde\Delta^\circ\to\Delta^\circ$ carries both $\delta$ and $-\delta$, and $\widetilde\Delta^\circ\to\Delta^\circ$ has degree $d/2$. So if the closure of the root cycle has no further contributions over the strata of the discriminant with worse singularities, its normalized contribution to $[q\,e_0]\NN_X$ is $\frac1d\cdot2\cdot\frac d2\int_Xc_3(E)=-1075$. The higher strata are the loci of sections with two nodes, with a singular point of type $A_2,A_3,A_4,D_4$, or with a combination of these. We now prove the simultaneous versality needed to extend the root calculation over these strata.

\subsection{Simultaneous versality of the hyperplane family}

Let $\mathscr M_5$ be the open parameter space of smooth quintic
hypersurfaces in $\mathbb P^4$, and let $P=(\mathbb P^4)^\vee$.
For a section $T=X\cap H$ with isolated singularities $p_1,\ldots,p_r$,
write
\[
 A_i=\mathcal O_{H,p_i}/(f,\partial_1f,\partial_2f,\partial_3f),
 \qquad \tau_i=\dim_{\mathbb C}A_i.
\]
These are the local Tjurina algebras.  Their direct sum is the tangent
space to the product of the local semi-universal deformation bases.
The following argument treats the direct sum, rather than merely the
individual singularities.

\begin{lemma}[Interpolation for a finite scheme]
\label{lem:finite-interpolation}
If $Z\subset\mathbb P^n$ has length $\ell$, then
\[
 H^0(\mathbb P^n,\mathcal O(d))\longrightarrow
 H^0(Z,\mathcal O_Z(d))
\]
is onto for $d\ge\ell-1$.  More generally its rank is at least
$\min\{\ell,d+1\}$.
\end{lemma}
\begin{proof}
Choose a hyperplane missing the support of $Z$, and trivialize
$\mathcal O(1)$ on the resulting affine chart.  Let $A=H^0(Z,\mathcal O_Z)$
and let $W_d\subset A$ be the image of polynomials of degree at most $d$.
If $W_d=W_{d+1}$, then $W_d$ is stable under multiplication by every
affine coordinate.  Since it contains $1$ and the coordinates generate
$A$, it follows that $W_d=A$.  Until this happens the dimensions strictly
increase, starting with $\dim W_0=1$.  Thus
$\dim W_d\ge\min\{\ell,d+1\}$.
\end{proof}

\begin{lemma}[Universal coefficient directions]
\label{lem:universal-KS}
Let $b=(X,H)\in\mathscr M_5\times P$, and select finitely many isolated
singular points of $T=X\cap H$.  If their total Tjurina number is $\tau$,
the differential of a classifying map to the product of their
semi-universal bases has rank at least $\min\{\tau,6\}$ already on
the tangent directions which vary $X$ and keep $H$ fixed.  In particular
it is onto when $\tau\le6$.
\end{lemma}
\begin{proof}
Variation of the quintic equation restricts onto
$H^0(H,\mathcal O_H(5))$.  Its local Kodaira--Spencer classes are the
residues in the Tjurina algebras, with harmless choices of local
trivialization.  The disjoint union of the selected local Tjurina schemes
is a finite subscheme of $H\cong\mathbb P^3$ of length $\tau$.
Apply Lemma~\ref{lem:finite-interpolation}.  Passing from equations
to their projective parameter space causes no change: the equation
itself has zero class in every Tjurina algebra.
\end{proof}

We use the following standard description of the ADE strata explicitly.
For each of the finitely many types $A_1,A_2,A_3,A_4,D_4$, the locus of
that analytic type at a marked point is algebraically constructible
(indeed locally closed in the appropriate finite jet space).  One can
use contact-equivalence orbits of a sufficiently high finite jet; these
singularities are finitely determined.  The same applies to a finite
ordered list of distinct marked points.  In a sufficiently small
analytic neighborhood, preserving the selected types is the inverse
image of the origin under a classifying map to the product of the local
semi-universal bases.  This last assertion uses simplicity: the locus
of the original ADE type in its semi-universal base is the origin.
The marked singular point is then uniquely determined in each of the
chosen disjoint neighborhoods.  In particular, on the reduced
equisingular locus forgetting the marks is locally an analytic
isomorphism.  These observations allow the dimension calculation below
to be made in $\mathscr M_5\times P$, without adding the dimensions of
the marked points.

\begin{proposition}[Simultaneous versality]
\label{prop:simultaneous-versality}\label{hyp:V}
There is a nonempty Zariski-open subset
$\mathscr M_5^{\mathrm{sv}}\subset\mathscr M_5$ such that, for every
$X\in\mathscr M_5^{\mathrm{sv}}$ and every hyperplane $H$, the section
$T=X\cap H$ has only singularities of types $A_1,A_2,A_3,A_4,D_4$, and
\[
 T_HP\longrightarrow\bigoplus_{p\in\operatorname{Sing}T}T^1_{(T,p)}
\]
is surjective.  Consequently
$\sum_p\mu(T,p)=\sum_p\tau(T,p)\le4$, and the germ of the hyperplane
family maps submersively onto the product of the local semi-universal
deformation bases.
\end{proposition}
\begin{proof}
First restrict to the nonempty Zariski-open set on which every
hyperplane section has only the five displayed ADE types.  This follows
from the five-jet argument in Part~II, Proposition~14.2; see also
\cite[Theorem~8.1 and Corollary~8.10]{MSVGauss}.  No assertion about simultaneous versality is used at this
stage.  Denote this open parameter space by $\mathscr M^0$.

\emph{Exclusion of total Tjurina number at least five.}
If a section has total Tjurina number at least five, choose an
inclusion-minimal collection of its singular points with that property.
Since each local Tjurina number is between one and four, the chosen
collection has at most five points and total Tjurina number between
five and eight.  There are only finitely many possible ordered lists
of types for these collections.

Fix one such list and a point of its universal equisingular locus.
Let $\kappa$ be a local analytic classifying map to the product of
the semi-universal bases of the chosen germs.  By
Lemma~\ref{lem:universal-KS}, $d\kappa$ has rank at least five.
Select five component functions of $\kappa$ with independent
differentials.  Their common zero set is smooth of codimension five;
the equisingular locus is contained in this zero set.  It therefore
has local dimension at most
\[
 \dim(\mathscr M^0\times P)-5=\dim\mathscr M^0-1.
\]
The corresponding marked locus is algebraically constructible and
quasi-finite over its image after the marks are forgotten.  Hence its
image in $\mathscr M^0$ has closure of dimension at most
$\dim\mathscr M^0-1$.  Removing these finitely many closures leaves
a nonempty Zariski-open $\mathscr M^1$ on which every section has
total Tjurina number at most four.

\emph{Transversality for the remaining multitypes.}
There are now only finitely many full singularity multitypes, with
total Tjurina number $\tau\le4$.  Their reduced ordered universal
equisingular strata $\mathscr S$ over $\mathscr M^1$ are smooth:
Lemma~\ref{lem:universal-KS} makes their local classifying maps
submersions, and the equisingular stratum is their inverse image of
the origin.  Each such stratum has codimension $\tau$ in
$\mathscr M^1\times P$, with the marking locally redundant as above.

For each irreducible component of each $\mathscr S$, consider its
projection to $\mathscr M^1$.  If it is not dominant, remove the
closure of its image.  If it is dominant, shrink $\mathscr M^1$ so
that this projection is smooth at every point over the resulting
open subset.  Here is the target-open generic-smoothness argument,
to make clear that only a dense open in the source would not suffice.
The generic fiber is a localization of the regular scheme
$\mathscr S$, hence is regular.  Its ground field has characteristic
zero, so it is geometrically regular and smooth.  The nonsmooth locus
of the projection is closed; its constructible image misses the
generic point of $\mathscr M^1$, so that image has proper closure.
Remove that closure.  There are only finitely many strata and
irreducible components, so all these shrinkings leave a nonempty
open subset $\mathscr M_5^{\mathrm{sv}}$.

It remains to identify what smoothness of this projection means.
At $b=(X,H)$ let $Q=\bigoplus_pT^1_{(T,p)}$, and write the universal
Kodaira--Spencer map as
\[
 \kappa_X\oplus\kappa_H:
 T_X\mathscr M_5\oplus T_HP\longrightarrow Q.
\]
The map $\kappa_X$ is onto by Lemma~\ref{lem:universal-KS}, and
the tangent space to the equisingular stratum is
$\ker(\kappa_X\oplus\kappa_H)$.  Its projection onto
$T_X\mathscr M_5$ is onto if and only if $\kappa_H$ is onto:
for every $u$ one must solve
$\kappa_X(u)+\kappa_H(w)=0$ for $w$.
The projection is onto by the smoothness just established, proving
the asserted simultaneous Kodaira--Spencer surjectivity.

The product of the semi-universal bases is smooth of dimension
$\tau$, so surjectivity of this differential makes its classifying
map a submersion.  For ADE singularities $\tau=\mu$.
\end{proof}

\begin{remark}[The cover in the period construction]
The monodromy cover used in Part~II has ramification index exactly
two along the open nodal discriminant.  A meridian there acts by the
nontrivial order-two Picard--Lefschetz reflection.  A neat subgroup
meets this finite cyclic subgroup trivially.  Thus the local cover
is $s\mapsto t=s^2$, up to an etale factor.  Resolving away from the
open nodal stratum does not change that ramification index.
The simultaneous versality statement and this ramification calculation will be used in the root comparison below.
\end{remark}

By Proposition~\ref{hyp:V}, near $y_0$ the parameter space is $P\simeq\prod_i\mathfrak h_i/W_i\times\CC^{4-\mu}$ by the theorem of Brieskorn and Grothendieck \cite{Slodowy}, where $\mathfrak h_i$ and $W_i$ are the Cartan subalgebra and the Weyl group of the root system of $x_i$, and $\mu=\sum_i\mu(x_i)$. The local monodromy group is $\prod_iW_i$. The neat subgroup meets the finite local monodromy group trivially. Hence, up to an unramified factor, near every point $\tilde y_0$ over $y_0$ the normalization of $\widetilde P$ is the full Weyl cover $\prod_i\mathfrak h_i\times\CC^{4-\mu}$. It is smooth, the extended period map is defined on it \cite{Looijenga75}, and the integral defining $\NN_X$ does not change under blowing up, so we may compute on it. A root $\delta$ of $R_{T_{y_0}}$ lies in one summand $R_{x_i}$. Its mirror $H_\delta=\{\delta=0\}\subset\mathfrak h_i$ is the locus where $\delta$ is the vanishing cycle of a node.

\begin{proposition}[Roots over the higher strata]\label{prop:rootstrata}
For a general quintic, near every point over a singular section, every root $\delta$ satisfies $\sigma_\delta=\delta\cdot\tau_\delta$, where $\tau_\delta$ is nowhere zero and spans the line $\langle\mathrm{ev}_{x_\delta}\rangle$ of evaluation at the singular point $x_\delta$ at which $\delta$ vanishes. Consequently the Hodge cycle of $\delta$ near the discriminant is the closure $\bar H_\delta$ of its sheet of $\widetilde\Delta^\circ$ with its reduced structure, and its localized top Chern class is $c_3(x_\delta^*E)\cap[\bar H_\delta]$. The root classes contribute exactly $\int_Xc_3(E)=-1075=[q\,e_0](\eta^{55}h^{\mathrm{DT}}_1)$ to $[q\,e_0]\NN_X$.
\end{proposition}
\begin{proof}
Let $x_0=x_i$, let $f$ be a quasi-homogeneous normal form of $(T_{y_0},x_0)$ in coordinates $w$ with weights $r_1,r_2,r_3$, and let $F=f+\sum_j\lambda_jg_j$ be a semi-universal deformation by quasi-homogeneous monomials with $g_0=1$. For a simple singularity $r_1+r_2+r_3=1+1/h$, where $h$ is the Coxeter number, and if $F$ has weight one, then $\lambda_0$ has weight one and the linear coordinates $t$ on $\mathfrak h_i$ have weight $1/h$. By Proposition~\ref{hyp:V}, near $x_0$ we have $T_y=\{F(w,\lambda(y))=0\}$ in coordinates $w$ depending holomorphically on $y$, with $\lambda$ a submersion, and $\Omega=a_y(w)\,dw$ with $a$ a unit.

As in Theorem~\ref{thm:smooth-sections}, $\sigma_\delta=d\Pi_\delta$, where $\Pi_\delta(y)=\int_{\Gamma_\delta(y)}\Omega$ is the integral over a $3$-chain in a Milnor ball with boundary $\delta$, and $d$ is the differential along $P$ (the coefficients are functions on the cover). Expand $a_y(w)=a_y(0)+\sum_kb_k(y)m_k(w)$ in monomials of positive weight. For a monomial $m$ put
\[
 I_m(t)=\int_{\Gamma_\delta}m\,dw,\qquad I_m^j(t)=\frac{\partial I_m}{\partial\lambda_j}=\int_\delta\frac{m\,g_j\,dw}{dF}.
\]
They are holomorphic on the Weyl cover and quasi-homogeneous of degrees $h\,\mathrm{wt}(m)+h+1$ and $h(\mathrm{wt}(m)+\mathrm{wt}(g_j))+1$ in $t$. They vanish on $H_\delta$, where the cycle collapses, and near a general point of $H_\delta$ the chain integrals vanish to order three, as in the proof of Proposition~\ref{prop:rootcycle}. So $\delta^3$ divides $I_m$ and $\delta$ divides $I_m^j$. Now
\[
 d\Pi_\delta=a_y(0)\sum_jI_1^j\,d\lambda_j+I_1\,da_y(0)+\sum_k\Bigl(I_{m_k}\,db_k+b_k\sum_jI^j_{m_k}\,d\lambda_j\Bigr).
\]
Every term is divisible by $\delta$. After division, every term except $a_y(0)(I_1^0/\delta)\,d\lambda_0$ has positive degree in $t$ or a factor $\delta^2$, so it vanishes at $t=0$. The function $I_1^0$ is homogeneous of degree one and vanishes on $H_\delta$, so $I_1^0=\kappa\,\delta$. The constant $\kappa$ is nonzero by the computation of Proposition~\ref{prop:rootcycle}(1) at a general point of $H_\delta$, applied to the semi-universal family. Hence $\tau_\delta=d\Pi_\delta/\delta$ is holomorphic, and at $t=0$ it equals $\kappa\,a_{y_0}(0)\,d\lambda_0\ne0$. Up to a unit, $d\lambda_0$ is the value at $x_0$ of the normal derivative of the equation, that is, $\mathrm{ev}_{x_0}$. At the other points of $H_\delta$ the section has again ADE singularities, versal by Proposition~\ref{hyp:V}, and the same argument applies there. So $\tau_\delta$ is nowhere zero near $H_\delta$ and spans $\langle\mathrm{ev}_{x_\delta}\rangle$, and $Z(\sigma_\delta)=H_\delta$ with its reduced structure near the discriminant.

The excess intersection formula \cite[\S6.3]{Fulton} gives the localized class $c_3(\bar\phi^*F^{2\vee}/\langle\tau_\delta\rangle)\cap[\bar H_\delta]$. The map $x_\delta:\bar H_\delta\to X$ is the factorization through the normalization $g:X\to\Delta$, and $\bar\phi^*F^{2\vee}/\langle\tau_\delta\rangle=x_\delta^*E$, since both lines agree over $\widetilde\Delta^\circ$. Summing over the sheets and both signs as before gives $\frac1d\cdot d\int_Xc_3(E)=-1075$.
\end{proof}

\begin{corollary}[The first neutral period coefficient]\label{cor:neutral-root-coefficient}
For a general quintic,
\[
 [q\,e_0]\NN_X=-1075=[q\,e_0](\eta^{55}h^{\mathrm{DT}}_1).
\]
\end{corollary}
\begin{proof}
It remains to show that the roots account for every class in this coefficient. A vector in the zero coset of norm two corresponds to an integral class $\xi$ on the crepant resolution $\widehat T$ of an ADE section, with $h\xi=0$ and $\xi^2=-2$. Here $K_{\widehat T}=h$ and $\chi(\OO_{\widehat T})=5$. If neither $\xi$ nor $-\xi$ is effective, Riemann--Roch and duality give $h^0(h+\xi)\ge4$. A general $C\in|h|$ is a smooth plane quintic, avoids the exceptional curves, and restriction injects this space into $H^0(C,(h+\xi)|_C)$. The restricted line bundle has degree five on a genus-six curve, so Clifford's theorem gives at most three sections, a contradiction. Thus one of $\pm\xi$ is effective. Since $h$ is the pullback of an ample class and has degree zero on this effective divisor, the divisor is exceptional. Every norm-two vector of an ADE root lattice is a root. Proposition~\ref{prop:rootstrata} therefore computes the whole coefficient. This is also the norm-two exclusion already obtained in Part~II, Section~14.3.
\end{proof}

At $q^2e_0$ the vanishing lattices contribute through sums $\delta_1+\delta_2$ of orthogonal roots. At a section with two nodes, $\sigma_{\delta_1+\delta_2}=s_1\tau_1+s_2\tau_2$ with $\tau_1,\tau_2$ independent, because $\omega_T$ separates the two nodes. At $A_3$, $A_4$ and $D_4$ points the lines $\tau_{\delta_1}$, $\tau_{\delta_2}$ coincide at the singular point. Section~\ref{sec:q2} shows that the Hodge loci are nevertheless reduced local complete intersections, whose excess bundle is the Nash cotangent bundle of the two-node surface. The result is $[q^2e_0]\NN_X=109\,650=[q^2e_0](\eta^{55}h^{\mathrm{DT}}_1)$ (Theorem~\ref{thm:q2e0}).

Proposition~\ref{prop:rootcycle}(1) also shows that $\sigma_{l\delta}=ls(c\cdot\mathrm{ev}_x+O(s^2))$ has the same zero scheme and excess bundle for every $l\ne0$, as Theorem~\ref{thm:squares} requires. So the period side gives the classes $\pm l\delta$ at a node the same weight for all $l$. On the sheaf side this is Theorem~\ref{conj:node}: the topological count would give the weight $2$ to $\pm l\delta$ when $3\mid l$, while the Behrend-weighted theta factor gives $-1$ for all $l$.

\subsection{Cosets of the vanishing class}\label{sec:cosets}
Let $\tilde y_0\in\widetilde\Delta^\circ$ lie over $y_0\in\Delta^\circ$, let $x$ be the node of $T_0=T_{y_0}$ and $\delta$ its vanishing class. As in Proposition~\ref{prop:rootcycle}, choose a local coordinate $s$ on $\widetilde P$ with $\widetilde\Delta^\circ=\{s=0\}$ and $s^2=t$, where $t$ is a local equation of $\Delta$, and let $\iota$ be the local deck involution $s\mapsto-s$. Write $\pi:\widetilde P\to P$ for the cover. The isomorphism \eqref{eq:H20} holds for every $T\in P$, since $\omega_T=\OO_T(1)$ and the singularities are rational. So near $\tilde y_0$ we have $\bar\phi^*F^{2\vee}=\pi^*\Omega_P$, and for a local section $w$ of the local system, $\sigma_w$ is a section of $\pi^*\Omega_P$, equal to $d\Phi_w$ off $\widetilde\Delta$ (Lemma~\ref{lem:dPhi}). A path from a point $p'$ to $\iota(p')$ off $\widetilde\Delta$ maps to a loop around $\Delta$, whose monodromy is the reflection $s_\delta$. Hence
\begin{equation}\label{eq:deck}
 \iota^*\sigma_w=\sigma_{s_\delta w}.
\end{equation}
By Proposition~\ref{prop:rootcycle}, $\sigma_\delta=s\tau$, where $\tau$ is $\iota$-invariant and $\tau|_{\widetilde\Delta}$ spans $\langle\ev_x\rangle$. This line is the conormal line $N^\vee_\Delta$ of $\Delta$ at $y_0$, since the tangent hyperplane of $\Delta$ at $T_xX\cap X$ consists of the hyperplanes through $x$.

Let $v$ be a class with $v\cdot\delta=1$; in an odd coset this can be achieved by adding a multiple of $\delta$. Put
\[
 v_m=v+\bigl(m+\tfrac12\bigr)\delta,\qquad m\in\tfrac12+\ZZ .
\]
Then $s_\delta(v_m)=v_{-m}$, $m(v_m)=m(v)-\frac14+m^2$ and $\mu(v_m)=\mu(v)$. So the coset contributes at the exponents $m(v)+n(n+1)$, $n=|m|-\frac12$, with one pair $\{v_m,v_{-m}\}$ for each $n$. The pair $n=0$ is $\{v,v+\delta\}$.

\begin{lemma}\label{lem:coset}
The section $A=\sigma_v+\frac12\sigma_\delta$ is $\iota$-invariant. It descends to a closed holomorphic one-form on a ball around $y_0$ in $P$, which equals $d\Phi_{v+\delta/2}$ off $\Delta$; we write $A=d\Phi$ there. Moreover $\sigma_{v_m}=\pi^*A+m\,s\tau$.
\end{lemma}
\begin{proof}
By \eqref{eq:deck}, $\iota^*\sigma_v=\sigma_{v+\delta}=\sigma_v+\sigma_\delta$ and $\iota^*\sigma_\delta=-\sigma_\delta$, so $A$ is $\iota$-invariant and descends. The class $v+\delta/2$ is invariant under $s_\delta$. So $\Phi_{v+\delta/2}=\Phi_v+\frac12\Phi_\delta$ is single-valued near $y_0$ off $\Delta$, with differential $A$, and $A$ is closed. Finally $\sigma_{v_m}=\sigma_v+(m+\frac12)\sigma_\delta=A+m\sigma_\delta$.
\end{proof}

\begin{hypothesis}[S]\label{hyp:S}
The class $v$, with $v\cdot\delta=1$, is Hodge at $\tilde y_0$. The component $S_0$ of $Z(\sigma_v)$ through $\tilde y_0$ is a submanifold of dimension $r\ge1$, transverse to $\widetilde\Delta$, and $d\sigma_v$ has rank $4-r$ along $S_0$ near $\tilde y_0$.
\end{hypothesis}

\begin{hypothesis}[S$'$]\label{hyp:Sprime}
The class $v$, with $v\cdot\delta=0$, is Hodge at $\tilde y_0$, so that $\sigma_v$ descends to $A'=d\Phi_v$ near $y_0$. Near $y_0$, $Z(A')$ is a submanifold $P_v$ of dimension $r\ge1$, transverse to $\Delta$, and $dA'$ has rank $4-r$ along $P_v$.
\end{hypothesis}

\begin{theorem}\label{thm:cosets}
\begin{enumerate}
\item Assume Hypothesis~\ref{hyp:S}. Then $P_v=\pi(S_0)$ is a submanifold of dimension $r$, tangent to $\Delta$ along $\Delta_v=\pi(S_0\cap\widetilde\Delta)$. Moreover $\Delta_v$ is a nondegenerate critical manifold of $\Phi$: $Z(A)=\Delta_v$ with its reduced structure, and $\operatorname{Hess}\Phi$ identifies $N_{\Delta_v/P}$ with $N^\vee_{\Delta_v/P}$.
\item Under Hypothesis~\ref{hyp:S}, let $m\in\frac12+\ZZ$ with $|m|\ge\frac32$. Near $\tilde y_0$ the zero scheme of $\sigma_{v_m}$ is a local complete intersection of codimension $5-r$, with reduced scheme $\widetilde\Delta_v=\pi^{-1}(\Delta_v)$ and multiplicity two. Its excess bundle is $\pi^*\Omega_{\Delta_v}$, and its localized top Chern class is $2\,c_{r-1}(\pi^*\Omega_{\Delta_v})\cap[\widetilde\Delta_v]$.
\item Under Hypothesis~\ref{hyp:Sprime}, put $\Delta_v=P_v\cap\Delta$. For $j\ne0$ the zero scheme of $\sigma_{v+j\delta}$ near $\tilde y_0$ is $\widetilde\Delta_v$ with its reduced structure, and its excess bundle is $\pi^*\Omega_{\Delta_v}$.
\end{enumerate}
If $\Delta_v$ is compact, then in the normalization of $\NN_X$ the pair $\{v_m,v_{-m}\}$ contributes $2(-1)^{r-1}e(\Delta_v)$ in case~(2), and the pair $\{v\pm j\delta\}$ contributes $(-1)^{r-1}e(\Delta_v)$ in case~(3).
\end{theorem}
\begin{proof}
\emph{Step 1.} On $\widetilde\Delta$ we have $d(s\tau)=ds\cdot\tau$, so $dA|_{T\Delta}=d\sigma_v|_{T\widetilde\Delta}$, while $d\sigma_v(\partial_s)=-\frac12\tau_0$ with $\tau_0=\tau(\tilde y_0)\ne0$. By Hypothesis~\ref{hyp:S}, $\ker d\sigma_v=T_{\tilde y_0}S_0$. By transversality $T_{\tilde y_0}S_0=T\widetilde\Delta_v\oplus\langle\partial_s+\xi\rangle$ with $\xi\in T\widetilde\Delta$. Here $\xi\notin T\widetilde\Delta_v$, since otherwise $\partial_s\in\ker d\sigma_v$. Hence $\pi|_{S_0}$ is an immersion, $P_v=\pi(S_0)$ is tangent to $\Delta$ along $\Delta_v$, and $T_{y_0}P_v=T\Delta_v\oplus\langle\xi\rangle$. The restriction $dA|_{T\Delta}$ has kernel $T\Delta_v$ and image $\mathsf V=\operatorname{im}d\sigma_v$, of dimension $4-r$. At the points of $S_0$ off $\widetilde\Delta$ we have $\sigma_v=d\Phi_v$ locally on $P$. There the Hessian of $\Phi_v$ has kernel $TP_v$, hence image $\operatorname{ann}(TP_v)$ by symmetry. By continuity $\mathsf V=\operatorname{ann}(T_{y_0}P_v)$.

\emph{Step 2.} Let $h=\operatorname{Hess}_{y_0}\Phi$, so that $h(w,\cdot)=dA(w)$. By Step~1, $h(T\Delta,T_{y_0}P_v)=0$. Choose $\partial_t\notin T\Delta$. If $h(\partial_t,\xi)=0$, then $\xi\in\ker h$, because $\xi\in T_{y_0}P_v\subset T\Delta$. So $dA(\xi)=0$ and $\xi\in T\Delta_v$, a contradiction. Now suppose $h(\alpha\partial_t+w,\cdot)=0$ with $w\in T\Delta$. Pairing with $\xi$ gives $\alpha=0$, and then $w\in\ker dA|_{T\Delta}=T\Delta_v$. So $\ker h=T\Delta_v$ and $\operatorname{im}h=\operatorname{ann}(T\Delta_v)$. Also $dA(\partial_t)\notin\mathsf V$, since $dA(\partial_t)(\xi)\ne0$ while $\mathsf V$ annihilates $\xi$. As $A$ vanishes on $\Delta_v$, this proves~(1). The same holds at the points of $\Delta_v$ near $y_0$.

\emph{Step 3.} Choose coordinates $(t,u,b)\in\CC\times\CC^{4-r}\times\CC^{r-1}$ on $P$ with $\Delta=\{t=0\}$ and $\Delta_v=\{t=0,\ u=0\}$, and use $(s,u,b)$ on $\widetilde P$. Along $\Delta_v$ split $\Omega_P=\mathsf V\oplus\mathsf R$ with $\mathsf V=dA(\partial_u)$ and $\mathsf R$ of rank $r$. Put
\[
 \Psi(z,t,u,b)=A(t,u,b)+z\,\tau(t,u,b),\qquad\text{so that}\qquad\sigma_{v_m}=\Psi(ms,s^2,u,b).
\]
The $\mathsf V$-component of $\Psi$ has invertible $u$-derivative, so $\Psi_{\mathsf V}=0$ amounts to $u=U(z,t,b)$ with $U(0,0,b)=0$. Put $G(z,t,b)=\Psi_{\mathsf R}(z,t,U,b)$. Then the zero scheme of $\sigma_{v_m}$ is $\{u=U(ms,s^2,b),\ G(ms,s^2,b)=0\}$. For $m=-\frac12$ it contains $S_0$, which is a graph over $(s,b)$ by Step~1. For $m=\frac12$ it contains $\iota(S_0)$. So $G$ vanishes on $\{t=4z^2\}$, and $G=(t-4z^2)\,G_1$. Moreover $G(0,t,b)=t\,\mathsf R(\partial_tA)+O(t^2)$, because $\partial_uA$ has no $\mathsf R$-component along $\Delta_v$ and $U(0,t,b)=O(t)$. Hence $G_1(0,0,b)=\mathsf R(\partial_tA(0,0,b))\ne0$ by Step~2.

\emph{Step 4.} For $4m^2\ne1$ we get $G(ms,s^2,b)=(1-4m^2)\,s^2\,G_1(ms,s^2,b)$, and one component of $G_1$ is a unit. So the zero scheme is $\{u=U(ms,s^2,b),\ s^2=0\}$. It has codimension $5-r$, reduced scheme $\widetilde\Delta_v$ and multiplicity two. Its conormal generators $u_i-U_i$ and $s^2$ map to $dA(\partial_{u_i})$ and to $(1-4m^2)\,\mathsf R(\partial_tA)$. These span $\mathsf V+\langle dA(\partial_t)\rangle=\operatorname{im}h=N^\vee_{\Delta_v/P}$. So the excess bundle is $\pi^*(\Omega_P|_{\Delta_v}/N^\vee_{\Delta_v/P})=\pi^*\Omega_{\Delta_v}$, and the excess intersection formula \cite[\S6.3]{Fulton} gives~(2).

\emph{Step 5.} In case~(3) choose coordinates with $P_v=\{u=0\}$ and $\Delta_v=P_v\cap\{t=0\}$. Then $\sigma_{v+j\delta}=\Psi'(js,s^2,u,b)$ with $\Psi'=A'+z\tau$, and $dA'(\partial_u)=\operatorname{ann}(TP_v)$. The vector $\tau_0$ spans $N^\vee_\Delta$, and $N^\vee_\Delta\cap\operatorname{ann}(TP_v)=\operatorname{ann}(T\Delta+TP_v)=0$. Eliminating $u$ as in Step~3 gives $G'$ with $G'(0,t,b)=0$, because $A'$ vanishes on $P_v$. So $G'=z\,G'_1$, where $G'_1(0,0,b)$ is the nonzero image of $\tau$ in a complement of $\operatorname{ann}(TP_v)$. For $j\ne0$ the zero scheme is therefore $\{u=0,\ s=0\}$, reduced. Its conormal generators map onto $\operatorname{ann}(TP_v)\oplus N^\vee_\Delta=\operatorname{ann}(TP_v\cap T\Delta)=N^\vee_{\Delta_v/P}$.

Finally, each point of $\Delta^\circ$ has $d/2$ preimages in $\widetilde P$, and each carries both members of the pair. As in Proposition~\ref{prop:rootcycle}, the normalized contribution of the pair is $\frac1d\cdot\frac d2\cdot2$ times the localized class. This is $2\int_{\Delta_v}c_{r-1}(\Omega_{\Delta_v})=2(-1)^{r-1}e(\Delta_v)$ in case~(2), and $(-1)^{r-1}e(\Delta_v)$ in case~(3).
\end{proof}

\begin{remark}[The root cycle and the Nash cotangent bundle]\label{rem:nash}
For $v=0$, Hypothesis~\ref{hyp:Sprime} holds with $P_v=P$ and $r=4$. Theorem~\ref{thm:cosets}(3) then says that for every $j\ne0$ the Hodge locus of $j\delta$ is $\widetilde\Delta^\circ$, with excess bundle $\Omega_P/N^\vee_\Delta=\Omega_{\Delta^\circ}$, as in Proposition~\ref{prop:rootcycle} and Theorem~\ref{thm:squares}. Since $\langle\ev_x\rangle$ is the conormal line of $\Delta$ at $T_xX\cap X$, the bundle $E=g^*\mathcal H^\vee/\OO_X(-5H)$ restricts on $X^\circ$ to $g^*\Omega_{\Delta^\circ}$. So $E$ is the Nash cotangent bundle of $\Delta$, which lives on the Nash blowup $g:X\to\Delta$. The identity $\int_Xc_3(E)=-1075=-\int_PM(T)\,de$ can then be read as a Gauss--Bonnet formula for the discriminant, with the Milnor number as local weight.
\end{remark}

\begin{remark}[The factor two]\label{rem:two}
The section $\pi^*A$ is the member $m=0$ of the family $\pi^*A+ms\tau$. Its zero scheme is $\pi^{-1}(\Delta_v)$, which has multiplicity two because $\widetilde P\to P$ is branched along $\Delta$. The proof shows that for $4m^2\ne1$ the zero scheme keeps its support and its multiplicity; only the direction of the double structure moves with $m$. So the classes $v_m$, $|m|\ge\frac32$, all count the critical manifold of the invariant class $v+\delta/2$, pulled back to the cover. At $m=\pm\frac12$ the double structure opens up into the two branches $S_0$ and $\iota(S_0)$. In the even sector the term $js\tau$ cuts $\pi^{-1}(P_v)$ down to $\widetilde\Delta_v$ with multiplicity one.
\end{remark}

\subsection{The comparison at a node}\label{sec:nodecomparison}
On the sheaf side we need a local model of the kind of Theorem~\ref{thm:trivialhull}.

\begin{hypothesis}[I$'$]\label{hyp:Iprime}
Let the hulls of class $v$ near $T_0\in\Delta_v$ be parametrized by the smooth $r$-dimensional family $P_v$. Let $F=i_*G$, where the hull $R$ of $G$ has class $v$ and $R/G$ has length $k$ at the node $x$. Near $x$ identify $G\subset R$ with $I_{W/S_0}\subset I_{\ell/S_0}$ if $v\cdot\delta$ is odd, and with $I_{W/S_0}\subset R_0$ if it is even. Then
\begin{gather*}
 \nu_M(F)=(-1)^{r-k}\,\nu_{\operatorname{Quot}^k(I_\ell)}(W)\qquad\text{if $v\cdot\delta$ is odd},\\
 \nu_M(F)=(-1)^{r-k}\,\nu_{\Hilb^k(\CC^3)}(W)\qquad\text{if $v\cdot\delta$ is even},
\end{gather*}
times the factors of the modifications away from $x$, which are as on smooth sections. The Behrend-weighted count of the sheaves on the sections of $\Delta_v$ is the integral over $\Delta_v$ of the product of these local factors.
\end{hypothesis}

For $r=4$ and a trivial hull the second formula holds in every length, by Corollary~\ref{cor:incidence-iso}, and so does its analogue on the K3 pencil, Hypothesis~\ref{hyp:I} (Corollary~\ref{cor:hypI}). More generally, the second formula holds for every class $v$ with $v\cdot\delta$ even for which Hypothesis~\ref{hyp:Sprime} holds (Corollary~\ref{cor:Iprime-even}). In the odd sector the first formula holds under Hypothesis~\ref{hyp:S} in every length and in all Artinian orders, by Theorem~\ref{oddtrace:comparison}.

\begin{theorem}\label{thm:nodecomparison}
Let $\Delta_v\subset\Delta^\circ$ be compact. Suppose that Hypothesis~\ref{hyp:S} (if $v\cdot\delta$ is odd) or Hypothesis~\ref{hyp:Sprime} (if $v\cdot\delta$ is even) holds at every point over $\Delta_v$. Hypothesis~\ref{hyp:Iprime} then follows in the even case from Corollary~\ref{cor:Iprime-even} and in the odd case from Theorem~\ref{oddtrace:comparison}. Consider the charges $q^{m(v)+k}e_{\mu(v)}$ with $k\ge1$, the classes of the coset $v+\ZZ\delta$ near $\Delta_v$, and the sheaves with hull of class $v$ on the sections of $\Delta_v$.
\begin{enumerate}
\item If $v\cdot\delta$ is odd, the classes contribute $2(-1)^{r-1}e(\Delta_v)$ to $\NN_X$ if $k=n(n+1)$ with $n\ge1$, and $0$ otherwise. The sheaves contribute $(-1)^re(\Delta_v)\,[q^k]\theta^{\mathrm{odd}}$ to $\eta^{55}h^{\mathrm{DT}}_1$.
\item If $v\cdot\delta$ is even, the classes contribute $(-1)^{r-1}e(\Delta_v)$ if $k=j^2$ with $j\ge1$, and $0$ otherwise. The sheaves contribute $(-1)^re(\Delta_v)\,[q^k]\theta^{\mathrm{even}}$.
\end{enumerate}
By Theorems~\ref{conj:oddnode} and~\ref{conj:node} the two sides agree in all these charges. With the topological weights they would disagree at $k=6$, respectively $k=9$.
\end{theorem}
\begin{proof}
On the period side, by Theorem~\ref{thm:cosets} the pair $\{v_m,v_{-m}\}$ with $n=|m|-\frac12\ge1$ contributes $2(-1)^{r-1}e(\Delta_v)$ at the exponent $m(v)+n(n+1)$. The pair $n=0$ contributes only at $k=0$, through $S_0$ and $\iota(S_0)$. In the even sector the pairs $\{v\pm j\delta\}$, $j\ge1$, contribute $(-1)^{r-1}e(\Delta_v)$ at $m(v)+j^2$. On the sheaf side, by Hypothesis~\ref{hyp:Iprime} a section of $\Delta_v$ contributes
\[
 (-1)^r\prod_{m\ge1}(1-q^m)^{-53}\sum_kD^{\mathrm{odd}}_kq^k=(-1)^r\prod_{m\ge1}(1-q^m)^{-55}\,\theta^{\mathrm{odd}}(q),
\]
since $e(T_0\setminus x)=53$, while a smooth section contributes $(-1)^r\prod(1-q^m)^{-55}$. After multiplication by $\eta^{55}$, the sections of $\Delta_v$ therefore add $(-1)^re(\Delta_v)(\theta^{\mathrm{odd}}-1)$, and similarly in the even sector. Comparing coefficients proves the claims. The values of the topological weights are read off from \eqref{eq:Eodd} and \eqref{eq:GNS}.
\end{proof}

\begin{remark}
On the K3 pencil of Part~II the base has dimension one and $h^{2,0}=1$. The argument of Step~5 then shows that each pair $\pm je$ of exceptional classes contributes $1$ at each of the $108$ nodal fibers. This is the term $108\,\Theta_+(q)$ of \eqref{eq:pencilreduction} (Part~II, proof of Corollary~7.6), and Theorem~\ref{thm:pencil} is the analogue there of the even case of Theorem~\ref{thm:nodecomparison}.
\end{remark}

\subsection{Conics and lines}\label{sec:conics}
\begin{proposition}\label{prop:conics}
Let $D\subset X$ be a smooth conic with plane $\Lambda$, let $B\cong\PP^1$ be the pencil of sections containing $\Lambda$, and write $\Lambda\cap X=D\cup C_3$ with $C_3$ a plane cubic. Suppose that $C_3$ is smooth and meets $D$ in six points, and that every singular member of $B$ has a single singular point, a node. Then $B$ has $314$ singular members:
\begin{enumerate}
\item the six sections $T_xX\cap X$, $x\in D\cap C_3$, at which $B$ is tangent to $\Delta$ with contact order two and $I_{D/T}$ is not locally free at the node;
\item $308$ sections with a node off $\Lambda$, at which $B$ is transverse to $\Delta$ and $I_{D/T}$ is locally free at the node.
\end{enumerate}
\end{proposition}
\begin{proof}
A section $T_xX\cap X$ belongs to $B$ if and only if $\Lambda\subset T_xX$. If $x\notin\Lambda$, then $B\not\subset T_y\Delta=\{H\ni x\}$, so $B$ is transverse to $\Delta$, and $I_{D/T}$ is locally free at $x$ because $x\notin D$. If $x\in\Lambda\cap X$, then $T_x(\Lambda\cap X)=\Lambda\cap T_xX$. So $\Lambda\subset T_xX$ if and only if the plane quintic $D\cup C_3$ is singular at $x$, that is, $x\in D\cap C_3$. At such $x$ the whole pencil lies in $T_y\Delta$, so $B$ is tangent to $\Delta$, and the smooth curve $D$ passes through the node.

The base locus of $B$ is the complete intersection $D\cup C_3$. So $\operatorname{Bl}_{D\cup C_3}X\to B$ has the members of $B$ as fibers, and
\[
 e(\operatorname{Bl}_{D\cup C_3}X)=e(X)+e(D\cup C_3)=-200+(2+0-6)=-204 .
\]
Smooth members have $e=55$ and nodal ones $e=54$, so there are $2\cdot55+204=314$ singular members. The dual variety $\Delta$ has degree $5\cdot4^3=320$. If $c_1,\dots,c_6\ge2$ are the contact orders at the six tangent members, then $308+\sum_ic_i=320$, so every $c_i=2$.
\end{proof}

\subsubsection*{The conic Hodge loci at the discriminant}
\begin{lemma}[A nodal pencil containing a smooth curve]
\label{lem:pair-normal-form}
Let $f(x,y,z,u)$ be a one-parameter family of functions on a smooth
threefold germ, with $f(\cdot,0)$ having a nondegenerate critical point
of value zero.  Suppose a fixed smooth curve germ $D$ is contained in
every zero fiber, passes through that critical point, and the critical
value of $f(\cdot,u)$ vanishes to order exactly two at $u=0$.
After holomorphic changes of the threefold coordinates depending on $u$
and a change of the parameter, the family and contained curve are
\[
 xy-z^2+u^2=0,\qquad D_u=\{x=0,\ z=u\}.
\]
\end{lemma}
\begin{proof}
The holomorphic Morse lemma with parameters puts the equation in the
form $xy-z^2+a(u)=0$, with $a(0)=0$.  The tangent line of $D_0$ is
isotropic for this quadratic form; choose the linear coordinates so
that it is the $y$-axis.  On the image of $D$ in these moving
coordinates, $y$ is a relative local coordinate.  Write that curve as
$x=\alpha(y,u)$, $z=\beta(y,u)$ and put
\[
 b(u)=\beta(0,u),\qquad \beta(y,u)=b(u)+y r(y,u).
\]
The equation restricted to the curve gives
$a(u)=b(u)^2$ and
$\alpha(y,u)=2b(u)r(y,u)+y r(y,u)^2$.
The holomorphic shear
\[
 z'=z-y r(y,u),\qquad
 x'=x-2r(y,u)z+y r(y,u)^2,
\]
with $y$ unchanged, preserves $xy-z^2$ and sends the curve to
$x'=0$, $z'=b(u)$.  Since $a=b^2$ has a zero of order two,
$b'(0)\ne0$; replace the parameter by $b(u)$.
\end{proof}

\begin{lemma}[One branch, including Artinian directions]
\label{lem:conic-branch}
Pull the family in Lemma~\ref{lem:pair-normal-form} back to the
double cover of the smoothing parameter, so its base on the pencil is
\[
 \operatorname{Spec}\mathbb C[[s,u]]/(s^2-u^2),
 \qquad xy=(z-s)(z+s).
\]
Choose the simultaneous resolution whose central fiber contains the
strict transform $C$ of $D_0$.  Near $C$ and the exceptional curve it
has a chart
\[
 x=r(yr-2s),\qquad z=yr-s.
\]
The functor of lifts of the fixed embedded curve $D_u$ which deform
$C$ is the single reduced branch $s+u=0$.
\end{lemma}
\begin{proof}
Let $A$ be any Artinian local $\mathbb C$-algebra and let
$s,u\in\mathfrak m_A$ satisfy $s^2=u^2$.  A lift near the point
$C\cap E$ is a holomorphic or formal function $r=r(y)\in A[[y]]$.
The condition that its image be $D_u$, namely $x=0$, $z=u$, gives
\[
 yr=s+u,\qquad r(yr-2s)=0.
\]
Evaluation at $y=0$ forces $s+u=0$.  Multiplication by $y$ is
injective on $A[[y]]$, so the first equation then forces $r=0$;
the second equation is automatic.  Conversely $s+u=0$, $r=0$
gives the required lift.  Away from the exceptional curve the
resolution is an isomorphism, so this lift is unique there and the
local and global lifts glue.  The calculation works over every
Artinian base, and therefore rules out a hidden infinitesimal
thickening of the chosen branch.
\end{proof}

\begin{proposition}[The Hodge locus of a rigid conic at a node]
\label{prop:conic-Hodge}
Let $X$ be a smooth quintic threefold and let $D\subset X$ be a smooth
conic with $H^0(D,N_{D/X})=0$.  Let $B\cong\mathbb P^1$ be its pencil
of containing hyperplanes, and let $T_0\in B$ have a node as its only singularity.
Use a local simultaneous-resolution cover of the hyperplane family
and let $C$ be the strict transform of $D$ on the resolved central
surface.
\begin{enumerate}
\item If the node lies on $D$ and $B$ has contact order exactly two
with the discriminant at $T_0$, then the Hodge locus of $[C]$ is a
single smooth branch of the inverse image of $B$.  It is transverse
to the ramification divisor, and its Hodge section has differential
of rank three.  Thus Hypothesis~\ref{hyp:S} holds with $r=1$ for the
primitive projection of $[C]$.  The reflected class gives the other
branch.
\item If the node is disjoint from $D$ and $B$ is transverse to the
discriminant, then the descended Hodge locus is $B$ with its reduced
scheme structure, and its Hodge section has differential of rank
three.  Thus Hypothesis~\ref{hyp:Sprime} holds with $r=1$.
\end{enumerate}
\end{proposition}
\begin{proof}
Write $S$ for the minimal resolution of $T_0$ and $h$ for the pullback
of its hyperplane class.  The singularity is rational and crepant,
so $K_S=h$, $h^1(\mathcal O_S)=0$, $\chi(\mathcal O_S)=5$.
The curve $C$ is a smooth rational curve mapping isomorphically to
the embedded conic $D$, and
\[
 hC=2,\qquad C^2=-4,
 \qquad \chi(\mathcal O_S(C))=2.
\]
The exact sequence of $C$ shows $h^0(\mathcal O_S(C))=1$, since
$\mathcal O_C(C)=\mathcal O_{\mathbb P^1}(-4)$.
Restriction of hyperplanes gives a surjection
\[
 H^0(S,h)\longrightarrow H^0(C,\mathcal O_{\mathbb P^1}(2))
\]
with one-dimensional kernel.  Thus
$h^2(\mathcal O_S(C))=h^0(h-C)=1$, and Riemann--Roch gives
$h^1(\mathcal O_S(C))=0$.

In the smooth proper simultaneously resolved family, the formal
Hodge locus of $[C]$ is the deformation locus of the line bundle
$L=\mathcal O_S(C)$.  This is the usual scheme-theoretic
line-bundle/Hodge-locus correspondence, and uses no assertion about
the Fitting support of an ambient threefold sheaf.  The vanishings
just proved imply that every Artinian deformation of $L$ has a
unique lifted effective divisor, up to multiplying its defining
section by a unit.  This divisor is flat and deforms the smooth
curve $C$.

Its image in the fixed threefold is an embedded flat deformation
of $D$.  To see the embedding assertion over an arbitrary Artinian
base, the map is proper and its only geometric fiber is a closed
immersion, hence it is quasi-finite and therefore finite.  The map
of structure sheaves is surjective modulo the maximal ideal of the
base, and Nakayama's lemma makes it surjective.  Flatness follows
from flatness of the divisor.  Since $H^0(N_{D/X})=0$, the Hilbert
scheme of $X$ at $D$ has trivial formal deformation functor, so this
image is exactly the fixed conic $D$ over the Artinian base.

Consequently the formal Hodge functor is precisely the functor of
lifts of the fixed conic to the simultaneous resolution.  Its
supporting hyperplanes lie in $B$ scheme-theoretically.  Conversely,
every such lift is a flat relative Cartier divisor and defines the
corresponding line bundle, so the identification is in both
directions.

In case (1), Lemmas~\ref{lem:pair-normal-form} and
\ref{lem:conic-branch} identify that functor with one reduced
smooth branch $s+u=0$.  The coordinate $s$ is nonzero to first order
along it, so it is transverse to the ramification divisor.
Its defining Hodge section therefore has rank three along the
branch.  The strict transform intersects the exceptional root
once, and the local deck reflection takes $[C]$ to $[C]+\delta$;
equivariance of the Hodge section gives the opposite branch for
the reflected class.  Adding a multiple of $h$, or taking a
nonzero scalar multiple of the primitive projection, does not
change its Hodge zero scheme.

In case (2), the resolution is an isomorphism near $D$.  Every
section in $B$ has a unique lift of the fixed conic, so the Hodge
locus on the cover is exactly the inverse image of $B$.  The class
is orthogonal to the vanishing root, hence its Hodge section
descends.  The double cover is finite and faithfully flat locally;
the equality of the pulled-back ideals implies that its descended
zero scheme is $B$.  The latter is smooth of dimension one and
transverse to the discriminant, giving the asserted rank and
Hypothesis~\ref{hyp:Sprime}.
\end{proof}

\begin{proposition}[Generality of the conic pencils]
\label{prop:general-conic-pencils}
For a general smooth quintic $X$, every smooth conic $D\subset X$
is infinitesimally rigid.  Its plane $\Lambda$ cuts out
$\Lambda\cap X=D\cup C_3$, where $C_3$ is smooth and meets $D$
transversely in six distinct points.  Every singular member of the
pencil $B$ of hyperplanes containing $\Lambda$ has exactly one
singular point, an ordinary double point.  The six members with
their node on $D$ are distinct and have contact order two with the
discriminant.  All other singular members have their node outside
$\Lambda$, and $B$ is transverse to the discriminant there.
\end{proposition}
\begin{proof}
Fix a smooth conic $D\subset\mathbb P^4$ and its plane $\Lambda$.
Let $V_D=\mathbb P H^0(\mathbb P^4,I_D(5))$.  For each fixed
$H\supset\Lambda$, restriction maps onto
$H^0(H,I_{D/H}(5))$.  In $H\cong\mathbb P^3$ the ideal of $D$
is generated by a linear form $\ell$ and a quadratic form $Q$.
We record explicitly the independence needed in the incidence
counts.

At a point $p\notin D$, some quadratic in $I_D(2)$ is a unit.
Multiplying it by cubics gives arbitrary two-jets at $p$.
Thus a singularity there imposes four independent conditions
(the value and the three first derivatives), and a degenerate
Hessian imposes at least one additional condition.  At a point
$p\in D$, the value and the derivative tangent to $D$ vanish
automatically.  The two normal derivatives give two independent
conditions.  The expression $\ell a_4+Qb_3$ gives arbitrary
permitted two-jets.  After the two normal derivatives vanish,
the tangent--tangent Hessian entry is zero, but the other entries
are unrestricted.  This space contains the nondegenerate form
$xy-z^2$ with $D$ tangent to the $y$-axis.  A degenerate Hessian
therefore imposes at least one further condition.

For two distinct points the singularity conditions are independent
as well:
\begin{itemize}
\item If both are outside $D$, choose a quadratic in $I_D(2)$
nonzero at both.  Cubics separate their first jets: a square of a
linear form vanishing at one point but not the other, multiplied
by an arbitrary linear form, prescribes the first jet at the
other point.  Multiplication by the chosen quadratic preserves
this independence.  There are eight conditions.
\item If $p\in D$ and $q\notin D$, first jets at $q$ with zero
normal derivatives at $p$ are supplied by a quadratic in $I_D(2)$
nonzero at $q$, multiplied by the square of a linear form vanishing
at $p$ but not $q$, and then by a linear form.  To prescribe the
normal derivatives at $p$ while killing the first jet at $q$,
multiply the generators $\ell,Q$ by the square of a linear form
vanishing at $q$ but not $p$ and homogenize to degree five using
a linear form nonzero at $p$.  There are six conditions.
\item If both are on $D$, write the equation as $\ell a_4+Qb_3$.
The coefficient values $a_4,b_3$ can be prescribed independently
at the two points, giving four conditions.
\end{itemize}

Now let $H$ vary in the one-dimensional pencil.  A non-Morse
singularity outside $D$ has a point parameter of dimension three
and imposes five conditions; including $H$ leaves codimension at
least one in $V_D$.  A non-Morse singularity on $D$ has a point
parameter of dimension one and imposes three conditions; including
$H$ again leaves codimension at least one.  For two singular
points, the point-plus-hyperplane parameter dimensions are,
respectively, seven, five and three in the three cases just listed,
whereas the numbers of independent conditions are eight, six and
four.  The corresponding incidence images therefore all have
proper closures in $V_D$.  Outside their union, every singular
pencil member has precisely one singularity and it is a node.

Restriction to $\Lambda$ maps onto
$H^0(\Lambda,I_{D/\Lambda}(5))=Q\cdot H^0(\Lambda,\mathcal O(3))$.
Thus a general member has a residual cubic $C_3$ which is smooth
and transverse to $D$.  At a point of $\Lambda\cap X$, the tangent
hyperplane to $X$ contains $\Lambda$ exactly when the plane curve
$D\cup C_3$ is singular.  These are its six transverse intersection
points.  The absence of members with two singular points makes
the corresponding six hyperplanes distinct.  No member can be
singular at a point of $C_3\setminus D$, where the plane section
is smooth.  At a node outside $\Lambda$, the pencil is transverse
to the dual discriminant because it is not contained in the
hyperplane of hyperplanes passing through that node.

For completeness, contact order two at an intersection
$p\in D\cap C_3$ also has a direct local explanation.  Write the
pencil locally as $f+ug$, where $f$ has a nondegenerate quadratic
part $q$ and $dg(p)\ne0$.  Its base curve $\{f=g=0\}=D\cup C_3$
has two transverse branches at $p$.  Thus $q|_{\ker dg(p)}$ is
a nondegenerate binary form.  Equivalently,
$dg(p)^{\mathsf T}(\operatorname{Hess}f)^{-1}dg(p)\ne0$.
The critical value of $f+ug$ has nonzero quadratic coefficient
\[
 -\frac12\,dg(p)^{\mathsf T}(\operatorname{Hess}f)^{-1}dg(p),
\]
so its order of vanishing is exactly two.

Finally allow $D$ to vary.  The space of smooth plane conics in
$\mathbb P^4$ is smooth of dimension $11$, and containment in a
quintic imposes $h^0(D,\mathcal O_D(5))=11$ independent linear
conditions.  The incidence of pairs $(D,X)$ is therefore smooth
of dimension $125=\dim\mathscr M_5$.  The bad incidences just
described have dimension at most $124$, since the construction is
uniform as $D$ varies.  Their image closures in $\mathscr M_5$
are proper.  Generic smoothness of the pair incidence over
$\mathscr M_5$, in relative dimension zero, also makes the conic
Hilbert scheme reduced and zero-dimensional for general $X$;
equivalently $H^0(N_{D/X})=0$ for every such conic.  Removing these
finitely many proper loci proves all assertions simultaneously
for every conic of a general quintic.
\end{proof}

\begin{corollary}[The conic instances of (S) and (S$'$)]
\label{cor:conic-S-general}
For a general smooth quintic, Hypothesis~\ref{hyp:S} holds at each
of the six odd sections in every conic pencil, and Hypothesis~\ref{hyp:Sprime}
(S$'$) holds at its even nodal sections, with $r=1$.
The nondegeneracy of the invariant chain-integral Hessian at the
odd sections follows from Theorem~\ref{thm:cosets}.
\end{corollary}
\begin{proof}
Apply Proposition~\ref{prop:general-conic-pencils} to the
explicit hypotheses of Proposition~\ref{prop:conic-Hodge}.
For the opposite primitive conic charge use the reflected class
and the identity of the zero schemes for a class and its negative.
\end{proof}

By Part~II, Lemma~11.1, the hulls in the two primitive conic charges are $i_*I_{D/T}$ and their surface duals, parametrized by $B$. Proposition~\ref{prop:general-conic-pencils} and Corollary~\ref{cor:conic-S-general} prove that $r=1$, that the odd locus consists of six points, and that the required Hodge sections have rank three there and at the $308$ even nodal members. In the even sector Hypothesis~\ref{hyp:Iprime} holds by Corollary~\ref{cor:Iprime-even}; in the odd sector it holds by Theorem~\ref{oddtrace:comparison}. Theorems~\ref{thm:nodecomparison}, \ref{conj:node} and~\ref{conj:oddnode} then give, for each conic and each of the two charges, the correction
\begin{equation}\label{eq:conicseries}
 308\sum_{j\ge1}q^{j^2}+12\sum_{n\ge1}q^{n(n+1)}=308q+12q^2+308q^4+12q^6+308q^9+12q^{12}+\cdots .
\end{equation}
The displayed correction agrees on the period and sheaf sides in every order, above the exponent $\frac{12}5$ of the primitive conic charge. Both the even and odd moduli comparisons now hold at all the nodal members of each conic pencil, by Corollary~\ref{cor:Iprime-even} and Theorem~\ref{oddtrace:comparison}.

For a line $\ell\subset X$ the hulls $i_*I_{\ell/T}$ are parametrized by the plane $\Pi_\ell$ of sections containing $\ell$, so $r=2$. On the period side the image of the normal map of the Hodge locus is the cone over $\ell$, and the excess bundle is $\Omega_{\Pi_\ell}$. Its top Chern class gives the $e(\PP^2)=3$ per line found on the sheaf side in Part~II. The odd sections form the curve $g(\ell)\subset\Pi_\ell$, a rational quartic along which $\Pi_\ell$ is tangent to $\Delta$. If Hypothesis~\ref{hyp:S} held along all of $g(\ell)$, Theorem~\ref{thm:nodecomparison} would give $2\cdot(-2)=-4$ per line on both sides in each charge $q^{8/5+n(n+1)}$. But $g(\ell)$ has special points. These are the $15$ points of $\ell$ on the Hessian surface of $X$, where the section has an $A_2$ point on $\ell$, and the three sections with two nodes on $\ell$. They require the local series of a non-free hull at an $A_2$ point and the period side along the $A_2$ strata. Theorem~\ref{thm:periodseries} shows that these special points do not change the total: the period coefficient at the line charge is $8625=3\cdot2875$ (Corollary~\ref{cor:periodseries}).

\begin{proposition}[Lines at nodal sections]\label{prop:lines-nodal}
Let $\ell$ be a line of a general quintic $X$, and let $T_0\in\Pi_\ell$ have a node $x$ as its only singularity. Let $C$ be the strict transform of $\ell$ on a local simultaneous-resolution cover.
\begin{enumerate}
\item If $x\in\ell$, then $\Pi_\ell$ has contact order exactly two with $\Delta$ along $g(\ell)$ near $T_0$. The Hodge locus of $[C]$ is a single smooth branch of the inverse image of $\Pi_\ell$, transverse to the ramification divisor, and its Hodge section has rank two. So Hypothesis~\ref{hyp:S} holds with $r=2$.
\item If $x\notin\ell$, then $\Pi_\ell$ is transverse to $\Delta$ at $T_0$, and Hypothesis~\ref{hyp:Sprime} holds with $r=2$.
\end{enumerate}
\end{proposition}
\begin{proof}
On the minimal resolution $S$ of $T_0$ we have $C\cong\PP^1$, $h\cdot C=1$ and $K_S=h$, so $C^2=-3$ and $\chi(\OO_S(C))=3$. The sequence of $C$ gives $h^0(\OO_S(C))=1$. Restriction of hyperplanes onto $H^0(\OO_\ell(1))$ is surjective with two-dimensional kernel, so $h^2(\OO_S(C))=h^0(h-C)=2$ and $h^1(\OO_S(C))=0$. As in the proof of Proposition~\ref{prop:conic-Hodge}, the formal Hodge functor of $[C]$ is then the functor of lifts of the rigid line $\ell$, with supporting hyperplanes in $\Pi_\ell$.

(1) In coordinates at $x$ with local equation $xy-z^2+O(3)$ of $T_0$ and $\ell$ the isotropic $x$-axis, the hyperplanes through $\ell$ give the deformations $f-\varepsilon(\alpha y+\beta z)$, whose critical value is $\varepsilon^2\beta^2/4+O(\varepsilon^3)$. For $x'\in\ell$ the plane $\Pi_\ell$ lies in the tangent space $\{H\ni x'\}$ of $\Delta$ at the section $T_{x'}X\cap X$, so $\Pi_\ell$ is tangent to $\Delta$ along $g(\ell)$, which is smooth at $T_0$ with tangent line $\beta=0$. Hence a local equation of $\Delta$ restricts to $\Pi_\ell$ as a unit times $w^2$, with $w$ a coordinate transverse to $g(\ell)$. Lemmas~\ref{lem:pair-normal-form} and~\ref{lem:conic-branch} apply with the coordinate along $g(\ell)$ as an extra parameter, since their proofs use only the Morse lemma with parameters. They identify the lifting functor with the reduced branch $s+w=0$ in $\Spec\CC[[s,w,b]]/(s^2-w^2)$, which is smooth of dimension two and transverse to $s=0$.

(2) Some hyperplane through $\ell$ misses $x$, so $\Pi_\ell$ is transverse to $T_{T_0}\Delta=\{H\ni x\}$. The class $[C]$ is Hodge on the whole inverse image of $\Pi_\ell$, and part~(2) of Proposition~\ref{prop:conic-Hodge} applies verbatim.
\end{proof}

So Hypotheses~\ref{hyp:S} and~\ref{hyp:Sprime} hold at every section of $\Pi_\ell$ whose only singular point is a node. Theorem~\ref{thm:nodecomparison} does not apply directly to lines, because the curve $g(\ell)$ is not contained in $\Delta^\circ$. Besides the $A_2$ points on $\ell$ it contains the three nodes of $g(\ell)$, which are sections with two nodes on $\ell$, and finitely many sections with a further node off $\ell$. At the last two kinds of points all singular points are nodes. At an $A_2$ point on $\ell$ the hull $I_{\ell/T}$ is not locally free, and the local series of this non-free hull is needed; Remark~\ref{rem:AN-hulls} describes its torus-fixed points by colored diagrams.

\section{The second neutral coefficient and the period series}\label{sec:q2}
Roughly speaking, at $q^2e_0$ the period side is the Euler characteristic of the two-node surface of the dual variety, weighted by its local Euler obstruction. These local weights are exactly the sheaf-side weights of Part~II. Together with the conic pencils of Section~\ref{sec:conics}, this coefficient determines the period series: it is $\eta^{55}Z^{\mathrm{GSY}}$.

Throughout, for $T\in P$ we write $M(T)$ for the total Milnor number and $s(T)$ for the number of singular points, $\widehat T$ for the minimal resolution, $h$ for the pullback of the hyperplane class, and $R_T=\bigoplus_pR_p$ for the lattice spanned by the exceptional curves, with the sign-reversed form. For $c\in\operatorname{NS}(\widehat T)$ put $a=h\cdot c$, $v=c-\frac a5h$, $m=-\frac12v^2$ and $\mu=-a\bmod5$, as in Section~\ref{sec:setting}.

\subsection{Hodge classes of small norm}\label{sec:smallnorm}

\begin{lemma}[Plane quintics]\label{lem:planequintic}
Let $C$ be a smooth plane quintic and $\mathcal L$ a line bundle on $C$.
\begin{enumerate}
\item If $\deg\mathcal L=5$ and $h^0(\mathcal L)\ge3$, then $\mathcal L\cong\OO_C(1)$.
\item If $\deg\mathcal L=4$, then $h^0(\mathcal L)\le2$. If $\deg\mathcal L=3$, then $h^0(\mathcal L)\le1$.
\end{enumerate}
\end{lemma}
\begin{proof}
$C$ has genus six and is not hyperelliptic. Clifford's theorem gives (2) in degree four, and $h^0\le2$ in degree three. Equality in degree three would be a $g^1_3$, but a smooth plane curve of degree $d$ has gonality $d-1=4$. Part~(1) is the uniqueness of the $g^2_d$ on a smooth plane curve of degree $d\ge4$ \cite[Appendix~A]{ACGH}, \cite{Namba}.
\end{proof}

For a singular point $p$ of $T$ and an effective curve $D\subset\widehat T$ without exceptional components, let $\omega_p\in R_p^\vee$ be the functional $E\mapsto D\cdot E$ on the exceptional curves over $p$.

\begin{lemma}[Minuscule bound]\label{lem:minuscule}
Suppose that the image of $D$ in $T$ has, at each singular point, at most one branch, and that this branch is smooth. Then each $\omega_p$ is zero or a minuscule fundamental weight. For every $e\in R_T$,
\[
 2D\cdot e+e^2\le0,
\]
with equality if and only if $e=\sum_p(\omega_p-w_p\omega_p)$ for some $w_p\in W(R_p)$.
\end{lemma}
\begin{proof}
A smooth curve germ through a rational double point $p$ has multiplicity one, so its strict transform meets the fundamental cycle $Z_p$ with $\widetilde D\cdot Z_p=1$. It therefore meets exactly one exceptional curve, transversally, and that curve has coefficient one in $Z_p$, which is the highest root. The nodes of coefficient one in the highest root are the minuscule ones. With $|x|^2=-x^2$ on $R_T\otimes\QQ$ and $\omega=\sum_p\omega_p$,
\[
 2D\cdot e+e^2=2\langle\omega,e\rangle-|e|^2=|\omega|^2-|\omega-e|^2 .
\]
A minuscule weight has minimal norm in its coset of $R_p^\vee/R_p$, and the vectors of minimal norm in that coset form its $W(R_p)$-orbit.
\end{proof}

\begin{lemma}[General position]\label{lem:genposition}
For a general quintic $X$:
\begin{enumerate}
\item the lines of $X$ are pairwise disjoint and infinitesimally rigid, and its conics are smooth and infinitesimally rigid;
\item no hyperplane section has three singular points on a line of $X$.
\end{enumerate}
\end{lemma}
\begin{proof}
(1) Rigidity of lines and conics is classical for a general quintic \cite{Katz}; for conics see also Proposition~\ref{prop:general-conic-pencils}. Pairs of intersecting lines in $\PP^4$ form a family of dimension $10$, while containing such a pair imposes $11$ conditions on quintics. So no two lines of $X$ meet, and $X$ contains no singular conic.

(2) Fix a line $\ell=\{x_2=x_3=x_4=0\}$. Quintics containing $\ell$ have the form $F=\sum_{i=2}^4x_iq_i(x_0,x_1)$ modulo $(x_2,x_3,x_4)^2$, and $F\mapsto(q_2,q_3,q_4)$ maps onto triples of binary quartics. The tangent hyperplane at $x\in\ell$ is $[q_2(x):q_3(x):q_4(x)]$ in the plane of hyperplanes containing $\ell$. Three distinct points of $\ell$ have a common tangent hyperplane exactly when the $3\times3$ matrix $(q_i(x_j))$ has rank one. This is a condition of codimension four on the matrix, and evaluation at three distinct points maps onto such matrices. The points vary in a family of dimension three, so the bad quintics have codimension at least one among those containing $\ell$. The incidence of pairs (line, quintic) is irreducible and generically finite over the space of quintics, so the bad locus does not dominate it.
\end{proof}

\begin{proposition}[Classification]\label{prop:smallnorm}
Let $X$ be general, $T\in P$, and $c\in\operatorname{NS}(\widehat T)$ with invariants $(a,v,m)$.
\begin{enumerate}
\item If $a\equiv0\pmod5$ and $m=2$, then $v\in R_T$.
\item No class has $(m,\pm a\bmod5)$ equal to $(\frac35,1)$, $(\frac25,2)$ or $(\frac75,2)$.
\item If $m=\frac{12}5$ and $a\equiv\pm2\pmod5$, then $\pm c\equiv D+e\pmod{\ZZ h}$. Here $D$ is the strict transform of a smooth conic of $X$ contained in $T$, and $e=\sum_p(\omega_p-w_p\omega_p)$ is as in Lemma~\ref{lem:minuscule}.
\end{enumerate}
\end{proposition}
\begin{proof}
On $\widehat T$ we have $K=h$, $h^2=5$ and $\chi(\OO)=5$. So Riemann--Roch and Serre duality give
\begin{equation}\label{eq:RRsmall}
 h^0(c)+h^0(h-c)\ge\chi(c)=5+\tfrac12(c^2-h\cdot c).
\end{equation}
A general $C\in|h|$ is a smooth plane quintic disjoint from the exceptional curves. If $-c$ is not effective, restriction gives an injection $H^0(h-c)\hookrightarrow H^0(C,(h-c)|_C)$, of degree $5-a$. An effective divisor of $h$-degree zero is a combination of exceptional curves.

(1) Replace $c$ by $v$, so $a=0$ and $v^2=-4$. If $v$ or $-v$ is effective, then $v\in R_T$. Otherwise \eqref{eq:RRsmall} gives $h^0(h-v)\ge3$, and Lemma~\ref{lem:planequintic}(1) gives $v|_C\cong\OO_C$ for general $C$. Take a general pencil in $|h|$, blow up its five base points, which are smooth points of $T$, and let $\varphi\colon T'\to\PP^1$ be the resulting fibration. The pullback $\mathcal L$ of $\OO(v)$ is trivial on the general fiber, so $\varphi_*\mathcal L$ is a line bundle $N$ and $\mathcal L\cong\varphi^*N(D_0)$ with $D_0$ supported on fibers. The reducible fibers are the members through the singular points of $T$. Their components are the strict transform of the plane section and the exceptional curves over that point. So modulo the fiber class $D_0$ is a combination of exceptional curves. Intersecting with the exceptional curve over a base point, a section of $\varphi$ disjoint from the exceptional curves, shows that the coefficient of the fiber class vanishes. Hence $v\in R_T$.

(2) and (3). Choose the sign and representative with $a\in\{1,2\}$; then $c^2=a^2/5-2m$. The values of $(a,c^2,\chi(c))$ in the four cases are $(1,-1,4)$, $(2,0,4)$, $(2,-2,3)$ and $(2,-4,2)$. The class $-c$ is not effective. If $c$ is not effective, then $h^0(h-c)\ge\chi(c)$ sections of a line bundle of degree $5-a\in\{3,4\}$ live on $C$, contradicting Lemma~\ref{lem:planequintic}(2) in all four cases. So $c=D+e$ with $D$ effective without exceptional components, $h\cdot D=a$, and $e\in R_T$.

If $a=1$, then $D$ is a line, $D^2=-3$, and Lemma~\ref{lem:minuscule} gives $c^2\le-3<-1$. If $a=2$, then by Lemma~\ref{lem:genposition}(1) $D$ is a smooth conic ($D^2=-4$), two disjoint lines ($D^2=-6$) or a double line $2\ell$ ($D^2=-12$). In the first two cases Lemma~\ref{lem:minuscule} applies and gives $c^2\le D^2\le-4$. So $c^2\in\{0,-2\}$ is impossible, and $c^2=-4$ forces a conic with $2D\cdot e+e^2=0$, which is (3). For $D=2\ell$,
\[
 4\ell\cdot e+e^2=|2\omega|^2-|2\omega-e|^2\le\sum_p\Bigl(|2\omega_p|^2-\min_{x\in2\omega_p+R_p}|x|^2\Bigr).
\]
For the minuscule weights of $A_1,\dots,A_4,D_4$ each summand is $2$ or $4$, and it is $4$ only for $\omega_2$ of $A_3$, $\omega_2,\omega_3$ of $A_4$ and the minuscule weights of $D_4$. Since $M(T)\le4$, the sum is at most $6$ unless $T$ has four nodes on $\ell$, which Lemma~\ref{lem:genposition}(2) excludes. Hence $c^2\le-6<-4$.
\end{proof}

\begin{corollary}\label{cor:norm4}
The vectors of norm four in $R_T$ are of two kinds. The first are $\delta+\delta'$ with $\delta,\delta'$ roots at distinct singular points. The second are the norm-four vectors of a single $R_p$ with $p$ of type $A_3$, $A_4$ or $D_4$, of which there are $6$, $30$ and $24$. Each vector of the second kind is a sum of two orthogonal roots of $R_p$, in exactly two ways for $A_3$ and $A_4$ and three ways for $D_4$. The lattices $A_1$ and $A_2$ have no vectors of norm four.
\end{corollary}
\begin{proof}
A vector of norm four in an orthogonal sum of positive definite even lattices has one component of norm four or two components of norm two. In $A_n\subset\ZZ^{n+1}$ the vectors of norm four are $\pm(e_i+e_j-e_k-e_l)$ with distinct indices, and $e_i+e_j-e_k-e_l=(e_i-e_k)+(e_j-e_l)=(e_i-e_l)+(e_j-e_k)$. In $D_4\subset\ZZ^4$ they are $\pm2e_i$ and $(\pm1,\pm1,\pm1,\pm1)$, and for instance $2e_1=(e_1+e_j)+(e_1-e_j)$, $j=2,3,4$.
\end{proof}

\subsection{The Hodge loci of norm-four vectors}\label{sec:norm4loci}
Let $S_2\subset P$ be the closure of the set of sections whose singular locus consists of exactly two nodes. By versality $S_2$ is a surface. It contains exactly the sections of types $2A_1,3A_1,4A_1,A_1{+}A_2,2A_1{+}A_2,2A_2,A_3,A_1{+}A_3,A_4,D_4$. Let $\nu\colon\widehat S_2\to S_2$ be its Nash blowup, with tautological rank-two subbundle $\widehat T\subset\nu^*T_P$, and put $\widehat\Omega=\nu^*\Omega_P/\operatorname{ann}(\widehat T)$, the Nash cotangent bundle. Let $\operatorname{Eu}_{S_2}$ be the local Euler obstruction of $S_2$, extended by zero to $P$.

Let $p$ be a singular point of type $A_3$, $A_4$ or $D_4$ on $T_0$, with Coxeter number $\mathsf h$ and Weyl group $W$. Let $q_1,\dots,q_\mu$ be basic invariants of $W$ of degrees $d_1\le\dots\le d_\mu$: $(2,3,4)$, $(2,3,4,5)$ and $(2,4,4,6)$. Near a point of $\widetilde P$ over $T_0$ use coordinates $(t,u)$. Here $t\in\mathfrak h$ is the Weyl-cover coordinate of $p$, and $u$ collects all remaining coordinates. In the coordinates $(\lambda,u)$ of $P$, with $\lambda$ the semi-universal parameters of $p$ ($\deg_t\lambda_j=d_j$), write
\[
 \sigma_v=\sum_j\sigma_v^j\,d\lambda_j+\sum_k\sigma_v^{u_k}du_k .
\]

\begin{lemma}[Leading terms]\label{lem:leadingterms}
For $v\in R_p$,
\[
 \sigma_v^j=a(u)\,\langle v,\Phi^j(t)\rangle+(\text{terms of $t$-degree}>\mathsf h+1-d_j),\qquad \deg_t\sigma^{u_k}_v\ge\mathsf h+1,
\]
where $a(u)$ is a unit and $\Phi^j\colon\mathfrak h\to\mathfrak h$ are $W$-equivariant homogeneous polynomial maps of degree $\mathsf h+1-d_j$ with
\[
 (\Phi^1,\dots,\Phi^\mu)=(\nabla q_1,\dots,\nabla q_\mu)\cdot M,\qquad M\in GL_\mu\bigl(\CC[\mathfrak h]^W\bigr).
\]
In particular the leading terms generate the ideal $J_v=(\partial_vq_1,\dots,\partial_vq_\mu)$. This ideal does not depend on the choice of basic invariants.
\end{lemma}
\begin{proof}
The proof of Proposition~\ref{prop:rootstrata} writes $\sigma_v=d\Pi_v$ and expands $\Pi_v$ in the integrals $I_m$ and $I^j_m$, which are homogeneous on the Weyl cover, with coefficients $a_y(0)$, $b_k(y)$ holomorphic in $y=(\lambda,u)$. Every term other than $a_y(0)I^j_1d\lambda_j$ has $t$-degree larger than $\deg I^j_1=\mathsf h+1-d_j$. Indeed, $\lambda$ has $t$-degree at least two, $\mathsf h\,\mathrm{wt}(m)$ is a positive integer whenever $I^j_m\ne0$, and $\deg I_m\ge\mathsf h+1$. This gives the two estimates with $a(u)=a_{(0,u)}(0)$. The function $I^j_1$ is linear in $v$ and invariant under the simultaneous action of $W$ on $v$ and $t$, which is the monodromy. So $I^j_1=\langle v,\Phi^j(t)\rangle$ with $\Phi^j$ equivariant. By Solomon's theorem \cite{Solomon} the equivariant polynomial maps $\mathfrak h\to\mathfrak h$ form a free $\CC[\mathfrak h]^W$-module with basis $\nabla q_1,\dots,\nabla q_\mu$. This gives a homogeneous matrix $M$ with $\deg M_{kj}=\mathsf h+2-d_j-d_k$. Since $\{\mathsf h+2-d_j\}=\{d_k\}$, the determinant $\det(\Phi^1,\dots,\Phi^\mu)$ is anti-invariant of degree equal to the number of reflections, so $\det M$ is constant.

The constant is nonzero. Let $\lambda_{\rm top}$ be the parameter of the monomial $1$, of $t$-degree $\mathsf h$, and choose $t$ with $\lambda_{\rm top}(t)\ne0$ and all other $\lambda_j(t)=0$. The fiber is then the Milnor fiber $f=-\lambda_{\rm top}$ of the quasi-homogeneous normal form $f$. There the Gelfand--Leray forms $g_j\,dw/df$ of a monomial basis of the Milnor algebra form a basis of the vanishing cohomology \cite{Brieskorn,Steenbrink}, so the period matrix $(I_1^j(v_i))$ is invertible. Thus $M$ is block triangular with invertible constant diagonal blocks, and hence invertible. Any two choices of basic invariants are polynomials in each other, which gives the last assertion.
\end{proof}

\begin{remark}
For $A_n$ the leading terms are explicit. For $F=p(z)+y^2+w^2$ with $p(z)=\prod_i(z-t_i)$, the vanishing cycle $e_i-e_k$ is swept out by the vanishing circles of $y^2+w^2=-p(z)$ over a path from $t_k$ to $t_i$. These circles bound discs on which $\int dy\,dw$ is a universal constant times $p(z)$, so the chain integral is a constant multiple of $\int_{t_k}^{t_i}p(z)\,dz$. Its derivative in the coefficient of $z^j$ is a constant multiple of
\[
 \frac{t_i^{j+1}-t_k^{j+1}}{j+1}=\frac{\langle e_i-e_k,\nabla p_{j+2}\rangle}{(j+1)(j+2)},\qquad p_m=\sum_it_i^m ,
\]
so for the power sums $M$ is diagonal.
\end{remark}

\begin{lemma}[The ideals]\label{lem:normfourideals}
Let $v$ be a vector of norm four in $R_p$, and let $U_v\subset\mathfrak h$ be the union of the linear subspaces $\{\delta=\delta'=0\}$ over the decompositions $v=\delta+\delta'$ into orthogonal roots. Then $J_v$ is the ideal of $U_v$. It is a complete intersection, generated by $\partial_vq_1$ and one element of degree $2$ for $A_3$ and $A_4$, resp.\ degree $3$ for $D_4$.
\end{lemma}
\begin{proof}
For $A_n$ ($n=3,4$) the vectors of norm four form one $W$-orbit, and we take $v=e_1+e_2-e_3-e_4$ and $q_k=p_{k+1}$. Then $\partial_vq_k=(k+1)P_k$ with $P_k=t_1^k+t_2^k-t_3^k-t_4^k$. Put $\sigma=t_1+t_2-t_3-t_4$ and $\pi=t_1t_2-t_3t_4$. Since $t_1^k+t_2^k$ is a polynomial in $t_1+t_2$ and $t_1t_2$, we get $P_k\in(\sigma,\pi)$, while $P_1=\sigma$ and $P_2\equiv-2\pi\pmod\sigma$. So $J_v=(\sigma,\pi)$. On $\{\sigma=0\}$, $\pi=-(t_1-t_3)(t_1-t_4)$. So $J_v$ is a reduced complete intersection, the union of $\{t_1=t_3,\ t_2=t_4\}$ and $\{t_1=t_4,\ t_2=t_3\}$, which is $U_v$.

For $D_4$ take $q=(\sum t_i^2,\sum t_i^4,t_1t_2t_3t_4,\sum t_i^6)$. The norm-four vectors form three $W$-orbits, with representatives $2e_1$, $(1,1,1,1)$ and $(1,1,1,-1)$. For $v=2e_1$ the derivatives are $4t_1$, $8t_1^3$, $2t_2t_3t_4$ and $12t_1^5$, so $J_v=(t_1,t_2t_3t_4)$. This is the union of $\{t_1=t_j=0\}$, $j=2,3,4$. For $v=(1,1,1,1)$ the derivatives are $2e_1(t)$, $4p_3(t)$, $e_3(t)$ and $6p_5(t)$, in elementary and power sums. Newton's identities give $p_3\equiv3e_3$ and $p_5\equiv-5e_2e_3$ modulo $e_1$, so $J_v=(e_1,e_3)$. On $\{e_1=0\}$,
\[
 e_3=-(t_1+t_2)(t_1+t_3)(t_2+t_3),
\]
which defines the three subspaces of the decompositions $(e_i+e_j)+(e_k+e_l)$. The vector $(1,1,1,-1)$ follows by $t_4\mapsto-t_4$, which preserves the invariants up to the sign of $t_1t_2t_3t_4$.
\end{proof}

\begin{proposition}[Local structure]\label{prop:norm4local}
Let $v$ be a vector of norm four in the zero coset, Hodge at a point $\tilde y\in\widetilde P$ over a singular section $T_0$. Near $\tilde y$:
\begin{enumerate}
\item if $v=\delta+\delta'$ with roots at distinct singular points, then $Z(\sigma_v)=H_\delta\cap H_{\delta'}$, a smooth reduced surface;
\item if $v\in R_p$ with $p$ of type $A_3$, $A_4$ or $D_4$, then $Z(\sigma_v)$ is the product of $U_v$ with the space of the other coordinates. It is the reduced union of two or three smooth sheets $H_\delta\cap H_{\delta'}$ and a local complete intersection.
\end{enumerate}
In both cases, on each sheet $S=H_\delta\cap H_{\delta'}$ the normal bundle of $Z=Z(\sigma_v)$ is the saturation of $\langle\tau_\delta,\tau_{\delta'}\rangle\subset\pi^*\Omega_P|_S$.
\end{proposition}
\begin{proof}
Case (1). By Proposition~\ref{prop:rootstrata}, $\sigma_v=\delta\tau_\delta+\delta'\tau_{\delta'}$. At $\tilde y$ the vectors $\tau_\delta,\tau_{\delta'}$ span the evaluations at two distinct points of $T_0$, which are independent on $H^0(\omega_{T_0})=H^0(\OO_{T_0}(1))$. So the zero scheme is $\{\delta=\delta'=0\}$, and the mirrors of roots at different points are transverse.

Case (2). Let $g_1$ be the component of $\sigma_v$ dual to $\lambda_{\rm top}$, whose leading form has degree one. Let $g_2$ be a constant linear combination of the components with leading forms of degree $2$ (resp.\ $3$) whose leading form is the second generator of Lemma~\ref{lem:normfourideals}. For fixed $u$ the leading forms $G_1,G_2$ form a regular sequence in $\CC[\mathfrak h]$. Hence the tangent cone of $Z(g_1,g_2)$ at $t=0$ is $Z(G_1,G_2)$, and $Z(g_1,g_2)$ is a complete intersection of multiplicity $\deg G_1\deg G_2$, which is $2$ (resp.\ $3$). It contains the $2$ (resp.\ $3$) distinct sheets, because $\sigma_v=\delta\tau_\delta+\delta'\tau_{\delta'}$ vanishes identically on $\{\delta=\delta'=0\}$. So its fundamental cycle is the sum of the sheets. A complete intersection has no embedded components, so every fiber over the $u$-space is the reduced union $U_v$. The complete intersection $Z(g_1,g_2)$ has fibers of constant dimension over the smooth $u$-space, so it is flat over it. Its fibers are reduced, hence it is the reduced product. All components of $\sigma_v$ vanish on it, so they lie in the radical ideal $(g_1,g_2)$, and $Z(\sigma_v)=Z(g_1,g_2)$.

For the normal bundle, $N_Z\to\pi^*\Omega_P|_Z$ is a subbundle since $Z$ is a local complete intersection. On a sheet $S$ the composite $N_S\to N_Z|_S\to\pi^*\Omega_P|_S$ is the derivative of $\delta\tau_\delta+\delta'\tau_{\delta'}$, which sends $\partial_\delta,\partial_{\delta'}$ to $\tau_\delta,\tau_{\delta'}$. A rank-two subbundle containing a subsheaf of rank two is its saturation.
\end{proof}

\begin{proposition}[The Nash cotangent bundle]\label{prop:norm4nash}
\[
 [q^2e_0]\NN_X=\int_{\widehat S_2}c_2(\widehat\Omega)=\int_{S_2}\operatorname{Eu}_{S_2}\,de .
\]
\end{proposition}
\begin{proof}
By Proposition~\ref{prop:smallnorm}(1) the norm-four Hodge classes of the zero coset lie in the vanishing lattices, so their Hodge loci lie over $\Delta$. By Corollary~\ref{cor:norm4} and Proposition~\ref{prop:norm4local}, every such Hodge locus $Z=Z(\sigma_v)$ is a reduced local complete intersection, the union of sheets $S$. The excess intersection formula \cite[Proposition~14.1 and Section~6.3]{Fulton} gives the localized class $c_2(\pi^*\Omega_P|_Z/N_Z)\cap[Z]$, the sum over the sheets of $\int_Sc_2(\pi^*\Omega_P|_S/N_Z|_S)$.

At a general point of a sheet the section has exactly two nodes $x_1,x_2$, with vanishing classes $\delta,\delta'$. There $\tau_\delta,\tau_{\delta'}$ span $\langle\ev_{x_1},\ev_{x_2}\rangle$, the conormal space of the corresponding branch of $S_2$. Indeed, the tangent hyperplane of $\Delta$ at a nodal section with node $x$ is $\{w:\ev_x(w)=0\}$ (Section~\ref{sec:cosets}). So $\operatorname{ann}(N_Z|_S)\subset\pi^*T_P$ is a rank-two subbundle that agrees with the tangent planes of $S_2$ on a dense open subset of $S$. Hence $S\to S_2$ lifts to $\widehat S_2$, and $\pi^*\Omega_P|_S/N_Z|_S$ is the pullback of $\widehat\Omega$.

Over a general point of $S_2$ the cover is locally $(s_1,s_2)\mapsto(s_1^2,s_2^2)$. It has $d/4$ points, and at each of them the four vectors $\pm\delta\pm\delta'$ are Hodge with the same sheet $\{s_1=s_2=0\}$. So the sheets push forward to $d[S_2]$, and the normalized sum of the localized classes is $\int_{\widehat S_2}c_2(\widehat\Omega)$. Finally $c_2(\widehat\Omega)=c_2(\widehat T)$. By MacPherson and Gonzalez-Sprinberg \cite{MacPherson,GonzalezSprinberg}, $\nu_*(c(\widehat T)\cap[\widehat S_2])$ is the Chern--Mather class $c_*(\operatorname{Eu}_{S_2})$, whose degree is $\int_{S_2}\operatorname{Eu}_{S_2}\,de$.
\end{proof}

For the roots the same argument is Proposition~\ref{prop:rootstrata} and Remark~\ref{rem:nash}: there the excess bundle is the Nash cotangent bundle of $\Delta$, of rank three, and $[qe_0]\NN_X=-\int_\Delta\operatorname{Eu}_\Delta\,de$.

\subsection{Local Euler obstructions}\label{sec:euler}
We use the following standard properties of the local Euler obstruction \cite{GonzalezSprinberg,BLS}. It is a local analytic invariant, equal to $1$ at smooth points and to the multiplicity on curves. It is multiplicative for products and additive over the local irreducible components of a pure-dimensional germ. The last two follow from the formula $\operatorname{Eu}_Y(y)=\int_{\nu^{-1}(y)}c(\widehat T)\cap s(\nu^{-1}(y),\widehat Y)$ and the additivity of Segre classes over components \cite[Lemma~4.2]{Fulton}. We also use the formula of Brasselet, L\^e and Seade \cite[Theorem~3.1]{BLS}:
\begin{equation}\label{eq:BLS}
 \operatorname{Eu}_Y(0)=\sum_i\chi\bigl(V_i\cap B_\varepsilon\cap l^{-1}(t_0)\bigr)\,\operatorname{Eu}_Y(V_i),
\end{equation}
for a Whitney stratification $\{V_i\}$ of $Y$, a generic linear form $l$ and $0<|t_0|\ll\varepsilon\ll1$. In our germs the multitype strata are analytically locally trivial, by versality, so $\operatorname{Eu}$ is constant on them and \eqref{eq:BLS} may be summed over multitype strata. Our germs $Y\subset\CC^N$ are weighted homogeneous for positive weights with a unique coordinate $x_1$ of smallest weight. We check below that $dx_1$ is not a limit at $0$ of conormal vectors to strata. The $\CC^*$-action then identifies the slice $Y\cap B_\varepsilon\cap\{x_1=t_0\}$, stratum by stratum, with the affine slice $Y\cap\{x_1=1\}$, because the rescaled balls exhaust $\CC^N$.

\begin{lemma}\label{lem:swallowtail}
Let $\Delta_Y$ be the discriminant in the base of the semi-universal deformation of a singularity $Y$. Then $\operatorname{Eu}_{\Delta_{A_1}}(0)=1$, $\operatorname{Eu}_{\Delta_{A_2}}(0)=2$ and $\operatorname{Eu}_{\Delta_{A_3}}(0)=3$.
\end{lemma}
\begin{proof}
$\Delta_{A_1}$ is smooth, and $\Delta_{A_2}$ is a cusp of multiplicity two. For $A_3$ use $z^4+\lambda_2z^2+\lambda_1z+\lambda_0$ and slice by $\lambda_2=1$. A polynomial $z^4+z^2+bz+c$ with a double root $r$ is $(z-r)^2(z^2+2rz+1+3r^2)$, so the slice is the image $\Gamma$ of the $r$-line under $r\mapsto(b,c)=(-4r^3-2r,\ r^2+3r^4)$. The triple roots, where $6r^2+1=0$, give two cusps of $\Gamma$. The polynomials with two double roots come from $r^2=-\frac12$: there $r$ and $-r$ give $(z^2+\frac12)^2$, a single node of $\Gamma$. There are no other identifications, since the difference quotients of $b$ and $c$ in $(r_1,r_2)$ vanish only for $r_1+r_2=0$, $r_1^2=-\frac12$, or for $r_1=r_2$ at the cusps. So $\chi(\Gamma)=0$. With $\operatorname{Eu}=2$ along the cuspidal edge and along the double curve, \eqref{eq:BLS} gives
\[
 \operatorname{Eu}_{\Delta_{A_3}}(0)=(0-2-1)\cdot1+2\cdot2+1\cdot2=3 .
\]
The conormal lines at a double root $r$ are spanned by $(r^2,r,1)$, which tends to $d\lambda_0$, and the tangent lines of the curve strata tend to $\partial_{\lambda_2}$. So $d\lambda_2$ is not a limiting conormal.
\end{proof}

\begin{figure}[!htb]
\centering
\begin{tikzpicture}[font=\small,>=Stealth,line cap=round,line join=round]
 \node[anchor=south west,inner sep=0] (sw) at (0,0) {\includegraphics[width=6.1cm]{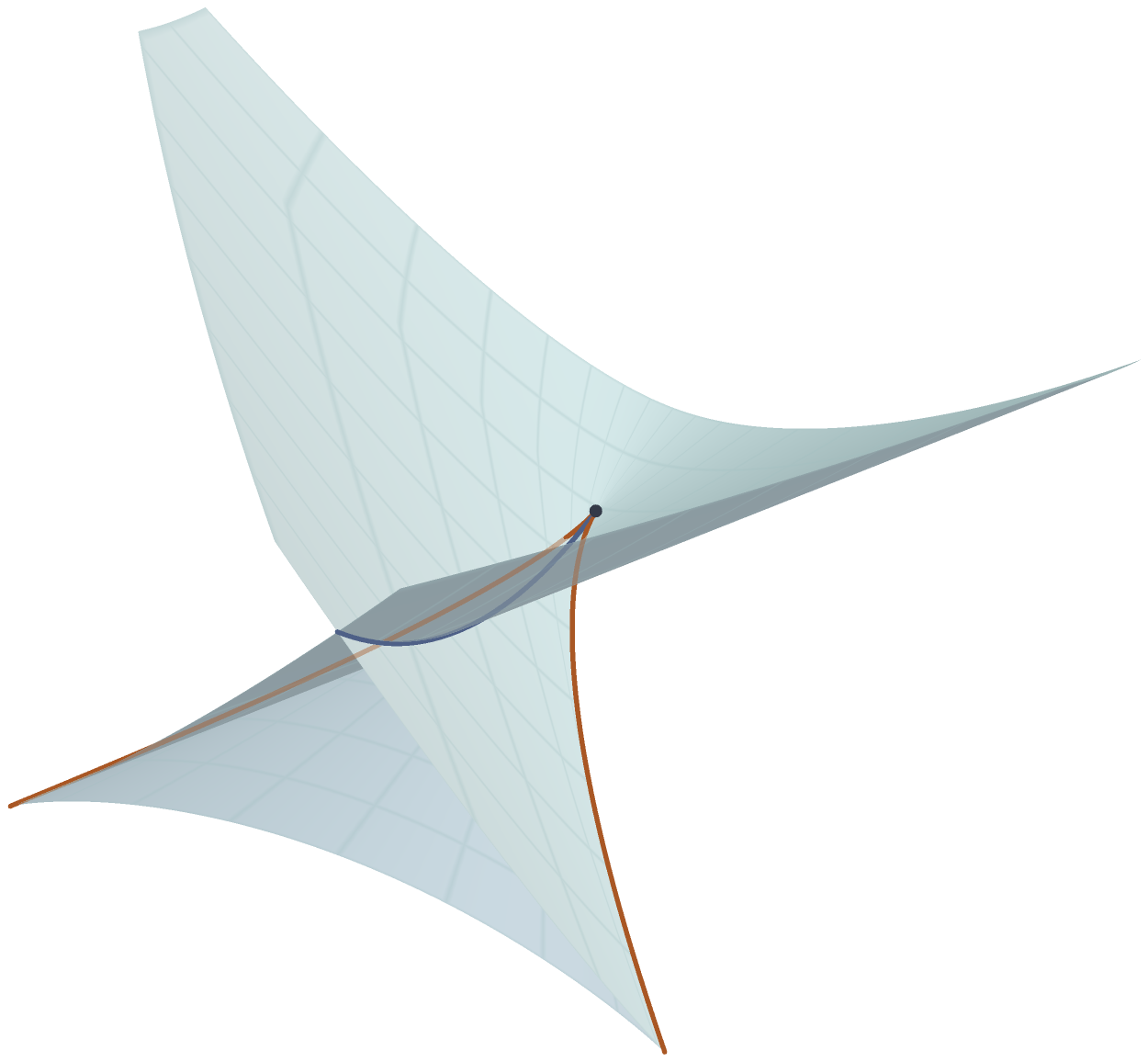}};
 \begin{scope}[x={(sw.south east)},y={(sw.north west)}]
  \node[text=qiInk,font=\footnotesize,anchor=south west] at (.545,.535) {$A_3$};
  \node[text=qiAmber!85!black,font=\footnotesize,anchor=west] at (.555,.18) {$A_2$};
  \draw[qiAmber!70!black,thin] (.247,.351)--(.16,.255);
  \node[text=qiAmber!85!black,font=\footnotesize,anchor=north] at (.15,.255) {$A_2$};
  \draw[qiBlue!80!black,thin] (.361,.395)--(.36,.545);
  \node[text=qiBlue!85!black,font=\footnotesize,anchor=south] at (.36,.545) {$2A_1$};
  \node[text=qiTeal!75!black,font=\footnotesize] at (.3,.78) {$A_1$};
  \node[font=\small] at (.5,1.06) {$\Delta_{A_3}$ in the base $(\lambda_0,\lambda_1,\lambda_2)$};
 \end{scope}
 \begin{scope}[shift={(10.0,1.0)},x=2.3cm,y=2.3cm]
  \draw[qiInk!25,->] (-1.25,0)--(1.3,0) node[right,text=qiInk,font=\footnotesize] {$\lambda_1$};
  \draw[qiInk!25,->] (0,-.35)--(0,1.32) node[right,text=qiInk,font=\footnotesize] {$\lambda_0$};
  \draw[qiTeal,line width=1.4pt] plot[domain=-0.9:0.9,samples=241,smooth,variable=\r] ({2*\r-4*\r*\r*\r},{3*\r*\r*\r*\r-\r*\r});
  \filldraw[fill=qiAmber,draw=white,line width=.7pt] ({4/(3*sqrt(6))},-1/12) circle (2.6pt);
  \filldraw[fill=qiAmber,draw=white,line width=.7pt] ({-4/(3*sqrt(6))},-1/12) circle (2.6pt);
  \filldraw[fill=qiBlue,draw=white,line width=.7pt] (0,.25) circle (2.6pt);
  \node[text=qiAmber!85!black,font=\footnotesize,anchor=north west] at ({4/(3*sqrt(6))+.02},-.1) {$A_2$};
  \node[text=qiAmber!85!black,font=\footnotesize,anchor=north east] at ({-4/(3*sqrt(6))-.02},-.1) {$A_2$};
  \node[text=qiBlue!85!black,font=\footnotesize,anchor=west] at (.08,.36) {$2A_1$};
  \node[text=qiTeal!75!black,font=\footnotesize] at (.86,.62) {$A_1$};
  \node[text=qiInk!85,font=\footnotesize,align=center] at (0,1.68) {$\operatorname{Eu}_{\Delta_{A_3}}=1$ on the arcs,\\ $2$ at the marked points};
  \node[font=\small] at (0,2.17) {the slice $\lambda_2=-1$};
 \end{scope}
\end{tikzpicture}
\caption{Left: the real points of the discriminant $\Delta_{A_3}$ of $z^4+\lambda_2z^2+\lambda_1z+\lambda_0$, the swallowtail. Its smooth points correspond to sections with one node, the two cuspidal edges to sections with a cusp, the double curve (blue) to sections with two nodes, and the tip to the $A_3$ section; hidden parts are drawn faintly. The double curve is the germ $S_2(A_3)$ of the two-node surface. Right: a slice $\lambda_2=\mathrm{const}$, here the real points of $\lambda_2=-1$; over $\CC$ it is isomorphic to the slice $\lambda_2=1$ in the proof of Lemma~\ref{lem:swallowtail}. It is a rational curve with two cusps and one node, so its Euler characteristic is $0$, and the formula of Brasselet, L\^e and Seade gives $\operatorname{Eu}_{\Delta_{A_3}}(0)=(0-3)\cdot1+3\cdot2=3$.}
\label{fig:swallowtail}
\end{figure}
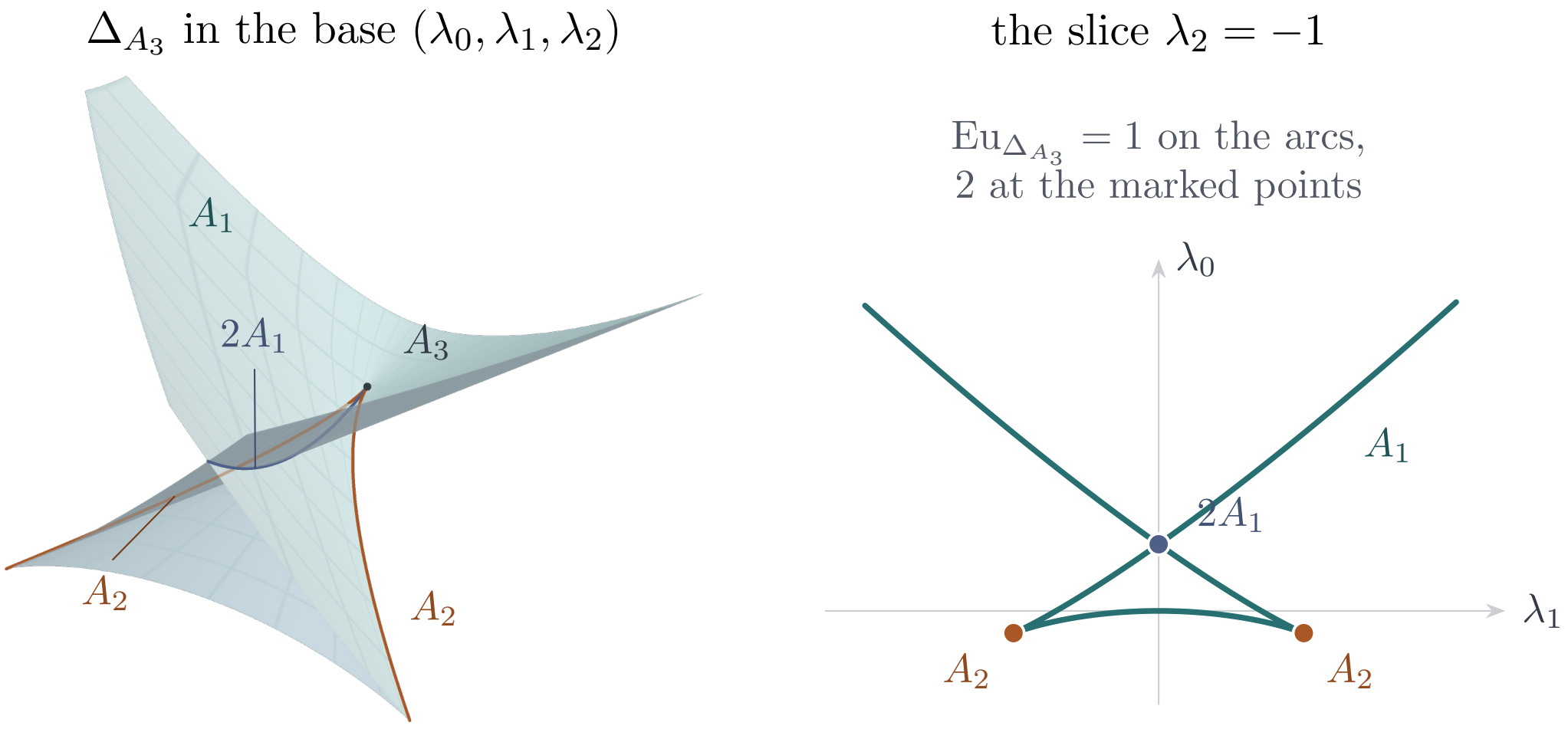

Figure~\ref{fig:swallowtail} shows the discriminant of $A_3$ and the slice used in this proof.

\begin{lemma}\label{lem:S2A4}
Let $S_2(A_4)$ be the closure of the two-node locus in the base of $A_4$. Then $\operatorname{Eu}_{S_2(A_4)}(0)=3$.
\end{lemma}
\begin{proof}
Polynomials $z^5+\lambda_3z^3+\lambda_2z^2+\lambda_1z+\lambda_0$ with two double roots are $(z^2-sz+q)^2(z+2s)$. The map $(s,q)\mapsto\lambda$ is finite, with image $S_2(A_4)$. On the slice $\lambda_3=2q-3s^2=1$ the parameter $s\in\CC$ maps injectively and properly, since the unordered pair of multiple roots $\{a,b\}$ is recovered from the polynomial and $s=a+b$, $q=ab$. So the slice $\Gamma$ is homeomorphic to $\CC$. Its special points are the two $A_3$ points, where $s^2=4q$, i.e.\ $5s^2+2=0$, and the two $A_1+A_2$ points, where $-2s$ is a double root, i.e.\ $15s^2+1=0$. All other points are $2A_1$ points. By versality $S_2(A_4)$ is smooth along the $2A_1$ and $A_3$ strata; near an $A_3$ point it is $S_2(A_3)\times\CC$, and $S_2(A_3)=\{(z^2-b)^2\}$ is a smooth curve. Along the $A_1+A_2$ stratum it is a cusp times a line, with $\operatorname{Eu}=2$. By \eqref{eq:BLS},
\[
 \operatorname{Eu}_{S_2(A_4)}(0)=(1-2-2)\cdot1+2\cdot1+2\cdot2=3 .
\]
At a $2A_1$ point with double roots $a,b$ the conormal plane is spanned by $(a^3,a^2,a,1)$ and $(b^3,b^2,b,1)$. The lower $3\times2$ block of this matrix has rank two for $a\ne b$, so every limit at $0$ has vanishing $d\lambda_3$-component. The tangent lines of the curve strata tend to $\partial_{\lambda_3}$.
\end{proof}

\begin{lemma}\label{lem:S2D4}
The closure $S_2(D_4)$ of the two-node locus in the base of $D_4$ is the union of three smooth surfaces through $0$. Hence $\operatorname{Eu}_{S_2(D_4)}(0)=3$.
\end{lemma}
\begin{proof}
The orthogonal pairs of roots of $D_4$ form three $W$-orbits, represented by $\{e_1\pm e_2\}$, $\{e_1+e_2,e_3+e_4\}$ and $\{e_1+e_2,e_3-e_4\}$. Use the invariants $(\sum t_i^2,\sum t_i^4,t_1t_2t_3t_4,\sum t_i^6)$. The plane $\{t_1=t_2=0\}$ maps by $(e,f)\mapsto(e,\ e^2-2f,\ 0,\ e^3-3ef)$, where $e=t_3^2+t_4^2$ and $f=t_3^2t_4^2$. The plane $\{t_1=-t_2,\ t_3=\mp t_4\}$ maps by $(e,f)\mapsto(2e,\ 2e^2-4f,\ \pm f,\ 2e^3-6ef)$, where $e=t_1^2+t_3^2$ and $f=t_1^2t_3^2$. These are injective immersions of the quotients by the stabilizers, which are $\CC^2$, and their images are distinct.
\end{proof}

\begin{proposition}\label{prop:EuS2}
Let $T\in S_2$ have singular points of types $Y_1,\dots,Y_s$ with Milnor numbers $\mu_i$. Then
\[
 \operatorname{Eu}_{S_2}(T)=\sum_{i<j}\mu_i\mu_j+\sum_i\varepsilon(Y_i)=\tfrac12\bigl(M(T)^2-3M(T)\bigr)+s(T),
\]
where $\varepsilon(A_1)=\varepsilon(A_2)=0$, $\varepsilon(A_3)=1$ and $\varepsilon(A_4)=\varepsilon(D_4)=3$, that is, $\varepsilon=\frac12(\mu-1)(\mu-2)$.
\end{proposition}
\begin{proof}
By Proposition~\ref{prop:simultaneous-versality}, near $T$ we have $P\cong\prod_iB_i\times\CC^{4-M}$, with $B_i$ the base of $Y_i$. A nearby section has exactly two nodes when two of the points each acquire one node and the others are smoothed, or when one point splits into two nodes. Hence
\[
 S_2=\bigcup_{i<j}\Bigl(\Delta_{Y_i}\times\Delta_{Y_j}\times\prod_{k\ne i,j}B_k\times\CC^{4-M}\Bigr)\ \cup\ \bigcup_i\Bigl(S_2(Y_i)\times\prod_{k\ne i}B_k\times\CC^{4-M}\Bigr),
\]
a union of surfaces without common components. The first kind gives $\mu_i\mu_j$ by Lemma~\ref{lem:swallowtail}, since $\mu_i+\mu_j\le4$ forces $Y_i,Y_j\in\{A_1,A_2,A_3\}$. For the second kind, $S_2(A_1)=S_2(A_2)=\emptyset$, $S_2(A_3)$ is a smooth curve, and Lemmas~\ref{lem:S2A4} and~\ref{lem:S2D4} treat $A_4$ and $D_4$. Finally $\sum_{i<j}\mu_i\mu_j=\frac12(M^2-\sum\mu_i^2)$ and $\sum_i\frac12(\mu_i-1)(\mu_i-2)=\frac12\sum\mu_i^2-\frac32M+s$.
\end{proof}

\subsection{The second neutral coefficient}\label{sec:q2e0}
\begin{theorem}\label{thm:q2e0}
For a general quintic threefold,
\[
 [q^2e_0]\NN_X=\int_{S_2}\operatorname{Eu}_{S_2}\,de=\int_P\Bigl(\tfrac12(M^2-3M)+s\Bigr)\,de=109\,650=[q^2e_0]\bigl(\eta^{55}h^{\mathrm{DT}}_1\bigr).
\]
\end{theorem}
\begin{proof}
The first equality is Proposition~\ref{prop:norm4nash}. By Proposition~\ref{prop:EuS2}, $\operatorname{Eu}_{S_2}=\frac12(M^2-3M)+s$ on $S_2$; off $S_2$ the sections are smooth or of type $A_1$ or $A_2$, where both sides vanish. Part~II, Proposition~14.4, evaluates the integral.
\end{proof}

The number also has an independent global expression. Let $B\subset X\times X$ be the closure of the set of pairs $(x_1,x_2)$, $x_1\ne x_2$, with $g(x_1)=g(x_2)$. Let $\widetilde B$ be its strict transform in $\widetilde X=\operatorname{Bl}_\Delta(X\times X)$, $E$ the exceptional divisor, $H_1,H_2$ the pullbacks of $H$, and $L^{[2]}$ the tautological rank-two bundle of $L=\OO_X(5H)$.

\begin{proposition}\label{prop:q2global}
We have $\int_{\widetilde B}H_1^2=6150$, $\int_{\widetilde B}E\cdot H_1=1500$, $\int_{\widetilde B}E^2=-3450$, and
\[
 \int_{\widehat S_2}c_2(\widehat\Omega)=\tfrac12\int_{\widetilde B}c_2\bigl(g^*\Omega_P-(L^{[2]})^\vee\bigr)=\tfrac12\bigl(35\cdot6150+5\cdot1500-3450\bigr)=109\,650 .
\]
\end{proposition}
\begin{proof}
Let $f=g\times g\colon\widetilde X\to P\times P$ and let $\widetilde R$ be the residual scheme to $E$ in $f^{-1}(\Delta_P)$. It is the zero scheme of a section of $f^*N_{\Delta_P}(-E)$, of rank four on a sixfold, and has dimension two. Fulton's residual intersection theorem \cite[Theorem~9.2]{Fulton} gives
\[
 [\widetilde R]=\sum_{i+j=4}(4H_1)^i(4H_2)^j-\bigl\{c(g^*T_P)\cap s(E,\widetilde X)\bigr\}_2 .
\]
Off $E$, $\widetilde R$ is $B$. On $E=\PP(T_X)$ the residual equations say that $v$ lies in the kernel of the second fundamental form. They define the surface $Z$ of kernel lines over the parabolic surface, of class $c_3(\pi^*\Omega_X(5H)\otimes\OO(1))$. Near a general $A_2$ point the Gauss map is $(t,u,w)\mapsto(t^2,t^3,u,w)$, and $\widetilde R$ has length two along $Z$. So $[\widetilde R]=[\widetilde B]+2[Z]$. The integrals follow from $\int_XH^3=5$, $c(T_X)=1+10H^2-40H^3$, $\zeta=-E|_E=c_1(\OO(1))$ and $\pi_*\zeta^{2},\dots,\pi_*\zeta^{5}=1,0,-10H^2,40H^3$; they also give $\int_{\widetilde B}H_1H_2=\int_{\widetilde B}H_2^2=6150$, since $4H_1=4H_2$ on $\widetilde B$.

On $\widetilde X$, $c(L^{[2]})=(1+5H_1)(1+5H_2-E)$. On $\widetilde B$ the evaluation of $g^*\mathcal H$ at the length-two subscheme is onto, since linear forms separate length-two subschemes of $\PP^3$. So $(L^{[2]})^\vee\subset g^*\Omega_P$ is a subbundle agreeing with $\langle\ev_{x_1},\ev_{x_2}\rangle$ off $E$, and $\widetilde B\to S_2$ lifts to $\widehat S_2$ with degree two and with quotient the pullback of $\widehat\Omega$. On $\widetilde B$,
\[
 c_2\bigl(g^*\Omega_P-(L^{[2]})^\vee\bigr)=\Bigl[\frac{(1-4H)^5}{(1-5H_1)(1-5H_2+E)}\Bigr]_2=35H^2+5H\cdot E+E^2 .\qedhere
\]
\end{proof}

\begin{remark}\label{rem:q2naive}
The naive excess bundle $g^*\Omega_P/(\OO(-5H_1)\oplus\OO(-5H_2))$ would give $\frac12\cdot35\cdot6150=107\,625$. The difference $2025=\frac12(5\cdot1500-3450)$ comes from the curve $\widetilde B\cap E$, where the two nodes collide in an $A_3$ point. The $A_3$ curve of $X$ has degree $1500$, which also follows from the cubic form on the kernel line. Theorem~\ref{thm:q2e0} and Proposition~\ref{prop:q2global} together give $\int_P(\frac12(M^2-3M)+s)\,de=109\,650$ without the incidence degrees of Part~II.
\end{remark}

\subsection{The period series}\label{sec:periodseries}
\begin{proposition}[The conic coefficient]\label{prop:coniccoef}
$[q^{12/5}e_{\pm2}]\NN_X=-2\cdot609\,250=-1\,218\,500$.
\end{proposition}
\begin{proof}
By Proposition~\ref{prop:smallnorm}(3) the Hodge classes of this charge are, up to sign and multiples of $h$, the classes $D+e$ for the $609\,250$ smooth rigid conics $D$ of $X$ \cite{Katz}. Fix $D$ and its pencil $B_D$, with its six odd and $308$ even nodal members (Proposition~\ref{prop:general-conic-pencils}). Near a smooth member the Hodge locus of $D$ is the reduced pencil, by the argument of Proposition~\ref{prop:conic-Hodge}. Near an even member it is the reduced pencil (Proposition~\ref{prop:conic-Hodge}(2)). Near an odd member the classes $D$ and $D+\delta$ have the smooth branches $S_0$ and $\iota(S_0)$, which map isomorphically onto $B_D$ (Proposition~\ref{prop:conic-Hodge}(1) and Theorem~\ref{thm:cosets}, Step~1, with $r=1$). Along these curves the Hodge section has constant rank three, so the excess bundle is $\pi^*\Omega_{B_D}$. Counting sheets as in Proposition~\ref{prop:norm4nash}, each conic contributes $\int_{B_D}c_1(\Omega_{B_D})=-2$ in each of the two charges.
\end{proof}

\begin{theorem}[The period series]\label{thm:periodseries}
For a general quintic threefold, $\NN_X=\eta^{55}Z^{\mathrm{GSY}}$.
\end{theorem}
\begin{proof}
By Part~II, Propositions~14.2 and~7.2, $f=\eta^{-55}\NN_X$ satisfies the transformation laws (7.4)--(7.5) of Part~II, and it has no terms below the exponents $s_\mu$, since $\NN_X$ is holomorphic at the cusp. So $f$ lies in the nine-dimensional space of Part~II, Theorem~15.3, on which the coefficients $c_I$, $I\in I_0\cup I_1$, are coordinates. Write $\eta^{55}=q^{55/24}(1-55q+1430q^2-\cdots)$. Holomorphy of $\NN_X$ gives $c_{1,0}=c_{2,0}=0$. Proposition~\ref{prop:smallnorm}(2) gives $[q^{3/5}e_1]\NN_X=[q^{2/5}e_2]\NN_X=[q^{7/5}e_2]\NN_X=0$, hence $c_{1,1}=c_{2,1}=c_{2,2}=0$. By Part~II, Proposition~14.1, Corollary~\ref{cor:neutral-root-coefficient}, Proposition~\ref{prop:coniccoef} and Theorem~\ref{thm:q2e0},
\begin{gather*}
 c_{0,0}=5,\qquad c_{0,1}=-1075+275=-800,\qquad c_{2,3}=-1\,218\,500,\\
 c_{0,2}=109\,650-44\,000-7\,150=58\,500 .
\end{gather*}
Part~II, (15.1), gives $c_{0,2}=-1255c_{0,0}-129c_{0,1}+\frac15(119c_{1,2}+c_{2,3})$, so $119\,c_{1,2}=1\,026\,375$ and $c_{1,2}=8625$. Thus $f$ has the four degrees $(5,-800,8625,-1\,218\,500)$ and the five vanishings of $F^{\mathrm{DT}}$. By the uniqueness in Part~II, Theorem~15.3, $f=F^{\mathrm{DT}}=Z^{\mathrm{GSY}}$.
\end{proof}

\begin{corollary}\label{cor:periodseries}
\begin{enumerate}
\item $h^{\mathrm{DT}}_1=Z^{\mathrm{GSY}}$ if and only if the period identity \eqref{eq:period} holds.
\item $[q^{8/5}e_{\pm1}]\NN_X=8625=3\cdot2875$. So the period contributions of the planes $\Pi_\ell$, including their special points, add up to $e(\PP^2)=3$ for each line.
\item All coefficients of $\NN_X$ are those of $\eta^{55}Z^{\mathrm{GSY}}$, for example $[q^3e_0]\NN_X=1\,339\,300$, $[q^{13/5}e_{\pm1}]\NN_X=-1\,612\,875$ and $[q^{17/5}e_{\pm2}]\NN_X=508\,986\,750$.
\end{enumerate}
\end{corollary}
\begin{proof}
Part~(1) follows from Theorem~\ref{thm:periodseries}. In~(2) the coefficient is $c_{1,2}-55c_{1,1}+1430c_{1,0}$. Part~(3) is a computation (Appendix~\ref{app:code}); the expansion of $\eta^{-55}\NN_X=Z^{\mathrm{GSY}}$ agrees with that of \cite[Appendix~C]{AGMP}.
\end{proof}

\begin{remark}[An independent coefficient]\label{rem:q175}
The coefficient $508\,986\,750$ at $q^{17/5}e_2$ was not used in the proof, and a direct count agrees with it. Assume, besides Lemma~\ref{lem:genposition}, three further general-position properties, which follow from similar dimension counts: no line meets a conic; the sections containing two lines, or a twisted cubic, are smooth; and no line passes through an $A_3$, $A_4$ or $D_4$ point. Then here $\chi(c)=1$, and the argument of Proposition~\ref{prop:smallnorm} leaves three kinds of classes:
\begin{itemize}
\item $h-C$ for the $317\,206\,375$ twisted cubics $C$, each contributing $1$ (Part~II, Proposition~14.3);
\item $D\pm\delta$ for the even nodal members of each conic pencil, contributing $308$ per conic by Theorem~\ref{thm:cosets}(3);
\item $\ell_1+\ell_2$ for the $\binom{2875}2=4\,131\,375$ pairs of lines. The containing section is smooth, $h^1(\OO(\ell_1+\ell_2))=0$, and the planes $\Pi_{\ell_1}$, $\Pi_{\ell_2}$ meet transversally there, so each pair contributes $1$.
\end{itemize}
The sum is $317\,206\,375+308\cdot609\,250+4\,131\,375=508\,986\,750$.
\end{remark}

\section{The period side at higher ADE points}\label{sec:periodADE}
Theorem~\ref{thm:q2e0} treats the vectors of norm four in the vanishing lattices. This section treats all vectors of the vanishing lattices at once. The period side of the local series at a singular point of type $Y\in\{A_1,A_2,A_3,A_4,D_4\}$ is a combination of local Euler obstructions of the strata of the versal base and of $j$-multiplicities of the leading-term ideals of Lemma~\ref{lem:leadingterms}. The result rests on one hypothesis on the Hodge loci (Hypothesis~\ref{hyp:D}), which we prove for multiples of roots and of norm-four vectors and over the open strata.

\subsection{Leading-term ideals and \texorpdfstring{$j$}{j}-multiplicities}\label{sec:jmult}
Let $Y$ be an irreducible root system of rank $\mu\le4$ of type $A$ or $D$, with Cartan algebra $\mathfrak h_Y$, Weyl group $W_Y$ and root lattice $\Lambda_Y$, normalized by $|\delta|^2=2$ for roots. Let $q_1,\dots,q_\mu$ be basic invariants of degrees $d_1\le\dots\le d_\mu$, and put $a_k=d_k-1$. For $v\in\Lambda_Y$ let
\[
 J_v=(\partial_vq_1,\dots,\partial_vq_\mu)\subset\CC[\mathfrak h_Y],
\]
generated by forms of degrees $a_1,\dots,a_\mu$. Lemma~\ref{lem:leadingterms} and its proof hold for every simple singularity, in particular for $A_1$ and $A_2$: the leading terms of the Hodge section $\sigma_v$ on the Weyl cover generate $J_v$, which does not depend on the choice of basic invariants. The strata of the versal base $B_Y=\mathfrak h_Y/W_Y$ correspond to the $W_Y$-conjugacy classes of parabolic subsystems. We write $S_{Y'}$ for a stratum of type $Y'$ and $\overline S_{Y'}$ for its closure, which has codimension $\rk Y'$.

\begin{definition}\label{def:jmult}
The $j$-multiplicity of $v\in\Lambda_Y$ is the $j$-multiplicity of $J_v$ at the origin in the sense of Achilles and Manaresi \cite{AM,NU},
\[
 j_Y(v)=(\mu-1)!\lim_{n\to\infty}\frac{\length H^0_\fm(J_v^n/J_v^{n+1})}{n^{\mu-1}} .
\]
For a parabolic subsystem $\Phi'$ of type $Y'=Y_1+\dots+Y_s$ and $v=v_1+\dots+v_s$ in $\ZZ\Phi'$ put $j_{\Phi'}(v)=\prod_ij_{Y_i}(v_i)$.
\end{definition}

The $j$-multiplicity is the multiplicity of the components of the normal cone of $Z(J_v)$ that lie over the origin and have dimension $\mu$ \cite{AM}. So it is multiplicative over products of germs, as in the definition, and $j_Y(v)=0$ unless $J_v$ has maximal analytic spread. If $J_v$ is $\fm$-primary, then $j_Y(v)=e(J_v)=\prod_ka_k$. This is the case exactly when $v$ lies in no proper parabolic sublattice; we then call $v$ \emph{$Y$-generic}. For each type $Y'$ put
\[
 \widetilde M_{Y'}(q)=\frac1{|W_{Y'}|}\sum_{0\ne v\in\Lambda_{Y'}}j_{Y'}(v)\,q^{|v|^2/2}
\]
for $Y'$ irreducible, extended multiplicatively to products, with $\widetilde M_\varnothing=1$. Thus $\widetilde M_{A_1}=\sum_{j\ge1}q^{j^2}$.

Near a point $\tilde y\in\widetilde P$ over a section $T$ we use, as in the proof of Proposition~\ref{prop:rootstrata}, the Weyl cover $\prod_i\mathfrak h_i\times\CC^{4-\mu}$ of the versal base $\prod_iB_{Y_i}\times\CC^{4-\mu}$, where $Y_i$ are the types of the singular points of $T$. For a parabolic subsystem $\Phi'\subset R_T$ with parabolic subgroup $W'$, the subspace $\mathfrak h^{W'}\times\CC^{4-\mu}$ is a branch of the preimage of the closure of the stratum of type $Y'$, and the classes of $\ZZ\Phi'$ are its vanishing classes.

\begin{hypothesis}[D]\label{hyp:D}
Let $\tilde y\in\widetilde P$ lie over $T\in P$, and let $v$ be a nonzero class of the vanishing lattice $R_T$. Near $\tilde y$ the distinguished varieties of the zero scheme of $\sigma_v$ \cite[Section~6.1]{Fulton} are the branches $\mathfrak h^{W'}\times\CC^{4-\mu}$ over the parabolic subsystems $\Phi'$ with $v\in\ZZ\Phi'$ and $j_{\Phi'}(v)\ne0$. The one attached to $\Phi'$ has multiplicity $j_{\Phi'}(v)$, and its excess bundle is the pullback of the Nash cotangent bundle of $\overline S_{Y'}$, where $Y'$ is the type of $\Phi'$.
\end{hypothesis}

\begin{proposition}\label{prop:Dproved}
Hypothesis~\ref{hyp:D} holds for all nonzero multiples of roots and of vectors of norm four. Near a point over a general section $T'$ of a stratum $S_{Y'}$ it holds for every $Y'$-generic vector $v$: the zero scheme of $\sigma_v$ is the product of $\Spec\CC[\mathfrak h_{Y'}]/J_v$, of length $\prod_ka_k(Y')$, with the germ of $S_{Y'}$. It is a complete intersection, and its excess bundle is $\Omega_{S_{Y'}}$.
\end{proposition}
\begin{proof}
Since $\sigma_v$ is linear in $v$, multiples of $v$ have the same zero scheme and $J_{mv}=J_v$. For roots the assertion is Proposition~\ref{prop:rootstrata} with Remark~\ref{rem:nash}: the only parabolic subsystem $\Phi'\ni\delta$ with $j_{\Phi'}(\delta)\ne0$ is $\{\pm\delta\}$, since $J_\delta$ is principal for every larger irreducible $\Phi'$. For norm four it is Propositions~\ref{prop:norm4local} and~\ref{prop:norm4nash}; here $j_{\Phi'}(v)=0$ for every irreducible $\Phi'$ of rank at least two, because $J_v$ is generated by two elements (Lemma~\ref{lem:normfourideals}).

Let $Y'$ be irreducible and $v$ $Y'$-generic. Write $\sigma_v=\sum_j\sigma^j_vd\lambda_j+\sum_k\sigma^{u_k}_vdu_k$ as in Section~\ref{sec:norm4loci}. By Lemma~\ref{lem:leadingterms} the leading forms of the $\sigma^j_v$ generate the $\fm$-primary ideal $J_v$, so they form a regular sequence. Hence $K=(\sigma^1_v,\dots,\sigma^\mu_v)$ has leading-form ideal $J_v$, and $Z(K)$ is a complete intersection, finite and flat of degree $\prod_ka_k$ over the $u$-space. Let $s=\sum_k(a_k-1)$ be the socle degree of $\CC[\mathfrak h]/J_v$, so that every form of degree $N>s$ lies in $J_v$. Dividing by the $\sigma^j_v$ degree by degree shows that every power series of $t$-order larger than $s$ lies in $K+(t)^{N}$ for every $N$, hence in $K$ by Krull's intersection theorem. By Lemma~\ref{lem:leadingterms}, $\sigma^{u_k}_v$ has $t$-order at least $\mathsf h+1$. For $A_1,A_2,A_3$, the only irreducible types with $u$-coordinates, $s=0,1,3$ and $\mathsf h=2,3,4$, so $\mathsf h+1>s$ and $\sigma^{u_k}_v\in K$. The excess bundle is spanned by the $du_k$, that is, it is $\Omega_{S_{Y'}}$.

Let $Y'=Y_1+Y_2$, with singular points $p_1\ne p_2$, and $v=v_1+v_2$. Then $\sigma_v=d\Pi_{v_1}+d\Pi_{v_2}$, where $\Pi_{v_i}$ is the chain integral at $p_i$ (proof of Proposition~\ref{prop:rootstrata}). Let $A$ and $B$ be the ideals generated by the derivatives of $\Pi_{v_1}$ in the parameters $\lambda^{(1)}$ of $p_1$, resp.\ of $\Pi_{v_2}$ in $\lambda^{(2)}$. For $p_2$ the parameters $\lambda^{(1)}$ are among the remaining coordinates, so the derivatives of $\Pi_{v_2}$ in $\lambda^{(1)}$ and $u$ have $t_2$-order at least $\mathsf h_2+1$. By the irreducible case they lie in $B$, with coefficients of positive $t_2$-order, since the generators of $B$ have $t_2$-order at most $\mathsf h_2-1$. The same holds with $1$ and $2$ exchanged. So the components of $\sigma_v$ along $d\lambda^{(1)}$ and $d\lambda^{(2)}$ arise from the generators of $A+B$ by a matrix congruent to the identity modulo the maximal ideal, and all components of $\sigma_v$ together generate $A+B$. The leading forms of its generators are those of $J_{v_1}$ and $J_{v_2}$, in separate variables, and the argument above applies. Products of three or four factors are treated in the same way.
\end{proof}

The content of Hypothesis~\ref{hyp:D} beyond Proposition~\ref{prop:Dproved} is twofold. The higher-order terms of $\sigma_v$ must not change the distinguished varieties given by the leading-term ideals, and over the boundary of each stratum the excess bundle must be the Nash bundle, as Proposition~\ref{prop:norm4nash} shows for the two-node surface.

\begin{theorem}[The period side at ADE points]\label{thm:periodlocal}
Assume Hypothesis~\ref{hyp:D}. For each type $Y$ put
\[
 \theta^{\mathrm{per}}_Y(q)=\sum_{Y'}(-1)^{\rk Y'}\operatorname{Eu}_{\overline S_{Y'}}(0)\,\widetilde M_{Y'}(q),
\]
the sum over the strata of $B_Y$, including the open stratum. Let $\NN^{\mathrm{van}}_X$ be the sum of the constant term of $\NN_X$ and of the contributions of the vanishing-lattice classes, normalized as in Proposition~\ref{prop:norm4nash}. Then
\[
 \NN^{\mathrm{van}}_X=\int_P\prod_{p\in\operatorname{Sing}T}\theta^{\mathrm{per}}_{Y_p}(q)\,de(T),
\]
where $Y_p$ is the type of $p$ and the integral is with respect to the Euler characteristic.
\end{theorem}
\begin{proof}
By Fulton's canonical decomposition \cite[Sections~6.1 and~14.1]{Fulton}, the localized top Chern class of $\sigma_v$ is the sum of the contributions of its distinguished varieties. By Hypothesis~\ref{hyp:D} the one over $\overline S_{Y'}$ contributes $j_{\Phi'}(v)$ times the top Chern class of the pulled-back Nash cotangent bundle. Over a general point of $S_{Y'}$ the cover $\widetilde P\to P$ is the Weyl cover $\mathfrak h_{Y'}\times\CC^{4-\rk Y'}\to B_{Y'}\times\CC^{4-\rk Y'}$ up to an unramified factor, so it has $d/|W_{Y'}|$ points there. Each carries every $v\in\Lambda_{Y'}$, and the branch attached to the full subsystem maps isomorphically to $S_{Y'}$. As in the proof of Proposition~\ref{prop:norm4nash}, by MacPherson and Gonzalez-Sprinberg \cite{MacPherson,GonzalezSprinberg} the normalized contribution of $\overline S_{Y'}$ in charge $q^n$ is
\[
 [q^n]\widetilde M_{Y'}\cdot(-1)^{\dim S_{Y'}}\int_{\overline S_{Y'}}\operatorname{Eu}_{\overline S_{Y'}}\,de .
\]
Here $(-1)^{\dim S_{Y'}}=(-1)^{\rk Y'}$, the open stratum gives the constant term $\int_Pde=5$, and the Euler obstruction of a closure at $T$ is the sum of those of its local branches. Near $T$ the base is the product of the versal bases of the singular points with a disc, its strata are products, and $\operatorname{Eu}$ and $\widetilde M$ are multiplicative. Summing over the strata gives the formula.
\end{proof}

\subsection{Euler obstructions of the strata}\label{sec:eustrata}
\begin{lemma}\label{lem:EuDelta}
For $Y\in\{A_1,A_2,A_3,A_4,D_4\}$, $\operatorname{Eu}_{\Delta_Y}(0)=\mu(Y)$.
\end{lemma}
\begin{proof}
For $A_1,A_2,A_3$ this is Lemma~\ref{lem:swallowtail}; the following argument covers all cases with $\mu\ge2$. Use the normal forms $g=x^{n+1}+y^2$ for $A_n$ and $g=x^2y-y^3$ for $D_4$, and the versal families $g_\lambda(x,y)+w^2$ with $g_\lambda=g+\sum_i\lambda_im_i$, where the monomials $m_i$ are $1,x,\dots,x^{n-1}$, resp.\ $1,x,y,y^2$. The critical space $C=\{(\lambda,x,y):g_\lambda=\partial_xg_\lambda=\partial_yg_\lambda=0\}$ is smooth of dimension $\mu-1$: the equations solve for $\lambda_0,\lambda_1$ and $y=0$ in type $A$, and for $\lambda_0,\lambda_1,\lambda_2$ in type $D_4$. The map $C\to\Delta$ is finite and birational, and $(\lambda,x,y)\mapsto[m_i(x,y)]$ lifts it to the Nash blowup, since the tangent hyperplane of $\Delta$ at a nodal member is $\{\dot\lambda:\sum\dot\lambda_im_i(x,y)=0\}$. By the formula of Gonzalez-Sprinberg in Section~\ref{sec:euler} and the birational invariance of Segre classes \cite[Proposition~4.2]{Fulton}, $\operatorname{Eu}_\Delta(0)$ is the degree of the Segre class of the fiber $C_0$ in $C$. In the coordinates $(x,\lambda_2,\dots,\lambda_{n-1})$, resp.\ $(x,y,\lambda_3)$, of $C$, the fiber $C_0$ is defined by the vanishing of the $\lambda_i$ and of $\partial g$, because $g\in(\partial_xg,\partial_yg)$ by the Euler relation. This is a complete intersection of length $\mu$, so $s(C_0,C)=[C_0]$ has degree $\mu$.
\end{proof}

\begin{lemma}\label{lem:EuStrata}
The Euler obstructions $\operatorname{Eu}_{\overline S_{Y'}}(0)$ at the origin of the stratum closures are as follows; at $D_4$ there are three classes of type $2A_1$ and three of type $A_3$.
\begin{center}\small
\begin{tabular}{@{}l|cccccccc@{}}
\toprule
$Y$ & $A_1$ & $2A_1$ & $A_2$ & $3A_1$ & $A_1{+}A_2$ & $A_3$ & $A_4$ & $D_4$\\ \midrule
$A_2$ & $2$ & & $1$ & & & & & \\
$A_3$ & $3$ & $1$ & $2$ & & & $1$ & & \\
$A_4$ & $4$ & $3$ & $3$ & & $2$ & $2$ & $1$ & \\
$D_4$ & $4$ & $1,1,1$ & $3$ & $1$ & & $1,1,1$ & & $1$\\ \bottomrule
\end{tabular}
\end{center}
\end{lemma}
\begin{proof}
The strata of type $A_1$ are Lemma~\ref{lem:EuDelta}. Those of type $2A_1$ are Lemmas~\ref{lem:S2A4} and~\ref{lem:S2D4} and, for $A_3$, the proof of Proposition~\ref{prop:EuS2}. The Euler obstruction of a curve is its multiplicity. The closure of the $A_2$ stratum of $A_3$ is the image of $r\mapsto(z-r)^3(z+3r)$, with coefficients $(-6r^2,8r^3,-3r^4)$, so it has multiplicity two. For $A_4$ the curves of types $A_3$ and $A_1{+}A_2$ are the images of $a\mapsto(z-a)^4(z+4a)$ and $c\mapsto(z-3c)^2(z+2c)^3$. These maps are injective, with second elementary symmetric functions $-10a^2$ and $-15c^2$, so the curves have multiplicity two. For $D_4$ take the invariants $(\sum t_i^2,\sum t_i^4,t_1t_2t_3t_4,\sum t_i^6)$. Up to $W$ the fixed lines of the parabolic subsystems of types $3A_1$ and $A_3$ are spanned by $(1,1,0,0)$, $(1,1,1,1)$, $(1,1,1,-1)$ and $(0,0,0,1)$. On each of them all four invariants are even functions with $\sum t_i^2\ne0$, so the image curves are smooth.

The two surfaces use the formula of Brasselet, L\^e and Seade \cite{BLS}, as in Lemmas~\ref{lem:S2A4} and~\ref{lem:S2D4}, with a slice by the coordinate of smallest weight. For $A_4$ the closure of the $A_2$ stratum is the image of $(a,c)\mapsto(z-a)^3(z^2+3az+c)$, which is injective because the triple root is determined. Its slice $\lambda_3=c-6a^2=1$ is the $a$-line. On it the quadratic factor has a double root when $15a^2+4=0$, of type $A_1{+}A_2$, where the surface is smooth by versality, and a root $a$ when $10a^2+1=0$, of type $A_3$, where the surface is $\overline S_{A_2}(A_3)\times\CC$ with Euler obstruction $2$. Hence $\operatorname{Eu}=(1-2-2)+2\cdot1+2\cdot2=3$. The limiting tangent planes contain the limit $\partial_{\lambda_3}$ of the direction $\partial_c$, whose coefficients are $(1,-3a,3a^2,-a^3)$, so $d\lambda_3$ is not a limiting conormal. For $D_4$ the plane $\{(a,a,a,b)\}$ of type $A_2$ maps two-to-one, by $\pm1$, onto the closure of the $A_2$ stratum. The slice $3a^2+b^2=1$ modulo $\pm1$ has Euler characteristic $0$. It meets the three $A_3$ curves once each, at $a=0$, $b=a$ and $b=-a$, where the surface is $\overline S_{A_2}(A_3)\times\CC$. Hence $\operatorname{Eu}=(0-3)+3\cdot2=3$. The tangent directions $\partial_b$ and the Euler field have nonzero limits of $dq_1$, so $dq_1$ is not a limiting conormal.
\end{proof}

\subsection{The local period series}\label{sec:jvalues}
We computed $j_Y(v)$ for all $W_Y$-orbits with $|v|^2/2\le20$ by the residual formula
\[
 j_Y(v)=a_\mu\cdot\deg C'_v ,
\]
where $C'_v$ is the cone defined by $(\partial_vq_1,\dots,\partial_vq_{\mu-1}):(\partial_vq_\mu)^\infty$. This is the length formula of Achilles--Manaresi and Nishida--Ulrich \cite{AM,NU}, applied to the given generators instead of general elements of $J_v$. The arithmetic is exact modulo a large prime, and two independent coordinate changes give the same values. For the four vectors $(2,1,-2,-1)$, $(1,1,-1,-1)$, $(1,1,1,-3)$ and $(1,2,-3,0)$ of $A_3$ we also computed $\length H^0_\fm(J_v^n/J_v^{n+1})$ for $n\le5$ directly. Its second differences are constant, equal to $3,0,6,0$, in agreement with the residual formula. Up to $W_Y$ and sign, the values in this range are as follows.
\begin{itemize}
\item $A_2$: $j=2$ on generic vectors, and $j=0$ on multiples of roots;
\item $A_3$: $j=6$ on generic vectors; $j=3$ on $a\delta+b\delta'$ with $\delta\perp\delta'$ roots, $a,b\ne0$ and $a\ne\pm b$; $j=0$ on all other vectors;
\item $A_4$: $j=24$ on generic vectors, and $j\in\{0,8,16\}$ on the others; for example $j=8$ on $(2,1,1,-1,-3)$ and $(2,2,-1,-1,-2)$, $j=16$ on $(3,2,-1,-1,-3)$, and $j=0$ on $(2,1,-1,-1,-1)$;
\item $D_4$: $j=45$ on generic vectors, the shortest of which have $|v|^2/2=39$, for example $(2,3,4,7)$. Through $|v|^2/2=20$ the values are $0,5,10,15,30$: for example $j=5$ on $(3,2,1,0)$, $j=10$ on $(4,1,1,0)$ and $(3,2,2,1)$, $j=15$ on $(4,3,2,1)$, $j=30$ on $(3,3,3,1)$ and $(5,1,1,1)$, and $j=0$ on $(2,1,1,0)$.
\end{itemize}
In particular all contributions of $\widetilde M_{D_4}$ through $q^{20}$ come from vectors in proper parabolic sublattices, that is, from embedded distinguished varieties.

\begin{remark}[Why $j=3$ at $A_3$]\label{rem:jthree}
For $v=2(e_1-e_3)+(e_2-e_4)$ the leading forms are $\sum_iv_it_i^k$, $k=1,2,3$. The first two cut out two lines. One is the fixed line $L$ of the $2A_1$ subsystem, which lies in $Z(J_v)$. On the other, $L'$, the cubic has a zero of order three at the origin, so $j=3$. For $a=\pm b$ both lines lie in $Z(J_v)$ and $j=0$.
\end{remark}

Table~\ref{tab:theta} lists $\theta^{\mathrm{per}}_Y$ through $q^{20}$. All coefficients are integers. For $A_1$ and $A_2$ there are closed forms
\[
 \theta^{\mathrm{per}}_{A_1}=1-\sum_{j\ge1}q^{j^2},\qquad
 \theta^{\mathrm{per}}_{A_2}=\tfrac13\bigl(2+\vartheta_{A_2}(q)\bigr)-4\sum_{j\ge1}q^{j^2},
\]
where $\vartheta_{A_2}=\sum_{v\in\Lambda_{A_2}}q^{|v|^2/2}$. By Theorem~\ref{thm:bw-AN-indices} and Corollary~\ref{cor:bw-AN-values} the rows $A_1,\dots,A_4$ are the series $\theta^{\mathrm{Lag}}_{A_{N-1}}=\frac1{N+1}[t^N]\exp\bigl((N+1)\sum_k(-1)^{k-1}\vartheta_{A_{k-1}}t^k/k\bigr)$, in all orders and without Hypothesis~\ref{hyp:D}; the row $D_4$ is likewise unconditional by Theorem~\ref{thm:r26-D4-period}.

\begin{table}[ht]
\centering\footnotesize
\setlength{\tabcolsep}{3.4pt}
\begin{tabular}{@{}l|rrrrrrrrrrr@{}}
\toprule
$n$ & 0&1&2&3&4&5&6&7&8&9&10\\ \midrule
$A_1$ & 1&$-1$&0&0&$-1$&0&0&0&0&$-1$&0\\
$A_2$ & 1&$-2$&0&2&$-2$&0&0&4&0&$-2$&0\\
$A_3$ & 1&$-3$&1&4&$-3$&$-1$&$-2$&8&1&$-9$&$-1$\\
$A_4$ & 1&$-4$&3&6&$-8$&0&$-4$&12&3&$-16$&2\\
$D_4$ & 1&$-4$&3&5&$-4$&$-3$&$-9$&17&3&$-10$&$-3$\\ \midrule
$n$ & 11&12&13&14&15&16&17&18&19&20&\\ \midrule
$A_1$ & 0&0&0&0&0&$-1$&0&0&0&0&\\
$A_2$ & 0&2&4&0&0&$-2$&0&0&4&0&\\
$A_3$ & $-6$&4&7&0&$-12$&$-3$&$-7$&$-5$&2&$-1$&\\
$A_4$ & $-12$&18&24&0&$-20$&0&12&3&20&24&\\
$D_4$ & $-6$&5&14&24&9&$-4$&$-9$&$-3$&11&$-3$&\\ \bottomrule
\end{tabular}
\caption{The period-side local series $\theta^{\mathrm{per}}_Y$: coefficient of $q^n$.}\label{tab:theta}
\end{table}

Let $D^{(Y)}_k$ and $E^{(Y)}_k$ be defined as in \eqref{eq:DE}, with $S_0$ the surface singularity of type $Y$, so that $D^{(A_{N-1})}=D^{(N)}$. Put
\begin{gather*}
 \theta^{\mathrm{sh}}_Y=\prod_{m\ge1}(1-q^m)^{\mu+1}D^{(Y)}(q),\\
 \theta^{\mathrm{top}}_Y=\prod_{m\ge1}(1-q^m)^{\mu+1}E^{(Y)}(q)=\sum_{v\in\Lambda_Y}\zeta^{\operatorname{ht}(v)}q^{|v|^2/2},
\end{gather*}
with $\zeta=e^{2\pi i/(\mathsf h+1)}$ and $\operatorname{ht}$ the height. The last equality is \eqref{eq:GNS} in type $A$ and the theorem of Gyenge, N\'emethi and Szendr\H oi and of Nakajima in type $D$ \cite{GNS,Nakajima}.

\begin{proposition}\label{prop:compare}
\begin{enumerate}
\item $\theta^{\mathrm{per}}_{A_1}=\theta^{\mathrm{sh}}_{A_1}$ in all orders (Theorem~\ref{conj:node}).
\item With the values of Proposition~\ref{prop:A2A3}, $\theta^{\mathrm{per}}_{A_2}=\theta^{\mathrm{sh}}_{A_2}$ through $q^{13}$ and $\theta^{\mathrm{per}}_{A_3}=\theta^{\mathrm{sh}}_{A_3}$ through $q^{11}$. At $A_2$ this includes the coefficients $4$ at $q^{12}$, from the Igusa points, and $8$ at $q^{13}$, from the Igusa points and the points of excess twenty, relative to $\theta^{\mathrm{top}}_{A_2}$. At $A_3$ the coefficients at $q^5$ and $q^{10}$ require the vectors with $j=3$; without them $\theta^{\mathrm{per}}_{A_3}$ would be larger by $3$ there.
\item $\theta^{\mathrm{per}}_Y=\theta^{\mathrm{top}}_Y$ through $q^8,q^{11},q^{12},q^{14},q^{12}$ for $Y=A_1,A_2,A_3,A_4,D_4$, and
\begin{align*}
 \theta^{\mathrm{per}}_{A_3}-\theta^{\mathrm{top}}_{A_3}&=-5q^{13}-10q^{15}-15q^{17}-10q^{18}+20q^{19}+O(q^{21}),\\
 \theta^{\mathrm{per}}_{A_4}-\theta^{\mathrm{top}}_{A_4}&=2q^{15}+16q^{16}+24q^{17}+3q^{18}+4q^{19}+12q^{20}+O(q^{21}),\\
 \theta^{\mathrm{per}}_{D_4}-\theta^{\mathrm{top}}_{D_4}&=7q^{13}+21q^{15}+21q^{17}+28q^{19}+O(q^{21}).
\end{align*}
\end{enumerate}
\end{proposition}
\begin{proof}
Lemmas~\ref{lem:EuDelta} and~\ref{lem:EuStrata}, the values of $j$, and a direct expansion (Appendix~\ref{app:code}).
\end{proof}

So $\theta^{\mathrm{sh}}_Y=\theta^{\mathrm{per}}_Y$ holds through $q^{20}$ if and only if the Behrend-weighted local series takes the values $\prod(1-q^m)^{-\mu-1}\theta^{\mathrm{per}}_Y$. These agree with $E^{(Y)}_k$ for $k\le12$ at $A_3$, $k\le14$ at $A_4$ and $k\le12$ at $D_4$, and then require
\[
 D^{(A_3)}_{13}=719\ne E^{(A_3)}_{13}=724,\quad D^{(A_4)}_{15}=1765\ne1763,\quad D^{(D_4)}_{13}=642\ne635 .
\]
These are direct tests of the local comparison at the isolated sections of types $A_4$ and $D_4$ and along the $A_3$ curve. At $D_4$ every term of $\widetilde M_{D_4}$ through $q^{12}$ comes from an embedded distinguished variety. So the agreement of $\theta^{\mathrm{per}}_{D_4}$ with $\theta^{\mathrm{top}}_{D_4}$ in this range tests that part of Hypothesis~\ref{hyp:D}, if the Behrend weights at $D_4$ points have trivial Euler characteristics in low lengths, as they do at $A_2$ and $A_3$ points in lengths at most eleven.

\subsection{Assembly in the zero coset}\label{sec:assembly}
Let $(\eta^{55}h^{\mathrm{DT}}_1)^{\mathrm{triv}}$ be the contribution to $\eta^{55}h^{\mathrm{DT}}_1$ of the sheaves $i_*I_{Z/T}$ with $T\in P$ and $Z\subset T$ finite, that is, of the sheaves with trivial hull. It lies in the zero coset, as does $\NN^{\mathrm{van}}_X$.

\begin{theorem}\label{thm:assembly}
Assume Hypothesis~\ref{hyp:D}. Then
\[
 (\eta^{55}h^{\mathrm{DT}}_1)^{\mathrm{triv}}-\NN^{\mathrm{van}}_X=\int_P\Bigl(\prod_{p\in\operatorname{Sing}T}\theta^{\mathrm{sh}}_{Y_p}(q)-\prod_{p\in\operatorname{Sing}T}\theta^{\mathrm{per}}_{Y_p}(q)\Bigr)\,de(T).
\]
\end{theorem}
\begin{proof}
The sheaves with trivial hull and $k$ points are the image of $I_k$, which maps injectively to $M$ (Theorem~\ref{thm:tangent}). By Corollaries~\ref{cor:incidence-iso} and~\ref{cor:quintic-incidence-all-lengths}, the Behrend function of $M$ there is $\nu_{I_k}$. Integrate over $P$ fiberwise. For fixed $T$, $\Hilb^k(T)$ is stratified by the distribution of the points between the singular points and the smooth locus, and the Behrend function of $\Hilb^k(X)$ is multiplicative over disjoint supports. At the smooth points of $T$ the subschemes are planar, so $\Hilb^k(X)$ is smooth there (Corollary~\ref{cor:tangent-smooth}). Since $e(T)=55-M(T)$, a section with singular points $p$ contributes $\prod_pD^{(Y_p)}(q)\prod_m(1-q^m)^{-(55-M(T)-s(T))}$, and multiplying by $\prod_m(1-q^m)^{55}$ gives $\prod_p\theta^{\mathrm{sh}}_{Y_p}$. The period side is Theorem~\ref{thm:periodlocal}.
\end{proof}

\begin{corollary}\label{cor:assembly}
Assume Hypothesis~\ref{hyp:D} for the vectors of norm at most $2n$.
\begin{enumerate}
\item For $n=4$, $(\eta^{55}h^{\mathrm{DT}}_1)^{\mathrm{triv}}\equiv\NN^{\mathrm{van}}_X$ modulo $q^5$.
\item For $n=11$, and with the values of Proposition~\ref{prop:A2A3}, the two sides agree modulo $q^{12}$ if and only if
\[
 n_{A_4}\bigl(\theta^{\mathrm{sh}}_{A_4}-\theta^{\mathrm{top}}_{A_4}\bigr)+n_{D_4}\bigl(\theta^{\mathrm{sh}}_{D_4}-\theta^{\mathrm{top}}_{D_4}\bigr)\equiv0\pmod{q^{12}},
\]
where $n_{A_4},n_{D_4}$ are the numbers of sections with a singular point of type $A_4$, resp.\ $D_4$. In particular they agree if the Behrend weights on the punctual Hilbert schemes of $A_4$ and $D_4$ points have trivial Euler characteristics in lengths at most $11$, that is, $D^{(Y)}_k=E^{(Y)}_k$ for $k\le11$.
\end{enumerate}
\end{corollary}
\begin{proof}
(1) For $k\le3$, $\Hilb^k(\CC^3)$ is smooth. For $k=4$ its only singular points are the fat points $\Spec\OO/\fm^2$, which are torus-fixed with tangent space of dimension $18$, so $\nu=1$ there by \cite{BF08}, as at the smooth points. Hence $\theta^{\mathrm{sh}}_Y\equiv\theta^{\mathrm{top}}_Y$ modulo $q^5$ for every $Y$, and Proposition~\ref{prop:compare}(3) gives $\theta^{\mathrm{per}}_Y\equiv\theta^{\mathrm{top}}_Y$ there. (2) By Proposition~\ref{prop:compare}, modulo $q^{12}$ the local series agree at $A_1,A_2,A_3$, and $\theta^{\mathrm{per}}=\theta^{\mathrm{top}}$ at $A_4$ and $D_4$. The sections with an $A_4$ or $D_4$ point are finitely many, and these points are their only singular points.
\end{proof}

\begin{remark}\label{rem:outside}
The zero coset also contains classes outside the vanishing lattices, for example $\pm(\ell_1-\ell_2)$ for two disjoint lines in one section, which first occur at $q^3$, and sheaves with nontrivial hull. Where their Hodge loci stay among smooth sections, Theorem~\ref{thm:smooth-sections} matches them with the sheaves of the corresponding hulls. A complete comparison at $q^3e_0$, where $[q^3e_0]\NN_X=1\,339\,300$, also needs the Euler characteristics of all multitype strata of $\Delta$.
\end{remark}

\section{A structural reduction: the Behrend-weighted McKay correspondence}\label{sec:bwmc}
Both sides of the period identity are Euler integrals over $P$ of constructible functions, and the two functions agree off the discriminant. On the sheaf side the function is the pushforward of the Behrend function along the support map. On the period side it is the function whose characteristic cycle is the conic limit of the Lagrangian cycles traced out by the Hodge sections. This formulation avoids identifying the excess bundles of Hypothesis~\ref{hyp:D}. We prove that the period identity follows from the pointwise Behrend-weighted McKay correspondence of Conjecture~\ref{conj:bwmc}, and we prove that correspondence for every hull in every length at type $A$ supports (Theorem~\ref{r27:all-A-hulls}). The argument combines the Artinian support theorem, smooth MCM approximation, an exact punctured determinant and Picard calculation, and finite generating families. It permits non-free hulls and singular or non-versal Hodge loci. For a very general quintic, the generic class-group results of Section~\ref{sec:bw-generic} leave only the integral local $D_4$ identity as a sufficient remaining input. Its period side and its all-degree congruence modulo seven are proved below, and Section~\ref{sec:D4} proves the identity itself.

\subsection{Characteristic cycles}\label{sec:bw-cc}
Let $V$ be a complex manifold of dimension $n$. Constructible functions on $V$, with values in $\ZZ$, $\QQ$, or coefficientwise in a ring of formal $q$-series, have as a basis the local Euler obstructions $\operatorname{Eu}_{\bar S}$ of the closed irreducible analytic subsets $\bar S\subset V$. Conic Lagrangian cycles in $T^*V$ have as a basis the conormal varieties $T^*_{\bar S}V$, the closures of the conormal bundles of the smooth loci. We normalize the characteristic cycle by
\[
 \operatorname{CC}(\operatorname{Eu}_{\bar S})=(-1)^{\dim S}\,[T^*_{\bar S}V].
\]
Then $\operatorname{CC}$ is an isomorphism of groups, it is local on $V$, and it is compatible with proper pushforward: for a proper map $f:V\to V'$ we have $\operatorname{CC}(f_*\varphi)=f_\pi f_d^{\,!}\operatorname{CC}(\varphi)$, where $f_d:V\times_{V'}T^*V'\to T^*V$ and $f_\pi:V\times_{V'}T^*V'\to T^*V'$ are the natural maps \cite[Chapter~IX]{KS}, \cite{Ginzburg}. For compact $V$ the global index formula reads
\begin{equation}\label{eq:bw-index}
 \int_V\varphi\,de=\operatorname{CC}(\varphi)\cdot[T^*_VV],
\end{equation}
the intersection number with the zero section \cite[Chapter~IX]{KS}. With our normalization it says $[T^*_{\bar S}V]\cdot[T^*_VV]=(-1)^{\dim S}\int_{\bar S}\operatorname{Eu}_{\bar S}\,de$; for $\bar S=V$ this is $c_n(\Omega_V)=(-1)^n\chi(V)$.

\begin{lemma}[Behrend]\label{lem:bw-behrend}
Let $g$ be a holomorphic function on $V$, and let $\Gamma_{dg}\subset T^*V$ be the graph of $dg$. As $t\to\infty$ the cycles $t\cdot[\Gamma_{dg}]$ converge to the normal cone $C_g$ of $\Crit g$, embedded in $T^*V$ by $dg$. This cone is conic Lagrangian, and
\[
 \operatorname{CC}(\nu_{\Crit g})=[C_g].
\]
\end{lemma}
\begin{proof}
The normal cone of the zero scheme of a section of a vector bundle is the limit of the graphs of the multiples $t$ times the section, by deformation to the normal cone \cite[Chapter~5 and Section~14.1]{Fulton}. Since $\Gamma_{dg}$ is Lagrangian, so is the limit, and it is conic; hence $C_g=\sum_in_i[T^*_{Z_i}V]$. Behrend shows that $\nu_{\Crit g}=\sum_i(-1)^{\dim Z_i}n_i\operatorname{Eu}_{Z_i}$ \cite[Section~4]{Behrend27}. With our normalization this is the assertion.
\end{proof}

The period side involves Lagrangians that are not graphs, because the Hodge sections live on the Weyl cover. The following lemma computes their conic limits whenever they are immersed.

\begin{lemma}[Lagrangian intersections]\label{lem:bw-lagrangian}
Let $V$ and $B$ be complex manifolds of dimension $n$, let $\pi:V\to B$ be finite, and let $\sigma\in H^0(V,\pi^*\Omega_B)$. Suppose that $\iota=(\pi,\sigma):V\to T^*B$ is an immersion whose image is Lagrangian. Then the cycles $t\cdot\iota_*[V]$ have a conic Lagrangian limit $C_\sigma$ as $t\to\infty$, and
\[
 \operatorname{CC}^{-1}(C_\sigma)=\pi_*\nu_{Z(\sigma)},\qquad (\pi_*\nu_{Z(\sigma)})(b)=\sum_{x\in\pi^{-1}(b)}\nu_{Z(\sigma)}(x),
\]
where $Z(\sigma)$ is the zero scheme of $\sigma$ and $\nu_{Z(\sigma)}$ is extended by zero.
\end{lemma}
\begin{proof}
Both sides are local over $B$. Fix $b\in B$. Since $\pi$ is finite, over a small ball around $b$ the source is a disjoint union of small neighborhoods $V_x$ of the points $x\in\pi^{-1}(b)$, and both sides are sums over $x$. If $\sigma(x)\ne0$, then after shrinking $\iota(V_x)$ stays away from the zero section, so it contributes to neither side near $b$. Let $\sigma(x)=0$. After shrinking, $\iota$ embeds $V_x$ as a Lagrangian submanifold $\Gamma$ through $(b,0)$. Choose coordinates $u$ on $B$ at $b$, with dual fiber coordinates $\xi$. For a suitable splitting of the indices into $I\sqcup J$, the submanifold $\Gamma$ is a graph over the coordinates $(\xi_I,u_J)$, so it is generated by
\[
 S(u,\theta)=\langle u_I,\theta\rangle-G(\theta,u_J),\qquad \Gamma=\{(u,\partial_uS(u,\theta)):\ \partial_\theta S(u,\theta)=0\},
\]
with $\theta\in\CC^I$ \cite[Section~3.1]{Hormander}. This generating function is nondegenerate: $\{\partial_\theta S=0\}$ is smooth and maps isomorphically onto $\Gamma$. Therefore the fiber product of $\Gamma$ with the zero section, which is $Z(\sigma)\cap V_x$, is isomorphic as a scheme to $\Crit S\subset B\times\CC^I$, and $\pi$ corresponds to the projection $p:\Crit S\to B$, which is finite.

By Lemma~\ref{lem:bw-behrend}, $\operatorname{CC}(\nu_{\Crit S})=\lim_tt\cdot[\Gamma_{dS}]$ in $T^*(B\times\CC^I)$. Push forward along $p$, which is proper on the support after shrinking. Specialization of cycles commutes with refined Gysin maps and with proper pushforward \cite[Section~10.1]{Fulton}, so
\[
 \operatorname{CC}(p_*\nu_{\Crit S})=p_\pi p_d^{\,!}\lim_tt\cdot[\Gamma_{dS}]=\lim_tt\cdot p_\pi p_d^{\,!}[\Gamma_{dS}].
\]
Here $p_d(u,\theta,\xi)=(u,\theta;\xi,0)$. By nondegeneracy $\Gamma_{dS}$ meets the image of $p_d$ transversally, in $\{(u,\theta;\partial_uS,0):\partial_\theta S=0\}$, and $p_\pi$ maps this isomorphically onto $\Gamma$. Hence $\operatorname{CC}(p_*\nu_{\Crit S})=\lim_tt\cdot\iota_*[V_x]$ near $b$, which is the assertion.
\end{proof}

\begin{figure}[!htb]
\centering
\begin{tikzpicture}[x=1.55cm,y=1.2cm,font=\small,>=Stealth,line cap=round,line join=round]
 \tikzset{zs/.style={qiInk,line width=.6pt},
  fib/.style={qiInk!35,dashed,line width=.5pt},
  lag/.style={line width=1.2pt},
  hl/.style={fill=qiAmber,draw=white,line width=.6pt}}
 \begin{scope}
  \begin{scope}
   \clip (-.4,-1.55) rectangle (1.95,1.65);
   \foreach \j/\c in {1/qiTeal!95!black,2/qiTeal!70,3/qiTeal!45}{
    \draw[lag,\c] plot[domain=-1.6:1.6,samples=121,smooth,variable=\s] ({\s*\s},{.5+.55*\j*\s});}
  \end{scope}
  \draw[zs,->] (-.4,0)--(2.05,0) node[right,font=\footnotesize] {$u$};
  \draw[fib] (0,-1.55)--(0,1.65) node[above,font=\footnotesize,text=qiInk] {$\xi$};
  \node[font=\footnotesize,text=qiInk] at (-.17,-.25) {$\Delta$};
  \foreach \j in {1,2,3}{\filldraw[hl] ({.25/(.3025*\j*\j)},0) circle (2.3pt);}
  \node[font=\footnotesize,text=qiTeal!80!black] at (1.72,1.5) {$j=1$};
  \node[font=\footnotesize,text=qiTeal!70!black] at (1.2,1.85) {$2$};
  \node[font=\footnotesize,text=qiTeal!55!black] at (.56,1.85) {$3$};
  \node[font=\footnotesize,text=qiAmber!85!black] at ({.25/.3025},-.25) {$u_1$};
  \node[font=\small,align=center] at (.78,2.35) {Hodge sections of $v\pm j\delta$};
 \end{scope}
 \begin{scope}[shift={(2.95,0)}]
  \draw[zs,->] (-.4,0)--(2.05,0) node[right,font=\footnotesize] {$u$};
  \draw[fib] (0,-1.55)--(0,1.65);
  \node[font=\footnotesize,text=qiInk] at (-.17,-.25) {$\Delta$};
  \foreach \j in {1,2,3}{\draw[qiAmber!85!black,line width=1.2pt] ({.25/(.3025*\j*\j)},-1.5)--({.25/(.3025*\j*\j)},1.6); \filldraw[hl] ({.25/(.3025*\j*\j)},0) circle (2.3pt);}
  \node[font=\footnotesize,text=qiAmber!85!black,anchor=west] at (.85,-1.25) {$T^*_{u_1}$};
  \node[font=\small,align=center] at (.78,2.35) {conic limit $t\to\infty$};
 \end{scope}
 \begin{scope}[shift={(5.9,0)}]
  \begin{scope}
   \clip (-.4,-1.55) rectangle (1.95,1.65);
   \foreach \j/\c in {1/qiTeal!95!black,2/qiTeal!70,3/qiTeal!45}{
    \draw[lag,\c] plot[domain=-1.6:1.6,samples=121,smooth,variable=\s] ({\s*\s},{.55*\j*\s});}
  \end{scope}
  \draw[zs,->] (-.4,0)--(2.05,0) node[right,font=\footnotesize] {$u$};
  \draw[qiAmber!85!black,line width=1.6pt] (0,-1.5)--(0,1.6);
  \node[font=\footnotesize,text=qiInk] at (-.17,-.25) {$\Delta$};
  \node[font=\footnotesize,text=qiAmber!85!black,anchor=east] at (-.05,1.3) {$T^*_T$};
  \filldraw[hl] (0,0) circle (2.3pt);
  \node[font=\small,align=center] at (.78,2.35) {a section on $P_v$};
 \end{scope}
\end{tikzpicture}
\caption{The period side near a node, over a real line transverse to the discriminant $\Delta$ at a section $T$, with coordinate $u$ on the line and $\xi$ on its cotangent fibers. Let $v\cdot\delta=0$. On the Weyl cover $s^2=u$ the Hodge sections of the coset of $v$ are $\sigma_{v+j\delta}=d\Phi_v+js\,\tau_\delta$ (Proposition~\ref{prop:rootstrata}). The lifts of $v+j\delta$ and of its reflection $v-j\delta$ trace one immersed Lagrangian, the parabola $(\xi-a)^2=j^2b^2u$, where $a$ and $b$ are the components of $d\Phi_v$ and $\tau_\delta$. Left: off the Hodge locus of $v$, $a\ne0$, and the zeros, the Hodge loci of $v\pm j\delta$, are the points $u_j=a^2/(j^2b^2)$; they approach $\Delta$ as $j$ grows. Middle: under the rescaling $\xi\mapsto t\xi$ each Lagrangian tends to the cotangent fiber over its zero, the characteristic cycle of the function $1$ at that point (Lemma~\ref{lem:bw-lagrangian}). Right: at a section on the Hodge locus $P_v$ every parabola passes through the origin, and every limit is the cotangent fiber at $T$, which lies over $\Delta$. These are the contributions of the discriminant that Conjecture~\ref{conj:bwmc} compares with the sheaf side.}
\label{fig:node-lagrangians}
\end{figure}
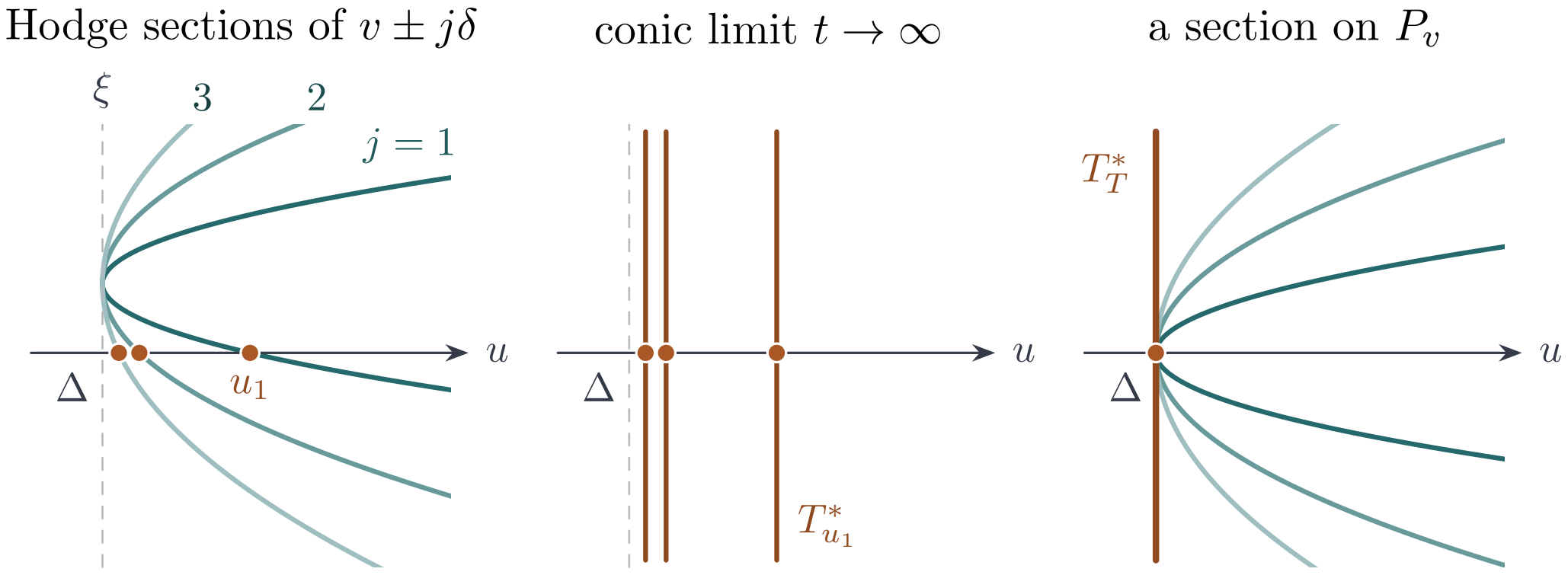

Figure~\ref{fig:node-lagrangians} shows these Lagrangians and their conic limits for a coset of the vanishing class near a node.

\subsection{The period side as a characteristic-cycle integral}\label{sec:bw-period}
Replacing $\widetilde P$ by the normalization of $P$ in its function field does not change the localized Chern classes that define $\NN_X$, by the projection formula. So we may assume that $\widetilde P\to P$ is finite. Near a section $T$ it is then a disjoint union of $d/|W_T|$ copies of the Weyl cover of the versal base, where $W_T$ is the product of the Weyl groups of the singular points of $T$ (Proposition~\ref{hyp:V} and the proof of Theorem~\ref{thm:periodlocal}). As in Section~\ref{sec:cosets}, $\bar\phi^*F^{2\vee}=\pi^*\Omega_P$ on $\widetilde P$, so every Hodge section $\sigma_v$ is a section of $\pi^*\Omega_P$, defined after a choice of local lift of $v$.

Let $\mathcal O$ be a $\Gamma$-orbit of vectors of $L^\vee$ (Section~\ref{sec:squares}), and let $E_{\mathcal O}\to\widetilde P$ be the covering space of pairs $(x,v)$ with $v\in\mathcal O$ a lift at $x$. Put
\[
 \iota_{\mathcal O}:E_{\mathcal O}\to T^*P,\qquad (x,v)\mapsto(\pi(x),\sigma_v(x)),\qquad \Gamma_{\mathcal O}=\iota_{\mathcal O*}[E_{\mathcal O}].
\]
For $\mathcal O=\{0\}$ this is $d$ times the zero section. For $m(\mathcal O)>0$ only finitely many vectors of $\mathcal O$ have bounded Hodge components over a compact set, so $\iota_{\mathcal O}$ is proper over $\{|\xi|<R\}$ for every $R$, and $\Gamma_{\mathcal O}\cap\{|\xi|<R\}$ is a closed analytic cycle. Over $U$ it is locally a finite union of graphs of the differentials $d\Phi_v$ (Lemma~\ref{lem:dPhi}), so it is Lagrangian. Its conic limit
\[
 C_{\mathcal O}=\lim_{t\to\infty}t\cdot\Gamma_{\mathcal O}
\]
is a conic Lagrangian cycle, supported over the image of the zero locus of $\sigma$ on $E_{\mathcal O}$, which is compact.

\begin{definition}\label{def:bw-period}
The \emph{period function} is the constructible function, with values in $q$-series,
\[
 f^{\mathrm{per}}=\frac1d\sum_{\mathcal O}\operatorname{CC}^{-1}(C_{\mathcal O})\,q^{m(\mathcal O)}e_{\mu(\mathcal O)} ,
\]
the sum over all $\Gamma$-orbits, including $\{0\}$, which contributes the constant function $1$.
\end{definition}

\begin{theorem}[The period side as an Euler integral]\label{thm:bw-period}
$\NN_X=\int_Pf^{\mathrm{per}}\,de$, coefficientwise.
\end{theorem}
\begin{proof}
For the constant term, $\int_P1\,de=\chi(\PP^4)=5$, which is the normalized degree of $c_4(\pi^*\Omega_P)$ (Theorem~\ref{thm:periodlocal}). Let $m(\mathcal O)>0$. By Section~\ref{sec:squares} the contribution of $\mathcal O$ to $\NN_X$ is $\frac1d$ times the degree of the localized top Chern class of $\sigma$ on $E_{\mathcal O}$. This is the refined intersection $0^![E_{\mathcal O}]$ with the zero section of $\pi^*T^*P$ \cite[Proposition~14.1]{Fulton}. Since $\iota_{\mathcal O}$ is proper near the zero locus, it equals the localized intersection number $[\Gamma_{\mathcal O}]\cdot[T^*_PP]$, supported on a compact set \cite[Theorem~6.2]{Fulton}. The cycles $t\cdot\Gamma_{\mathcal O}$, $t\in[1,\infty]$, meet the zero section in the same compact set, so this number equals $[C_{\mathcal O}]\cdot[T^*_PP]$ \cite[Section~10.1]{Fulton}. By \eqref{eq:bw-index} it is $\int_P\operatorname{CC}^{-1}(C_{\mathcal O})\,de$.
\end{proof}

Near a section $T\in\Delta$ we fix a point $x\in\widetilde P$ over $T$ and its Weyl chart $\widetilde U_x=\prod_p\mathfrak h_p\times\CC^{4-\mu_T}\to B$, where $B\cong\prod_pB_p\times\CC^{4-\mu_T}$ is a ball around $T$ and the product runs over the singular points (Proposition~\ref{hyp:V}). The group $W_T=\prod_pW_p$ acts on $\widetilde U_x$ and on the lattice $\mathcal V_x$ of classes at $x$. For a $W_T$-orbit $O\subset\mathcal V_x$ put
\[
 f^{\mathrm{loc}}_O=\frac1{|W_T|}\sum_{v\in O}\operatorname{CC}^{-1}\Bigl(\lim_{t\to\infty}t\cdot(\pi,\sigma_v)_*[\widetilde U_x]\Bigr),
\]
a constructible function near $T$, the \emph{local index} of $O$. Since $\sigma_v$ is invariant under the stabilizer $W_v$, the map $(\pi,\sigma_v)$ factors through $\bar\iota_v=(\pi_v,\bar\sigma_v):\widetilde U_x/W_v\to T^*B$, and $f^{\mathrm{loc}}_O=\operatorname{CC}^{-1}\bigl(\lim_tt\cdot\bar\iota_{v*}[\widetilde U_x/W_v]\bigr)$. We call $\bar\iota_{v*}[\widetilde U_x/W_v]$ the \emph{orbit Lagrangian} of $O$.

\begin{corollary}\label{cor:bw-period-local}
\begin{enumerate}
\item For $T\in U$, $f^{\mathrm{per}}(T)=\sum_c\nu_{\Crit\Phi_c}(T)\,q^{m(c)}e_{\mu(c)}$, the sum over the classes $c\in H^2(T,\ZZ)/\ZZ h$ that are Hodge at $T$.
\item For $T\in\Delta$, $f^{\mathrm{per}}(T)=\sum_Of^{\mathrm{loc}}_O(T)\,q^{m(O)}e_{\mu(O)}$, the sum over the $W_T$-orbits of classes in $\mathcal V_x/\ZZ h$ that are Hodge at $x$.
\item If the orbit Lagrangian of $O\ni v$ is immersed at the point $\bar x$ over $T$, then $f^{\mathrm{loc}}_O(T)=\nu_{Z(\bar\sigma_v)}(\bar x)$.
\end{enumerate}
\end{corollary}
\begin{proof}
(1) Over $U$ the cover is étale of degree $d$, and near $(T,0)$ the cycle $\Gamma_{\mathcal O}$ is the union of the graphs of $d\Phi_c$ over the classes $c\in\mathcal O$ that are Hodge at the $d$ points over $T$. Apply Lemma~\ref{lem:bw-behrend}. (2) The $d/|W_T|$ points over $T$ contribute equally, and a class that is not Hodge at $x$ contributes nothing near $T$. (3) The fiber of $\widetilde U_x/W_v\to B$ over $T$ is the single point $\bar x$, because the origin of each $\mathfrak h_p$ is fixed by $W_p$. Apply Lemma~\ref{lem:bw-lagrangian}.
\end{proof}

\begin{remark}[Hypothesis~\ref{hyp:D}]\label{rem:bw-D}
Hypothesis~\ref{hyp:D}, Theorem~\ref{thm:cosets} and Propositions~\ref{prop:rootstrata} and~\ref{prop:norm4local} compute the cycles $C_{\mathcal O}$. Theorem~\ref{thm:bw-period} shows that the excess bundles never need to be identified: a conic Lagrangian cycle is a combination of conormal varieties, and its intersection with the zero section is the Euler integral of the Euler obstructions. This is the Nash-bundle part of Hypothesis~\ref{hyp:D}, now automatic. What remains of Hypothesis~\ref{hyp:D} is the multiplicity of each conormal variety, given there by $j$-multiplicities. For a type $Y$ put
\[
 \theta^{\mathrm{Lag}}_Y=\sum_{O}f^{\mathrm{loc}}_O(T)\,q^{m(O)},
\]
the sum over the $W_Y$-orbits $O$ in the coset $\ZZ h+\Lambda_Y$ of the trivial hulls, at a section $T$ whose only singular point has type $Y$; here $m(lh+\alpha)=\frac12|\alpha|^2$. Theorem~\ref{thm:periodlocal} says $\theta^{\mathrm{Lag}}_Y=\theta^{\mathrm{per}}_Y$ under Hypothesis~\ref{hyp:D}. Neither statement is used below; they serve to evaluate the period side.
\end{remark}

\begin{corollary}\label{cor:bw-node-period}
At a section whose only singular point is a node, $\theta^{\mathrm{Lag}}_{A_1}=1-\sum_{j\ge1}q^{j^2}$, unconditionally.
\end{corollary}
\begin{proof}
The classes are $lh+j\delta$. Since $\sigma_h=0$, $\sigma_{lh+j\delta}=j\,s\tau$ with $\tau$ nowhere zero (Proposition~\ref{prop:rootcycle}). For $j\ne0$ the map $(\pi,js\tau)$ is an immersion, because $\partial_s(js\tau)=j\tau\ne0$ at $s=0$, and its zero scheme is the smooth divisor $\{s=0\}$ of dimension three. By Corollary~\ref{cor:bw-period-local}(3) the orbit $\{\pm j\delta\}$ has local index $(-1)^3=-1$. The orbit $\{0\}$ has local index $\nu_P=1$.
\end{proof}

\subsection{The normal form of the vanishing Lagrangians}\label{sec:bw-normalform}
Let $T\in P$, and let $\widetilde U_x=\prod_p\mathfrak h_p\times\CC^{4-\mu_T}\to B=\prod_pB_p\times\CC^{4-\mu_T}$ be a Weyl chart as above. For each singular point $p$, of type $Y_p$ with Coxeter number $\mathsf h_p$, fix the quasi-homogeneous normal form and the semi-universal family $F_p$ of the proof of Proposition~\ref{prop:rootstrata}, with the volume form $dw$. For $v\in\Lambda_{Y_p}$ let $\Pi^\circ_v$ be the integral of $dw$ over a $3$-chain in a Milnor ball of $F_p$ with boundary $v$, a function on $\mathfrak h_p$ (the function $I_1$ of that proof), and let $\sigma^\circ_v$ be its differential along $B_p$. We call
\[
 \Gamma^\circ_v=(\pi_p,\sigma^\circ_v)_*[\mathfrak h_p]\subset T^*B_p
\]
the \emph{standard Lagrangian} of $v$. It depends only on $Y_p$ and $v$, and it is weighted homogeneous: $\Pi^\circ_v$ is homogeneous of degree $\mathsf h_p+1$ in $t$.

\begin{theorem}[Normal form]\label{thm:bw-normalform}
There are holomorphic coordinates on $B$ near $T$, together with a $W_T$-equivariant biholomorphism of $\widetilde U_x$ over the change of coordinates, in which $B=\prod_pB_p\times\CC^{4-\mu_T}$ and $\widetilde U_x\to B$ is again the product of the quotient maps $\pi_p$ with the identity, such that for every $v=lh+\sum_pv_p$ with $v_p\in\Lambda_{Y_p}$
\[
 (\pi,\sigma_v)=\prod_p(\pi_p,\sigma^\circ_{v_p})\times(\id,0).
\]
In particular $(\pi,\sigma_v)_*[\widetilde U_x]=\prod_p\Gamma^\circ_{v_p}\times[T^*_{\CC^{4-\mu_T}}\CC^{4-\mu_T}]$.
\end{theorem}

\begin{proof}
\emph{Step 1: the periods at one point.} Fix $p$, write $\mathfrak h=\mathfrak h_p$, $W=W_p$, $\mathsf h=\mathsf h_p$, $\mu=\mu(Y_p)$, and let $y$ denote the remaining coordinates of $\widetilde U_x$, on which $W$ acts trivially. By the proof of Proposition~\ref{prop:rootstrata}, $\sigma_v=d\Pi_v$ for $v\in\Lambda_{Y_p}$, where $\Pi_v$ is the integral of $\Omega$ over a $3$-chain in a Milnor ball at $p$, and $\Pi_v=a\,I_1+\sum_kb_kI_{m_k}$. Here the $I_m$ are the integrals of the monomials $m$ for the family $F_p$, quasi-homogeneous of degree $\mathsf h\,\mathrm{wt}(m)+\mathsf h+1$ in $t$, $I_1=\Pi^\circ_v$, and $a$, $b_k$ are holomorphic functions on $B$ with $a$ a unit. Regard $\Pi=(v\mapsto\Pi_v)$ as a holomorphic map $\mathfrak h\times Y\to\mathfrak h^*$; it is $W$-equivariant in $t$ by monodromy. Since the parameters $\lambda$ of $p$ have positive degree in $t$, $\Pi=a_0(y)\Pi^\circ+P$, where $a_0(y)$ is the value of $a$ at $t=0$ and every Taylor coefficient of $P$ in $t$ has degree at least $\mathsf h+2$. For every root $\alpha$, $\alpha^3$ divides $\Pi^\circ_\alpha$ and $P_\alpha$, because it divides every $I_m$ (proof of Proposition~\ref{prop:rootstrata}). Replacing $t$ by $c(y)t$ with $c^{\mathsf h+1}=a_0$, a $W$-equivariant change of coordinates, we may assume $a_0=1$.

\emph{Step 2: an infinitesimal lemma.} Let $\Theta$ and $\mathcal M$ be the modules of $W$-equivariant holomorphic germs $\mathfrak h\times Y\to\mathfrak h$ and $\mathfrak h\times Y\to\mathfrak h^*$ at $(0,y_0)$. By Solomon's theorem \cite{Solomon} both are free over the invariant germs, with basis $\nabla q_1,\dots,\nabla q_\mu$. Let $\Pi'=\Pi^\circ+P'$ with $P'\in\mathcal M$ of $t$-degree at least $\mathsf h+2$ and $\alpha^3\mid\Pi'_\alpha$ for every root, and let $L\colon\Theta\to\mathcal M$, $\xi\mapsto d\Pi'(\xi)$. We claim that $\det L=D\,g$, where $D=\prod_{\alpha>0}\alpha^2$ is the discriminant and $g$ is a unit, and that every $Q\in\mathcal M$ with $\alpha^3\mid Q_\alpha$ for all roots lies in the image of $L$.

With $J=(\nabla q_1,\dots,\nabla q_\mu)$ we have $d\Pi'\cdot J=J\cdot[L]$, so $\det L$ is the Jacobian determinant of $\Pi'$. For $\Pi^\circ$, Lemma~\ref{lem:leadingterms} gives $d\Pi^\circ_v=\sum_j\langle v,\Phi^j\rangle\,d\lambda_j$, so this determinant is $\det(\Phi^1,\dots,\Phi^\mu)\cdot\det(\partial\lambda/\partial t)$, a nonzero constant times $(\det J)^2$, hence a nonzero constant $c$ times $D$. The entries of $dP'$ have degree at least $\mathsf h+1$, so $\det L=cD+(\text{terms of higher degree})$. Let $t_0\ne0$ lie on the mirror $H_\alpha$ of a root $\alpha$ and on no other mirror. Near $t_0$ only $s_\alpha$ has fixed points, and with $s=\alpha(t)$ and coordinates $y'$ on $H_\alpha$ the two modules are free with bases $(s\partial_s,\partial_{y'})$ and $(s\,\alpha^*,v_k^*)$, where $v_k$ runs through a basis of $\alpha^\perp$. Write $\Pi'_\alpha=s^3A(s^2,y')$ and $\Pi'_{v_k}=B_k(s^2,y')$. In these bases $L$ has the matrix
\[
 \begin{pmatrix} s^2\bigl(3A+2s^2\partial_{s^2}A\bigr) & s^2\,\partial_{y'}A\\[2pt] 2s^2\,\partial_{s^2}B & \partial_{y'}B\end{pmatrix}.
\]
So $\det L$ vanishes to order two along every mirror, $D$ divides $\det L$, and $g=\det L/D=c+(\text{terms of positive degree})$ is a unit. At $t_0$ the factor $3A\det(\partial_{y'}B)$ of $\det L/s^2$ is therefore nonzero, and solving the triangular system shows that $Q$ lies in the image of $L$ near $t_0$ when $s^3$ divides $Q_\alpha$. Off the mirrors $L$ is invertible. So $L^{-1}Q$ is holomorphic off a subset of codimension two, hence holomorphic.

\emph{Step 3: the homotopy.} Put $\Pi_\tau=\Pi^\circ+\tau P$ for $\tau\in[0,1]$. Step~2 applies to every $\Pi_\tau$ and to $Q=P$, and gives equivariant vector fields $\xi_\tau=-L_\tau^{-1}P$, holomorphic in $(t,y)$ and smooth in $\tau$, with $\xi_\tau(0,y)=0$ by equivariance. Their flow $\psi_\tau$ is defined near $(0,y_0)$ for $\tau\in[0,1]$, preserves $y$, commutes with $W$, and satisfies $\frac d{d\tau}\Pi_\tau(\psi_\tau)=P(\psi_\tau)+d\Pi_\tau(\xi_\tau)(\psi_\tau)=0$. Hence $\Pi\circ\psi_1=\Pi^\circ$.

\emph{Step 4: all points at once.} For each $p$ let $t'_p$ be the coordinate on $\mathfrak h_p$ given by Steps~1 and~3, so that $\Pi_{v}=\Pi^\circ_{v}(t'_p)$ for $v\in\Lambda_{Y_p}$, with the coordinates of the other points and of $\CC^{4-\mu_T}$ as parameters, and let $\lambda'_p$ be the induced coordinates on $B_p$. The map $t_p\mapsto t'_p$ fixes $t_p=0$ for all values of the parameters, so the Jacobian of $(\lambda,u)\mapsto(\lambda',u)$ at $T$ is block diagonal with invertible blocks, and this is a change of coordinates near $T$. It lifts to $(t,u)\mapsto(t',u)$, which is $W_T$-equivariant, because $t_p\mapsto t'_p$ is $W_p$-equivariant and depends on the other points only through invariant coordinates. In the new coordinates $\sigma_v=\sum_p\sigma_{v_p}=\sum_pd\bigl(\Pi^\circ_{v_p}(t'_p)\bigr)$, since $\sigma_h=0$, and the summand of $p$ has no component along $u$ or along $\lambda'_q$, $q\ne p$.
\end{proof}

For $v\in\Lambda_Y$ put
\[
 f^\circ_v=\frac1{|W_Y|}\operatorname{CC}^{-1}\Bigl(\lim_{t\to\infty}t\cdot\Gamma^\circ_v\Bigr)(0),
\]
a number that depends only on $Y$ and $v$.

\begin{corollary}[Multiplicativity of local indices]\label{cor:bw-multiplicative}
Let $O\subset R_T$ be the $W_T$-orbit of $v=\sum_pv_p$, with $O_p=W_pv_p$. Then
\[
 f^{\mathrm{loc}}_O(T)=(-1)^{4-\mu_T}\prod_p|O_p|\,f^\circ_{v_p}=\prod_pf^{\mathrm{loc}}_{O_p}(T_p),
\]
where $T_p$ is any section whose only singular point has the type of $p$. In particular the local indices depend only on the analytic types of the singular points, and
\[
 \sum_{O\subset R_T}f^{\mathrm{loc}}_O(T)\,q^{|v|^2/2}=\prod_{p\in\operatorname{Sing}T}\theta^{\mathrm{Lag}}_{Y_p}(q),
\]
the sum over the $W_T$-orbits $O\ni v$ of $R_T$.
\end{corollary}

\begin{proof}
By Theorem~\ref{thm:bw-normalform} the cycle $(\pi,\sigma_v)_*[\widetilde U_x]$ is the product of the $\Gamma^\circ_{v_p}$ and the zero section of $T^*\CC^{4-\mu_T}$. The conic limit of a product of cycles is the product of their conic limits: the closures in $\CC\times T^*B$ of the families $\{s\}\times s^{-1}\cdot Z$, $s\in\CC^*$, are flat over $\CC$, the fiber product of flat families is flat, and so it is the closure of its restriction to $\CC^*$. The characteristic cycle is compatible with external products \cite[Chapter~IX]{KS}, and $\operatorname{CC}^{-1}[T^*_{\CC^m}\CC^m]=(-1)^m$. Hence, by the definition of $f^{\mathrm{loc}}_O$,
\[
 f^{\mathrm{loc}}_O(T)=\frac1{|W_T|}\sum_{v'\in O}(-1)^{4-\mu_T}\prod_p|W_p|\,f^\circ_{v'_p}=(-1)^{4-\mu_T}\prod_p|O_p|\,f^\circ_{v_p}.
\]
At $T_p$ the same formula reads $f^{\mathrm{loc}}_{O_p}(T_p)=(-1)^{4-\mu_p}|O_p|f^\circ_{v_p}$, and $\prod_p(-1)^{4-\mu_p}=(-1)^{4-\mu_T}$. Summing over the orbits gives the last formula, by the definition of $\theta^{\mathrm{Lag}}_Y$ in Remark~\ref{rem:bw-D}.
\end{proof}

\begin{remark}[What the normal form gives]\label{rem:bw-normalform}
(1) At every section whose class group is generated by $\OO_T(1)$, the right side of \eqref{eq:bwmc} for $R=\OO_T$ is $\prod_p\theta^{\mathrm{Lag}}_{Y_p}$. The left side is $\prod_p\theta^{\mathrm{sh}}_{Y_p}$ by Corollary~\ref{cor:incidence-iso}. So Conjecture~\ref{conj:bwmc} for the trivial hulls reduces to the identities $\theta^{\mathrm{sh}}_Y=\theta^{\mathrm{Lag}}_Y$, one for each type, and these identities concern the simple surface singularities alone, not the quintic. (2) Wherever Hypothesis~\ref{hyp:D} is still used to evaluate local indices, it is a statement about the standard Lagrangians $\Gamma^\circ_v$, which are weighted homogeneous and independent of all choices. (3) For a class $c+\sum_pv_p$ with $c$ orthogonal to $R_T$, the section $\sigma_c$ descends to a closed form $d\Phi_c$ on $B$, as in the proof of Theorem~\ref{thm:bw-cartier}(1), and in the coordinates of Theorem~\ref{thm:bw-normalform} the orbit Lagrangian is generated by $\Phi_c+\sum_p\Phi^\circ_{v_p}$. The product structure is then lost, since $\Phi_c$ involves all coordinates; this is why the hulls other than the $\OO_T(l)$ need separate arguments.
\end{remark}

\subsection{Generating families and the local indices at \texorpdfstring{$A_{N-1}$}{A(N-1)} points}\label{sec:bw-genfam}
The standard Lagrangians of type $A_{N-1}$ have generating families, and these compute their local indices. For $\lambda=(\lambda_0,\dots,\lambda_{N-2})\in B_{A_{N-1}}=\CC^{N-1}$ put
\[
 p_\lambda(z)=z^N+\sum_{l=0}^{N-2}\lambda_lz^l,\qquad P_\lambda(z)=\int_0^zp_\lambda(\zeta)\,d\zeta=\frac{z^{N+1}}{N+1}+\sum_{l=0}^{N-2}\lambda_l\frac{z^{l+1}}{l+1},
\]
and let $\mathfrak h=\{t\in\CC^N:\sum_kt_k=0\}\to B_{A_{N-1}}$ send $t$ to the coefficients of $\prod_k(z-t_k)$. For the normal form $p_\lambda(z)+y^2+w^2$, the remark after Lemma~\ref{lem:leadingterms} gives $\Pi^\circ_v(t)=\kappa\sum_kv_kP_\lambda(t_k)$ for $v\in Q_N$, with a constant $\kappa\ne0$. Since $P_\lambda'(t_k)=p_\lambda(t_k)=0$, the differential along $B$ is $\sigma^\circ_v=\kappa\sum_kv_k\,\partial_\lambda P_\lambda(t_k)$, the derivative taken at fixed $z$. The constant $\kappa$ does not affect conic limits. By Corollary~\ref{cor:bw-multiplicative}, the local index per vector of Section~\ref{sec:colouredAN} is
\[
 w_N(v)=(-1)^{N+1}f^\circ_v=\frac{(-1)^{N+1}}{N!}\operatorname{CC}^{-1}\Bigl(\lim_{t\to\infty}t\cdot\Gamma^\circ_v\Bigr)(0),
\]
and $f^{\mathrm{loc}}_O(T)=\sum_{v\in O}w_N(v)$ for every orbit $O$ at every section $T$ whose only singular point has type $A_{N-1}$.

\begin{lemma}[Generating families]\label{lem:bw-genfam}
Let $G$ be a polynomial on $B\times\CC^n$, with $B=\CC^d$, such that the scheme $Z=\{\partial_zG=0\}$ is finite over $B$ and of pure dimension $d$. Put $\Lambda_G=(\mathrm{pr},\partial_bG)_*[Z]$, a cycle in $T^*B$. Then
\[
 \operatorname{CC}^{-1}\Bigl(\lim_{t\to\infty}t\cdot\Lambda_G\Bigr)=\mathrm{pr}_*\nu_{\Crit G},\qquad(\mathrm{pr}_*\nu_{\Crit G})(b)=\sum_{x\in\mathrm{pr}^{-1}(b)}\nu_{\Crit G}(x).
\]
\end{lemma}

\begin{proof}
Let $\mathrm{pr}_d\colon(B\times\CC^n)\times_BT^*B\to T^*(B\times\CC^n)$ and $\mathrm{pr}_\pi\colon(B\times\CC^n)\times_BT^*B\to T^*B$ be the natural maps. The image of $\mathrm{pr}_d$ is the subbundle of covectors that vanish along the fibers of $\mathrm{pr}$, and it meets the graph $\Gamma_{dG}$ in $Z$. The intersection is proper, and $\Gamma_{dG}\cong B\times\CC^n$ is smooth while $Z$ is a complete intersection, so $\mathrm{pr}_d^![\Gamma_{dG}]=[Z]$ \cite[Proposition~7.1]{Fulton} and $\mathrm{pr}_{\pi*}\mathrm{pr}_d^![\Gamma_{dG}]=\Lambda_G$. These maps commute with the scaling of covectors, and specialization commutes with refined Gysin maps and proper pushforward \cite[Proposition~10.1]{Fulton}. By Lemma~\ref{lem:bw-behrend},
\[
 \lim_tt\cdot\Lambda_G=\mathrm{pr}_{\pi*}\mathrm{pr}_d^!\operatorname{CC}(\nu_{\Crit G})=\operatorname{CC}(\mathrm{pr}_*\nu_{\Crit G}),
\]
the second equality by the compatibility of $\operatorname{CC}$ with pushforward, since $\mathrm{pr}$ is proper on $\Crit G\subset Z$.
\end{proof}

For a constructible $W$-invariant function $w$ on $Q_N$ and a Laurent polynomial $F$ in $x_1,\dots,x_N$ put $\langle w,F\rangle=\sum_{v\in Q_N}w(v)\,[x^v]F$, and let $p_m=x_1^m+\dots+x_N^m$ for $m\in\ZZ$. For a set partition $\mathcal Q$ of $\{1,\dots,N\}$ let $L_{\mathcal Q}\subset Q_N$ be the sublattice of vectors whose entries sum to zero on every block, the orthogonal sum of root lattices $A_{|Q|-1}$, $Q\in\mathcal Q$, and let $\mu(\hat0,\mathcal Q)=\prod_{Q\in\mathcal Q}(-1)^{|Q|-1}(|Q|-1)!$ be the M\"obius function of the partition lattice.

\begin{theorem}[Local indices at $A_{N-1}$ points]\label{thm:bw-AN-indices}
Let $N\ge2$.
\begin{enumerate}
\item For every sequence $u_1,\dots,u_s$ of nonzero integers with $\sum_iu_i=0$ and $s\le N$, including the empty one,
\[
 \bigl\langle w_N,\ p_{u_1}\cdots p_{u_s}\bigr\rangle=(-1)^s .
\]
These identities determine $w_N$.
\item For $v\in Q_N$,
\[
 w_N(v)=\frac1{(N+1)!}\sum_{\mathcal Q:\ v\in L_{\mathcal Q}}\mu(\hat0,\mathcal Q)\,(N+1)^{|\mathcal Q|}.
\]
\item Consequently, with $\vartheta_{A_0}=1$,
\begin{align*}
 \theta^{\mathrm{Lag}}_{A_{N-1}}&=\frac1{(N+1)!}\sum_{\mathcal Q}\mu(\hat0,\mathcal Q)(N+1)^{|\mathcal Q|}\prod_{Q\in\mathcal Q}\vartheta_{A_{|Q|-1}}\\
 &=\frac1{N+1}[t^N]\exp\Bigl((N+1)\sum_{k\ge1}(-1)^{k-1}\vartheta_{A_{k-1}}\frac{t^k}k\Bigr).
\end{align*}
\end{enumerate}
\end{theorem}

\begin{proof}
(1) Let $S=\{1,\dots,s\}$ and $G_u(\lambda,z)=\sum_{i\in S}u_iP_\lambda(z_i)$ on $B\times\CC^S$. Then $Z=\{\partial_zG_u=0\}=\{p_\lambda(z_i)=0,\ i\in S\}$ is a complete intersection, finite over $B$, and reduced over the complement of the discriminant. For a map $f\colon S\to\{1,\dots,N\}$ the map $\mathfrak h\to Z$, $t\mapsto(\pi(t),(t_{f(i)})_i)$, followed by $(\mathrm{pr},\partial_\lambda G_u)$, is $(\pi,\kappa^{-1}\sigma^\circ_{f_*u})$, where $f_*u=\sum_iu_ie_{f(i)}\in Q_N$. Over a point of $B$ with distinct roots every point of $Z$ has exactly $N!$ preimages under these maps, $f$ varying. Both sides being determined by their restrictions over the complement of the discriminant, $N!\,\Lambda_{G_u}=\sum_f(\pi,\kappa^{-1}\sigma^\circ_{f_*u})_*[\mathfrak h]$. Over $\lambda=0$ the scheme $Z$ has the single point $z=0$, so Lemma~\ref{lem:bw-genfam} gives
\[
 (-1)^{N+1}\sum_{f\colon S\to\{1,\dots,N\}}w_N(f_*u)=\nu_{\Crit G_u}(0).
\]
The left side is $(-1)^{N+1}\langle w_N,\prod_ip_{u_i}\rangle$. The polynomial $G_u$ is quasi-homogeneous, with weights $1$ for the $z_i$ and $N-l$ for $\lambda_l$, so its Milnor fiber at $0$ is $G_u^{-1}(1)$ and $\nu_{\Crit G_u}(0)=(-1)^{N-1+s}\bigl(1-\chi(G_u^{-1}(1))\bigr)$ \cite{Behrend27}. Moreover $G_u=g_{N+1}(z)+\sum_l\lambda_lg_{l+1}(z)$ with $g_m=\frac1m\sum_iu_iz_i^m$ is linear in $\lambda$. Over a point $z$ outside the cone $V=\{g_1=\dots=g_{N-1}=0\}$ the fiber of $G_u^{-1}(1)\to\CC^S$ is an affine hyperplane, and over $V$ it is $\CC^{N-1}$ or empty according as $g_{N+1}(z)=1$ or not. Since $V$ is a cone, $\chi(G_u^{-1}(1))=(1-\chi(V))+\chi(V\cap\{g_{N+1}=1\})=\chi(V\cap\{g_{N+1}=1\})$. A point $z\in V$ takes at most $s\le N$ distinct values $c_1,\dots,c_r$, on blocks of $S$ with sums $U_1,\dots,U_r$ of the $u_i$, and $\sum_aU_ac_a^m=0$ for $0\le m\le N-1$, the case $m=0$ because $\sum_iu_i=0$. The Vandermonde matrix of the $c_a$ has rank $r$, so all $U_a$ vanish and $g_{N+1}(z)=0$. Hence $V\cap\{g_{N+1}=1\}=\varnothing$, $\nu_{\Crit G_u}(0)=(-1)^{N-1+s}$ and $\langle w_N,\prod_ip_{u_i}\rangle=(-1)^s$. For the empty sequence this is $w_N(0)=1$.

For $v\in Q_N$ with nonzero entries $u_1,\dots,u_s$, the product $\prod_ip_{u_i}$ is a positive multiple of the orbit sum of $v$ plus orbit sums of vectors with fewer nonzero entries. So these products span the $W$-invariant functions on $Q_N$ with finite support, and the identities determine $w_N$.

(2) Let $w'$ be the right side and $x=N+1$. For $\mathcal Q$ and $u$ as in (1), the number of $f$ with $f_*u\in L_{\mathcal Q}$ is $\sum_g\prod_i|g(i)|$, summed over the maps $g\colon S\to\mathcal Q$ whose fibers have zero sum. Grouping the $g$ by their nonempty fibers, a partition of $S$ into blocks $P_1,\dots,P_r$ of zero sum and sizes $m_a\ge2$, with an injection $\iota$ of the blocks into $\mathcal Q$, the exponential formula \cite[Chapter~5]{Stanley2} gives
\[
 \sum_{\mathcal Q}\mu(\hat0,\mathcal Q)\,x^{|\mathcal Q|}\sum_\iota\prod_a|\iota(P_a)|^{m_a}=N!\,[t^N]\,x^r\prod_{a=1}^rL_{m_a}(t)\cdot(1+t)^x,
\]
where $L_m(t)=\sum_{k\ge1}(-1)^{k-1}k^{m-1}t^k=t\,E_{m-1}(-t)/(1+t)^m$ and $E_n$ is the Eulerian polynomial, of degree $n-1$ with leading coefficient $1$, defined by $\sum_{k\ge1}k^nz^k=zE_n(z)/(1-z)^{n+1}$ \cite[Section~1.4]{Stanley1}. The function on the right is the polynomial $x^rt^r\prod_aE_{m_a-1}(-t)\,(1+t)^{x-s}$, of degree $N+1-r$. So only $r=1$ contributes to $[t^N]$, with $x\,(-1)^s$. Hence $\langle w',\prod_ip_{u_i}\rangle=\frac{N!\,x\,(-1)^s}{(N+1)!}=(-1)^s$ for $s\ge1$, and $w'(0)=\frac{x(x-1)\cdots(x-N+1)}{(N+1)!}=1$ by the characteristic polynomial of the partition lattice. By (1), $w'=w_N$.

(3) Sum (2) over $v$, using $L_{\mathcal Q}\cong\bigoplus_{Q\in\mathcal Q}A_{|Q|-1}$, and apply the exponential formula.
\end{proof}

\begin{corollary}\label{cor:bw-AN-values}
The rows $A_1,\dots,A_4$ of Table~\ref{tab:theta} are the series $\theta^{\mathrm{Lag}}_{A_{N-1}}$, $N=2,\dots,5$; they hold in all orders and without Hypothesis~\ref{hyp:D}. So do the values of $\langle w_N,\ch V_S\rangle$ in Remark~\ref{rem:AN-evidence}, among them $49$, $59$ and $-4$. Explicitly, $w_3$ is as in Remark~\ref{rem:AN-weights}; $w_4$ is $1$ at $0$, $-\frac14$ on multiples of roots, $\frac16$ on the vectors of $A_2$ sublattices that are not multiples of roots and on the multiples of vectors of norm four, $-\frac1{24}$ on $a\delta+b\delta'$ with $\delta\perp\delta'$ roots and $a\ne\pm b$, and $-\frac14$ on $A_3$-generic vectors.
\end{corollary}

\begin{proof}
Theorem~\ref{thm:bw-AN-indices}(3) reproduces the four rows of Table~\ref{tab:theta}, and (2) gives the listed values of $w_4$; the pairings are finite sums of these values. For $a\delta+b\delta'$ the zero-sum partitions are the one of type $2A_1$ and $\{1,2,3,4\}$, which give $\frac1{120}(5^2-6\cdot5)=-\frac1{24}$; for $a=\pm b$ a second partition of type $2A_1$ adds $\frac{25}{120}$.
\end{proof}

The value $-\frac1{24}$ is the one that Hypothesis~\ref{hyp:D} gives with $j_{A_3}=3$ (Remark~\ref{rem:jthree}): the stratum $2A_1$ contributes $\frac1{12}$ and the origin $-\frac3{24}$. So at $A_{N-1}$ points Theorem~\ref{thm:bw-AN-indices} replaces Hypothesis~\ref{hyp:D}, and it agrees with it in the range of Table~\ref{tab:theta}.

The same generating families compute the right side of Theorem~\ref{conj:AN-pointwise} directly. Identify $\CC^b$ with the monic polynomials $q$ of degree $b$. For such $q$ the sum $\sum_{q(z)=0}P_\lambda(z)$ over the roots, with multiplicity, is a polynomial in $\lambda$ and the coefficients of $q$. By the residue theorem its differential in $q$ is $r\mapsto-\sum\operatorname{Res}\,p_\lambda r/q\,dz$, so it is critical exactly when $q$ divides $p_\lambda$. Let $S$ be a fixed point, with partial blocks $J(S)$ of sizes $b_j$ and $\beta=\beta(S)$, and put
\[
 \widehat G_S(\lambda,(q_j)_{j\in J(S)})=\sum_{j\in J(S)}\ \sum_{q_j(z)=0}P_\lambda(z)-\frac\beta N\sum_{p_\lambda(z)=0}P_\lambda(z)
\]
on $B_{A_{N-1}}\times\prod_{j\in J(S)}\CC^{b_j}$, with the base point $x_S=(0,(z^{b_j})_j)$.

\begin{theorem}[The period side of the pointwise correspondence]\label{thm:bw-AN-ghat}
For every fixed point $S$,
\[
 \bigl\langle w_N,\ch V_S\bigr\rangle=(-1)^{N+1}\,\nu_{\Crit\widehat G_S}(x_S).
\]
\end{theorem}

\begin{proof}
The fiberwise critical locus is $Z=\{q_j\mid p_\lambda\ \text{for all}\ j\}$, finite over $B$ and a complete intersection, with the single point $x_S$ over $\lambda=0$. Over a point with distinct roots its points are the families of subsets $A_j$ of the roots with $|A_j|=b_j$, and they are nondegenerate. There the covector $\partial_\lambda\widehat G_S$ is $\kappa^{-1}\sigma^\circ_v$ with $v=\sum_je_{A_j}-\frac\beta N(1,\dots,1)$, which by Theorem~\ref{thm:AN-fibres} runs through the weights of $V_S$, with multiplicity. As in the proof of Theorem~\ref{thm:bw-AN-indices}(1), $N!\,\Lambda_{\widehat G_S}=\sum_{\lambda'\in\Lambda(S)}(\pi,\kappa^{-1}\sigma^\circ_{v(\lambda')})_*[\mathfrak h]$, and Lemma~\ref{lem:bw-genfam} gives the assertion.
\end{proof}

\begin{remark}[The residuals]\label{rem:bw-residuals}
The variable $\lambda_0$ enters $\widehat G_S$ only through $\lambda_0\sum_j\sum_{q_j(z)=0}z$, because $\sum_kP_\lambda(t_k)$ is quasi-homogeneous of degree $N+1$ and no other parameter has degree one. So $\Crit\widehat G_S$ is isomorphic to the critical locus of $\widehat G_S|_{\lambda_0=0}$ restricted to the hyperplane on which the roots of all the $q_j$ add up to zero.

(1) At a node, $P_\lambda$ is odd, so $\sum_kP_\lambda(t_k)=0$; all partial blocks have size one, and there are $2\kappa(S)$ of them. So $\Crit\widehat G_S$ is the critical locus of $R_S=\frac13\sum_jz_j^3$ on $\sum_jz_j=0$, which is the residual of Theorem~\ref{thm:fermat} after scaling. At nodes, then, the residual of every fixed point is $R_S$, and Corollary~\ref{cor:allnu} is the resulting equality of Behrend functions.

(2) At an $A_2$ point, $\Lambda^2V=V^*$, and a block of size two can be replaced by one variable $y_j$, the root of $p_\lambda$ that does not divide $q_j$. With $\sum_kP_\lambda(t_k)=-\frac12\lambda_1^2$ and $c=\frac13(m_2-m_1)$ for a fixed point of type $(m_1,m_2)$, the function $\sum_iP_\lambda(z_i)-\sum_jP_\lambda(y_j)-\frac c2\lambda_1^2$ generates the same cycle, and Lemma~\ref{lem:bw-genfam} applies to it. Eliminating $\lambda_0$, and $\lambda_1$ if $c\ne0$, leaves
\[
 R_S=\tfrac14\bigl(p_4(z)-p_4(y)\bigr)+\tfrac1{8c}\bigl(p_2(z)-p_2(y)\bigr)^2\quad\text{on}\quad p_1(z)=p_1(y),
\]
with $p_m$ the power sums; if $c=0$, $R_S=\frac14(p_4(z)-p_4(y))$ on $p_1(z)=p_1(y)$, $p_2(z)=p_2(y)$. For the type $(0,6)$ of the Igusa points, $R_S=-\frac14\bigl(p_4-\frac14p_2^2\bigr)(y)$ is the Igusa quartic, the residual of Proposition~\ref{prop:igusa}. For the type $(2,5)$ of the points of excess twenty, $R_S$ has seven variables of weight one on a hyperplane, as the residual has, and Theorem~\ref{thm:bw-AN-ghat} with $\langle w_3,\ch V_S\rangle=9$ gives $\chi(R_S^{-1}(1))=-8$, the value that the point counts of Proposition~\ref{prop:A2A3} give for the residual.

So the residual is $R_S$ wherever it is known, and Theorem~\ref{conj:AN-pointwise} is the statement $(-1)^k\nu_{\Hilb^k(\CC^3)}(p_S)=(-1)^{N+1}\nu_{\Crit\widehat G_S}(x_S)$. Section~\ref{sec:bw-sheafAN} proves it through an isomorphism, up to smooth factors, between the germ at $p_S$ of the fixed scheme of $\CC^*_0$ in $\Hilb^k(\CC^3)$ and the germ of $\Crit\widehat G_S$ at $x_S$.
\end{remark}

The formula of Theorem~\ref{thm:bw-AN-indices}(2) has a form that makes sense for every simple type. The flats of the reflection arrangement of $\mathfrak h_{A_{N-1}}$ are the subspaces $\mathfrak h^{W_{\mathcal Q}}$, of dimension $|\mathcal Q|-1$, and the M\"obius function of their lattice is $\mu(\hat0,\mathcal Q)$.

\begin{conjecture}[A uniform formula]\label{conj:bw-uniform}
For every simple type $Y$, with Weyl group $W$, Coxeter number $\mathsf h$ and reflection arrangement in $\mathfrak h$,
\[
 \theta^{\mathrm{Lag}}_Y=\frac1{|W|}\sum_X\mu(\mathfrak h,X)\,(\mathsf h+1)^{\dim X}\,\vartheta_{\Phi_X},
\]
the sum over the flats $X$, where $\mu$ is the M\"obius function of the intersection lattice, $\Phi_X$ is the set of roots vanishing on $X$ and $\vartheta_{\Phi_X}$ is the theta series of $\ZZ\Phi_X$. Equivalently, $w_Y(v)=\frac1{|W|}\sum_{X\subset v^\perp}\mu(\mathfrak h,X)(\mathsf h+1)^{\dim X}$.
\end{conjecture}

For $A_{N-1}$ this is Theorem~\ref{thm:bw-AN-indices}(2), and for $D_4$ it is Theorem~\ref{thm:r26-D4-period}. For every type the constant term is $\chi(\mathsf h+1)/|W|$, where $\chi(s)=\prod_i(s-m_i)$ is the characteristic polynomial of the arrangement and the $m_i=d_i-1$ are the exponents \cite{OrlikTerao}; since $\{\mathsf h+2-d_i\}=\{d_i\}$, it equals $\prod_id_i/|W|=1$. On $Y$-generic vectors the formula gives $(-1)^{\rk Y}\prod_im_i/|W|=(-1)^{\rk Y}j_Y(v)/|W|$, as Hypothesis~\ref{hyp:D} does. For $D_4$, with $|W|=192$, $\mathsf h=6$ and $72$ flats, it reproduces the row $D_4$ of Table~\ref{tab:theta} through $q^{20}$, which was computed from Hypothesis~\ref{hyp:D} and the $j$-multiplicities of Section~\ref{sec:jvalues}.

The same flat formula can be proved in type $D_4$ by proper cotangent
pushforward. We use the characteristic-cycle convention
\(\operatorname{CC}(\operatorname{Eu}_Z)=(-1)^{\dim Z}[T_Z^*B]\).
Write $V=\mathbb C^4$, let $W=W(D_4)$ act by even signed
permutations, and put
\[
 \Delta(t)=\prod_{i<j}(t_i^2-t_j^2),\qquad
 \pi:V\longrightarrow B=V/W.
\]
Let $\mathcal L$ be the intersection lattice of the reflection
arrangement, ordered by reverse inclusion, and write $\mu(V,X)$ for
its M\"obius function. Thus $|W|=192$ and the Coxeter number is $6$.

\begin{theorem}[The $D_4$ period formula]\label{thm:r26-D4-period}
For every $v\in\Lambda_{D_4}$ the local index per vector $w_{D_4}(v)=f^\circ_v$ is
\[
 w_{D_4}(v)=\frac1{192}\sum_{\substack{X\in\mathcal L\\X\subset v^\perp}}
                   \mu(V,X)\,7^{\dim X}.
\]
Consequently
\[
 \theta^{\mathrm{Lag}}_{D_4}
   =\frac1{192}\sum_{X\in\mathcal L}\mu(V,X)\,7^{\dim X}
                \vartheta_{\Phi_X}.
\]
In particular Conjecture~\ref{conj:bw-uniform} holds for $D_4$ in all
orders, without Hypothesis~\ref{hyp:D}.
Equivalently, writing $\vartheta_Y$ for the ordinary root-lattice
theta series,
\begin{equation}\label{eq:r26-D4-closed}
\begin{split}
 \theta^{\mathrm{Lag}}_{D_4}=\frac1{192}\bigl(2401-4116\vartheta_{A_1}+1568\vartheta_{A_2}\\
 {}+882\vartheta_{A_1}^2-504\vartheta_{A_3}-84\vartheta_{A_1}^3+45\vartheta_{D_4}\bigr).
\end{split}
\end{equation}
\end{theorem}

The proof uses the vector of polynomial periods itself, rather than a
generating family on the punctured $w$-line. There are two ingredients:
a proper cotangent-pushforward identity, which accounts for every
reflection flat, and a signed-character calculation in the fibers of
the polynomial period map.

Let $e_j=e_j(t_1^2,t_2^2,t_3^2,t_4^2)$, with $e_0=1$, and define
$F=(F_1,\ldots,F_4):V\to V$ by
\begin{equation}\label{eq:r26-periodmap}
 F_k(t)=e_3t_k-\frac{e_2t_k^3}{3}
          +\frac{e_1t_k^5}{5}-\frac{t_k^7}{7}
          +t_k\prod_{l\ne k}t_l^2.
\end{equation}
Up to one nonzero scalar, the standard chain period of $v$ is
$F_v=\langle v,F\rangle$. Indeed, in the Katz--Morrison family
\[
 x^2+zy^2+2(t_1t_2t_3t_4)y-
 \frac{\prod_k(z+t_k^2)-\prod_k t_k^2}{z}=0,
\]
completion of the square gives a conic bundle. In the coordinate
$w=\sqrt z$, integration of the fiber area gives the primitive
\[
 P_t(w)=e_3w+\frac{e_2w^3}{3}+\frac{e_1w^5}{5}
                     +\frac{w^7}{7}-\frac{e_4}{w}.
\]
The chain period of $e_i\mp e_j$ is a nonzero common constant times
$P_t(\sqrt{-1}t_i)\mp P_t(\sqrt{-1}t_j)$, and
$P_t(\sqrt{-1}t_k)=\sqrt{-1}F_k(t)$. This proves
\eqref{eq:r26-periodmap}. The single-valuedness causes no difficulty:
the derivative of $P_t$ has no residue at $0$, and its indicated
values are polynomials even when $t_k=0$.

The map $F$ is $W$-equivariant and homogeneous of degree $7$. For every
root $\alpha$, $\alpha^3$ divides $\langle\alpha,F\rangle$.
One can check this for $\alpha=e_1-e_2$ and use signed permutations.
Explicitly, $F_1-F_2$ is $2(t_1-t_2)^3/105$ times
\[
 \begin{split}
 &3t_1^4+9t_1^3t_2+11t_1^2t_2^2+9t_1t_2^3+3t_2^4\\
 &\quad-7(t_1^2+3t_1t_2+t_2^2)(t_3^2+t_4^2)
                 +35t_3^2t_4^2.
 \end{split}
\]
It follows that $\det dF$ vanishes to order at least two on every
reflection hyperplane. Both $\det dF$ and $\Delta^2$ have degree
$24$, and evaluation at $(0,1,2,4)$ gives
\begin{equation}\label{eq:r26-jacobian}
                     \det dF=-\frac{16}{15}\Delta^2.
\end{equation}
In particular $dF$ kills the normal space to the smallest reflection
flat through a point. The form $dF_v$ is therefore the pullback of a
holomorphic section $\sigma_v$ of $\pi^*T^*B$: off the mirrors this
defines $\sigma_v$; at a general point of a mirror it is holomorphic
because the normal derivative of $F_v$ is divisible by the mirror
coordinate; the extension across the remaining codimension-two set
follows from Hartogs. This is the standard Hodge section, up to the
same harmless nonzero scalar.

\begin{lemma}[Finiteness]\label{lem:r26-finite}
The map $F:V\to V$ is finite and flat, of degree $7^4$.
\end{lemma}
\begin{proof}
The map preserves every reflection flat, by the divisibility just
proved. On the open stratum of each flat its restriction has
invertible differential. Here is a direct certificate, including all
$W$-orbits of proper nonzero flats. In each row we use the displayed
parameters as source and target coordinates on the flat; $W_X$ denotes its pointwise stabilizer. The displayed determinants use the indicated independent
coordinate entries of $F|_X$.
\[
\begin{array}{c|c|c}
 W_X&X&\det d(F|_X)
 \\\hline
 A_1&(a,a,b,c)&-
 \frac{32}{15}a^2(a^2-b^2)^3(a^2-c^2)^3(b^2-c^2)^2\\
 A_2&(a,a,a,b)&\frac{32}{5}a^4(a^2-b^2)^4\\
 2A_1&(a,a,b,\pm b)&-
 \frac{64}{15}a^2b^2(a^2-b^2)^4\\
 2A_1&(0,0,a,b)&-
 \frac4{15}a^4b^4(a^2-b^2)^2\\
 3A_1&(a,a,0,0)&-\frac8{15}a^6\\
 A_3&(a,a,a,\pm a)&\frac{128}{5}a^6\\
 A_3&(0,0,0,a)&\frac25a^6.
\end{array}
\]
These are polynomial identities obtained by substitution in
\eqref{eq:r26-periodmap}. The vanishing factors in each row are
exactly the proper reflection subflats of that flat. The full-space
case is \eqref{eq:r26-jacobian}.
The list is exhaustive because the reflection equations are
$t_i=\pm t_j$: their solutions are signed equal-coordinate blocks,
with a possible zero block of size at least two. The partitions of
four coordinates give exactly the displayed cases.

If $t\ne0$ and $F(t)=0$, let $X$ be its smallest reflection flat.
Euler's identity gives
$d(F|_X)_t(t)=7F(t)=0$, contradicting the invertibility just proved.
Hence $F^{-1}(0)=\{0\}$. A homogeneous polynomial map whose zero
fiber is the origin is finite. Its components form a homogeneous
regular sequence of degree $7$, so its degree is $7^4$; finiteness
between smooth spaces of equal dimension gives flatness.
\end{proof}

The following argument is the reason that distinct points of a
ramified fiber can be counted exactly.

\begin{lemma}[One copy of the sign representation]
\label{lem:r26-sign-local}
Let $p\in V$, $y=F(p)$, and $H=W_p$. The local algebra $A_p$ of the
scheme-theoretic fiber $F^{-1}(y)$ at $p$ contains the determinant
representation of $H$ with multiplicity one.
\end{lemma}
\begin{proof}
Since $F$ is finite, $A_p$ is an Artinian complete intersection.
Its socle is generated by the Jacobian determinant
\cite[Theorem~A.5]{EisenbudUlrich}. Let $\Delta_H$
be the product of the equations of the reflection hyperplanes of
$H$ through $p$, in coordinates centered at $p$. By
\eqref{eq:r26-jacobian}, the class of $\Delta_H^2$ is a nonzero socle
generator, up to a unit. It is $H$-invariant.

Choose an $H$-invariant linear functional $\lambda:A_p\to\mathbb C$
nonzero on the socle. The pairing $(a,b)\mapsto\lambda(ab)$ is
nondegenerate; its restriction to the determinant-isotypic space
$A_p^{\det}$ is also nondegenerate. Every anti-invariant analytic
germ is divisible by $\Delta_H$, with invariant quotient. Averaging
lifts of classes in $A_p$ therefore gives
$A_p^{\det}=\Delta_H A_p^H$.
For invariant $a,b$,
\[
 \lambda\bigl((\Delta_Ha)(\Delta_Hb)\bigr)
          =a(p)b(p)\lambda(\Delta_H^2),
\]
because $\Delta_H^2$ lies in the socle. This pairing has rank at most
one. Its nondegeneracy and $\Delta_H^2\ne0$ imply
$\dim A_p^{\det}=1$.
\end{proof}

\begin{lemma}[The weighted finite fiber]\label{lem:r26-weighted-fiber}
Let $a(t)=|W_t|$ and let $F_*a$ denote pushforward as a constructible
function, counting the distinct points of each fiber. Then
\begin{equation}\label{eq:r26-weighted-fiber}
 F_*a=\sum_{X\in\mathcal L}\mu(V,X)\,7^{\dim X}\,\boldsymbol1_X.
\end{equation}
Also
\begin{equation}\label{eq:r26-stabilizer}
 a=\sum_{X\in\mathcal L}|\mu(V,X)|\,\boldsymbol1_X.
\end{equation}
\end{lemma}
\begin{proof}
Fix $y$, put $H=W_y$, and let $A_y$ be the coordinate algebra of the
entire scheme-theoretic fiber. Flatness along the line through $y$
shows that its $H$-character is the one at $0$. The equivariant
Koszul resolution of $A_0=\mathbb C[V]/(F_1,\ldots,F_4)$ gives
\[
 \operatorname{Tr}(g;A_y)
 =\lim_{z\to1}
    \frac{\det(1-z^7g\mid V^*)}{\det(1-zg\mid V^*)}
 =7^{\dim V^g},\qquad g\in H.
\]
The action of $H$ on the fiber has stabilizer $W_p$ at a point $p$.
The local-algebra decomposition of $A_y$ and Frobenius reciprocity,
together with Lemma~\ref{lem:r26-sign-local}, show that each
$H$-orbit of distinct points contributes exactly one determinant
representation. Thus
\[
 \#(F^{-1}(y)/H)
   =\frac1{|H|}\sum_{g\in H}\det(g)\,7^{\dim V^g}.
\]
Each such orbit has total weight $|H|$ when a point $p$ is weighted
by $|W_p|$. Solomon's fixed-space identity \cite{Solomon,OrlikTerao} for the real reflection
group $H$ \cite{Solomon}, and the characteristic polynomial of its
reflection arrangement \cite{OrlikTerao}, therefore give
\[
 (F_*a)(y)=\sum_{g\in H}\det(g)\,7^{\dim V^g}
     =\sum_{X\supset V^H}\mu(V,X)\,7^{\dim X}.
\]
The flats containing $y$ are precisely those containing $V^H$.
This proves \eqref{eq:r26-weighted-fiber}.

For \eqref{eq:r26-stabilizer}, the interval of flats containing $t$
is the reflection lattice of $W_t$, with a trivial fixed factor.
The absolute sum of its M\"obius function is the number of chambers,
namely $|W_t|$. Equivalently this follows from Solomon's identity at
$-1$, since for a real orthogonal transformation
$\det(g)=(-1)^{\dim V-\dim V^g}$.
\end{proof}

To recover the period Lagrangian, put $F_v=\langle v,F\rangle$.
For a flat $X$ let
$\pi_X=\pi|_X$, and let $A_{X,v}$ be the cotangent pushforward along
the finite map $\pi_X$ of the graph of $d(F_v|_X)$. This can be
defined concretely by the complete intersection
\begin{equation}\label{eq:r26-cotangent-incidence}
 Z_{X,v}=\{(t,\xi)\in X\times_B T^*B:
               (d\pi_X)_t^*\xi=d(F_v|_X)_t\},
 \qquad A_{X,v}=(\pi_X,\mathrm{id})_*[Z_{X,v}].
\end{equation}

\begin{lemma}[Cotangent inversion]\label{lem:r26-cotangent}
For every $v\in V$,
\begin{equation}\label{eq:r26-cotangent-inversion}
 \Gamma_v^\circ=\sum_{X\in\mathcal L}\mu(V,X)\,A_{X,v}.
\end{equation}
Consequently
\begin{equation}\label{eq:r26-index-inversion}
 \operatorname{CC}^{-1}\Bigl(\lim_{s\to\infty}s\Gamma_v^\circ\Bigr)(0)
  =\sum_{X\in\mathcal L}\mu(V,X)
                       \nu_{\operatorname{Crit}(F_v|_X)}(0).
\end{equation}
\end{lemma}
\begin{proof}
For a flat $Y$ let $Y^\circ$ be its open reflection stratum. At a
point $t\in Y^\circ$, the differential of $\pi$ has kernel
$Y^\perp$ and rank $\dim Y$. The cubic divisibility of the period
components implies $dF_t(Y^\perp)=0$. Thus, for every flat $X$
containing $Y$, the equations in
\eqref{eq:r26-cotangent-incidence} over $Y^\circ$ reduce to
\[
                 (d\pi_Y)_t^*\xi=d(F_v|_Y)_t.
\]
This is an affine bundle of rank $4-\dim Y$ over $Y^\circ$,
independent of $X$. Let $K_{Y,v}$ be the pushforward of its closure.
Every stratum of $Z_{X,v}$ has dimension $4$, so the $\dim X$
equations have the expected codimension and form a complete
intersection.

Its component over $Y^\circ$ has multiplicity one. To see this,
choose local quotient coordinates at $\pi(t)$ for the stabilizer
$W_t$. The coordinates along $Y$ are submersive and give the
$\dim Y$ independent linear equations for $\xi$. In the normal
directions of $X$ to $Y$, vary the remaining covector by the
quadratic invariant on $Y^\perp$. Its Hessian restricted to
$X\cap Y^\perp$ is nondegenerate, because these are complexifications
of real Euclidean subspaces. Therefore, for a generic covector on
this component, the remaining $\dim X-\dim Y$ equations have an
invertible normal Jacobian. This proves the multiplicity assertion.
It follows that
\[
                    A_{X,v}=\sum_{Y\subset X}K_{Y,v}.
\]
M\"obius inversion gives
$K_{V,v}=\sum_X\mu(V,X)A_{X,v}$.
Over the complement of the mirrors $K_{V,v}$ is the graph of
$\sigma_v$ pushed forward from $V$, so
$K_{V,v}=\Gamma_v^\circ$. This proves
\eqref{eq:r26-cotangent-inversion}.

Every map $\pi_X$ is finite and hence proper. We explain why its
cotangent pushforward commutes with this specialization as an
equality of cycles, not just of Chow classes. Let $C$ be the conic
limit of the graph of $d(F_v|_X)$ in $T^*X$. Choose a Whitney
stratification of $X$ adapted to $C$ and refining a stratification
on which $\pi_X$ is immersive on each stratum. Such a refinement
exists because $\pi_X$ is finite in characteristic zero. If $t$
lies in a stratum $S$, every covector of $C$ over $t$ annihilates
$T_tS$, by Whitney condition (a). Therefore a covector $\xi$ in
the cotangent inverse image of $C$ annihilates
$d\pi_X(T_tS)$, a space of dimension $\dim S$. Its fiber has
dimension at most $4-\dim S$, so this inverse image has dimension
at most four. For the closure of the one-parameter graph family,
the inverse image has dimension at most five and has no
five-dimensional component confined to the special fiber.

Refined-Gysin specialization \cite[Section~10.1]{Fulton} is thus
an equality in the top-dimensional Chow group of a support of
dimension at most four. This Chow group is the free group of its
four-dimensional cycles: no five-dimensional subvariety can
produce a rational-equivalence relation. Hence the equality is
an actual cycle equality. Proper pushforward preserves it.
Behrend's graph specialization and the characteristic-cycle
pushforward formula \cite[Chapter~IX]{KS} identify the conic limit
of $A_{X,v}$ with
\[
       \operatorname{CC}\bigl((\pi_X)_*
                              \nu_{\operatorname{Crit}(F_v|_X)}\bigr).
\]
The fiber of $\pi_X$ over $0$ is the single point $0$, which gives
\eqref{eq:r26-index-inversion}.
\end{proof}

\begin{proof}[Proof of Theorem~\ref{thm:r26-D4-period}]
For a homogeneous polynomial $g$ on a $k$-dimensional vector space,
Behrend's Milnor-fiber formula gives
\[
 \nu_{\operatorname{Crit}g}(0)
       =(-1)^k\bigl(1-\chi(g^{-1}(1))\bigr).
\]
This includes $g=0$, for which the fiber is empty. Since
$\mu(V,X)=(-1)^{4-\dim X}|\mu(V,X)|$, the right side of
\eqref{eq:r26-index-inversion} is
\[
 \sum_X|\mu(V,X)|
 -\sum_X|\mu(V,X)|\chi\bigl(X\cap F_v^{-1}(1)\bigr)
   =192-\int_{\{\langle v,y\rangle=1\}}F_*a(y)\,de.
\]
Here \eqref{eq:r26-stabilizer} and proper pushforward along $F$
were used. Since $F^{-1}(0)=\{0\}$,
\[
 192=(F_*a)(0)=\sum_X\mu(V,X)\,7^{\dim X}.
\]
For a flat $X$, the affine slice
$X\cap\{\langle v,y\rangle=1\}$ is empty if $X\subset v^\perp$,
and is an affine space, of Euler characteristic one, otherwise.
Substituting \eqref{eq:r26-weighted-fiber} therefore gives
\[
 \operatorname{CC}^{-1}\Bigl(\lim_{s\to\infty}s\Gamma_v^\circ\Bigr)(0)
       =\sum_{X\subset v^\perp}\mu(V,X)\,7^{\dim X}.
\]
Divide by $|W|=192$. Since the rank is four, there is no parity
change between this normalized index and $w_{D_4}(v)$.
Finally sum over $v\in\Lambda_{D_4}$. For a parabolic root subsystem,
$\Lambda_{D_4}\cap X^\perp=\mathbb Z\Phi_X$: after conjugation the
subsystem is generated by a subset of a simple-root basis. Its
contribution is exactly $\vartheta_{\Phi_X}$.
For \eqref{eq:r26-D4-closed}, the flat counts, grouped by
their pointwise stabilizers, are respectively
\[
\begin{array}{c|rrrrrrr}
 \Phi_X&\varnothing&A_1&A_2&2A_1&A_3&3A_1&D_4\\\hline
 \#X&1&12&16&18&12&12&1\\
 \mu(V,X)&1&-1&2&1&-6&-1&45.
\end{array}
\]
The three classes of $2A_1$ and of $A_3$ have the same theta series
within each type; they have already been combined in this table.
\end{proof}

The same type also admits an all-order congruence on the sheaf side.

\begin{lemma}[Prime-character monodromy]\label{lem:r26-prime-character}
Let $U$ be a smooth complex variety with an algebraic $\mathbb C^*$-action,
let $p\in U$ be fixed, and let $f$ be a regular function near $p$ such that
$f(tu)=t^\ell f(u)$, where $\ell$ is a prime.  Suppose that $df(p)=0$.
Then the Euler characteristic of the local Milnor fiber satisfies
\[
                  \chi(\operatorname{MF}_p(f))\in\ell\mathbb Z.
\]
In particular
\[
          \nu_{\operatorname{Crit}f}(p)\equiv(-1)^{\dim U}
                        \pmod\ell.
\]
No positivity hypothesis on the tangent weights is needed.
\end{lemma}

\begin{proof}
The assertion is immediate if the germ of $f$ is zero.  Otherwise restrict
the action to $S^1$.  Holomorphic linearization of this compact action and
an invariant Hermitian metric give an $S^1$-invariant Milnor ball at $p$.
For a small nonzero $\epsilon$, the maps
\[
 u\longmapsto\exp(i\theta/\ell)\cdot u,
       \qquad 0\le\theta\le2\pi,
\]
identify the fibers over $\epsilon$ and $\exp(i\theta)\epsilon$ without
leaving that ball.  Thus a geometric monodromy is the action of
$\exp(2\pi i/\ell)$, and its $\ell$-th power is the identity.

Since $df(p)=0$, the germ of $f$ belongs to $\mathfrak m_p^2$.
The A'Campo--Deligne Lefschetz theorem therefore says that its monodromy
has Lefschetz number zero, including at nonisolated critical points.
For instance, the formula of \cite[Theorem~1.1.1]{HrushovskiLoeser}
expresses this Lefschetz number as the Euler characteristic of the
space of first-order arcs on which $f$ has order one; that space is
empty because $f\in\mathfrak m_p^2$.

The alternating rational cohomology of the Milnor fiber is a virtual
representation of the cyclic group of prime order $\ell$.  Its two
irreducible rational representations are the trivial representation and
$\mathbb Q(\zeta_\ell)$, the latter having dimension $\ell-1$ and trace
$-1$ at a generator.  Write the virtual representation as
$a\mathbb Q+b\mathbb Q(\zeta_\ell)$, with $a,b\in\mathbb Z$.
The Lefschetz theorem gives $a-b=0$.  Hence
\[
 \chi(\operatorname{MF}_p(f))=a+(\ell-1)b=\ell a.
\]
Behrend's Milnor-fiber formula gives the last assertion.
\end{proof}

\begin{theorem}[The $D_4$ sheaf series modulo seven]\label{thm:r26-D4-modseven}
Let $I\subset\mathbb C[x,y,z]$ be an ideal of finite colength $n$,
homogeneous for $\deg x=\deg y=2$, $\deg z=3$.  Then
\[
          (-1)^n\nu_{\operatorname{Hilb}^n(\mathbb C^3)}(I)
                         \equiv1\pmod7.
\]
Let $S=\{z^2-x^3-y^3=0\}$, a surface singularity of type $D_4$, and put
\[
 E_n=e(\operatorname{Hilb}^n_0(S)),\qquad
 D_n=(-1)^n\int_{\operatorname{Hilb}^n_0(S)}
             \nu_{\operatorname{Hilb}^n(\mathbb C^3)}\,de.
\]
For every $n\ge0$,
\[
 D_n\equiv E_n\pmod7,
 \qquad
 \theta^{\mathrm{sh}}_{D_4}\equiv
       \theta^{\mathrm{top}}_{D_4}\pmod{7\mathbb Z[[q]]}.
\]
\end{theorem}

\begin{proof}
The noncommutative Hilbert scheme is the smooth quotient of cyclic
quadruples $(X,Y,Z,v)$ by $\operatorname{GL}_n$.  Its dimension is
$3n^2+n-n^2=2n^2+n$, and the function
$W=\operatorname{tr}(X[Y,Z])$ has critical scheme
$\operatorname{Hilb}^n(\mathbb C^3)$ \cite{BBS}.
The action $(X,Y,Z,v)\mapsto(t^2X,t^2Y,t^3Z,v)$ descends to that
smooth quotient and satisfies $W(t\cdot u)=t^7W(u)$.
The point of a homogeneous ideal is fixed in the quotient: the grading
on $\mathbb C[x,y,z]/I$, with $1$ in degree zero, supplies the required
change of basis.  Apply Lemma~\ref{lem:r26-prime-character} with
$\ell=7$; the ambient dimension has parity $n$.

The same action preserves $S$ and its punctual Hilbert scheme.  The
ambient Behrend function is invariant under the action because it is
intrinsic.  Euler localization for an invariant constructible function
therefore gives
\[
 D_n=\int_{\operatorname{Hilb}^n_0(S)^{\mathbb C^*}}
               (-1)^n\nu\,de,
 \qquad
 E_n=e(\operatorname{Hilb}^n_0(S)^{\mathbb C^*}).
\]
Their difference is the Euler integral of a constructible function
with values in $7\mathbb Z$.  This proves the coefficientwise
congruence.  Multiplication by
$\prod_{m\ge1}(1-q^m)^5\in\mathbb Z[[q]]$ proves the theta-series
congruence.  The length-zero case is $D_0=E_0=1$.
\end{proof}

\begin{proposition}[Tangent parity]\label{prop:r26-D4-parity}
At every homogeneous ideal as in Theorem~\ref{thm:r26-D4-modseven},
\[
 \dim T_I\operatorname{Hilb}^n(\mathbb C^3)\equiv n\pmod2.
\]
\end{proposition}
\begin{proof}
In the smooth critical chart the Hessian of $W$ pairs weight $a$ only
with weight $7-a$.  These are distinct integer weights.  Its rank is
therefore even, and its kernel is the tangent space to the critical
scheme.  Subtract its even rank from $2n^2+n$.
\end{proof}

\begin{corollary}[The local correspondence modulo seven]
\label{cor:r26-D4-local-modseven}
With the $D_4$ period formula of Theorem~\ref{thm:r26-D4-period},
\[
 \theta^{\mathrm{sh}}_{D_4}
     \equiv\theta^{\mathrm{Lag}}_{D_4}
     \equiv\vartheta_{D_4}
                \pmod{7\mathbb Z[[q]]}
\]
in every order, where $\vartheta_{D_4}$ is the ordinary root-lattice
theta series.
\end{corollary}

\begin{proof}
First all the series to be compared have integer coefficients.
This is immediate from the Euler-characteristic definitions for
$\theta^{\mathrm{sh}}$ and $\theta^{\mathrm{top}}$.
For $\theta^{\mathrm{Lag}}$, group its lattice vectors into Weyl
orbits.  If $W_v$ is the stabilizer of $v$, the map defining
$\Gamma_v^\circ$ factors through $V/W_v$.  As a cycle,
$\Gamma_v^\circ$ is $|W_v|$ times the resulting integral
pushforward cycle.  Its conic specialization and its characteristic
index remain divisible by $|W_v|$.  The contribution of the orbit
of $v$ to the period theta series is precisely that index divided
by $|W_v|$ (the rank-four sign is positive), so is an integer.
Only finitely many orbits occur in any fixed coefficient.

Every coefficient of the closed numerator of
Theorem~\ref{thm:r26-D4-period} other than the coefficient $45$ of
$\vartheta_{D_4}$ is divisible by $7$.  Since $192\equiv45\equiv3$
modulo $7$, that formula gives
$\theta^{\mathrm{Lag}}_{D_4}\equiv\vartheta_{D_4}$ modulo $7$.
There is no denominator issue because $192$ is invertible modulo
$7$ and the series has just been shown to be integral.

The GNS--Nakajima formula writes
\[
 \theta^{\mathrm{top}}_{D_4}
     =\sum_{v\in\Lambda_{D_4}}
             \zeta_7^{\operatorname{ht}(v)}q^{(v,v)/2}.
\]
Reduction modulo $\mathfrak p=(1-\zeta_7)$ in
$\mathbb Z[\zeta_7]$ gives the ordinary theta series.
Both series have integer coefficients, and
$\mathfrak p\cap\mathbb Z=7\mathbb Z$, since
$\mathbb Z[\zeta_7]/(1-\zeta_7)\cong\mathbb F_7$.
Therefore
$\theta^{\mathrm{top}}_{D_4}\equiv\vartheta_{D_4}$ in
$\mathbb Z[[q]]/7$.  Theorem~\ref{thm:r26-D4-modseven} completes
the proof.
\end{proof}

\subsection{The sheaf side at \texorpdfstring{$A_{N-1}$}{A(N-1)} points}\label{sec:bw-sheafAN}
We now prove Theorem~\ref{conj:AN-pointwise} for every $N\ge2$, and with it the local identities $\theta^{\mathrm{sh}}_{A_{N-1}}=\theta^{\mathrm{Lag}}_{A_{N-1}}$. The argument has three steps. The Calabi--Yau torus $\CC^*_0$ preserves the potential, so it localizes the Behrend function at $p_S$ to its fixed locus (Lemma~\ref{lem:loc}). The fixed locus consists of graded ideals, and near $p_S$ these are chains of divisors on a curve in $\CC^3/\!\!/\CC^*_0=\CC^2$. Up to a smooth factor, the conditions on such chains are the critical equations of $\widehat G'_S$, a version of $\widehat G_S$. Unlike Theorem~\ref{thm:local-formula}, the argument does not compute a residual potential; it identifies the critical locus itself.

Let $S$ be a fixed point of length $k$. For $m\in\ZZ$ let $a_m=a_m(S)$ be the number of cells of $S$ of content $mN$, that is, of the monomials $u^{mN+c}v^c$ ($m\ge0$) or $u^cv^{|m|N+c}$ ($m<0$) in $S$; so $k=\sum_ma_m$, and $a_0$ is the number of powers of $z$ outside $I_S$. The cells of color $0$ of $\mu(S)$ are those of $S$, so by Lemma~\ref{lem:AN-blocks}(1), in the form used in the proof of Lemma~\ref{lem:AN-blocks}(2),
\begin{equation}\label{eq:bw-am}
 a_m-a_{m+1}=b_m\quad(m\ge0),\qquad a_m-a_{m-1}=N-b_{m-1}\quad(m\le0).
\end{equation}

\begin{lemma}[Parity]\label{lem:bw-parity}
At $p=p_S$, with $K=T_p\Hilb^k(\CC^3)$ and the action of $\CC^*_0$, $\dim K-\dim K^{\CC^*_0}\equiv k-a_0\bmod2$.
\end{lemma}
\begin{proof}
By the proof of Lemma~\ref{lem:loc} it suffices to compute the parity of $\dim T_p\mathcal U-\dim T_p\mathcal U^{\CC^*_0}$. Let $V_m\subset V=R_0/I_S$ be the span of the monomials of $\CC^*_0$-weight $mN$, of dimension $a_m$. The fixed point lifts to $V$ with this grading and fixes the cyclic vector $1\in V_0$. The space $T_p\mathcal U$ is $\operatorname{End}(V)^{\oplus3}\oplus V$ modulo $\operatorname{End}(V)$, where $\delta X$, $\delta Y$ and $\delta Z$ have degrees $1$, $-1$ and $0$. So its invariant part has dimension $2\sum_ma_ma_{m+1}+\sum_ma_m^2+a_0-\sum_ma_m^2\equiv a_0$, while $\dim T_p\mathcal U=2k^2+k\equiv k$.
\end{proof}

Let $\widehat G'_S$ be defined like $\widehat G_S$, but with $p_\lambda(z)=z^N+\sum_{l=0}^{N-1}\lambda_lz^l$ including the coefficient $\lambda_{N-1}$, on $\CC^N\times\prod_{j\in J(S)}\CC^{b_j}$. Translating $z$ by $c$ moves the roots of $p_\lambda$ and of the $q_j$ by $c$, replaces $\lambda_{N-1}$ by $\lambda_{N-1}-Nc$, and changes each value $P_\lambda(z)$ at a root by $-P_\lambda(-c)$. Since $\sum_jb_j-\frac\beta NN=0$, $\widehat G'_S$ is translation invariant. The translations act freely and transversally to $\lambda_{N-1}=0$, so $\Crit\widehat G'_S\cong\CC\times\Crit\widehat G_S$, with the base point $(0,x_S)$.

\begin{proposition}[The fixed locus]\label{prop:bw-fixedlocus}
Let $S$ be a fixed point of length $k$, and let $H=\Hilb^k(\CC^3)^{\CC^*_0}$ be the fixed scheme. If $a_0\ge N$, the germ of $H$ at $p_S$ is isomorphic to the germ of $\CC^{a_0-N}\times\Crit\widehat G'_S$. If $a_0\le N$, the germ of $H\times\CC^{N-a_0}$ is isomorphic to that of $\Crit\widehat G'_S$. In both cases
\[
 \nu_H(p_S)=(-1)^{a_0-N-1}\,\nu_{\Crit\widehat G_S}(x_S).
\]
\end{proposition}

\begin{proof}
\emph{Graded ideals.} Put $s=xy$. Over an Artinian local $\CC$-algebra $A$, an ideal $I\subset A[x,y,z]$ is stable under $\CC^*_0$ if and only if it is graded for $\deg x=1$, $\deg y=-1$, $\deg z=0$. The part of degree $m$ of $A[x,y,z]$ is $e_mA[s,z]$, with $e_m=x^m$ for $m\ge0$ and $e_m=y^{-m}$ for $m<0$, so $I=\bigoplus_me_mJ_m$ for ideals $J_m\subset A[s,z]$. Multiplication by $x$ maps $e_mA[s,z]$ to $e_{m+1}A[s,z]$ by $1$ if $m\ge0$ and by $s$ if $m<0$, and multiplication by $y$ maps it to $e_{m-1}A[s,z]$ by $s$ if $m>0$ and by $1$ if $m\le0$. So $I$ is an ideal if and only if
\begin{equation}\label{eq:bw-chain}
 J_m\subset J_{m+1},\ sJ_{m+1}\subset J_m\ \ (m\ge0);\qquad J_m\subset J_{m-1},\ sJ_{m-1}\subset J_m\ \ (m\le0),
\end{equation}
and $A[x,y,z]/I$ is flat of rank $k$ if and only if each $A[s,z]/J_m$ is flat, with ranks adding up to $k$. At $p_S$, $J_m=(s-z^N,z^{a_m})$.

\emph{Chains of divisors.} By \eqref{eq:bw-chain} every $J_m$ contains $J_0$. Near $p_S$ the quotient $A[s,z]/J_0$ is free with basis $1,z,\dots,z^{a_0-1}$, so $J_0=(s-\varphi,q_0)$ with $q_0\in A[z]$ monic of degree $a_0$ and $\varphi\in A[z]$ of degree less than $a_0$, both unique; this is the standard chart of $\Hilb^{a_0}(\CC^2)$ at a curvilinear point. A flat quotient of $A[z]/(q_0)$ of rank $a_m$ near $\CC[z]/(z^{a_m})$ has the basis $1,z,\dots,z^{a_m-1}$, so it is $A[z]/(q_m)$ with $q_m$ monic and $q_m\mid q_0$. Hence $J_m=(s-\varphi,q_m)$. Modulo $s-\varphi$ multiplication by $s$ is multiplication by $\varphi$, so \eqref{eq:bw-chain} says that $q_{m+1}\mid q_m\mid\varphi q_{m+1}$ for $m\ge0$ and $q_{m-1}\mid q_m\mid\varphi q_{m-1}$ for $m\le0$. Put $r_m=q_m/q_{m+1}$ for $m\ge0$ and $r'_m=q_m/q_{m-1}$ for $m\le0$, monic of degrees $b_m$ and $N-b_{m-1}$ by \eqref{eq:bw-am}. So the germ of $H$ at $p_S$ is the scheme of tuples $\bigl(\varphi,(r_m)_{m\ge0},(r'_m)_{m\le0}\bigr)$, all but finitely many of the $r_m,r'_m$ equal to $1$, near $\bigl(z^N\bmod z^{a_0},(z^{b_m}),(z^{N-b_{m-1}})\bigr)$, subject to
\begin{equation}\label{eq:bw-Hchain}
 \prod_{m\ge0}r_m=\prod_{m\le0}r'_m,\qquad r_m\mid\varphi,\quad r'_m\mid\varphi .
\end{equation}

\emph{The scheme $G'$.} Let $G'$ be the scheme of tuples $\bigl(p,(q_j)_{j\in J(S)}\bigr)$ of monic polynomials of degrees $N$ and $b_j$, near $(z^N,(z^{b_j}))$, with $q_j\mid p$ for all $j$ and $\prod_jq_j=p^{\beta/N}$. Given such a tuple, put $q_j=p$ for the full blocks and $q_j=1$ for the empty ones, and $r_m=q_m$ for $m\ge0$ and $r'_m=p/q_{m-1}$ for $m\le0$. These divide $p$. For the full blocks $j<0$ we get $r'_{j+1}=1$, so after multiplication with the monic polynomial $\prod q_j$ over the blocks $j<0$ that are not full, the first condition of \eqref{eq:bw-Hchain} becomes $\prod_jq_j=p^{\beta/N}$, the exponent being fixed by the degrees \eqref{eq:bw-am}. Conversely $q_j=r_j$ for $j\ge0$ and $q_j=p/r'_{j+1}$ for $j<0$, as soon as $r'_{j+1}\mid p$.

If $a_0>N$, then $\varphi$ is close to $z^N$, and $\varphi=up$ with $p$ monic of degree $N$ and $u$ of degree at most $a_0-1-N$, uniquely near $(1,z^N)$: the differential of $(u,p)\mapsto up$ at $(1,z^N)$ is $(\delta u,\delta p)\mapsto z^N\delta u+\delta p$, which is bijective. A monic polynomial $r$ close to $z^b$ divides $\varphi$ if and only if it divides $p$, because $u$ is a unit modulo $r$. So \eqref{eq:bw-Hchain} does not involve $u$, and by the previous paragraph the germ of $H$ is that of $\CC^{a_0-N}\times G'$, the first factor carrying the coefficients of $u$. If $a_0\le N$, then $\varphi$ is close to $0$. Given a point of $H$ and a monic $g$ of degree $N-a_0$, put $p=q_0g+\varphi$. Every $r_m$ and $r'_m$ divides $q_0$ and $\varphi$, hence $p$, so this gives a point of $G'$. Conversely a point of $G'$ gives $q_0=\prod_{m\ge0}r_m$, $\varphi=p\bmod q_0$ and $g=(p-\varphi)/q_0$, and the two constructions are inverse to each other. So $H\times\CC^{N-a_0}\cong G'$.

\emph{$G'$ is $\Crit\widehat G'_S$.} For a monic $q\in A[z]$ and $h\in A[z]$ let $\operatorname{Tr}_q(h)$ be the trace of multiplication by $h$ on $A[z]/(q)$. It depends only on $h\bmod q$, and $\operatorname{Tr}_{qq'}=\operatorname{Tr}_q+\operatorname{Tr}_{q'}$ by the exact sequence $0\to A[z]/(q')\to A[z]/(qq')\to A[z]/(q)\to0$, whose first map is multiplication by $q$. In this notation
\[
 \widehat G'_S=\sum_j\operatorname{Tr}_{q_j}(P_\lambda)-\frac\beta N\operatorname{Tr}_{p_\lambda}(P_\lambda).
\]
As in Section~\ref{sec:bw-genfam}, the derivative of $\operatorname{Tr}_q(P_\lambda)$ in the coefficients of $q$ is the residue pairing with $P_\lambda'=p_\lambda$, which is perfect on $A[z]/(q)$; so the derivatives in the coefficients of $q_j$ vanish exactly when $q_j\mid p_\lambda$. For the same reason the variation of $\operatorname{Tr}_{p_\lambda}(P_\lambda)$ through the algebra $A[z]/(p_\lambda)$ vanishes, and
\[
 \partial_{\lambda_l}\widehat G'_S=\frac1{l+1}\Bigl(\operatorname{Tr}_E(z^{l+1})-\frac\beta N\operatorname{Tr}_{p_\lambda}(z^{l+1})\Bigr),\qquad E=\prod_jq_j,\quad0\le l\le N-1.
\]
Suppose that $q_j\mid p_\lambda$ for all $j$, and write $z^n\equiv\sum_{l<N}c_{nl}z^l$ modulo $p_\lambda$. Then $\operatorname{Tr}_E(z^n)=\sum_lc_{nl}\operatorname{Tr}_E(z^l)$ and $\operatorname{Tr}_{p_\lambda}(z^n)=\sum_lc_{nl}\operatorname{Tr}_{p_\lambda}(z^l)$, and $\operatorname{Tr}_E(1)=\beta=\frac\beta N\operatorname{Tr}_{p_\lambda}(1)$. So the equations $\partial_{\lambda_l}\widehat G'_S=0$ imply $\operatorname{Tr}_E(z^n)=\operatorname{Tr}_{p_\lambda^{\beta/N}}(z^n)$ for all $n\ge1$. By Newton's identities this means $E=p_\lambda^{\beta/N}$, as both are monic of degree $\beta$; and conversely $E=p_\lambda^{\beta/N}$ implies these equations. Hence $\Crit\widehat G'_S=G'$ as schemes.

Finally, the Behrend function is an invariant of the germ, and a smooth factor of dimension $d$ multiplies it by $(-1)^d$. So $\nu_H(p_S)=(-1)^{a_0-N}\nu_{G'}(z^N,(z^{b_j}))=(-1)^{a_0-N-1}\nu_{\Crit\widehat G_S}(x_S)$.
\end{proof}

\begin{theorem}[Pointwise McKay correspondence at $A_{N-1}$ points]\label{thm:bw-AN-sheaf}
For every $N\ge2$ and every torus-fixed point $p_S\in\Hilb^k_0(S_0)$,
\[
 (-1)^k\nu_{\Hilb^k(\CC^3)}(p_S)=(-1)^{N+1}\nu_{\Crit\widehat G_S}(x_S)=\bigl\langle w_N,\ch V_S\bigr\rangle ,
\]
with $w_N$ as in Theorem~\ref{thm:bw-AN-indices}(2). In particular Theorem~\ref{conj:AN-pointwise} holds, for every $N\ge2$, and the normalized Behrend value $(-1)^k\nu(p_S)$ depends only on the type of $S$.
\end{theorem}

\begin{proof}
The fixed scheme $H$ is the critical locus of $f|_{\mathcal U^{\CC^*_0}}$, because the restriction of $df$ to $\mathcal U^{\CC^*_0}$ is invariant and therefore lies in $T^*\mathcal U^{\CC^*_0}$. By Lemma~\ref{lem:loc}, applied to $f=\tr X[Y,Z]$ and $\CC^*_0$, by Lemma~\ref{lem:bw-parity} and by Proposition~\ref{prop:bw-fixedlocus},
\[
 \nu_{\Hilb^k(\CC^3)}(p_S)=(-1)^{k-a_0}\nu_H(p_S)=(-1)^{k+N+1}\nu_{\Crit\widehat G_S}(x_S).
\]
Theorem~\ref{thm:bw-AN-ghat} gives the second equality.
\end{proof}

\begin{corollary}[The Behrend-weighted local series in type $A$]\label{cor:bw-AN-series}
For every $N\ge2$, in all orders,
\[
 D^{(N)}(q)=\prod_{m\ge1}(1-q^m)^{-N}\sum_{v\in Q_N}w_N(v)\,q^{|v|^2/2},
\]
so that $\theta^{\mathrm{sh}}_{A_{N-1}}=\theta^{\mathrm{Lag}}_{A_{N-1}}=\frac1{N+1}[t^N]\exp\bigl((N+1)\sum_{k\ge1}(-1)^{k-1}\vartheta_{A_{k-1}}\frac{t^k}k\bigr)$.
\end{corollary}

\begin{proof}
Theorem~\ref{thm:bw-AN-sheaf}, Proposition~\ref{prop:AN-pointwise-implies} and Theorem~\ref{thm:bw-AN-indices}(3).
\end{proof}

This is the Behrend-weighted counterpart of \eqref{eq:GNS}: in the Euler characteristic a vector $v$ of the root lattice carries the weight $\zeta^{\operatorname{ht}(v)}$ (Corollary~\ref{cor:AN-GNS}), and in the Behrend-weighted series it carries its local index $w_N(v)$. For $N=2$ the corollary is Theorem~\ref{conj:node}. For $N=3,4,5$ it gives the rows $A_2$, $A_3$, $A_4$ of Table~\ref{tab:theta} as Behrend-weighted series, in all orders. It proves the values of Proposition~\ref{prop:A2A3} that rested on point counts, the normalized Behrend values $49$ and $59$ at the first fixed points of types $(4,4)$ and $(1,7)$ at $A_2$ points, and the normalized value $-4$ at the point $S_*$ of length $13$ at $A_3$ points (Remark~\ref{rem:AN-evidence}). By Theorem~\ref{thm:local-formula} the residual $g_p$ and the polynomial $R_S$ of Remark~\ref{rem:bw-residuals} therefore have Milnor fibers with the same Euler characteristic at every fixed point. Proposition~\ref{prop:bw-fixedlocus} says more: up to smooth factors, the germ of the fixed scheme at $p_S$ is the critical locus of $\widehat G_S$. The proof uses $\CC^*_0$ in an essential way, and the punctual Hilbert schemes at a point of type $D_4$ carry no such torus.

\subsection{Cartier hulls at every section}\label{sec:bw-cartier}
Fix $T\in P$, a ball $B$ around $T$ and the Weyl chart $\widetilde U=\prod_p\mathfrak h_p\times\CC^{4-\mu_T}\to B$, with origin $x_0$. By Brieskorn and Tyurina \cite{BrieskornICM,Tyurina,Slodowy} the pulled-back family $\mathcal T\times_B\widetilde U$ has a simultaneous resolution $\widehat{\mathcal T}\to\widetilde U$. This is a smooth proper family of smooth surfaces with central fiber the minimal resolution $\rho:\widehat T\to T$. Over $\widetilde U$ the local system $H^2$ is trivial. The Hodge bundle of $\widehat{\mathcal T}$ is $\pi^*T_B$, by \eqref{eq:H20} and crepancy. So for $c\in H^2(\widehat T,\ZZ)$ the section $\sigma_c$ lies in $H^0(\widetilde U,\pi^*\Omega_B)$, and $Z(\sigma_c)$ is the locus where $c$ stays of type $(1,1)$. By Bloch's semiregularity \cite{Bloch}, as in the proof of Proposition~\ref{prop:local-moduli}, $Z(\sigma_c)$ represents the deformations along $\widehat{\mathcal T}\to\widetilde U$ of a line bundle of class $c$. The vanishing lattice $R_T$ is spanned by the classes of the exceptional curves, and $W_T$ acts by the reflections in its roots, with $w^*\sigma_c=\sigma_{w^{-1}c}$ as in \eqref{eq:deck}.

\begin{theorem}[Cartier hulls]\label{thm:bw-cartier}
Let $L$ be an invertible sheaf on $T$, let $Z\subset T$ be finite of length $n$ with $Z\cap\operatorname{Sing}T=\varnothing$, and put $c=c_1(\rho^*L)$.
\begin{enumerate}
\item $c$ is orthogonal to $R_T$. The section $\sigma_c$ is $W_T$-invariant and descends to a closed holomorphic one-form $d\Phi_c$ on $B$, where $\Phi_c$ is holomorphic and extends the chain integral of $c$ from $B\setminus\Delta$. Moreover $Z(\sigma_c)=\pi^{-1}(\Crit\Phi_c)$.
\item Near $F=i_*(L\otimes I_Z)$ the moduli space is isomorphic to $\Crit\Phi_c\times_B\Hilb^n(\mathcal T_B/B)$, and the second factor is smooth over $B$ of relative dimension $2n$ near $Z$. Hence $\nu_M(F)=\nu_{\Crit\Phi_c}(T)$.
\item For every perfect $Z\subset T$, also at the singular points, $\nu_M(i_*(L\otimes I_Z))=\nu_{\Crit\Phi_c}(T)$.
\end{enumerate}
\end{theorem}
\begin{proof}
(1) The bundle $\rho^*L$ is trivial near the exceptional curves, so $c\cdot E=0$ for each of them, and $c$ is fixed by $W_T$. Hence $\sigma_c$ is a $W_T$-invariant holomorphic map $\widetilde U\to T^*B$ over $B$, and it descends to a holomorphic section $A_c$ of $\Omega_B$, since $\widetilde U/W_T=B$. Off $\Delta$, $A_c=d\Phi_c$ by Lemma~\ref{lem:dPhi}. So $A_c$ is closed, and on the ball it is the differential of a holomorphic function. Finally $\sigma_c=\pi^*A_c$, so the zero schemes correspond.

(2) Let $F_A$ be a deformation of $F$ over an Artinian local $\CC$-algebra $A$. By Lemma~\ref{lem:artinian-support} and Corollary~\ref{cor:hyperplane-support}, $F_A=i_{A*}G_A$ with support $T_A\in B(A)$. Away from $Z$, $G_A$ is invertible, since it deforms an invertible module. Near $Z$ the family $T_A$ is smooth, and the proof of Proposition~\ref{prop:smooth-hull}, which is local along $Z$, gives $G_A=L_A\otimes I_{Z_A}$ with $L_A=j_*j^*G_A$ invertible and $Z_A\subset T_A$ finite and flat. As in Proposition~\ref{prop:local-moduli}, the deformation functor of $F$ is the fiber product over $\operatorname{Def}_T=\widehat{(B,T)}$ of the functor of invertible deformations of $L$ and the relative Hilbert functor of $\mathcal T_B/B$ at $Z$. The latter is formally smooth of relative dimension $2n$ (Lemma~\ref{lem:HB}). Since $H^1(\OO_T)=0$, an invertible deformation of $L$ over $T_A$ is unique when it exists. So the first functor is the subfunctor of those $T_A\in B(A)$ over which $L$ extends. We show that it is $\Crit\Phi_c$.

Put $A'=A\otimes_{\OO_{B,T}}\OO_{\widetilde U,x_0}$. The fiber of $\widetilde U\to B$ over $T$ is the point $x_0$, so $A'$ is a local Artinian algebra, finite and flat over $A$, and $A\to A'$ is faithfully flat. Let $T_{A'}=T_A\otimes_AA'$, which is the pullback of the family along an $A'$-point of $\widetilde U$, and let $\widehat T_{A'}$ be the pullback of $\widehat{\mathcal T}$.

\emph{Step 1: $L$ extends over $T_{A'}$ if and only if $\rho^*L$ extends over $\widehat T_{A'}$.} One direction is pullback. Conversely, let $N'$ extend $\rho^*L$. On the preimage of a Stein neighborhood of $\operatorname{Sing}T$ the extensions of the trivial bundle are classified successively by $H^1(\OO)\otimes J=0$, because the singularities are rational. So $N'$ is trivial there. Since $\rho_*\OO_{\widehat T_{A'}}=\OO_{T_{A'}}$ by cohomology and base change, $\rho_*N'$ is an invertible deformation of $L$.

\emph{Step 2.} By Bloch's semiregularity, $\rho^*L$ extends over $\widehat T_{A'}$ if and only if the $A'$-point lies in $Z(\sigma_c)=\pi^{-1}(\Crit\Phi_c)$. Since $A\to A'$ is injective, this holds if and only if $T_A\in\Crit\Phi_c(A)$.

\emph{Step 3: $L$ extends over $T_A$ if and only if it extends over $T_{A'}$.} One direction is base change. Conversely, induct on the length of $A$. Let $0\to J\to A\to\bar A\to0$ be a small extension. By induction $L$ extends to $L_{\bar A}$ over $T_{\bar A}$. The obstruction to extending $L_{\bar A}$ over $T_A$ lies in $H^2(\OO_T)\otimes J$. It is the product of the Kodaira--Spencer class of $T_A$ over $T_{\bar A}$ with the Atiyah class of $L_{\bar A}$ \cite{HuybrechtsThomas}, and so it is functorial in the extension. Base change to $A'$ gives the square-zero extension $A'\to\bar A'$ with kernel $J\otimes_AA'=J\otimes_\CC Q$, where $Q=A'/\fm_AA'$. The induced map of obstruction spaces is $H^2(\OO_T)\otimes J\to H^2(\OO_T)\otimes J\otimes Q$, $j\mapsto j\otimes1$, which is injective. Over $\bar A'$ the extension of $L$ is unique, so it is $L_{\bar A}\otimes\bar A'$, which extends over $T_{A'}$ by hypothesis. So the image of the obstruction vanishes, and therefore the obstruction itself vanishes.

The three steps identify the subfunctor with $\Crit\Phi_c$. Both sides of (2) pro-represent the same functor, because $F$ is simple, so Artin approximation \cite{Artin} gives the isomorphism of germs. The Behrend function is multiplicative, and the smooth factor has even relative dimension.

(3) Combine (2) for $n=0$ with Theorem~\ref{thm:perfect}.
\end{proof}

The theorem removes the compactness hypothesis of Theorem~\ref{thm:smooth-sections} from the pointwise comparison, and it covers Cartier hulls on singular sections.

\subsection{The reduction}\label{sec:bw-reduction}
For each twist orbit $(\mu,x)$ choose a character $v_{\mu,x}$ in it, and let $\pi_M:M_X(v_{\mu,x})\to P$ be the support map. Define the \emph{sheaf function}
\[
 f^{\mathrm{sh}}=\eta(q)^{55}\sum_{\mu,x}\bigl(\pi_{M*}\nu_{M_X(v_{\mu,x})}\bigr)\,q^xe_\mu .
\]
Twisting by $\OO_X(H)$ identifies the moduli spaces of a twist orbit compatibly with the support maps, so $f^{\mathrm{sh}}$ does not depend on the choices. By Behrend's theorem and functoriality of the Euler integral, $\int_Pf^{\mathrm{sh}}\,de=\eta^{55}h^{\mathrm{DT}}_1$.

\begin{theorem}[Reduction to the discriminant]\label{thm:bw-reduction}
\begin{enumerate}
\item $f^{\mathrm{sh}}=f^{\mathrm{per}}$ on $U=P\setminus\Delta$.
\item Put $\delta=f^{\mathrm{sh}}-f^{\mathrm{per}}$. Then
\[
 \eta^{55}h^{\mathrm{DT}}_1-\NN_X=\int_\Delta\delta\,de .
\]
\item $\operatorname{CC}(\delta)=\sum_{\bar S\subset\Delta}c_S\,[T^*_{\bar S}P]$, and $\delta=0$ if and only if every $c_S$ vanishes. Proceeding from the strata of largest dimension, each $c_S$ is determined by the value of $\delta$ at a general point of $S$.
\end{enumerate}
\end{theorem}
\begin{proof}
(1) Let $T\in U$. The sheaves supported on $T$ are $i_*(L\otimes I_Z)$ with $L\in\Pic(T)=\operatorname{NS}(T)$ and $Z$ finite. By Theorem~\ref{thm:bw-cartier}, or Proposition~\ref{prop:local-moduli}, $\nu_M=\nu_{\Crit\Phi_{c_1(L)}}(T)$ at every such sheaf. The Euler integral over $Z$ gives $\prod_k(1-q^k)^{-55}$, and with the normalization of the proof of Theorem~\ref{thm:smooth-sections},
\[
 f^{\mathrm{sh}}(T)=\sum_c\nu_{\Crit\Phi_c}(T)\,q^{m(c)}e_{\mu(c)} .
\]
This is $f^{\mathrm{per}}(T)$ by Corollary~\ref{cor:bw-period-local}(1). (2) follows from (1), Theorem~\ref{thm:bw-period} and $\int_Pf^{\mathrm{sh}}\,de=\eta^{55}h^{\mathrm{DT}}_1$. (3) $\operatorname{CC}$ is an isomorphism and $\delta$ vanishes on $U$.
\end{proof}

\begin{corollary}\label{cor:bw-modularity}
If $\delta$ vanishes on $\Delta$, then $\eta^{55}h^{\mathrm{DT}}_1=\NN_X$. Hence $h^{\mathrm{DT}}_1=Z^{\mathrm{GSY}}$ by Theorem~\ref{thm:periodseries}, and $h^{\mathrm{DT}}_1$ is a vector-valued modular form of weight $-3/2$, as predicted.
\end{corollary}

\begin{remark}[What the reduction removes]\label{rem:bw-removed}
The proof of Corollary~\ref{cor:bw-modularity} uses neither Hypothesis~\ref{hyp:D}, nor Hypotheses~\ref{hyp:S}, \ref{hyp:Sprime} and~\ref{hyp:Iprime}, nor the compactness hypothesis of Theorem~\ref{thm:smooth-sections}. It also needs no global assembly. The comparison is pointwise, so hull types, distributions of points, monodromy cosets, classes inside and outside the vanishing lattices, overlaps of local charts and closures of strata are all summed in $\delta(T)$; the problems of Theorem~\ref{thm:assembly} and Remark~\ref{rem:outside} do not arise. These hypotheses remain useful as tools for evaluating the two sides. All the remaining content is concentrated in the vanishing of $\delta$ along $\Delta$, which we now localize further.
\end{remark}

\subsection{The local form of the correspondence}\label{sec:bw-local}
Let $T\in\Delta$ and $x$ be as above, and let $\rho:\widehat T\to T$ be the minimal resolution, with exceptional curves $E_j$ spanning $R_T=\bigoplus_p\Lambda_p$. On $R_T\otimes\QQ$ we use the positive definite form $(a,b)=-a\cdot b$, so the $E_j$ are the simple roots. We identify $R_T^\vee=\operatorname{Hom}(R_T,\ZZ)$ with the weight lattice. For $c\in H^2(\widehat T,\ZZ)$ let $\lambda(c)\in R_T^\vee$ be the functional $E_j\mapsto c\cdot E_j$, the degrees of a line bundle of class $c$ on the exceptional curves. Then $c=\beta-\lambda(c)$ with $\beta\perp R_T$ rational, $m(c)=m(\beta)+\frac12|\lambda(c)|^2$, and $\lambda(wc)=w\lambda(c)$. A weight $\lambda$ is dominant if $(\lambda,E_j)\ge0$ for all $j$, that is, if the line bundles of class $c$ are nef on the exceptional curves.

\begin{lemma}[Hulls and orbits]\label{lem:bw-decomposition}
\begin{enumerate}
\item The reflexive sheaves of rank one on $T$ correspond to the elements of the class group, and $\operatorname{Cl}(T)=\operatorname{NS}(\widehat T)/R_T$. The class $\omega(R)=\lambda(c)\bmod R_T\in R_T^\vee/R_T=\bigoplus_p\operatorname{Cl}(\widehat{\OO}_{T,p})$ of $R$ collects its completed local classes, where $\widehat{\OO}_{T,p}$ denotes the completion of the local ring. The sheaf $R$ is invertible if and only if $\omega(R)=0$.
\item The classes at $x$ that are Hodge and map to $R$ form the $W_T$-stable coset $c+R_T\subset\operatorname{NS}(\widehat T)$. The map $\lambda$ identifies its $W_T$-orbits with the $W_T$-orbits in $\omega(R)+R_T\subset R_T^\vee$, and the component $\beta$ is constant on the coset.
\item Twisting $R$ by $\OO_T(1)$ corresponds to $c\mapsto c+h$, which preserves $\lambda$, $m-m(\beta)$ and $\mu$.
\end{enumerate}
\end{lemma}
\begin{proof}
On a normal surface with rational singularities, Weil divisors correspond to divisors on $\widehat T$ modulo exceptional ones, $\Pic(\widehat T)=\operatorname{NS}(\widehat T)$ since $H^1(\OO_{\widehat T})=0$, and the completed local class group of a rational double point is the discriminant group of its root lattice \cite[Section~14]{Lipman}. Invertibility is detected after completion by faithful flatness. At a point over $T$ the Hodge structure is that of $\widehat T$, so the Hodge classes at $x$ are $\operatorname{NS}(\widehat T)$. The rest is linear algebra.
\end{proof}

The next lemma is the McKay dictionary between Weyl orbits and submodules of the hull.

\begin{lemma}[Lipman--Kato]\label{lem:bw-lipman}
Let $p$ be a singular point of type $Y$, let $\omega\in\Lambda_Y^\vee/\Lambda_Y$, and let $\omega_0$ be the dominant weight of smallest norm in $\omega+\Lambda_Y$, which is $0$ or minuscule. Let $V$ be a small Stein neighborhood of $p$.
\begin{enumerate}
\item Every $W_Y$-orbit in $\omega+\Lambda_Y$ contains exactly one dominant weight $\lambda$, and $\lambda-\omega_0$ is a nonnegative combination of simple roots.
\item For each weight $\lambda$ there is a unique line bundle $N_\lambda$ on $\rho^{-1}(V)$ with degrees $\lambda$. If $\lambda$ is dominant, then $R^1\rho_*N_\lambda=0$, and $N_\lambda=N_{\omega_0}(-D)$ with $D=\lambda-\omega_0$ viewed as an effective exceptional divisor. The module $G_\omega=\rho_*N_{\omega_0}$ is the reflexive module of class $\omega$, and $\rho_*N_\lambda\subset G_\omega$.
\item $\length\bigl(G_\omega/\rho_*N_\lambda\bigr)=\frac12\bigl(|\lambda|^2-|\omega_0|^2\bigr)$.
\item For $\omega=0$ the submodules $\rho_*N_\lambda=\rho_*\OO(-D)$ are the complete $\fm$-primary ideals $I$ for which $I\OO_{\widehat T}$ is invertible, and $D$ runs over the antinef cycles.
\end{enumerate}
\end{lemma}
\begin{proof}
(1) The closed dominant chamber is a fundamental domain for $W_Y$, and in each coset of $\Lambda_Y$ the minuscule weight, or $0$, is the unique minimal dominant weight for the dominance order \cite[Sections~10.3 and~13]{Humphreys}. (2) Since $H^1(\OO_{\rho^{-1}(V)})=0$, line bundles on $\rho^{-1}(V)$ are classified by their degrees \cite[Section~14]{Lipman}. Twisting by $\OO(-D)$ adds $D$ to the degree functional, because $-D\cdot E_j=(D,E_j)$. The vanishing for nef line bundles is \cite[Theorem~12.1]{Lipman}. The full sheaf of a rank-one reflexive module over a rational double point has degree functional the corresponding minuscule weight \cite{ArtinVerdier}, which gives $G_\omega$. (3) From $0\to N_\lambda\to N_{\omega_0}\to N_{\omega_0}|_D\to0$, the vanishing of $H^1$ for $N_\lambda$ and $N_{\omega_0}$, and Riemann--Roch on $D$ with $K\cdot D=0$:
\[
 \length=\chi(N_{\omega_0}|_D)=(\omega_0,D)+\tfrac12(D,D)=\tfrac12\bigl(|\omega_0+D|^2-|\omega_0|^2\bigr).
\]
This is Kato's Riemann--Roch for the cycle $D$ \cite{Kato}. (4) is Lipman's correspondence between complete ideals and antinef cycles \cite[Section~18]{Lipman}.
\end{proof}

By Lemma~\ref{lem:bw-decomposition}, at $T$ the period function splits over the hulls $R$, and by Lemma~\ref{lem:bw-lipman} the $W_T$-orbits of classes over $R$ are indexed by the dominant $\lambda\in\omega(R)+R_T$, that is, by the submodules $\rho_*N_\lambda$ of $R$ at the singular points. Write $c_\lambda$ for the class over $R$ with $\lambda(c_\lambda)=\lambda$ and $O_\lambda$ for its orbit. On the sheaf side, Theorem~\ref{thm:perfect} splits off the modifications at smooth points of $T$, whose Euler integral is $\prod_k(1-q^k)^{-e(T\setminus\operatorname{Sing}T)}$, and $e(T\setminus\operatorname{Sing}T)=55-\mu_T-s_T$, where $s_T$ is the number of singular points.

\begin{conjecture}[Behrend-weighted McKay correspondence]\label{conj:bwmc}
For every $T\in\Delta$ and every reflexive sheaf $R$ of rank one on $T$,
\begin{equation}\label{eq:bwmc}
 \prod_{k\ge1}(1-q^k)^{\mu_T+s_T}\sum_{F}\nu_M(i_*F)\,q^{\length(R/F)}
 =\sum_{\lambda}f^{\mathrm{loc}}_{O_\lambda}(T)\,q^{\frac12(|\lambda|^2-|\omega_0|^2)},
\end{equation}
where on the left $F$ runs over the subsheaves $F\subset R$ with $R/F$ finite and supported on $\operatorname{Sing}T$, and the sum is the Euler integral over this punctual Quot scheme. On the right $\lambda$ runs over the dominant weights in $\omega(R)+R_T$.
\end{conjecture}

In words: the Behrend-weighted count of all punctual submodules of the hull, corrected by the Euler characteristic of the resolution, equals the count of the complete submodules $\rho_*N_\lambda$, each weighted by the local index of the Lagrangian of its exceptional class. The unweighted analogue is the theorem of Gyenge, N\'emethi and Szendr\H oi and of Nakajima \eqref{eq:GNS}: grouped by orbits, the root-of-unity weights $\sum_{v\in W\lambda}\zeta^{\operatorname{ht}(v)}$ take the place of the local indices.

\begin{proposition}\label{prop:bw-equivalent}
Conjecture~\ref{conj:bwmc} implies that $\delta=0$, and hence the conclusions of Corollary~\ref{cor:bw-modularity}.
\end{proposition}
\begin{proof}
Multiply \eqref{eq:bwmc} by $q^{m(R)}e_{\mu(R)}$, where $m(R)=m(c_{\omega_0})$, and sum over $R\in\operatorname{Cl}(T)$ modulo twists. Here $m(R)$ is the exponent of $i_*R$: since $R\rho_*N_{\omega_0}=R$, Grothendieck--Riemann--Roch for $i\circ\rho$ computes the character of $i_*R$ from the class $c_{\omega_0}$ exactly as on a smooth section, and a quotient of length $\ell$ raises the exponent by $\ell$. On the left this gives $f^{\mathrm{sh}}(T)$, by Theorem~\ref{thm:perfect} and the factorization of the Euler integral over the singular and the smooth points. Note that $\prod_k(1-q^k)^{55-e(T\setminus\operatorname{Sing}T)}=\prod_k(1-q^k)^{\mu_T+s_T}$. On the right it gives $f^{\mathrm{per}}(T)$, by Corollary~\ref{cor:bw-period-local}(2), Lemma~\ref{lem:bw-decomposition} and $m(c_\lambda)=m(R)+\frac12(|\lambda|^2-|\omega_0|^2)$, which is Lemma~\ref{lem:bw-lipman}(3).
\end{proof}

\begin{corollary}[Leading terms of Cartier hulls]\label{cor:bw-leading}
For every $T\in\Delta$ and every invertible $R$ the constant terms of \eqref{eq:bwmc} agree: $\nu_M(i_*R)=f^{\mathrm{loc}}_{O_0}(T)=\nu_{\Crit\Phi_c}(T)$.
\end{corollary}
\begin{proof}
On the left only $F=R$ has colength zero. On the right $\lambda=\omega_0=0$, the class $c$ is $W_T$-invariant, and its orbit Lagrangian is the graph of $d\Phi_c$ on $B$ (Theorem~\ref{thm:bw-cartier}(1)). Apply Lemma~\ref{lem:bw-behrend} and Theorem~\ref{thm:bw-cartier}(2).
\end{proof}

\begin{remark}[The resolved side]\label{rem:bw-resolved}
For dominant $\lambda$ the line bundle of class $c_\lambda$ extends along $\widehat{\mathcal T}\to\widetilde U$ exactly over $Z(\sigma_{c_\lambda})$, by Bloch's semiregularity. On every nearby fiber its degrees on the exceptional curves are $(\lambda,\alpha)\ge0$ for positive roots $\alpha$, so $R^1\rho_*=0$ there \cite[Theorem~12.1]{Lipman}. Hence $\rho_*$ of the extended line bundle is flat over $Z(\sigma_{c_\lambda})$ and commutes with base change. It defines a morphism $Z(\sigma_{c_\lambda})\to M$ sending $x_0$ to the sheaf with hull $R$ and complete submodule $\rho_*N_\lambda$ at the singular points. This is a McKay correspondence in families. Where the orbit Lagrangian is immersed, Corollary~\ref{cor:bw-period-local}(3) makes the right side of \eqref{eq:bwmc} the Behrend count of these Hodge loci of exceptional classes. The resolution $\widehat T$ has Euler number $55$ for every $T\in P$, which is why the same factor $\eta^{55}$ serves all sections. For $\lambda\ne\omega_0$ the morphism is not a local isomorphism onto $M$, because the punctual submodules near $\rho_*N_\lambda$ need not be complete. Conjecture~\ref{conj:bwmc} asserts that, after Behrend weighting and the factor $\prod(1-q^k)^{\mu_T+s_T}$, the non-complete submodules account exactly for the difference.
\end{remark}

\subsection{Non-free hulls}\label{sec:bw-nonfree}
At a node with vanishing class $\delta$, the reflexive module of the odd class is $M_1=\operatorname{coker}\begin{psmallmatrix}x&z\\z&y\end{psmallmatrix}$ on $xy=z^2$, the module $\CC[[u,v]]^{\mathrm{odd}}$ of Section~\ref{sec:odd}.

\begin{lemma}[Deformations of the odd module]\label{lem:bw-odd-module}
Let $R_0=\CC\{x,y,z\}/(xy-z^2)$. For an Artinian local $\CC$-algebra $A$ let $D(A)$ be the set of pairs $(t_A,M_A)$, where $t_A\in\fm_A$ and $M_A$ is an $A$-flat deformation of $M_1$ over $\CC\{x,y,z\}\otimes A/(xy-z^2+t_A)$, up to isomorphism of modules. Then $D$ is pro-represented by the double cover $\CC_s\to\CC_t$, $t=s^2$, with universal module $\operatorname{coker}\begin{psmallmatrix}x&z+s\\z-s&y\end{psmallmatrix}$.
\end{lemma}
\begin{proof}
We first work after completion. Let $P_A=A[[x,y,z]]$.
An $A$-flat deformation of $M_1$ has a two-generator free
$P_A$-presentation of length one: lift its presentation on the
special fiber, and apply the local flatness criterion to the
kernel. Since $xy-z^2+t_A$ annihilates the cokernel, this
presentation extends to a matrix factorization of that element.

The relative Faltings--Kn\"orrer equivalence, over the complete
local coefficient ring $A[[z]]$, identifies it up to contractible
blocks with a one-variable factorization $(P,Q)$ of $z^2-t_A$
whose special fiber is $(z,z)$. The cokernel of $P$ is finite
and flat of rank one over $A$: modulo $\mathfrak m_A$ its
presentation is multiplication by $z$, and a power of $z$
annihilates the cokernel. Let $-s_A$ be the action of $z$ on
this free rank-one $A$-module. Then $s_A^2=t_A$, the presentation
is equivalent to $z+s_A$, and its companion is $z-s_A$.
Applying the Faltings--Kn\"orrer functor gives
\[
 M_A\cong\operatorname{coker}
 \begin{pmatrix}x&z+s_A\\z-s_A&y\end{pmatrix}.
\]
Contractible summands cancel because the presentation on the
special fiber is minimal. The relative equivalence used here
is stated over complete local coefficient rings in
\cite[Theorem~4(ii)]{BertinRosay}.

The parameter is unique. On the punctured node, covered by
$D(x)\cup D(y)$, the transition of $M_{s_A}$ is
$-(z-s_A)/x$. For $s_A^2=(s'_A)^2=t_A$, the logarithm of the
ratio of these transitions is
\[
 -(s_A-s'_A)\sum_{j\geq0}
       \frac{t_A^j}{(2j+1)z^{2j+1}}.
\]
In
$H^1(U_A,\mathcal O)=
 R_A[x^{-1},y^{-1}]/(R_A[x^{-1}]+R_A[y^{-1}])$
the sum has coefficient one at $z/(xy)$, using
$z^2=xy+t_A$. The logarithm identifies line bundle deformations
trivial on the special fiber with their additive cohomology
classes: units of $R_0=H^0(U_0,\mathcal O)$ lift to units of
$R_A=H^0(U_A,\mathcal O)$. An isomorphism therefore forces
$s_A=s'_A$. This calculation also shows that the parameter
commutes with every Artinian base change.

For the analytic local ring, the same uniqueness holds after
completion, and Artin approximation descends the formal
isomorphism of the finite presentations to an analytic one.
Thus the construction gives a natural bijection between
$D(A)$ and the elements $s_A\in\mathfrak m_A$ with
$t_A=s_A^2$, proving the asserted pro-representability and
the universal formula.
\end{proof}

\begin{theorem}[Non-free hulls at nodes]\label{thm:bw-nonfree}
Let $T\in P$, and let $R$ be a reflexive sheaf of rank one on $T$ that is invertible at every singular point of $T$ except at some nodes $p_1,\dots,p_r$. Let $c$ be the class of the nef line bundle $N$ with $\rho_*N=R$, so that $\lambda(c)$ is the minuscule weight at each $p_i$. Put $V=\prod_i\mathfrak h_{p_i}\times\prod_{p\ne p_i}B_p\times\CC^{4-\mu_T}$, a partial quotient of $\widetilde U$. Then $\sigma_c$ descends to a section $\bar\sigma_c$ of $\pi_V^*\Omega_B$ on $V$, and:
\begin{enumerate}
\item near $i_*R$ the moduli space is isomorphic to the germ of $Z(\bar\sigma_c)$ at the origin $\bar x_0$ of $V$;
\item $(\pi_V,\bar\sigma_c):V\to T^*B$ is an immersion at $\bar x_0$;
\item $\nu_M(i_*R)=\nu_{Z(\bar\sigma_c)}(\bar x_0)=f^{\mathrm{loc}}_{O_{\omega_0}}(T)$, which is the constant term of \eqref{eq:bwmc}.
\end{enumerate}
\end{theorem}
\begin{proof}
The stabilizer of $c$ in $W_T$ is $\prod_{p\ne p_i}W_p$, because $\lambda(c)$ is minuscule at the nodes and $0$ at the other points. This is the group of $\widetilde U\to V$, so $\sigma_c$ descends.

(1) Over $V$ the nodes have simultaneous resolutions, since $V$ contains the Weyl covers $\mathfrak h_{p_i}$ of their versal bases. This gives a family $\mathcal T'\to V$ whose central fiber $T'$ is $T$ with the nodes $p_i$ resolved, and whose fibers have only the remaining singularities, at which $R$ is invertible. Let $\rho':T'\to T$ be the contraction. The line bundle $N$ descends to $T'$, since it is invertible near the other singular points. The proof of Theorem~\ref{thm:bw-cartier}(2) applies to $N$ on $\mathcal T'\to V$, with $\widetilde U\to V$ in place of $\widetilde U\to B$: $N$ extends over an $A$-point $y_A$ of $V$ if and only if $y_A\in Z(\bar\sigma_c)(A)$, and the extension $N_A$ is unique.

Let $F_A$ deform $i_*R$ over $A$, with support $T_A\in B(A)$ (Lemma~\ref{lem:artinian-support}). The germ of $T_A$ at $p_i$ is the pullback of the semi-universal deformation along $T_A$, by Proposition~\ref{hyp:V} and the holomorphic Morse lemma (proof of Proposition~\ref{prop:rootcycle}). So Lemma~\ref{lem:bw-odd-module} attaches to the local module of $F_A$ at $p_i$ a unique $A$-point $s_i$ of $\mathfrak h_{p_i}$ over $T_A$. Together with $T_A$ these define $y_A\in V(A)$. Near the exceptional curve over $p_i$ the bundle $N$ has a unique extension over $y_A$, and $\rho'_*$ of it is a family of deformations of $M_1$. By Lemma~\ref{lem:bw-odd-module} this family is the universal one, up to the deck involution $s_i\mapsto-s_i$ of $\CC_s$ over $\CC_t$, which preserves the points over $T_A$; after composing with it we may assume that it is isomorphic to the local module of $F_A$. Away from the nodes $F_A$ is invertible. Gluing along punctured neighborhoods of the nodes gives an invertible deformation $N_A$ of $N$ over $y_A$, so $y_A\in Z(\bar\sigma_c)$ and $F_A\cong i_*\rho'_*N_A$. Conversely every $A$-point of $Z(\bar\sigma_c)$ gives the flat family $i_*\rho'_*N_A$; flatness holds because $R^1\rho'_*N_A=0$, as in Remark~\ref{rem:bw-resolved}. These constructions are inverse to each other, by the uniqueness statements. Hence the germ of $Z(\bar\sigma_c)$ pro-represents the deformation functor of the simple sheaf $i_*R$, and Artin approximation gives~(1).

(2) The rational class $c'=c+\frac12\sum_i(c\cdot\delta_i)\delta_i$ is orthogonal to $R_T$, so by Theorem~\ref{thm:bw-cartier}(1), applied to $2c'$, and Proposition~\ref{prop:rootcycle} we get $\sigma_c=\pi^*d\Phi_{c'}-\frac12\sum_i(c\cdot\delta_i)\,s_i\tau_i$, as in Lemma~\ref{lem:coset}. Here $c\cdot\delta_i=\pm1$, and $\tau_i(\bar x_0)$ spans $\langle\ev_{p_i}\rangle$. The $s_i$-derivative of $\pi^*d\Phi_{c'}$ vanishes at $\bar x_0$, because $t_i=s_i^2$. The evaluations at distinct singular points are independent on $H^0(\omega_T)=H^0(\OO_T(1))$. So the derivative of $\bar\sigma_c$ is injective on the span of the $\partial_{s_i}$, which is the kernel of $d\pi_V$ at $\bar x_0$.

(3) The first equality is (1), and the second is Corollary~\ref{cor:bw-period-local}(3) with (2), since the stabilizer of $c$ is the group of $\widetilde U\to V$.
\end{proof}

\begin{proposition}[Minuscule orbits are immersed]\label{prop:bw-minuscule}
Let $p$ be a singular point of type $A_n$ or $D_4$ and $\omega$ a minuscule weight with stabilizer $W_\omega$. Then the derivative at the origin of the orbit Lagrangian $\bar\iota:\mathfrak h_p/W_\omega\times(\cdots)\to T^*B$ is injective on the $\mathfrak h_p/W_\omega$-factor.
\end{proposition}
\begin{proof}
Let $q_1,\dots,q_\mu$ be basic invariants of $W_p$ of degrees $d_1\le\dots\le d_\mu$. By Lemma~\ref{lem:leadingterms}, extended by linearity to rational classes, the $d\lambda_j$-component of $\sigma_\omega$ has leading form $\sum_kM_{kj}(t)\,\partial_\omega q_k(t)$ of degree $\mathsf h+1-d_j=d_{\mu+1-j}-1$, with $M(0)$ invertible and mixing only equal degrees. The other terms have higher degree. The invariant part $\sigma_\beta=\pi^*d\Phi_\beta$ has vanishing $t$-derivative at the origin, since all $q_k$ have degree at least two. Let $\fm_\omega$ be the augmentation ideal of $\CC[\mathfrak h]^{W_\omega}$. Order the generators of $\fm_\omega/\fm_\omega^2$ and the components of $\bar\iota$ by degree. A component of leading degree $D$ involves only generators of degree at least $D$, so the Jacobian is block triangular, and its diagonal blocks are given by the leading forms. Hence the derivative is injective if, in each degree, $\fm_\omega/\fm_\omega^2$ is spanned by the images of the $q_k$ and the $\partial_\omega q_k$.

\emph{Type $A_n$.} Take $\mathfrak h=\{\sum a_i=0\}\subset\CC^{n+1}$, $q_k=P_{k+1}$ the power sums, and $\omega=\omega_k$ with $W_\omega=S_I\times S_{I^c}$, $|I|=k$. Then $\fm_\omega/\fm_\omega^2$ has basis $P^I_1,\dots,P^I_k,P^{I^c}_2,\dots,P^{I^c}_{n+1-k}$, the power sums over $I$ and $I^c$. Modulo decomposables, $P_D\equiv P^I_D+P^{I^c}_D$ and
\[
 \partial_\omega P_{D+1}=(D+1)\Bigl(P^I_D-\tfrac k{n+1}P_D\Bigr)\equiv(D+1)\Bigl(\bigl(1-\tfrac k{n+1}\bigr)P^I_D-\tfrac k{n+1}P^{I^c}_D\Bigr),
\]
where a power sum of degree above the size of its index set is decomposable. In degree one $\partial_\omega P_2$ gives $P^I_1$. In a degree $D\ge2$ in which both $P^I_D$ and $P^{I^c}_D$ are generators, we have $D\le\frac{n+1}2\le n$, and the two displayed forms are independent, since $\det\begin{psmallmatrix}1&1\\1-\kappa&-\kappa\end{psmallmatrix}=-1$. If only one is a generator, $P_D$ alone gives it.

\emph{Type $D_4$.} By triality we may take $\omega=e_1$, with $W_\omega=W(D_3)$ acting on $t_2,t_3,t_4$. Then $\fm_\omega/\fm_\omega^2$ has basis $t_1$, $P'_2$, $t_2t_3t_4$, $P'_4$, where $P'_k=t_2^k+t_3^k+t_4^k$. With $q=(\sum t_i^2,\sum t_i^4,t_1t_2t_3t_4,\sum t_i^6)$ we get $\partial_{e_1}q_1=2t_1$, $\partial_{e_1}q_3=t_2t_3t_4$, $q_1\equiv P'_2$ and $q_2\equiv P'_4$.
\end{proof}

The proof of Theorem~\ref{thm:bw-nonfree} uses the node only through Lemma~\ref{lem:bw-odd-module}. We now prove its analogue at every point of type $A_n$.

\begin{lemma}[Rank-one reflexive modules at $A_n$ points]\label{lem:bw-An-module}
Let $n\ge1$, $1\le k\le n$ and $m=\min(k,n+1-k)$. Let $R_0=\CC\{x,y,z\}/(xy-z^{n+1})$, and let $M_k=\coker\varphi_k$ with $\varphi_k=\begin{psmallmatrix}x&z^k\\z^{n+1-k}&y\end{psmallmatrix}$. Let $\mathfrak h=\{a\in\CC^{n+1}:\sum_ia_i=0\}$, $W=S_{n+1}$ and $W_k=S_k\times S_{n+1-k}$. Identify $\mathfrak h/W$ with the monic polynomials $P$ of degree $n+1$ whose roots add up to zero, which parametrize the semi-universal deformation $xy-P(z)$, and $\mathfrak h/W_k$ with the pairs $(p,q)$ of monic polynomials of degrees $k$ and $n+1-k$ with $pq\in\mathfrak h/W$. For an Artinian local $\CC$-algebra $A$ let $D_k(A)$ be the set of pairs $(P_A,M_A)$, where $P_A$ is an $A$-point of $\mathfrak h/W$ and $M_A$ is an $A$-flat deformation of $M_k$ over $\CC\{x,y,z\}\otimes A/(xy-P_A(z))$, up to isomorphism of modules. Then $D_k$ is pro-represented by $\mathfrak h/W_k$, with universal module
\[
 \coker\begin{pmatrix}x&p(z)\\q(z)&y\end{pmatrix}\quad\text{over}\quad xy-p(z)q(z).
\]
Moreover, every family of deformations of $M_k$ over $\mathfrak h/W_k$ that lies over the map $(p,q)\mapsto pq$ is universal.
\end{lemma}
\begin{proof}
For fixed $P_A$ the automorphisms of a deformation are the units of the ring, which lift, so $D_k$ is pro-representable, as in Lemma~\ref{lem:bw-odd-module}. A deformation of the maximal Cohen--Macaulay module $M_k$ is the cokernel of a lift of the matrix factorization $(\varphi_k,\psi_k)$, $\psi_k=\operatorname{adj}\varphi_k$ \cite{Eisenbud}. Put $I=(x,y,z^m)$. It is the ideal generated by the entries of $\varphi_k$ and $\psi_k$, and $R_0/I=\CC[z]/(z^m)$.

\emph{The tangent space.} Over $A=\CC[\varepsilon]$ write $P_A=z^{n+1}+\varepsilon g$, with $g$ of degree at most $n-1$. A lift satisfies $(\varphi_k+\varepsilon\varphi_1)(\psi_k+\varepsilon\psi_1)=(xy-z^{n+1}-\varepsilon g)\cdot1$, so $-g$ is the $(1,1)$-entry of $\varphi_k\psi_1+\varphi_1\psi_k$, which lies in $I$. Hence $z^m$ divides $g$. The deformations with $g=0$ form $\Ext^1_{R_0}(M_k,M_k)$. As $R_0$ is a two-dimensional Gorenstein ring with an isolated singularity, Auslander--Reiten duality makes this space dual to the stable endomorphism ring $\underline\End(M_k)$ \cite{Auslander,Yoshino}. Now $M_k\cong(x,z^{n+1-k})$, through $m_1\mapsto z^{n+1-k}$ and $m_2\mapsto-x$, and the endomorphisms that factor through free modules are the multiplications by the elements of $M_kM_k^{-1}=x^{-1}(x,z^{n+1-k})(x,z^k)=I$. So $\underline\End(M_k)=R_0/I$ has dimension $m$, and $\dim T_{D_k}\le m+(n-m)=n=\dim\mathfrak h/W_k$.

\emph{The family.} The matrix factorization of the statement lies over the pullback $xy-pq$ of the semi-universal family, so it defines a morphism $\mathfrak h/W_k\to D_k$. Its tangent map sends $(\delta p,\delta q)$ to $g=z^{n+1-k}\delta p+z^k\delta q$, and these $g$ are all the polynomials of degree at most $n-1$ divisible by $z^m$; the degree is at most $n-1$ because the roots add up to zero. The kernel consists of the pairs with $z^{n+1-k}\delta p=-z^k\delta q$ and has dimension $m$. If $k\le n+1-k$, then $\delta p$ is a polynomial in $z$ of degree less than $m$, and the class of the pair in $\Ext^1_{R_0}(M_k,M_k)$ is that of $\varphi_1=\begin{psmallmatrix}0&\delta p\\\delta q&0\end{psmallmatrix}$. A trivial first-order deformation has $\varphi_1=a\varphi_k-\varphi_kb$, whose entries lie in $I$; since $\delta p\notin I$ unless $\delta p=0$, the tangent map is injective. The case $k>n+1-k$ is the same with $\delta q$. So the tangent map is an isomorphism, and, as in the proof of Lemma~\ref{lem:bw-odd-module}, the pro-representing ring is the power series ring of $\mathfrak h/W_k$.

\emph{Other families.} Another family induces an endomorphism $\kappa$ of the complete local ring $\widehat\OO$ of $\mathfrak h/W_k$ over the complete local ring $\widehat\OO'$ of $\mathfrak h/W$. Let $K$ be the fraction field of $\widehat\OO'$. Since $\widehat\OO$ is a domain, finite over $\widehat\OO'$, the map $\kappa\otimes K$ is an endomorphism of the field $\widehat\OO\otimes_{\widehat\OO'}K$ over $K$, hence an automorphism, and $\kappa$ is injective. The inverse of $\kappa\otimes K$ maps $\widehat\OO$, which is integral over $\widehat\OO'$, into the integral closure of $\widehat\OO'$ in that field, which is $\widehat\OO$ because $\widehat\OO$ is normal. So $\kappa$ is an automorphism, and the family is universal.
\end{proof}

\begin{theorem}[Hulls that are non-free at $A_n$ points]\label{thm:bw-An-nonfree}
Let $T\in P$, and let $R$ be a reflexive sheaf of rank one on $T$ that is invertible at every singular point of $T$ except at some points $p_1,\dots,p_r$, of types $A_{n_1},\dots,A_{n_r}$. Let $c$ be the class of the nef line bundle $N$ with $\rho_*N=R$, so that $\lambda(c)$ is a minuscule weight $\omega_i$ at $p_i$ and $0$ at the other singular points, and put $V=\prod_i\mathfrak h_{p_i}/W_{\omega_i}\times\prod_{p\ne p_i}B_p\times\CC^{4-\mu_T}$. Then $\sigma_c$ descends to a section $\bar\sigma_c$ of $\pi_V^*\Omega_B$ on $V$, and:
\begin{enumerate}
\item near $i_*R$ the moduli space is isomorphic to the germ of $Z(\bar\sigma_c)$ at the origin $\bar x_0$ of $V$;
\item $(\pi_V,\bar\sigma_c):V\to T^*B$ is an immersion at $\bar x_0$;
\item $\nu_M(i_*R)=\nu_{Z(\bar\sigma_c)}(\bar x_0)=f^{\mathrm{loc}}_{O_{\omega_0}}(T)$, the constant term of \eqref{eq:bwmc}.
\end{enumerate}
\end{theorem}
\begin{proof}
For nodes this is Theorem~\ref{thm:bw-nonfree}, and the proof is the same, with three changes. First, the stabilizer of $c$ in $W_T$ is $\prod_iW_{\omega_i}\times\prod_{p\ne p_i}W_p$, the group of $\widetilde U\to V$. Over $V$ the points $p_i$ have simultaneous partial resolutions, which resolve exactly the exceptional curves on which $N$ has positive degree \cite{Slodowy,Pinkham,KatzMorrison}. The line bundle $N$ descends to their central fiber $T'$, whose remaining singularities are rational double points at which $N$ has degree zero. As in that proof, $N$ extends over an $A$-point $y_A$ of $V$ if and only if $y_A\in Z(\bar\sigma_c)(A)$, and then uniquely.

Second, near $p_i$ the sheaves $\rho'_*N$ over $\mathfrak h_{p_i}/W_{\omega_i}$ form a family of deformations of the local module, which is $M_k$ in suitable coordinates, with $\omega_i=\omega_k$; it lies over the map to the semi-universal deformation, so it is universal by Lemma~\ref{lem:bw-An-module}. Hence the local module at $p_i$ of a deformation $F_A$ of $i_*R$ determines a unique $A$-point of $\mathfrak h_{p_i}/W_{\omega_i}$ over the support $T_A$, at which $\rho'_*N$ is isomorphic to it. The rest of the proof of~(1) is unchanged; flatness holds because $N_A$ is nef on the exceptional curves, so that $R^1\rho'_*N_A=0$.

Third, for~(2) write $\sigma_c=\pi^*d\Phi_{c'}+\sum_i\sigma_{\lambda_i}$, where $c'\perp R_T$ is rational and $\lambda_i\in\Lambda_{p_i}\otimes\QQ$, as in Lemma~\ref{lem:coset}. The first term has zero derivative on $\ker d\pi_V=\bigoplus_i\ker d\pi_{\omega_i}$, and $\sigma_{\lambda_i}$ is invariant under the Weyl groups of the other points, so its derivative vanishes on $\ker d\pi_{\omega_j}$ for $j\ne i$. On $\ker d\pi_{\omega_i}$ the components of $\sigma_{\lambda_i}$ transverse to the versal base $B_{p_i}$ have degree at least $\mathsf h+1\ge2$ (Lemma~\ref{lem:leadingterms}), so its derivative takes values in $T^*B_{p_i}$, and there it is injective by Proposition~\ref{prop:bw-minuscule}. So the derivative of $\bar\sigma_c$ is injective on $\ker d\pi_V$. Part~(3) follows from~(1) and~(2) as before.
\end{proof}

\begin{corollary}[Leading terms at every section]\label{cor:bw-leading-all}
Let $X$ be a very general quintic. For every $T\in P$ and every reflexive sheaf $R$ of rank one on $T$, the constant terms of \eqref{eq:bwmc} agree.
\end{corollary}
\begin{proof}
If $\mu_T=4$, then $\operatorname{Cl}(T)=\ZZ[\OO_T(1)]$ by Proposition~\ref{prop:generic-classgroups}, so $R$ is invertible, and Corollary~\ref{cor:bw-leading} applies. If $\mu_T\le3$, every singular point of $T$ has type $A_1$, $A_2$ or $A_3$, because the points of types $A_4$ and $D_4$ have Milnor number four. So $R$ is invertible or non-free only at points of type $A_n$, and Corollary~\ref{cor:bw-leading} or Theorem~\ref{thm:bw-An-nonfree} applies.
\end{proof}

\begin{remark}[Points of type $D_4$]\label{rem:bw-higher-nonfree}
At a point of type $D_4$, written $x^2+\ell_1\ell_2\ell_3=0$ with linear forms $\ell_i$ in $y$ and $z$, the three non-free reflexive modules of rank one are the ideals $(x,\ell_i)$, and $\underline\End(x,\ell_i)=\CC[y,z]/(\ell_i,\ell_j\ell_k)$ has dimension two. So the first part of the proof of Lemma~\ref{lem:bw-An-module} gives $\dim T_D\le4=\dim\mathfrak h/W_\omega$, and the simultaneous partial resolution provides a family over $\mathfrak h/W_\omega$ \cite{KatzMorrison,CurtoMorrison}. What is missing for the analogue of Theorem~\ref{thm:bw-An-nonfree} is the injectivity of its tangent map on $\ker d\pi_\omega$. For a very general quintic this case does not occur, because the sections with a point of type $D_4$ carry only the hulls $\OO_T(l)$.
\end{remark}

\subsection{Nodal sections}\label{sec:bw-node}
\begin{corollary}\label{cor:bw-node}
Let $T$ be a section whose only singular point is a node.
\begin{enumerate}
\item For the hulls $R=\OO_T(l)$, \eqref{eq:bwmc} reads $\theta^{\mathrm{sh}}_{A_1}(T)=1-\sum_{j\ge1}q^{j^2}$, where $\theta^{\mathrm{sh}}_{A_1}(T)=\prod_k(1-q^k)^2\sum_W\nu_M(i_*I_{W/T}(l))\,q^{\length W}$ over the punctual subschemes $W$ at the node. It holds in all orders, by Corollary~\ref{cor:incidence-iso} and Theorem~\ref{conj:node}.
\item For a non-free hull $R$, the constant term of \eqref{eq:bwmc} holds unconditionally (Theorem~\ref{thm:bw-nonfree}).
\end{enumerate}
\end{corollary}
\begin{proof}
(1) For $R=\OO_T(l)$ we have $\mu_T+s_T=2$, the punctual submodules are the ideals $I_{W/T}(l)$, and the right side is $\theta^{\mathrm{Lag}}_{A_1}=1-\sum q^{j^2}$ by Corollary~\ref{cor:bw-node-period}. By Corollary~\ref{cor:incidence-iso} the Behrend function of the moduli space at $i_*I_{W/T}$ is $(-1)^{4-k}\nu_{\Hilb^k(X)}(W)$ in every length. So the left side is the series $\theta^{\mathrm{sh}}_{A_1}$ of Section~\ref{sec:periodADE}, which is $1-\sum q^{j^2}$ by Theorem~\ref{conj:node}. (2) is Theorem~\ref{thm:bw-nonfree}.
\end{proof}

\begin{corollary}[The nodal stratum]\label{cor:bw-top}
\begin{enumerate}
\item At every section with a single node, \eqref{eq:bwmc} holds in all orders for the hulls $\OO_T(l)$.
\item Let $T$ be a section with a single node, and suppose that $\operatorname{NS}(\widehat T)$ is spanned by $h$ and the class of the exceptional curve. Then $\delta(T)=0$.
\item For a very general quintic the sections of (2) are dense in $\Delta^\circ$. Every coefficient of $\delta$ vanishes on a dense Zariski-open subset of $\Delta^\circ$, the coefficient of $[T^*_\Delta P]$ in $\operatorname{CC}(\delta)$ is zero, and every coefficient of $\delta$ is supported on a closed subset of $\Delta$ of dimension at most two.
\end{enumerate}
\end{corollary}
\begin{proof}
(1) is Corollary~\ref{cor:bw-node}(1), whose moduli comparison is Corollary~\ref{cor:incidence-iso}.

(2) By Lemma~\ref{lem:bw-decomposition}(1), $\operatorname{Cl}(T)$ is generated by the class of $\OO_T(1)$. So the reflexive sheaves of rank one on $T$ are the twists $\OO_T(l)$ of $\OO_T$, and by Lemma~\ref{lem:bw-decomposition}(2) every class that is Hodge at a point over $T$ lies over one of them. By the proof of Proposition~\ref{prop:bw-equivalent}, $\delta(T)$ is therefore $q^{m(\OO_T)}e_{\mu(\OO_T)}$ times the difference of the two sides of \eqref{eq:bwmc} for $R=\OO_T$, and this vanishes by (1).

(3) The very general quintic surface in $\PP^3$ that is singular at a given point $x$ has class group generated by $\OO(1)$. This is \cite[Theorem~1.1]{BrevikNollet} for the first-order neighborhood $Z$ of $x$ and $d=5$: the sheaf $I_Z(4)$ is generated by global sections, and $H^0(I_Z(3))\ne0$. The singular point of such a surface is a node, so its minimal resolution has the N\'eron--Severi group of (2), by Lemma~\ref{lem:bw-decomposition}(1). Restriction of quintic forms from $\PP^4$ to a hyperplane is surjective, and a general extension of a quintic surface with one node defines a smooth threefold, because the normal derivative can be chosen nonzero at the node and Bertini's theorem applies elsewhere. So the incidence of pairs $(X,H)$, with $X$ a smooth quintic and $X\cap H$ a section with a single node, is irreducible. Over it, the Hodge locus of each class outside the span of $h$ and the exceptional class is proper. For $X$ outside a countable union of proper closed subsets, each of these countably many loci therefore meets $\Delta^\circ$ in a proper closed subset; here $\Delta^\circ$ is irreducible, since the Gauss map identifies it with an open subset of $X$. By Baire's theorem the sections of (2) are dense in $\Delta^\circ$. This is the argument of the proof of Part~II, Theorem~7.4, for the quartic pencil.

Each coefficient of $\delta$ is a finite combination of Euler obstructions of closed analytic subsets of $P$, which are algebraic by Chow's theorem. So it is constant on a dense Zariski-open subset of $\Delta$, and the constant is zero because the sections of (2) are dense in $\Delta^\circ$. Near a general point of $\Delta^\circ$ the hypersurface $\Delta$ is smooth, and the characteristic cycle of a function supported on $\Delta$ is its generic value times $\pm[T^*_\Delta P]$. The last assertion follows, since every closed subset of $\Delta$ other than $\Delta$ has dimension at most two.
\end{proof}

\begin{theorem}[Nodal sections]\label{thm:bw-nodal}
Let $T\in P$ be a section whose singular points $p_1,\dots,p_s$ are nodes, and let $R$ be an invertible sheaf on $T$ with class $c$. Suppose that $P_c=\Crit\Phi_c$ is smooth at $T$, of dimension $r$, and that $\kappa_T$ maps $T_TP_c$ onto $\bigoplus_iT^1_{p_i}$. Then \eqref{eq:bwmc} holds for $R$ in all orders, and both sides equal $(-1)^r\bigl(1-\sum_{j\ge1}q^{j^2}\bigr)^s$. In particular \eqref{eq:bwmc} holds in all orders for the hulls $\OO_T(l)$ at every section whose singular points are nodes.
\end{theorem}
\begin{proof}
\emph{The sheaf side.} Here $\mu_T+s_T=2s$ and $\omega_0=0$. The subsheaves $F\subset R$ with $R/F$ supported on $\operatorname{Sing}T$ are $F=R\otimes I_{W/T}$ with $W=W_1\sqcup\dots\sqcup W_s$, where $W_i$ is punctual at $p_i$ of length $k_i$. Put $k=\sum_ik_i$. By Theorem~\ref{thm:invertible-hulls} and the multiplicativity of $\nu_{\Hilb(X)}$ over disjoint supports,
\[
 \nu_M(i_*F)=(-1)^{r-k}\prod_{i=1}^s\nu_{\Hilb^{k_i}(\CC^3)}(W_i)=(-1)^r\prod_{i=1}^s(-1)^{4-k_i}\nu_{\Hilb^{k_i}(\CC^3)}(W_i).
\]
So the left side of \eqref{eq:bwmc} is $(-1)^r$ times the $s$-th power of the series $\theta^{\mathrm{sh}}_{A_1}$ of Corollary~\ref{cor:bw-node}(1), which is $1-\sum_{j\ge1}q^{j^2}$ by Theorem~\ref{conj:node}.

\emph{The period side.} The classes over $R$ are $c+\sum_ij_iE_i$ with $j\in\ZZ^s$, and $W_T=(\ZZ/2)^s$. So the orbits are indexed by $j\in\ZZ^s_{\ge0}$, with $\frac12|\lambda|^2=\sum_ij_i^2$. On the Weyl chart $\widetilde U=\CC^s\times\CC^{4-s}$, with coordinates $s_i$ and $t_i=s_i^2$, Theorem~\ref{thm:bw-cartier}(1) and Proposition~\ref{prop:rootstrata} give
\[
 \sigma_{c+\sum_ij_iE_i}=\pi^*d\Phi_c+\sum_ij_is_i\tau_i .
\]
Here the $\tau_i$ are invariant under $W_T$, hence one-forms on $B$; they are nowhere zero, and $\tau_i(T)$ spans $\langle\ev_{p_i}\rangle$. These lines are independent, because $\kappa_T$ is onto.

Fix $j$, put $v=c+\sum_ij_iE_i$ and $n=\#\{i:j_i\ne0\}$. The stabilizer $W_v$ is generated by the reflections in the $E_i$ with $j_i=0$. So $\widetilde U/W_v$ has coordinates $s_i$ for $j_i\ne0$, $t_i$ for $j_i=0$, and $y$ along $\CC^{4-s}$. The kernel of $d\pi_v$ at the origin is spanned by the $\partial_{s_i}$ with $j_i\ne0$, and there $d\bar\sigma_v(\partial_{s_i})=j_i\tau_i(T)$. So the orbit Lagrangian is immersed, and $f^{\mathrm{loc}}_{O_v}(T)=\nu_{Z(\bar\sigma_v)}(\bar x_0)$ by Corollary~\ref{cor:bw-period-local}(3).

Split $\Omega_B=\langle\tau_1,\dots,\tau_s\rangle\oplus\mathsf K$ near $T$ and write $d\Phi_c=\sum_ig_i\tau_i+\zeta$ with $\zeta$ in $\mathsf K$. The zero scheme $Y$ of $\zeta$ contains $P_c$. Its tangent space at $T$ consists of the $w$ with $\mathcal H_c(w)\in\langle\ev_{p_1},\dots,\ev_{p_s}\rangle=\operatorname{ann}(\ker\kappa_T)$, and as in the proof of Theorem~\ref{thm:invertible-hulls} this forces $w\in T_TP_c$. A scheme that contains the smooth germ $P_c$ and has the same tangent space equals it, so $Y=P_c$ near $T$. In particular the $g_i$ vanish on $Y$, and
\[
 Z(\bar\sigma_v)=\pi_v^{-1}(P_c)\cap\{s_i=0\ \text{for}\ j_i\ne0\}.
\]
Since $\kappa_T$ maps $T_TP_c$ onto $\bigoplus_iT^1_{p_i}$, the local equations $t_1,\dots,t_s$ of the branches of $\Delta$ are part of a coordinate system on $P_c$. So $\pi_v^{-1}(P_c)$ is smooth of dimension $r$, with the $s_i$ for $j_i\ne0$ among its coordinates, and $Z(\bar\sigma_v)$ is smooth of dimension $r-n$. Hence $f^{\mathrm{loc}}_{O_v}(T)=(-1)^{r-n}$, and the right side of \eqref{eq:bwmc} is
\[
 \sum_{j\in\ZZ^s_{\ge0}}(-1)^{r-\#\{i:\,j_i\ne0\}}\,q^{\sum_ij_i^2}=(-1)^r\Bigl(1-\sum_{j\ge1}q^{j^2}\Bigr)^s .
\]
For $R=\OO_T(l)$ the form $d\Phi_c$ vanishes, $P_c=B$, $r=4$, and the hypothesis is simultaneous versality.
\end{proof}

\begin{corollary}[The two-node stratum]\label{cor:bw-twonode}
Let $\Delta^{\circ\circ}\subset\Delta$ be the locus of sections whose singular points are exactly two nodes. If $T\in\Delta^{\circ\circ}$ and $\operatorname{NS}(\widehat T)$ is spanned by $h$ and the classes of the two exceptional curves, then $\delta(T)=0$. For a very general quintic these sections are dense in $\Delta^{\circ\circ}$, every coefficient of $\delta$ vanishes on a dense Zariski-open subset of each component of $\Delta^{\circ\circ}$, and $\operatorname{CC}(\delta)$ has no component along the closure of $\Delta^{\circ\circ}$.
\end{corollary}
\begin{proof}
As in Corollary~\ref{cor:bw-top}(2), the reflexive sheaves of rank one on such a section are the $\OO_T(l)$, so $\delta(T)=0$ by Theorem~\ref{thm:bw-nodal}. For the density we argue as in Corollary~\ref{cor:bw-top}(3), now with \cite[Theorem~1.1]{BrevikNollet} applied to the union $Z$ of the first-order neighborhoods of two points of $\PP^3$ and $d=5$: quartics singular at both points generate $I_Z(4)$, and cubics singular at both points exist. So the very general quintic surface singular at two given points has two nodes and class group generated by $\OO(1)$. The double-point conditions at two distinct points are independent on quintic forms. Hence the surfaces with exactly two nodes form an irreducible family, and so does the incidence of pairs $(X,H)$ with $X\cap H\in\Delta^{\circ\circ}$. The remaining steps are those of Corollary~\ref{cor:bw-top}(3): proper Hodge loci, the dimension of fibers, Baire's theorem and constructibility. By Theorem~\ref{thm:bw-reduction}(3), the coefficient of the conormal variety of a component of the closure of $\Delta^{\circ\circ}$ in $\operatorname{CC}(\delta)$ is determined by the generic values of $\delta$ along $\Delta$ and along that component, and both vanish.
\end{proof}

\subsection{Generic class groups on all strata}\label{sec:bw-generic}
\begin{figure}[!htb]
\centering
\begin{tikzpicture}[x=1cm,y=1cm,font=\footnotesize,>=Stealth,line cap=round,line join=round,
  st/.style={rounded corners=3pt,inner sep=3.2pt,minimum width=1.2cm,minimum height=.62cm,align=center,line width=.7pt},
  nod/.style={st,draw=qiTeal!80!black,fill=qiTeal!12},
  oth/.style={st,draw=qiAmber!85!black,fill=qiAmber!10},
]
 \foreach \d/\yy in {3/0,2/-1.45,1/-2.9,0/-4.35}{\node[text=qiInk!70,anchor=east] at (-4.05,\yy) {$\dim\Delta_\tau=\d$};}
 \node[nod] (a1) at (0,0) {$A_1$};
 \node[nod] (2a1) at (-1.6,-1.45) {$2A_1$};
 \node[nod] (a2) at (1.6,-1.45) {$A_2$};
 \node[nod] (3a1) at (-2.6,-2.9) {$3A_1$};
 \node[nod] (a1a2) at (0,-2.9) {$A_1A_2$};
 \node[nod] (a3) at (2.6,-2.9) {$A_3$};
 \node[nod] (4a1) at (-3.25,-4.35) {$4A_1$};
 \node[nod] (2a1a2) at (-1.95,-4.35) {$2A_1A_2$};
 \node[nod] (2a2) at (-.65,-4.35) {$2A_2$};
 \node[nod] (a1a3) at (.65,-4.35) {$A_1A_3$};
 \node[nod] (a4) at (1.95,-4.35) {$A_4$};
 \node[oth] (d4) at (3.25,-4.35) {$D_4$};
 \begin{scope}[shift={(-5.6,-5.55)}]
  \node[nod,minimum width=.55cm,minimum height=.38cm] at (0,0) {};
  \node[anchor=north west,text width=4.6cm] at (.38,.25) {type $A$: $\delta=0$ at every section, for every hull (Theorem~\ref{r27:all-A-hulls})};
  \node[oth,minimum width=.55cm,minimum height=.38cm] at (5.75,0) {};
  \node[anchor=north west,text width=4.9cm] at (6.13,.25) {type $D_4$: only twists of the trivial hull on a very general quintic; there the integral identity holds (Theorem~\ref{r33:D4-main})};
 \end{scope}
\end{tikzpicture}
\caption{The strata $\Delta_\tau$ of the discriminant of a general quintic, arranged by dimension. On every teal stratum the local correspondence holds at every section and for every rank-one reflexive hull, including the additional Hodge classes (Theorem~\ref{r27:all-A-hulls}). For a very general quintic the amber stratum is finite and carries only twists of the trivial hull (Corollary~\ref{cor:generic-strata}); there the correspondence is the integral $D_4$ local identity, which Theorem~\ref{r33:D4-main} proves.}
\label{fig:strata-status}
\end{figure}
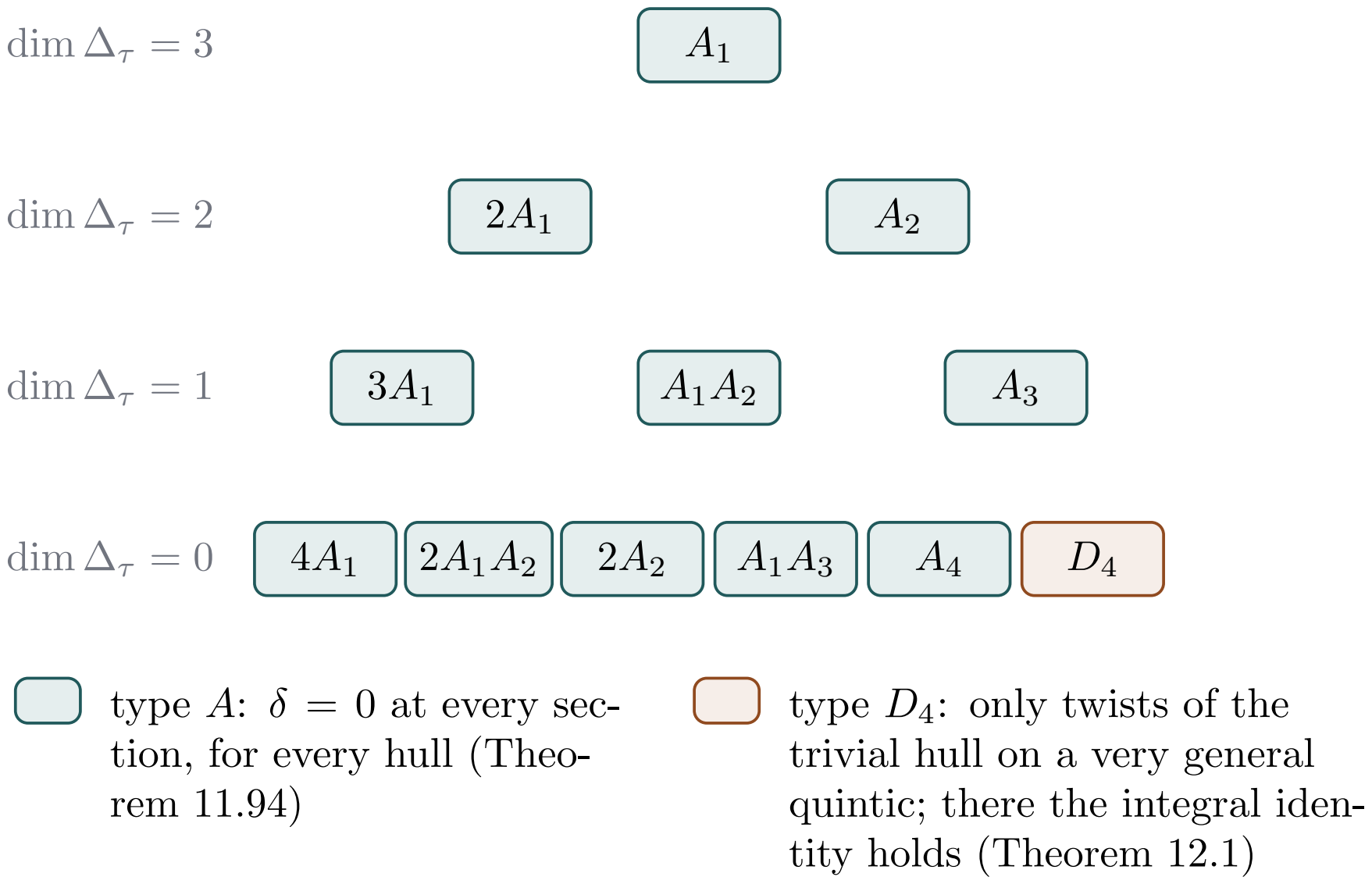

Corollaries~\ref{cor:bw-top} and~\ref{cor:bw-twonode} rest on the theorem of Brevik and Nollet for surfaces singular at one or at two given points. We now treat every stratum of $\Delta$. A \emph{type} is a finite multiset $\tau=\{Y_1,\dots,Y_s\}$ of simple singularities, with Milnor number $\mu(\tau)=\sum_i\mu(Y_i)$, and $\Delta_\tau\subset P$ is the set of sections whose singular points have exactly the types $Y_1,\dots,Y_s$. For a general quintic $\Delta_\tau$ is empty unless $\mu(\tau)\le4$, and then it is smooth of pure dimension $4-\mu(\tau)$, by Proposition~\ref{prop:simultaneous-versality}. The types with $\mu(\tau)\le4$ are
\[
 A_1;\quad 2A_1,\ A_2;\quad 3A_1,\ A_1A_2,\ A_3;\quad 4A_1,\ 2A_1A_2,\ 2A_2,\ A_1A_3,\ A_4,\ D_4 .
\]
Figure~\ref{fig:strata-status} shows them, with the status of the correspondence at their general points.

\emph{Test schemes.} Let $x\in\PP^3$ and let $y=(y_1,y_2,y_3)$ be affine coordinates centered at $x$. For each simple singularity $Y$ of Milnor number at most four we define a zero-dimensional subscheme $Z_Y\subset\PP^3$ supported at $x$, by the monomial ideal $I_Y$ whose standard monomials, those not in $I_Y$, are the following:
\begin{center}\small
\setlength{\tabcolsep}{5pt}
\begin{tabular}{@{}llc@{}}
\toprule
$Y$ & standard monomials & length\\ \midrule
$A_1$ & $1,\ y_1,\ y_2,\ y_3$ & $4$\\
$A_2$ & those of $A_1$, and $y_1y_3,\ y_2y_3,\ y_3^2$ & $7$\\
$A_3$ & those of $A_2$, and $y_3^3$ & $8$\\
$D_4$ & those of $A_1$, and $y_1y_2,\ y_1y_3,\ y_2^2,\ y_2y_3,\ y_3^2$ & $9$\\
$A_4$ & $1,\ y_1,\ \tilde y_2,\ y_3,\ y_1^2,\ \tilde y_2^2,\ y_1y_3,\ \tilde y_2y_3,\ y_3^2,\ y_1y_3^2,\ y_3^3,\ y_3^4$ & $12$\\ \bottomrule
\end{tabular}
\end{center}
For $A_4$ the monomials are taken in the coordinates $(y_1,\tilde y_2,y_3)$ with $\tilde y_2=y_2+ay_3^2$, $a\in\CC$. Each set is closed under division, so $I_Y$ is an ideal. For a type $\tau$ a \emph{configuration} $c$ consists of distinct points $x_1,\dots,x_s$ and coordinates at them, and $Z_c=\bigsqcup_iZ_{Y_i}$. Only finitely many data of the coordinates matter: the point, the line $y_1=y_2=0$ for $A_2$ and $A_3$, the plane $y_1=0$ for $D_4$, and for $A_4$ the line, the ordered pair of planes $y_1=0$ and $y_2=0$ through it, and $a$. So the configurations of type $\tau$ form a smooth irreducible variety $C_\tau$, and the $Z_c$ form a flat family over it.

\begin{lemma}[Test schemes]\label{lem:test-schemes}
Let $F$ be a local equation of a surface germ at $x$ with a singular point of type $Y$.
\begin{enumerate}
\item In suitable coordinates of the kind above, $F\in I_Y$.
\item Conversely, the germs $F\in I_Y$ with a singularity of type $Y$ at $x$ are those that satisfy finitely many Zariski-open conditions on the class of $F$ modulo $I_Y\fm^4$, and these conditions are not empty.
\end{enumerate}
\end{lemma}
\begin{proof}
For $A_1$ this is the definition. For $A_n$, $n\ge2$, the $2$-jet of $F$ has rank two, and in linear coordinates in which $y_3$ spans its kernel and $y_1,y_2$ are isotropic it is $\beta y_1y_2$. Eliminating $y_1,y_2$ by the Morse lemma with parameter $y_3$ leaves a function $\varphi(y_3)$, and $Y=A_n$ exactly when $\varphi$ has order $n+1$. Write $F=\beta y_1y_2+y_1\alpha_1+y_2\alpha_2+\gamma(y_3)+\cdots$ with $\alpha_i$ of order at least two in $y_3$. Then $\varphi=\gamma-\beta^{-1}\alpha_1\alpha_2+\cdots$, so the coefficient of $y_3^3$ in $\varphi$ is that of $\gamma$. This gives $F\in I_{A_2}$, and $F\in I_{A_3}$ when $n\ge3$. If $n\ge4$, replace $y_2$ by $\tilde y_2=y_2+\beta^{-1}a_2y_3^2$, where $a_2y_3^2$ is the quadratic term of $\alpha_1$; this removes the monomial $y_1y_3^2$, and then the coefficient of $y_3^4$ in $\varphi$ is that of $\gamma$, which vanishes, so $F\in I_{A_4}$. For $D_4$ the $2$-jet has rank one, equal to $y_1^2$ up to a scalar, so $F\in(y_1^2)+\fm^3$. In each case the conditions that cut out type $Y$ inside $I_Y$ are open: the $2$-jet has the stated rank, and the next coefficient of $\varphi$, respectively the discriminant of the binary cubic $F_3(0,y_2,y_3)$ for $D_4$, does not vanish. They depend on the class modulo $I_Y\fm^4\subset\fm^6$, and they hold for $y_1y_2+y_3^3$, $y_1y_2+y_1y_3^2+y_2y_3^2$, $y_1\tilde y_2+y_3^5$ and $y_1^2+y_2^3+y_3^3$.
\end{proof}

\begin{lemma}[Regularity]\label{lem:test-regularity}
For every type $\tau$ with $\mu(\tau)\le4$ there is a configuration $c$ with $H^1(\PP^3,I_{Z_c}(3))=0$. For $c$ in a dense open subset of $C_\tau$ the ideal sheaf $I_{Z_c}$ is then $4$-regular in the sense of Castelnuovo and Mumford, $I_{Z_c}(4)$ is generated by its global sections, and $H^0(I_{Z_c}(3))\ne0$.
\end{lemma}
\begin{proof}
Let $w_0,\dots,w_3$ be homogeneous coordinates and $e_0,\dots,e_3$ the coordinate points, and use the coordinates $w_k/w_i$ at $e_i$. If $Z_{Y_i}$ is monomial at $e_i$, a cubic form $\sum_\alpha c_\alpha w^\alpha$ lies in $I_{Z_{Y_i}}$ exactly when $c_\alpha=0$ for the cubic monomials $w_i^{3-\deg m}m(w)$, $m$ a standard monomial of $Z_{Y_i}$ of degree at most three. So if all standard monomials have degree at most three and these sets of cubic monomials are disjoint for the different points, the conditions are independent. Put the point of type $A_2$, $A_3$ or $D_4$, if there is one, at $e_0$, with $y_3=w_3/w_0$ for $A_2$ and $A_3$ and $y_1=w_1/w_0$ for $D_4$; put the second $A_2$ point of $2A_2$ at $e_1$ with $y_3=w_2/w_1$; and put the $A_1$ points at the remaining coordinate points in increasing order. For instance the $A_2$ point at $e_0$ uses $w_0^3$, $w_0^2w_k$, $w_0w_1w_3$, $w_0w_2w_3$, $w_0w_3^2$, the $A_2$ point at $e_1$ uses $w_1^3$, $w_1^2w_k$, $w_0w_1w_2$, $w_1w_2w_3$, $w_1w_2^2$, and an $A_1$ point at $e_i$ uses $w_i^3$ and the $w_i^2w_k$; the $A_3$ point adds $w_3^3$. In every type of the list the sets are disjoint.

For $A_4$ put the point at $e_0$ and take $a=1$, so $y_2=\tilde y_2-y_3^2$. Modulo $I_{A_4}$, which contains $y_1\tilde y_2$ and $\tilde y_2y_3^2$,
\[
 y_2\equiv\tilde y_2-y_3^2,\quad y_2y_3\equiv\tilde y_2y_3-y_3^3,\quad y_2^2\equiv\tilde y_2^2+y_3^4,\quad y_2y_3^2\equiv-y_3^4,
\]
and the other eight standard monomials are monomials in $y_1,y_3$ of degree at most three. So the twelve dehomogenized cubic monomials $1,y_1,y_3,y_1^2,y_1y_3,y_3^2,y_1y_3^2,y_3^3,y_2,y_2y_3,y_2^2,y_2y_3^2$ map onto a basis of $\OO/I_{A_4}$, by a triangular change of basis.

The function $c\mapsto h^1(I_{Z_c}(3))$ is upper semicontinuous on $C_\tau$, which is irreducible, so it vanishes on a dense open subset. There $H^2(I_{Z_c}(2))=H^1(\OO_{Z_c}(2))=0$ and $H^3(I_{Z_c}(1))=H^3(\OO(1))=0$, so $I_{Z_c}$ is $4$-regular and $I_{Z_c}(4)$ is globally generated \cite[Theorem~1.8.5]{Lazarsfeld}. Finally $\length Z_c\le16<20=h^0(\OO(3))$.
\end{proof}

\begin{lemma}[The surfaces of a given type]\label{lem:type-loci}
Let $L_\tau\subset|\OO_{\PP^3}(5)|$ be the locus of quintic surfaces whose singular points have exactly the types of $\tau$, with $\mu(\tau)\le4$. Then $L_\tau$ is smooth and irreducible of codimension $\mu(\tau)$, and for $c$ in a dense open subset of $C_\tau$ a general member of $|I_{Z_c}(5)|$ lies in $L_\tau$.
\end{lemma}
\begin{proof}
At $S\in L_\tau$ with singular points $x_i$ the map $H^0(\OO(5))\to\bigoplus_iT^1_{x_i}$ is onto, because $T^1_{x_i}$ is a quotient of $\OO/\fm_{x_i}^{\mu(Y_i)}$ and fat points $\fm_{x_i}^{a_i}$ at distinct points impose independent conditions on quintics when $\sum_ia_i\le6$; for each $i$ a product of $\sum_{k\ne i}a_k$ hyperplanes through the other points and avoiding $x_i$, times quintic monomials of the remaining degree, gives every jet at $x_i$. So $L_\tau$ is smooth of codimension $\mu(\tau)$.

Let $J_\tau\subset C_\tau\times|\OO(5)|$ be the incidence of pairs $(c,S)$ with $S\in|I_{Z_c}(5)|$. Every component of $J_\tau$ has dimension at least $\dim C_\tau+55-\length Z_c=55-\mu(\tau)$; the last equality is a parameter count from the table. Over the open set where $h^1(I_{Z_c}(5))=0$ the incidence is a projective bundle, hence irreducible of this dimension. By the fat-point criterion with $a_i=2,3,4,3,5$ for $A_1,A_2,A_3,D_4,A_4$, this open set is all of $C_\tau$ except for $4A_1$ and $2A_1A_2$. For $4A_1$, four double points fail to impose independent conditions on quintics only if they are collinear: otherwise, for each point a product of at most four hyperplanes through the other three and avoiding it, times a linear form, gives every $1$-jet there. The collinear configurations have dimension $8$ instead of $12$, and there the defect is $2$. For $2A_1A_2$ the same argument works at the $A_1$ point $x_1$ as soon as $x_1$ is off the line $\ell_3$ of the $A_2$ point $x_3$: take two planes through $\ell_3$ avoiding $x_1$, the square of a plane through $x_2$ avoiding $x_1$, and a linear form; the remaining two points impose independent conditions by the fat-point criterion. So the defect occurs only if $x_1,x_2\in\ell_3$, a family of dimension $7$ instead of $11$, and there it is at most one. Indeed, the quintics singular at $x_1$ and $x_2$ restrict to $\ell_3$ as the binary quintics $(t-t_1)^2(t-t_2)^2(\alpha+\beta t)$, which take every $1$-jet at $x_3$, and the products of a plane through $\ell_3$ with a quartic vanishing at $x_1,x_2$ give the monomials $y_1,y_2,y_1y_3,y_2y_3$ of $\OO/I_{A_2}$ at $x_3$; so these quintics map onto a subspace of codimension at most one of $\OO/I_{A_2}$. In both cases the part of $J_\tau$ over these configurations has dimension smaller than $55-\mu(\tau)$, so $J_\tau$ is irreducible.

By Lemma~\ref{lem:test-schemes}(1) every $S\in L_\tau$ lies in the image of $J_\tau$, and the pairs $(c,S)$ for which $S$ has exactly the singularities $Y_i$ at the points of $c$ and is smooth elsewhere form an open subset $J^\circ_\tau$. So $L_\tau$, the image of $J^\circ_\tau$, is irreducible once $J^\circ_\tau\ne\varnothing$, and then the image of $J^\circ_\tau$ in $C_\tau$ contains a dense open subset. Let $c_0$ be the coordinate configuration of Lemma~\ref{lem:test-regularity}. Since $I_{Z_{c_0}}(4)$ is globally generated, the base locus of $|I_{Z_{c_0}}(5)|$ is $Z_{c_0}$, and a general member is smooth away from the $e_i$ by Bertini's theorem. At $e_i$ the conditions of Lemma~\ref{lem:test-schemes}(2) are finitely many open conditions on the linear system, and each holds for one member: $w_i^2G_i$ lies in $H^0(I_{Z_{c_0}}(5))$ and has type $Y_i$ at $e_i$, where $G_i$ is $w_0(w_1w_2+w_3^2)$, $w_0w_1w_2+w_3^3$, $w_0w_1w_2+w_1w_3^2+w_2w_3^2$ or $w_0w_1^2+w_2^3+w_3^3$, with the coordinates permuted to move $e_0$ to $e_i$. Here $w_i^2$ is a unit at $e_i$, and it lies in $I_{Z_{Y_k}}$ at the other points $e_k$ because $w_i/w_k$ is not the coordinate $y_3$ there. For $A_4$ take $w_0^3w_1w_2+w_0^2w_1w_3^2+w_3^5$, whose local equation is $y_1\tilde y_2+y_3^5$. So a general member of $|I_{Z_{c_0}}(5)|$ lies in $J^\circ_\tau$.
\end{proof}

\begin{proposition}[Generic class groups]\label{prop:generic-classgroups}
Let $X$ be a very general quintic and $\tau$ a type with $\mu(\tau)\le4$. Then the sections $T\in\Delta_\tau$ with $\operatorname{Cl}(T)=\ZZ\,[\OO_T(1)]$, equivalently with $\operatorname{NS}(\widehat T)=\ZZ h\oplus R_T$, are dense in $\Delta_\tau$. If $\mu(\tau)=4$, every $T\in\Delta_\tau$ has this property.
\end{proposition}
\begin{proof}
Let $c$ be a configuration as in Lemmas~\ref{lem:test-regularity} and~\ref{lem:type-loci}. By the theorem of Brevik and Nollet \cite[Theorem~1.1]{BrevikNollet}, applied to $Z_c$ and $d=5$, the very general member $S$ of $|I_{Z_c}(5)|$ is normal with $\operatorname{Cl}(S)=\ZZ[\OO_S(1)]$; its hypotheses are that $I_{Z_c}(4)$ be globally generated and $H^0(I_{Z_c}(3))\ne0$. By Lemma~\ref{lem:type-loci}, $S\in L_\tau$. On $L_\tau$ the family of minimal resolutions is equisingular, so the locus where some class outside $\ZZ h\oplus R_S$ is Hodge is a countable union of closed algebraic subsets \cite{CDK}, each of them proper because it does not contain $S$.

Let $\widetilde I_\tau$ be the incidence of pairs $(X,H)$ of a smooth quintic and a hyperplane with $X\cap H\in L_\tau$. Choosing coordinates with $H=\{x_4=0\}$, the quintics with $X\cap H=S$ are $F_S+x_4G$, and for general $G$ the threefold is smooth: away from $H$ by Bertini's theorem, at the smooth points of $S$ because $S$ is smooth there, and at the singular points of $S$ because $G$ does not vanish there. So $\widetilde I_\tau$ is an open subset of a fibration over $\{(H,S)\}$ with affine fibers, irreducible of dimension $4+(55-\mu(\tau))+70=129-\mu(\tau)$, and the Noether--Lefschetz loci of the previous paragraph pull back to countably many proper closed subsets $N_j$.

If $\mu(\tau)=4$, then $\dim\widetilde I_\tau=125=\dim|\OO_{\PP^4}(5)|$ and each $N_j$ has dimension at most $124$, so the Zariski closure of its image is a proper closed subset. Outside these countably many subsets no section of type $\tau$ lies in an $N_j$. If $\mu(\tau)<4$, a general fiber of $\widetilde I_\tau$ over the space of quintics is $\Delta_\tau(X)$, of pure dimension $4-\mu(\tau)$, while $N_j$ has dimension at most $128-\mu(\tau)$. So for $X$ outside a proper closed subset the fiber of $N_j$ has dimension less than $4-\mu(\tau)$ and is nowhere dense in $\Delta_\tau(X)$. Outside countably many such subsets, the sections of $\Delta_\tau(X)$ in no $N_j$ form the complement of a countable union of nowhere dense closed subsets, which is dense by Baire's theorem. The equivalence of the two descriptions is Lemma~\ref{lem:bw-decomposition}(1).
\end{proof}

\begin{corollary}[What the generic class groups give]\label{cor:generic-strata}
Let $X$ be a very general quintic.
\begin{enumerate}
\item $\delta$ vanishes at every nodal section, including every exceptional Hodge locus, and $\operatorname{CC}(\delta)$ has no component over any nodal stratum;
\item At a dense set of sections of each stratum $\Delta_\tau$ the only reflexive sheaves of rank one are the $\OO_T(l)$. There $\delta(T)=q^{m(\OO_T)}e_{\mu(\OO_T)}\bigl(\prod_p\theta^{\mathrm{sh}}_{Y_p}-\prod_p\theta^{\mathrm{Lag}}_{Y_p}\bigr)$, by Corollaries~\ref{cor:incidence-iso} and~\ref{cor:bw-multiplicative}. In particular, for the types $A_2$, $A_3$, $A_4$ and $D_4$ the coefficient of $\operatorname{CC}(\delta)$ along $\overline{\Delta}_\tau$ is determined by the identities $\theta^{\mathrm{sh}}_Y=\theta^{\mathrm{Lag}}_Y$ and by the values of $\delta$ on the larger strata.
\item Each coefficient of $\delta$ is supported on the union of the closures of the strata with a point of type $A_2$, $A_3$, $A_4$ or $D_4$, which have dimension at most two, and of the Noether--Lefschetz loci of the nodal strata, the sections with $k$ nodes on which some class outside $\ZZ h\oplus R_T$ is Hodge. The latter have dimension at most $3-k$, and none of them has four nodes.
\end{enumerate}
\end{corollary}
\begin{proof}
(1) Theorem~\ref{r27:all-nodal-hulls} proves the correspondence for every reflexive hull at every nodal section, including the exceptional Hodge loci, so $\delta(T)=0$ by Proposition~\ref{prop:bw-equivalent}. Theorem~\ref{thm:bw-reduction}(3) and constructibility, as in Corollary~\ref{cor:bw-twonode}, give the statement on $\operatorname{CC}(\delta)$. (2) The first statement is Proposition~\ref{prop:generic-classgroups} with Lemma~\ref{lem:bw-decomposition}; the left side is computed as in the proof of Theorem~\ref{thm:bw-nodal}, with the local series of Section~\ref{sec:periodADE} at the points of other types, and the right side is $\prod_p\theta^{\mathrm{Lag}}_{Y_p}$ by Corollary~\ref{cor:bw-multiplicative}. (3) At the nodal sections outside the Noether--Lefschetz loci $\delta$ vanishes by (1), and these loci are proper closed subsets of the strata by Proposition~\ref{prop:generic-classgroups}.
\end{proof}

With Corollary~\ref{cor:bw-AN-series}, the argument of Theorem~\ref{thm:bw-nodal} extends from nodes to all points of type $A$, and with it the conclusions on the strata.

\begin{theorem}[Invertible hulls at sections of type $A$]\label{thm:bw-Ahulls}
Let $T\in P$ be a section whose singular points have type $A$, and let $L$ be an invertible sheaf on $T$ with class $c$. Suppose that $P_c=\Crit\Phi_c$ is smooth at $T$, of dimension $r$, and that $\kappa_T$ maps $T_TP_c$ onto $\bigoplus_pT^1_p$. Then \eqref{eq:bwmc} holds for $L$ in all orders, and both sides equal $(-1)^r\prod_p\theta^{\mathrm{Lag}}_{Y_p}$.
\end{theorem}

\begin{proof}
\emph{The sheaf side.} As in the proof of Theorem~\ref{thm:bw-nodal}, Theorem~\ref{thm:invertible-hulls} and the multiplicativity of $\nu_{\Hilb(X)}$ over disjoint supports make the left side of \eqref{eq:bwmc} equal to $(-1)^r\prod_p\theta^{\mathrm{sh}}_{Y_p}$, and $\theta^{\mathrm{sh}}_{Y_p}=\theta^{\mathrm{Lag}}_{Y_p}$ by Corollary~\ref{cor:bw-AN-series}.

\emph{The period side.} The classes over $L$ are the $c+v$ with $v=\sum_pv_p\in R_T$, and $\sigma_{c+v}=\pi^*d\Phi_c+\sum_p\sigma_{v_p}$ by Theorem~\ref{thm:bw-cartier}(1). In the coordinates of Theorem~\ref{thm:bw-normalform}, $\sigma_{v_p}=\sigma^\circ_{v_p}$ depends only on the versal coordinates $\lambda_p$ of $p$. Since $\kappa_T$ maps $T_TP_c$ onto $\bigoplus_pT^1_p$, the $\lambda_p$ restrict to independent functions on $P_c$, and we complete them to coordinates $(\lambda,y,w)$ on $B$ with $P_c=\{w=0\}$. As $P_c$ is smooth and $d\Phi_c$ vanishes on it, $\Phi_c-\Phi_c(T)$ lies in $(w)^2$, and the $\partial_w\Phi_c$ generate $(w)$, because the partial derivatives of $\Phi_c$ generate $(w)$ and the others lie in $(w)^2$.

For each $p$, of type $A_{N_p-1}$, and each sequence $u_p$ of nonzero integers with sum zero and length $s_p\le N_p$, let $G_{u_p}(\lambda_p,z_p)$ be the generating family of the proof of Theorem~\ref{thm:bw-AN-indices}(1), multiplied by $\kappa$, and put
\[
 F=\Phi_c(\lambda,y,w)+\sum_pG_{u_p}(\lambda_p,z_p)\qquad\text{on }B\times\prod_p\CC^{s_p}.
\]
Its fiberwise critical locus is the product of the $Z_{G_{u_p}}$ with the $(y,w)$-space, finite over $B$, and as in that proof $\prod_pN_p!\,\Lambda_F=\sum_{(f_p)}(\pi,\sigma_{c+\sum_pf_{p*}u_p})_*[\widetilde U_x]$. Its critical locus is cut out by $w=0$ and the critical equations of $\sum_pG_{u_p}$, since $\partial_y\Phi_c$ and $\partial_\lambda\Phi_c$ lie in $(w)$, so $\Crit F\cong\CC^{r-\mu_T}\times\prod_p\Crit G_{u_p}$. Lemma~\ref{lem:bw-genfam} holds for holomorphic generating families on a ball, with the same proof. It gives
\[
 \frac1{|W_T|}\sum_{(f_p)}\operatorname{CC}^{-1}\Bigl(\lim_{t\to\infty}t\cdot(\pi,\sigma_{c+\sum_pf_{p*}u_p})_*[\widetilde U_x]\Bigr)(T)=(-1)^{r-\mu_T}\prod_p\nu_{\Crit G_{u_p}}(0),
\]
and the same identity holds with $c=0$ and $r=4$. Put $w^{(c)}(v)=\frac1{|W_T|}\operatorname{CC}^{-1}\bigl(\lim_tt\cdot(\pi,\sigma_{c+v})_*[\widetilde U_x]\bigr)(T)$ for $v\in R_T$, the local index per vector of $c+v$, so that the left side is $\sum_{(f_p)}w^{(c)}(\sum_pf_{p*}u_p)$ and $f^{\mathrm{loc}}_{c+O}(T)=\sum_{v\in O}w^{(c)}(v)$ for every $W_T$-orbit $O\subset R_T$. As in the proof of Theorem~\ref{thm:bw-AN-indices}(1), these identities determine $w^{(c)}$ by induction on the number of nonzero entries. So $w^{(c)}=(-1)^{r-4}w^{(0)}$, and $f^{\mathrm{loc}}_{c+O}(T)=(-1)^{r-4}f^{\mathrm{loc}}_O(T)$. By Corollary~\ref{cor:bw-multiplicative} the right side of \eqref{eq:bwmc} is $(-1)^{r-4}\prod_p\theta^{\mathrm{Lag}}_{Y_p}=(-1)^r\prod_p\theta^{\mathrm{Lag}}_{Y_p}$.
\end{proof}

\begin{corollary}[All strata of type $A$]\label{cor:bw-Astrata}
Let $X$ be a very general quintic.
\begin{enumerate}
\item At every section whose singular points have type $A$ and whose class group is generated by $\OO_T(1)$, $\delta(T)=0$. Hence $\delta$ vanishes on dense subsets of all strata $\Delta_\tau$ with $\tau\ne D_4$, and $\operatorname{CC}(\delta)$ has no component along their closures.
\item Each coefficient of $\delta$ is supported on the finitely many sections with a point of type $D_4$, where only the hulls $\OO_T(l)$ occur and $\delta(T)=q^{m(\OO_T)}e_{\mu(\OO_T)}\bigl(\theta^{\mathrm{sh}}_{D_4}-\theta^{\mathrm{Lag}}_{D_4}\bigr)$, and on the Noether--Lefschetz loci of the other strata, the sections at which some class outside $\ZZ h\oplus R_T$ is Hodge. At the sections of these loci \eqref{eq:bwmc} holds in all orders for every invertible hull whose Hodge locus is smooth and versal, and in leading order for every hull.
\end{enumerate}
\end{corollary}

\begin{proof}
(1) The reflexive sheaves of rank one on such a section are the $\OO_T(l)$, so $\delta(T)=0$ by Theorem~\ref{thm:bw-Ahulls} with $r=4$ and the proof of Proposition~\ref{prop:bw-equivalent}. Proposition~\ref{prop:generic-classgroups} gives the density, and Theorem~\ref{thm:bw-reduction}(3) and constructibility, as in Corollary~\ref{cor:bw-twonode}, give the statement on $\operatorname{CC}(\delta)$. (2) The first assertion follows from (1), since $\Delta_{D_4}$ is finite and, by Proposition~\ref{prop:generic-classgroups}, every section in it has class group $\ZZ[\OO_T(1)]$; there $\delta(T)$ is given by Corollary~\ref{cor:generic-strata}(2). The second is Theorem~\ref{thm:bw-Ahulls} and Corollary~\ref{cor:bw-leading-all}.
\end{proof}

So for a very general quintic the correspondence is reduced to the finitely many sections with a point of type $D_4$ and to the sections with additional Hodge classes. Section~\ref{sec:bw-tangency} treats the most frequent of these additional classes, those whose Hodge locus is tangent to $\Delta$.

\subsection{Hulls along the tangency loci}\label{sec:bw-tangency}
By Corollary~\ref{cor:generic-strata}, for a very general quintic the nodal sections not covered by the preceding smooth-versality argument carry Hodge classes outside $\ZZ h\oplus R_T$. If the Hodge locus of such a class is transverse to $\Delta$ (Hypothesis~\ref{hyp:Sprime}), Theorem~\ref{thm:bw-nodal} applies to its hull. The other basic case is a class $v$ with $v\cdot\delta=1$. Under Hypothesis~\ref{hyp:S} its Hodge locus $P_v$ is tangent to $\Delta$ along $\Delta_v$ (Theorem~\ref{thm:cosets}(1)), and the hulls of the classes $av$ with $a\ne0$ have no smooth versal Hodge locus. For lines this is the situation of Proposition~\ref{prop:lines-nodal}(1), with $r=2$ and $\Delta_v$ the curve of sections singular at a point of the line, and for conics that of Corollary~\ref{cor:conic-S-general}, with $r=1$. In this subsection $T_0$, $\delta$, $v$, $\tilde y_0$, $S_0$, $r$, $\iota$ and $\Delta_v$ are as in Hypothesis~\ref{hyp:S} and Theorem~\ref{thm:cosets}, $p$ is the node of $T_0$, and $T\in\Delta_v$ is a section near $T_0$; its only singular point is a node, which we also call $p$, and $\bar y\in\widetilde\Delta_v$ is the point of $S_0$ over it.

By Lemma~\ref{lem:bw-decomposition}(1), the reflexive sheaves of rank one on $T$ whose classes lie in the span of $h$, $v$ and $\delta$ are, up to twists, the sheaves $R_a$, $a\in\ZZ$, with class $av$ modulo $\delta$. The sheaf $R_a$ is invertible at $p$ if and only if $a$ is even. The classes over $R_a$ are $c_b=av+b\delta$, $b\in\ZZ$, with $s_\delta(c_b)=c_{a-b}$ and $c_b\cdot\delta=a-2b$. For $a=1$ they are the classes $v_m$, $m=b-\frac12$, of Theorem~\ref{thm:cosets}; for $a$ even the class $c_{a/2}=a(v+\frac\delta2)$ is invariant.

\begin{proposition}[The period side along $\Delta_v$]\label{prop:bw-tangency-period}
Assume Hypothesis~\ref{hyp:S}, and let $a\ne0$. The right side of \eqref{eq:bwmc} for $R_a$ at $T$ is
\[
 (-1)^{r-1}q^{-t_0^2}\Bigl(\sum_{t\in\frac a2+\ZZ}q^{t^2}-3q^{a^2/4}\Bigr),\qquad t_0=\begin{cases}0,&a\text{ even},\\ \frac12,&a\text{ odd}.\end{cases}
\]
That is, it is $(-1)^r\bigl(1-2\sum_{n\ge1}q^{n(n+1)}\bigr)$ for $a=\pm1$, $(-1)^{r-1}\bigl(2\sum_{n\ge0}q^{n(n+1)}-3q^{(a^2-1)/4}\bigr)$ for the other odd $a$, and $(-1)^{r-1}\bigl(1+2\sum_{j\ge1}q^{j^2}-3q^{a^2/4}\bigr)$ for even $a$.
\end{proposition}
\begin{proof}
By Lemma~\ref{lem:coset}, $\sigma_v=\pi^*A-\frac12s\tau$ and $\sigma_\delta=s\tau$, so
\[
 \sigma_{c_b}=a\bigl(\pi^*A+\mu_bs\tau\bigr),\qquad \mu_b=\frac{2b-a}{2a}.
\]
Steps~3 and~4 of the proof of Theorem~\ref{thm:cosets} apply to $\pi^*A+\mu s\tau$ for every complex number $\mu$. For $\mu=-\frac12$ the zero scheme is $S_0$, and for $\mu=\frac12$ it is $\iota(S_0)$; both are smooth of dimension $r$. For $4\mu^2\ne1$ it is the double structure $\{u=U(\mu s,s^2,b),\ s^2=0\}$ on $\pi^{-1}(\Delta_v)$, which is locally $\Spec\CC[s]/(s^2)\times\CC^{r-1}$. Here $\mu_b=\pm\frac12$ exactly for $b\in\{0,a\}$, and $\mu_b=0$ exactly for $2b=a$.

If $2b\ne a$, the stabilizer of $c_b$ in $W_T=\{1,s_\delta\}$ is trivial and its orbit is $\{c_b,c_{a-b}\}$. The orbit Lagrangian $(\pi,\sigma_{c_b})$ is immersed at $\bar y$: the kernel of $d\pi$ is spanned by $\partial_s$, and $\partial_s\sigma_{c_b}=a\mu_b\tau\ne0$ at $s=0$, because $\pi^*A$ depends on $s$ only through $s^2$. By Corollary~\ref{cor:bw-period-local}(3) the local index of the orbit is the Behrend function of the zero scheme at $\bar y$. It is $(-1)^r$ for $S_0$ and $\iota(S_0)$, and $2(-1)^{r-1}$ for the double structure, since $\Spec\CC[s]/(s^2)$ is the critical locus of $s^3$, whose Milnor fiber is three points. If $2b=a$, the class $c_b$ is invariant, its orbit Lagrangian is the graph of $a\,d\Phi$ over $B$, and its local index is $\nu_{\Delta_v}(T)=(-1)^{r-1}$, by Theorem~\ref{thm:cosets}(1) and Lemma~\ref{lem:bw-behrend}.

Finally $c_b=a(v+\frac\delta2)+(b-\frac a2)\delta$ with $v+\frac\delta2\perp\delta$, so $\lambda(c_b)$ is $(a-2b)$ times the fundamental weight, and the exponent of the orbit of $c_b$ in \eqref{eq:bwmc} is $(b-\frac a2)^2-t_0^2$. Put $t=b-\frac a2\in\frac a2+\ZZ$. Each orbit $\{t,-t\}$ with $0<|t|\ne\frac{|a|}2$ contributes $2(-1)^{r-1}q^{t^2-t_0^2}$, the orbit $t=0$ contributes $(-1)^{r-1}$, and the orbit $\{\pm\frac a2\}$ contributes $(-1)^rq^{a^2/4-t_0^2}$. This is the stated series, in which each $t$ carries $(-1)^{r-1}$ and the correction $-3(-1)^{r-1}q^{a^2/4-t_0^2}$ turns the weight $2(-1)^{r-1}$ of $\{\pm\frac a2\}$ into $(-1)^r$.
\end{proof}

\begin{figure}[!htb]
\centering
\begin{tikzpicture}[x=1cm,y=1cm,font=\footnotesize,>=Stealth,line cap=round,line join=round]
 \begin{scope}
  \fill[qiBlue!5,rounded corners=5pt] (-2.4,-2.2) rectangle (2.4,2.2);
  \draw[qiBlue!25,rounded corners=5pt] (-2.4,-2.2) rectangle (2.4,2.2);
  \draw[qiInk,line width=1.4pt] (0,-2.05)--(0,2.05);
  \node[text=qiInk,anchor=west] at (.08,1.85) {$\Delta=\{t=0\}$};
  \draw[qiTeal,line width=1.5pt,domain=-1.38:1.38,samples=40] plot ({\x*\x},{\x});
  \node[text=qiTeal!80!black] at (1.62,.62) {$P_v$};
  \filldraw[fill=qiAmber,draw=white,line width=.9pt] (0,0) circle (3.2pt);
  \node[text=qiAmber!85!black,anchor=east] at (-.12,-.35) {$\Delta_v$};
  \draw[->,qiInk!55] (-2.2,-1.95)--(-1.45,-1.95) node[right,text=qiInk] {$t$};
  \draw[->,qiInk!55] (-2.2,-1.95)--(-2.2,-1.2) node[above,text=qiInk] {$w$};
  \node[font=\small] at (0,2.6) {the base $B$};
 \end{scope}
 \draw[->,qiInk!70,line width=.8pt] (5.0,0)--(2.75,0) node[midway,above] {$\pi:\ t=s^2$};
 \begin{scope}[shift={(7.6,0)}]
  \fill[qiTeal!5,rounded corners=5pt] (-2.4,-2.2) rectangle (2.4,2.2);
  \draw[qiTeal!25,rounded corners=5pt] (-2.4,-2.2) rectangle (2.4,2.2);
  \draw[qiInk,line width=1.4pt] (0,-2.05)--(0,2.05);
  \node[text=qiInk,anchor=west] at (.08,1.85) {$\{s=0\}$};
  \draw[qiTeal,line width=1.5pt] (-1.65,-1.65)--(1.65,1.65);
  \draw[qiTeal!55,line width=1.5pt,dashed] (-1.65,1.65)--(1.65,-1.65);
  \node[text=qiTeal!80!black,anchor=west] at (1.62,1.3) {$S_0$};
  \node[text=qiTeal!70,anchor=west] at (1.62,-1.3) {$\iota(S_0)$};
  \foreach \mu in {1.5,-1.5,.1667,-.1667}{
   \draw[qiAmber!85!black,line width=1.3pt] ({-.75/sqrt(1+4*\mu*\mu)},{2*\mu*.75/sqrt(1+4*\mu*\mu)})--({.75/sqrt(1+4*\mu*\mu)},{-2*\mu*.75/sqrt(1+4*\mu*\mu)});}
  \filldraw[fill=qiAmber,draw=white,line width=.9pt] (0,0) circle (3.2pt);
  \node[text=qiAmber!85!black,anchor=west] at (.25,-.5) {$\bar y$};
  \draw[->,qiInk!55] (-2.2,-1.95)--(-1.45,-1.95) node[right,text=qiInk] {$s$};
  \draw[->,qiInk!55] (-2.2,-1.95)--(-2.2,-1.2) node[above,text=qiInk] {$w$};
  \node[font=\small] at (0,2.6) {the Weyl cover};
 \end{scope}
 \begin{scope}[shift={(-.3,-2.95)}]
  \draw[qiTeal,line width=1.5pt] (0,0)--(.6,0); \node[anchor=west] at (.7,0) {$\mu=\mp\frac12$: a sheet, smooth of dimension $r$, local index $(-1)^r$};
  \draw[qiAmber!85!black,line width=1.3pt] (0,-.55)--(.6,-.55); \node[anchor=west] at (.7,-.55) {$4\mu^2\ne1$: a double point at $\Delta_v$, local index $2(-1)^{r-1}$};
 \end{scope}
\end{tikzpicture}
\caption{The proof of Proposition~\ref{prop:bw-tangency-period} in a slice transverse to $\Delta_v$, in coordinates $(t,w)$ adapted to Theorem~\ref{thm:cosets}. Left: the Hodge locus $P_v$ is tangent to the discriminant along $\Delta_v$. Right: on the Weyl cover it splits into the two sheets $S_0$ and $\iota(S_0)$, transverse to $\{s=0\}$. The zero scheme of $\pi^*A+\mu s\tau$ is a sheet for $\mu=\mp\frac12$ and otherwise a double point at $\bar y$, whose tangent direction $w=-2\mu s$ turns with $\mu$; shown are $\mu=\pm\frac32$, from the classes $v+2\delta$ and $v-\delta$ over $R_1$, and $\mu=\pm\frac16$, the Hodge locus of the hull $R_3$. The invariant class, $\mu=0$, is counted on the base, where $\Delta_v$ is a nondegenerate critical manifold.}
\label{fig:tangency}
\end{figure}
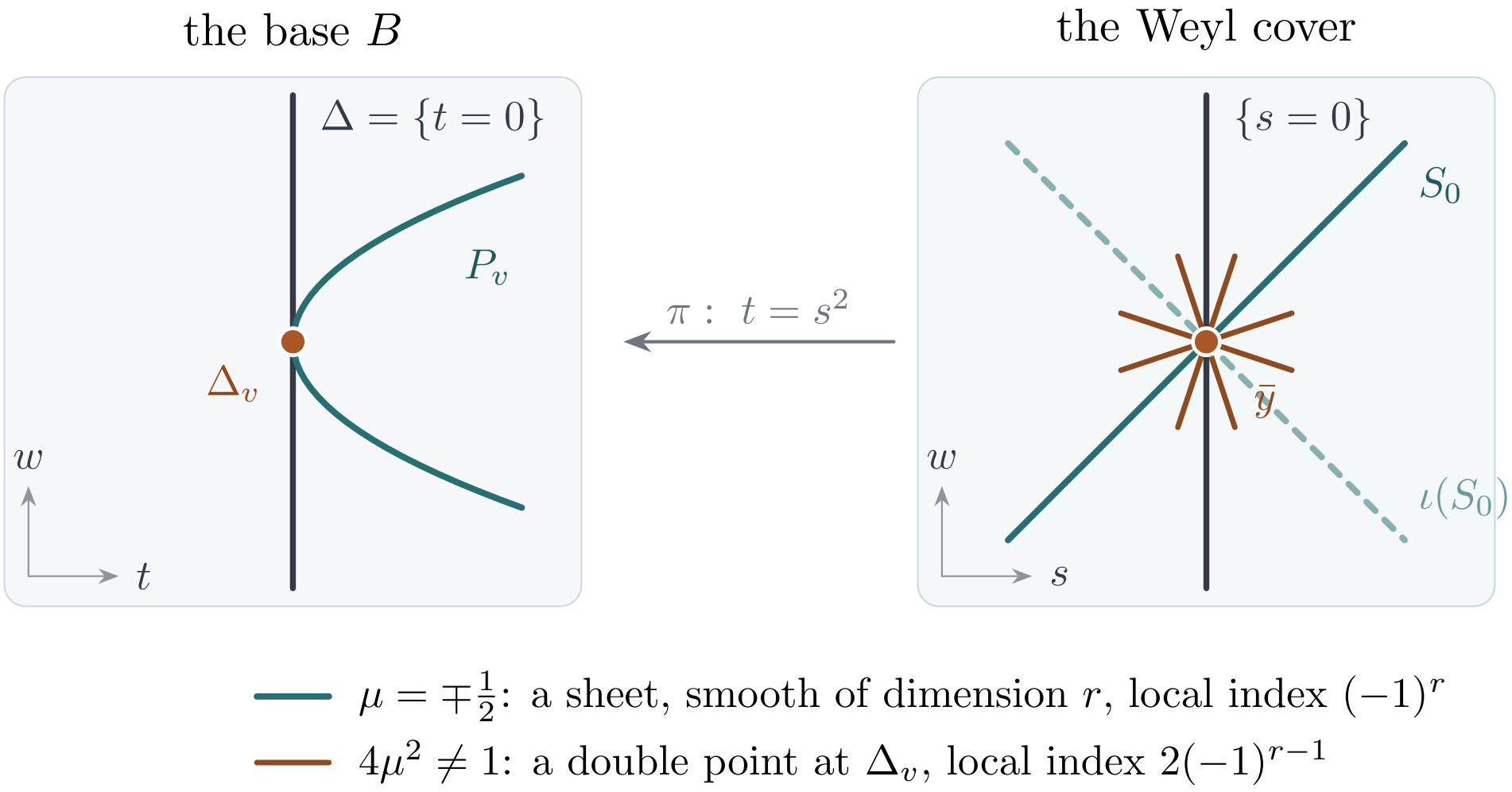

Figure~\ref{fig:tangency} shows the zero schemes of the proof. For $a=\pm1$ the proposition gives $(-1)^r\theta^{\mathrm{odd}}$, the value predicted by the odd local series (Theorem~\ref{conj:oddnode}); the sheaf side is proved in Theorem~\ref{oddtrace:comparison} below. For $|a|\ge2$ the Hodge locus of the hull is $\Delta_v$, of dimension $r-1$ and not versal, if $a$ is even, and the double structure on $\pi^{-1}(\Delta_v)$ with $\mu=\mp\frac1{2a}$ if $a$ is odd. The constant terms of \eqref{eq:bwmc} hold by Corollary~\ref{cor:bw-leading} and Theorem~\ref{thm:bw-nonfree}, and the higher terms now agree by Theorem~\ref{r27:all-nodal-tangency-hulls}. Theorem~\ref{r27:all-nodal-tangency-hulls} proves this target in every length. For even $a$ it differs from $(-1)^{r-1}\theta^{\mathrm{even}}$, the value for a smooth versal Hodge locus of dimension $r-1$, by $3(-1)^{r-1}\sum_{j\ge1,\,j\ne|a|/2}q^{j^2}$. The classes $c_0=av$ and $c_a=av+a\delta$ are Hodge along the smooth sections of $P_v$, on the two sheets $S_0$ and $\iota(S_0)$. Their line bundles there degenerate on $T$ to the complete submodule $\rho_*N_\lambda$ of $R_a$ with $\lambda$ the dominant weight $|a|$ times the fundamental weight, of colength $\frac{a^2}4-t_0^2$; for even $a$ this is $R_a\fm_p^{|a|/2}$ (Remark~\ref{rem:bw-resolved} and Lemma~\ref{lem:bw-lipman}). So the sheaves near $i_*\rho_*N_\lambda$ include sheaves on $T$ with hull $R_a$ and sheaves on smooth sections that are invertible: the hull jumps, as anticipated in Remark~\ref{rem:odd-sector}. The correspondence predicts how the Behrend weights of the sheaves with hull $R_a$ absorb these jumps; Theorem~\ref{thm:bw-even-first-modification} proves the prediction through length one for every nonzero even $a$, with $\nu_M(i_*R_a\fm_p)=(-1)^{r-1}$ when $|a|=2$ and $4(-1)^{r-1}$ when $|a|\ge4$.

\subsubsection*{Odd hulls in all orders}
On the sheaf side the odd hull $R_1$ is governed by the relative Quot scheme of its family. By Theorem~\ref{thm:bw-nonfree}, under Hypothesis~\ref{hyp:S} the hulls of class $v$ on the sections of $P_v$ form a flat family $\mathcal R$ over $S_0$, and $\mathcal R_{\bar y}=R_1$. Let $Q^k\to S_0$ be the relative Quot scheme of the quotients of $\mathcal R$ of length $k$ supported near $p$.

\begin{proposition}[Weights of the odd relative Quot scheme]\label{prop:bw-odd-weights}
Let $G\subset R_1$ with $R_1/G$ of length $k$ supported at $p$, and let $W$ be the corresponding point of the one-leg Quot scheme $\operatorname{Quot}^k(I_\ell)$ of Section~\ref{sec:odd}. Then
\[
 \nu_{Q^k}(\bar y,G)=(-1)^{r-k}\,\nu_{\operatorname{Quot}^k(I_\ell)}(W).
\]
\end{proposition}
\begin{proof}
By Hypothesis~\ref{hyp:S} the coordinate $s$ restricts to a submersion on $S_0$ at $\bar y$, so $S_0\cong\CC_s\times S'_0$ near $\bar y$ with $S'_0=S_0\cap\widetilde\Delta$ smooth of dimension $r-1$. By Proposition~\ref{hyp:V}, the holomorphic Morse lemma with parameters and Lemma~\ref{lem:bw-odd-module}, as in the proof of Theorem~\ref{thm:bw-nonfree}(1), near $p$ the family of sections and hulls over $S_0$ is the pullback along $s$ of the universal family $\bigl(\{xy-z^2+s^2=0\},\,M_s\bigr)$, $M_s=\operatorname{coker}\begin{psmallmatrix}x&z+s\\z-s&y\end{psmallmatrix}$, after replacing $s$ by $-s$ if necessary. Hence $Q^k\cong S'_0\times Q^k_{\mathrm{univ}}$ near $(\bar y,G)$, where $Q^k_{\mathrm{univ}}$ is the relative Quot scheme of $M_s$ over $\CC_s$.

The module $M_s$ is the ideal $(x,z-s)$ of the line $\ell_s=\{x=0,\ z=s\}$ in the surface: the generators of the cokernel map to $z-s$ and $-x$. In the coordinate $z'=z-s$ the line is the fixed line $\ell=\{x=z'=0\}$ and the surface is $\{f_s=0\}$ with $f_s=xy-z'^2-2sz'$. So $Q^k_{\mathrm{univ}}$ is the subscheme of $\CC_s\times\operatorname{Quot}^k(I_\ell)$ where $f_s\in I_{W'}$, that is, the zero scheme of the section $(s,W')\mapsto[f_s]$ of the tautological bundle with fibers $I_\ell/I_{W'}$, of rank $k$. At $(0,W)$ the flow of a vector field $\xi$ tangent to $\ell$ acts on $\operatorname{Quot}^k(I_\ell)$ and changes the section by $\pm[\xi(f_0)]$. These values form the image of the ideal $J^\ell=(x,yz',z'^2)$, since $\xi(f_0)=\alpha y+\beta x-2\gamma z'$ with $\alpha,\gamma\in(x,z')$ and $\beta$ arbitrary. The field $\partial_s$ changes the section by $[-2z']$. Since $I_\ell=J^\ell+\CC z'$, these derivatives span $I_\ell/I_W$, and Lemma~\ref{lem:flow-straightening} gives $(\CC_s\times\operatorname{Quot}^k(I_\ell),(0,W))\cong(Q^k_{\mathrm{univ}},(0,W))\times(\CC^k,0)$. So $\nu_{Q^k_{\mathrm{univ}}}(0,W)=(-1)^{k+1}\nu_{\operatorname{Quot}^k(I_\ell)}(W)$, and the factor $S'_0$ contributes $(-1)^{r-1}$.
\end{proof}

Proposition~\ref{prop:bw-odd-weights} is the analogue for the odd hull of Proposition~\ref{prop:versal-incidence}: the vector fields tangent to $\ell$ miss the direction $z'$ of $I_\ell/J^\ell$, and the Weyl cover supplies it. It remains to identify $Q^k$ with the sheaf moduli. The obstruction calculus of Section~\ref{sec:allorders} needs a gradient formula for the matrix factorization of the hull (Remark~\ref{rem:odd-sector}), which we now supply.

\begin{lemma}[Gradient formula for a matrix factorization]\label{lem:mf-gradient}
Let $\varphi\in\operatorname{Mat}_n(\widehat\OO_p)$ with $\det\varphi\ne0$, and let $M=\coker\bigl(\varphi:\widehat\OO_p^n\to\widehat\OO_p^n\bigr)$, with generators $m_i$ the images of the basis vectors $\varepsilon_i$ of the target, so that $\sum_i\varphi_{ij}m_i=0$ for every $j$. Let $V$ be a module of finite length, $q:M\to V$ a homomorphism, $w_i=q(m_i)$, and $L_1,L_2,L_3$ the actions of the coordinates on $V$.
\begin{enumerate}
\item The connecting map of $0\to\widehat\OO_p^n\xrightarrow{\varphi}\widehat\OO_p^n\to M\to0$ and the isomorphism $\kappa$ of Lemma~\ref{lem:gradient-formula}(1) identify $\Ext^2(V,M)$ with the tuples $e=(e_j)\in(V^\vee)^n$ such that $\sum_j\varphi_{ij}\cdot e_j=0$ for every $i$. We write $e=\kappa_M(\eta)$. This identification is natural in $V$.
\item For $\eta\in\Ext^2(V,M)$ and $a\in Z^1$,
\[
 \langle q_*\eta,a\rangle=\pm\sum_{i,j}\kappa_M(\eta)_j\bigl((D_a\varphi_{ij})\,w_i\bigr).
\]
\end{enumerate}
\end{lemma}
\begin{proof}
(1) $\Ext^2(V,\widehat\OO_p^n)=0$, and $\Ext^3(V,\widehat\OO_p^n)\cong(V^\vee)^n$ by Lemma~\ref{lem:gradient-formula}(1). So the connecting map is injective, with image the kernel of the map induced by $\varphi$, which is $e\mapsto(\sum_j\varphi_{ij}\cdot e_j)_i$. All maps are natural in $V$.

(2) Let $e=\kappa_M(\eta)$, and let $\beta$ be the cochain of $\Hom(K(V),\widehat\OO_p^n)$ with components $\beta_k=\sum_{i,j}\Delta_k\varphi_{ij}(x,L^\vee)\,e_j\otimes\varepsilon_i$, in the notation of the proof of Lemma~\ref{lem:gradient-formula}(2). Then
\[
 d\beta=\sum_{i,j}\bigl(\varphi_{ij}(x)-\varphi_{ij}(L^\vee)\bigr)e_j\otimes\varepsilon_i=\varphi(e\otimes1),
\]
because $\sum_j\varphi_{ij}(L^\vee)e_j=\sum_j\varphi_{ij}\cdot e_j=0$. So the image of $\beta$ in $\Hom(K_2(V),M)$ is a cocycle whose image under the connecting map is the class of $e\otimes1$; it represents $\eta$. Composing with $q$ replaces $\varepsilon_i$ by $w_i$ and gives the cocycle $b\in C^2$ with
\[
 b_k=\sum_{i,j}\sum_wc^{ij}_w\sum_{t:\,i_t=k}w_{>t}(L)\,P_{e_j,w_i}\,w_{<t}(L),\qquad P_{e,u}(v)=e(v)\,u,
\]
where $\varphi_{ij}=\sum_wc^{ij}_ww$. As in that proof, $\langle b,a\rangle=\sum_{i,j}\tr\bigl((D_a\varphi_{ij})P_{e_j,w_i}\bigr)=\sum_{i,j}e_j\bigl((D_a\varphi_{ij})w_i\bigr)$.
\end{proof}

Now let $f=xy-z^2$, $\varphi=\begin{psmallmatrix}x&z\\z&y\end{psmallmatrix}$, $R_0=\widehat\OO_p/(f)$, and $M=\coker\varphi$, the odd module $M_1$ of Section~\ref{sec:bw-nonfree}, with generators $m_1,m_2$. Let $\eta_s$ span $\Ext^1_{R_0}(M,M)\cong\CC$; we normalize it to be the class of the $s$-direction of the universal family of Lemma~\ref{lem:bw-odd-module}.

\begin{proposition}[Hull obstructions in the odd sector]\label{prop:odd-obstruction}
Let $G\subset M$ with $V=M/G$ of finite length, and let $\iota:G\to M$ and $q:M\to V$ be the maps. Let $0\to\CC\varepsilon\to A'\to A\to0$ be a small extension, let $s_A\in\fm_A$, let $M_A$ be the universal module over $s_A$, a module over $R_A=\widehat\OO_{p,A}/(f+s_A^2)$, and let $G_A\subset M_A$ be an $A$-flat submodule with $A$-flat quotient $V_A$ deforming $G\subset M$. Let $s_{A'}$ lift $s_A$, and let $G_{A'}$ be an $A'$-flat deformation of $G_A$ over $R_{A'}=\widehat\OO_{p,A'}/(f+s_{A'}^2)$. For $u\in\CC$ let $M_{A'}(u)$ be the universal module over $s_{A'}+\varepsilon u$, which is also an $R_{A'}$-module, and let $c(u)\in\Ext^1_{R_0}(G,M)$ be the obstruction to lifting $G_A\to M_A$ to a homomorphism $G_{A'}\to M_{A'}(u)$. Then
\[
 c(u)\in\CC\,\iota^*\eta_s,\qquad c(u)=c(0)\pm u\,\iota^*\eta_s .
\]
In particular $c(u)=0$ for some $u$.
\end{proposition}
\begin{proof}
The modules $M_{A'}(u)$ and $M_{A'}(0)$ are lifts of $M_A$ over the same ring, since $(s_{A'}+\varepsilon u)^2=s_{A'}^2$, and they differ by the class $u\eta_s$. Obstruction classes are affine in the lift of the target, so $c(u)=c(0)\pm u\,\iota^*\eta_s$. Let $\partial:\Ext^1_{R_0}(G,M)\to\Ext^2_{R_0}(V,M)$ be the connecting map. Since $\partial\iota^*=0$, the class $\eta=\partial c(u)$ does not depend on $u$. It suffices to show that $\eta=0$, because $\ker\partial=\iota^*\Ext^1_{R_0}(M,M)=\CC\,\iota^*\eta_s$.

\emph{Step 1: $\eta$ is determined by one number.} As in the proof of Proposition~\ref{prop:jacobian-all-orders}, Lemma~\ref{lem:cone-obstruction} applied over $\widehat\OO_p$ to $0\to G_A\to M_A\to V_A\to0$, with the lifts $G_{A'}$ and $M_{A'}(u)$, gives $\operatorname{ob}(V_A)=\pm q_*\operatorname{res}(\eta)$, where $\operatorname{res}$ is restriction of scalars to $\widehat\OO_p$. Let $e=\kappa_M(\operatorname{res}\eta)$, and write $\langle e,(v_1,v_2)\rangle=e_1(v_1)+e_2(v_2)$ for $(v_1,v_2)\in V^2$. For a polynomial vector field $\xi$ with $\operatorname{div}\xi=0$, Lemmas~\ref{lem:div-free} and~\ref{lem:mf-gradient}, with $D_{\xi_V}\varphi_{ij}=\xi(\varphi_{ij})(L)$, give
\[
 0=\langle\operatorname{ob}(V_A),\xi_V\rangle=\pm\sum_{i,j}e_j\bigl(\xi(\varphi_{ij})(L)\,w_i\bigr).
\]
For the Euler field $E=x\partial_x+y\partial_y+z\partial_z$ we have $E(\varphi_{ij})=\varphi_{ij}$, so the right side also vanishes for $\xi=hE$, by the relations $\sum_i\varphi_{ij}(L)w_i=q(\sum_i\varphi_{ij}m_i)=0$. Every polynomial field differs from a divergence-free one by a field $hE$ (proof of Lemma~\ref{lem:div-jacobian}). Taking $\xi=g\partial_x,g\partial_y,g\partial_z$ therefore shows that $e$ annihilates the submodule $N\subset V^2$ generated by $u_x=(w_1,0)$, $u_y=(0,w_2)$ and $u_z=(w_2,w_1)$. By Lemma~\ref{lem:mf-gradient}(1), $e$ also annihilates $N_0=\{(xv+zv',zv+yv'):v,v'\in V\}$. The $w_i$ generate $V$, so modulo $N$ every element of $V^2$ has the form $(0,gw_1)$, and $(0,zgw_1)$, $(0,ygw_1)$ and $(0,xgw_1)$ lie in $N+N_0$:
\begin{gather*}
 (0,zgw_1)=(xgw_1,zgw_1)-xg\,u_x,\qquad (0,ygw_1)=(zgw_1,ygw_1)-zg\,u_x,\\
 (0,xgw_1)=xg\,u_z-(xgw_2,zgw_2)+zg\,u_y .
\end{gather*}
Hence $(0,gw_1)\equiv g(0)\,(0,w_1)$ modulo $N+N_0$, so $V^2=N+N_0+\CC(0,w_1)$, and $e$ is determined by $e_2(w_1)$.

\emph{Step 2: $e_2(w_1)=0$.} Restriction of scalars is injective on $\Ext^2_{R_0}(V,M)$, because $\Hom_{R_0}(V,M)=0$, as in the proof of Proposition~\ref{prop:jacobian-all-orders}. So $\kappa_M\circ\operatorname{res}$ embeds $\Ext^2_{R_0}(V,M)$ into $(V^2/N_0)^\vee$, naturally in $V$, by Lemma~\ref{lem:mf-gradient}(1). The module $M^*=\Hom_{R_0}(M,R_0)\cong\coker\varphi^{\mathsf T}$ is maximal Cohen--Macaulay, with generators $n_1,n_2$ and relations $xn_1+zn_2=zn_1+yn_2=0$, and $M\cong\Hom_{R_0}(M^*,R_0)$. So $\mathbf R\Hom_{R_0}(N',M)\cong\mathbf R\Hom_{R_0}(N'\otimes^{\mathbf L}M^*,R_0)$, and local duality over the two-dimensional Gorenstein ring $R_0$ \cite[Theorem~3.5.8]{BrunsHerzog} identifies $\Ext^2_{R_0}(N',M)$ with the dual of $H^0\mathbf R\Gamma_\fm(N'\otimes^{\mathbf L}M^*)$, naturally in $N'$. For $N'=V$ this is $V\otimes M^*=V^2/N_0$, with $(v_1,v_2)\mapsto v_1\otimes n_1+v_2\otimes n_2$. Comparing dimensions, $\kappa_M\circ\operatorname{res}$ is an isomorphism. Two identifications of $\Ext^2_{R_0}(V,M)$ with $(V\otimes M^*)^\vee$ that are natural in $V$ differ by a natural automorphism of the functor $V\mapsto V\otimes M^*$ on modules of finite length, which is multiplication by a unit $g$ of $\widehat R_0$, because $\End(\widehat M^*)=\widehat R_0$.

For $N'=M$ the modules $\operatorname{Tor}_i(M,M^*)$, $i>0$, have finite length, since $M$ is locally free on the punctured spectrum, so $H^0\mathbf R\Gamma_\fm(M\otimes^{\mathbf L}M^*)$ is the torsion submodule of $M\otimes M^*$. It is dual to $\Ext^2_{R_0}(M,M)\cong\Ext^1_{R_0}(M,M)\cong\CC$, as $M$ is its own syzygy, and it is spanned by $\tau=m_1\otimes n_2-m_2\otimes n_1$: under the evaluation pairing, whose matrix is $\psi=\operatorname{adj}\varphi$, $\tau$ maps to $\psi_{12}-\psi_{21}=0$, so it is torsion, and it is not zero modulo $\fm$. The map $q^*:\Ext^2_{R_0}(V,M)\to\Ext^2_{R_0}(M,M)$ is dual to $q\otimes1$, which sends $\tau$ to $w_1\otimes n_2-w_2\otimes n_1$, the class of $(-w_2,w_1)=-u_z+2(0,w_1)$ in $V^2/N_0$. Since $q^*\eta=q^*\partial c(u)=0$, we get $e\bigl(g\cdot(-u_z+2(0,w_1))\bigr)=0$. By Step~1 this is $2g(0)\,e_2(w_1)$, because $e$ annihilates the submodule $N+N_0$. So $e_2(w_1)=0$, hence $e=0$ by Step~1, $\operatorname{res}\eta=0$, and $\eta=0$.
\end{proof}

\begin{theorem}[Odd hulls in all orders]\label{thm:bw-odd-reduction}
Assume Hypothesis~\ref{hyp:S}, and consider the sheaves $i_*G$ with $G\subset R_1$ and $R_1/G$ of length $k$ supported at $p$, with their points $(\bar y,G)$ of $Q^k$. The following are equivalent.
\begin{enumerate}
\item \emph{(Support lifting.)} For every $A$-point $(y_A,G_A)$ of $Q^k$ at $(\bar y,G)$, every small extension $A'\to A$ and every deformation $F_{A'}$ of $i_*G_A$ over $A'$, the local equation $t_{A'}=t(T_{A'})$ of $\Delta$ at the support $T_{A'}$ of $F_{A'}$ has a square root that lifts the coordinate $s_A=s(y_A)$.
\item The morphism $Q^k\to M$, $(y,G')\mapsto i_*G'$, is an isomorphism of germs at $(\bar y,G)$ for every such $G$.
\end{enumerate}
If they hold, then the first formula of Hypothesis~\ref{hyp:Iprime} holds for $v$ at $T$ for the sheaves whose modification is supported at the node, and \eqref{eq:bwmc} holds in all orders for the odd hull $R_1$ at $T$; both sides are $(-1)^r\bigl(1-2\sum_{n\ge1}q^{n(n+1)}\bigr)$.
\end{theorem}
\begin{proof}
The points of $Q^k$ carry the coordinate $s$ of $S_0$, and $s^2=t$, so (2) implies (1). Conversely, the morphism is injective on $A$-points: the hull of $G_A$ is $j_*j^*G_A=\mathcal R_{y_A}$, with $j$ the inclusion of the complement of $p$, and the sheaf $i_*\mathcal R_{y_A}$ determines $y_A$ by Theorem~\ref{thm:bw-nonfree}(1). For surjectivity we induct on the length of $A$. Let $F_A=i_*G_A$ with $(y_A,G_A)\in Q^k(A)$, and let $F_{A'}$ deform it over a small extension, with support $T_{A'}\in B(A')$ (Lemma~\ref{lem:artinian-support} and Corollary~\ref{cor:hyperplane-support}). By (1) choose $s_{A'}$ with $s_{A'}^2=t_{A'}$ lifting $s_A$. The square roots of $t_{A'}$ that lift $s_A$ are the $s_{A'}+\varepsilon u$, since $\varepsilon s_{A'}=0$, so the lifts of $y_A$ over $T_{A'}$ are points $y_{A'}(u)$, $u\in\CC$, of the Weyl chart. Over $y_{A'}(u)$ the local hull at $p$ extends to the universal module $M_{A'}(u)$ (Lemma~\ref{lem:bw-odd-module}). By Proposition~\ref{prop:odd-obstruction} there is $u^*$ for which $G_{A,p}\to\mathcal R_{A,p}$ lifts to $G_{A',p}\to M_{A'}(u^*)$; here the obstruction over the analytic local ring vanishes because it vanishes after completion. On a punctured neighborhood of $p$, $G_{A'}$ and $M_{A'}(u^*)$ are two extensions of the invertible sheaf $\mathcal R_A$, and their difference class is the restriction of this obstruction, as in the proof of Lemma~\ref{lem:hull-obstruction}(2). So they are isomorphic there, and $G_{A'}$ away from $p$ glues with $M_{A'}(u^*)$ near $p$ to a flat deformation $\mathcal R_{A'}$ of $\mathcal R_A$ over $T_{A'}$. By Theorem~\ref{thm:bw-nonfree}(1), applied to $i_*\mathcal R_{A'}$, the point $y_{A'}(u^*)$ lies in $S_0(A')$. The obstruction to lifting $G_A\to\mathcal R_A$ to $G_{A'}\to\mathcal R_{A'}$ lies in $\Ext^1_T(G,R_1)$, which injects into its stalk at $p$ because $\mathcal Hom(G,R_1)=\OO_T$ and $H^1(\OO_T)=0$; the stalk is the local obstruction, which vanishes. The lift is injective with $A'$-flat cokernel by the local flatness criterion, so $F_{A'}=i_*G_{A'}$ with $(y_{A'}(u^*),G_{A'})\in Q^k(A')$. Both functors are pro-represented, the second because $i_*G$ is simple, so Artin approximation \cite{Artin} gives (2).

Under (2), Proposition~\ref{prop:bw-odd-weights} gives $\nu_M(i_*G)=(-1)^{r-k}\nu_{\operatorname{Quot}^k(I_\ell)}(W)$. The left side of \eqref{eq:bwmc} for $R_1$ is then $(-1)^r\prod_m(1-q^m)^2\sum_kD^{\mathrm{odd}}_kq^k$, which is $(-1)^r\bigl(1-2\sum_{n\ge1}q^{n(n+1)}\bigr)$ by Theorem~\ref{conj:oddnode}, and the right side is the case $a=1$ of Proposition~\ref{prop:bw-tangency-period}.
\end{proof}

\begin{proposition}[The support at first order]\label{prop:bw-odd-first-order}
Let $G\subset M_1$ be a submodule of finite colength, and let $g\in\widehat\OO_p$ with $g(0)\ne0$. Then $G$ has no $\CC[\varepsilon]$-flat deformation over $\widehat\OO_p[\varepsilon]/(xy-z^2+\varepsilon g)$. Consequently condition~(1) of Theorem~\ref{thm:bw-odd-reduction} holds for $A=\CC$, and $Q^k\to M$ induces an isomorphism of Zariski tangent spaces at $(\bar y,G)$ for every $k$.
\end{proposition}
\begin{proof}
Put $Q=\widehat\OO_p$ and $f=xy-z^2$, so that $R_0=Q/(f)$. First, $G$ has infinite projective dimension over $R_0$. Otherwise $\operatorname{pd}G\le1$ by the Auslander--Buchsbaum formula, since $G$ is torsion free and so has depth at least one, and there is an exact sequence $0\to R_0^a\to R_0^{a+1}\to G\to0$. All three modules are locally free on the punctured spectrum, so taking determinants shows that $G$ is trivial there. But there $G$ agrees with $M_1$, whose class in $\operatorname{Cl}(R_0)=\ZZ/2$ is not zero.

Let $(F,\partial)$ be a free resolution of $G$ over $R_0$, and let $\tilde\partial$ lift its differential to free $Q$-modules. Then $\tilde\partial^2=f\tilde t$ for a map $\tilde t$ of degree $-2$. The reduction of $\tilde t$ is a chain map whose class $\chi_G\in\Ext^2_{R_0}(G,G)$ does not depend on the choices, and Yoneda product with $\chi_G$ is the Eisenbud operator on $\Ext^*_{R_0}(G,\CC)$ \cite{Eisenbud}. This graded module is finitely generated over the polynomial ring $\CC[\chi]$ \cite{Gulliksen,Eisenbud}, and it is not of finite length because $\operatorname{pd}G=\infty$. Hence $\chi_G\ne0$.

Now suppose that $G_\varepsilon$ is such a deformation. Since $g$ is a unit, $\varepsilon=-g^{-1}f$ in $Q[\varepsilon]/(f+\varepsilon g)$, which is therefore $Q/(f^2)$, and $G_\varepsilon$ is a $Q/(f^2)$-module, flat over $\CC[f]/(f^2)$, with $G_\varepsilon/fG_\varepsilon\cong G$. By flatness, a free resolution $(\widetilde F,D)$ of $G_\varepsilon$ over $Q/(f^2)$ reduces modulo $f$ to a free resolution of $G$, and we may take $\tilde\partial$ to lift $D$. Then $\tilde\partial^2\equiv D^2=0$ modulo $f^2$, so $\tilde t\equiv0$ modulo $f$, because $f$ is a nonzerodivisor on free $Q$-modules. Hence $\chi_G=0$, a contradiction.

For the consequence, let $F_{A'}$ be a deformation of $i_*G$ over $A'=\CC[\varepsilon]$, with support $T_{A'}$ and $t_{A'}=\varepsilon t_1$. By Lemma~\ref{lem:artinian-support} its stalk at $p$ is a $\CC[\varepsilon]$-flat deformation of $G$ over the local ring of $T_{A'}$ at $p$, which is $Q[\varepsilon]/(f+\varepsilon t_1)$ in the coordinates of Proposition~\ref{hyp:V}. So $t_1=0$, and $0$ is a square root of $t_{A'}$ that lifts $s_A=0$. The proof of Theorem~\ref{thm:bw-odd-reduction} for the small extension $\CC[\varepsilon]\to\CC$ then shows that every first-order deformation of $i_*G$ comes from a unique tangent vector of $Q^k$.
\end{proof}

For $G=M_1$ the first assertion is the part of Lemma~\ref{lem:bw-odd-module} that excludes first-order deformations along the smoothing direction. For an ideal $G\subset R_0$ of finite colength the assertion can fail, since such an ideal may have finite projective dimension: the ideal $(x,y)$ deforms over $xy-z^2+\varepsilon$ as the ideal of the subscheme $\{x=y=0,\ z^2=\varepsilon\}$. This is why the points of an even modification move off the node into the smoothing, while those of an odd one stay on the Weyl cover.

The support condition also holds along arcs, by a global argument: the class of the hull of a nearby sheaf must stay Hodge along the support.

\begin{proposition}[The support along arcs]\label{prop:bw-odd-arcs}
Assume Hypothesis~\ref{hyp:S}, and let $(\bar y,G)$ be a point of $Q^k$ as in Theorem~\ref{thm:bw-odd-reduction}. Every morphism $\psi:\operatorname{Spec}\CC[[\lambda]]\to M$ that maps the closed point to $i_*G$ lifts to $Q^k$. Hence $Q^k\to M$ is a closed embedding of germs at $(\bar y,G)$, and the two germs have the same reduction.
\end{proposition}
\begin{proof}
Let $F'$ be the family defined by $\psi$, let $T_\lambda$ be its supports (Lemma~\ref{lem:artinian-support}), let $t(\lambda)\in\CC[[\lambda]]$ be the local equation of $\Delta$ along them, and let $G'$ be the local module of $F'$ at $p$. As in the proof of Theorem~\ref{thm:bw-nonfree}(1), $G'$ is a $\CC[[\lambda]]$-flat module with closed fiber $G$ over $\mathcal W=\widehat\OO_p[[\lambda]]/(f+t(\lambda))$, $f=xy-z^2$. Its fibers are torsion free of rank one, so $G'$ is torsion free of rank one over the normal domain $\mathcal W$. Let $R'$ be its reflexive hull.

\emph{Step 1.} If $G'\subset\lambda R'$, then $R'\subset\lambda R'$, because $\lambda R'$ is reflexive, which is absurd. So the map $G=G'/\lambda G'\to R'_0=R'/\lambda R'$ is nonzero, hence injective, as $R'_0$ is torsion free by Serre's condition $S_2$ for $R'$. Thus $R'/G'$ is $\CC[[\lambda]]$-flat. It is supported in codimension two, where $\mathcal W$ is singular or $G'$ is not free, so it is finite over $\CC[[\lambda]]$, and $G\subset R'_0$ has finite colength. In particular $R_0'^{\,**}=G^{**}=M_1$.

\emph{Step 2: $t\ne0$ of even order.} Write $t=\sigma^2$ with $0\ne\sigma\in\CC[[\lambda]]$. Then $\lambda\mapsto(\sigma(\lambda),T_\lambda)$ is an arc $\tilde\psi$ of the Weyl chart that lifts the supports. Pulling back the simultaneous resolution along $\tilde\psi$ gives a smooth family $\widehat{\mathcal T}\to\operatorname{Spec}\CC[[\lambda]]$ and a morphism $\rho:\widehat{\mathcal T}\to\mathcal T$ onto the family of supports, which is an isomorphism off the exceptional curve $E$ of the closed fiber. Let $\mathcal R'$ be the reflexive hull of the family of sheaves on $\mathcal T$, so that $\mathcal R'=R'$ near $p$. As $\widehat{\mathcal T}$ is regular and $\rho$ is small, $\widehat{\mathcal L}=(\rho^*\mathcal R')^{**}$ is invertible and $\rho_*\widehat{\mathcal L}=\mathcal R'$. Let $c$ be the class of $\widehat{\mathcal L}|_{\widehat T}$. The sheaf $\rho_*(\widehat{\mathcal L}|_{\widehat T})$ contains $R'_0$ with finite colength, so its hull is $R_1$, and $c=c_b=v+b\delta$ for some $b\in\ZZ$ by Lemma~\ref{lem:bw-decomposition}. The line bundle $\widehat{\mathcal L}|_{\widehat T}$ extends over every truncation of $\tilde\psi$. So by Bloch's semiregularity, as in Step~2 of the proof of Theorem~\ref{thm:bw-cartier}, $\tilde\psi$ factors through the formal completion of $Z(\sigma_{c_b})$ at $\bar y$. If $b\notin\{0,1\}$, this zero scheme is the double structure of the proof of Proposition~\ref{prop:bw-tangency-period}, on which $s^2=0$; then $\sigma^2=0$, which is absurd. Replacing $\sigma$ by $-\sigma$ replaces $c_b$ by $s_\delta(c_b)=c_{1-b}$, so we may assume $b=0$. Then $\tilde\psi$ factors through $Z(\sigma_v)=S_0$, and $\widehat{\mathcal L}$ extends the nef line bundle $N$ of Theorem~\ref{thm:bw-nonfree}. By the uniqueness of such extensions, $\mathcal R'$ is the family $\mathcal R$ of hulls over $S_0$, pulled back along $\tilde\psi$. With Step~1, $(\tilde\psi,G')$ is an arc of $Q^k$ that lifts $\psi$.

\emph{Step 3: $t$ does not have odd order.} Compose $\psi$ with $\mu\mapsto\lambda=\mu^2$. The new arc has $t(\mu^2)$ of even order, so by Step~2 it lifts to an arc of $Q^k$ whose $s$-coordinate $\sigma(\mu)$ satisfies $\sigma(\mu)^2=t(\mu^2)$. The new arc is invariant under $\mu\mapsto-\mu$, and $Q^k\to M$ is injective on arcs, by the proof of Theorem~\ref{thm:bw-odd-reduction}. So the lift is invariant too, and $\sigma(-\mu)=\sigma(\mu)$. Hence $\sigma$ has even order, and $t$ has even order in $\lambda$.

\emph{Step 4: $t=0$.} Then the supports stay in $\Delta$, and near $p$ the family is $\mathcal W=R_0[[\lambda]]$, with $R_0=\widehat\OO_p/(f)$. Its resolution near $p$ is $\widehat T\times\operatorname{Spec}\CC[[\lambda]]$, whose line bundles come from $\widehat T$. So $R'$ is the reflexive hull of $(\rho_*N')[[\lambda]]$ for a line bundle $N'$ on $\widehat T$, that is, $R_0[[\lambda]]$ or $M_1[[\lambda]]$, and by Step~1 it is $M_1[[\lambda]]$. Hence the reflexive hull of the family of sheaves on the supports is a deformation of $R_1$, and by Theorem~\ref{thm:bw-nonfree}(1) it lies over an arc of $Z(\bar\sigma_v)=S_0$ with $s^2=t=0$, that is, over an arc of $S'_0$. With Step~1, $\psi$ lifts to $Q^k$.

For the last assertions, $Q^k\to M$ is a monomorphism of germs that is an isomorphism on tangent spaces (Proposition~\ref{prop:bw-odd-first-order}), hence a closed embedding. By the curve selection lemma, a closed subgerm that contains every arc of a germ has the same reduction.
\end{proof}

All deformation rings below are local Artinian $\mathbb C$-algebras.
The formal statements can equivalently be made over complete local bases
and then evaluated on their Artinian quotients.  Put
\[
 R_A=A[[x,y,z]]/(xy-z^2+t),\qquad t\in\mathfrak m_A,
 \qquad U_A=\operatorname{Spec}R_A\setminus\{\mathfrak m_{R_A}\}.
\]
The cover $U_A=D(x)\cup D(y)$ is valid: on the complement of these
two opens, $z^2=t$ is nilpotent.  On their intersection $z$ is invertible.
For $u\in\mathfrak m_A$ define an invertible sheaf $\mathcal L_A(t,u)$
by the transition function
\begin{equation}\label{oddtrace:g}
 g(t,u)=-\frac z x\exp\left(
 -\sum_{j\geq1}\frac{t^j}{2jz^{2j}}
 -u\sum_{j\geq0}\frac{t^j}{(2j+1)z^{2j+1}}
 \right).
\end{equation}
The sums and exponential are finite modulo $\mathfrak m_A^N=0$.
Set
\[
 h_t(z)=\sum_{j\geq0}\frac{t^j}{(2j+1)z^{2j+1}}.
\]
Two identities that will be used are
\begin{equation}\label{oddtrace:identities}
 g(s^2,s)=-\frac{z-s}{x},\qquad
 g(t,u)g(t,-u)=\frac y x.
\end{equation}
The second right hand side is a Cech coboundary for $D(x)\cup D(y)$.

\begin{lemma}[The trace coordinate of a punctured determinant]
\label{oddtrace:local}
Let $G_A$ be an $A$-flat $R_A$-module whose special fiber is a
finite-colength submodule of the odd rank-one reflexive module $M_1$.
Then $G_A|_{U_A}$ is invertible and there is a unique
$u(G_A)\in\mathfrak m_A$ such that
\[
 G_A|_{U_A}\cong\mathcal L_A(t,u(G_A)).
\]
This coordinate commutes with base change.  If $G_A$ is a
finite-colength flat submodule of the standard module
\[
 M_s=\operatorname{coker}
 \begin{pmatrix}x&z+s\\z-s&y\end{pmatrix},\qquad s^2=t,
\]
then $u(G_A)=s$.
\end{lemma}
\begin{proof}
Invertibility on $U_A$ follows from $A$-flatness and the local
flatness criterion, since the special fiber is invertible there.
Choose a surjection $R_A^n\to G_A$ and let $K_A$ be its kernel.
It is $A$-flat, and $K_0$ is maximal Cohen--Macaulay.  Over the
$A_1$ singularity,
\[
 K_0\cong M_1^{\oplus a}\oplus R_0^{\oplus b}.
\]
The integer $a$ is odd: taking determinants on $U_0$ gives
$\det K_0=(G_0|_{U_0})^{-1}$, the nonzero class of
$\operatorname{Cl}(R_0)=\mathbb Z/2$.

Write $P_A=A[[x,y,z]]$.  Lifting a free $P_0$-presentation of
$K_0$ shows that $K_A$ has a free $P_A$-resolution of length one.
Indeed, the kernel of a lifted surjection is $A$-flat and its special
fiber is free over $P_0$, so it is free over $P_A$ by the local
flatness criterion and Nakayama.  Multiplication by $xy-z^2+t$
therefore gives a matrix factorization.  The blocks corresponding
to $R_0^{\oplus b}$ split off: they contain unit entries in the
companion matrix.  They affect the punctured determinant only by
a trivial line bundle.

Apply the relative Faltings--Kn\"orrer equivalence to the remaining
factorization, with coefficient ring $A[[z]]$ and potential $z^2-t$.
This equivalence is valid over complete local coefficient rings;
see \cite[Theorem~4(ii)]{BertinRosay}.
It identifies the factorization, up to contractible blocks, with
the image of a pair $(P,Q)$ satisfying
\[
 PQ=QP=(z^2-t)I_a,\qquad P\bmod\mathfrak m_A
 =Q\bmod\mathfrak m_A=zI_a.
\]
The cokernel of $P$ is finite and flat over $A$.  For finiteness,
$z\operatorname{coker}P\subset\mathfrak m_A\operatorname{coker}P$
implies that a power of $z$ kills it.  Flatness follows from the
injectivity of $zI_a$ on the special fiber of its free presentation.
Thus the cokernel is free of rank $a$ over $A$.  Let $-S$ be the
action of $z$ on this free module.  Then
\[
 S\in\operatorname{Mat}_a(\mathfrak m_A),\qquad S^2=tI_a,
\]
and its presentation is equivalent to $zI_a+S$; the companion
matrix is $zI_a-S$.  Consequently, up to free summands, $K_A$ is
the cokernel of
\begin{equation}\label{oddtrace:block}
 \Phi_S=\begin{pmatrix}xI_a&zI_a+S\\zI_a-S&yI_a\end{pmatrix}.
\end{equation}
Stable equivalence suffices here, since adding a free module does
not change the punctured determinant.

On $D(x)$ use the images of the second block of generators as a
basis; on $D(y)$ use the first block.  The transition matrix is
$-(zI_a-S)/x$, so its determinant is
\[
 (-z/x)^a\exp\left(-\sum_{n\geq1}
                  \frac{\operatorname{tr}(S^n)}{nz^n}\right).
\]
Put $u_K=\operatorname{tr}S$.  Since $S^2=tI_a$,
$\operatorname{tr}S^{2j}=at^j$ and
$\operatorname{tr}S^{2j+1}=u_Kt^j$.
Writing $a=2b'+1$, the preceding transition is
\[
 (y/x)^{b'}g(t,u_K).
\]
The first factor is a coboundary.  Since
$\det K_A=(G_A|_{U_A})^{-1}$, identity
\eqref{oddtrace:identities} proves existence with
$u(G_A)=-\operatorname{tr}S$.

For uniqueness, the ratio of the transitions with parameters $u,u'$
is $\exp(-(u-u')h_t)$.  The logarithm identifies the kernel of
$\operatorname{Pic}(U_A)\to\operatorname{Pic}(U_0)$ with
$H^1(U_A,\mathfrak m_A\mathcal O_{U_A})$.
There is no quotient by connecting classes of units: every unit of
$R_0=H^0(U_0,\mathcal O)$ lifts to a unit of
$R_A=H^0(U_A,\mathcal O)$, the equalities being Hartogs for the
relative Cohen--Macaulay ring.
Now
\[
 H^1(U_A,\mathcal O)
 =R_A[x^{-1},y^{-1}]/(R_A[x^{-1}]+R_A[y^{-1}]).
\]
As an $A$-module this has the Cech basis
$x^{-i}y^{-j},zx^{-i}y^{-j}$, $i,j\geq1$.
The coefficient of $z/(xy)$ in $h_t$ is exactly one: expand
$z^{-2j-1}=z(xy+t)^{-j-1}$.
Therefore $(u-u')[h_t]=0$ implies $u=u'$.
This proves independence of the syzygy and all choices, and base
change.  The last assertion follows from
$M_s|_{U_A}=\mathcal L_A(s^2,s)$ and uniqueness.
\end{proof}

Let $\mathcal T\to B$ be the hyperplane family near a section $T_0$
with just one node $p$.  Work over the completed local base of $B$.
Choose the local equation $xy-z^2+t=0$, with $t$ a discriminant
coordinate.  Write $U_0=T_0\setminus\{p\}$ and let $L_0$ be the
restriction to $U_0$ of an odd reflexive hull $R_1$.
An integral lift $c$ of its class to the resolution is chosen so
that $c\cdot\delta=1$; its Hodge section is denoted $\sigma_v$ as above (subtracting a rational multiple of the hyperplane class
does not change that section).  On the Weyl cover $t=s^2$,
\[
 \sigma_v=\pi^*A-\tfrac12s\tau,
 \qquad \sigma_\delta=s\tau.
\]

\begin{lemma}[The gluing obstruction is affine in the trace coordinate]
\label{oddtrace:picard}
For an Artinian point $b_A$ of $B$ and $u\in\mathfrak m_A$, there
exists a deformation $L_A$ of $L_0$ on $\mathcal T_{b_A}\setminus\{p\}$
whose restriction to the punctured completed local neighborhood
is $\mathcal L_A(t(b_A),u)$ if and only if
\begin{equation}\label{oddtrace:period}
 A(b_A)-\tfrac12u\tau(b_A)=0.
\end{equation}
The equality is in $H^2(\mathcal T_{b_A},\mathcal O)$, identified
with the Hodge obstruction bundle as above.
\end{lemma}
\begin{proof}
We give the formal gluing calculation, so that no assertion about
flatness of a reflexive hull is used.

First $H^2(U_0,\mathcal O)=0$.  The local-to-global sequence is
\[
 H^2_p(T_0,\mathcal O)\longrightarrow H^2(T_0,\mathcal O)
 \longrightarrow H^2(U_0,\mathcal O)\longrightarrow0.
\]
By local and global duality the dual of the first arrow is the
restriction of global dualizing forms to the completed germ at
$p$.  This is injective because $T_0$ is integral.  The first arrow
is therefore onto.  It follows by successive square-zero
extensions that $L_0$ has a formal reference lift
$L_U^{\rm ref}$ over the punctured family $U\to\widehat B$.
No particular reference lift will be needed.

The transition $g(t,0)$ defines a local reference line bundle on
the punctured node over the whole formal base.  Its special fiber
is the restriction of $L_0$.  Thus the ratio of
$\mathcal L(t,u)$ and $L_U^{\rm ref}$, restricted to the punctured
formal neighborhood, is trivial on the special fiber.  Taking
its logarithm gives a class in
$H^1(U_{\rm loc},\mathfrak m\mathcal O)$.  Its boundary in
$H^2(\mathcal T,\mathfrak m\mathcal O)$ is the obstruction to
correcting the reference lift so that its local restriction is
$\mathcal L(t,u)$.  This is precisely the local-to-global exact
sequence for the complement of $p$, or its completed Cech version.
It vanishes if and only if the correction exists.

The logarithm of $g(t,u)/g(t,0)$ is $-u h_t(z)$.
Consequently the obstruction has the form
\begin{equation}\label{oddtrace:affine}
 E(t,b,u)=E_0(t,b)+uE_1(t,b).
\end{equation}
Here $b$ denotes the remaining base coordinates.  The target is
the free formal bundle $R^2\pi_*\mathcal O_{\mathcal T}$.
The vanishing of $H^1(T_0,\mathcal O)$ identifies the obstruction
with a section of its maximal-ideal part, with no ambiguity from
connecting classes.  Changing the reference lift changes the
logarithmic class by a class coming from $U$, whose boundary is
zero.  Thus this boundary class is canonical and commutes with
Artinian base change.  We normalize its sign and its constant
factor once, as specified below, and denote the normalized class
by $E$.  This normalization does not change its zero scheme or
its affine dependence on $u$.

To identify the two coefficients, pull back to the Weyl cover and
put $u=s$, $t=s^2$.  By \eqref{oddtrace:identities}, the prescribed
local line bundle is now the punctured restriction of $M_s$.
On the simultaneous resolution it extends to the standard line
bundle $N_s$ of degree one on the exceptional curve.  Let $L_c$ be
the central line bundle of class $c$ on the resolved surface.
The reference lift on the complement and $N_s$ are local
deformations of the two restrictions of $L_c$.  Their logarithmic
mismatch on the punctured overlap therefore has boundary equal
to the obstruction $\partial_{\rm Pic}(L_c)$ to deforming $L_c$.

For completeness this identifies the obstruction as an actual
formal section.  On any Artinian pullback $\widehat T_A$ of the
smooth simultaneous resolution use the exact sequences
\[
 \begin{gathered}
 1\longrightarrow1+\mathfrak m_A\mathcal O_{\widehat T_A}
 \longrightarrow\mathcal O_{\widehat T_A}^{*}
 \longrightarrow\mathcal O_{\widehat T_0}^{*}
 \longrightarrow1,\\
 0\longrightarrow2\pi i\mathbb Z
 \longrightarrow\mathcal O_{\widehat T_A}
 \xrightarrow{\exp}\mathcal O_{\widehat T_A}^{*}
 \longrightarrow1.
 \end{gathered}
\]
The logarithm identifies the left term of the first sequence with
$\mathfrak m_A\mathcal O_{\widehat T_A}$.  Choose local lifts
$\widetilde g_{ij}$ of transition functions of $L_c$, and local
logarithms on a sufficiently fine analytic cover.  Their Cech
boundary has the form
\[
 \delta\log(\widetilde g_{ij})=2\pi i\,n_{ijk}+\epsilon_{ijk},
 \qquad [n_{ijk}]=c,\qquad
 [\epsilon_{ijk}]=\partial_{\rm Pic}(L_c).
\]
It follows that the image of $\partial_{\rm Pic}(L_c)$ in
$H^2(\widehat T_A,\mathcal O)$ is $-2\pi i$ times the image of the
flat integral class $c$.  Moreover
\[
 H^2(\widehat T_A,\mathfrak m_A\mathcal O)
           \longrightarrow H^2(\widehat T_A,\mathcal O)
\]
is injective because $H^1(\widehat T_0,\mathcal O)=0$.
Thus the comparison determines the obstruction class itself,
not only its vanishing ideal.  We choose the boundary orientation
as in this calculation and multiply it by $-1/(2\pi i)$ in the
definition of $E$.

The image of $c$ in $H^2(\widehat T_A,\mathcal O)$ is its Hodge
section; subtracting the hyperplane class does not change it.
Hence the normalized class is exactly $\sigma_v$.
The targets on the resolved and singular families are canonically
identified by $R\rho_*\mathcal O=\mathcal O$.  This identity persists
after Artinian base change, by the vanishing on the rational-double-
point fibers and induction on the Artinian base.  Their second
cohomology is free and commutes with base change.  The logarithmic
construction and the exponential-sequence calculation are
compatible with every Artinian quotient, so the resulting equality
is an equality of formal sections over the entire Weyl base.

We have proved
\[
 E_0(s^2,b)+sE_1(s^2,b)=A(s^2,b)-\tfrac12s\tau(s^2,b).
\]
Taking the even and odd parts in $s$ gives $E_0=A$ and
$E_1=-\tau/2$.  Substitution into \eqref{oddtrace:affine} proves
\eqref{oddtrace:period} and the claimed equivalence.
\end{proof}

\begin{lemma}[The extended Hodge equation recovers the Weyl root]
\label{oddtrace:root}
Assume Hypothesis~\ref{hyp:S}.  The formal zero scheme of
\[
 (b,u)\longmapsto A(b)-\tfrac12u\tau(b)
\]
in $B\times\mathbb A^1_u$ is the graph of $S_0$ under
$s\mapsto u=s$; in particular its ideal contains $t-u^2$.
\end{lemma}
\begin{proof}
Use the elimination in Steps 3--4 of the proof of Theorem
\textup{\ref{thm:cosets}}, but leave $t$ and $u$
independent.  In that proof the function
$\Psi(z,t,w,b)=A(t,w,b)+z\tau(t,w,b)$ first eliminates the
$4-r$ variables $w$.  Its remaining component is
\[
 G(z,t,b)=(t-4z^2)G_1(z,t,b),
\]
and one component of $G_1$ is a unit.  Set $z=-u/2$.
The remaining equation is exactly $t=u^2$, and after imposing it
the other equations are those defining $S_0$.  This is a
scheme-theoretic computation over the formal base.
\end{proof}

\begin{lemma}[The Picard obstruction for tensor powers]
\label{oddtrace:picard-powers}
Let $a\in\mathbb Z$ and let $L_{a,0}=L_0^{\otimes a}$, with negative
powers interpreted as powers of the dual.  Define the prescribed
local punctured line bundle $\mathcal L_{a,A}(t,u)$ by the transition
\[
                  g(t,0)^a\exp(-u h_t(z)).
\]
For odd $a$ it is isomorphic to $\mathcal L_A(t,u)$, and for even
$a$ it has transition $\exp(-u h_t(z))$, up to a Cech coboundary.
There exists a deformation of $L_{a,0}$ on the global punctured
surface with this local restriction if and only if
\[
                         aA(b_A)-\tfrac12u\tau(b_A)=0.
\]
This is an equality of the normalized formal obstruction section.
Under Hypothesis~\ref{hyp:S}, if $a\ne0$, its zero scheme satisfies
$t=u^2/a^2$ and is the graph of $S_0$ with $u=as$.
\end{lemma}
\begin{proof}
Use $(L_U^{\rm ref})^{\otimes a}$ as the global punctured reference.
The logarithmic mismatch at $u=0$ is $a$ times the mismatch for
$L_0$, while changing $u$ adds $-u h_t$.  The obstruction is
therefore $aE_0+uE_1=aA-u\tau/2$ by
Lemma~\ref{oddtrace:picard}.  The parity assertions follow from
$g(t,0)^2=y/x$, which is a coboundary.  For $a\ne0$, divide the
section by $a$ and apply Lemma~\ref{oddtrace:root} with $u/a$ in
place of $u$.
\end{proof}

\begin{theorem}[Odd hull comparison from the punctured determinant]
\label{oddtrace:comparison}
Under Hypothesis~\ref{hyp:S}, condition \textup{(1)} of
Theorem~\textup{\ref{thm:bw-odd-reduction}} holds for
every finite colength $k$.  Consequently $Q^k\to M$ is an
isomorphism of germs at every punctual modification of $R_1$,
and the odd formula of Hypothesis~\ref{hyp:Iprime} and the odd
Behrend--McKay comparison hold in
all lengths along this tangency locus.
\end{theorem}
\begin{proof}
Let $A'\to A$ be a small extension, let
$(y_A,G_A)\in Q^k(A)$, and let $F_{A'}$ deform $i_*G_A$.
The Artinian support lemma writes
$F_{A'}=i_*G_{A'}$ on its deformed hyperplane section
$T_{A'}$.  Off $p$, $G_{A'}$ is invertible, by flatness and its
invertible special fiber.

Lemma~\ref{oddtrace:local} supplies the canonical punctured
determinant coordinate $u_{A'}$.  The restriction of $G_{A'}$
to $T_{A'}\setminus\{p\}$ is already a global punctured lift of
$L_0$ with this local class.  Lemma~\ref{oddtrace:picard} therefore
gives
\[
 A(T_{A'})-\tfrac12u_{A'}\tau(T_{A'})=0.
\]
By Lemma~\ref{oddtrace:root}, $u_{A'}^2=t(T_{A'})$.
After restriction to $A$, the given inclusion
$G_A\subset\mathcal R_{y_A}$ identifies its punctured restriction
with $M_{s_A}$.  Uniqueness in Lemma~\ref{oddtrace:local} gives
$u_{A'}\bmod A=s_A$.  Thus $u_{A'}$ is the required square root
lifting the chosen root.  Theorem~\ref{thm:bw-odd-reduction} and
Proposition~\ref{prop:bw-odd-weights} give the remaining conclusions.
\end{proof}
For $R_{-1}$ apply the theorem to $-v-\delta$, whose intersection with $\delta$ is one and whose Hodge locus is $\iota(S_0)$. Thus the comparison holds for both $R_1$ and $R_{-1}$.\par

\begin{remark}[Scope of the odd comparison]\label{rem:bw-odd-remaining}
Theorem~\ref{oddtrace:comparison} proves condition~(1) of Theorem~\ref{thm:bw-odd-reduction} in every Artinian order under Hypothesis~\ref{hyp:S}, so the comparison includes the nilpotent structure. The global Picard obstruction is essential: its local analogue, for deformations of the module $G$ over the semi-universal deformation of the node, has a negative answer. Indeed, let $I=(x,z-\lambda)$ on the threefold $xy=(z-\lambda)(z+\lambda)$, the base change of the local family along $t=\lambda^2$. The symbolic power $I^{(3)}$ is $\CC[[\lambda]]$-flat, and its closed fiber is the complete submodule $\rho_*N_{3\omega}=\fm M_1$ of colength two (Lemma~\ref{lem:bw-lipman}). Its hull has class three, so the family is not induced from $Q^2_{\mathrm{univ}}$, whose hulls have classes $\pm1$. By Proposition~\ref{prop:odd-obstruction} and the proof of Theorem~\ref{thm:bw-odd-reduction}, the local form of condition~(1) therefore fails along this family in some order, although $t=\lambda^2$ is a square. In the proof of Proposition~\ref{prop:bw-odd-arcs} such families are excluded by the Hodge condition, since the class of a hull of class three is Hodge only on a double structure along $\Delta_v$. In the even sector the analogous local statement fails as well (Proposition~\ref{prop:nodal-no-flat-hull}), and there the global argument of Theorem~\ref{thm:allorders} removes the obstruction in all orders. For $R_{\pm1}$ the punctured determinant provides the corresponding global argument in all orders. The formula of Lemma~\ref{oddtrace:picard-powers} also records the global constraint for the other powers of the hull.

Step~2 of the proof of Proposition~\ref{prop:bw-odd-arcs} applies verbatim to a sheaf with hull $R_a$, $|a|\ge2$, and to an arc that lifts to the Weyl cover and leaves $\Delta$. Such an arc lies over $S_0$ or $\iota(S_0)$, and the hulls of its sheaves off $\Delta$ have the classes $av$ or $av+a\delta$. Their closed fibers lie in the complete submodule of $R_a$ described after Proposition~\ref{prop:bw-tangency-period}. This is the jump of the hull, seen on arcs.
\end{remark}

\begin{lemma}[A node and a transverse critical branch]\label{lem:node-axis-rigidity}
Let $d\geq0$, let $q=x_1^2+x_2^2+x_3^2$, and put
\[
Y_1=\{y=0,q=0\},\qquad Y_2=\{x_1=x_2=x_3=0\}
\subset (\mathbb C^d_b\times\mathbb C^3_x\times\mathbb C_y,0).
\]
Suppose $Y_1,Y_2\subset M=\operatorname{Crit}(W)$ and $M$ is smooth
of dimension $d+2$ along $Y_1\setminus(Y_1\cap Y_2)$. Then $W-W(0)$
is analytically right equivalent, with the $b$ coordinates as parameters,
to $yq$. In particular $M$ is reduced and $\nu_M(0)=(-1)^d$.
\end{lemma}
\begin{proof}
Subtract the constant value on the two connected critical subgerms.
Expanding in $y$, the conditions on $Y_1$ imply
\[
 W=y^2A+yqB+q^2C,
\]
where $A=A(x,y,b)$ and $B,C$ are independent of $y$. Indeed, the
coefficient of $y$ is divisible by $q$, and the constant coefficient
and its first $x$ derivatives vanish on the irreducible quadric, so
the constant coefficient is divisible by $q^2$. The conditions on
$Y_2$ give $A\in(x_1,x_2,x_3)^2$.

At a smooth point of $Y_1$, $(y,q)$ are normal coordinates. Smoothness
of the critical scheme gives a nondegenerate normal Hessian, so
$B^2-4AC$ is nonzero on $Y_1\setminus Y_2$. Its restriction to the
integral germ $Y_1$ is a unit: a nonzero nonunit has a zero set of
codimension one, whereas $Y_1\cap Y_2$ has codimension two.
Since $A(0)=0$, $B(0)\ne0$. Choose the square root with value $B(0)$
and put $\alpha=(B+\sqrt{B^2-4AC})/2$. Then
\[
 W=(\alpha y+Cq)\bigl(q+(A/\alpha)y\bigr).
\]
The first factor is a coordinate $y'$. The second factor remains in
$(x_1,x_2,x_3)^2$ and has nondegenerate $x$ Hessian. The holomorphic
Morse lemma with parameters $(y',b)$ makes it $q(x')$.
The critical ideal $(q,yx_1,yx_2,yx_3)$ is
$(y,q)\cap(x_1,x_2,x_3)$, hence radical. The Milnor fiber of $yq$
has Euler characteristic zero: its global fiber $yq=1$ is
$\mathbb C^3\setminus\{q=0\}$, and the quadratic cone has Euler
characteristic one. The critical-chart formula gives
$\nu_M(0)=(-1)^{d+4}=(-1)^d$.
\end{proof}

\begin{lemma}[A critical thickening of a nodal surface]
\label{lem:bw-node-branch-normal-form}
Let $Y_1=\{y=0,q=0\}\subset\mathbb C^d_b\times\mathbb C^3_x
\times\mathbb C_y$, let $D=\{x=y=0\}$, and suppose
$Y_1\subset M=\operatorname{Crit}(W)$. Assume that $M$ is smooth of
dimension $d+2$ along $Y_1\setminus D$ and has tangent dimension
$d+4$ along $D$. Then, preserving the parameters $b$ and the
subgerm $Y_1$, the potential is right equivalent, up to its
constant value, to
\[
 yq(x)+g(y,b),\qquad g(y,b)\in(y^3).
\]
\end{lemma}
\begin{proof}
As in Lemma~\ref{lem:node-axis-rigidity}, write
$W=y^2A+yqB+q^2C$. The tangent dimension along $D$ means that the
Hessian vanishes there, so $A(0,0,b)=0$. The same codimension-two
argument makes $B^2-4AC$ a unit, and the same factorization gives
$W=y'F(x,y',b)$ with $F$ having nondegenerate $x$ Hessian.
The parameter Morse lemma gives $F=q(x')+h(y',b)$.
Here $h(0,b)=0$ and $\partial_{y'}h(0,b)=0$: at $y'=0$ the
critical point in the $x$ variables is $x=0$, and
$A(0,0,b)=0$. Thus $h\in(y'^2)$ and $g=y'h\in(y'^3)$.
At $y'=0$ the coordinate changes preserve the quadric, so they
preserve $Y_1$ as a subgerm.
\end{proof}

\begin{lemma}[The degree-two complete module]
\label{lem:bw-degree-two-syzygy}
On the conifold
\[
 R=\mathbb C[[x,y,\alpha,\beta]]/(xy-\alpha\beta),\qquad
 s=(\beta-\alpha)/2,\quad z=(\alpha+\beta)/2,
\]
put $I=(x,\alpha)$. Then $I^2=I^{(2)}$, its central fiber is
isomorphic to the maximal ideal $\mathfrak m$ of the node, and
the kernel of
\[
 R^3\longrightarrow I^2,\qquad
 (e_1,e_2,e_3)\longmapsto(x^2,x\alpha,\alpha^2)
\]
is $M_{-s}^{\oplus2}$. These assertions about the presentation
commute with Artinian base change in $s$.
\end{lemma}
\begin{proof}
The kernel is the direct sum of the two adjacent relation modules
generated by
\[
 (-\alpha,x,0),\ (y,-\beta,0),\qquad
 (0,-\alpha,x),\ (0,y,-\beta).
\]
Each is presented by
$\begin{psmallmatrix}\beta&y\\x&\alpha\end{psmallmatrix}$,
whose cokernel, after interchanging rows, is $M_{-s}$.
Their intersection is zero because $R$ is integral. To check
generation, a relation $x^2u+x\alpha v+\alpha^2w=0$ gives
$w\in(x,\beta)$, since the annihilator of $\alpha^2$ in
$R/(x)=\mathbb C[[y,\alpha,\beta]]/(\alpha\beta)$ is $(\beta)$.
Subtract a relation from the second pair to make the last component
zero. Cancelling $x$ leaves a relation of $(x,\alpha)$, generated
by the first pair.

The two summands are maximal Cohen--Macaulay over the
three-dimensional ring $R$. Hence $I^2$ has depth at least two;
it is invertible away from the vertex, so it is reflexive and
equals its symbolic square. For base change, $R/I^2$ is the
square-zero extension of $\mathbb C[[y,s]]$ by the module with
generators $x,\alpha$ and relation $yx=2s\alpha$. The presentation
$(y,-2s):\mathbb C[[y,s]]\to\mathbb C[[y,s]]^2$ remains injective
modulo $s$, so this quotient is flat over $\mathbb C[[s]]$.
Reduction identifies $I^2/sI^2$ with
$(x^2,xz,z^2)=x(x,y,z)\cong\mathfrak m$. The ideal and its
syzygy are flat as well, so the presentation commutes with base
change. In the matrix form \eqref{oddtrace:block}, the syzygy
has $S=-sI_2$.
\end{proof}

\begin{theorem}[The first modification of every even hull]
\label{thm:bw-even-first-modification}
Assume Hypothesis~\ref{hyp:S}, and let $a\ne0$ be even. Put
$L=R_a$ and $F=i_*(L\otimes\mathfrak m_p)$. Then
\[
 (M,F)\cong
 \begin{cases}
 \bigl(\mathbb C^{r-1}\times
    \operatorname{Crit}(y(x_1^2+x_2^2+x_3^2)),0\bigr),& |a|=2,\\
 \bigl(\mathbb C^{r-1}\times
    \operatorname{Crit}(y(x_1^2+x_2^2+x_3^2)+y^3),0\bigr),& |a|\geq4.
 \end{cases}
\]
In particular
\[
 \nu_M(F)=
 \begin{cases}(-1)^{r-1},&|a|=2,\\
 4(-1)^{r-1},&|a|\geq4.
 \end{cases}
\]
The sheaf and period sides of \eqref{eq:bwmc} therefore agree
through length one for these hulls.
\end{theorem}
\begin{proof}
Put $D=\Delta_v$ and $d=r-1$. The class of $L$ is the invariant
class $a(v+\delta/2)$. By Theorems~\ref{thm:cosets}(1) and
\ref{thm:bw-cartier}, its line bundle deformation functor is
represented by the smooth germ $D$. Let $\mathcal L$ be its
universal extension. The point incidence on the sections over $D$
gives a subgerm
\[
 Y_1\longrightarrow M,\qquad
 (z,T)\longmapsto i_*(\mathcal L_T I_{z/T}).
\]
It is a monomorphism on Artinian points, since the hull and its
point quotient are unique. Near the node section it is the
product of $D$ and an ordinary double surface.

The integral class
\[
 c_a=a v+(a/2-1)\delta
\]
has degree two on the exceptional curve and Hodge section
$aA-s\tau$. Its zero scheme $Z_a$ is a sheet when $a=\pm2$ and
a double structure over $D$ when $a^2\ne4$: the elimination in
the proof of Theorem~\ref{thm:cosets} leaves the equation
$(1-4/a^2)s^2=0$. In either case its tangent direction in $s$ is
nonzero and transverse, by its support map, to $T D$.
The line bundles of class $c_a$ over $Z_a$ push forward to a
flat family specializing to $L\mathfrak m_p$. Indeed, locally
they are the degree-two bundle of
Lemma~\ref{lem:bw-degree-two-syzygy}; its higher direct image
vanishes by Lemma~\ref{lem:bw-lipman}. Derived base change and
this fiberwise vanishing give a flat pushforward and ordinary
base change, as in Remark~\ref{rem:bw-resolved}.

We compute the tangent dimension. Fixed-support deformations of
$L\mathfrak m_p$ have dimension three: tensor by $L^{-1}$ and use
the fixed-support part of Corollary~\ref{cor:incidence-iso},
namely $T_p\operatorname{Hilb}^1(T)$. If
$o_L:T_TP\to H^2(\mathcal O_T)$ is the line bundle obstruction
map, its kernel is $T_TD$. For any sheaf tangent with support
direction $w$, Lemma~\ref{lem:hull-obstruction}(2) gives
$o_L(w)\in\mathbb C\operatorname{ev}_p$. Thus the support image
has dimension at most $d+1$, and $\dim T_FM\leq d+4$.
The tangent space of $Y_1$ has dimension $d+3$, while the
degree-two family supplies one additional tangent with support
outside $TD$. Hence equality holds. The same calculation holds
at every nearby point of the node section $D$.

The germ $M$ is smooth of dimension $d+2$ along $Y_1\setminus D$.
At such a point the quotient is supported at a smooth point of
the section, where the local hull obstruction is zero; at the
node there is no quotient and the sheaf is locally free. Parts
(2)--(3) of Lemma~\ref{lem:hull-obstruction}, inductively over
small extensions, therefore reconstruct a line bundle hull in
every deformation. The germ is exactly the smooth point incidence
over $D$.

Take a minimal critical chart for $M$, of dimension $d+4$.
In its ambient smooth germ the node family $Y_1$ has equations
$y=0$ and $q=x_1^2+x_2^2+x_3^2=0$, with $b\in D$ as parameters.
If $|a|=2$, the degree-two family is a smooth subgerm $Y_2$ of
dimension $d+1$, immersed by its support map. Its intersection
with $Y_1$ is $D$, and its tangent is transverse to $TY_1$ modulo
$TD$. Writing it as a graph over $(y,b)$ and translating the
$x$ coordinates by this graph puts it in the form $x=0$.
Lemma~\ref{lem:node-axis-rigidity} proves the first normal form.

Now suppose $|a|\geq4$. Lemma~\ref{lem:bw-node-branch-normal-form}
gives
\begin{equation}\label{eq:bw-even-normal-preliminary}
 W=yq(x)+g(y,b),\qquad g\in(y^3).
\end{equation}
We show that the coefficient of $y^3$ at $b=0$ is nonzero.

For any Artinian deformation of the local module $\mathfrak m_p$,
its relative maximal Cohen--Macaulay syzygy deforms
$M_1^{\oplus2}$, by Lemma~\ref{lem:bw-degree-two-syzygy}.
The relative Kn\"orrer argument of Lemma~\ref{oddtrace:local}
therefore gives a $2\times2$ matrix $S$ with $S^2=tI_2$.
The even-multiplicity version of its determinant calculation
gives the punctured transition $\exp(-u h_t)$, where
$u=-\operatorname{tr}S$. This coordinate is unique by the same
coefficient-of-$z/(xy)$ argument, so it is functorial in the
deformation. Lemma~\ref{oddtrace:picard-powers} and Hypothesis S
give the exact equation
\begin{equation}\label{eq:bw-even-trace-support}
 t=u^2/a^2.
\end{equation}
The linear functional $du$ vanishes on $TY_1$, whose sheaves have
the invertible hull $L$. On the degree-two tangent it is nonzero:
Lemma~\ref{lem:bw-degree-two-syzygy} gives $S=-sI_2$ and $u=2s$.
Since $TY_1$ has codimension one in $TM$, it is precisely
$\ker du$.

No first-order tangent with $du\ne0$ lifts to
$\mathbb C[\epsilon]/(\epsilon^3)$. For otherwise write its
syzygy matrix $S=\epsilon T+\epsilon^2B$, with
$\tau=\operatorname{tr}T\ne0$. Equations
$S^2=tI_2$ and \eqref{eq:bw-even-trace-support} imply
\[
 T^2=(\tau^2/a^2)I_2.
\]
Taking traces and applying Cayley--Hamilton gives
$\tau T=(\tau^2/2)I_2$, hence $T=(\tau/2)I_2$ and $a^2=4$,
a contradiction.

In \eqref{eq:bw-even-normal-preliminary}, the tangent of the
$y$-axis lies outside $TY_1$. If the cubic coefficient of
$g(y,0)$ vanished, the assignment $y=\epsilon$, $x=b=0$ would
annihilate every derivative of $W$ modulo $\epsilon^3$ and would
give the excluded lift. Thus $g=y^3c(y,b)$ with $c(0,0)\ne0$.
Replacing $y$ by $y c(y,b)^{1/3}$ and rescaling the $x_i$ by the
corresponding square root changes $W$ to $yq+y^3$, preserving
the parameters $b$.

It remains to evaluate the Behrend function. For $yq$ this was
done in Lemma~\ref{lem:node-axis-rigidity}. For $yq+y^3$, the
global Milnor fiber fibers over $y\in\mathbb C^*$ with fibers
$q(x)=y^{-1}-y^2$. The three values $y^3=1$ give quadratic cones
of Euler characteristic one; the other fibers are smooth affine
quadrics of Euler characteristic two. Its Euler characteristic
is $2(0-3)+3=-3$. Thus the critical-chart formula gives
$(-1)^{d+4}(1-(-3))=4(-1)^d$.

The hull itself has weight $(-1)^d$, and the punctual length-one
quotient of $L$ is unique. Multiplying by the local factor
$\prod_{m\geq1}(1-q^m)^2$, the length-one coefficient is therefore
$(-1)^d(-1)$ for $|a|=2$ and $2(-1)^d$ for $|a|\geq4$.
These are exactly the corresponding coefficients of
Proposition~\ref{prop:bw-tangency-period}.
\end{proof}

\begin{proposition}[The first modification of an arbitrary odd hull]
\label{prop:bw-odd-first-modification}
Assume Hypothesis~\ref{hyp:S}, let $a$ be odd, and let $R_a$ be
the corresponding hull along the tangency locus. At every
colength-one submodule $G\subset R_a$ supported at the node,
the kernel morphism from the relative length-one Quot scheme
of the universal hull to $M$ is an isomorphism of germs.
If $Z_a$ denotes the germ parametrizing the hull $R_a$, then
\[
 (M,i_*G)\cong(Z_a,\bar y)\times(\mathbb C^2,0).
\]
Consequently
\[
 \nu_M(i_*G)=
 \begin{cases}
 (-1)^r,&|a|=1,\\
 2(-1)^{r-1},&|a|\geq3.
 \end{cases}
\]
The sheaf and period sides of \eqref{eq:bwmc} agree through
length one for these hulls.
\end{proposition}
\begin{proof}
We first prove the compatible-root condition locally, without
using a reduced Hodge base. The colength-one quotients of $M_1$
form $\mathbb P(M_1/\mathfrak mM_1)\cong\mathbb P^1$.
In the presentation
$R_0=\mathbb C[[u,v]]^{\rm even}$ and
$M_1=\mathbb C[[u,v]]^{\rm odd}$, $SL_2$ changes of $(u,v)$ act
transitively on this projective line. Thus it is enough to use
$M_1=(x,z)$ and the quotient taking $z$ to $1$ and $x$ to $0$.
Its kernel is
\[
 G=(x,yz)\subset R_0,\qquad xy=z^2.
\]
The syzygy of its two generators is isomorphic to $(x,z)$:
projection to the second coordinate identifies the relations
$x\alpha+yz\beta=0$ with $\beta\in(x,z)$.
Explicit generators are $(-yz,x)$ and $(-y^2,z)$.

For every flat Artinian deformation of $G$, the kernel of a
lifted two-generator presentation is therefore a relative
maximal Cohen--Macaulay deformation of a single $M_1$.
The proof of Lemma~\ref{oddtrace:local} puts it in the form
$\Phi_S$ with $S$ a scalar. Hence $S^2=t$ and the canonical
punctured determinant coordinate is $u=-S$, so $u^2=t$.
If the deformation over the smaller Artinian ring comes from
a quotient of the hull with coordinate $s$, uniqueness of
the punctured coordinate gives $u=s$ there. Thus every small
extension has a square root lifting the already chosen root.

The proof of Theorem~\ref{thm:bw-odd-reduction} now applies to
$R_a$: Proposition~\ref{prop:odd-obstruction} reconstructs the
local flat hull, the punctured line bundle glues it globally,
and $H^1(\mathcal O_T)=0$ removes the remaining inclusion
obstruction. The hull deformation functor is represented by
$Z_a$ by Theorem~\ref{thm:bw-nonfree}. None of these steps
requires $Z_a$ to be reduced or smooth. They give the asserted
isomorphism with the relative Quot germ.

The universal relative $\operatorname{Quot}^1(M_s)$ is smooth
of relative dimension two over the $s$-line. This can be seen
directly in the fixed-line coordinates $z'=z-s$ used in
Proposition~\ref{prop:bw-odd-weights}. For a quotient with images
$a,c$ of $x,z'$, its equations are
\[
 z'a=xc,\qquad ya=(z'+2s)c.
\]
On the chart $c=1$, they eliminate
$z'=ya-2s$ and $x=ya^2-2sa$, leaving free coordinates $(y,a,s)$.
On the chart $a=1$, they eliminate
$z'=xc$ and $y=xc^2+2sc$, leaving $(x,c,s)$.
Pullback to $Z_a$ therefore gives the product with a smooth
two-dimensional germ.

For $|a|=1$, $Z_a$ is the smooth sheet of dimension $r$.
For odd $|a|\geq3$, Proposition~\ref{prop:bw-tangency-period}
gives
$Z_a\cong\mathbb C^{r-1}\times\operatorname{Spec}
\mathbb C[s]/(s^2)$.
The latter is the critical locus of $s^3$, with the indicated
smooth parameters, and its Behrend function is
$2(-1)^{r-1}$. The smooth two-dimensional factor does not change
either value.

Finally the punctual quotient space is $\mathbb P^1$, and its
weight is the constant weight of the hull. Its weighted Euler
characteristic is twice the hull weight. The coefficient of
length one is therefore zero after multiplication by
$\prod_m(1-q^m)^2$, in agreement with
Proposition~\ref{prop:bw-tangency-period}.
\end{proof}

Write $R=\mathbb C\{x,y,z\}/(xy-z^2)$ and $M_\epsilon=R,M_1$
for $\epsilon=0,1$.  Let $G\subset M_\epsilon$ have finite colength.
Let $n(G)$ denote the multiplicity of $M_1$ in a maximal
Cohen--Macaulay approximation of $G$, after its free summands
are removed.  This is also its multiplicity in a first syzygy:
the two modules differ by the MCM syzygy equivalence, which fixes
the sole non-free indecomposable $M_1$ at an $A_1$ point.

\begin{lemma}[A smooth MCM deformation model]
\label{r27:nodal-mcm-smooth}
Let $n=n(G)$, and deform the node in the fixed family
$xy-z^2+t=0$. A minimal versal formal base for deformations of
$G$ as a module over this family is a power-series extension of
\[
 C_n=\{(S,t)\in\operatorname{Mat}_n(\mathbb C)\times\mathbb C:
                         S^2=tI_n\}
\]
at $(0,0)$. More precisely, its completed local ring is
isomorphic, compatibly with $t$ and the punctured determinant,
to $\widehat{\mathcal O}_{C_n,0}[[w_1,\ldots,w_\rho]]$ for
some $\rho\geq0$. For $n=0$, $C_0=\mathbb A^1_t$.
The punctured determinant coordinate in this model is
$u=\operatorname{tr}S$.
\end{lemma}
\begin{proof}
For positive colength $G$ has depth one. Choose a minimal MCM
approximation
\[
 0\longrightarrow R^h\longrightarrow N\longrightarrow G
 \longrightarrow0.
\]
The map of deformation functors from $G$ to this approximation
is smooth, also when the ring deforms, by
\cite[Proposition~5.14]{IleMCM}. In the present
case its lifting assertion is immediate. A lift of the MCM
module admits a lift of the map from the free module $R^h$;
its cokernel is flat by the local flatness criterion. The same
result, and its proof, hold after base change to the fixed
one-parameter node family. Comparing the approximation with a
free presentation of $G$ gives
$\operatorname{Syz}(G)\simeq\operatorname{Syz}(N)$ up to free
summands: the pullback of $N\to G$ along the free presentation
is free. Since $\operatorname{Syz}(M_1)$ is stably $M_1$,
the multiplicities in the two conventions agree.
For colength zero the non-free hull is already MCM and this
step is unnecessary.

Write $N=M_1^{\oplus n}\oplus R^b$. Free summands split off in
every deformation, since their positive Ext groups with an
MCM module vanish. The relative Faltings--Kn\"orrer equivalence
\cite[Theorem~4(ii)]{BertinRosay}
and the one-variable normal form in Lemma
\ref{oddtrace:local} give the miniversal base $C_n$ for the
remaining module. Concretely, the universal factorization is
\[
 \begin{pmatrix}xI_n&zI_n+S\\zI_n-S&yI_n\end{pmatrix}.
\]
Its tangent parameters are all $n^2$ entries of $S$; for
$n>0$ there is no linear smoothing parameter. Thus the base is
minimal. It is used as a miniversal base, not as a fine moduli
space: conjugation of $S$ can give isomorphic modules.

Let $B_G$ carry a minimal versal formal deformation of $G$.
Composing its versal map with the smooth map to deformations of
$N$ makes the same formal family over $B_G$ versal for $N$.
Every versal formal object is the pullback of a minimal versal
one along a power-series extension
\cite[Tag~06T5]{StacksProject}. Uniqueness of the minimal versal
object therefore gives
$B_G\cong\widehat{\mathcal O}_{C_n,0}[[w_1,\ldots,w_\rho]]$,
together with an isomorphism of the corresponding deformations
of $N$. This argument concerns deformation functors and their
versal objects; it does not replace a versal base by a quotient
under module automorphisms.

The determinant convention can be checked for both parities.
Put $u=\operatorname{tr}S$ and
$h_t(z)=\sum_{j\geq0}t^j/((2j+1)z^{2j+1})$.
On $D(x)\cap D(y)$ the non-free block has transition determinant
\[
 \det\!\left(-\frac{zI_n-S}{x}\right)
 =\left(-\frac zx\right)^n
   \exp\!\left(-n\sum_{j\geq1}\frac{t^j}{2jz^{2j}}
                         -u h_t(z)\right).
\]
For $n=2m$ this is $(y/x)^m\exp(-u h_t)$; for $n=2m+1$
it is $(y/x)^m g(t,u)$, with $g$ as in
Lemma~\ref{oddtrace:local}. The factors $(y/x)^m$ are
\v{C}ech coboundaries. On the punctured surface the approximation
sequence gives $\det N=G$, so the canonical punctured coordinate
of $G$ is precisely $u$, with no factor or sign change.
Its uniqueness makes the power-series splitting compatible
with $t,u$ and every Artinian base change.
\end{proof}

\begin{lemma}[The global germ from the punctured module]
\label{r27:nodal-global-gluing}
Assume Hypothesis~\ref{hyp:S} and put $d=r-1$. Let $a\ne0$,
$\epsilon\equiv a\pmod2$, and let $F=i_*G_a$ be a punctual
modification of $R_a$ whose local module is $G\subset M_\epsilon$.
With $n=n(G)$ and $\rho$ as in Lemma
\ref{r27:nodal-mcm-smooth}, the analytic germ of the sheaf moduli is
\begin{equation}\label{r27:matrix-germ}
 (M,F)\cong (\mathbb C^{d+\rho},0)\times
 \left(\operatorname{Crit}F_{n,a},0\right),\qquad
 F_{n,a}(S)=\frac13\operatorname{tr}(S^3)
           -\frac{1}{3a^2}(\operatorname{tr}S)^3.
\end{equation}
For $n=0$, the second factor is a point.
\end{lemma}
\begin{proof}
The Artinian support lemma supplies the support of every sheaf
deformation. Off $p$ the sheaf is invertible. Conversely, a
deformation of the local module can be glued to an invertible
sheaf on the complement precisely when its punctured determinant
can be glued there. Lemma~\ref{oddtrace:picard-powers} gives
the exact condition
\[
 aA-\tfrac12u\tau=0.
\]
This condition is sufficient, not only necessary: choose the
punctured line bundle provided by that lemma, identify it on
the overlap with the restriction of the local module, and glue.
The resulting coherent sheaf is flat because the two pieces are
flat. One may work on an analytic neighborhood before taking
completions. The local groups
$\operatorname{Ext}^i_R(G,G)$ for $i=1,2$ have finite length,
since $G$ is locally free off the isolated node. They are
unchanged by completion. Induction over small extensions,
using the obstruction in $\operatorname{Ext}^2$ and the
torsor of lifts under $\operatorname{Ext}^1$, therefore shows
that the analytic and completed-local module deformation
functors have the same isomorphism classes. The punctured
logarithmic classes are the explicit finite Laurent classes
of Lemma~\ref{oddtrace:local}, so their comparison is preserved.

There are no additional local automorphism parameters.
For every Artinian deformation $G_A$ one has
$\operatorname{End}_{R_A}(G_A)=R_A$.
Indeed, centrally an endomorphism extends to the reflexive
hull and is scalar. For a small extension with kernel $I$,
subtract a lift of the scalar endomorphism on the smaller
base. The remaining map factors through
$G\longrightarrow I\otimes G$ and is scalar again.
Faithfulness follows by the same induction. This proves the
assertion and identifies its automorphisms with $R_A^\times$.

The gluing choice is unique on isomorphism classes. Infinitesimal
differences of two gluings, including the choices of overlap
identification, are measured by $H^1(T,\mathcal O_T)$, which is
zero. This follows equally from the Cech sequence for the
punctured complement and the local neighborhood. Induction
over small extensions proves the assertion for every Artinian
ring. Thus the sheaf deformation functor is the local module
deformation functor subject to this Picard equation and the
remaining free coordinates of its support.

By the scheme-theoretic elimination in Lemma
\ref{oddtrace:picard-powers}, the equation determines all support
coordinates transverse to $D$ and imposes exactly $t=u^2/a^2$;
the coordinates on $D$ are free. Pull back the smooth MCM model
of Lemma~\ref{r27:nodal-mcm-smooth}. Its matrix equations become
\[
 S^2=\frac{(\operatorname{tr}S)^2}{a^2}I_n.
\]
These are precisely the derivatives of $F_{n,a}$, with the
matrix indices transposed. The smooth coordinates $w_i$ and
the $d$ coordinates on $D$ remain independent. This proves the
formal product. Both the sheaf moduli and the displayed matrix
scheme are of finite type over $\mathbb C$. The isomorphism of
completed local rings gives an isomorphism of analytic germs by
\cite[Corollary~1.6]{Artin}; equivalently, they have a
common pointed \emph{\'etale} neighborhood by
\cite[Tag~0CAV]{StacksProject}.
Thus the intrinsic Behrend function is legitimately compared
on analytic germs. No comparison of d-critical structures is used.
\end{proof}

\begin{lemma}[The matrix cubic weight]\label{r27:matrix-weight}
For $a\ne0$ and $n\geq0$, put
\[
 P_{n,a}=2^n-3\binom{n}{(n-a)/2},
\]
where the binomial coefficient is zero unless its lower index
is an integer in $[0,n]$. Then
\[
 \nu_{\operatorname{Crit}F_{n,a}}(0)=P_{n,a}.
\]
For the trace-zero model
\[
 C_n^0=\{(S,t):S^2=tI_n,\ \operatorname{tr}S=0\}
 =\operatorname{Crit}\left(\tfrac13\operatorname{tr}S^3
                                      -t\operatorname{tr}S\right),
\]
and even $n$, its weight is
\[
 P_n^0=2^{n-1}-\tfrac32\binom n{n/2}.
\]
For $n=0$ the last formula means $P_0^0=-1$, the weight of the
smooth $t$-line.
\end{lemma}
\begin{proof}
Conjugation by the diagonal torus preserves the matrix potential.
Euler localization of its global Milnor fiber therefore reduces
the calculation to the diagonal polynomial
\[
 f_{n,a}(z)=\sum_{i=1}^nz_i^3-\frac{(\sum_i z_i)^3}{a^2}.
\]
The scalar factor $1/3$ has no effect. For $n\geq2$ its projective
singular points are exactly the sign vectors $z_i=\pm1$ with
$\sum z_i=a$, modulo simultaneous sign. There are
$m=\binom n{(n-a)/2}$ such points. Indeed, the critical equations
give $z_i^2=(\sum z_i)^2/a^2$, and the sum cannot be zero at a
projective point. Its Hessian is a diagonal invertible matrix
minus a rank-one matrix; its kernel is exactly the radial line.
All these points are therefore ordinary double points.

A homogeneous cubic in $n$ variables with smooth projective
hypersurface has Milnor-fiber Euler characteristic
$1+(-1)^{n-1}2^n$. Replacing the smooth projective hypersurface
by one with $m$ ordinary double points changes the Euler
characteristic of the cubic Milnor fiber by
$-3(-1)^{n-1}m$. This follows from the ordinary-double-point
smoothing formula and the degree-three cover of the projective
complement. Hence
\[
 1-\chi(f_{n,a}^{-1}(1))=(-1)^n(2^n-3m).
\]
The ambient matrix dimension is $n^2$, and $n^2+n$ is even,
so the critical-chart formula gives $P_{n,a}$.
For $n=1$ the polynomial is either a nonzero multiple of $z^3$
or zero (when $a=\pm1$), giving weights $2$ and $-1$ as claimed.
The case $n=0$ is immediate.

In the trace-zero model, the trace of $S$ and $t$ form a
nondegenerate quadratic pair. Eliminating them leaves
$\operatorname{tr}(S^3)/3$ on $\mathfrak{sl}_n$. Torus
localization gives $\sum z_i^3$ on $\sum z_i=0$.
Its projective nodes are the balanced sign vectors, up to
simultaneous sign, so there are $\frac12\binom n{n/2}$.
The same calculation, now in $n-1$ diagonal variables, gives
$P_n^0$. This includes the zero polynomial for $n=2$; $n=0$
is the separate smooth-line case.
\end{proof}

\begin{lemma}[The MCM multiplicity at a monomial point]
\label{r27:monomial-multiplicity}
For a torus-fixed module $G\subset M_\epsilon$ with quotient
diagram $S$, let $\mu(S)$ be its generated Young diagram as in
Section~\ref{sec:allresiduals}. Then
\[
 n(G)=\begin{cases}
 2\kappa(S),&\epsilon=0,\\
 2\kappa'(S)+1,&\epsilon=1.
 \end{cases}
\]
Equivalently, $n(G)$ is the number of addable cells of
$\mu(S)$ of color opposite to $\epsilon$.
\end{lemma}
\begin{proof}
Let $\widetilde R=\mathbb C[[u,v]]$ and $J=\widetilde R G$.
The minimal monomial generators of $J$ all have color
$\epsilon$, and its color-$\epsilon$ component is exactly $G$.
Order them as $u^{p_i}v^{q_i}$, with the $p_i$ decreasing and
the $q_i$ increasing. The monomial Hilbert--Burch resolution
has one relation for every consecutive pair, in degree
$u^{p_{i-1}}v^{q_i}$. Taking the color-$\epsilon$ component
is exact. A relation of color $\epsilon$ gives a free $R$
summand, while a relation of the opposite color gives $M_1$.

The cells $(p_{i-1}-1,q_i-1)$ are exactly the removable cells
of the quotient diagram of $J$. Its color-$\epsilon$ cells
are $S$. The cells not in $\mu(S)$ are precisely its removable
cells of the opposite color; these are the opposite-color
addable cells of $\mu(S)$. Division of each relation degree by
$uv$ is the resulting bijection. Counting the $M_1$ summands
and applying Lemma~\ref{lem:AR} proves the formula.
\end{proof}

\begin{lemma}[The dimension of the smooth module factor]
\label{r27:nodal-smooth-dimension}\label{r27:nodal-smooth-parity}
Let $G\subset M_\epsilon$ have colength $k$, with
$\epsilon\in\{0,1\}$, and let $n$ and $\rho$ be the integers
of Lemma~\ref{r27:nodal-mcm-smooth}. Then
\[
 \rho=2k-\frac{n^2-\epsilon}{2}.
\]
In particular $n\equiv\epsilon\pmod2$, $\rho$ is even, and
$k\geq(n^2-\epsilon)/4$.
\end{lemma}
\begin{proof}
For $k=0$ one has $G=M_\epsilon$, $n=\epsilon$, and $\rho=0$.
The parity of $n$ in general follows by taking the punctured determinant
in an MCM approximation: $M_1$ represents the nonzero element
of the local class group $\mathbb Z/2$ and free summands
represent zero.

For the dimension calculation compactify the node by the
projective quadric cone
\[
 Q_0=\{xy-z^2=0\}\subset\mathbb P^3_{x,y,z,w}
\]
and use the pencil $Q_t=\{xy-z^2+tw^2=0\}$. Let
$\mathcal R_0=\mathcal O_{Q_0}$ and let $\mathcal R_1$ be
the rank-one reflexive ruling sheaf, the cokernel on
$\mathbb P^3$ of the matrix
$\left(\begin{smallmatrix}x&z\\ z&y\end{smallmatrix}\right)$
from $\mathcal O(-1)^2$ to $\mathcal O^2$.
Its stalk at the vertex is $M_1$. Extend the finite quotient
$M_\epsilon/G$ to a coherent quotient of $\mathcal R_\epsilon$
supported at the vertex, and write $\mathcal G$ for its kernel.

Restriction from deformations of $\mathcal G$ over this fixed
quadric pencil to the local module deformation functor is an
isomorphism on Artinian isomorphism classes. Indeed,
$\mathcal E nd(\mathcal G)=\mathcal O_{Q_0}$,
$H^1(Q_0,\mathcal O_{Q_0})=H^2(Q_0,\mathcal O_{Q_0})=0$,
and the positive sheaf Ext groups are supported at the vertex.
The local-to-global obstruction sequence therefore has zero
gluing obstruction and zero space of gluing choices. The same
statement over each small extension follows by induction;
equivalently, one glues the local module to its invertible
restriction on the complement using these two vanishings.
This identifies the completion of the relative rank-one sheaf
moduli at $\mathcal G$ with
$\widehat{\mathcal O}_{C_n,0}[[w_1,\ldots,w_\rho]]$ over $t$.

Choose the balanced branch of $C_n$ whose matrix, after
$t=s^2$, has eigenvalues $s$ with multiplicity
$p=(n+\epsilon)/2$ and $-s$ with multiplicity
$q=(n-\epsilon)/2$. Its trace is $\epsilon s$.
The conjugacy orbit of a matrix with these two distinct
eigenvalues has dimension
$n^2-p^2-q^2=2pq=(n^2-\epsilon)/2$. Including the smoothing
parameter gives dimension $(n^2-\epsilon)/2+1$.
For $n=0$ the chosen branch is simply the $t$-line and the
same expression is $1$.

The balanced branch corresponds on the smooth quadric to
determinant $\mathcal O$ if $\epsilon=0$, and to one ruling
line bundle $\mathcal O(1,0)$ if $\epsilon=1$.
Here is an explicit way to track this assertion. On the
double cover $t=s^2$, the ruling families are the cokernels
of
\[
 \begin{pmatrix}x&z+sw\\z-sw&y\end{pmatrix},\qquad
 \begin{pmatrix}x&z-sw\\z+sw&y\end{pmatrix}.
\]
They have local punctured traces $s$ and $-s$, and their
tensor product is the hyperplane bundle. Thus a line bundle
$\mathcal O(b,c)$ has hyperplane degree $b+c$ and punctured
trace $(b-c)s$. The Hilbert polynomial fixes $b+c=\epsilon$,
while the selected branch has trace $\epsilon s$. Hence its
determinant is $(b,c)=(\epsilon,0)$, up to interchanging
the rulings. The displayed ruling family is flat with central
fiber $\mathcal R_1$, so constancy of Hilbert polynomials
makes the quotient length precisely $k$.

Consequently the generic point of this component of the
relative sheaf moduli has the smooth local model of a length
$k$ Hilbert scheme on a smooth quadric, together with its
one-dimensional support pencil. Its dimension is $2k+1$.
Comparing dimensions with the product above yields
\[
 \rho+\frac{n^2-\epsilon}{2}+1=2k+1.
\]
The passage from completions to a common neighborhood can
be made over the $t$-line by \cite[Tag~0CAV]{StacksProject}.
Alternatively, the balanced formal family is effective by
properness of the projective quadric family, and dimensions
can be compared after passage to its generic point.
This proves the formula. Since $n^2-\epsilon$ is divisible
by $4$, it also proves the parity assertion.
\end{proof}

\begin{theorem}[All hulls in all lengths along a nodal tangency locus]
\label{r27:all-nodal-tangency-hulls}
Assume Hypothesis~\ref{hyp:S}. For every nonzero integer $a$, the local
Behrend--McKay correspondence \eqref{eq:bwmc} holds for $R_a$
in every length. At a torus-fixed punctual modification with
$n$ opposite-color addable cells, its ambient sheaf-moduli
weight is
\[
 \nu_M(i_*G_a)=(-1)^{r-1}
       \left(2^n-3\binom n{(n-a)/2}\right).
\]
Writing $\epsilon\equiv a\pmod2$ and $t_0=0$ for even $a$,
$t_0=\frac12$ for odd $a$, its corrected local series is
\[
 (-1)^{r-1}q^{-t_0^2}
 \left(\sum_{t\in a/2+\mathbb Z}q^{t^2}
                       -3q^{a^2/4}\right),
\]
the expression of Proposition~\ref{prop:bw-tangency-period}.
\end{theorem}
\begin{proof}
The pointwise formula follows from Lemmas
\ref{r27:nodal-global-gluing}, \ref{r27:matrix-weight}, and
\ref{r27:nodal-smooth-parity}. The ambient Behrend weight on
the punctual Quot scheme is invariant under the local node
torus: its action identifies the local module deformation
functors and rescales $t$ and $u$ compatibly with $t=u^2/a^2$.
The global gluing description therefore identifies the ambient
germs. Euler localization reduces the weighted count to the
isolated monomial points.

For even $a$, Proposition~\ref{prop:refined-node} gives
\[
 \sum_S2^{2\kappa(S)}q^{|S|}
 =\prod_{m\geq1}(1-q^m)^{-2}\sum_{j\in\mathbb Z}q^{j^2},
\]
and the coefficient of $\zeta^{a/2}$ in that proposition gives
\[
 \sum_S\binom{2\kappa(S)}{\kappa(S)-a/2}q^{|S|}
 =\prod_{m\geq1}(1-q^m)^{-2}q^{a^2/4}.
\]
For odd $a$, its odd version gives
\[
 \sum_S2^{2\kappa'(S)+1}q^{|S|}
 =\prod_{m\geq1}(1-q^m)^{-2}
       \sum_{j\in\mathbb Z}q^{j^2-j},
\]
and, taking $j=(1-a)/2$,
\[
 \sum_S\binom{2\kappa'(S)+1}{\kappa'(S)+(1-a)/2}q^{|S|}
 =\prod_{m\geq1}(1-q^m)^{-2}q^{(a^2-1)/4}.
\]
Multiply the appropriate difference by
$(-1)^{r-1}\prod_m(1-q^m)^2$ and put $t=j-\frac12$
in the odd case. This is the displayed series, and the
period-side equality follows.
\end{proof}

\begin{lemma}[The punctured determinant for an arbitrary nodal class]
\label{r27:general-nodal-picard}
Let $T$ have precisely the nodes $p_1,\ldots,p_s$, with $s\geq1$, and let $R$ be a
reflexive sheaf of rank one on $T$. Let $c_0$ be the class of its nef
line-bundle lift to the minimal resolution, put
$\epsilon_i=c_0\cdot\delta_i\in\{0,1\}$, and set
\[
 c=c_0+\frac12\sum_i\epsilon_i\delta_i.
\]
Thus $c$ is orthogonal to the vanishing lattice. There are local support
coordinates $(t_1,\ldots,t_s,b)$, with Weyl coordinates $t_i=s_i^2$,
in which
\[
 \sigma_{\delta_i}=2s_i\,dt_i,\qquad \sigma_c=d\Phi_c.
\]
For an arbitrary Artinian support deformation, prescribe at $p_i$ the
punctured line bundle with transition
$g(t_i,0)^{\epsilon_i}\exp(-u_i h_{t_i})$, using the notation of
Lemma~\ref{oddtrace:local}. The exact normalized obstruction to gluing
these local line bundles to a deformation of
$R|_{T\setminus\{p_1,\ldots,p_s\}}$ is
\begin{equation}\label{r27:general-nodal-picard-section}
 E=d\Phi_c-\sum_{i=1}^s u_i\,dt_i.
\end{equation}
Its vanishing is necessary and sufficient, and the construction commutes
with every Artinian base change. No regularity assumption on the Hodge
locus of $c_0$ is required.
\end{lemma}
\begin{proof}
The normal form for the vanishing periods, Theorem
\ref{thm:bw-normalform}, applies independently at the nodes. A constant
rescaling of each Weyl coordinate makes its nonzero coefficient equal
to the displayed coefficient $2$. More explicitly, a vanishing chain
integral has the form $s_i^3U_i(t,b)$ with $U_i$ a unit. Replacing
$s_i$ by a unit multiple and $t_i$ by its square makes that integral
$4s_i^3/3$. These changes are compatible with the node family: replacing
$(x_i,y_i,z_i)$ by the same base-unit multiple replaces $t_i$ by its
square multiple. It also rescales the matrix parameter and the trace
by that unit. The invariant class has a single-valued chain integral
$\Phi_c$, as in Theorem~\ref{thm:bw-cartier}(1); rational coefficients
cause no difficulty, since the construction is linear in the class.

Put $U=T\setminus\{p_1,\ldots,p_s\}$. The dual of
\[
 \bigoplus_i H^2_{p_i}(T,\mathcal O_T)\longrightarrow
 H^2(T,\mathcal O_T)
\]
is restriction of global dualizing forms to the local germs. It is
injective, since $T$ is integral. Hence $H^2(U,\mathcal O_U)=0$, and
the punctured line bundle admits a formal reference lift. The
logarithmic local-to-global boundary used in
Lemma~\ref{oddtrace:picard} gives the gluing obstruction. Its dependence
on the prescribed traces is exactly affine:
\[
 E=E_0+\sum_i u_i E_i.
\]
This is an equality of formal sections of the Hodge obstruction bundle,
not just an equality of vanishing ideals. The local-to-global sequence
also gives sufficiency of its vanishing.

We identify the coefficients using the normalized exponential-sequence
comparison proved in Lemma~\ref{oddtrace:picard}. On the simultaneous
resolution, the class $c_0$ gives the prescribed local values
$u_i=\epsilon_i s_i$. Its exact obstruction is
\[
 \sigma_{c_0}=d\Phi_c-\sum_i\epsilon_i s_i\,dt_i.
\]
The central classes $c_0$ and $c_0+\delta_i$ restrict to the same
line bundle on $U$. Their degrees on the $i$th exceptional curve differ
by $-2$, so their prescribed local trace values differ by $-2s_i$.
Their exact Hodge obstructions differ by $\sigma_{\delta_i}$.
Consequently, over the formal Weyl base,
\[
 -2s_iE_i=\sigma_{\delta_i}=2s_i\,dt_i.
\]
Since $s_i$ is a nonzerodivisor and the target bundle is free, this
implies $E_i=-dt_i$. Substituting the values for $c_0$ gives
$E_0=d\Phi_c$. The Weyl base is faithfully flat over the support
base, so these coefficient identities descend. This argument also
handles $\epsilon_i=0$, without choosing a global odd class at that
node. It proves \eqref{r27:general-nodal-picard-section} in every
Artinian order.
\end{proof}

\begin{lemma}[The global matrix germ at nodal supports]
\label{r27:general-nodal-matrix}
In the setting of Lemma~\ref{r27:general-nodal-picard}, let
$G\subset R$ have finite quotient supported at the nodes. At $p_i$ let
$n_i$ be the multiplicity of the non-free indecomposable in a minimal
MCM approximation of $G_{p_i}$. There is an integer $\rho\geq0$ such
that
\begin{equation}\label{r27:general-nodal-matrix-germ}
 (M,i_*G)\cong
 (\mathbb C^\rho,0)\times
 \left(\operatorname{Crit}\mathcal W,0\right),
 \qquad
 \mathcal W=\Phi_c(t,b)+\sum_i
       \operatorname{tr}\left(\frac{S_i^3}{3}-t_iS_i\right),
\end{equation}
where $S_i\in\operatorname{Mat}_{n_i}(\mathbb C)$ and the support
base $B$ supplies all four of its coordinates. The integer $\rho$
is even.
\end{lemma}
\begin{proof}
Apply the smooth MCM deformation model of
Lemma~\ref{r27:nodal-mcm-smooth} at every node. The minimal approximation
sequence has free kernel, and on the punctured surface its determinant
is the rank-one module $G_{p_i}$. Thus the local trace coordinate is
$u_i=\operatorname{tr}S_i$, with the approximation convention of that
lemma. The local equations are $S_i^2=t_iI_{n_i}$, with independent
smooth deformation coordinates.

The Artinian support theorem attaches to every sheaf deformation its
point of $B$. Off the nodes the central sheaf is invertible, and its
flat deformations remain invertible there. Conversely, prescribed
local module deformations glue to a global sheaf precisely when their
punctured rank-one restrictions glue to the global punctured line
bundle. Existence is exactly the vanishing in
Lemma~\ref{r27:general-nodal-picard}. Once the punctured line bundle and
the overlap isomorphisms have been chosen, ordinary sheaf gluing gives
a coherent flat sheaf. The relevant automorphisms are precisely
units of the support ring. Indeed, the endomorphisms of the central
rank-one torsion-free module are scalars in its normal support ring;
over a small extension, subtracting a lift of that scalar leaves an
element of $\operatorname{Hom}(G,I\otimes G)=I\otimes R$. Induction
therefore gives $\operatorname{End}(G_A)=R_A$. Differences between
gluings, including changes of overlap identification, are consequently
measured over a small extension by $H^1(T,\mathcal O_T)$; it vanishes.
Induction gives uniqueness on isomorphism classes over every Artinian
ring. This argument does not assume that the reflexive hull is flat.

The global deformation functor is therefore the local module functor
subject to
\[
 S_i^2=t_iI_{n_i},\qquad
 d\Phi_c-\sum_i\operatorname{tr}(S_i)\,dt_i=0.
\]
The smooth MCM comparison remains smooth after imposing this condition,
because the condition depends only on the punctured determinants of
the approximations. These are precisely the derivatives of
$\mathcal W$. The compatible identification of minimal versal bases
gives the formal product, and the algebraic/analytic approximation
argument of Lemma~\ref{r27:nodal-global-gluing} gives the analytic
germ; one may use \cite[Corollary~1.6]{Artin} for this last passage.
The parity lemma
\ref{r27:nodal-smooth-parity} applies to each local module. Its smooth
factor depends only on that local module, not on $\Phi_c$ or on the
other nodes. Their sum $\rho$ is even.
\end{proof}

\begin{lemma}[Finite generating families with a holomorphic base term]
\label{r27:analytic-generating-family}
Lemma~\ref{lem:bw-genfam} holds for a holomorphic germ $H$ on
$B\times\mathbb C^n$ whenever its relative critical scheme
$Z=\{\partial_zH=0\}$ is finite over the smooth germ $B$ and is a
complete intersection of dimension $\dim B$. In particular it allows
an arbitrary holomorphic summand depending only on $B$. The equality
is an equality of characteristic cycles, with their multiplicities.
\end{lemma}
\begin{proof}
The graph of $dH$ meets the subbundle of covectors annihilating the
fibers in the finite complete intersection $Z$. Its refined
intersection cycle is $[Z]$. The graph-specialization description of
$\operatorname{CC}(\nu_{\operatorname{Crit}H})$ and proper
cotangent pushforward give the same identity as in
Lemma~\ref{lem:bw-genfam}; these are local analytic constructions.
Properness is needed only on the support, which here lies over the
finite map $Z\to B$.

One can retain actual cycles throughout this specialization. Choose
Whitney stratifications of $\operatorname{Crit}H\subset Z$ and of
its image for which the finite projection is stratified. Its
restriction to each source stratum is an immersion onto a target
stratum of the same dimension. The covectors in $T^*B$ whose pullbacks
annihilate the tangent of a source stratum of dimension $e$ have
dimension $\dim B-e$. Hence the support of every resulting
cotangent intersection and pushforward has dimension at most
$\dim B$. Specialization and refined intersection commute on this
support. In top dimension its cycle group injects into its top
Borel--Moore homology, so the resulting equality is an equality of
cycles, not merely a weaker numerical equivalence. This also shows
that no multiplicity of a nonreduced critical scheme has been
discarded. Finally proper pushforward of characteristic cycles is
characteristic cycle of pushforward of constructible functions,
which proves the assertion.
\end{proof}

\begin{theorem}[All hulls at arbitrary nodal supports]
\label{r27:all-nodal-hulls}
Let $T$ be a hyperplane section whose singular points are nodes.
Then the local Behrend--McKay correspondence
\eqref{eq:bwmc} holds for every rank-one reflexive hull $R$ and in
every point length. No smoothness, transversality, or constant-rank
condition on its Hodge locus is required.
\end{theorem}
\begin{proof}
For a smooth section the assertion is the smooth-sector comparison.
We may therefore assume that $T$ has at least one node.
Fix $R$ and use the notation of
Lemma~\ref{r27:general-nodal-picard}. At a monomial modification $G$,
conjugation by the product of diagonal matrix tori preserves the
potential in \eqref{r27:general-nodal-matrix-germ} and fixes its base
point. The moving ambient dimension is
$\sum_i(n_i^2-n_i)$, which is even. The fixed-locus formula for
Behrend functions therefore gives
\begin{equation}\label{r27:diagonal-nodal-weight}
 \nu_M(i_*G)=\nu_{\operatorname{Crit}H_{\mathbf n}}(0),\qquad
 H_{\mathbf n}=\Phi_c(t,b)+\sum_i\sum_{j=1}^{n_i}
                   \left(\frac{s_{ij}^3}{3}-t_i s_{ij}\right).
\end{equation}
The even smooth factor in Lemma~\ref{r27:general-nodal-matrix} does
not change the value.

The relative critical equations are $s_{ij}^2=t_i$. They define a
finite flat complete intersection over $B$, with a single point over
$T$. On the locus where every $t_i$ is nonzero, choose $s_i^2=t_i$.
A choice of signs gives
\[
 w_i=\sum_{j=1}^{n_i}\operatorname{sign}(s_{ij}),\qquad
 \partial_bH_{\mathbf n}
       =d\Phi_c-\sum_i w_i s_i\,dt_i.
\]
This is the Hodge covector of
$c-\frac12\sum_iw_i\delta_i$. The integers $w_i$ have parity
$n_i\equiv\epsilon_i\pmod2$. Each vector $\mathbf w$ occurs with
multiplicity
\[
 m_{\mathbf n}(\mathbf w)
   =\prod_i\binom{n_i}{(n_i-w_i)/2}.
\]
Flatness implies that the Lagrangian cycle is determined by this
calculation off the discriminant. Thus the analytic generating-family
lemma expresses \eqref{r27:diagonal-nodal-weight} as the pairing of
the character
\[
 \prod_i(z_i+z_i^{-1})^{n_i}
\]
with the local period indices. Precisely, define the Weyl-invariant
linear functional on Laurent monomials by
\[
 \mathscr L_c(z^{\mathbf w})
  =\frac{f^{\mathrm{loc}}_{O_{c,\mathbf w}}(T)}
          {|O_{\mathbf w}|},
\]
where $O_{\mathbf w}$ is the orbit under independent sign changes,
and $O_{c,\mathbf w}$ denotes the corresponding orbit of integral
classes $c-\frac12\sum_iw_i\delta_i$. Then
\[
 \nu_M(i_*G)=
 \mathscr L_c\!\left(\prod_i(z_i+z_i^{-1})^{n_i}\right).
\]
The orbit denominator is essential. At a single node a nonzero
orbit has two elements, so its coefficient is
$\binom n{(n-w)/2}$ for $w>0$; for $w=0$ its coefficient is
$\binom n{n/2}$.

The local Calabi--Yau node torus
$(x_i,y_i,z_i)\mapsto(\lambda_i x_i,\lambda_i^{-1}y_i,z_i)$
preserves both $t_i$ and the punctured determinant coordinate $u_i$.
The global gluing description therefore identifies ambient moduli
germs along its orbits, for arbitrary $\Phi_c$. The ambient Behrend
function is invariant, and Euler localization of the punctual Quot
scheme reduces the integral to its monomial points.

Proposition~\ref{prop:refined-node}, with $z^2=\zeta$, gives in both
parities $\epsilon=0,1$ the character identity
\[
 \prod_{m\geq1}(1-q^m)^2
 \sum_{G\subset M_\epsilon\ \mathrm{monomial}}
      q^{\length(M_\epsilon/G)}(z+z^{-1})^{n(G)}
 =\sum_{\substack{w\in\mathbb Z\\w\equiv\epsilon\ (2)}}
        z^w q^{(w^2-\epsilon^2)/4}.
\]
In the odd case one multiplies the second identity there by $z^{-1}$
and writes $w=2j-1$; in the even case one writes $w=2j$.
Take the product of these identities over the nodes, and apply
$\mathscr L_c$ coefficientwise. Each coefficient is a finite sum.
The left side is the corrected Behrend-weighted punctual Quot series,
while the right side is the sum over the period orbits, each occurring
once, with exponent
\[
 \sum_i\frac{w_i^2-\epsilon_i^2}{4}
       =\frac12\bigl(|\lambda|^2-|\omega(R)|^2\bigr).
\]
This is \eqref{eq:bwmc}. The potential $\Phi_c$ may couple all the
nodes; the argument uses linearity of the period functional and does
not assume a product decomposition of that potential.
\end{proof}

\begin{lemma}[The smooth factor for a type $A$ module]
\label{r27:An-smooth-parity}
Put $R=\mathbb C\{x,y,z\}/(xy-z^N)$ and
$I_i=(x,z^i)$ for $1\leq i<N$, with $I_0=R$.
Let $G\subset I_i$ have finite colength $k$. In a minimal MCM
approximation of $G$, write its non-free part as
$\bigoplus_{a=1}^r I_{b_a}$, and put
\[
 D=\sum_a b_a,\qquad J=\bigoplus_a J_{b_a},\qquad
 D=qN+j,\quad 0\leq j<N.
\]
Here $J_b$ is a regular nilpotent Jordan block of size $b$.
Let $\mathcal O_J$ be the conjugacy orbit of $J$, and let
$\mathcal O_{\max}$ be the nilpotent orbit of partition
$(N^q,j)$, omitting the last part when $j=0$.
Put $\lambda_M=\sum_a\omega_{b_a}$. The smooth relative dimension
of the map from deformations of $G$ to deformations of its MCM
approximation is
\[
 \rho=2k-\bigl(\dim\mathcal O_{\max}-\dim\mathcal O_J\bigr)
       =2k-\bigl(|\lambda_M|^2-|\omega_j|^2\bigr).
\]
In particular $\rho$ is even. For $D=0$ both orbit dimensions are
understood to be zero.
\end{lemma}
\begin{proof}
The smooth MCM comparison of \cite[Proposition~5.14]{IleMCM}
holds also over the fixed surface. Restrict both deformation
functors by requiring their punctured determinant to be the
constant line bundle $I_i|_U$, where
$U=\operatorname{Spec}R\setminus\{0\}$. This is a base change
of the smooth comparison, because the free kernel of the
approximation makes the punctured determinants of $G$ and its
approximation identical. Its smooth relative dimension remains
$\rho$.

On the source this restriction is precisely the local deformation
functor of the full Quot scheme $\operatorname{Quot}^k(I_i)$ at
$G$; this is not the punctual Quot scheme. To see this in every
Artinian order, let $G_A$ have its prescribed constant punctured
line bundle. Adjunction gives
\[
 G_A\longrightarrow j_*(I_i|_U\otimes A)=I_i\otimes A.
\]
The last equality follows from the depth-two property of $I_i$.
The map is injective, since $H^0_{\{0\}}(G_A)=0$, by induction
over small extensions from the central depth-one module. Its
cokernel is finite over $A$ and is $A$-flat by the local flatness
criterion, because its central map is injective. It therefore
defines a quotient of length $k$. Two choices of the punctured
identification differ by a unit of
$H^0(U_A,\mathcal O_{U_A})=R\otimes A$ and give the same
submodule. These constructions are inverse to restriction and
commute with base change. The same argument applies for $k=0$.

The reduced full Quot scheme on the affine Kleinian surface is
irreducible, by \cite[Theorem~1.1 and Proposition~3.4]{CGGSQuot};
every irreducible representation of a cyclic group has dimension
one, so the stated theorem applies to each $I_i$. Its nonempty
open locus of quotients supported in the smooth surface is a
Hilbert scheme of points and has dimension $2k$. Thus the local
ring of the full Quot scheme at $G$, and its completion, have
dimension $2k$.

Relative Kn\"orrer reduction identifies a minimal versal base
for the MCM module over the fixed surface with the germ at $J$
of
\[
 \{Z\in\operatorname{Mat}_D:Z^N=0\}\cap\Sigma,
\]
where $\Sigma$ is a transverse slice to $\mathcal O_J$.
The punctured determinant condition may impose further
nilpotent equations, but does not alter this base's reduced
support. Indeed, for every complex nilpotent matrix $Z$ one has
$\det(zI-Z)=z^D$, so its punctured determinant is exactly the
constant one, of class $D\bmod N$. Equivalently the formal
logarithm of the determinant is a linear combination of
$\operatorname{tr}Z,\ldots,\operatorname{tr}Z^{N-1}$; these all
vanish on the reduced nilpotent locus. The equality of
determinants in the approximation gives $D\equiv i\pmod N$.

The reduced variety of matrices satisfying $Z^N=0$ is the
closure of the unique maximal nilpotent orbit of partition
$(N^q,j)$. Indeed, that partition dominates every partition of
$D$ whose parts are at most $N$, and orbit closure is the
dominance order \cite{Gerstenhaber}. Choose a local submanifold
of $\operatorname{GL}_D$ transverse to the centralizer of $J$.
The conjugation map from its product with $\Sigma$ is a local
biholomorphism near $J$, so the slice intersection with this
orbit closure has dimension
$\dim\mathcal O_{\max}-\dim\mathcal O_J$. The same is
therefore true of the determinant-fixed versal base.

The smooth comparison of the two functors identifies their
versal bases by a power-series extension of relative dimension
$\rho$, as in Lemma~\ref{r27:nodal-mcm-smooth}. Comparing
dimensions gives the formula. Every complex nilpotent orbit
has even dimension: for a partition $\lambda$ its dimension is
$D^2-\sum_a(\lambda'_a)^2$, and this is even because
$\sum_a\lambda'_a=D$. Hence $\rho$ is even.
For the equivalent norm expression, the type $A$ fundamental
weight pairing gives
$|\lambda_M|^2=\sum_{a,b}\min(b_a,b_b)-D^2/N
 =\dim\operatorname{End}(J)-D^2/N$.
For the maximal partition,
$\dim\operatorname{End}(J_{\max})=j(q+1)^2+(N-j)q^2
 =D^2/N+|\omega_j|^2$; subtracting proves the second formula.
\end{proof}

Fix $N\geq2$ and write
$R=\mathbb C[[u,v]]^{\mu_N}$, where
$\zeta\cdot(u,v)=(\zeta u,\zeta^{-1}v)$.
Let $M_j$ be the character-$j$ summand of $\mathbb C[[u,v]]$.
For $1\leq i<N$, multiplication by $u^i$ identifies
$M_{N-i}$ with $I_i=(x,z^i)$, where $x=u^N$ and $z=uv$.
Set $I_0=R$, and put $j=0$ when $i=0$, and $j=N-i$
otherwise. A monomial finite-colength submodule
$G\subset I_i\cong M_j$ is specified by its quotient cells
$S$ of color $j$. Let $\mu(S)$ be the diagram generated by
these cells, and use the shifted blocks
\[
 B_l^{(j)}=\{j+lN,j+lN+1,\ldots,j+lN+N-1\}.
\]
Write $b_l$ for the number of beads of $\mu(S)$ in this block,
for the Maya diagram of Section~\ref{sec:colouredAN}, which is built
from the rows of $\mu(S)$, indexed by the exponent of $v$; let $J(S)=\{l:0<b_l<N\}$, and set
$\beta(S)=\sum_{l\in J(S)}b_l$.

\begin{lemma}[The shifted blocks and the MCM approximation]
\label{r27:shifted-colour-hb}
The non-free part of a minimal MCM approximation of $G$ is
\[
 \bigoplus_{l\in J(S)} I_{b_l}.
\]
Consequently its one-variable Kn\"orrer model has one nilpotent
Jordan block of size $b_l$ for every partial shifted block.
In the convention where $I_b$ has punctured determinant
$q(z)/x$ with $\deg q=b$, the corresponding representation is
\[
 V_S^{(i)}=\bigotimes_{l\in J(S)}\Lambda^{b_l}\mathbb C^N.
\]
No dualization of these exterior powers is required.
\end{lemma}
\begin{proof}
Put $\widetilde R=\mathbb C[[u,v]]$ and $J=\widetilde R G$.
All minimal monomial generators of $J$ have color $j$;
they are also the minimal $R$-generators of $G$, since a
quotient of two monomials of that color is invariant.
Moreover $J_j=G$. Write $\nu$ for the quotient diagram of $J$.
Its cells of color $j$ are $S$.

The cells of color $j$ determine the counts in the shifted
blocks, by the bead-count proof of Lemma~\ref{lem:AN-blocks}.
The diagram $\mu(S)$ has every removable cell of color $j$,
so its beads form initial segments of these blocks.
All addable cells of $\nu$ have color $j$, since they are
the minimal generators of $J$. Thus the beads of $\nu$ form
terminal segments in the same blocks, with the same counts
$b_l$.

Order the generators $u^{a_r}v^{c_r}$ of $J$ with $a_r$
strictly decreasing and $c_r$ strictly increasing. Its
monomial Hilbert--Burch resolution has a relation of degree
$u^{a_{r-1}}v^{c_r}$ for every consecutive pair. If its
color is $\ell$, taking the character-$j$ part gives a
syzygy summand $M_{j-\ell}$. The removable cell
$(a_{r-1}-1,c_r-1)$ of $\nu$ has the same color $\ell$.
In a partial block with $b_l$ terminal beads, the unique
gap followed by a bead occurs at
$j+lN+N-b_l$. Hence $\ell\equiv j-b_l\pmod N$.
Removable cells at block boundaries have color $j$ and
give only free summands. Therefore
\[
 \operatorname{Syz}(G)\simeq
 \bigoplus_{l\in J(S)}M_{b_l}\ \oplus\ R^{\oplus e}.
\]
The syzygy equivalence on the $A_{N-1}$ MCM category sends
$M_b$ to $M_{N-b}$. Passing from a first syzygy to an
MCM approximation consequently gives $M_{N-b_l}=I_{b_l}$,
up to free summands. The standard factorization of $I_b$
reduces under Kn\"orrer to $z^b,z^{N-b}$, whose first
cokernel has the single Jordan block of size $b$.
This proves the asserted convention and the representation.
\end{proof}

\begin{lemma}[The shifted-color fiber character]
\label{r27:shifted-colour-character}
Let $\Lambda_j(S)$ be the set of diagrams whose color-$j$
cells are precisely $S$. Order the runners cyclically as
$j,j+1,\ldots,N-1,0,\ldots,j-1$, and let $P_j$ denote this
permutation of coordinate vectors. Put $\omega_0=0$ and
\[
 \omega_i=(\underbrace{1,\ldots,1}_{i},0,\ldots,0)
                     -\frac{i}{N}(1,\ldots,1),\qquad
 w_i(\lambda)=P_jv(\lambda)+\omega_i.
\]
Then $\beta(S)\equiv i\pmod N$, the vectors
$w_i(\lambda)$ for $\lambda\in\Lambda_j(S)$ are exactly
the weights of $V_S^{(i)}$, with multiplicity, and
\[
 n_j(\lambda)=
 \frac{|w_i(\lambda)|^2-|\omega_i|^2}{2}
                          +\operatorname{wt}(\lambda).
\]
In particular these vectors lie in the coset $\omega_i+Q_N$.
For $S=\varnothing$ the representation is
$\Lambda^i\mathbb C^N$ and $w_i(\varnothing)=\omega_i$;
for $i=0$ it is the trivial representation.
\end{lemma}
\begin{proof}
The proof of Theorem~\ref{thm:AN-fibres}(1) applies to the
shifted blocks: in every partial block one chooses any
$b_l$ positions, independently. All such choices preserve
the total charge zero of the Maya diagram and therefore
give exactly the diagrams of $\Lambda_j(S)$.

For a runner $r$ in the original order, its position in
$B_l^{(j)}$ is $r+(l+[r<j])N$. Thus
\[
 v_r(\lambda)=c+m_r(\lambda)+[r<j],
\]
where $m_r$ counts chosen positions on runner $r$ in partial
blocks and the integer $c$ is independent of $r$ and of
the choices. Since $\sum_rv_r=0$,
$Nc+\beta+j=0$, so $\beta\equiv-j\equiv i\pmod N$.
In cyclic runner order the vector
$P_j([r<j]-j/N)$ is $-\omega_i$. Hence
\[
 w_i(\lambda)=P_jm(\lambda)-\frac{\beta}{N}(1,\ldots,1).
\]
Each block contributes the characteristic vector of its
chosen $b_l$ runners, centered by $b_l/N$. This is precisely
the weight of $\Lambda^{b_l}\mathbb C^N$, proving the
character assertion.

For $j>0$ one has
\[
 n_0(\lambda)-n_j(\lambda)=\sum_{r=0}^{j-1}v_r(\lambda).
\]
Both sides vanish on the empty diagram. Adding a cell of
color $a$ moves a bead from runner $a-1$ to runner $a$;
both sides change by $[a=0]-[a=j]$. This proves the identity
for every diagram. Combining it with
Lemma~\ref{lem:AN-blocks}(3), and observing that
$\langle P_jv,\omega_i\rangle=-\sum_{r<j}v_r$,
gives the displayed quadratic formula. The case $j=0$ is
exactly Lemma~\ref{lem:AN-blocks}(3).
For the empty quotient there is one partial block of size
$i$ if $i>0$ and no partial block if $i=0$.
\end{proof}

\begin{corollary}[The refined series for every local class]
\label{r27:shifted-colour-theta}
As an identity in the completed group ring of the weight
lattice of $A_{N-1}$,
\[
 \prod_{m\geq1}(1-q^m)^N
 \sum_{G\subset I_i\ {\rm monomial}}
    q^{\length(I_i/G)}\operatorname{ch}V_S^{(i)}
 =\sum_{w\in\omega_i+Q_N}
      e^wq^{(|w|^2-|\omega_i|^2)/2}.
\]
Each coefficient is a finite sum. This is the coset with
the sign determined by the punctured transition $q(z)/x$
of $I_i$.
\end{corollary}
\begin{proof}
Every diagram has a unique set of color-$j$ cells, and
these cells form the quotient of a unique monomial submodule
of $M_j$. Apply Lemma~\ref{r27:shifted-colour-character}
and then the usual bijection between diagrams and an
$N$-core together with an $N$-tuple of quotient partitions.
The map $v\mapsto P_jv+\omega_i$ bijects $Q_N$ with
$\omega_i+Q_N$. The quotient partitions contribute
$\prod_m(1-q^m)^{-N}$, and the formula follows.
At colength zero the determinant block is $I_i$ itself,
with transition $q(z)/x$ for a degree-$i$ factor $q$.
Choosing its $i$ roots gives the weights of
$\Lambda^i\mathbb C^N$, rather than of its dual. This
also verifies the sign convention directly.
\end{proof}

For type $A_{N-1}$ we use the local ideal convention
$I_i=(x,z^i)$, $1\leq i<N$, and $I_0=R$ on $xy=z^N$.
Thus $I_i$ is the module of cyclic character $N-i$ for the
action $(u,v)\mapsto(\zeta u,\zeta^{-1}v)$, with
$x=u^N$, $y=v^N$ and $z=uv$. We number the exceptional chain
so that the nef lift of $I_i$ has degree weight $\omega_i$.
In the notation of Section~\ref{sec:bw-local}, a degree weight
$v$ therefore labels the cohomology class $\beta-v$.

\begin{lemma}[Lifting the type $A$ period coordinates]
\label{r27:An-coordinate-lift}
An equivariant change of Weyl coordinates in the type
$A_{N-1}$ part of Theorem~\ref{thm:bw-normalform} lifts to a
contact isomorphism of the semi-universal surface families.
It also lifts to their matrix deformation models by holomorphic
functional calculus.
\end{lemma}
\begin{proof}
Write the old and new roots as $t_a$ and $t'_a$, with both
root sums zero, and write $\lambda$ for the old coefficients.
Equivariance implies that $t'_1$ is invariant under the
permutations of $t_2,\ldots,t_N$. The intermediate quotient by
this stabilizer is the universal root space
\[
 \mathfrak h/S_{N-1}
   =\{(\lambda,z):p_\lambda(z)=0\}.
\]
Consequently, by Weierstrass division there are invariant
holomorphic coefficients $a_m$, also depending holomorphically
on the other support coordinates, such that
\[
 F(z;\lambda)=\sum_{m=0}^{N-1}a_m(\lambda)z^m,
 \qquad t'_a=F(t_a;\lambda).
\]
The derivative of an equivariant biholomorphism at the origin
is a nonzero scalar on the reflection representation. Thus
$\partial_zF(0)$ is nonzero. If $\lambda'$ denotes the new
invariant coordinates, Weierstrass division and evaluation at
the distinct roots give the exact identity
\[
 p_{\lambda'}(F(z;\lambda))=U(z,\lambda)p_\lambda(z),
\]
where $U$ is a holomorphic unit. The distinct-root locus is
dense in the Weyl base, so the remainder is identically zero,
not just zero on that locus. The transformations
\[
 z'=F(z;\lambda),\qquad x'=x,\qquad y'=U(z,\lambda)y
\]
are the required contact isomorphism. The inverse Weyl change
gives its inverse. Replacing $z$ by a matrix gives
$Z'=F(Z;\lambda)$ and identifies $p_\lambda(Z)=0$ with
$p_{\lambda'}(Z')=0$. This is an identity over arbitrary
Artinian coefficient rings. The induced module identification
preserves the punctured determinant, since it is induced by an
isomorphism of the surface families.
\end{proof}

\begin{lemma}[The exact type $A$ determinant obstruction]
\label{r27:An-picard}
Let $T$ have at least one singular point, all of type $A$.
Fix a rank-one reflexive hull $R$, and let $\beta$ be the
component of its resolved class orthogonal to the vanishing
lattice. Use the support and Weyl coordinates of
Theorem~\ref{thm:bw-normalform}. At a point of type $A_{N-1}$
write
\[
 p_\lambda(z)=z^N+\sum_{l=0}^{N-2}\lambda_lz^l,
 \qquad P_\lambda(z)=\int_0^zp_\lambda(w)\,dw,
 \qquad T_P(\lambda)=\sum_{p_\lambda(t)=0}P_\lambda(t).
\]
Suppose the prescribed local punctured determinant is that of
a Kn\"orrer matrix $Z$ of size $D$, with $p_\lambda(Z)=0$.
Let $\kappa$ be the constant of the standard period formula
$\Pi_v^\circ=\kappa\sum_av_aP_\lambda(t_a)$.
Then the exact normalized global gluing obstruction is
\begin{equation}\label{r27:An-exact-obstruction}
 E=d\Phi_\beta-
  \sum_{p}\kappa_p\left[
    \sum_{l=0}^{N_p-2}\frac{\operatorname{tr}Z_p^{l+1}}{l+1}
                                  \,d\lambda_{p,l}
           -\frac{D_p}{N_p}\,dT_{P_p}\right].
\end{equation}
The sum runs over the singular points, and $d$ is the
differential on the support base. Vanishing of $E$ is necessary
and sufficient for gluing, and the formula holds in every
Artinian order. It imposes no regularity condition on the
Hodge locus of the hull.
\end{lemma}
\begin{proof}
Lemma~\ref{r27:An-coordinate-lift} permits the use of the period
coordinates in the local matrix description. On the punctured
surface a linearized Kn\"orrer block has determinant transition
$\det(zI-Z)$ divided by a power of $x$. The power of $x$ is a
\v{C}ech coboundary and will not affect the calculation. The
logarithm relative to its central transition is
\[
 \log\det(1-Z/z)
       =-\sum_{m\geq1}\frac{\operatorname{tr}Z^m}{m z^m}.
\]
Over each Artinian ring this is a finite expression after using
nilpotence. The relation $p_\lambda(Z)=0$ expresses every
moment of order at least $N$ as an affine linear combination
of $D,\operatorname{tr}Z,\ldots,\operatorname{tr}Z^{N-1}$,
with coefficients in the support base. Hence the logarithmic
gluing obstruction is affine in the moments
$u_m=\operatorname{tr}Z^m$, $1\leq m<N$.

Here the obstruction can be defined on arbitrary formal values
of these moments, before imposing matrix equations: use the
same recurrence to form the punctured transition, and take its
logarithmic local-to-global boundary. Its coefficient sections
are thus defined on the smooth support base. There is a formal
reference lift of $R$ on the complement of the singular points:
the dual of the local-to-global map on $H^2(\mathcal O)$ is
restriction of global dualizing forms to the nonempty set of
local germs, which is injective since $T$ is integral. Thus
$H^2(T\setminus\operatorname{Sing}T,\mathcal O)=0$.
As in Lemma~\ref{oddtrace:picard}, the normalized exponential
sequence identifies this boundary with the exact Hodge
obstruction section. It also supplies the sufficiency of its
vanishing. Write its affine expression at the given point as
\[
 E=E_0+\sum_{m=1}^{N-1}u_m E_m,
\]
keeping the moments at other singular points fixed.

We identify these coefficient sections on the Weyl cover, not
by restricting a possibly nonreduced matrix scheme to its
semisimple points. For any integers $d_a$ with
$\sum_ad_a=D$, the punctured transition
$\prod_a(z-t_a)^{d_a}$ is defined and has the same central
local class. Its moments are $u_m=\sum_ad_at_a^m$. On the
simultaneous resolution it is the restriction of the line
bundle whose degree weight is
\[
 v(d)=d-\frac DN(1,\ldots,1),
\]
with the numbering fixed above. Changing $d$ by $e_a-e_b$
changes the central line bundle by an exceptional divisor and
does not change its restriction off the exceptional locus.
The exact exponential-sequence comparison therefore gives
\[
 \sum_{m=1}^{N-1}(t_a^m-t_b^m)E_m
   =-\kappa\sum_{m=1}^{N-1}
                 \frac{t_a^m-t_b^m}{m}\,d\lambda_{m-1}.
\]
The matrix $(t_a^m-t_N^m)_{1\leq a,m<N}$ has nonzero
Vandermonde determinant in the Weyl domain. The coefficient
sections take values in a free module, so the displayed
identities imply
\[
 E_m=-\frac\kappa m\,d\lambda_{m-1}
\]
as actual formal sections. One reference degree vector $d$
then gives
\[
 E_0=d\Phi_\beta+\kappa\frac DN\,dT_P.
\]
Indeed, the corresponding class is $\beta-v(d)$, and
$dT_P=\sum_{l,a}t_a^{l+1}d\lambda_l/(l+1)$ because
$p_\lambda(t_a)=0$. The Weyl cover is faithfully flat, so
these coefficient identities descend. Vary the degree vector
at each singular point separately to obtain
\eqref{r27:An-exact-obstruction}. In particular this proof
retains all nilpotent terms of the matrix deformation base.
\end{proof}

\begin{theorem}[The type $A$ matrix critical germ]
\label{r27:An-matrix-germ}
Let $T$ have only type $A$ singularities, let $R$ be any
rank-one reflexive hull, and let $G\subset R$ have finite
quotient supported at those singularities. At $p$, let
$J_p=\bigoplus_aJ_{b_{p,a}}$ encode the non-free summands
$I_{b_{p,a}}$ of a minimal MCM approximation of $G_p$, and let
$D_p=\sum_ab_{p,a}$. Put
\begin{equation}\label{r27:An-full-potential}
 \mathcal W(b,(Z_p))=\Phi_\beta(b)-
       \sum_p\kappa_p\left[
       \operatorname{tr}P_{p,\lambda_p}(Z_p)
             -\frac{D_p}{N_p}T_{P_p}(\lambda_p)\right].
\end{equation}
If $e=\sum_p\dim\mathcal O_{J_p}$, then for an even integer
$\rho\geq0$ there is an analytic isomorphism of germs
\begin{equation}\label{r27:An-stable-germ}
 (M,i_*G)\times(\mathbb C^e,0)
   \cong (\operatorname{Crit}\mathcal W,(0,(J_p)))
                  \times(\mathbb C^\rho,0).
\end{equation}
In particular their Behrend functions have equal values at the
displayed points.
\end{theorem}
\begin{proof}
For positive colength the module $G_p$ has depth one. The
minimal MCM approximation has free kernel, and its deformation
map is smooth by \cite[Proposition~5.14]{IleMCM}; its elementary
lifting proof is the one in Lemma~\ref{r27:nodal-mcm-smooth}.
For colength zero the module is already MCM. Free summands
split off in every deformation, since their positive Ext
groups with MCM modules vanish. The relative Kn\"orrer
equivalence \cite[Theorem~4(ii)]{BertinRosay} reduces the
remaining deformation problem to a module over
$A[[z]]/(p_\lambda(z))$ whose central module is
$\bigoplus_a\mathbb C[z]/(z^{b_{p,a}})$. It is finite and
free of rank $D_p$ over the Artinian coefficient ring $A$:
the lifted one-variable presentation is injective after
reduction to the residue field, so the local flatness
criterion makes its cokernel $A$-flat, and a power of $z$
annihilates it because $p_\lambda$ is monic and all its
lower coefficients are nilpotent.
The action of $z$ is therefore a matrix $Z_p$ specializing to
$J_p$, with the exact equation $p_{\lambda_p}(Z_p)=0$.
Changes of its free basis act by conjugation.

Choose a transverse affine slice $\Sigma_p$ to the conjugacy
orbit at $J_p$. The conjugation action and a transverse local
submanifold of $\operatorname{GL}_{D_p}$ give an analytic
product chart near $J_p$ in the full matrix space. Thus
\[
 \{(\lambda_p,Z_p):Z_p\in\Sigma_p,
                       \ p_{\lambda_p}(Z_p)=0\}
\]
is a minimal versal base for the MCM module. This statement
concerns a versal deformation, not a fine quotient by module
automorphisms. The smooth MCM comparison identifies the
versal base of $G_p$ with its power-series extension of
relative dimension $\rho_p$, compatibly with the surface
parameters and the punctured determinant. The parity lemma
\ref{r27:An-smooth-parity} gives $\rho_p$ even.

The Artinian support theorem identifies the support of every
global sheaf deformation. Gluing the local modules to the
invertible sheaf on the complement is equivalent to gluing
their punctured determinants. The determinant of the MCM
approximation equals $G_p$ on the punctured surface, so its
gluing condition is precisely
\eqref{r27:An-exact-obstruction}. There are no additional
choices of isomorphism classes: the endomorphisms of a flat
Artinian deformation of a rank-one torsion-free module are
the scalars of its support ring, by induction over small
extensions from the normal central ring; differences of
gluings are then measured by $H^1(T,\mathcal O_T)=0$.
This is the argument of Lemma~\ref{r27:general-nodal-matrix},
which uses no special property of the node.

On the full matrix space the derivatives of
\eqref{r27:An-full-potential} in $Z_p$ are
$-\kappa_pp_{\lambda_p}(Z_p)$, and its derivatives along
$B$ are exactly the obstruction section
\eqref{r27:An-exact-obstruction}. Since the potential is
conjugation invariant, its differential annihilates orbit
directions. Restricting it to the slices therefore gives the
same critical equations, in all Artinian orders: the slice
and orbit tangents span the full matrix tangent spaces in
the product chart. The global moduli germ is the critical
locus of this restricted potential times
$\mathbb C^\rho$, where $\rho=\sum_p\rho_p$.
The full matrix potential is constant in the additional
orbit coordinates, of total dimension $e$. This proves the
formal version of \eqref{r27:An-stable-germ}; analytic
approximation \cite[Corollary~1.6]{Artin} gives the analytic
isomorphism. Each orbit dimension is even, as in the proof
of Lemma~\ref{r27:An-smooth-parity}, so multiplication by
these smooth factors does not change the Behrend value.
\end{proof}

\begin{corollary}[The character formula for a punctual module]
\label{r27:An-module-character}
Use the notation of Theorem~\ref{r27:An-matrix-germ}, and put
\[
 V_G=\bigotimes_{p,a}\bigwedge^{b_{p,a}}\mathbb C^{N_p}.
\]
View its character as a character of the product of the
type $A$ special linear groups, so its weights are the
zero-sum projections of the usual exponent vectors. Define
the Weyl-invariant functional
\[
 \mathscr L_\beta(x^v)=
       \frac{f^{\mathrm{loc}}_{O_{\beta-v}}(T)}{|W_Tv|}.
\]
Then
\[
 \nu_M(i_*G)=\mathscr L_\beta(\operatorname{ch}V_G).
\]
This formula holds for arbitrary Hodge loci of the hull, and
the function $\Phi_\beta$ may involve all support coordinates.
\end{corollary}
\begin{proof}
In each full matrix space, conjugate by the torus that
scales the individual Jordan blocks. It fixes the base point
$J_p$ and preserves $\mathcal W$. Its fixed space consists
of block diagonal matrices. The moving dimension
$D_p^2-\sum_ab_{p,a}^2$ is even, so torus localization on the
Milnor fiber gives the same Behrend value on the fixed
critical locus. Each regular nilpotent block is cyclic, and
the companion-polynomial chart separates its conjugacy orbit
from the coefficients of a monic polynomial $q_{p,a}$ of
degree $b_{p,a}$. The orbit dimension
$b_{p,a}^2-b_{p,a}$ is again even. The resulting potential is
\[
 H=\Phi_\beta-
 \sum_p\kappa_p\left[
   \sum_a\sum_{q_{p,a}(z)=0}P_{p,\lambda_p}(z)
                     -\frac{D_p}{N_p}T_{P_p}(\lambda_p)\right].
\]

Its relative critical equations are
$q_{p,a}\mid p_{\lambda_p}$. Indeed, if $q=z^b+\sum_kc_kz^k$,
then $\partial_{c_k}(q'/q)=\partial_z(z^k/q)$, so integration by
parts gives
$\partial_{c_k}\sum_{q(s)=0}P_\lambda(s)
 =-\sum_{q(s)=0}\operatorname{Res}_{z=s}\,p_\lambda(z)z^k\,dz/q(z)$
for $0\le k<b$, the roots counted with multiplicity on the left. These are the coordinates of the remainder of
$p_\lambda$ modulo $q$ in the residue pairing of
$\mathbb C[z]/(q)$, which is perfect over any coefficient ring,
so the equations hold scheme-theoretically. Each divisibility scheme is a
partial Weyl cover, finite flat over the support base, and
their fiber product is a finite flat complete intersection.
Over the central support it has the single point
$q_{p,a}=z^{b_{p,a}}$. Over distinct roots its points are
choices of subsets $A_{p,a}$ of the roots, of sizes
$b_{p,a}$, and its covectors are the Hodge sections of
\[
 \beta-v,\qquad
 v_p=\sum_a e_{A_{p,a}}
               -\frac{D_p}{N_p}(1,\ldots,1).
\]
These are exactly the weights of $V_G$, with their
multiplicities. Finite flatness determines the whole
Lagrangian cycle from this calculation over distinct roots.
Lemma~\ref{r27:analytic-generating-family} applies to $H$
and gives its critical Behrend value by specializing this
cycle. An orbit Lagrangian is counted once for each generic
point over the unmarked base; thus a monomial weight is
paired with its orbit index divided by the orbit size.
This is precisely $\mathscr L_\beta$, proving the formula.
\end{proof}

\begin{theorem}[All hulls at type $A$ supports]
\label{r27:all-A-hulls}
Let every singular point of $T$ have type $A$. Then
\eqref{eq:bwmc} holds for every rank-one reflexive hull $R$
and in every point length, without any transversality or
regularity assumption on the Hodge locus of $R$.
\end{theorem}
\begin{proof}
The smooth case is the smooth-sector comparison, so suppose
that $T$ has at least one singular point. The local torus
\[
 (x_p,y_p,z_p)\longmapsto
              (a_px_p,a_p^{-1}y_p,z_p)
\]
preserves the full semi-universal surface family and its
punctured determinants. The gluing description in
Theorem~\ref{r27:An-matrix-germ} consequently identifies
the ambient deformation functors along its orbits, and the
ambient Behrend function is invariant. Its fixed submodules
are monomial: each homogeneous component of $I_i$ is a free
rank-one module over $\mathbb C[[z]]$, whose finite-colength
submodules are powers of $z$. Thus Euler localization of
the punctual Quot scheme reduces the weighted integral to
the finite set of its monomial submodules in each colength.

For a monomial module, Lemma~\ref{r27:shifted-colour-hb}
identifies its approximation's Jordan blocks with the
partial shifted blocks. Corollary
\ref{r27:An-module-character} therefore identifies its
ambient Behrend value with the value of
$\mathscr L_\beta$ on the corresponding exterior-power
character. Take the product of the character identities of
Corollary~\ref{r27:shifted-colour-theta} over the singular
points, and apply $\mathscr L_\beta$ coefficientwise.
Write $\omega_0=(\omega_{i_p})_p$ for the dominant
minuscule representative of the local class $\omega(R)$,
with zero at each point where $R$ is free.
The left side becomes the corrected weighted punctual
Quot series, with correction
\[
 \prod_{m\geq1}(1-q^m)^{\sum_pN_p}
       =\prod_{m\geq1}(1-q^m)^{\mu_T+s_T}.
\]
On the right, each orbit of weights contributes its local
period index once, since the functional divides by the
orbit size. Its exponent is
$\frac12(|\lambda|^2-|\omega_0|^2)$.
This is exactly \eqref{eq:bwmc}. The argument is a linear
pairing with the full period function and allows arbitrary
coupling between the singularities in $\Phi_\beta$.
\end{proof}

\subsection{The wall-crossing step}\label{sec:bw-wall}
Theorem~\ref{r27:all-A-hulls} establishes the comparison at type $A$ supports by a smooth MCM deformation model and a finite generating family. The shifted-color character identity sums the punctual submodules into the Weyl orbits of the resolved line-bundle classes, with their ambient Behrend weights. This supplies the weighted comparison directly, including the non-free hulls and arbitrary Hodge loci. The integral comparison at type $D_4$ is not supplied by this argument; Section~\ref{sec:D4} proves it by a different route.

\begin{theorem}[Status of the correspondence]\label{thm:bw-status}
The function $\delta=f^{\mathrm{sh}}-f^{\mathrm{per}}$ vanishes on $P\setminus\Delta$. At every section whose singular points have type $A$, \eqref{eq:bwmc} holds for every rank-one reflexive hull in every length, without a regularity assumption on its Hodge locus (Theorem~\ref{r27:all-A-hulls}). In particular $\delta$ vanishes at every such section. For a very general quintic:
\begin{enumerate}
\item the constant term of \eqref{eq:bwmc} holds for every hull at every section;
\item $\delta$ vanishes at every nodal section, including every exceptional Hodge locus, and $\operatorname{CC}(\delta)$ has no component over any nodal stratum;
\item $\delta$ vanishes at every section whose singularities have type $A$, including mixtures of these types. The only remaining supports are the finite set $\Delta_{D_4}$, and those sections carry only the hulls $\OO_T(l)$. At each of them \eqref{eq:bwmc} reduces to $\theta^{\mathrm{sh}}_{D_4}=\theta^{\mathrm{Lag}}_{D_4}$, which is proved in Theorem~\ref{r33:D4-main};
\item at every section whose singular points are nodes, \eqref{eq:bwmc} holds for every rank-one reflexive hull in every length, without a regularity hypothesis on its Hodge locus (Theorem~\ref{r27:all-nodal-hulls}). Along the tangency loci of Theorem~\ref{thm:cosets}, the explicit matrix weight and the complete series for every $R_a$ are given by Theorem~\ref{r27:all-nodal-tangency-hulls}.
\end{enumerate}
Consequently the period identity, and hence the Gaiotto--Strominger--Yin prediction, follows from the integral identity $\theta^{\mathrm{sh}}_{D_4}=\theta^{\mathrm{Lag}}_{D_4}$. For a very general quintic the constructible-function difference is supported on the finite set $\Delta_{D_4}$, coefficient by coefficient. No remaining hull comparison at a type $A$ support is required.
\end{theorem}
\begin{proof}
Theorems~\ref{thm:bw-reduction} and~\ref{thm:bw-normalform}, Corollaries~\ref{cor:bw-leading}, \ref{cor:bw-node}, \ref{cor:bw-top}, \ref{cor:bw-twonode}, \ref{cor:generic-strata} and~\ref{cor:bw-multiplicative}, Theorems~\ref{thm:bw-nonfree}, \ref{thm:bw-An-nonfree}, \ref{thm:bw-nodal}, \ref{thm:bw-odd-reduction}, \ref{thm:bw-AN-sheaf} and~\ref{thm:bw-Ahulls}, Corollaries~\ref{cor:bw-leading-all}, \ref{cor:bw-AN-series} and~\ref{cor:bw-Astrata}, and Propositions~\ref{prop:bw-equivalent}, \ref{prop:bw-tangency-period}, \ref{prop:bw-odd-first-order}, \ref{prop:bw-odd-arcs} and~\ref{prop:AN-pointwise-implies}. The full nodal assertion is Theorem~\ref{r27:all-nodal-hulls}; its explicit tangency specialization is Theorem~\ref{r27:all-nodal-tangency-hulls}. Theorem~\ref{r27:all-A-hulls} proves the correspondence at every type $A$ support, with no Hodge-locus regularity assumption. Corollary~\ref{cor:generic-strata} leaves only the twists of the trivial hull at the $D_4$ sections of a very general quintic. For the consequence, by the proof of Proposition~\ref{prop:bw-equivalent} the function $\delta$ vanishes at every section at which \eqref{eq:bwmc} holds for all hulls, and at the sections whose class group is generated by $\OO_T(1)$ the local identities suffice, by Remark~\ref{rem:bw-normalform}(1). For the last assertion it suffices to treat a very general quintic, because $h^{\mathrm{DT}}_1$ is invariant under deformations of $X$ \cite{JS} and $\NN_X=\eta^{55}Z^{\mathrm{GSY}}$ for every quintic satisfying our genericity assumptions (Theorem~\ref{thm:periodseries}).
\end{proof}

\section{The correspondence at points of type \texorpdfstring{$D_4$}{D4}}\label{sec:D4}
This section proves the integral identity $\theta^{\mathrm{sh}}_{D_4}=\theta^{\mathrm{Lag}}_{D_4}$, which Theorem~\ref{thm:bw-status} leaves as the last local input of the period identity. Let $S=\{z^2=x^3+y^3\}\subset\CC^3$, and put, as in Theorem~\ref{thm:r26-D4-modseven},
\[
 D_n=(-1)^n\int_{\Hilb^n_0(S)}\nu_{\Hilb^n(\CC^3)}\,de,\qquad \theta^{\mathrm{sh}}_{D_4}=\prod_{m\ge1}(1-q^m)^5\sum_{n\ge0}D_nq^n .
\]

\begin{theorem}[The correspondence at $D_4$ points]\label{r33:D4-main}
At every point $G\in\Hilb^n_0(S)$,
\begin{equation}\label{r33:pointwise}
 (-1)^n\nu_{\Hilb^n(\CC^3)}(G)=\bigl\langle w_{D_4},\ch V_G\bigr\rangle ,
\end{equation}
where $V_G$ is the tensor product of $\ell$-fundamental modules attached to the MCM type of $G$ (Definition~\ref{r33:def-type}) and $w_{D_4}$ is the local index of Theorem~\ref{thm:r26-D4-period}. Consequently
\[
 \sum_{n\ge0}D_nq^n=\prod_{m\ge1}(1-q^m)^{-5}\sum_{v\in\Lambda_{D_4}}w_{D_4}(v)\,q^{|v|^2/2},\qquad\text{that is,}\qquad \theta^{\mathrm{sh}}_{D_4}=\theta^{\mathrm{Lag}}_{D_4}.
\]
\end{theorem}

The proof follows the type $A$ proof of Theorem~\ref{r27:An-matrix-germ} and Corollary~\ref{r27:An-module-character}, with three new ingredients. First, the maximal Cohen--Macaulay type of a punctual ideal is the framing of Nakajima's transversal slice, so a character identity of Nakajima reduces the integral identity to \eqref{r33:pointwise} (Section~\ref{r33:sec-types}). Second, the local models are \emph{joint matrix-line models}: modules of matrix lines $y=Ax+B$, $z=\Gamma x+\Delta$ on the semi-universal $D_4$ surface, whose relative deformation space is the relative critical locus of an explicit potential (Sections~\ref{r33:sec-blocks} and~\ref{r33:sec-joint}). Third, the gluing obstruction on these models is the base derivative of the potential. In type $A$ this was a moment argument (Lemma~\ref{r27:An-picard}). At $D_4$ points we pair the logarithmic transition with the germs of the global two-forms in the relative Brieskorn lattice of the $D_4$ unfolding; exact forms do not contribute, and the remaining standard pairing is the base derivative of the potential (Section~\ref{r33:sec-picard}). The evaluation of the critical loci removes the rank-two blocks one at a time (Section~\ref{r33:sec-eval}).

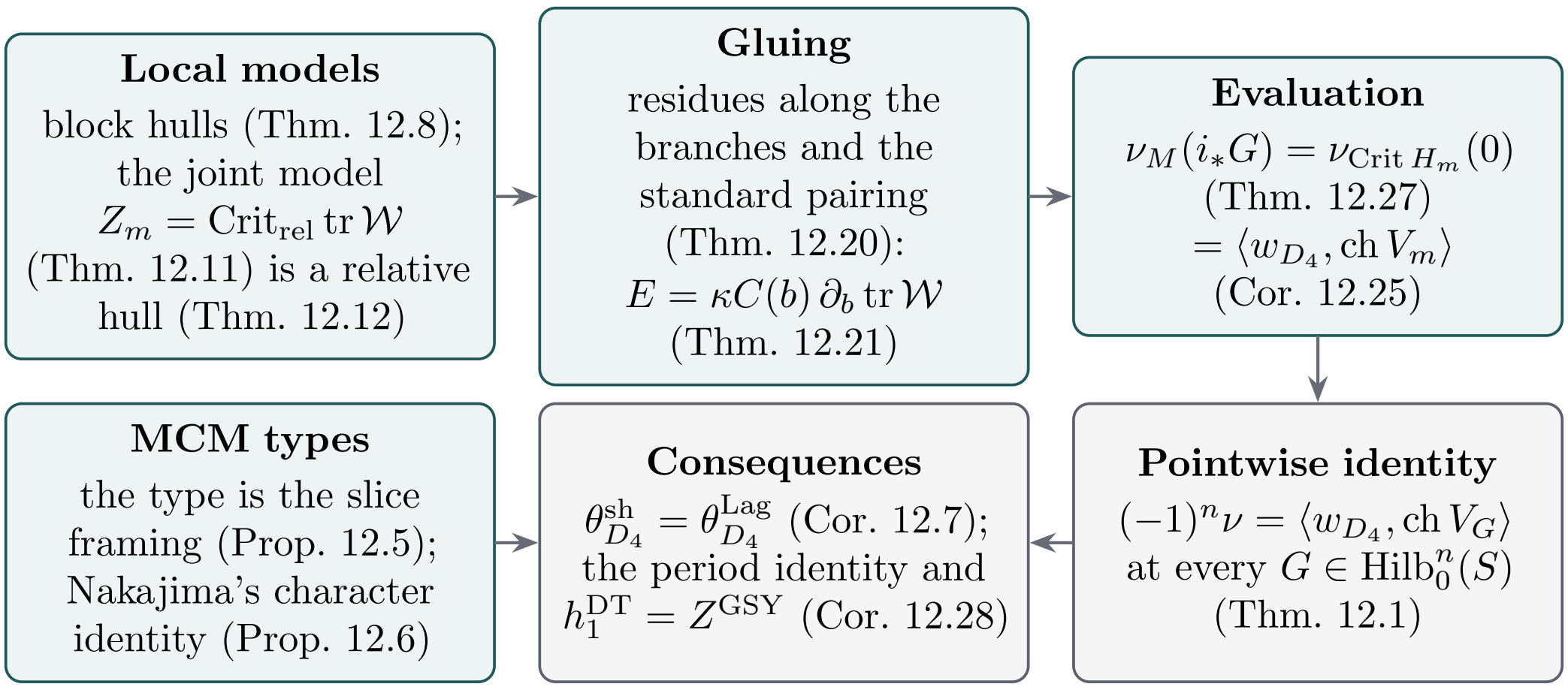
\begin{figure}[!htb]
\centering
\begin{tikzpicture}[font=\footnotesize,>=Stealth,line cap=round,line join=round,
  box/.style={rounded corners=4pt,inner sep=5pt,align=center,line width=.7pt,text width=3.95cm,minimum height=2.45cm,execute at begin node={\hyphenpenalty=10000\exhyphenpenalty=10000\centering}},
  pstep/.style={box,draw=qiTeal!80!black,fill=qiTeal!8},
  goal/.style={box,draw=qiInk!80,fill=qiInk!5},
  arr/.style={->,line width=.8pt,qiInk!75}]
 \node[pstep] (B) at (-4.7,0) {\textbf{Local models}\\[2pt] block hulls (Thm.~\ref{r33:thm-blocks}); the joint model $Z_m=\Crit_{\rel}\tr\mathcal W$ (Thm.~\ref{r33:thm-jointW}) is a relative hull (Thm.~\ref{r33:thm-jointhull})};
 \node[pstep] (C) at (0,0) {\textbf{Gluing}\\[2pt] residues along the branches and the standard pairing (Thm.~\ref{r33:thm-standard}):\\[1pt] $E=\kappa C(b)\,\partial_b\tr\mathcal W$ (Thm.~\ref{r33:thm-picard})};
 \node[pstep] (D) at (4.7,0) {\textbf{Evaluation}\\[2pt] $\nu_M(i_*G)=\nu_{\Crit H_m}(0)$\\ (Thm.~\ref{r33:thm-chart})\\ ${}=\langle w_{D_4},\ch V_m\rangle$ (Cor.~\ref{r33:cor-evaluation})};
 \node[pstep] (A) at (-4.7,-3.05) {\textbf{MCM types}\\[2pt] the type is the slice framing (Prop.~\ref{r33:prop-framing}); Nakajima's character identity (Prop.~\ref{r33:prop-character})};
 \node[goal] (P) at (0,-3.05) {\textbf{Consequences}\\[2pt] $\theta^{\mathrm{sh}}_{D_4}=\theta^{\mathrm{Lag}}_{D_4}$ (Cor.~\ref{r33:cor-reduction}); the period identity and $h^{\mathrm{DT}}_1=Z^{\mathrm{GSY}}$ (Cor.~\ref{r33:cor-period})};
 \node[goal] (G) at (4.7,-3.05) {\textbf{Pointwise identity}\\[2pt] $(-1)^n\nu=\langle w_{D_4},\ch V_G\rangle$\\ at every $G\in\Hilb^n_0(S)$\\ (Thm.~\ref{r33:D4-main})};
 \draw[arr] (B)--(C);
 \draw[arr] (C)--(D);
 \draw[arr] (D)--(G);
 \draw[arr] (G)--(P);
 \draw[arr] (A)--(P);
\end{tikzpicture}
\caption{The structure of the proof of Theorem~\ref{r33:D4-main}. The top row proves the pointwise identity at every punctual ideal: the joint matrix-line model is a relative hull and a relative critical locus, its gluing obstruction is the base derivative of the potential, so the moduli space near the sheaf is a critical locus up to a smooth factor, and torus localization with the center recursion evaluates its Behrend function. The MCM type of an ideal is the framing of Nakajima's transversal slice, and his character identity turns the pointwise identity into $\theta^{\mathrm{sh}}_{D_4}=\theta^{\mathrm{Lag}}_{D_4}$.}
\label{fig:D4-proof}
\end{figure}

Figure~\ref{fig:D4-proof} shows how these steps fit together. Several steps are exact computations over $\QQ$ with polynomials or with finite-dimensional linear algebra. They are listed in Remark~\ref{r33:rem-computations} and described in Appendix~\ref{app:code}.

\subsection{Standard modules and maximal Cohen--Macaulay types}\label{r33:sec-types}
Let $\mathsf Q_8\subset\mathrm{SL}_2$ be the binary dihedral group of order $8$, the quaternion group, so that $S\cong\CC^2/\mathsf Q_8$ and $R=\widehat\OO_{S,0}=\CC[[u,v]]^{\mathsf Q_8}$. Index its irreducible representations $\rho_i$ by the vertices $i\in\{0,1,2,3,4\}$ of the affine Dynkin diagram of type $D_4$: $\rho_0$ is trivial, $\rho_2$ is the two-dimensional representation at the central vertex, and $\rho_1,\rho_3,\rho_4$ are the nontrivial characters at the three leaves. Let $M_i=(\CC[[u,v]]\otimes\rho_i^*)^{\mathsf Q_8}$. These are the indecomposable maximal Cohen--Macaulay (MCM) $R$-modules: $M_0=R$, the three leaf modules $M_1,M_3,M_4$ of rank one, and the center module $M_2$ of rank two \cite{Auslander,Yoshino}. Every $\rho_i$ is self-dual, so $M_i^*\cong M_i$. Let $C$ be the Cartan matrix of $D_4$ on the vertices $1,2,3,4$, and $C_\Pi=(\dim\Ext^1_R(M_i,M_j))_{i,j\ne0}$, the Cartan matrix of the preprojective algebra $\Pi(D_4)$. One checks $C_\Pi=2C^{-1}$; it has $2$ at the leaves on the diagonal, $4$ at the center, $1$ between distinct leaves and $2$ between a leaf and the center.

\begin{definition}\label{r33:def-type}
Let $G\subset R$ be an ideal of finite colength $n$, and let $0\to R^h\to N_G\to G\to0$ be its minimal MCM approximation. The \emph{MCM type} $m(G)=(m_1,m_2,m_3,m_4)$ records the multiplicities of $M_1,\dots,M_4$ in $N_G$. Let $V_1$ be the vector representation and $V_3,V_4$ the two half-spin representations of $\mathfrak{so}_8$, matched with $M_1,M_3,M_4$ through $\operatorname{Cl}(S)\cong P/Q$, and let $V_2=K=V(\omega_2)\oplus V(0)$, the $29$-dimensional Kirillov--Reshetikhin module. Put $V_G=\bigotimes_iV_i^{\otimes m_i(G)}$.
\end{definition}

\begin{figure}[!htb]
\centering
\begin{tikzpicture}[x=1cm,y=1cm,font=\footnotesize,>=Stealth,line cap=round,line join=round,
  vtx/.style={circle,minimum size=6.4mm,inner sep=0pt,line width=.9pt}]
 \node[vtx,draw=qiInk!60,fill=white] (n0) at (-1.75,0) {$0$};
 \node[vtx,draw=qiInk,fill=qiInk!14] (n2) at (0,0) {$2$};
 \node[vtx,draw=qiTeal,fill=qiTeal!22] (n1) at (1.75,0) {$1$};
 \node[vtx,draw=qiBlue,fill=qiBlue!20] (n3) at (0,1.3) {$3$};
 \node[vtx,draw=qiAmber!90!black,fill=qiAmber!20] (n4) at (0,-1.3) {$4$};
 \draw[qiInk!70,line width=.9pt] (n0)--(n2) (n2)--(n1) (n2)--(n3) (n2)--(n4);
 \node[anchor=south,align=center,text=qiInk] at (-1.75,0.36) {$\rho_0$ trivial\\$M_0=R$};
 \node[anchor=west,align=left,text=qiInk] at (2.1,0) {$M_1$, branch $y=0$\\$V_1$: vector, $\dim8$};
 \node[anchor=west,align=left,text=qiInk] at (0.38,1.3) {$M_3$, branch $y=x$\\$V_3$: half-spin, $\dim8$};
 \node[anchor=west,align=left,text=qiInk] at (0.38,-1.3) {$M_4$, branch $y=-x$\\$V_4$: half-spin, $\dim8$};
 \node[anchor=north east,align=right,text=qiInk] at (-0.3,-0.45) {$M_2$, rank $2$\\$V_2=K$, $\dim29$\\$K=V(\omega_2)\oplus V(0)$};
 \node[draw=qiInk!25,fill=qiInk!3,rounded corners=5pt,inner sep=6pt,align=left,anchor=west,font=\footnotesize] at (5.05,0) {%
   an ideal $G\subset R$ of colength $n$;\\
   $m_i(G)$: multiplicity of $M_i$\\in its MCM approximation\\[2pt]
   $V_G=\bigotimes_iV_i^{\otimes m_i(G)}$\\[2pt]
   $(-1)^n\nu(G)=\langle w_{D_4},\ch V_G\rangle$\\[3pt]
   e.g.\ $G=R_{\ge7}$, $n=13$:\\$m=(1,2,1,1)$, value $8$};
\end{tikzpicture}
\caption{The McKay correspondence at a point of type $D_4$. The vertices of the affine Dynkin diagram of type $D_4$ index the irreducible representations $\rho_i$ of $\mathsf Q_8$ and the indecomposable MCM modules $M_i$ over $R$, of rank $\dim\rho_i$. The leaf modules correspond to the three branches of the $D_4$ curve and, through $\operatorname{Cl}(S)\cong P/Q$, to the vector and the two half-spin representations of $\mathfrak{so}_8$; the center carries the Kirillov--Reshetikhin module $K$. All four dimensions are $\equiv1\pmod7$. Theorem~\ref{r33:D4-main} evaluates the Behrend function at a punctual ideal through its MCM type; for the ideal $R_{\ge7}$ of the elements of weight at least $7$ for the weights $(2,2,3)$ the value is $8$ (Table~\ref{r33:tab-values}).}
\label{fig:D4-mckay}
\end{figure}
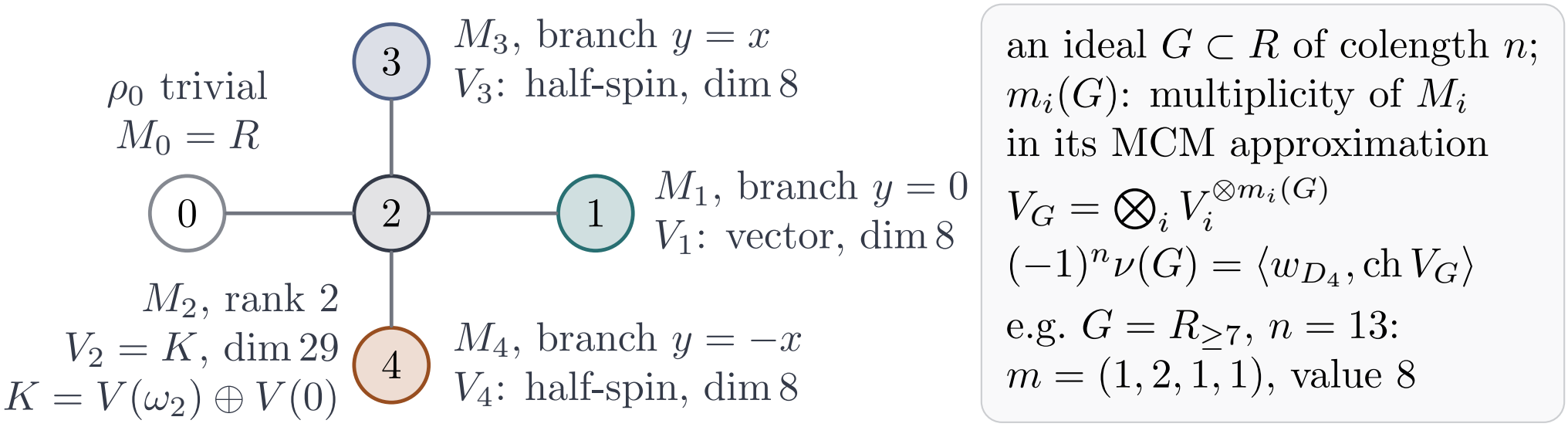

The modules $V_i$ are the restrictions to $\mathfrak{so}_8$ of the $\ell$-fundamental modules of $U_q(L\mathfrak{so}_8)$, and $V_G$ is the restriction of a standard module \cite{Nakajima}. Figure~\ref{fig:D4-mckay} summarizes these correspondences.

\begin{lemma}\label{r33:lem-ext}
For $j\ne0$, $\dim\Ext^1_R(M_j,G)=\sum_i(C_\Pi)_{ji}\,m_i(G)$. Since $\det C_\Pi\neq0$, these dimensions determine $m(G)$.
\end{lemma}
\begin{proof}
$\Ext^{\ge1}_R(M_j,R)=0$, so $\Ext^1_R(M_j,G)\cong\Ext^1_R(M_j,N_G)$, and $\Ext^1_R(M_j,M_i)$ has dimension $(C_\Pi)_{ji}$ by definition.
\end{proof}

\begin{lemma}[A Herbrand identity]\label{r33:lem-herbrand}
Let $M$ be an MCM module over an isolated hypersurface singularity with $\Omega M\cong M$, and let $I$ have finite colength $n$. Then $\ell\,\Ext^1_R(M,I)=2\bigl(n\rk M-\ell(M^*/\Hom_R(M,I))\bigr)$.
\end{lemma}
\begin{proof}
Put $T=R/I$ and $\mu=2\rk M$, the rank of the free module in the two-periodic resolution $0\to M\to R^\mu\to M\to0$. Applying $\Hom(-,T)$ gives $2\ell\Hom(M,T)=\mu n+\ell\Ext^1(M,T)$. Applying $\Hom(M,-)$ to $0\to I\to R\to T\to0$ and using $\Ext^{\ge1}(M,R)=0$ gives $\ell\Hom(M,T)=\ell(M^*/\Hom(M,I))+\ell\Ext^1(M,I)$ and $\Ext^i(M,T)\cong\Ext^{i+1}(M,I)$ for $i\ge1$. By periodicity $\ell\Ext^1(M,I)=\ell\Ext^2(M,T)$. The Herbrand difference $\ell\Ext^2(M,-)-\ell\Ext^1(M,-)$ is additive on modules of finite length, and it vanishes on the residue field because a matrix factorization is square. Hence $\ell\Ext^1(M,T)=\ell\Ext^1(M,I)$, and eliminating $\ell\Hom(M,T)$ gives the claim.
\end{proof}

For $D_4$ every $M_i$, $i\ne0$, satisfies $\Omega M_i\cong M_i$: for a leaf the two maps of its matrix factorization $(\varphi,\psi)$ satisfy $\psi=D\varphi D^{-1}$ with $D=\operatorname{diag}(1,-1)$, and for the center $\varphi=\psi$.

Let $\mathfrak M_{\zeta^\bullet}(n\delta,\Lambda_0)$ be the quiver variety which, for $\zeta^\bullet_0<0$ and $\zeta^\bullet_i=0$ ($i\ne0$), is the Hilbert scheme $\Hilb^n(S)$ with its reduced structure, by Craw, Gammelgaard, Gyenge and Szendr\H oi \cite{CGGS}. Nakajima stratifies it by the stable summand $\mathbf v'$ of a point; the transversal slice to a stratum is a $D_4$ quiver variety with framing $\mathbf w^s_i=\langle\Lambda_0-\mathbf v',\alpha_i^\vee\rangle$, $i\ne0$ \cite{Nakajima}.

\begin{proposition}[MCM type and slice framing]\label{r33:prop-framing}
For every ideal $I$ of colength $n$ put $v^0_i(I)=\ell\bigl(M_i^*/\Hom_R(M_i,I)\bigr)$. Then the stable summand of the point of $I$ has dimension vector $(n;v^0(I))$, and
\[
 m(I)=n\,e_2-C\,v^0(I)=\mathbf w^s(I).
\]
\end{proposition}
\begin{proof}
Lift $I$ to $J\in\Hilb^n([\CC^2/\mathsf Q_8])$ with $J^{\mathsf Q_8}=I$. By the McKay correspondence the representation is $V_i=M_i/J_i$, $J_i=(J\otimes\rho_i^*)^{\mathsf Q_8}$, and paths from $i$ to $j$ act through $\Hom_R(M_i,M_j)$ \cite{Auslander}. For $\zeta^\bullet_0<0$ the stable summand of the S-equivalence class is $V/K$, with $K$ the largest submodule vanishing at the vertex $0$. Here $K_i=I^{(i)}/J_i$ with $I^{(i)}=\{a\in M_i:\varphi(a)\in I\ \text{for all}\ \varphi\in M_i^*\}$, so $(V/K)_i=M_i/I^{(i)}$. A $\mathsf Q_8$-invariant bilinear form on $\rho_i$ is symmetric or alternating, and it induces an isomorphism $M_i\cong M_i^*$, $a\mapsto\langle a,-\rangle$, with $\langle a,b\rangle=\pm\langle b,a\rangle$. Under it $I^{(i)}=\{a:\langle M_i,a\rangle\subset I\}$ corresponds to $\Hom_R(M_i,I)=\{b:\langle b,M_i\rangle\subset I\}$, so $(V/K)_i\cong M_i^*/\Hom_R(M_i,I)$ has length $v^0_i(I)$. Lemma~\ref{r33:lem-herbrand} gives $\ell\Ext^1(M_i,I)=2(n\rk M_i-v^0_i)$, and Lemma~\ref{r33:lem-ext} gives $C_\Pi m=2(n\theta-v^0)$ with $\theta=(\rk M_i)=(1,2,1,1)$. Since $C_\Pi=2C^{-1}$ and $C\theta=e_2$ ($\theta$ is the highest root), $m=n\,e_2-Cv^0$. Only the center is adjacent to the affine vertex, so $\mathbf w^s=ne_2-Cv^0$ as well.
\end{proof}

\begin{proposition}[Nakajima's character identity]\label{r33:prop-character}
In the representation ring of $\mathfrak{so}_8$,
\[
 \sum_{n\ge0}q^n\int_{\Hilb^n_0(S)}\ch V_G\,de(G)=\prod_{m\ge1}(1-q^m)^{-5}\sum_{\alpha\in\Lambda_{D_4}}x^\alpha q^{|\alpha|^2/2}.
\]
\end{proposition}
\begin{proof}
Nakajima's fiberwise formula \cite[(1.8)--(1.9)]{Nakajima} writes the generating function of the Euler characteristics of the quiver varieties $\mathfrak M_\zeta(\mathbf v,\Lambda_0)$, with the weights $e^{\Lambda_0-\mathbf v}$, as the sum over the strata of $\mathfrak M_{\zeta^\bullet}$ of the Euler characteristic of the stratum times the character of the standard module $V(\mathbf w^s)$ of the slice; for generic $\zeta$ these quiver varieties are the $\mathsf Q_8$-equivariant Hilbert schemes of $\CC^2$, and the left side is $\prod_m(1-e^{-m\delta})^{-5}\sum_\alpha e^{\Lambda_0+\alpha-|\alpha|^2\delta/2}$, the character of the basic representation of the affine Lie algebra of type $D_4^{(1)}$ times $\prod_m(1-e^{-m\delta})^{-1}$ \cite{Nakajima,GNS}. The strata with $\mathbf v'_0=n$ make up $\Hilb^n(S)$ \cite{CGGS}: a nonempty stratum has $\mathbf w^s\ge0$, hence $v^0=C^{-1}(ne_2-\mathbf w^s)\le n\theta$, so it lies in $\mathfrak M_{\zeta^\bullet}(n\delta,\Lambda_0)$. Restrict to the finite torus and put $e^{-\delta}=q$. By Proposition~\ref{r33:prop-framing} the slice character at $G$ is $\ch V_G$. It is constant on the strata, which are stable under the scaling action, and the fixed points of that action are punctual, so the integrals over $\Hilb^n(S)$ and $\Hilb^n_0(S)$ agree.
\end{proof}

\begin{corollary}\label{r33:cor-reduction}
If \eqref{r33:pointwise} holds at every point of $\Hilb^n_0(S)$ for every $n$, then $\theta^{\mathrm{sh}}_{D_4}=\theta^{\mathrm{Lag}}_{D_4}$.
\end{corollary}
\begin{proof}
Integrate \eqref{r33:pointwise} over $\Hilb^n_0(S)$, pair Proposition~\ref{r33:prop-character} with the Weyl-invariant function $w_{D_4}$, multiply by $\prod_m(1-q^m)^5$ and use Theorem~\ref{thm:r26-D4-period}.
\end{proof}

At $n=1$ the type is $e_2$ and both sides of \eqref{r33:pointwise} are $1$; the center must carry $K$ rather than the adjoint representation, because $\ch K=5+\sum_{\alpha}x^\alpha$ is the coefficient of $q$ in Proposition~\ref{r33:prop-character}. Since $w_{D_4}\equiv1\pmod7$ and every $\dim V_i\equiv1\pmod 7$, \eqref{r33:pointwise} refines Theorem~\ref{thm:r26-D4-modseven}.

\subsection{The block hulls}\label{r33:sec-blocks}
We use the coordinates in which the three branches of the $D_4$ curve are coordinate lines of slopes $\alpha_1=0$, $\alpha_3=1$, $\alpha_4=-1$:
\[
 f_b=z^2-g_b(x,y),\qquad g_b=x^2y-y^3+b_1y^2+b_2x+b_3y+b_4 ,
\]
the semi-universal unfolding of $z^2=y(x-y)(x+y)$, which is linearly equivalent to $S$. The weights are $2,2,3$ for $x,y,z$ and $2,4,4,6$ for $b$. With the basic invariants $e_j=e_j(t_1^2,\dots,t_4^2)$ and $\operatorname{Pf}=t_1t_2t_3t_4$ of $W=W(D_4)$ on $\mathfrak h=\CC^4$ we identify the base with $\mathfrak h/W$ by
\[
 (e_1,e_2,e_3,\operatorname{Pf})=(b_1,-b_3,b_4,b_2/2).
\]
An MCM module of rank $r$ over the family is a matrix $X\in\mathrm{Mat}_{2r}(\CC[[x,y]])$ with $X^2=g_bI$, on which $z$ acts by $X$ \cite{Knorrer,BertinRosay}. All deformation parameters of the graded central factorizations have positive weight, so the relative hulls can be computed weight by weight. The spaces $\Ext^1$ have weights $(1,3)$ for the leaves and $(1,2,2,3)$ for the center. Put
\begin{gather*}
 W_1(b;t,r)=\tfrac17t^7-\tfrac15b_1t^5-\tfrac13b_3t^3+tr^2-b_4t-b_2r,\\
 W_3(b;\gamma,\delta)=-\tfrac12\gamma\delta^2+\tfrac12\delta P_1(\gamma)+U(\gamma),\qquad W_4(b;\gamma,\delta)=W_3(b;\gamma,-\delta)\big|_{b_2\mapsto-b_2},\\
 P_1=\tfrac{b_1^2}4+\tfrac{b_1}2\gamma^2-\tfrac34\gamma^4+b_2+b_3,\\
 U=-\tfrac1{14}\gamma^7+\tfrac{b_1}{10}\gamma^5+\bigl(\tfrac{b_3}6+\tfrac{b_2}4\bigr)\gamma^3+\bigl(\tfrac{b_4}2-\tfrac{b_1b_2}4\bigr)\gamma,\\
 W_2(b;\xi,x,y,z)=\xi f_b(x,y,z)+\xi^3\bigl(x^2-y^2+b_1y+\tfrac23b_3\bigr)-\tfrac15b_1\xi^5+\tfrac17\xi^7 .
\end{gather*}
All four are weighted homogeneous of weight $7=\mathsf h+1$ for the weights of $\Ext^1$, and all are odd: $W_1(b;-t,-r)=-W_1(b;t,r)$, $W_i(b;-\gamma,-\delta)=-W_i(b;\gamma,\delta)$ for $i=3,4$, and $W_2$ is odd in $\xi$.

\begin{theorem}[The block hulls]\label{r33:thm-blocks}
\begin{enumerate}
\item For each leaf $i\in\{1,3,4\}$ the relative hull of $M_i$ over the base is $H_i=\operatorname{Crit}_{\rel}W_i\subset B\times\CC^2$. It is the graph of a polynomial map $(b_1,b_3,u,u')\mapsto(b_2,b_4)$, so it is smooth, and it is finite and flat of degree $8$ over $B$. Over $\tau\in\mathfrak h$ its points are indexed by the weights $\mu$ of $V_i$: the point of $\mu$ has $t=\langle\mu,\tau\rangle$ for $i=1$ and $\gamma=-\langle2\mu,\tau\rangle$ for $i=3,4$, and its critical value is $-\langle\mu,F(\tau)\rangle$, with $F$ the period map \eqref{eq:r26-periodmap}.
\item For the center the relative hull is $H_2=\operatorname{Crit}_{\rel}W_2$, and $H_2=\mathcal S\cup Z_\Phi$ is reduced. Here $\mathcal S=\{\xi=0,\ f_b=0\}$ is the universal surface, on which $W_2=\partial_bW_2=0$, and $Z_\Phi\cong\mathfrak h/W_\theta$ is the union of the root sheets. The sheet of $\theta=e_1+e_2$ is $\tau\mapsto(\pi(\tau);\xi,x,y,z)=(\pi(\tau);-(\tau_1+\tau_2),\tau_3\tau_4,\tau_1^2+\tau_1\tau_2+\tau_2^2,0)$, on which $W_2=\langle\theta,F(\tau)\rangle$; the others are its $W$-translates. Over a general $b$ the part with $\xi\ne0$ consists of $24$ reduced points.
\end{enumerate}
\end{theorem}
\begin{proof}
The relative hulls were computed exactly, weight by weight, from the Kuranishi equations of the graded factorizations: for the leaves $\left(\begin{smallmatrix}0&\ell\\ q&0\end{smallmatrix}\right)$ with $\ell q=g$, $\ell\in\{y,x-y,x+y\}$, and for the center the Koszul factorization. In each case the Kuranishi ideal equals the ideal $(\partial_sW_i)$, with both inclusions certified by explicit multipliers; $W_3$ and $W_4$ are written in the coordinates of Section~\ref{r33:sec-joint}. For (1), the two critical equations solve successively for $b_2$ and $b_4$: $\partial_rW_1=2tr-b_2$ and $\partial_tW_1=t^6-b_1t^4-b_3t^2+r^2-b_4$, while $\partial_\delta W_3=\frac12b_2+{}$(terms free of $b_2,b_4$) and $\partial_\gamma W_3=\frac12b_4+{}$(terms free of $b_4$), and similarly for $W_4$. This gives the graph. The central fiber is $\CC[t,r]/(tr,t^6+r^2)$ for $i=1$, of length $8$; a weighted homogeneous complete intersection with finite central fiber is finite and flat over the base. The critical points and values are polynomial identities in $\tau$, verified exactly.

For (2), with $A=-(2xy+b_2)+2\xi^2x$, $B=-(x^2-3y^2+2b_1y+b_3)+\xi^2(b_1-2y)$ and $C=\partial_\xi W_2$ one has $\partial_zW_2=2\xi z$, $\partial_xW_2=\xi A$ and $\partial_yW_2=\xi B$. The ideal $J=(z,A,B,C)$ is that of the graph of a polynomial map $(\xi,x,y,b_1)\mapsto(z,b_2,b_3,b_4)$, because $A$, $B$, $C$ contain $b_2$, $b_3$, $b_4$ linearly with coefficient $-1$; the sheet pulls $\xi,x,y,b_1$ back to generators of $\CC[\mathfrak h]^{W_\theta}$, so $Z(J)\cong\mathfrak h/W_\theta$. The ideal $P=(\xi,C)=(\xi,f_b)$ is that of $\mathcal S$. Clearly $(\xi z,\xi A,\xi B,C)\subset P\cap J$; conversely $C\in J$ and $\CC[b,\xi,x,y,z]/J$ is a domain in which $\xi\ne0$, so $P\cap J=\xi J+(C)$, which is the ideal of $H_2$. The count of points with $\xi\ne0$ is a weighted B\'ezout count, and their values are distinct.
\end{proof}

For one leaf type and $k$ copies the relative hull is the matrix version: for $M_1^{\oplus k}$ it is $\operatorname{Crit}_{\rel}\tr W_1(\Gamma,\Delta)\subset B\times\mathfrak{gl}_k^2$, with the \emph{matrix lines} $y=\Gamma^2$, $z=\Gamma x+\Delta$. This is the case of one vertex of the joint model below.

\begin{lemma}\label{r33:lem-centre-in-leaf}
The point $p_2=(b,\Gamma,\Delta)=(0,E_{12},0)$ of the two-by-two model of $M_1$ carries the center module $M_2$.
\end{lemma}
\begin{proof}
The factorization $X_{E_{12},0}$ (Section~\ref{r33:sec-joint}) is homogeneous for the generator degrees $(2,1,1,0)$ and has no unit entries, so the module has no free summand. Its $\Ext^1$ has weights $(1,2,2,3)$, of dimension $4$. The rank-two MCM modules of trivial class without free summands are $M_i^{\oplus2}$ and $M_2$, with $\Ext^1$ of dimension $8$ and $4$; this is consistent with the Auslander--Reiten sequence $0\to M_1\to M_2\to M_1\to0$.
\end{proof}

\subsection{The joint matrix-line model}\label{r33:sec-joint}
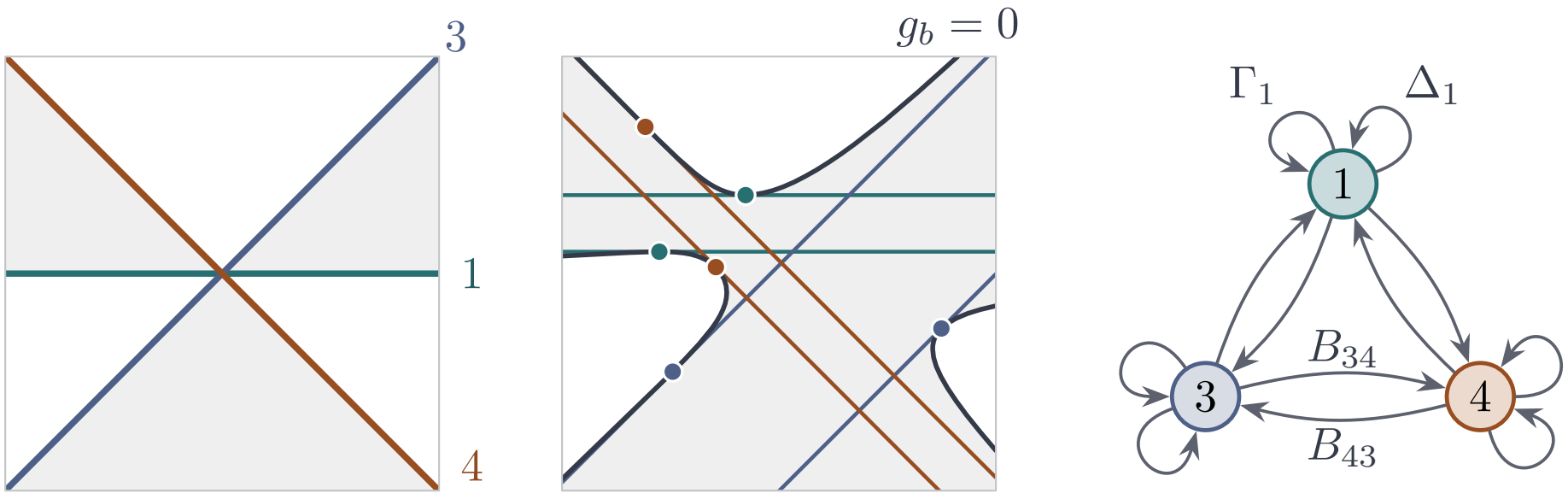
\begin{figure}[!htb]
\centering
\begin{tikzpicture}[x=1.12cm,y=1.12cm,font=\footnotesize,>=Stealth,line cap=round,line join=round,
  bfill/.style={fill=qiInk!8},
  bcurve/.style={draw=qiInk,line width=1.05pt},
  ty1/.style={draw=qiTeal,line width=.85pt},
  ty3/.style={draw=qiBlue,line width=.85pt},
  ty4/.style={draw=qiAmber!90!black,line width=.85pt},
  tdot/.style={draw=white,line width=.6pt}]
 \begin{scope}
  \begin{scope}
   \clip (-1.5,-1.5) rectangle (1.5,1.5);
   \fill[qiInk!8] (0,0) -- (1.5,0) -- (1.5,1.5) -- cycle;
   \fill[qiInk!8] (0,0) -- (-1.5,1.5) -- (-1.5,0) -- cycle;
   \fill[qiInk!8] (0,0) -- (-1.5,-1.5) -- (1.5,-1.5) -- cycle;
   \draw[ty1,line width=1.4pt] (-1.5,0) -- (1.5,0);
   \draw[ty3,line width=1.4pt] (-1.5,-1.5) -- (1.5,1.5);
   \draw[ty4,line width=1.4pt] (-1.5,1.5) -- (1.5,-1.5);
  \end{scope}
  \draw[qiInk!30] (-1.5,-1.5) rectangle (1.5,1.5);
  \node[anchor=west,text=qiTeal!85!black] at (1.52,0) {$1$};
  \node[anchor=south west,text=qiBlue,inner sep=1pt] at (1.5,1.5) {$3$};
  \node[anchor=west,text=qiAmber!85!black] at (1.52,-1.33) {$4$};
  \node[font=\small] at (0,-1.85) {(a) the branches, $b=0$};
 \end{scope}
 \begin{scope}[shift={(3.85,0)}]
  \begin{scope}
   \clip (-1.5,-1.5) rectangle (1.5,1.5);
   \fill[bfill] (-1.500,-1.500) -- (1.500,-1.500) -- (1.500,-1.223) -- (1.391,-1.094) -- (1.299,-0.980) -- (1.225,-0.880) -- (1.166,-0.792) -- (1.120,-0.712) -- (1.088,-0.642) -- (1.069,-0.578) -- (1.063,-0.522) -- (1.064,-0.496) -- (1.069,-0.470) -- (1.077,-0.446) -- (1.088,-0.424) -- (1.103,-0.402) -- (1.121,-0.382) -- (1.142,-0.362) -- (1.168,-0.343) -- (1.228,-0.308) -- (1.304,-0.276) -- (1.395,-0.248) -- (1.500,-0.223) -- (1.500,1.500) -- (1.236,1.500) -- (0.960,1.253) -- (0.728,1.055) -- (0.524,0.895) -- (0.430,0.827) -- (0.344,0.769) -- (0.258,0.715) -- (0.178,0.670) -- (0.102,0.631) -- (0.028,0.599) -- (-0.042,0.574) -- (-0.108,0.557) -- (-0.172,0.546) -- (-0.230,0.542) -- (-0.270,0.544) -- (-0.310,0.549) -- (-0.348,0.559) -- (-0.386,0.571) -- (-0.424,0.588) -- (-0.462,0.609) -- (-0.546,0.666) -- (-0.658,0.759) -- (-0.808,0.900) -- (-1.012,1.103) -- (-1.403,1.500) -- (-1.500,1.500) -- (-1.500,0.121) -- (-1.042,0.145) -- (-0.862,0.151) -- (-0.782,0.151) -- (-0.716,0.148) -- (-0.658,0.142) -- (-0.608,0.133) -- (-0.554,0.117) -- (-0.506,0.096) -- (-0.465,0.070) -- (-0.430,0.038) -- (-0.400,-0.000) -- (-0.378,-0.042) -- (-0.365,-0.086) -- (-0.361,-0.132) -- (-0.364,-0.166) -- (-0.370,-0.200) -- (-0.382,-0.236) -- (-0.397,-0.272) -- (-0.418,-0.310) -- (-0.443,-0.350) -- (-0.512,-0.440) -- (-0.616,-0.556) -- (-0.765,-0.708) -- (-1.500,-1.420) -- (-1.500,-1.500) -- cycle;
   \draw[ty1] (-1.5,0.1511) -- (1.5,0.1511);
   \draw[ty1] (-1.5,0.5422) -- (1.5,0.5422);
   \draw[ty3] (-1.5,-3.0025) -- (1.5,-0.0025);
   \draw[ty3] (-1.5,-1.4434) -- (1.5,1.5566);
   \draw[ty4] (-1.5,1.1087) -- (1.5,-1.8913);
   \draw[ty4] (-1.5,1.5904) -- (1.5,-1.4096);
   \draw[bcurve] (1.500,-1.223) -- (1.391,-1.094) -- (1.299,-0.980) -- (1.225,-0.880) -- (1.166,-0.792) -- (1.120,-0.712) -- (1.088,-0.642) -- (1.069,-0.578) -- (1.063,-0.522) -- (1.064,-0.496) -- (1.069,-0.470) -- (1.077,-0.446) -- (1.088,-0.424) -- (1.103,-0.402) -- (1.121,-0.382) -- (1.142,-0.362) -- (1.168,-0.343) -- (1.228,-0.308) -- (1.304,-0.276) -- (1.395,-0.248) -- (1.500,-0.223);
   \draw[bcurve] (-1.500,0.121) -- (-1.042,0.145) -- (-0.862,0.151) -- (-0.782,0.151) -- (-0.716,0.148) -- (-0.658,0.142) -- (-0.608,0.133) -- (-0.554,0.117) -- (-0.506,0.096) -- (-0.465,0.070) -- (-0.430,0.038) -- (-0.400,-0.000) -- (-0.378,-0.042) -- (-0.365,-0.086) -- (-0.361,-0.132) -- (-0.364,-0.170) -- (-0.372,-0.208) -- (-0.387,-0.248) -- (-0.407,-0.290) -- (-0.433,-0.334) -- (-0.465,-0.380) -- (-0.550,-0.484) -- (-0.652,-0.594) -- (-0.795,-0.738) -- (-1.500,-1.420);
   \draw[bcurve] (1.236,1.500) -- (0.960,1.253) -- (0.728,1.055) -- (0.524,0.895) -- (0.430,0.827) -- (0.344,0.769) -- (0.258,0.715) -- (0.178,0.670) -- (0.102,0.631) -- (0.028,0.599) -- (-0.042,0.574) -- (-0.108,0.557) -- (-0.172,0.546) -- (-0.230,0.542) -- (-0.274,0.544) -- (-0.318,0.551) -- (-0.362,0.563) -- (-0.404,0.579) -- (-0.448,0.601) -- (-0.492,0.627) -- (-0.538,0.660) -- (-0.588,0.699) -- (-0.698,0.795) -- (-0.842,0.933) -- (-1.403,1.500);
   \fill[qiTeal,tdot] (-0.8272,0.1511) circle (2.1pt);
   \fill[qiTeal,tdot] (-0.2306,0.5422) circle (2.1pt);
   \fill[qiBlue,tdot] (1.1232,-0.3794) circle (2.1pt);
   \fill[qiBlue,tdot] (-0.7347,-0.6780) circle (2.1pt);
   \fill[qiAmber!90!black,tdot] (-0.4361,0.0447) circle (2.1pt);
   \fill[qiAmber!90!black,tdot] (-0.9235,1.0139) circle (2.1pt);
  \end{scope}
  \draw[qiInk!30] (-1.5,-1.5) rectangle (1.5,1.5);
  \node[text=qiInk,anchor=south,inner sep=2pt] at (1.236,1.5) {$g_b=0$};
  \node[font=\small] at (0,-1.85) {(b) a smoothing, $b\ne0$};
 \end{scope}
 \begin{scope}[shift={(7.75,0)},vq/.style={circle,minimum size=5.2mm,inner sep=0pt,line width=.9pt},
   qa/.style={->,qiInk!80,line width=.7pt}]
  \node[vq,draw=qiTeal,fill=qiTeal!25] (v1) at (0,0.62) {$1$};
  \node[vq,draw=qiBlue,fill=qiBlue!22] (v3) at (-0.95,-0.85) {$3$};
  \node[vq,draw=qiAmber!90!black,fill=qiAmber!22] (v4) at (0.95,-0.85) {$4$};
  \foreach \p/\q in {v1/v3,v3/v1,v1/v4,v4/v1,v3/v4,v4/v3}
   \draw[qa] (\p) to[bend left=14] (\q);
  \draw[qa] (v1) to[out=105,in=160,min distance=6.5mm] (v1);
  \draw[qa] (v1) to[out=20,in=75,min distance=6.5mm] (v1);
  \draw[qa] (v3) to[out=200,in=255,min distance=6.5mm] (v3);
  \draw[qa] (v3) to[out=125,in=180,min distance=6.5mm] (v3);
  \draw[qa] (v4) to[out=285,in=340,min distance=6.5mm] (v4);
  \draw[qa] (v4) to[out=0,in=55,min distance=6.5mm] (v4);
  \node[text=qiInk] at (-0.62,1.3) {$\Gamma_1$};
  \node[text=qiInk] at (0.62,1.3) {$\Delta_1$};
  \node[text=qiInk] at (0,-0.52) {$B_{34}$};
  \node[text=qiInk] at (0,-1.2) {$B_{43}$};
  \node[font=\small] at (0,-1.85) {(c) the quiver $Q_{D_4}$};
 \end{scope}
\end{tikzpicture}
\caption{The joint matrix-line model. (a) The $D_4$ surface is the double cover of the $(x,y)$-plane branched along the three lines $y=\alpha_ix$, with $\alpha_1=0$, $\alpha_3=1$, $\alpha_4=-1$; its real points lie over the shaded sectors. (b) For $b=(\frac3{10},\frac14,0,\frac1{10})$: a line on $S_b=\{z^2=g_b\}$ projects to a line $y=\alpha x+\beta$ with $\alpha^3=\alpha$, since $\alpha^3-\alpha$ is the coefficient of $x^3$ in $z^2-g_b(x,y)$ along it, and $g_b$ restricts to a square $(\gamma x+\delta)^2$ on it. So the line is parallel to a branch and tangent to the curve $g_b=0$. Over $\CC$ there are four such lines in each direction; over each lie two lines of $S_b$, exchanged by $z\mapsto-z$, which gives the $24$ affine lines of Remark~\ref{r33:rem-geometry}, the representations of dimension one. In this example six of the twelve are real, and each lies in the shaded region $\{g_b\ge0\}$ and touches its boundary once. (c) The quiver of the joint model: a vertex for each branch, loops $\Gamma_i$ and $\Delta_i$ of weights $1$ and $3$, and arrows $B_{ij}$ of weight $2$; the matrix lines are $Y=Ax+B$ and $Z=\Gamma x+\Delta$, and the potential $\mathcal W$ of \eqref{r33:jointW} has weight $7$.}
\label{fig:D4-lines}
\end{figure}

Let $N=M_1^{m_1}\oplus M_3^{m_3}\oplus M_4^{m_4}$ and $k=m_1+m_3+m_4$. We use $k\times k$ matrices with blocks indexed by $i,j\in\{1,3,4\}$, and the \emph{matrix lines}
\[
 Y=Ax+B,\qquad Z=\Gamma x+\Delta,\qquad A=\operatorname{diag}(\alpha_1I_{m_1},\alpha_3I_{m_3},\alpha_4I_{m_4}).
\]
The $x^3$-coefficient of $Z^2-g_b(x,Y)$ is $A^3-A=0$. We impose $[A,\Gamma]=0$, so that $\Gamma=\operatorname{diag}(\Gamma_i)$ is block diagonal; the $x^2$-coefficient, which fixes the diagonal blocks $B_{ii}=\beta_i(\Gamma_i)$ of $B$, with
\[
 \beta_1(\Gamma)=\Gamma^2,\qquad \beta_3(\Gamma)=\beta_4(\Gamma)=\tfrac12(b_1-\Gamma^2);
\]
and the $x$-coefficient of $[Y,Z]$, which fixes $\Delta_{ij}=(\Gamma_iB_{ij}-B_{ij}\Gamma_j)/(\alpha_i-\alpha_j)$ for $i\ne j$. The free coordinates are $\Gamma_i$ (weight $1$), $B_{ij}$ for $i\ne j$ (weight $2$) and $\Delta_i:=\Delta_{ii}$ (weight $3$). They form a representation of the quiver $Q_{D_4}$ with vertices $1,3,4$, loops $\Gamma_i,\Delta_i$ at each vertex and arrows $B_{ij}$ (Figure~\ref{fig:D4-lines}), and their number is $k^2+\sum_im_i^2=\dim\Ext^1_R(N,N)$. Put
\[
 Q_2=x^2-y^2-yY-Y^2+b_1(y+Y)+b_3,\qquad X=\begin{pmatrix}-Z&y-Y\\ Q_2&Z\end{pmatrix}.
\]

\begin{lemma}\label{r33:lem-jointeq}
Let $C_1$ and $C_0$ be the coefficients of $x$ and $x^0$ in $Z^2-g_b(x,Y)$. Then $[B,\Gamma]_{ii}=0$ and $(C_1)_{ij}=0$ for $i\ne j$, identically, and
\[
 X^2-g_bI=\begin{pmatrix}C_1x+C_0&-[B,\Delta]\\ [Z,Q_2]&C_1x+C_0\end{pmatrix},
\]
where $[Z,Q_2]=(y+Y)[B,\Delta]+[B,\Delta]Y-b_1[B,\Delta]$. So $X^2=g_bI$ exactly on the subscheme $Z_m$ of $B\times\CC^{k^2+\sum m_i^2}$ cut out by the entries of $C_1$, $C_0$ and $[B,\Delta]$, the \emph{joint model}. On $Z_m$, $X$ presents the kernel of $R_b^k\to Q$, where $Q=\CC[x]^k$ with $y$ acting by $Y(x)$ and $z$ by $Z(x)$.
\end{lemma}
\begin{proof}
$[B,\Gamma]_{ii}=[\beta_i(\Gamma_i),\Gamma_i]=0$. For $i\ne j$, $(C_1)_{ij}$ equals $(\Gamma_i^2B-B\Gamma_j^2)/(\alpha_i-\alpha_j)+(2\alpha_i+\alpha_j)\beta_iB+(\alpha_i+2\alpha_j)B\beta_j-b_1(\alpha_i+\alpha_j)B$ with $B=B_{ij}$, because the term through the third block has coefficient $\alpha_1+\alpha_3+\alpha_4=0$; this vanishes for the three pairs. The diagonal blocks of $X^2-g_bI$ are $Z^2+(y-Y)Q_2-g_b(x,y)$, and $g_b(x,y)-g_b(x,Y)=(y-Y)Q_2$ whenever $Y$ commutes with the scalars. The off-diagonal blocks are commutators, and $[Y,Z]=[B,\Delta]$. The kernel of $R_b^k\to Q$ is free over $\CC[x,y]$ on the columns of $z-Z$ and $y-Y$, and $z$ acts on it by $X$.
\end{proof}

For one leaf of type $1$ the model is $y=\Gamma_1^2$, $z=\Gamma_1x+\Delta_1$, and $Z_{(k,0,0)}=\operatorname{Crit}_{\rel}\tr W_1(\Gamma_1,\Delta_1)$. For $i\ne j$ put $B=B_{ij}$,
\[
 X_{ij}=\frac{\beta_iB-B\beta_j}{\alpha_j-\alpha_i},\qquad \Xi_{ij}=\Gamma_iX_{ij}-X_{ij}\Gamma_j+\Delta_iB-B\Delta_j,
\]
and define
\begin{equation}\label{r33:jointW}
 \mathcal W=\sum_iW_i(\Gamma_i,\Delta_i)+\sum_{i<j}\frac{\tr(B_{ji}\Xi_{ij})}{\alpha_j-\alpha_i}-\sum_{\text{3-cycles}}\ \sum_i\frac{\tr\bigl(\Gamma_iB_{ii'}B_{i'i''}B_{i''i}\bigr)}{\prod_{j\ne i}(\alpha_i-\alpha_j)},
\end{equation}
with the block potentials of Section~\ref{r33:sec-blocks} in matrix form, the order $1<3<4$, and the last sum over the two cyclic orders $(1,3,4)$, $(1,4,3)$ and the three starting vertices $i$ of each. It is weighted homogeneous of weight $7$, invariant under the block-diagonal group $\prod_i\mathrm{GL}_{m_i}$, and odd under $(\Gamma,\Delta)\mapsto(-\Gamma,-\Delta)$.

\begin{theorem}[The joint potential]\label{r33:thm-jointW}
In the path algebra $\mathcal A$ of $Q_{D_4}$ over $\QQ[b]$, the two-sided ideal generated by the entries of $C_1$, $C_0$ and $[B,\Delta]$ equals the two-sided ideal generated by the cyclic derivatives of $\mathcal W$. Consequently, for every dimension vector $(m_1,m_3,m_4)$, $Z_m=\operatorname{Crit}_{\rel}\tr\mathcal W$ as schemes.
\end{theorem}
\begin{proof}
Both ideals are generated in weights at most $6$, so each inclusion is a finite linear-algebra problem in the paths of fixed weight between fixed vertices; it is solved exactly over $\QQ$ ($21$ equation entries, $12$ cyclic derivatives). Evaluating a two-sided ideal on representations of dimension vector $m$ gives the ideal generated by the entries of its generators, and $\partial\tr\mathcal W/\partial\phi_{ss'}=(\partial_\phi\mathcal W)_{s's}$ for an arrow $\phi$.
\end{proof}

\begin{theorem}[Versality]\label{r33:thm-jointhull}
For every dimension vector, the family $X$ over the germ $(Z_m,0)$ is a relative hull of $N$ over the base.
\end{theorem}
\begin{proof}
By Theorem~\ref{r33:thm-jointW}, $Z_m$ is cut out by the $n=\dim\Ext^1(N,N)$ components of the gradient of $\tr\mathcal W$, which have no linear terms at $0$. So the tangent space of its fiber over $b=0$ is $\CC^n$, and its obstruction space is $\CC^n$. By the standard criterion it suffices that the Kodaira--Spencer map $\CC^n\to\Ext^1(N,N)$ is bijective and that the obstruction map $\CC^n\to\Ext^2(N,N)$ is injective. For a small extension, the obstruction to lifting a point of $Z_m$ is the value $g$ of the gradient, and the curvature $X^2-g_bI$ of a lift is the matrix of Lemma~\ref{r33:lem-jointeq}, built from the values of $C_1$, $C_0$ and $[B,\Delta]$; these depend $\CC$-linearly on $g$ through the constant coefficients of the identities of Theorem~\ref{r33:thm-jointW}.

The two maps can be checked entry by entry. Put $T_0=\CC[[x,y]]$, $\ell_i=y-\alpha_ix$, $q_i=-\prod_{j\ne i}\ell_j$ and $X_i=\left(\begin{smallmatrix}0&\ell_i\\q_i&0\end{smallmatrix}\right)$. On the block from $M_j$ to $M_i$ the two-periodic complex has differentials
\[
 d_0(H)=X_iH-HX_j,\qquad d_1(K)=X_iK+KX_j.
\]
For $i=j$ its cohomology in degrees $1$ and $2$ is $T_0/(\ell_i,q_i)$, represented respectively by $\operatorname{diag}(-a,a)$ and $aI_2$. Since $q_i(x,\alpha_ix)=(1-3\alpha_i^2)x^2$, this quotient has basis $1,x$. For $i\ne j$, with $h$ the third leaf, the two cohomology groups are $T_0/(\ell_i,\ell_j)\cong\CC$, represented respectively by
\[
 \begin{pmatrix}0&1\\\ell_h&0\end{pmatrix},\qquad
 \begin{pmatrix}0&1\\-\ell_h&0\end{pmatrix}.
\]
These quotient descriptions follow by solving the two matrix equations: the diagonal cocycles are boundaries in the distinct-leaf case, while the off-diagonal coefficient is taken modulo $(\ell_i,\ell_j)$; for the same leaf the off-diagonal cocycles are boundaries and the diagonal coefficient is taken modulo $(\ell_i,q_i)$. The derivatives in $\Delta_i,\Gamma_i$ give the same-leaf representatives with $a=1,x$, and the derivative in $B_{ij}$ is the negative of the displayed distinct-leaf representative. Hence the Kodaira--Spencer map is bijective.

The constant coefficients of the identities of Theorem~\ref{r33:thm-jointW} are
\[
 \begin{gathered}
 (C_1)_{ii}=c_i\,\partial_{\Delta_i}\mathcal W,\qquad
 (C_0)_{ii}=c_i\,\partial_{\Gamma_i}\mathcal W,\\
 [B,\Delta]_{ij}=(\alpha_i-\alpha_j)\partial_{B_{ji}}\mathcal W
 \quad(i\ne j),
 \end{gathered}
\]
modulo coefficients vanishing at the origin, where $c_1=1$ and $c_3=c_4=-2$; the off-diagonal $C_0$ and diagonal commutator entries have zero constant coefficients. On a small extension all the nonconstant coefficients annihilate the obstruction ideal. The curvature therefore maps the gradient coordinates to nonzero multiples of the displayed basis of $\Ext^2$, so the obstruction map is injective. The calculation applies to each matrix entry in every dimension vector, and proves the assertion.
\end{proof}

\begin{remark}[Geometry of the potential]\label{r33:rem-geometry}
For one line of each type the coupling of the vertices $i,j$ is $B_{ij}B_{ji}\bigl(z_i(x^*)-z_j(x^*)\bigr)/(\alpha_j-\alpha_i)$, where $z_i=\gamma_ix+\delta_i$ and $x^*$ is the $x$-coordinate of the intersection point of the projections $y=\alpha_ix+\beta_i$ and $y=\alpha_jx+\beta_j$. It vanishes exactly when the two lines meet on the surface. The closure $\bar S_b\subset\PP^3$ is a cubic surface, smooth for $b\notin\Delta$; its $27$ lines are the three lines $\{w=0,\ y=\alpha_ix\}$ at infinity, which meet in the Eckardt point $[0:0:1:0]$, and $24$ affine lines, eight of each type, the one-dimensional representations. Theorem~\ref{r33:thm-standard}(1) below identifies $\tr\mathcal W$ with a residue of the primitive $\int y\,dz$ along the matrix line.
\end{remark}

\subsection{The gluing scheme and the smooth factor}\label{r33:sec-gluing}
Let $G\in\Hilb^n_0(S)$ have MCM type $m$, and let $N$ be the non-free part of its MCM approximation. Let $H_N$ be a relative hull of $N$ over the base, equivariant for the torus that scales the summands, and let $E\colon H_N\to T^*B$ be the gluing obstruction of its versal family: the normalized logarithmic local-to-global boundary of the punctured determinant of Lemma~\ref{oddtrace:picard} and Lemma~\ref{r27:An-picard}. At $D_4$ sections the hull is $\OO_T(l)$, whose class is a multiple of the hyperplane class, so $d\Phi_\beta=0$ and $E$ is the local contribution at the $D_4$ point. Put $\mathfrak M_N=E^{-1}(0)$, the \emph{gluing scheme}. The part of the proof of Theorem~\ref{r27:An-matrix-germ} that compares the moduli germ with the deformations of the MCM approximation uses no special property of type $A$: Ile's smooth comparison \cite[Proposition~5.14]{IleMCM}, the Artinian support theorem, the equivalence of gluing modules with gluing punctured determinants, and $H^1(T,\OO_T)=0$ give
\begin{equation}\label{r33:germ}
 (M,i_*G)\cong(\mathfrak M_N,0)\times(\CC^\rho,0).
\end{equation}

\begin{proposition}\label{r33:prop-rho}
Put $\lambda_M=\sum_im_i\omega_i$. Then $\rho=2n-|\lambda_M|^2$. This is the dimension of the Nakajima stratum of $G$, and it is even.
\end{proposition}
\begin{proof}
As in Lemma~\ref{r27:An-smooth-parity}, the MCM comparison is smooth also over the fixed surface, with the punctured determinant held constant, and its relative dimension is $\rho$. By the adjunction argument of that lemma, with $I_i$ replaced by $R$, its source is the completed local ring of $\Hilb^n(S)$ at $G$, and the fiber over the closed point is smooth of dimension $\rho$. By Artin approximation its points are the ideals near $G$ whose MCM approximation has non-free part isomorphic to $N$, that is, the MCM-type stratum through $G$. By Proposition~\ref{r33:prop-framing} the type determines the stable-summand vector $v^0$, so this stratum is the Nakajima stratum of stable type $v^{\mathrm{st}}=(n;v^0)$. The unframed part of the polystable representation is a sum of simple modules without moduli, so the stratum is isomorphic to the stable locus $\mathfrak M^s_{\zeta^\bullet}(v^{\mathrm{st}},\Lambda_0)$, which is smooth of dimension $2n-(v^{\mathrm{st}},\tilde Cv^{\mathrm{st}})$, with $\tilde C$ the affine Cartan matrix. Now $(v^{\mathrm{st}},\tilde Cv^{\mathrm{st}})=(u,Cu)$ with $u=n\theta-v^0$, and $Cu=ne_2-Cv^0=m$, so $(u,Cu)=m^{\mathsf T}C^{-1}m=|\lambda_M|^2$. The form $(v,\tilde Cv)$ is even.
\end{proof}

\subsection{The gluing obstruction is the base derivative of the potential}\label{r33:sec-picard}
The class group of $R$ is $P/Q\cong(\ZZ/2)^2$; the class of $M_i$ is $\omega_i$ modulo $Q$, which is nonzero for the leaves and zero for the center. We say that a dimension vector $m=(m_1,m_3,m_4)$ has \emph{trivial class} if $m_1\equiv m_3\equiv m_4\pmod2$. Since $N_G$ agrees with $G$ on the punctured germ, the MCM type of an ideal has trivial class, and so has the dimension vector $(m_1+2m_2,m_3,m_4)$ used in Theorem~\ref{r33:thm-chart} below.

Let $U$ be the punctured germ of the surface family at the $D_4$ point, and $U_A$ its base change to an Artinian point of $B$. Let $N_A$ be a flat family of MCM modules of trivial class, and fix an isomorphism $\det N_0|_{U_0}\cong\OO_{U_0}$; two choices differ by a unit of $H^0(U_0,\OO)=R_0$, which lifts. In Lemma~\ref{oddtrace:picard} the reference lift of the hull $\OO_T(l)$ on $T\smallsetminus\{p\}$ may be taken to be the restriction of $\OO(l)$ from the whole family, which is trivial near $p$. So the logarithmic mismatch of that lemma is the class of $\det N_A|_{U_A}$ as a deformation of the trivial line bundle. This class lies in $H^1(U,\fm_A\OO)$, since the map $H^1(U,1+\fm_A\OO)\to\Pic(U_A)$ is injective because the units of $R_0$ lift. Its normalized image under $H^1(U,\OO)\to H^2_p(T,\OO)\to H^2(T,\OO)$, with $H^2(T,\OO)$ identified with the Hodge obstruction bundle and hence with $T^*B$ by \eqref{eq:H20}, is the gluing obstruction $E(N_A)$ of Section~\ref{r33:sec-gluing}, as in Lemmas~\ref{oddtrace:picard} and~\ref{r27:An-picard}. We use three properties, which are immediate from this description: $E$ is compatible with base change, it is additive on direct sums because determinants multiply, and $E(N_A)=0$ when $\det N_A|_{U_A}$ is trivial.

A point of $Z_m$ over $b=0$ is \emph{nilpotent} if all sufficiently long paths of $Q_{D_4}$ act by zero; ``near a nilpotent point'' means at Artinian points with that reduction. The origin and the point $p$ of Theorem~\ref{r33:thm-chart} are nilpotent. Put
\[
 \mathbf m=(\mathbf m_1,\dots,\mathbf m_4)=(y^2,x,y,1)=\partial g_b/\partial b,\qquad \Omega=dx\wedge dy\wedge dz,
\]
and $\omega_0=\Res(\Omega/f_b)=dx\wedge dy/(2z)$.

\emph{Branch charts.} The branches of the central curve are $L_i=\{y=\alpha_ix,\ z=0\}$. Since $\partial_yg_b(x,\alpha_ix)=(1-3\alpha_i^2)x^2\ne0$ for $x\ne0$, the functions $(x,z)$ are coordinates on the surface near $L_i\smallsetminus\{0\}$, and there $y=y_i(x,z)$, the solution of $g_b(x,y)=z^2$ near the branch. It is a power series in $z$ whose coefficients are Laurent series in $x^{-1}$ over $\QQ[b]$, and it is weighted homogeneous of weight $2$; for example $y_1=-b_2/x+(z^2-b_4)/x^2+O(x^{-3})$. In this chart $\omega_0=dx\wedge dz/g_y$. The projection $\pi\colon(x,y,z)\mapsto(x,z)$ of the germ to $(\CC^2,0)$ is finite of degree $3$. Over a thin neighborhood $W_1$ of the punctured axis $\{z=0,\ x\ne0\}$ it is the disjoint union of the three branch charts $U_i$, and with $W_2=\{z\ne0\}$ and $U_{\mathrm{out}}=\pi^{-1}(W_2)$ we obtain Stein covers $\{W_1,W_2\}$ of the punctured plane and $\{U_1,U_3,U_4,U_{\mathrm{out}}\}$ of $U$.

\emph{The transition.} Near a nilpotent point let $Q=A[x]^k$ be the matrix-line module of Lemma~\ref{r33:lem-jointeq}, and let $P_i(x)$ be the spectral projector of $Y(x)=Ax+B$ for the eigenvalues near $\alpha_ix$. Kato's series \cite[II.\S2]{KatoPert} gives
\begin{equation}\label{r33:kato}
 P_i(x)=e_i-\sum_{n\ge1}(-1)^nx^{-n}\!\!\sum_{\nu_1+\dots+\nu_{n+1}=n}\!\!S^{(\nu_1)}BS^{(\nu_2)}B\cdots BS^{(\nu_{n+1})},
\end{equation}
with $e_i$ the vertex idempotent, $S^{(0)}=-e_i$, $S^{(\nu)}=S^\nu$ and $S=\sum_{j\ne i}e_j/(\alpha_j-\alpha_i)$; near a nilpotent point the sum is finite. On $U_{\mathrm{out}}$ the module $Q$ vanishes, and on $U_i$ it is $P_iQ$ with $z$ acting by $Z$. On the model $[Y,Z]=0$ and $Z^2=g_b(x,Y)$, so $P_i$ commutes with $Z$, and
\begin{equation}\label{r33:yrho}
 Y\,P_i=y_i(x,Z)\,P_i ,
\end{equation}
because both sides solve $g_b(x,\cdot)=Z^2$ on $P_iQ$ and commute with $Z$, and their difference is killed by a divided difference of $g_b$, which is $(1-3\alpha_i^2)x^2$ times a unit. Since $\det N=(\det Q)^{-1}$, the punctured determinant has transition $\det_{P_iQ}(z-Z)$ on $U_i\cap U_{\mathrm{out}}$. At a nilpotent point it is $z^{m_i}$, and its logarithm relative to $z^{m_i}$ is the finite sum
\[
 \varphi_i=\tr P_i\log(1-Z/z)=-\sum_{n\ge1}\frac{\tr P_iZ^n}{n\,z^n}.
\]

\begin{proposition}[Residue formula]\label{r33:prop-residue}
Let $\omega_1,\dots,\omega_4$ be the global $2$-forms on $T$ dual to $db_1,\dots,db_4$ under the identification of the Hodge obstruction bundle with $T^*B$, and write their germs as $\omega_j=h_j\,\omega_0$ with $h_j\in\CC[[b,x,y,z]]$. There is a constant $\kappa\ne0$ such that for every dimension vector $m$ of trivial class there are $K^{(m)}_j\in\CC[[b]]$ with
\[
 E_j=\kappa\,\Res_x\Res_z\sum_i\Bigl[\varphi_i\,\frac{h_j}{g_y}\Bigr]_{y=y_i(x,z)}+K^{(m)}_j(b)
\]
near every nilpotent point of $Z_m$. Here $\Res_z$ and $\Res_x$ take the coefficients of $z^{-1}$ and $x^{-1}$.
\end{proposition}
\begin{proof}
At $b=0$ the line bundle with transitions $z^{m_i}$ on $U_i\cap U_{\mathrm{out}}$ is $\OO_U(-\sum_im_iL_i)$, which is trivial because $m$ has trivial class: $2L_i=\operatorname{div}(y-\alpha_ix)$ and $L_1+L_3+L_4=\operatorname{div}(z)$. The same transitions define a deformation of it over the formal base $\widehat B$, independent of the point; let $K^{(m)}(b)$ be the normalized boundary of its class. The class of $\det N_A|_{U_A}$ is the sum of this class and of the cocycle $(\varphi_i)$. By local and global duality \cite{HartshorneRD}, the dual of $H^2_p(T,\OO)\to H^2(T,\OO)$ is the restriction of global $2$-forms to the germ, so the pairing of the boundary of a cocycle $c$ with $\omega_j$ is the local residue of $c\,\omega_j$. Local residues are compatible with the trace of the finite map $\pi$. For the cover $\{W_1,W_2\}$, the local residue of a cocycle $F\,dx\wedge dz$ on $W_1\cap W_2$ is the coefficient of $x^{-1}z^{-1}$, up to a universal constant, and the trace of $\varphi_ih_j\omega_0$ is $\sum_i[\varphi_ih_j/g_y]_{y=y_i}\,dx\wedge dz$. One constant $\kappa$, from the normalization of $E$, serves all branches and all $m$.
\end{proof}

\begin{lemma}[The relative Brieskorn lattice]\label{r33:lem-brieskorn}
For a relative $1$-form $\theta$ in $dx,dy,dz$ put $h_\theta=2z(\partial_x\theta_y-\partial_y\theta_x)+g_y(\partial_x\theta_z-\partial_z\theta_x)-g_x(\partial_y\theta_z-\partial_z\theta_y)$, so that $df_b\wedge d\theta=h_\theta\,\Omega$ and $h_\theta\,\omega_0=d(\theta|_{S_b})$. For every $h\in\CC[[b,x,y,z]]$ there are $C_j\in\CC[[b]]$ and $\theta$ with
\[
 h\,\omega_0=\sum_jC_j(b)\,\mathbf m_j\,\omega_0+h_\theta\,\omega_0\qquad\text{on the surface family.}
\]
\end{lemma}
\begin{proof}
Everything is graded with positive weights ($dx,dy$ of weight $2$, $dz$ of weight $3$), so we may work with polynomials, one weight at a time. Let $\mathcal B=\Omega^3/(f_b\Omega^3+df_b\wedge d\Omega^1)$, a graded $\CC[b]$-module; we must show that the $\mathbf m_j\Omega$ generate it \cite{Brieskorn}. By the graded Nakayama lemma it suffices to do so modulo $b$, for $f_0=z^2-x^2y+y^3$. Let $\mathsf E=\frac16(2x\partial_x+2y\partial_y+3z\partial_z)$, so that $\mathsf Ef_0=f_0$. Contracting $df_0\wedge\Omega=0$ with $\mathsf E$ gives $f_0\Omega=df_0\wedge\iota_{\mathsf E}\Omega$. A homogeneous $2$-form $\eta$ of weight $w>0$ satisfies $\eta=\frac6w(d\iota_{\mathsf E}\eta+\iota_{\mathsf E}d\eta)$ by Cartan's formula, and writing $d\eta=u\,\Omega$ the first identity gives $df_0\wedge\iota_{\mathsf E}d\eta=uf_0\Omega$. Hence $df_0\wedge\Omega^2=f_0\Omega^3+df_0\wedge d\Omega^1$, and $\mathcal B/b\mathcal B=\Omega^3/df_0\wedge\Omega^2$ is the Milnor algebra $\CC[x,y,z]/(xy,\,x^2-3y^2,\,z)$, with basis $1,x,y,y^2$.
\end{proof}

\begin{proposition}[Exact forms]\label{r33:prop-exact}
Let $\theta$ be a $1$-form and write $\theta|_{U_i}=a_i\,dx+c_i\,dz$ in the chart $(x,z)$. Near every nilpotent point of every joint model,
\[
 \Res_x\Res_z\sum_i\Bigl[\varphi_i\,\frac{h_\theta}{g_y}\Bigr]_{y=y_i}=\sum_im_i\,r_i(\theta,b),\qquad r_i(\theta,b)=-\Res_x a_i(x,0).
\]
\end{proposition}
\begin{proof}
On $U_i\cap U_{\mathrm{out}}$ we have $\varphi_i\,d\theta=d(\varphi_i\theta)-d\varphi_i\wedge\theta$, and the iterated residue of an exact form vanishes. So the left side is $-\sum_i\Res_x\Res_z(\partial_x\varphi_i\,c_i-\partial_z\varphi_i\,a_i)$. From $P_i^2=P_i$ we get $P_iP_i'P_i=0$, where $'=\partial_x$, hence $\tr P_i'F=0$ for every $F$ commuting with $P_i$. Therefore $\partial_x\varphi_i=-\tr P_i(z-Z)^{-1}Z'$ and $\partial_z\varphi_i=\tr P_i(z-Z)^{-1}-m_iz^{-1}$. Since $\Res_z(z-Z)^{-1}F(z)=F(Z)$ for $F$ holomorphic in $z$ and $Z$ nilpotent,
\[
 \Res_z(\partial_x\varphi_i\,c_i-\partial_z\varphi_i\,a_i)=-\tr P_i\bigl[Z'c_i(x,Z)+a_i(x,Z)\bigr]+m_i\,a_i(x,0).
\]
Here $a_i=\theta_x+\theta_y\,\partial_xy_i$ and $c_i=\theta_z+\theta_y\,\partial_zy_i$, evaluated at $(x,y_i,z)$. Differentiating \eqref{r33:yrho}, multiplying by $GP_i$ for $G$ commuting with $Y$, $Z$ and $P_i$, and taking traces gives $\tr GP_iY'=\tr GP_i\bigl(\partial_xy_i(x,Z)+\partial_zy_i(x,Z)Z'\bigr)$. With \eqref{r33:yrho} again, $\tr P_i[Z'c_i(x,Z)+a_i(x,Z)]=\tr P_i[\theta_x+\theta_yY'+\theta_zZ'](x,Y,Z)$. Summing over $i$ and using $\sum_iP_i=1$ gives $\tr[\theta_x+\theta_yA+\theta_z\Gamma](x,Y(x),Z(x))$, the pullback of $	heta$ to the matrix line. It is a power series in $x$, because $\theta$ is regular at $p$ and $(Y(0),Z(0))$ is nilpotent, so its residue vanishes.
\end{proof}

\begin{corollary}\label{r33:cor-structure}
Write $h_j=\sum_lC_{jl}(b)\mathbf m_l+h_{\theta_j}$ as in Lemma~\ref{r33:lem-brieskorn}. For every $m$ of trivial class, near every nilpotent point of $Z_m$,
\begin{equation}\label{r33:structure}
 E=\kappa\,C(b)\,e+R^{(m)}(b),
\end{equation}
where $e$ is the \emph{standard pairing}
\[
 e_l=\Res_x\Res_z\sum_i\Bigl[\varphi_i\,\frac{\mathbf m_l}{g_y}\Bigr]_{y=y_i}=-\sum_i\Res_x\tr P_i(x)\,H^i_l(x,Z(x)),
\]
with $H^i_l(x,z)=\int_0^z(\mathbf m_l/g_y)|_{y=y_i(x,w)}\,dw$ and $R^{(m)}_j=\kappa\sum_im_ir_i(\theta_j,b)+K^{(m)}_j$ depends only on $m$ and $b$. The matrix $C(b)$ is invertible.
\end{corollary}
\begin{proof}
The formula combines Proposition~\ref{r33:prop-residue}, Lemma~\ref{r33:lem-brieskorn} and Proposition~\ref{r33:prop-exact}; the second expression for $e_l$ is $\Res_z(z^{-n}F)=[z^{n-1}]F$. By \eqref{eq:H20}, $\omega_j=\iota_{w_j}\Omega_3|_T$, where $w_j$ is the normal variation of the sections along $\partial_{b_j}$ and $\Omega_3$ is the three-form of the threefold, denoted $\Omega$ in \eqref{eq:H20}. The hyperplane family induces a semi-universal unfolding of the $D_4$ point (Proposition~\ref{prop:simultaneous-versality}), so we may choose coordinates on the germ of $X$ at $p$, depending on $b$, in which $T_b=\{f_b=0\}$. In them $\Omega_3=u\,\Omega$ with $u$ a unit, and $df_b(w_j)\equiv-\partial_{b_j}f_b=\mathbf m_j$ modulo $f_b$ and the Jacobian ideal of $f_b$, which absorbs the variation of the coordinates. Since $\iota_w\Omega_3|_{T_b}=u\,df_b(w)\,\omega_0$, we get $h_j\equiv u\,\mathbf m_j$ modulo $f_b$ and that ideal. Modulo $b$, the proof of Lemma~\ref{r33:lem-brieskorn} shows that its decomposition is the decomposition in the Milnor algebra, where the Jacobian ideal vanishes and multiplication by $u(0)$ is invertible. So $C(0)$ is invertible.
\end{proof}

The standard pairing $e$ is explicit and weighted homogeneous: $H^i_l$ has weight $\mathrm{wt}(\mathbf m_l)-1$, $P_i$ has weight $0$, and the residue in $x$ adds $2$. So $e_l$ has weight $7-\mathrm{wt}(b_l)$.

\begin{lemma}[Separation]\label{r33:lem-separation}
On the representations of dimension vector $(1,1,1)$ of $Q_{D_4}$, distinct cyclic words of positive weight at most $7$ have distinct traces. There are $86$ such words.
\end{lemma}
\begin{proof}
At $(1,1,1)$ the trace of a cyclic word is the product of its letters. A word through three vertices has weight at least $6$, so it is $B_{13}B_{34}B_{41}$ or $B_{14}B_{43}B_{31}$, possibly with one $\Gamma$ inserted. A word through exactly two vertices has the form $B_{ij}u_jB_{ji}u_i$ with $\mathrm{wt}(u_i)+\mathrm{wt}(u_j)\le3$, so each $u$ is a power of $\Gamma$ or $\Delta$. A word at one vertex contains at most two letters $\Delta$, and at most one $\Gamma$ if it contains two. In each case the word is determined by its multiset of letters.
\end{proof}

\begin{theorem}[The standard pairing]\label{r33:thm-standard}
For every dimension vector, identically in $b$ and in the coordinates of $Z_m$:
\begin{enumerate}
\item $\displaystyle\tr\mathcal W=\sum_i\Res_x\tr P_i(x)\,\mathcal Y_i(x,Z(x))$, where $\mathcal Y_i(x,z)=\int_0^zy_i(x,w)\,dw$;
\item $e_l=\partial_{b_l}\tr\mathcal W$ for $l=1,\dots,4$.
\end{enumerate}
\end{theorem}
\begin{proof}
The matrices $A$, $B=\sum_i\beta_i(\Gamma_i)+\sum_{i\ne j}B_{ij}$, $\Gamma=\sum_i\Gamma_i$ and $\Delta=\sum_i\Delta_i+\sum_{i\ne j}(\Gamma_iB_{ij}-B_{ij}\Gamma_j)/(\alpha_i-\alpha_j)$ are universal elements of the path algebra $\mathcal A$, and so is $P_i(x)$, by \eqref{r33:kato}, as a Laurent series in $x^{-1}$. The series $y_i$, $\mathcal Y_i$, $H^i_l$ have scalar coefficients in $\QQ[b]$. So the right sides of (1) and (2) are $\tr\mathfrak D$ and $\tr\mathfrak D_l$ for elements $\mathfrak D,\mathfrak D_l\in\mathcal A$ that do not depend on $m$. They are homogeneous of weights $7$ and $7-\mathrm{wt}(b_l)$, so they are finite sums of paths, as is $\mathcal W$. Modulo commutators, $\mathfrak D-\mathcal W$ and $\mathfrak D_l-\partial_{b_l}\mathcal W$ are $\QQ[b]$-combinations of cyclic words of weight at most $7$, and of odd weight, since all $b_i$ have even weight. By Lemma~\ref{r33:lem-separation}, such a combination whose trace vanishes on the representations of dimension vector $(1,1,1)$ lies in the commutator space, and then its trace vanishes on every representation. Both differences are computed at $(1,1,1)$ exactly over $\QQ$, with the series truncated by weight, which is exact for the coefficients extracted; both are zero.
\end{proof}

Part (2) also follows from part (1) by hand: $\partial_{b_l}y_i=-\mathbf m_l/g_y$, so $\partial_{b_l}\mathcal Y_i=-H^i_l$, and the derivatives of the projectors do not contribute, because $P_j(\partial P_i)P_j=0$ for all $j$. Part (1) has a geometric meaning: $y\,dz\wedge dx$ is a primitive of $\Omega$, and for a single line $z=\gamma x+\delta$ on the branch $L_i$ the right side of (1) is the integral of this primitive over the strip of $S_b$ between the line and the curve $\{z=0\}$, above a large circle in $x$. This is the local form of the chain integrals of $\Omega$, which is why the critical values in Theorem~\ref{r33:thm-blocks}(1) are periods. The mixed terms of $\mathcal W$ come from the off-diagonal parts of $P_i$ and of $\Delta$.

\begin{theorem}[The Picard identity]\label{r33:thm-picard}
Let $m$ have trivial class. Near every nilpotent point of $Z_m$, in all Artinian orders,
\[
 E=\kappa\,C(b)\,\partial_b\tr\mathcal W,\qquad C(b)\in\GL_4(\CC[[b]]).
\]
Consequently the gluing scheme of the family over $Z_m$ near a nilpotent point is the critical locus $\Crit\tr\mathcal W$.
\end{theorem}
\begin{proof}
By Corollary~\ref{r33:cor-structure} and Theorem~\ref{r33:thm-standard}(2), $E-\kappa C(b)\partial_b\tr\mathcal W=R^{(m)}(b)$ near every nilpotent point. We show $R^{(m)}=0$.

\emph{Additivity.} Let $m'$, $m''$ have trivial class. Placing representations in complementary blocks embeds $Z_{m'}\times_BZ_{m''}$ in $Z_{m'+m''}$, origin to origin. There the module is the direct sum, so $E$ is additive, and $\tr\mathcal W$ is additive. Hence $R^{(m'+m'')}=R^{(m')}+R^{(m'')}$ on $Z_{m'}\times_BZ_{m''}$; it contains the fiber product of leaf hulls, which is finite and flat over $B$, so $\CC[[b]]$ injects into its functions and the identity holds in $\CC[[b]]$.

\emph{The mirror locus.} Let $i$ be a leaf and $m=2e_i$, so that $Z_m=\Crit_{\rel}\tr W_i(\Gamma_i,\Delta_i)$ on $2\times2$ matrices. Since $W_i$ is odd, its gradient is even, and $(b,\gamma,\delta)\mapsto(b,\operatorname{diag}(\gamma,-\gamma),\operatorname{diag}(\delta,-\delta))$ maps $H_i$ isomorphically onto a closed subscheme $D_i\subset Z_m$ through the origin. On $D_i$, $e=\partial_bW_i(\gamma,\delta)+\partial_bW_i(-\gamma,-\delta)=0$. The function $\beta_i$ is even, so $Y=(\alpha_ix+\beta)I$ with $\beta=\beta_i(\gamma)$, and $Z=\operatorname{diag}(\gamma x+\delta,-\gamma x-\delta)$: the module is $I_\ell\oplus I_{\ell'}$ for the line $\ell$ and its mirror image $\ell'$ under $z\mapsto-z$. Put $h=y-\alpha_ix-\beta$. On $U_i$ the transition is $z^2-(\gamma x+\delta)^2=g_b(x,y_i)-g_b(x,\alpha_ix+\beta)$, which is $h$ times a divided difference of $g_b$, a unit on $U_i$; and $h$ is a unit on $U_{\mathrm{out}}$ and on $U_j$, $j\ne i$. So $\det N_A|_{U_A}\cong\OO_{U_A}(-\operatorname{div}h)$ is trivial, and $E=0$ on $D_i$. Since $D_i\cong H_i$ is finite and flat over $B$, $R^{(2e_i)}=0$.

\emph{Conclusion.} Every $m$ of trivial class is a sum of the vectors $2e_1,2e_3,2e_4$ and possibly $(1,1,1)$, and $2R^{(1,1,1)}=R^{(2,2,2)}=\sum_iR^{(2e_i)}=0$. So $R^{(m)}=0$. Finally $C(b)$ is invertible and $\kappa\ne0$, so on $Z_m=\Crit_{\rel}\tr\mathcal W$ (Theorem~\ref{r33:thm-jointW}) the equation $E=0$ is $\partial_b\tr\mathcal W=0$.
\end{proof}

\begin{remark}[Normalizations]\label{r33:rem-normalization}
The proof does not use the normal-form coordinates of Theorem~\ref{thm:bw-normalform}, the value of $\kappa$, or the germs of the global forms beyond the invertibility of $C(0)$: in any coordinates in which the germ is $z^2=g_b$, the gluing scheme is $\Crit\tr\mathcal W$. The branch constants $R^{(m)}$, which have no analogue in the moment argument of type $A$, are removed by the principal plane sections $\{y=\alpha_ix+\beta\}$, each of which cuts out a line and its mirror image, and by the oddness of the leaf potentials.
\end{remark}

\subsection{Charts and evaluation}\label{r33:sec-eval}
For a function $H$ on $B\times\CC^D$, weighted homogeneous of weight $7$ for positive weights, put $\nu(H)=\nu_{\Crit H}(0)$. Its Milnor fiber at $0$ is $H^{-1}(1)$, so $\nu(H)=(-1)^{4+D}\bigl(1-\chi(H^{-1}(1))\bigr)$ \cite{Behrend27}. For functions $H_0(b,u)$ and $H_1(b,u')$ on spaces over the same base we write $H_0\boxplus H_1$ for $H_0(b,u)+H_1(b,u')$.

\begin{lemma}\label{r33:lem-psi}
Let $\Psi(t_1,t_2,x,z)=(t_1+t_2,\ x,\ t_1^2+t_1t_2+t_2^2,\ z)$, with values $(\xi,x,y,z)$. Then, identically in $b$,
\[
 W_2\bigl(b;\Psi(t_1,t_2,x,z)\bigr)=W_1(b;t_1,\,z+t_2x)+W_1(b;t_2,\,t_1x-z),
\]
and $\Psi$ is the quotient map of the involution $\sigma\colon t_1\leftrightarrow t_2$. Moreover $W_1(b;0,r)=-b_2r$ and
\begin{gather*}
 W_1(t,r_1)+W_1(t,r_2)=2W_1\bigl(t,\tfrac{r_1+r_2}2\bigr)+\tfrac t2(r_1-r_2)^2,\\
 W_1(t,r_1)+W_1(-t,r_2)=(r_1+r_2)\bigl(t(r_1-r_2)-b_2\bigr).
\end{gather*}
\end{lemma}
\begin{proof}
Put $s=t_1+t_2$, $r_1=z+t_2x$ and $r_2=t_1x-z$, so that $r_1+r_2=sx$ and $t_1t_2=s^2-y$. The terms of the right side that contain $r_1,r_2$ are $t_1r_1^2+t_2r_2^2-b_2(r_1+r_2)=s(z^2+t_1t_2x^2)-b_2sx$, which are the terms of $W_2$ containing $x$ or $z$. The remaining terms are power sums of $t_1,t_2$ and match after expressing $t_1^{2k+1}+t_2^{2k+1}$ in $s$ and $y$. Since $\CC[t_1,t_2]^\sigma=\CC[s,s^2-y]$, $\Psi$ is the quotient map. The other identities hold because $W_1(t,r)-tr^2+b_2r$ is odd in $t$.
\end{proof}

\begin{theorem}[Center recursion]\label{r33:thm-recursion}
For every function $H_0(b,u)$, weighted homogeneous of weight $7$ for positive weights,
\[
 \nu(H_0\boxplus W_2)=\nu(H_0)+\tfrac12\,\nu(H_0\boxplus W_1\boxplus W_1)-\tfrac12\,\nu(H_0\boxplus2W_1).
\]
\end{theorem}
\begin{proof}
The four functions live in dimensions $N+4$, $N$, $N+4$ and $N+2$, so the signs $(-1)^{\dim}$ agree, and it suffices to prove the identity for $1-\chi$ of the fibers over $1$. Write $M_H=H^{-1}(1)$; all Euler characteristics are those of complex varieties and are computed by constructible fibrations. Let $M=M_{H_0\boxplus W_2}$ and $\widetilde M=\{H_0+\widetilde G=1\}$, where $\widetilde G(b,t_1,t_2,x,z)$ is the right side of Lemma~\ref{r33:lem-psi}. By that lemma $\widetilde M/\sigma=M$, so $\chi(M)=\frac12\bigl(\chi(\widetilde M)+\chi(\widetilde M^\sigma)\bigr)$.

On $\{t_1+t_2\ne0\}$ the linear map $(x,z)\mapsto(r_1,r_2)$ has determinant $-(t_1+t_2)$, so this part of $\widetilde M$ is isomorphic to $M_{H_0\boxplus W_1\boxplus W_1}\cap\{t_1+t_2\ne0\}$. On $\{t_2=-t_1\}$, $\widetilde G\equiv0$ because $W_1$ is odd, and this part is $M_{H_0}\times\CC^3$. On the antidiagonal of $M_{H_0\boxplus W_1\boxplus W_1}$ the function is $H_0+P(tQ-b_2)$ with $P=r_1+r_2$ and $Q=r_1-r_2$. Where $tQ\ne b_2$ the coordinate $P$ is determined, so this part is isomorphic to $\{(b,u,t,Q):tQ\ne b_2\}$. Its fibers over the points $(b,u)$ are the sets $\{tQ\ne b_2\}\subset\CC^2$, of Euler characteristic $1$ if $b_2\ne0$ and $0$ if $b_2=0$, so it contributes the Euler characteristic of $\{(b,u):b_2\ne0\}$, which is $0$ because $b_2$ ranges over $\CC^*$. Where $tQ=b_2$ we need $H_0=1$ with $P$ free, and $\{tQ=b_2\}$ has Euler characteristic $0$ if $b_2\ne0$ and $1$ if $b_2=0$. Hence
\[
 \chi(\widetilde M)=\chi(M_{H_0\boxplus W_1\boxplus W_1})-\chi(M_{H_0}\cap\{b_2=0\})+\chi(M_{H_0}).
\]
On $\{t_1=t_2=t\}$ the first identity of Lemma~\ref{r33:lem-psi} gives $\widetilde G=2W_1(t,tx)+2tz^2$. For $t\ne0$ put $m=tx$; over a point $(b,u,t,m)$ the fiber is $\{2tz^2=1-H_0-2W_1(t,m)\}$, two points or one, so this part has Euler characteristic $-\chi(M_{H_0\boxplus2W_1}\cap\{t\ne0\})=-\chi(M_{H_0\boxplus2W_1})+\chi(M_{H_0}\cap\{b_2=0\})$, because $2W_1(0,m)=-2b_2m$. For $t=0$, $\widetilde G=0$ and the part is $M_{H_0}\times\CC^2$. Hence $\chi(\widetilde M^\sigma)=-\chi(M_{H_0\boxplus2W_1})+\chi(M_{H_0}\cap\{b_2=0\})+\chi(M_{H_0})$. Adding, $\chi(M)=\chi(M_{H_0})+\frac12\chi(M_{H_0\boxplus W_1\boxplus W_1})-\frac12\chi(M_{H_0\boxplus2W_1})$, and the constants match since $1=1+\frac12-\frac12$.
\end{proof}

\begin{corollary}[Evaluation]\label{r33:cor-evaluation}
Let $H$ be a $\boxplus$-sum, over a common base, of block potentials $W_1,W_3,W_4,W_2$ and of doubled leaf potentials $2W_i$. Then $\nu(H)=\langle w_{D_4},\chi_H\rangle$, where $\chi_H$ is the product of $\ch V_i$ for each $W_i$, of $\psi^2\ch V_i$ for each $2W_i$, and of $\ch K$ for each $W_2$; here $\psi^2$ is the second Adams operation. In particular, with
\[
 H_m=\sum_{i\in\{1,3,4\}}\sum_{j=1}^{m_i}W_i(b;u_{ij})+\sum_{j=1}^{m_2}W_2(b;v_j),
\]
$\nu_{\Crit H_m}(0)=\langle w_{D_4},\ch V_m\rangle$ for every MCM type $m$.
\end{corollary}
\begin{proof}
Without center blocks the relative critical scheme is the fiber product over $B$ of leaf hulls, which by Theorem~\ref{r33:thm-blocks}(1) is a finite flat complete intersection; doubling a leaf potential does not change its relative critical scheme. Over $\tau\in\mathfrak h$ in general position its points are the tuples of weights $(\mu_j)$, and since $\partial_bW_i=d_b(\text{critical value})=-d_b\langle\mu,F\rangle$ on the reduced leaf hulls over general points, its covector is $-\sum_jc_j\,d\langle\mu_j,F\rangle$ with $c_j\in\{1,2\}$. So the Lagrangian cycle of $H$ is the sum of the standard Lagrangians of the vectors $-\sum_jc_j\mu_j$, counted with their multiplicities in $\chi_H$; finite flatness determines it from these general points. Lemma~\ref{r27:analytic-generating-family} applies, and as in the proof of Corollary~\ref{r27:An-module-character} it gives $\nu(H)=\langle w_{D_4},\chi_H\rangle$, since $w_{D_4}$ is the local index per vector (Theorem~\ref{thm:r26-D4-period}) and $-1\in W$. Center blocks are removed one at a time by Theorem~\ref{r33:thm-recursion}, using $\ch K=\frac12\bigl((\ch V_1)^2-\psi^2\ch V_1\bigr)+1$, that is $K=\Lambda^2V_1\oplus\CC$.
\end{proof}

\begin{lemma}[The center block]\label{r33:lem-centre-compare}
Let $p_2=(E_{12},0)\in\gl_2^2$ and let $H_0(b,u)$ be a holomorphic germ on $B\times\CC^D$ at $(0,u_0)$. Then
\[
 \bigl(\Crit(H_0\boxplus\tr W_1(\Gamma,\Delta)),(0,u_0,p_2)\bigr)\cong\bigl(\Crit(H_0\boxplus W_2),(0,u_0,0)\bigr)\times(\CC^2,0).
\]
\end{lemma}
\begin{proof}
Near $E_{12}$ the matrices $\Gamma$ are cyclic. A local slice to conjugation is
\[
 \Gamma=\begin{pmatrix}s&1\\d&s\end{pmatrix},\qquad
 \Delta=\begin{pmatrix}r+v&t\\c&r-v\end{pmatrix}.
\]
Indeed, the tangent of the slice, spanned by $I$ and $E_{21}$, complements the tangent of the conjugacy orbit of $E_{12}$. The inverse function theorem therefore gives two smooth conjugacy coordinates, and simultaneous conjugation leaves $\tr W_1$ unchanged. On the slice set
\[
 \begin{gathered}
 \xi=2s,\qquad x=-t,\qquad y=3s^2+d,\qquad z=v,\\
 R=r+st,\qquad C=c-b_2-(2s^2-d)t+sR.
 \end{gathered}
\]
This is an invertible polynomial change of coordinates over $B$. Direct expansion gives the identity
\[
 \tr W_1(b;\Gamma,\Delta)=W_2(b;\xi,x,y,z)+2RC.
\]
The function $H_0(b,u)$ is unaffected by these changes. The critical equations in $R,C$ set both variables to zero, and the two conjugacy coordinates remain free. This proves the asserted isomorphism, including the scheme structures.
\end{proof}

\begin{theorem}[Critical charts]\label{r33:thm-chart}
Let $G\in\Hilb^n_0(S)$ have MCM type $m$, and let $i_*G$ be the corresponding sheaf on a section $T\in\Delta_{D_4}$ with hull $\OO_T$. Then $\nu_M(i_*G)=\nu_{\Crit H_m}(0)$.
\end{theorem}
\begin{proof}
Put $m'=(m_1+2m_2,m_3,m_4)$, which has trivial class, and let $p\in Z_{m'}$ be the point over $b=0$ with $\Gamma_1=E_{12}^{\oplus m_2}\oplus0_{m_1}$ and all other coordinates zero; it is nilpotent. On the locus $\{B_{ij}=0\}$ the joint model is the product over $B$ of the one-vertex models, so by Lemma~\ref{r33:lem-centre-in-leaf} the module at $p$ is $N=M_2^{m_2}\oplus M_1^{m_1}\oplus M_3^{m_3}\oplus M_4^{m_4}$, the non-free part of $N_G$. By Theorem~\ref{r33:thm-jointhull}, the openness of versality \cite{Bingener,Flenner} and the weighted $\CC^*$-action, whose orbit through $p$ accumulates at $0$, the family over $Z_{m'}$ is versal at $p$. Here the positive relative Ext sheaves are supported on the relative singular locus, which is finite over $Z_{m'}$, so the extension and obstruction functors satisfy the coherence and generic base-change hypotheses of openness. Thus $(Z_{m'},p)\cong(H_N,0)\times(\CC^a,0)$ compatibly with the families, and by Theorem~\ref{r33:thm-picard} and \cite{Artin}
\[
 (\Crit\tr\mathcal W,p)\cong(\mathfrak M_N,0)\times(\CC^a,0).
\]
By \eqref{r33:germ} and Proposition~\ref{r33:prop-rho}, $\nu_M(i_*G)=\nu_{\mathfrak M_N}(0)=(-1)^a\nu_{\Crit\tr\mathcal W}(p)$.

The torus $\mathbb T=(\CC^*)^{m_1+m_2+m_3+m_4}$ of scalars on the summands of $N$ acts on the joint model by conjugation, fixes $p$ and preserves $\mathcal W$. Its fixed locus consists of the representations that are block diagonal for the summands, and there $\tr\mathcal W$ restricts to
\[
 H'=\sum_{j=1}^{m_2}\tr W_1(\Gamma^{(j)},\Delta^{(j)})+\sum_{i\in\{1,3,4\}}\sum_{j=1}^{m_i}W_i(u_{ij}),
\]
with $2\times2$ blocks $(\Gamma^{(j)},\Delta^{(j)})$ near $E_{12}$. The coordinates of nonzero weight come in pairs of opposite weights, the $(s,s')$- and $(s',s)$-entries for distinct summands $s,s'$, and the Hessian of $\tr\mathcal W$ at $p$ is $\mathbb T$-invariant; so the moving part of $T_p\Crit\tr\mathcal W$ has even dimension, and Lemma~\ref{lem:loc}, applied to a general one-parameter subgroup of $\mathbb T$, gives $\nu_{\Crit\tr\mathcal W}(p)=\nu_{\Crit H'}(p)$. Lemma~\ref{r33:lem-centre-compare}, applied to each center block, gives $(\Crit H',p)\cong(\Crit H_m,0)\times(\CC^{2m_2},0)$, so $\nu_{\Crit H'}(p)=\nu_{\Crit H_m}(0)$ by Lemma~\ref{lem:product}.

It remains to see that $a$ is even. It is the dimension of the kernel of the Hessian at $p$ of $\tr\mathcal W(0,\cdot)$ on $\CC^{n'}$, $n'=k'^2+\sum_im_i'^2$, minus $\dim\Ext^1(N,N)=m^{\mathsf T}C_\Pi m$. Both $n'$ and $m^{\mathsf T}C_\Pi m$ are even, since $C_\Pi$ has even diagonal. The rank of the Hessian is even on the moving part, by invariance, and on the fixed part it is the sum of the ranks at the blocks, $2$ at each center block and $0$ at each line. So $a$ is even.
\end{proof}

\begin{proof}[Proof of Theorem~\ref{r33:D4-main}]
Both sides of \eqref{r33:pointwise} depend only on the germ $(S,G)$. Let $X$ be a quintic as in Theorem~\ref{thm:bw-status}, let $T\in\Delta_{D_4}$, and let $p\in T$ be its point of type $D_4$. Such sections exist. By Proposition~\ref{prop:simultaneous-versality} the singular points of corank two of the tangent hyperplane sections are of type $D_4$, and they are the points at which the second fundamental form of $X$ has rank at most one. These points form the degeneracy locus of the second fundamental form, a symmetric map $T_X\to\Omega_X\otimes\OO_X(5)$, of expected codimension three. Its degeneracy class is supported on this locus, and by the formula of Harris and Tu \cite{HarrisTu} it is $4(c_1c_2-c_3)$ of $\Omega_X\otimes\OO_X(5)^{1/2}$, which is $2700$ times the class of a point. (With this normalization, the locus of rank at most one of the universal symmetric $3\times3$ matrix over $\PP^5$ is the Veronese surface, of degree $4$.) In particular the locus is not empty. Every $D_4$ hypersurface germ in a smooth threefold germ is isomorphic to $S\subset\CC^3$, so $G$ defines a subscheme $Z\subset T$ of length $n$ supported at $p$. By Corollary~\ref{cor:incidence-iso}, $\nu_M(i_*I_{Z/T})=(-1)^{4-n}\nu_{\Hilb^n(X)}(Z)=(-1)^n\nu_{\Hilb^n(\CC^3)}(G)$. By Theorem~\ref{r33:thm-chart} and Corollary~\ref{r33:cor-evaluation} it equals $\langle w_{D_4},\ch V_G\rangle$. This proves \eqref{r33:pointwise}, and Corollary~\ref{r33:cor-reduction} gives $\theta^{\mathrm{sh}}_{D_4}=\theta^{\mathrm{Lag}}_{D_4}$.
\end{proof}

\begin{corollary}[The period identity]\label{r33:cor-period}
The period identity $\eta^{55}h^{\mathrm{DT}}_1=\NN_X$ holds, and $h^{\mathrm{DT}}_1=Z^{\mathrm{GSY}}$: the Gaiotto--Strominger--Yin prediction holds for the quintic threefold.
\end{corollary}
\begin{proof}
Theorem~\ref{thm:bw-status} and Theorem~\ref{r33:D4-main}. As in the proof of Theorem~\ref{thm:bw-status}, it suffices to treat a very general quintic, because $h^{\mathrm{DT}}_1$ is invariant under deformations \cite{JS}, and $\NN_X=\eta^{55}Z^{\mathrm{GSY}}$ by Theorem~\ref{thm:periodseries}.
\end{proof}

\begin{table}[ht]
\centering\small
\begin{tabular}{@{}lccccr@{}}
\toprule
point $G$ & $n$ & type $m$ & $\rho$ & torus-fixed & value\\ \midrule
$\fm$ & $1$ & $(0,1,0,0)$ & $0$ & yes & $1$\\
$R_{\ge3}$ & $3$ & $(1,0,1,1)$ & $0$ & yes & $1$\\
$R_{\ge4}=\fm^2$ & $4$ & $(0,2,0,0)$ & $0$ & yes & $1$\\
$R_{\ge5}$ & $7$ & $(1,1,1,1)$ & $0$ & yes & $1$\\
$R_{\ge6}$ & $9$ & $(0,3,0,0)$ & $0$ & yes & $1$\\
$R_{\ge7}$ & $13$ & $(1,2,1,1)$ & $0$ & -- & $8$\\
$R_{\ge8}$ & $16$ & $(0,4,0,0)$ & $0$ & -- & $29$\\
$R_{\ge9}$ & $21$ & $(1,3,1,1)$ & $0$ & -- & $2689$\\
$R_{\ge10}$ & $25$ & $(0,5,0,0)$ & $0$ & -- & $6056$\\
of type $(8,0,0,0)$ & $\ge32$ & $(8,0,0,0)$ & $2n-64$ & -- & $3473$\\ \bottomrule
\end{tabular}
\caption{Test points in $z^2=x^3+y^3$, with their MCM types $m=(m_1,m_2,m_3,m_4)$ and the values $\langle w_{D_4},\ch V_G\rangle$; $R_{\ge k}$ is the ideal of the elements of weight at least $k$ for the weights $(2,2,3)$, and $\rho=2n-|\lambda_M|^2$. By Theorem~\ref{r33:D4-main} the value is $(-1)^n\nu_{\Hilb^n(\CC^3)}(G)$. For the torus-fixed points it is $1$ by Behrend and Fantechi \cite{BF08}.}\label{r33:tab-points}
\end{table}

\begin{table}[ht]
\centering\small
\begin{tabular}{@{}lr@{\qquad}lr@{\qquad}lr@{}}
\toprule
type & value & type & value & type & value\\ \midrule
$(5,0,1,1)$, $(3,0,3,1)$ & $113$ & $(6,0,2,0)$ & $3564$ & $(6,1,0,0)$ & $1107$\\
$(3,1,1,1)$ & $29$ & $(4,0,4,0)$, $(4,0,2,2)$ & $3585$ & $(4,2,0,0)$ & $337$\\
$(1,2,1,1)$ & $8$ & $(4,1,2,0)$, $(2,1,2,2)$ & $1121$ & $(2,3,0,0)$ & $99$\\
$(2,2,2,0)$ & $337$ & $(8,0,0,0)$ & $3473$ & $(0,4,0,0)$ & $29$\\ \bottomrule
\end{tabular}
\caption{The values $\langle w_{D_4},\ch V_m\rangle$ for all MCM types of weighted length $m_1+m_3+m_4+2m_2\le8$ at which the value is not $1$, up to triality, with $m=(m_1,m_2,m_3,m_4)$. By Theorem~\ref{r33:D4-main} they are the values of $(-1)^n\nu_{\Hilb^n(\CC^3)}$ on the corresponding strata.}\label{r33:tab-values}
\end{table}

\begin{remark}[Consistency]\label{r33:rem-consistency}
At the torus-fixed points of Table~\ref{r33:tab-points}, and at all thirteen MCM types up to triality realized by monomial ideals of colength at most $12$ in the three monomial normal forms of the $D_4$ surface, the normalized value $1$ of Behrend and Fantechi agrees with Theorem~\ref{r33:D4-main}; every type whose value differs from $1$ avoids the torus-fixed points. A finite check shows that among the types of trivial class with $|\lambda_M|^2\le26$ only $(1,2,1,1)$, the type of $R_{\ge7}$, has a value different from $1$. Since $\rho=2n-|\lambda_M|^2\ge0$, all points of length $n\le12$ have value $1$, so $D_n=E_n$ there, and in length $13$ only this type contributes; Theorem~\ref{r33:D4-main} then gives $D_{13}=E_{13}+7=642$, the value required by Proposition~\ref{prop:compare}, so that this zero-dimensional stratum has Euler characteristic $1$.
\end{remark}

\begin{remark}[Computations]\label{r33:rem-computations}
The following steps are exact finite computations over $\QQ$; Appendix~\ref{app:code} describes them. Ranks modulo a prime occur only in the independent checks listed at the end of this remark and in Appendix~\ref{app:code}. (a) The block hulls and their potentials, with both inclusions of ideals certified by explicit multipliers, and the critical points and values of Theorem~\ref{r33:thm-blocks}. (b) The two ideal inclusions in the path algebra in Theorem~\ref{r33:thm-jointW} ($21$ equation entries, $12$ cyclic derivatives). (c) The constant coefficients in the obstruction maps of Theorem~\ref{r33:thm-jointhull}; the Ext groups and the Kodaira--Spencer maps are computed entry by entry in its proof. (d) Lemma~\ref{r33:lem-centre-in-leaf}: the weights of $\Ext^1$ at $p_2$. (e) Lemma~\ref{r33:lem-separation} and the two identities of Theorem~\ref{r33:thm-standard} at the dimension vector $(1,1,1)$. (f) The polynomial identities of Lemmas~\ref{r33:lem-psi} and~\ref{r33:lem-centre-compare}. Everything else is proved by hand. Independent checks, not used in the proofs, verify Theorem~\ref{r33:thm-standard} identically on $17$ further dimension vectors up to $(3,2,1)$ and $(2,2,2)$, Proposition~\ref{r33:prop-exact} and Corollary~\ref{r33:cor-structure} for random forms on eight models, the freeness of the Brieskorn lattice in weights up to $16$, the series \eqref{r33:kato} numerically, the parity of $\rho$ on $23$ ideals, Proposition~\ref{r33:prop-character} for $n\le3$, and the values of Tables~\ref{r33:tab-points} and~\ref{r33:tab-values}.
\end{remark}

\section{Summary and further questions}\label{sec:open}
The proof of Corollary~\ref{r33:cor-period} combines the following results. Theorem~\ref{thm:periodseries} determines the period series, $\NN_X=\eta^{55}Z^{\mathrm{GSY}}$. Theorem~\ref{thm:bw-reduction} writes $\eta^{55}h^{\mathrm{DT}}_1-\NN_X$ as the Euler integral over the discriminant of $\delta=f^{\mathrm{sh}}-f^{\mathrm{per}}$, and $\delta$ vanishes at every section at which \eqref{eq:bwmc} holds for every hull (Proposition~\ref{prop:bw-equivalent}). Theorem~\ref{r27:all-A-hulls} proves \eqref{eq:bwmc} for every hull and every length at all sections whose singular points have type $A$, including non-free hulls and singular or non-versal Hodge loci; at nodes Theorem~\ref{r27:all-nodal-hulls} gives the same result with an explicit matrix weight. For a very general quintic the remaining sections form the finite set $\Delta_{D_4}$, and they carry only the hulls $\OO_T(l)$ (Corollary~\ref{cor:generic-strata}). There \eqref{eq:bwmc} is the identity $\theta^{\mathrm{sh}}_{D_4}=\theta^{\mathrm{Lag}}_{D_4}$, where $\theta^{\mathrm{sh}}_{D_4}$ is the Behrend-weighted punctual Hilbert series by Corollary~\ref{cor:incidence-iso}, and Theorem~\ref{r33:D4-main} proves it. Deformation invariance passes from a very general quintic to every smooth quintic. The proof uses none of the Hypotheses~\ref{hyp:D}, \ref{hyp:S}, \ref{hyp:Sprime} and~\ref{hyp:Iprime} (Remark~\ref{rem:bw-removed}), and the computer enters only through the exact computations described in Appendix~\ref{app:code}.

The local proofs at the two kinds of points differ. At points of type $A$ the Calabi--Yau torus $\CC^*_0$ of the singularity and the shifted-color character identity reduce the weighted count to monomial modules. At points of type $D_4$ the singularity has no analogous Calabi--Yau torus, and the proof uses the matrix-line models of Section~\ref{sec:D4}, whose gluing scheme is a critical locus by a residue computation along the three branches.

The following questions are not needed for the prediction.
\begin{enumerate}
\item \emph{Other simple singularities.} On other Calabi--Yau threefolds the sections may have points of type $D_n$, $n\ge5$, or $E_6$, $E_7$, $E_8$. Proposition~\ref{r33:prop-framing} and Nakajima's character identity hold for every type, but the matrix-line models of Section~\ref{sec:D4} use that the branches of the $D_4$ curve are three lines. The corresponding local models, the identities $\theta^{\mathrm{sh}}_Y=\theta^{\mathrm{Lag}}_Y$, and Conjecture~\ref{conj:bw-uniform} for these types are open.
\item \emph{Hypothesis~\ref{hyp:D}.} The formula of Theorem~\ref{introthm:K} in terms of Euler obstructions and $j$-multiplicities rests on Hypothesis~\ref{hyp:D}, which is proved only in part (Proposition~\ref{prop:Dproved}). The proof of the period identity uses the Lagrangian local indices of Theorems~\ref{thm:bw-AN-indices} and~\ref{thm:r26-D4-period} instead.
\item \emph{Special quintics.} For a quintic that is not very general, the $D_4$ sections may carry reflexive hulls other than the $\OO_T(l)$. The correspondence for such hulls at $D_4$ points is open; by deformation invariance it is not needed.
\item \emph{A conceptual form of the $D_4$ computations.} Some steps of Section~\ref{sec:D4} are exact finite computations (Remark~\ref{r33:rem-computations}). A conceptual proof of Theorem~\ref{r33:thm-jointW}, for instance from the curves on the cubic surfaces $\bar S_b$ (Remark~\ref{r33:rem-geometry}), would be desirable.
\item \emph{Higher D4 charge.} In the classes $rH$ with $r\ge2$ strictly semistable sheaves occur and the predicted series are mock modular. Part~II, Sections~6.5--6.8, computes a range of coefficients there by wall crossing.
\end{enumerate}

\appendix
\section{Computations and certificates}\label{app:code}
The computations used in this article were carried out with programs written in Python~3. Unless stated otherwise they use exact rational arithmetic. Ranks modulo a prime and floating-point evaluations occur only in consistency checks, and they are identified as such below. The Python code is available from the author upon request.

On the path to Corollary~\ref{r33:cor-period} the computer enters only through exact finite computations: the polynomial identities and the finite flat combinatorics in the proof of Theorem~\ref{thm:r26-D4-period}, the finite linear algebra of Part~II, Theorem~15.3, which gives the coefficients used in Theorem~\ref{thm:periodseries}, and the computations listed in Remark~\ref{r33:rem-computations}. All of them were repeated, and the first two were also recomputed by programs written independently of those with which they were first found.

\subsection*{Independent checks}
Further exact checks were written independently of all other computations. Two of them work in the universal path algebra of $Q_{D_4}$ over $\QQ[b]$, so their conclusions apply to every dimension vector. The first verifies Lemma~\ref{r33:lem-jointeq}, both inclusions of two-sided ideals in Theorem~\ref{r33:thm-jointW} and the constant coefficients in the proof of Theorem~\ref{r33:thm-jointhull}. The second verifies that Kato's series \eqref{r33:kato} gives complementary idempotents commuting with $Y(x)$, and both identities of Theorem~\ref{r33:thm-standard} modulo commutators, so without Lemma~\ref{r33:lem-separation}, which is checked separately. A third computes the Ext groups of the leaf factorizations degree by degree and checks their representatives, the Kodaira--Spencer and obstruction maps in the proof of Theorem~\ref{r33:thm-jointhull}, the weights of $\Ext^1$ in Lemma~\ref{r33:lem-centre-in-leaf} and the identity of Lemma~\ref{r33:lem-centre-compare}. At a node, an enumeration of the even- and odd-cornered Young diagrams checks Lemma~\ref{lem:AR}, both identities of Proposition~\ref{prop:refined-node} in every length $k\le16$, the census of Proposition~\ref{prop:node-sixteen} and the point $B_3$. The same census is also extracted from the right side of Proposition~\ref{prop:refined-node} alone, and the closed forms of Theorems~\ref{conj:node} and~\ref{conj:oddnode} are checked through $q^{40}$, together with their differences from the topological series.

The following statements were also recomputed independently, with exact rational arithmetic.
\begin{itemize}[leftmargin=0.6cm,itemsep=1pt]
\item The polynomial identities in the proof of Theorem~\ref{thm:r26-D4-period}: the divisibility of $F_1-F_2$ by $(t_1-t_2)^3$, the $W$-equivariance of $F$, the Jacobian $\det dF=-\frac{16}{15}\Delta^2$, the restricted Jacobians of Lemma~\ref{lem:r26-finite} with the invariance of each flat, and $P_t(it_k)=iF_k(t)$.
\item The $72$ flats of the reflection arrangement of $D_4$, their types and M\"obius values, Solomon's signed fixed-space character over all $192$ elements of $W(D_4)$, the local index $w_{D_4}$, the closed formula \eqref{eq:r26-D4-closed}, and the rows of Table~\ref{tab:theta} through $q^{20}$.
\item Corollary~\ref{r27:shifted-colour-theta} in every class $i$, for $N=2,3,4,5,6$ through $q^{10},q^9,q^8,q^7,q^6$, with the diagram convention of Section~\ref{sec:colouredAN}; with the transposed convention the identity fails.
\item The relative critical equations $q\mid p_\lambda$ of Corollary~\ref{r27:An-module-character}, the coefficients $E_m$ and $E_0$ in the proof of Lemma~\ref{r27:An-picard}, and the identity $P_j([r<j]-j/N)=-\omega_i$ of Lemma~\ref{r27:shifted-colour-character}.
\item Part~II, Theorem~15.3, from the basis $\eta^{-70}(A\theta+B\nabla\theta+C\nabla^2\theta)$: the nine coordinates, the formulas (15.1) and (15.2), the vector $F^{\mathrm{DT}}$, its agreement with the expansions of \cite{AGMP} through $q^4$, and the values in Corollary~\ref{cor:periodseries}.
\item Proposition~\ref{prop:q2global}, by residual intersection on $\operatorname{Bl}_\Delta(X\times X)$, and $\int_Xc_3(E)=-1075$.
\item The tangent dimension $78$ in Proposition~\ref{prop:node-sixteen}.
\item A second direct enumeration of the torus-fixed points at a node through length $16$, without generating functions. It confirms Proposition~\ref{prop:refined-node} in every length $k\le16$, the census $22+270t+525t^2+102t^3+t^4$ and the value $D^{(2)}_{16}=590$ of Proposition~\ref{prop:node-sixteen}, and the weights of Corollary~\ref{cor:allnu}.
\item The identity $\tr W_1(b;\Gamma,\Delta)=W_2(b;\xi,x,y,z)+2RC$ in the proof of Lemma~\ref{r33:lem-centre-compare}, by exact expansion.
\end{itemize}

\subsection*{The node}
Theorem~\ref{thm:node} and Table~\ref{tab:node} rest on the exact computations of fixed points, bigraded tangent spaces and residuals listed under \emph{Fixed points, tangent spaces and residuals} below. Their statements on the residuals and the Behrend values also follow from Theorem~\ref{thm:fermat}, Corollary~\ref{cor:allnu} and Theorem~\ref{thm:all-triangular-core-residuals}, which are proved without the computer. In Proposition~\ref{prop:node-sixteen} the numbers of fixed points with given $\kappa(S)$ follow from Proposition~\ref{prop:refined-node}, and they are also checked by the enumeration of types below; the tangent dimension $78$ is computed directly.

The proofs of Section~\ref{sec:allresiduals} do not use the computer. The following computations check them independently.
\begin{itemize}[leftmargin=0.6cm,itemsep=1pt]
\item Theorem~\ref{thm:fermat}, including the dimensions of $W_p$ and the ranks of the forms: exactly at every fixed point of length at most $14$ (even) and $13$ (odd), and modulo $2^{61}-1$ at all $293\,960$ even fixed points of lengths $1$ to $32$ and all $190\,480$ odd fixed points of lengths $0$ to $30$.
\item The odd system reproduces Table~\ref{tab:odd}. The number of essential variables is $2\kappa(S)-1$ for $\kappa(S)\ge2$ and $0$ otherwise at every even fixed point of length at most $22$. The distribution of types through length $36$ is that of Remark~\ref{rem:types}, including the first point of charge six at length $36$.
\item A direct enumeration of all fixed points in both sectors, weighted by Corollary~\ref{cor:allnu}, reproduces Theorems~\ref{conj:node} and~\ref{conj:oddnode} through $q^{40}$.
\end{itemize}

\subsection*{Section~\ref{sec:q2}}
The following computations are exact.
\begin{itemize}[leftmargin=0.6cm,itemsep=1pt]
\item For each of the $6$, $30$ and $24$ norm-four vectors of $A_3$, $A_4$ and $D_4$, the equality of $J_v$ with the ideal of $U_v$ (Lemma~\ref{lem:normfourideals}), with two choices of basic invariants for $D_4$.
\item The complex links of Lemmas~\ref{lem:swallowtail} and~\ref{lem:S2A4}, the value $\operatorname{Eu}_{\Delta_{A_4}}(0)=4$, and Proposition~\ref{prop:EuS2} for all twelve multitypes.
\item Proposition~\ref{prop:q2global}, the degree $1500$ of the $A_3$ curve in two ways, and $\int_Xc_3(E)=-1075$.
\item As a test of the method, the same computation for surfaces in $\PP^3$, which reproduces the classical degrees of the binodal and tacnodal loci of the dual surface and the cubic-surface Euler-obstruction count $54$.
\item The period-side system in the proof of Theorem~\ref{thm:periodseries}, with determinant $86751/125000$, the vector $F^{\mathrm{DT}}$, and the coefficients in Corollary~\ref{cor:periodseries}.
\end{itemize}

\subsection*{Sections~\ref{sec:periodADE} and~\ref{sec:bwmc}}
The following computations concern the period side at the higher ADE points and the local indices.
\begin{itemize}[leftmargin=0.6cm,itemsep=1pt]
\item The $j$-multiplicities of Section~\ref{sec:jvalues} by the residual formula, after restriction to $\{\partial_vq_1=0\}$, with exact arithmetic modulo the prime $2\,147\,483\,629$; every value is computed with two random coordinate changes.
\item The series $\widetilde M_{Y'}$, $\theta^{\mathrm{per}}_Y$ and $\theta^{\mathrm{top}}_Y$ through $q^{20}$, the comparison with Theorem~\ref{conj:node} and Proposition~\ref{prop:A2A3}, and the table of $j$ by $W_Y$-orbit.
\item The local series $\prod(1-q^m)^{-\mu-1}\theta^{\mathrm{per}}_Y$ and $E^{(Y)}$, for the predictions after Proposition~\ref{prop:compare}.
\item For four vectors of $A_3$, the lengths of $H^0_\fm(J_v^n/J_v^{n+1})$ for $n\le5$ from the definition, modulo $32\,749$. The same computation for $D_4$ reached only $n\le2$ and is not used.
\item The shortest $D_4$-generic vectors, with $|v|^2/2=39$, and their $j$-multiplicity $45$.
\item The two formulas of Theorem~\ref{thm:bw-AN-indices} for $w_N$, $N\le5$, their agreement on all vectors with entries at most four in absolute value, and the series $\theta^{\mathrm{Lag}}_{A_{N-1}}$ through $q^{20}$, which are the rows of Table~\ref{tab:theta}.
\item The pairings $\langle w_N,\ch V_S\rangle$ of Remark~\ref{rem:AN-evidence}.
\item The right side of Conjecture~\ref{conj:bw-uniform} for $A_1$, $A_2$, $A_3$ and $D_4$, through $q^{12}$ and, for $D_4$, through $q^{20}$.
\item For $N=2,3,4,5$ and all fixed points of length at most $12$, $11$, $10$, $9$, exactly and modulo a prime, the dimension of the $\CC^*_0$-invariant part of $T_{p_S}\Hilb^k(\CC^3)$, computed from the commuting-matrix model, and its agreement with $a_0-N+\dim T\Crit\widehat G'_S$, the last dimension computed both from the equations of $G'$ and from the Hessian of $\widehat G'_S$; and the parity of Lemma~\ref{lem:bw-parity}. These are consistency checks of Proposition~\ref{prop:bw-fixedlocus}, which does not use them.
\item The series $D^{(N)}$ of Corollary~\ref{cor:bw-AN-series} through $q^{16}$ for $N\le5$. They reproduce Proposition~\ref{prop:A2A3} and the value $D^{(A_3)}_{13}=719$.
\end{itemize}

\subsection*{Section~\ref{sec:D4}}
The proof certificates for Section~\ref{sec:D4} use exact rational arithmetic. Ranks modulo the prime $2\,147\,483\,629$ and the numerical calculations identified below are independent consistency checks; ranks modulo one prime alone do not certify ideal membership over $\QQ$. The computations give the following.
\begin{itemize}[leftmargin=0.6cm,itemsep=1pt]
\item Theorem~\ref{r33:thm-blocks}(1): the leaf hulls, obtained by solving the graded Kuranishi equations, their potentials, the graph property, and the critical points and values, exactly and identically in $\tau$.
\item Theorem~\ref{r33:thm-blocks}(2): the center hull, both inclusions of the Kuranishi ideal and $(\partial W_2)$, the root sheet, and $H_2=\mathcal S\cup Z_\Phi$ with its reducedness; a numerical check of the $24$ root points.
\item Lemma~\ref{r33:lem-centre-in-leaf}.
\item Theorem~\ref{r33:thm-jointW}: both inclusions of two-sided ideals in the path algebra over $\QQ[b]$, with further checks on explicit dimension vectors.
\item The multiplicity-one cases of Theorem~\ref{r33:thm-jointhull}.
\item Lemma~\ref{r33:lem-separation} and the two identities of Theorem~\ref{r33:thm-standard} at the dimension vector $(1,1,1)$, with checks of the theorem on further models.
\item Checks of Lemma~\ref{r33:lem-brieskorn}, with freeness in weights at most $16$, of Proposition~\ref{r33:prop-exact} and Corollary~\ref{r33:cor-structure} for random forms, and a numerical check of \eqref{r33:kato}.
\item The identities of Lemma~\ref{r33:lem-psi}, and checks of Corollary~\ref{r33:cor-evaluation}.
\item The rank of the Hessian in Lemma~\ref{r33:lem-centre-compare}, and a numerical check of its critical values.
\item Checks of Proposition~\ref{r33:prop-framing} on $21$ ideals, of Proposition~\ref{r33:prop-character} for $n\le3$, and of Proposition~\ref{r33:prop-rho} on $23$ ideals.
\item Tables~\ref{r33:tab-points} and~\ref{r33:tab-values}, the finite check of Remark~\ref{r33:rem-consistency}, and the MCM types of the monomial ideals of colength at most $12$.
\end{itemize}

\subsection*{Fixed points, tangent spaces and residuals}
The following exact computations give the tangent tables, the enumeration of perfect ideals and the residuals at higher $A$ points. The Behrend values of Proposition~\ref{prop:A2A3} that were first obtained from point counts are proved by Theorem~\ref{thm:bw-AN-sheaf}. Finite-field point counts are exact as counts, but interpolation determines a complex Euler characteristic only under the stated polynomial-count condition.
\begin{itemize}[leftmargin=0.6cm,itemsep=1pt]
\item The fixed points of $\Hilb^k_0(\{xy=z^2\})$, their bigraded tangent spaces, the cubic on $W_p$, and the product-lemma check $\dim T\Hilb^k-\dim TH^{\mathrm{loc}}_k=k-1$.
\item Symmetrized lifts of vector fields and the test $\mathsf D(W)\in[\mathcal A,\mathcal A]$.
\item Proposition~\ref{hyp:H}, the Behrend values and $D^{(2)}_k$ for $k\le15$.
\item The reduction by the translation direction, factorization certificates for the triangle type, shape certificates and explicit $GL_5(\QQ)$ equivalences with $c_S$ for the Segre type, and the rational nodes of $c_S$.
\item An independent point-count check of $b_3$, and the core $B_2$ of the Segre-type points.
\item The general $A_{N-1}$ case: slicing, exact elimination as in Remark~\ref{rem:elimination}, and the residual $g_p$; the reductions of Section~\ref{sec:local} and the point counts.
\item The series $D^{(3)}_k$, $k\le13$, and $D^{(4)}_k$, $k\le11$.
\item The translation direction, the singular configuration and the projective equivalence with $I_4$ (Proposition~\ref{prop:igusa}(2)), and an exact check of the polynomial identities in the proof of Proposition~\ref{prop:igusa}(1).
\item The fixed points of $\operatorname{Quot}^k_0(I_{\ell/S_0})$ and the bigraded tangent spaces of the one-leg chart $f_\ell$.
\item The residual cubic, the check of Proposition~\ref{hyp:Hodd} on tangent vectors, the Behrend values and $D^{\mathrm{odd}}_k$ for $k\le13$.
\item The special points of Table~\ref{tab:odd}, the cubics at $T_1$ and $T_2$, and a point-count check, now superseded by Theorem~\ref{thm:all-triangular-core-residuals}.
\end{itemize}

\subsection*{Nodes of the Segre cubic}
In the coordinates $(z_0,\dots,z_4)$ of Lemma~\ref{lem:segre} the ten nodes of $V(c_S)$ are
\[
\begin{gathered}
(1,0,0,0,0),\ (0,1,-1,1,-1),\ (0,1,-1,1,2),\ (0,1,2,1,-1),\ (0,1,2,1,2),\\
(0,2,1,-1,-2),\ (0,2,1,-1,1),\ (3,-1,-2,2,1),\ (3,-1,1,2,1),\ (3,2,1,2,1),
\end{gathered}
\]
and the Hessian has rank four at each of them.

\subsection*{The Igusa certificates}
Let $p$ be the first fixed point of Proposition~\ref{prop:igusa}(2), with coordinates $y_0,\dots,y_5$ on $K''_0$ in the basis used for the elimination of Remark~\ref{rem:elimination}; this basis is supplied with the code. The translation direction is $t=(-1,4,3,2,2,1)$. In the coordinates $y=z_0e_0+\cdots+z_4e_4+z_5t$ the residual does not involve $z_5$, and the resulting quartic $g'_p(z_0,\dots,z_4)$ satisfies $g'_p(Ax)=\frac1{81}I_4(x)$, where $I_4$ is written in the coordinates $x_1,\dots,x_5$ with $x_6=-(x_1+\cdots+x_5)$ and
\[
 A=\begin{pmatrix}
 4/3&2/3&2/3&2/3&2/3\\
 -2&-8/3&-2&-8/3&-8/3\\
 -4/3&-4/3&-4/3&-2&-2\\
 -4/3&-4/3&-2/3&-4/3&-4/3\\
 -2/3&-2/3&-2/3&-2/3&-4/3
 \end{pmatrix},\qquad\det A=\tfrac{32}{81}.
\]
For the second point the translation direction is $(0,4,2,3,2,1)$, the constant is $-\frac1{81}$ and
\[
 A=\begin{pmatrix}
 0&0&-2/3&-2/3&-2/3\\
 2/3&2/3&0&0&8/3\\
 0&2/3&0&0&4/3\\
 0&0&-2/3&-2/3&4/3\\
 0&0&0&-2/3&2/3
 \end{pmatrix},\qquad\det A=-\tfrac{32}{81}.
\]
In both cases the fifteen singular lines and fifteen triple points of $V(g'_p)$ are rational. Their incidence is the $(15_3)$ configuration of synthemes and duads, and $A$ maps the triple points $(1,1,1,1,-2,-2)$ and their permutations of $I_4$ to those of $V(g'_p)$.

\section*{Declaration of AI use}
This article was prepared with the assistance of AI systems (large language models) in terms of drafting, numerical verification and multiple rounds of proof-reading. The core ideas and strategy of approach to prove the main theorems in the draft have been developed by the author and over the course of 16 years in his solo and joint work with collaborators. The final drafting however, as well as putting together the body of work from many calculations made by the author which led to formulating the problem into a strategy involving the three steps, spanned through the three articles, filling the gaps and numerical verifications were done with AI assistance. Furthermore, AI assistance was used to prepare the tables and the figures.

The author has checked all statements and proofs and takes full responsibility for the content of the article.

\end{document}